\pdfoutput=1
\documentclass[11pt]{amsart}

\usepackage[T1]{fontenc}
\usepackage{lmodern}
\usepackage{amssymb}
\usepackage{mathtools}
\usepackage{enumitem}
\usepackage{booktabs}
\usepackage{array}
\usepackage{xcolor}
\usepackage[margin=1.15in]{geometry}
\usepackage[colorlinks=true,linkcolor=blue!50!black,citecolor=green!35!black,
            urlcolor=blue!50!black]{hyperref}
\hypersetup{pdftitle={Exactly quasisymmetric magnetohydrostatic equilibria are
  axisymmetric},pdfauthor={Guangjian Zhang}}

\newcommand{\R}{\mathbb{R}}
\newcommand{\C}{\mathbb{C}}
\newcommand{\Q}{\mathbb{Q}}
\newcommand{\Z}{\mathbb{Z}}

\newcommand{\iu}{\mathrm{i}}            

\DeclareMathOperator{\divg}{div}        
\DeclareMathOperator{\curl}{curl}       
\DeclareMathOperator{\Crit}{Crit}       
\DeclareMathOperator{\interior}{int}
\newcommand{\Lie}{\mathcal{L}}          
\newcommand{\vol}{\mathrm{vol}}         
\newcommand{\dd}{\mathrm{d}}            
\newcommand{\ip}{\iota}                 
\newcommand{\id}{\mathrm{id}}
\newcommand{\T}{\mathsf{T}}             
\newcommand{\Omegab}{\overline{\Omega}} 

\DeclareMathOperator{\trdeg}{trdeg}     
\DeclareMathOperator{\ord}{ord}         
\DeclareMathOperator{\res}{res}         
\DeclareMathOperator{\sgn}{sgn}
\DeclareMathOperator{\Res}{Res}         
\newcommand{\resultant}{\Res}           
\DeclareMathOperator{\wt}{wt}           
\newcommand{\PuiseuxField}[2]{#1\{\!\{#2\}\!\}}
\newcommand{\Ocal}{\mathcal{O}}         

\DeclarePairedDelimiter{\abs}{\lvert}{\rvert}

\DeclarePairedDelimiter{\ang}{\langle}{\rangle}   

\newcommand{\avg}[1]{\langle #1\rangle} 
\newcommand{\Kc}{\mathcal{K}}           
\newcommand{\cJ}{\mathcal{J}}           
\newcommand{\wh}[1]{\widehat{#1}}
\newcommand{\atpt}[1]{(#1)_{*}}

\newcommand{\parhead}[1]{\par\smallskip\noindent\textbf{#1.}\enspace\ignorespaces}

\newcommand{\hyp}[1]{\textup{(#1)}}

\makeatletter
\newcommand{\defcert}[2]{\@namedef{gbcert@#1}{#2}}
\newcommand{\certno}[1]{
  \ifcsname gbcert@#1\endcsname\csname gbcert@#1\endcsname\else ??\fi}
\newcommand{\cert}[1]{%
  \ifcsname gbcert@#1\endcsname\else
    \PackageWarning{macros}{Unknown certificate key `#1'}\fi
  \textup{\hyperlink{gbcert.\certno{#1}}{C\certno{#1}}}}
\newcommand{\certtarget}[1]{\hypertarget{gbcert.\certno{#1}}{}}
\makeatother
\defcert{sec05_degenerate/sec05_01_compatibility}{1}
\defcert{sec05_degenerate/sec05_02_axis_identities}{2}
\defcert{sec06_mixed/sec06_02_axis_equations}{3}
\defcert{sec06_mixed/sec06_02_transcendence_bound}{4}
\defcert{sec06_mixed/sec06_03_transcendence_degree_one}{5}
\defcert{sec06_mixed/sec06_04_growth_restrictions}{6}
\defcert{sec06_mixed/sec06_05_low_growth}{7}
\defcert{sec06_mixed/sec06_08_intermediate_initial_value}{8}
\defcert{sec06_mixed/sec06_09_initial_value_minus_two}{9}
\defcert{sec07_nondegenerate/sec07_01_frame_equations}{10}
\defcert{sec07_nondegenerate/sec07_01_axis_equations_rederived}{11}
\defcert{sec07_nondegenerate/sec07_02_leading_terms_at_infinity}{12}
\defcert{sec07_nondegenerate/sec07_03_charts_at_infinity}{13}
\defcert{sec07_nondegenerate/sec07_04_cancelling_poles}{14}
\defcert{sec07_nondegenerate/sec07_05_high_pole_order}{15}
\defcert{sec07_nondegenerate/sec07_06_half_order_resonance}{16}
\defcert{sec07_nondegenerate/sec07_07_low_pole_order}{17}
\defcert{sec07_nondegenerate/sec07_08_transverse_quotient}{18}
\defcert{sec07_nondegenerate/sec07_08_half_order_transverse_pole}{19}
\defcert{sec08_stationary/sec08_01_regular_metric_points}{20}
\defcert{sec08_stationary/sec08_01_gram_derivatives}{21}
\defcert{sec08_stationary/sec08_02_curvature_zeros}{22}
\defcert{sec08_stationary/sec08_03_nonzero_curvature}{23}
\defcert{sec08_stationary/sec08_04_curvature_poles}{24}
\defcert{sec08_stationary/sec08_05_open_tube_expansions}{25}
\defcert{sec08_stationary/sec08_05_rank_one_stationary_poles}{26}
\defcert{sec08_stationary/sec08_06_stationary_moving_coefficients}{27}
\defcert{sec08_stationary/sec08_06_stationary_pole_orders}{28}
\defcert{sec08_stationary/sec08_07_candidate_leading_terms}{29}
\defcert{sec08_stationary/sec08_08_second_transverse_variation}{30}
\defcert{sec08_stationary/sec08_09_one_third_pole}{31}
\defcert{sec08_stationary/sec08_10_bounded_transverse_component}{32}
\defcert{sec08_stationary/sec08_11_no_moving_poles}{33}
\defcert{sec08_stationary/sec08_12_constant_curvature}{34}
\defcert{sec08_stationary/sec08_12_torsion_coefficients}{35}
\defcert{sec08_stationary/sec08_13_vanishing_strain}{36}
\defcert{sec09_10_circular/sec09_local_rigidity}{37}
\defcert{sec09_10_circular/sec10_continuation}{38}

\theoremstyle{plain}
\newtheorem{theorem}{Theorem}[section]
\newtheorem{proposition}[theorem]{Proposition}
\newtheorem{lemma}[theorem]{Lemma}
\newtheorem{corollary}[theorem]{Corollary}

\newtheorem{introthm}{Theorem}           

\theoremstyle{definition}
\newtheorem{definition}[theorem]{Definition}
\newtheorem{hypothesis}[theorem]{Hypothesis}

\theoremstyle{remark}
\newtheorem{remark}[theorem]{Remark}
\newtheorem{notation}[theorem]{Notation}
\numberwithin{equation}{section}

\setlist[enumerate]{leftmargin=*,itemsep=2pt}
\setlist[itemize]{leftmargin=*,itemsep=2pt}
\title[Exact quasisymmetry forces axisymmetry]{Exactly quasisymmetric
magnetohydrostatic equilibria are axisymmetric}

\author{Guangjian Zhang}
\email{zgj1226029469@outlook.com}


\date{15 December 2026}

\begin{document}

\begin{abstract}
Quasisymmetry of a magnetic field means that first-order guiding-centre
motion has a continuous symmetry. In 1991 Garren and Boozer found that
the near-axis equations for exact quasisymmetry of a magnetohydrostatic
equilibrium become overdetermined at third order, which led to the
conjecture that such equilibria must be axisymmetric. We prove this
conjecture. Let $\Omega\subset\R^3$ be a bounded domain whose closure is
a smoothly embedded solid torus, and let $(B,p)$ be a smooth
magnetohydrostatic equilibrium with scalar pressure $p$, where $B$ is
nowhere vanishing and tangent to $\partial\Omega$. Suppose $B$ admits a
quasisymmetry in the sense of Burby, Kallinikos and MacKay whose flux
function is global, is constant on $\partial\Omega$, has no critical
points off a closed magnetic axis and has regular level sets nested
around it, and that $p$ is constant on flux surfaces. Then $B$ and $p$
are invariant under a one-parameter group of Euclidean rotations
preserving $\Omega$. Force-free fields are included. The proof has three steps: the magnetic
axis is a round circle; near a circular axis the quasisymmetry is a
rotation field; and the resulting rotational symmetry of the
equilibrium propagates across all flux surfaces by unique continuation. Finitely many algebraic facts used in the proof
are verified by exact computer certificates.
\end{abstract}

\maketitle
\setcounter{tocdepth}{1}
\tableofcontents

\section{Introduction}\label{sec:intro}

We prove the Garren--Boozer conjecture for the coordinate-free notion of
quasisymmetry of Burby, Kallinikos and MacKay~\cite{BKM20}: a smooth
magnetohydrostatic
equilibrium with scalar pressure in a solid torus whose magnetic field
admits an exact quasisymmetry, with nested flux surfaces around a
magnetic axis, is axisymmetric (Theorem~\ref{thm:main}). The near-axis
expansion of such equilibria is overdetermined at third
order~\cite{GB91b}, but a count of equations at a finite order neither
decides whether exact solutions exist nor detects perturbations that
vanish to infinite order on the axis. The proof has three steps. First,
the curvature and the torsion of the magnetic axis, together with
finitely many derivatives of the equilibrium transverse to the axis,
satisfy an exact and overdetermined system of algebraic and ordinary
differential equations along the axis. A differential-algebraic
analysis of this system shows that the curvature and the torsion are
constant, so that the axis is a round circle; the analysis lowers the
transcendence degree of the differential field generated by the
solutions and examines every possible pole of the complex solutions,
and in one case it is complemented by an energy estimate. Second, near
a circular axis the quasisymmetry is a nonzero constant multiple of the
infinitesimal generator of the rotations about the line through the
centre of the circle orthogonal to its plane. Third, the resulting
rotational symmetry of the equilibrium propagates from a neighbourhood of
the axis across all flux surfaces by unique continuation. Section~\ref{sec:intro-strategy} explains these
steps.

\subsection{Quasisymmetry}\label{sec:intro-qs}

A stellarator confines a plasma in a magnetic field whose field lines
lie on nested toroidal surfaces, without relying on a large current in
the plasma. Because such a field is genuinely three-dimensional, the
guiding centres of charged particles generally drift away from the flux
surfaces, and confinement requires additional structure. Quasisymmetry,
introduced by Boozer~\cite{Boo83} and turned into a design principle by
N\"uhrenberg and Zille~\cite{NZ88}, is such a structure: the field
strength $|B|$, though not necessarily the field $B$ itself, is invariant
under a continuous family of shifts in suitable magnetic coordinates, and
as a consequence the guiding-centre motion has a conserved momentum, as
in an axisymmetric device; see the review~\cite{Hel14}
and~\cite{RHB20}. Configurations that are quasisymmetric to high
accuracy have been constructed by near-axis expansions~\cite{LS19} and
by numerical optimisation~\cite{LP22}; see also~\cite{JSL20} for a
near-axis construction in direct coordinates.

Burby, Kallinikos and MacKay~\cite{BKM20} gave a coordinate-free
formulation. Let $B$ be a nowhere-vanishing magnetic field on a domain
in $\R^3$, let $b=B/|B|$, and let $b^\flat$ be the $1$-form metrically
dual to $b$. A vector field $u$ is a \emph{quasisymmetry} of $B$ if it
generates a continuous symmetry of first-order guiding-centre motion for
all values of the magnetic moment~\cite[Definition~IV.1]{BKM20}.
By~\cite[Theorem~IV.2]{BKM20} this holds if and only if
\begin{equation}\label{eq:intro-bkm}
  \Lie_u|B|=0,\qquad \Lie_u(\ip_B\vol)=0,\qquad \Lie_u b^\flat=0 ,
\end{equation}
where $\Lie_u$ is the Lie derivative along $u$ and $\ip_B\vol$ is the
flux $2$-form, the contraction of the Euclidean volume form with $B$.
When $\divg B=0$, the second condition says that the $1$-form
$\ip_u\ip_B\vol=(B\times u)^\flat$ is closed, so that locally
$B\times u=\nabla\psi$ for a function $\psi$, the \emph{flux function};
its level sets are the flux surfaces. The field is called quasisymmetric
in~\cite[Definition~VI.1]{BKM20} if $\psi$ can be chosen globally, with
$\dd\psi\neq0$ almost everywhere. For a magnetohydrostatic field whose
pressure is constant on flux surfaces, quasisymmetry in this sense
implies quasisymmetry in the standard sense formulated in Boozer
coordinates~\cite[Section~IX]{BKM20}. The standard example is an
axisymmetric field: if $B$ is invariant under the rotations about a
line, the rotation field $u=\partial_\varphi$, where $\varphi$ is the
angle about this line, is a quasisymmetry~\cite[Section~IV]{BKM20}.

\subsection{The Garren--Boozer conjecture}\label{sec:intro-gb}

Garren and Boozer~\cite{GB91a} expanded the equations of
magnetohydrostatic equilibrium in powers of the distance from the
magnetic axis, prescribing the field strength in Boozer coordinates, an
approach that goes back to Mercier~\cite{Mer64}. In~\cite{GB91b} they
imposed exact quasisymmetry on this expansion. The resulting system has
more equations than free functions and becomes overdetermined at third
order~\cite{GB91b}; see also~\cite{DZW26,FRCB25,JSL20}.
Overdetermination at a finite order does not decide whether exact
solutions exist. In the words of~\cite[Section~I]{BKM20}, ``perturbative
calculations of Garren and Boozer (1991), however, make it look very
likely that the only possibility for exact quasi-symmetry for MHS
fields with bounded magnetic surfaces is axisymmetry.'' (In this and
the following quotations from~\cite{BKM20}, Garren and Boozer (1991)
refers to~\cite{GB91b}.) Dai, Zhang and Wu formulate the conjecture as
follows: ``The Garren--Boozer conjecture asserts that exact
quasisymmetry throughout a toroidal volume forces a magnetohydrostatic
equilibrium with scalar pressure to be axisymmetric''~\cite{DZW26}. The
same circle of questions is also referred to as the Garren--Boozer
conundrum~\cite{FRCB25}.

In the formulation of~\cite{BKM20} the conjecture is closely related to
a question about the vector field $u$. The authors note that ``the
conjecture of Garren and Boozer (1991) suggests that $u$ is a Killing
field for Euclidean metric $g$ because an isometry with bounded orbits
for Euclidean metric has to be a rotation''~\cite[Section~VII]{BKM20},
and their list of open problems begins with: ``Is every quasi-symmetry
a Killing field? At least in the Euclidean case? Or at least if one
requires magnetohydrostatics?''~\cite[Section~XII]{BKM20}.

\subsection{Previous results}\label{sec:intro-previous}

For vacuum fields, Plunk and Helander~\cite{PH18} expanded about an
axisymmetric field in the amplitude of a non-axisymmetric perturbation.
They found many solutions that are quasi-axisymmetric on a single flux
surface, and showed that at this order no non-axisymmetric solution is
quasi-axisymmetric throughout a volume. Dai, Zhang and Wu made this
linearised vacuum rigidity quantitative near a circular
axis~\cite[Theorem~2]{DZW26}. Exact quasisymmetry on a single flux
surface is possible: by an expansion in the distance from the surface,
Sengupta, Paul, Weitzner and Bhattacharjee~\cite{SPWB20} constructed
local vacuum equilibria near an axisymmetric flux surface that are
exactly quasisymmetric on that surface. The conjecture is therefore a
statement about a full volume.

The near-axis results indicate that the hypothesis of scalar-pressure
force balance cannot simply be dropped. Without it, weakly
quasisymmetric near-axis solutions exist to all orders~\cite{RSB22},
and an anisotropic pressure removes the overdetermination of the
near-axis problem~\cite{FRCB25,RB21a}. For isodynamic equilibria, in
which $|B|$ is constant on flux surfaces, Peralta-Salas and Slobodeanu
proved axisymmetry for analytic fields, under a nondegeneracy condition
at the boundary, as a consequence of a symmetry theorem for localizable
steady Euler flows~\cite[Theorem~1.1 and Remarks~1.2--1.3]{PSS26}.

Near a circular axis, Dai, Zhang and Wu~\cite{DZW26} studied
differentiable families of exactly quasi-axisymmetric equilibria that
pass through an axisymmetric equilibrium. Working in a regular Boozer
chart and with transverse Taylor coefficients of the field strength
through degree three, they showed that non-rigid displacements of the
circular axis are obstructed at first or second order in the
displacement, on an explicit pressure branch and on a Zariski-open dense
set of circular-axis parameters. They emphasise that ``the global
conjecture remains open at finite radius''~\cite{DZW26}.

Recent progress on Grad's conjecture~\cite{Gra67} gives further context
for the question. Smooth and even explicit non-axisymmetric
magnetohydrostatic equilibria with nested flux surfaces now
exist~\cite{dLS26,GLT26,ICLT26,IJLCT26,Lan26}; the fields
of~\cite{GLT26} vanish on the magnetic axis. Exact non-symmetric vacuum
fields with nested toroidal surfaces have also been
constructed~\cite{Lop26,SBK26}. None of these examples is known to be
quasisymmetric. Landreman concludes~\cite[Section~4]{Lan26}:
``Finally, a related open question is the existence of non-axisymmetric
equilibria satisfying exact quasisymmetry.''

\subsection{Main result}\label{sec:intro-main}

Throughout the paper, $\Omega\subset\R^3$ is a bounded open set whose
closure $\Omegab$ is a smoothly embedded solid torus $D^2\times S^1$,
and $\nu$ is the outward unit normal on the boundary torus
$\partial\Omegab$. Since $\Omega$ is open, $\Omega\subset\interior\Omegab$,
so that $\partial\Omegab\subset\partial\Omega$; for the equilibria
considered below, $\Omega=\interior\Omegab$ and
$\partial\Omega=\partial\Omegab$ (Proposition~\ref{prop:axis}(a)). Smooth means
$C^\infty$ up to the boundary. For a nowhere-vanishing vector field $B$
we write $b=B/|B|$ and $b^\flat=b_j\,\dd x^j$; repeated indices are
summed. Vector fields act on functions as derivations, $Xf=X\cdot\nabla
f$, and $[X,Y]=XY-YX$. For a vector field $X$ we write
$(DX)_{ij}=\partial_jX_i$ and $\nabla_XY=(DY)X$. A Euclidean Killing
field is a vector field $\xi$ with $D\xi+D\xi^{\T}=0$.

\begin{definition}[Quasisymmetric equilibrium]\label{def:qs-equilibrium}
A \emph{quasisymmetric equilibrium on $\Omega$} is a tuple
$(\Omega,B,p,u,\psi,\gamma)$ consisting of $B\in C^\infty(\Omegab;\R^3)$,
$p\in C^\infty(\Omegab;\R)$, $u\in C^\infty(\Omegab;\R^3)$,
$\psi\in C^\infty(\Omegab;\R)$ and a closed curve $\gamma\subset\Omega$,
that is, a subset homeomorphic to a circle, the \emph{magnetic axis},
such that the following conditions hold.
\begin{enumerate}[label=\textup{(E\arabic*)},ref=E\arabic*]
\item\label{E1} $\divg B=0$ and $(\curl B)\times B=\nabla p$;
\item\label{E2} $B\cdot\nu=0$ on $\partial\Omegab$;
\item\label{E3} $B(x)\neq0$ for every $x\in\Omegab$.
\end{enumerate}
\begin{enumerate}[label=\textup{(Q\arabic*)},ref=Q\arabic*]
\item\label{Q1} $u\cdot\nabla|B|=0$;
\item\label{Q2} $B\times u=\nabla\psi$ on $\Omegab$;
\item\label{Q3} $\Lie_u b^\flat=0$, that is, $u^i\partial_i b_j+b_i\partial_j
  u^i=0$ for $j=1,2,3$.
\end{enumerate}
\begin{enumerate}[label=\textup{(N\arabic*)},ref=N\arabic*]
\item\label{N1} $\psi$ is constant on $\partial\Omega$, $\dd\psi\neq0$ at
  every point of $\Omegab\setminus\gamma$, and the regular level sets of
  $\psi$ are tori nested around $\gamma$;
\item\label{N2} $p$ is constant on every level set of $\psi$.
\end{enumerate}
\end{definition}

\begin{definition}[Axisymmetry]\label{def:axisymmetry}
The triple $(\Omega,B,p)$ is \emph{axisymmetric} if there exist a nonzero
antisymmetric matrix $K\in\R^{3\times3}$ and a point $c\in\R^3$ such
that the rotations $R_t(x)=c+e^{tK}(x-c)$ satisfy, for all $t\in\R$,
\[
  R_t(\Omega)=\Omega,\qquad p\circ R_t=p,\qquad
  B(R_t(x))=e^{tK}B(x)\quad(x\in\Omegab).
\]
\end{definition}

\begin{theorem}[Main Theorem]\label{thm:main}
Let $(\Omega,B,p,u,\psi,\gamma)$ be a quasisymmetric equilibrium on
$\Omega$. Then $(\Omega,B,p)$ is axisymmetric.
\end{theorem}

Conditions \hyp{Q1}--\hyp{Q3} imply the three conditions
\eqref{eq:intro-bkm}: since $\divg B=0$, condition \hyp{Q2} gives
$\Lie_u(\ip_B\vol)=\dd(\ip_u\ip_B\vol)=\dd\dd\psi=0$. Conversely, as
explained in Section~\ref{sec:intro-qs}, the conditions
\eqref{eq:intro-bkm} yield \hyp{Q2} only with a locally defined $\psi$;
the requirement that $\psi$ be global is that
of~\cite[Definition~VI.1]{BKM20}. The proof also
shows that the magnetic axis is a round circle and that $\psi$ is
invariant under the rotations $R_t$ (Theorems~\ref{thm:A}
and~\ref{thm:C} below). We record the scope of Theorem~\ref{thm:main}.

\begin{remark}\label{rem:scope}
\begin{enumerate}[label=(\alph*)]
\item The pressure may be constant; then \hyp{E1} is the force-free
  condition $(\curl B)\times B=0$. Vacuum fields, $\curl B=0$, are a
  special case, for which Corollary~\ref{cor:vacuum} shows that the
  hypotheses cannot be satisfied. Equilibria in which $|B|$ is constant
  on flux surfaces are included.
\item Condition \hyp{N1} is the usual meaning of nested flux surfaces
  filling the torus. Its last requirement, that the regular level sets
  of $\psi$ be tori nested around $\gamma$, follows from the other
  hypotheses.
  Indeed, Proposition~\ref{prop:axis}(a) uses only the first two
  requirements of \hyp{N1}, together with \hyp{Q2}, \hyp{E3} and the
  fact that $\gamma$ is a closed curve. It shows that
  $\gamma=\{\psi=\psi_0\}$ for a global extremum $\psi_0$ of $\psi$, and
  that every level set $\{\psi=\psi_1\}$ with $\psi_1$ strictly between
  $\psi_0$ and the value $\psi_\partial$ of $\psi$ on $\partial\Omega$ is
  a regular level set diffeomorphic to the boundary torus. These level
  sets bound the nested compact sets
  $\{\abs{\psi-\psi_0}\le\abs{\psi_1-\psi_0}\}$, whose intersection is
  $\gamma$; this is the meaning of ``nested around $\gamma$'' (compare
  Step~5 of the proof of Theorem~\ref{thm:A1-traces}). Since $\gamma$
  turns out to be a smooth curve (Proposition~\ref{prop:axis}),
  \hyp{N1} implies the requirement $\dd\psi\neq0$ almost everywhere
  of~\cite[Definitions~V.1 and~VI.1]{BKM20}. Condition \hyp{N2} is the hypothesis
  of~\cite[Theorem~IX.2]{BKM20}; it ``is automatic if the field has
  density of irrational flux surfaces''~\cite[Section~IX]{BKM20}.
\item No further assumption is made. The fields are smooth but not
  assumed analytic. Nothing is assumed about the second derivatives of
  $\psi$ on $\gamma$ in the directions transverse to $\gamma$ or the
  order to which $\dd\psi$ vanishes there, about the profiles $p(\psi)$
  and $B\cdot u$ (either may be constant on intervals, and $B\cdot u$
  may vanish on some flux surfaces), about the rotational transform,
  about isodynamic surfaces (flux surfaces on which $|B|$ is constant),
  or about field periods, helicity, stellarator symmetry or the shape
  of the axis.
\item The magnetic axis $\gamma$ is not assumed to be smooth or to be a
  field line; both properties are proved in
  Proposition~\ref{prop:axis}. The conclusion of
  Theorem~\ref{thm:main} also holds if $\gamma$ is only assumed to be
  the image of a continuous map of a circle and to contain no subset
  homeomorphic to a closed disc (for instance, if the map is
  rectifiable), provided the last requirement of \hyp{N1}, that the regular level
  sets of $\psi$ be tori nested around $\gamma$, is replaced by the
  requirement that they do not meet $\gamma$ (condition \hyp{N1$'$} of
  Definition~\ref{def:G1-generalised}; Theorem~\ref{thm:A1-traces}).
\end{enumerate}
\end{remark}

\subsection{Consequences}\label{sec:intro-consequences}

The first consequence restates Theorem~\ref{thm:main} as a
non-existence result.

\begin{corollary}\label{cor:nonexistence}
There is no non-axisymmetric triple $(\Omega,B,p)$ satisfying
\hyp{E1}--\hyp{E3} that admits $(u,\psi,\gamma)$ satisfying
\hyp{Q1}--\hyp{Q3}, \hyp{N1} and \hyp{N2}. In particular, within this
class, the question of~\cite[Section~4]{Lan26} on the existence of
non-axisymmetric equilibria with exact quasisymmetry has a negative
answer.
\end{corollary}

The proof gives more information about the quasisymmetry itself. For an
antisymmetric matrix $K$ and a point $c$ we write $\xi_K(x)=K(x-c)$ for
the infinitesimal generator of the rotations $R_t$ of
Definition~\ref{def:axisymmetry}; if $K\neq0$, we call $\xi_K$ a
\emph{rotation field}.

\begin{corollary}\label{cor:killing}
Let $(\Omega,B,p,u,\psi,\gamma)$ be a quasisymmetric equilibrium on
$\Omega$. Then the magnetic axis $\gamma$ is a round circle, and there
are a nonzero antisymmetric matrix $K$ and a point $c$, the centre of
$\gamma$, such that $\gamma$ lies in a plane orthogonal to $\ker K$,
\[
  [\xi_K,B]=0,\qquad \xi_K\psi=0,\qquad \xi_K p=0\qquad\text{on }\Omegab,
\]
and $u=\xi_K$ on an open neighbourhood of $\gamma$. In particular, $u$
is a Euclidean Killing field in a neighbourhood of the magnetic axis.
\end{corollary}

Corollary~\ref{cor:killing} answers the question
of~\cite[Section~XII]{BKM20} affirmatively near the magnetic axis, for
the magnetohydrostatic fields considered here.

For vacuum fields, the linearised analyses of~\cite{PH18}
and~\cite[Theorem~2]{DZW26} were recalled in
Section~\ref{sec:intro-previous}. Under the hypotheses of
Definition~\ref{def:qs-equilibrium} there are no exactly quasisymmetric
vacuum fields at all, axisymmetric or not.

\begin{corollary}\label{cor:vacuum}
There is no quasisymmetric equilibrium $(\Omega,B,p,u,\psi,\gamma)$ with
$\curl B=0$. Equivalently, no vacuum field $B$ ($\divg B=0$,
$\curl B=0$) satisfying \hyp{E2} and \hyp{E3} admits $(u,\psi,\gamma)$
satisfying \hyp{Q1}--\hyp{Q3} and \hyp{N1}.
\end{corollary}

The proof is given in Section~\ref{sec:proof-vacuum}. By
Theorem~\ref{thm:main}, $\Omegab$ is invariant under the rotations about
a line, and this line does not meet $\Omegab$ (Step~1 of the proof in
Section~\ref{sec:proof-vacuum}). A divergence-free and curl-free field
tangent to the boundary of such a solid torus is a constant multiple of
$\nabla\varphi$, where $\varphi$ is the angle about the line. Its field
lines are circles about the line, and conditions \hyp{Q1} and \hyp{Q2}
then force $\psi$ to be invariant under translations along the line,
which is incompatible with \hyp{N1}.

\subsection{Main ideas of the proof}\label{sec:intro-strategy}

Theorem~\ref{thm:main} follows from three results. Part~I of the paper
(Sections~\ref{sec:degenerate}--\ref{sec:nondeg-curves}) proves
Theorem~\ref{thm:A}, and Part~II
(Sections~\ref{sec:local}--\ref{sec:proof}) proves Theorems~\ref{thm:B}
and~\ref{thm:C} and completes the proof.

\begin{introthm}[The axis is a circle]\label{thm:A}
The magnetic axis of every quasisymmetric equilibrium is a round circle.
\end{introthm}

\begin{introthm}[Local rigidity near a circular axis]\label{thm:B}
Let $(\Omega,B,p,u,\psi,\gamma)$ be a quasisymmetric equilibrium whose
magnetic axis $\gamma$ is a round circle with centre $c$. Then there are
a nonzero antisymmetric matrix $K$, whose kernel is orthogonal to the
plane of $\gamma$, and an open neighbourhood $\mathcal U$ of $\gamma$
such that $u=\xi_K$ on $\mathcal U$.
\end{introthm}

\begin{introthm}[Continuation across flux surfaces]\label{thm:C}
Let $(\Omega,B,p,u,\psi,\gamma)$ be a quasisymmetric equilibrium and let
$\xi$ be a nonzero Euclidean Killing field such that $[\xi,B]=0$ and
$\xi\psi=0$ on a neighbourhood of one regular level set of $\psi$. Then
$[\xi,B]=0$ and $\xi\psi=0$ on $\Omegab$. Moreover there are a nonzero
antisymmetric matrix $K$ and a point $c$ with $\xi=\xi_K$, and
$(\Omega,B,p)$ is axisymmetric with respect to the rotations
$R_t(x)=c+e^{tK}(x-c)$; in addition $\psi\circ R_t=\psi$ on $\Omegab$.
\end{introthm}

Given Theorems~\ref{thm:A} and~\ref{thm:B}, the identities $[u,B]=0$
and $u\psi=0$ (Lemma~\ref{lem:setting-identities}) give $[\xi_K,B]=0$
and $\xi_K\psi=0$ on $\mathcal U$. Every level set of $\psi$ with value
close enough to the value $\psi_0$ of $\psi$ on $\gamma$ lies in
$\mathcal U$ (Proposition~\ref{prop:axis}(e)), and such a level set
with value strictly between $\psi_0$ and the value of $\psi$ on
$\partial\Omega$ is regular (Proposition~\ref{prop:axis}(a)). So
Theorem~\ref{thm:C} applies and gives Theorem~\ref{thm:main}
(Section~\ref{sec:proof}). Theorem~\ref{thm:A} is the main part of the
paper. We now explain the ideas behind the three steps.

\parhead{Where the symmetry is hidden}
The quasisymmetry $u$ commutes with $B$ and preserves $|B|$, $p$,
$\psi$, $b^\flat$ and the volume form
(Lemma~\ref{lem:setting-identities}), but it is not assumed to preserve
the Euclidean metric. We call a tensor field \emph{basic} if it is
invariant under the flow of $u$ (Definition~\ref{def:basic}). Brackets
of basic vector fields and derivatives of basic functions along basic
vector fields are again basic, and a basic function is constant along
every orbit of $u$ (Lemma~\ref{lem:setting-basic}). The magnetic axis
is a smooth closed field line and a closed orbit of $u$, and the orbits
of $u$ near it are closed with a common period
(Proposition~\ref{prop:axis}). Along $\gamma$, therefore, every basic
function is constant. The curvature $\kappa$ and the torsion $\tau$ of
$\gamma$ are defined through the metric and need not be constant a
priori; they are the place where a possible lack of invariance of the
metric becomes visible. Theorem~\ref{thm:A} asserts that they are
constant nevertheless, which by the circle criterion of
Lemma~\ref{lem:setting-circle} means that $\gamma$ is a round circle.

\parhead{Exact equations along the axis}
In the coordinates $(s,x,y)$ adapted to $\gamma$
(Proposition~\ref{prop:coordinates}), $s$ is the time of the flow of
$u$, which after a normalisation is the arclength on $\gamma$,
$x=H-H|_\gamma$ with the total pressure $H=p+\frac12|B|^2$, and the
area form $\dd x\wedge\dd y=(|B|^2/C)\,\ip_u\vol$, with $C=B\cdot u$, is
determined by the volume form; basic functions do not depend on $s$.
Hence the derivatives of basic functions transverse to $\gamma$,
evaluated on $\gamma$, are real constants; examples are the Taylor
coefficients of $\psi$ in $x$ and $y$. We write the flatness of $\R^3$,
that is, the vanishing of the Riemann curvature tensor, in a frame
adapted to the field lines, and restrict the resulting identities,
together with finitely many of their transverse derivatives, to
$\gamma$. The outcome is a system of ordinary differential equations in
$s$ with rational right-hand sides, the \emph{axis equations}. Its
unknowns are the curvature, the torsion and finitely many further
functions on $\gamma$ built from transverse derivatives of the fields,
and its coefficients are finitely many constants of the kind just
described (Proposition~\ref{prop:B1-compatibility},
Lemma~\ref{lem:C2-axis-equations} and
Proposition~\ref{prop:D1-axis-equations}). Besides differential
equations for the unknown functions, the axis equations contain
polynomial relations that must hold identically along $\gamma$, and the
system is overdetermined.

The form of the axis equations depends on the second derivatives of
$\psi$ in $x$ and $y$ at the points of $\gamma$. They form the
\emph{transverse Hessian} of $\psi$, which in suitable adapted
coordinates is the diagonal matrix $\operatorname{diag}(c_0,a_0)$ of
Definition~\ref{def:setting-cases}; it is the same at every point of
$\gamma$, and it is semi-definite because $\psi$ has an extremum on
$\gamma$. The number $a_0$ is a positive multiple of the second
derivative of $\psi$ in the direction of the binormal of $\gamma$; this
direction is singled out by the total pressure and the volume form
through the coordinates $x$ and $y$. We call the axis
\emph{degenerate} if $a_0=0$ and \emph{nondegenerate} if $a_0\neq0$.
Splitting the analysis according to $a_0$ rather than according to the
rank of the transverse Hessian retains this directional information; a
nondegenerate axis may have a transverse Hessian of rank one. For a
nondegenerate axis the basic vector fields $e=b$ and
$F=b\times\nabla_bb$ and their bracket $[e,F]$ form a frame near
$\gamma$, and flatness is expressed through the brackets of this frame
(Section~\ref{sec:D1}). For a degenerate axis the bracket $[e,F]$
vanishes on $\gamma$, so that this frame is not available there, and we
work instead with the orthonormal frame of tangent, normal and binormal
of the field lines and with the Taylor coefficients of $\psi$ up to
order four (Section~\ref{sec:B1}). In Section~\ref{sec:degenerate} the
resulting axis equations are called the compatibility equations
(Proposition~\ref{prop:B1-compatibility}), and
Lemma~\ref{lem:C2-axis-equations} rewrites them in the variables used
in Section~\ref{sec:mixed}.

Except in one case, Theorem~\ref{thm:A} amounts to showing that every
real periodic solution of the axis equations, supplemented where
necessary by the restrictions to $\gamma$ of finitely many further
transverse derivatives of the identities that express flatness, has
constant curvature and torsion. Such supplementary relations are used
in Sections~\ref{sec:E3}--\ref{sec:E10}, and they carry the argument
for a nondegenerate axis along which the strain modulus $S$ introduced
below vanishes identically (Section~\ref{sec:E13}). The exception is a
degenerate axis whose transverse Hessian has rank one and for which
$\psi_{yyyy}(0,0)=\psi_{xyyy}(0,0)=0$
(Section~\ref{sec:B7}). There first integrals reduce the axis equations
to the equilibrium equation of an isotropic elastic rod under a
constant force, which has solutions of non-constant curvature, and the
proof also uses an energy estimate on the surface $\{x=0\}$ and the fact
that $\gamma$ is the whole critical set $\Crit\psi$ of $\psi$
(Proposition~\ref{prop:axis}(a)).

\parhead{Why the axis is a circle}
Finitely many algebraic relations do not by themselves exclude
non-constant periodic solutions. What the argument uses is that every
relation holds identically along $\gamma$, so that all its derivatives
along $\gamma$ vanish as well. We first describe the argument for a
nondegenerate axis. The unknown functions of its axis equations are
called the \emph{axis states}. The equations can be solved for the
highest derivatives of the axis states on every arc of $\gamma$ on which
the \emph{strain modulus} $S$ does not vanish. Here $S$ is one half of
the squared norm of the trace-free
symmetric part of the endomorphism $V\mapsto\nabla_Vb$ of the plane
normal to $\gamma$; it measures the shear of the field lines near
$\gamma$ (Section~\ref{sec:D1}). On such an arc the axis states are
real-analytic, although $B$ is only smooth, and they generate a field
that is closed under the derivation $e=\dd/\dd s$, that is, a
differential field, the \emph{state field} of the arc
(Definition~\ref{def:D1-state-field}). Its transcendence degree over
$\C$ is the largest number of its elements that are algebraically
independent over $\C$. If it is too large, we choose an independent
element and let it tend to infinity, or to zero, along complex
solutions of the axis equations, keeping the remaining independent
elements fixed as parameters; algebraically, the state field is
embedded into a field of Puiseux series in the chosen element
(Section~\ref{sec:algebra}). The axis equations and all their
derivatives become identities between Puiseux series. Comparing their
leading and subsequent coefficients gives polynomial conditions on the
leading coefficients, and these conditions turn out to be inconsistent.
In this way the transcendence degree is shown to be at most three, then
at most two and finally at most one
(Sections~\ref{sec:D2}--\ref{sec:D-conclusion}).

When the transcendence degree is one, the state field is an algebraic
function field of one variable over $\C$, that is, the field of
rational functions on a complex algebraic curve, and $e$ is a
derivation of it. At every point of the curve we determine the possible
local expansions of the axis states. In a local parameter $\zeta$ of
the curve at a point, write $e=\omega(\zeta)\,\dd/\dd\zeta$. The point is
a \emph{zero of the derivation} if $\omega$ tends to zero there, and a
\emph{finite-time point} otherwise. At a finite-time point there is a
local time, a Puiseux series $s$ in $\zeta$ that vanishes at the point
and satisfies $es=1$, and every function on the curve is a Puiseux
series in $s$. A pole of the squared curvature $\kappa^2$ at a
finite-time point is called a \emph{moving pole}, and a pole of
$\kappa^2$ at a zero of the derivation a \emph{stationary pole}
(Definition~\ref{def:E1-points}). The local analysis
(Sections~\ref{sec:E1}--\ref{sec:E11}) shows that $\kappa^2$ has no
moving pole and that $S$ is bounded at every point of the curve, that
is, its expansion at every point has no negative powers. A function on
the curve that is bounded at every point is constant
(Lemma~\ref{lem:A2-constancy}). So $S$ is constant on every arc of
$\gamma$ on which it does not vanish, and by continuity it is either a
positive constant on $\gamma$ or identically zero
(Lemma~\ref{lem:E11-gluing}). If $S$ is a positive constant, the curve
is again analysed point by point and the curvature and the torsion are
shown to be constant (Section~\ref{sec:E12}). If $S\equiv0$, the axis
equations cannot be solved for the highest derivatives; instead, a
recursion for the transverse Taylor coefficients of the frame, followed
by an elimination with resultants, shows that the curvature and the
torsion are constant (Section~\ref{sec:E13}).

For degenerate axes the same strategy is applied, with formal Taylor
series at a point of $\gamma$ in place of the state field. If
$\psi_{xyy}(0,0)=0$, a certain quadratic expression $E$ in the
curvature, the torsion and first derivatives of $b$ is constant along
$\gamma$ (Lemma~\ref{lem:B1-normalise}(a)), and the main step is to show
that a certain combination $\mathcal K$ of the curvature, the torsion
and their derivatives is constant. For a vanishing transverse Hessian
this forces constant curvature and torsion
(Lemma~\ref{lem:B2-constant-K}); in the rank-one cases a further
argument is needed, which is short unless
$\psi_{yyyy}(0,0)=\psi_{xyyy}(0,0)=0$. If
$\psi_{yyyy}(0,0)=\psi_{xyyy}(0,0)=0$, an
integration over one period shows that $\mathcal K$ is constant
(Lemma~\ref{lem:B2-quartic} and Section~\ref{sec:B7}); otherwise
$\mathcal K$ is shown to be constant by proving that it is algebraic
over the field generated by $\kappa^2$ and has no poles on the resulting
algebraic curve (Sections~\ref{sec:B2}--\ref{sec:B6}). In the
exceptional case described above, the rank-one case with
$\psi_{yyyy}(0,0)=\psi_{xyyy}(0,0)=0$, the constancy of $\mathcal K$
does not force constant curvature, and the argument is analytic. An
energy estimate on
the surface $\{x=0\}$ compares the unit field $b$ there with the unit
tangent of a family of curves $\mathbf X(y,\cdot)$, parametrised by
arclength $s$, that moves by the vortex filament equation
$\partial_y\mathbf X=\partial_s\mathbf X\times\partial_s^2\mathbf X$; it
shows that $\psi$ would have critical points off $\gamma$ unless the
curvature of $\gamma$ is constant (Section~\ref{sec:B7}). If
$\psi_{xyy}(0,0)\neq0$, the transcendence degree of the differential
field generated by the formal series is at most two; the case of
transcendence degree one is excluded by an analysis of poles on a
curve, and the case of transcendence degree two by Puiseux expansions
in which a certain combination of the curvature, its derivative and the
torsion tends to infinity (Section~\ref{sec:mixed}).

Reality and positivity enter in three ways: through the extremum of
$\psi$ on $\gamma$, which gives inequalities among the constants, for
instance $a_0c_0\ge0$ (semi-definiteness of the transverse Hessian)
and, for a degenerate axis,
$c_0\psi_{yyyy}(0,0)\ge3\psi_{xyy}(0,0)^2$
(Lemma~\ref{lem:B1-jets}(c)); through the reality of the constants, which excludes for instance the roots of a
quadratic polynomial without real roots (Section~\ref{sec:D6}); and
through the closedness of $\gamma$, which enters through averages over
one period and through the circle criterion.

\parhead{Local rigidity}
Let $\gamma$ be a circle and $\xi$ the rotation field that agrees with
$u$ on $\gamma$. Since $u$ is divergence free, preserves $B^\flat$ and
commutes with $B$, while $\xi$ is a divergence-free Killing field, the
difference $W=u-\xi$ satisfies $\divg W=0$ and $(DW+DW^{\T})b=0$
(Lemma~\ref{lem:F1-equations}). These
equations do not determine $W$ from its values on $\gamma$. What forces
$W$ to vanish is the common period of the orbits of $u$. If $W$ had a
nonzero Taylor expansion in the directions transverse to $\gamma$, its
part of lowest order would be a component along the symmetry axis
whose coefficient has a fixed sign, and the orbits of $u$ near $\gamma$
would drift along the symmetry axis during one period instead of
closing. Hence $W$ vanishes to infinite order on $\gamma$
(Section~\ref{sec:F1-flat}). Such a flat $W$ is invisible to every
expansion. It is excluded by rewriting the equations as an elliptic
div--curl system coupled to transport equations, controlling the
transport equations by averages over the closed orbits of $u$, and
closing weighted $L^2$ estimates whose weights grow like a large negative
power of the distance to $\gamma$
(Sections~\ref{sec:F1-variables}--\ref{sec:F2}). No analyticity is used.

\parhead{Continuation}
Theorem~\ref{thm:C} propagates the identities $[\xi,B]=0$ and
$\xi\psi=0$ across the regular flux
surfaces. Near a flux surface on which $|B|$ is not constant and
$C=B\cdot u\neq0$, the identities force $u$ to be a constant multiple
of $\xi$ on the side where they are known, and this relation propagates
across the surface by a unique continuation property of the equations
$\divg W=0$, $(DW+DW^{\T})B=0$, which hold for the difference $W$ of a
Killing field and $u$ (Sections~\ref{sec:F3} and~\ref{sec:F4-direction}).
On the remaining surfaces, on which $|B|$ is constant or $C=0$, we work
with the defects of the two identities. The defect of the first, corrected by a multiple of $B$,
satisfies a div--curl system whose right-hand side contains no
derivative of the defect $\xi\psi$ of the second. Fourier analysis on
each flux surface, in angle coordinates in which $B$ and $u$ have
constant coefficients, bounds the second defect by the first, and a
Carleman estimate for the div--curl operator gives unique continuation
across the surface
(Sections~\ref{sec:F4-coordinates}--\ref{sec:F4-carleman}). A
maximal-interval argument over the regular values of $\psi$ concludes
(Section~\ref{sec:F4-global}). Only smoothness is used, and the number
of isodynamic surfaces and of surfaces on which $C=0$ is not
restricted.

\parhead{Computer assistance}
Finitely many explicit algebraic facts are verified in exact arithmetic
by computer \emph{certificates}, identified as C1--C38 and described in
Appendix~\ref{app:verification}; each certificate checks
finitely many stated polynomial identities, leading coefficients,
resultants, greatest common divisors or ranks. Each such fact is stated
in the text where it is used, and every inference drawn from it is
proved in the text. All other computations are carried out in the text.

\parhead{Relation to the near-axis expansion}
Both~\cite{GB91b,GB91a} and the proof of Theorem~\ref{thm:A} work at the
magnetic axis. The near-axis expansion compares, order by order in the
distance from the axis, the number of equations with the number of free
functions. The axis equations are exact identities that hold along the
whole axis; they are closed by the exact consequences of quasisymmetry
and force balance, and they are combined with information that a
finite-order count cannot use: periodicity along the axis, reality and
semi-definiteness. Formal power series appear only as an algebraic
device at single points; no convergence is assumed. For a nondegenerate
axis, the first axis relation involves only transverse derivatives of
order at most two, in agreement with the single condition found at
second order in the near-axis count, and the further relations, which
close the system and make it overdetermined, correspond to the
overdetermination at third order (Remark~\ref{rem:D1-near-axis}). Since
the axis of an axisymmetric equilibrium is a circle, Theorem~\ref{thm:A}
singles out exactly the axis geometry of the symmetric solutions.
Theorem~\ref{thm:B} then shows that near a circle the exact equations
admit only the symmetric solution, including perturbations that vanish
to infinite order on the axis.

\parhead{New contributions}
The new ingredients of the proof are the following: the exact axis
equations, which replace the near-axis expansion by identities valid
along the whole axis; a differential-algebraic method for showing that
real periodic solutions of an overdetermined system of algebraic
ordinary differential equations along a closed curve are constant, by
lowering the transcendence degree and analysing the poles of the
complex solutions on the resulting algebraic curve; local rigidity of
quasisymmetry near a circular axis for smooth fields, including
perturbations that vanish to infinite order on the axis; and the
continuation of the symmetry identities across all regular flux
surfaces, without assumptions on isodynamic surfaces or on the zero set
of $B\cdot u$.

\subsection{Organisation of the paper}\label{sec:intro-organisation}

Section~\ref{sec:setting} fixes the setting, derives the identities
implied by quasisymmetry and force balance, describes the magnetic axis
and the coordinates adapted to it, and defines the case distinction of
Part~I (Definition~\ref{def:setting-cases}). Section~\ref{sec:roadmap}
lists the complete case distinction of the proof and the statement that
settles each case. Section~\ref{sec:algebra} collects the algebraic
tools: resultants, Puiseux expansions and derivations of algebraic
function fields. Part~I
(Sections~\ref{sec:degenerate}--\ref{sec:nondeg-curves}) proves
Theorem~\ref{thm:A}. Sections~\ref{sec:degenerate} and~\ref{sec:mixed}
treat degenerate axes, $a_0=0$: Section~\ref{sec:degenerate} the case
$\psi_{xyy}(0,0)=0$ and Section~\ref{sec:mixed} the case
$\psi_{xyy}(0,0)\neq0$. Sections~\ref{sec:nondeg-reduction}
and~\ref{sec:nondeg-curves} treat nondegenerate axes, $a_0\neq0$:
Section~\ref{sec:nondeg-reduction} derives the axis equations and shows
that the state field has transcendence degree at most one, and
Section~\ref{sec:nondeg-curves} shows that the strain modulus is
constant and that the axis is a circle. Part~II
(Sections~\ref{sec:local}--\ref{sec:proof}) proves Theorem~\ref{thm:B}
(Section~\ref{sec:local}) and Theorem~\ref{thm:C}
(Section~\ref{sec:continuation}), and Section~\ref{sec:proof} assembles
the proof of Theorem~\ref{thm:main} and of the corollaries; vacuum
fields are treated in Section~\ref{sec:proof-vacuum}.
Appendix~\ref{app:traces} treats more general magnetic axes,
Appendix~\ref{app:series} contains lemmas on double series used in
Section~\ref{sec:D4}, and Appendix~\ref{app:verification} describes the
computer-assisted part of the proof and the availability of the code.

\section{Setting and preliminaries}\label{sec:setting}

This section fixes the notation used in the rest of the paper and
collects the facts that follow directly from
Definition~\ref{def:qs-equilibrium}; its proofs use no other result of
the paper. Section~\ref{sec:setting-identities} derives the identities
implied by quasisymmetry and force balance.
Proposition~\ref{prop:axis} shows that the magnetic axis is a smooth
closed field line, the full level set of an extremum of $\psi$, along
which the curvature does not vanish, and that the orbits of $u$ near the
axis are closed with a common period; Lemma~\ref{lem:setting-circle} is
the criterion by which Part~I recognises a round circle.
Proposition~\ref{prop:coordinates} introduces coordinates adapted to the
axis, and Definition~\ref{def:setting-cases} defines the case
distinction of Part~I. Propositions~\ref{prop:axis}
and~\ref{prop:coordinates} are used in Parts~I and~II and in
Appendix~\ref{app:traces}.

\subsection{Notation}\label{sec:setting-notation}

Throughout, $(\Omega,B,p,u,\psi,\gamma)$ is a quasisymmetric equilibrium
in the sense of Definition~\ref{def:qs-equilibrium}. By a closed curve
we mean a subset of $\R^3$ homeomorphic to a circle;
Appendix~\ref{app:traces} treats more general sets. We write
\begin{equation}\label{eq:setting-notation}
  \ell=|B|,\qquad b=B/\ell,\qquad J=\curl B,\qquad
  H=p+\tfrac12\ell^2,\qquad C=B\cdot u .
\end{equation}
The function $H$ is the total pressure. The level sets of $\psi$ are
called flux surfaces; a level set without critical points of $\psi$ is a
regular flux surface. We use the Euclidean metric to identify vector
fields and $1$-forms: for a vector field $X$, $X^\flat$ is the $1$-form
$Y\mapsto X\cdot Y$.

\begin{definition}[Basic objects]\label{def:basic}
A tensor field $T$ defined on an open subset of $\Omegab$ is called
\emph{basic} if $\Lie_uT=0$.
\end{definition}

\subsection{Euclidean Killing fields}\label{sec:setting-killing}

\begin{lemma}\label{lem:setting-killing-affine}
Let $\xi$ be a Killing field on a connected open set $\mathcal O\subset\R^3$.
Then there are an antisymmetric matrix $K$ and a vector $k$ with
$\xi(x)=Kx+k$ on $\mathcal O$; in particular $\xi$ extends uniquely to a
Killing field on $\R^3$. If $\xi\neq0$ and every orbit of $\xi$ starting
in some nonempty open set is bounded, then $K\neq0$ and $\xi(x)=K(x-c)$
for a point $c\in\R^3$.
\end{lemma}

\begin{proof}
From $\partial_i\xi_j=-\partial_j\xi_i$ we get
$\partial_i\partial_j\xi_k=-\partial_i\partial_k\xi_j
=\partial_j\partial_k\xi_i=-\partial_i\partial_j\xi_k$, so all second
derivatives vanish and $\xi$ is affine on the connected set $\mathcal O$,
with antisymmetric linear part. If $K=0$, then $k\neq0$ and every orbit
is an unbounded line. If $K\neq0$, then $\R^3=\ker K\oplus\operatorname{im}K$
orthogonally; write $k=k_0+k_1$ accordingly and choose $c$ with
$Kc=-k_1$. Then $\xi(x)=K(x-c)+k_0$, and since $Kk_0=0$ the orbit
through $x_0$ is $t\mapsto c+e^{tK}(x_0-c)+tk_0$. It is bounded only if
$k_0=0$.
\end{proof}

\subsection{Identities implied by quasisymmetry}\label{sec:setting-identities}

\begin{lemma}\label{lem:setting-identities}
The following identities hold on $\Omegab$.
\begin{enumerate}[label=\textup{(\roman*)}]
\item $\nabla_BB=\nabla H$.
\item $u\ell=0$ and $\Lie_uB^\flat=0$.
\item $\divg u=0$ and $[u,B]=0$.
\item $u\psi=B\psi=0$, $\;up=Bp=0$ and $J\psi=0$.
\item $\ell^2u=CB-B\times\nabla\psi$ and
  \[
    \nabla C=u\times J=-\frac{B\cdot J}{\ell^2}\,\nabla\psi
      -\frac{C}{\ell^2}\,\nabla p .
  \]
\item $uC=BC=0$.
\end{enumerate}
\end{lemma}

\begin{proof}
(i) Since $(\curl B)\times B=\nabla_BB-\nabla(\ell^2/2)$, this is
\hyp{E1}.

(ii) The first identity is \hyp{Q1}. Since $B^\flat=\ell\,b^\flat$,
\hyp{Q1} and \hyp{Q3} give
$\Lie_uB^\flat=(u\ell)b^\flat+\ell\,\Lie_ub^\flat=0$.

(iii) Taking the curl of \hyp{Q2} and using $\divg B=0$ gives
$0=\curl(B\times u)=(\divg u)B+[u,B]$, so $[u,B]=-(\divg u)B$.
Evaluating $\Lie_uB^\flat=0$ on $B$ gives $0=u(\ell^2)-B\cdot[u,B]$.
Here $u(\ell^2)=0$ by (ii), and $-B\cdot[u,B]=(\divg u)\ell^2$; hence
$(\divg u)\ell^2=0$. Since $\ell>0$ by \hyp{E3}, $\divg u=0$, and then
$[u,B]=0$.

(iv) By \hyp{Q2}, $\nabla\psi$ is orthogonal to $B$ and $u$. On
$\Omegab\setminus\gamma$ the function $p$ is constant on the level sets
of $\psi$ by \hyp{N2}, and $u,B$ are tangent to them, so $up=Bp=0$
there; since $\gamma$ has empty interior, these identities hold on
$\Omegab$. Next, $J\cdot\nabla p=J\cdot(J\times B)=0$. Where
$\dd\psi\neq0$ we have $\dd p=\lambda\,\dd\psi$ by \hyp{N2}; at a point
where $\lambda\neq0$ we get $J\psi=\lambda^{-1}Jp=0$, and at a point
where $\lambda=0$ we have $J\times B=\nabla p=0$, so $J$ is parallel to
$B$ and again $J\psi=0$. By continuity $J\psi=0$ on $\Omegab$.

(v) From $B\times(B\times u)=CB-\ell^2u$ and \hyp{Q2} we get the
formula for $u$. Since $B^\flat(u)=C$ and $\Lie_uB^\flat=0$, Cartan's
formula gives $\dd C=-\ip_u\dd B^\flat=-\ip_u\ip_J\vol=(u\times J)^\flat$.
To obtain the last expression we substitute the formula for $u$:
$\ell^2\,u\times J=C\,B\times J-(B\times\nabla\psi)\times J$, where
$B\times J=-\nabla p$ by \hyp{E1} and
$(B\times\nabla\psi)\times J=(B\cdot J)\nabla\psi-(J\psi)B
=(B\cdot J)\nabla\psi$ by (iv).

(vi) $uC=(\Lie_uB^\flat)(u)=0$. Since $[B,u]=0$,
$BC=(\Lie_BB^\flat)(u)$, and $\Lie_BB^\flat=\ip_B\dd B^\flat+\dd(\ell^2)
=(J\times B)^\flat+\dd(\ell^2)=\dd p+\dd(\ell^2)$. Hence
$BC=up+u(\ell^2)=0$ by (ii) and (iv).
\end{proof}

On $\Omegab\setminus\gamma$ the fields $B$ and $u$ are linearly
independent, since $B\times u=\nabla\psi\neq0$, and they span the
tangent planes of the flux surfaces. By
Lemma~\ref{lem:setting-identities}(iv),(vi), $p$ and $C$ are constant on
each connected component of a regular level set; by
Proposition~\ref{prop:axis}(a) below these level sets are connected.
Hence on $\Omegab\setminus\gamma$ we may write $p=p(\psi)$ and
$C=C(\psi)$ with smooth functions of one variable; primes denote
derivatives with respect to $\psi$. (Proposition~\ref{prop:axis} is
proved without Lemma~\ref{lem:setting-current}.)

\begin{lemma}\label{lem:setting-current}
On $\Omegab\setminus\gamma$,
\begin{equation}\label{eq:setting-current}
  J=-C'(\psi)\,B-p'(\psi)\,u .
\end{equation}
\end{lemma}

\begin{proof}
By \hyp{E1} and \hyp{Q2}, $J\times B=p'\,\nabla\psi=p'\,B\times u$, so
$(J+p'u)\times B=0$ and $J+p'u=\lambda_1B$ for a function $\lambda_1$.
By Lemma~\ref{lem:setting-identities}(v), $J\times u=-\nabla C
=-C'\,B\times u$, so $(J+C'B)\times u=0$ and $J+C'B=\lambda_2u$. Since
$B$ and $u$ are independent, comparing the two expressions for $J$ gives
$\lambda_1=-C'$ and $\lambda_2=-p'$.
\end{proof}

\begin{lemma}\label{lem:setting-basic}
The vector fields $B$, $b$, $u$, $J$ and $F=b\times\nabla_bb$, the
functions $\ell$, $p$, $\psi$, $H$, $C$ and $b\cdot\curl b$, the
$1$-forms $B^\flat$, $b^\flat$ and $(\nabla_bb)^\flat$, and the volume
form $\vol$ are basic. Brackets of basic vector fields and derivatives
of basic functions along basic vector fields are basic. A basic function
is constant along every orbit of $u$.
\end{lemma}

\begin{proof}
For $B$, $u$, $\ell$, $\psi$, $p$, $B^\flat$ and $b^\flat$ this is
Lemma~\ref{lem:setting-identities} together with \hyp{Q1}--\hyp{Q3}; then
$b=B/\ell$, $H$ and $C$ are basic, and $\vol$ is basic because
$\divg u=0$. The $2$-form $\dd B^\flat=\ip_J\vol$ is basic, hence so is
$J$. Since $|b|=1$, $(\nabla_bb)^\flat=\Lie_bb^\flat$ is basic, and $F$
is basic because $\ip_F\vol=b^\flat\wedge(\nabla_bb)^\flat$. Finally
$b^\flat\wedge\dd b^\flat=(b\cdot\curl b)\vol$. The second assertion
follows from $\Lie_u[X,Y]=[\Lie_uX,Y]+[X,\Lie_uY]$ and
$\Lie_u(Xf)=(\Lie_uX)f+X(uf)$, and the third from $uf=\Lie_uf=0$.
\end{proof}

The Euclidean metric itself is not assumed to be basic. In particular
$\nabla_bb$ is not known to be basic, although $(\nabla_bb)^\flat$ is,
and the curvature of the field lines and the torsion of $\gamma$ are
not, a priori, constant along $\gamma$. Theorems~\ref{thm:A}
and~\ref{thm:B} show that the metric is basic near $\gamma$.

\subsection{The magnetic axis}\label{sec:setting-axis}

\begin{proposition}[Structure of the magnetic axis]\label{prop:axis}
Let $(\Omega,B,p,u,\psi,\gamma)$ be a quasisymmetric equilibrium and let
$\psi_\partial$ be the value of $\psi$ on $\partial\Omega$.
\begin{enumerate}[label=\textup{(\alph*)}]
\item The curve $\gamma$ is a smooth embedded closed orbit of $B$. It is
  the full level set $\{\psi=\psi_0\}$ of a global extremum
  $\psi_0\neq\psi_\partial$ of $\psi$, and $\Crit\psi=\gamma$. The level
  set $\{\psi=\psi_\partial\}$ equals $\partial\Omega$, and
  $\Omega=\interior\Omegab$. Every level set with value strictly between
  $\psi_0$ and $\psi_\partial$ is a regular flux surface diffeomorphic to
  $\partial\Omega$; in particular it is connected.
\item If a smooth function is constant on every level set of $\psi$,
  its differential vanishes on $\gamma$. In particular $\dd p=0$ and
  $\dd C=0$ on $\gamma$.
\item The functions $\ell$ and $C$ are constant on $\gamma$, with
  $\ell|_\gamma=\ell_0>0$ and $C|_\gamma=C_0\neq0$, and
  $u=(C_0/\ell_0^2)B$ on $\gamma$. Moreover $\dd\ell\neq0$ at every point
  of $\gamma$, and the curvature of $\gamma$ vanishes nowhere.
\item Let $T_0$ be the minimal period of $\gamma$ as an orbit of $u$ and
  $\phi_t$ the flow of $u$. There is a disc $\Sigma_0$ transverse to $u$
  through a point of $\gamma$ such that every point of $\Sigma_0$ is
  periodic for $u$ with minimal period $T_0$ and
  \[
    (\R/T_0\Z)\times\Sigma_0\longrightarrow\Omega,\qquad
    (s,z)\longmapsto\phi_s(z),
  \]
  is a diffeomorphism onto an open tube around $\gamma$.
\item Let $\psi_1\in\R$, and let $\mathcal O$ be a relatively open subset
  of $\Omegab$ containing the level set $\{\psi=\psi_1\}$. Then there is
  $\delta>0$ such that every point of $\Omegab$ with
  $\abs{\psi-\psi_1}<\delta$ lies in $\mathcal O$. In particular, every
  level set of $\psi$ with value close enough to $\psi_0$ lies in a given
  open neighbourhood of $\gamma$.
\end{enumerate}
No assumption on the order of vanishing of $\dd\psi$ on $\gamma$ is
needed.
\end{proposition}

\begin{proof}[Proof of Proposition~\ref{prop:axis}]
Besides Lemma~\ref{lem:setting-identities} we use only standard facts on
flows: local existence, uniqueness and smooth dependence on initial
data; existence for all times of solutions that stay in a compact set;
the flow-box theorem at a point where a vector field does not vanish;
and the inverse function theorem. If $\phi_t$ is the flow of a vector
field $V$, then $\frac{\dd}{\dd t}\phi_t^*\omega=\phi_t^*\Lie_V\omega$ for
every differential form $\omega$; hence $\phi_t$ preserves every form
$\omega$ with $\Lie_V\omega=0$, and it preserves $\vol$ if $\divg V=0$.

\emph{Step 1: the extremal level set.} The boundary $\partial\Omega$ is
nonempty, it does not meet $\gamma\subset\Omega$, and $\dd\psi\neq0$ on
it by \hyp{N1}; so $\psi$ is not constant. Hence at least one of the two
global extrema of $\psi$ on the compact set $\Omegab$ differs from
$\psi_\partial$; call it $\psi_0$, and let $E=\{\psi=\psi_0\}$. Then $E$
is a nonempty compact subset of the open set $\Omega$, so $\dd\psi=0$ on
$E$, and $E\subset\gamma$ by \hyp{N1}. Since $B\psi=0$, the orbit of $B$
through a point of $E$ stays in $E$. Let $P\in E$, and choose a
neighbourhood $V_P$ of $P$ in $\gamma$ and a homeomorphism $h_P$ from
$V_P$ onto an open interval. As $B(P)\neq0$, there is $\varepsilon>0$
such that the orbit $t\mapsto\phi^B_t(P)$ is injective for
$\abs{t}<\varepsilon$ and stays in $V_P$. Composing it with $h_P$, we
obtain a continuous injective map from $(-\varepsilon,\varepsilon)$ into
an interval. Such a map is strictly monotone and therefore open, so
$E$ contains a neighbourhood of $P$ in $\gamma$. Thus $E$ is open and
closed in the connected set $\gamma$, and $E=\gamma$. Moreover
$\Crit\psi=\gamma$: interior extrema are critical points, so
$E\subset\Crit\psi$, and $\Crit\psi\subset\gamma$ by \hyp{N1}.

\emph{Step 2: $\gamma$ is a smooth embedded closed orbit.} By Step~1,
near each of its points $\gamma$ is a single smooth segment of an orbit
of $B$. Hence every orbit of $B$ contained in $\gamma$ is open in
$\gamma$, and since $\gamma$ is connected it is a single orbit. Because
$\gamma$ is compact, this orbit $c_B(t)=\phi^B_t(P)$ is defined for all
$t\in\R$, and $c_B\colon\R\to\gamma$ is a surjective local
homeomorphism. It is not injective, because a bijective local
homeomorphism is a homeomorphism and $\R$ is not compact. The set
$\{t:c_B(t)=c_B(0)\}$ is a closed subgroup of $\R$; it is nontrivial, and
$0$ is isolated in it by local injectivity, so it equals $T_B\Z$ for
some $T_B>0$. The induced map $\R/T_B\Z\to\gamma$ is a continuous
bijection from a compact space onto a Hausdorff space, hence a
homeomorphism, and an immersion because $B\neq0$. So $\gamma$ is a
smooth embedded closed orbit of $B$.

\emph{Step 3: the other end.} Replacing $(\psi,u)$ by $(-\psi,-u)$
preserves all conditions of Definition~\ref{def:qs-equilibrium}, so we
may assume $\psi_0<\psi_\partial$; then $\psi_0=\min\psi$. If
$\max\psi\neq\psi_\partial$, Step~1 applied to the maximum would give
$\{\psi=\max\psi\}=\gamma=\{\psi=\psi_0\}$, and $\psi$ would be constant.
Hence $\max\psi=\psi_\partial$. A point of $\interior\Omegab$ at which
$\psi=\psi_\partial$ is an interior maximum, hence a critical point,
hence a point of $\gamma$, where $\psi=\psi_0$; so there is no such
point. Since $\Omega$ is open, $\interior\Omegab\setminus\Omega\subset
\Omegab\setminus\Omega=\partial\Omega$, where $\psi=\psi_\partial$.
Therefore $\Omega=\interior\Omegab$, $\partial\Omega=\partial\Omegab$ is
the boundary torus, and $\{\psi=\psi_\partial\}=\partial\Omega$.

\emph{Step 4: the intermediate level sets.} Fix
$\psi_1\in(\psi_0,\psi_\partial)$. The compact band
$\{\psi_1\le\psi\le\psi_\partial\}$ does not meet $\gamma$, so
$V=-\nabla\psi/\abs{\nabla\psi}^2$ is smooth on it, and $V\psi=-1$. On
$\partial\Omega$ the gradient $\nabla\psi$ is a nonzero normal vector,
pointing outwards because $\psi$ attains its maximum there; so $V$
points into $\Omega$. Along the flow of $V$ the function $\psi$
decreases at unit rate, so the flow starting on $\partial\Omega$ stays in
the band up to time $\psi_\partial-\psi_1$ and maps $\partial\Omega$ at
that time into $\{\psi=\psi_1\}$. The flow of $-V$ from
$\{\psi=\psi_1\}$ reaches $\{\psi=\psi_\partial\}=\partial\Omega$ at time
$\psi_\partial-\psi_1$ and inverts this map. Hence $\{\psi=\psi_1\}$ is
diffeomorphic to $\partial\Omega$; it is a regular level set because it
does not meet $\Crit\psi=\gamma$. This proves~(a).

\emph{Step 5: proof of~(b).} Let $g$ be smooth and constant on every
level set of $\psi$; in particular $g=g_0$ on $\gamma$. Suppose
$\dd g(P)\neq0$ at some $P\in\gamma$, and choose a vector $v$ with
$\dd g(P)v>0$. For small $\varepsilon>0$ the open segments
$I_\pm=\{P\pm tv:0<t<\varepsilon\}$ lie in $\Omega$ and satisfy
$\pm(g-g_0)>0$ on $I_\pm$; in particular they do not meet $\gamma$.
Hence $\psi>\psi_0$ on $I_+\cup I_-$, while $\psi\to\psi_0$ at $P$ along
both segments. Fix points $q_\pm\in I_\pm$ and a value $\psi_1$ with
$\psi_0<\psi_1<\min\{\psi(q_+),\psi(q_-)\}$; then
$\psi_1<\psi_\partial$, and by the intermediate value theorem $\psi_1$
is attained at a point $Q_+\in I_+$ and at a point $Q_-\in I_-$. But
$g(Q_+)>g_0>g(Q_-)$, although $g$ is constant on $\{\psi=\psi_1\}$. This
contradiction shows $\dd g=0$ on $\gamma$. The function $p$ is constant
on level sets by \hyp{N2}. The function $C$ is constant on the orbit
$\gamma$ because $BC=0$ (Lemma~\ref{lem:setting-identities}(vi)); on
$\Omegab\setminus\gamma$ the fields $B$ and $u$ span the tangent planes
of the level sets and $uC=BC=0$, so $C$ is constant on each regular
level set, which is connected by~(a).

\emph{Step 6: proof of~(c).} Put $W=\nabla(\ell^2)\times B$. By
Lemma~\ref{lem:setting-identities}(v), $B\times\nabla\psi=CB-\ell^2u$,
and by Lemma~\ref{lem:setting-identities}(ii), $u(\ell^2)=0$. Hence
$W\psi=\nabla(\ell^2)\cdot(B\times\nabla\psi)=C\,B(\ell^2)$, and
inserting this into the formula for $\nabla C$ in
Lemma~\ref{lem:setting-identities}(v) gives
\begin{equation}\label{eq:setting-W}
  W\psi=C\,B(\ell^2),\qquad
  WC=-\frac{(B\cdot J)\,B(\ell^2)+Wp}{\ell^2}\,C .
\end{equation}
Since $\nabla_BB=\ell\,(b\ell)\,b+\ell^2\nabla_bb$ and $\nabla_bb\perp b$,
projecting the identity $\nabla_BB=\nabla H$ of
Lemma~\ref{lem:setting-identities}(i) onto $b^\perp$ and using $\dd p=0$
on $\gamma$ (part~(b)) gives
\begin{equation}\label{eq:setting-projection}
  \ell^2\,\nabla_bb=\tfrac12\bigl(\nabla\ell^2\bigr)_\perp
  \qquad\text{on }\gamma,
\end{equation}
where $(\cdot)_\perp$ is the component orthogonal to $b$. On $\gamma$ the
field $b$ is the unit tangent, so $\nabla_bb$ is the curvature vector of
$\gamma$. It does not vanish identically: otherwise the integral curve
of $b$ that parametrises $\gamma$ by arclength would be a straight line,
which is not compact. At a point $P_*\in\gamma$ where it is nonzero,
\eqref{eq:setting-projection} shows that $\nabla\ell^2$ has a nonzero
component orthogonal to $B$; hence $W\neq0$ at $P_*$, and $W\perp B$ is
transverse to $\gamma$.

The function $C$ is constant on $\gamma$ by~(b). Suppose $C=0$ on
$\gamma$. Along the orbit of $W$ starting at $P_*$, the second identity
in \eqref{eq:setting-W} is a homogeneous linear differential equation
for $C$ with initial value $0$; hence $C=0$ along this orbit, and then
the first identity shows that $\psi=\psi_0$ along it. Thus a short orbit
of $W$ through $P_*$ lies in $\{\psi=\psi_0\}=\gamma$, which is
impossible because $W$ is transverse to $\gamma$ at $P_*$. Therefore
$C|_\gamma=C_0\neq0$. Since $\nabla\psi=0$ on $\gamma$, the formula for
$u$ in Lemma~\ref{lem:setting-identities}(v) gives $u=(C_0/\ell^2)B$ on
$\gamma$. So $u$ is a nonvanishing tangent field along $\gamma$, and
$u\ell=0$ shows that $\ell$ is constant on $\gamma$, equal to some
$\ell_0>0$. The flow $\phi_t$ of $u$ preserves $\ell^2$, so
$\dd(\ell^2)_{\phi_t(P)}\circ\dd\phi_t(P)=\dd(\ell^2)_P$; since $\gamma$ is
a single orbit of $u$ and $\dd(\ell^2)\neq0$ at $P_*$, we get
$\dd\ell\neq0$ at every point of $\gamma$. As $\ell$ is constant on
$\gamma$, $\dd(\ell^2)$ vanishes on the tangent line of $\gamma$, so
$(\nabla\ell^2)_\perp\neq0$ on $\gamma$, and by
\eqref{eq:setting-projection} the curvature of $\gamma$ vanishes nowhere.

\emph{Step 7: the first-return map.} By~(c), $\gamma$ is a closed orbit
of $u$; let $T_0$ be its minimal period. Fix $P\in\gamma$ and a small
disc $\Sigma$ through $P$, transverse to $u$, whose closure is a compact
subset of $\Omega$ with $\overline\Sigma\cap\gamma=\{P\}$; such a disc is
obtained inside a flow box of $u$ at $P$, and then shrunk using that
$\gamma$ is an embedded circle. Since $\dd(\ell^2)(P)\neq0$ and
$u(\ell^2)=0$, the restriction of $\ell^2$ to $\Sigma$ has nonzero
differential at $P$. The $2$-form $\omega=(\ip_u\vol)|_\Sigma$ is
nondegenerate. Take $X=\ell^2-\ell^2(P)$ and a second coordinate $Y_0$
on $\Sigma$, and write $\omega=w(X,Y_0)\,\dd X\wedge\dd Y_0$. The
function $Y(X,Y_0)=\int_0^{Y_0}w(X,\tau)\,\dd\tau$ satisfies
$\dd X\wedge\dd Y=w\,\dd X\wedge\dd Y_0=\omega$, and $(X,Y)$ are
coordinates near $P$ because $\partial Y/\partial Y_0=w\neq0$. We put
$P=(0,0)$.

Covering the compact orbit segment $\{\phi_t(P):0\le t\le T_0\}$ by
finitely many flow boxes, we see that for $z\in\Sigma$ near $P$ the flow
$\phi_t(z)$ is defined for $t$ in an interval slightly longer than
$[0,T_0]$ and depends smoothly on $z$. In a flow box at $P$ the equation
$\phi_t(z)\in\Sigma$ has nonzero derivative in $t$ at $(t,z)=(T_0,P)$,
so by the implicit function theorem there is a unique smooth function
$T(z)$ near $T_0$ with $\phi_{T(z)}(z)\in\Sigma$. It is the first
positive return time. Indeed, choose $\varepsilon>0$ small. For
$0<t<\varepsilon$ a return is excluded by the flow box at $P$, and for
$\abs{t-T_0}<\varepsilon$ uniqueness holds in the same flow box. For
$t\in[\varepsilon,T_0-\varepsilon]$ the arc $\phi_t(P)$ and
$\overline\Sigma$ are disjoint compact sets, so $\phi_t(z)\notin\Sigma$
for these $t$ once $z$ is close enough to $P$.

The first-return map $P_1(z)=\phi_{T(z)}(z)$ preserves $\ell^2$ and
$\psi$. Since $\divg u=0$, each $\phi_t$ preserves $\vol$ and $u$, hence
$\ip_u\vol$. The differential of the variable-time map is
\[
  \dd P_1(v)=\dd\phi_{T(z)}(v)+\dd T(v)\,u\bigl(P_1(z)\bigr),
\]
and the second term does not contribute when inserted into $\ip_u\vol$;
hence $P_1^*\omega=\omega$. As $P_1$ preserves $X$, it has the form
$(X,Y)\mapsto(X,g(X,Y))$ on an open rectangle $R$ around the origin, and
$P_1^*\omega=\dd X\wedge\dd g=(\partial_Yg)\,\dd X\wedge\dd Y$, so
$P_1^*\omega=\omega$ says $\partial_Yg=1$. Hence
\[
  P_1(X,Y)=\bigl(X,\;Y+\vartheta(X)\bigr)\qquad\text{on }R
\]
for a smooth function $\vartheta$.

Shrink $R$ so that $\overline R$ and $P_1(\overline R)$ lie in a compact
subset $D_\Sigma$ of the coordinate chart of $\Sigma$, and then choose a
closed rectangle $R_0\subset R$ with the origin in its interior. Since
$D_\Sigma\cap\gamma\subset\overline\Sigma\cap\gamma=\{P\}$ and
$P\in\interior R_0$, the function $\abs{\psi-\psi_0}$ has a positive
minimum on the compact set $D_\Sigma\setminus\interior R_0$; let
$\delta>0$ be smaller. If $z\in R$ and $\abs{\psi(z)-\psi_0}<\delta$,
then $P_1(z)\in D_\Sigma$ and
$\abs{\psi(P_1(z))-\psi_0}=\abs{\psi(z)-\psi_0}<\delta$, so
$P_1(z)\in\interior R_0\subset R$. By induction all forward iterates of
such a point are defined and lie in $R_0$. The $n$-th iterate has second
coordinate $Y+n\vartheta(X)$, so boundedness of $R_0$ forces
$\vartheta(X)=0$. Every $z$ close to the origin satisfies
$\abs{\psi(z)-\psi_0}<\delta$, so $\vartheta=0$ near $0$, and $P_1$ is the
identity near $P$.

Let $\Sigma_0\subset\Sigma$ be a connected open disc around $P$ on which
$P_1=\id$ and $C\neq0$. Since $\Lie_uB^\flat=0$, each $\phi_t$ preserves
$B^\flat$, and the formula for $\dd P_1$ together with $B^\flat(u)=C$
and $C\circ P_1=C$ gives
\begin{equation}\label{eq:setting-return}
  P_1^*\bigl(B^\flat|_\Sigma\bigr)=B^\flat|_{\Sigma}+C\,\dd T
  \qquad\text{on }\Sigma_0 .
\end{equation}
As $P_1=\id$ on $\Sigma_0$, the left-hand side equals $B^\flat|_{\Sigma_0}$,
so $C\,\dd T=0$ and $T\equiv T(P)=T_0$ on $\Sigma_0$.

\emph{Step 8: proof of~(d).} Every point of $\Sigma_0$ is periodic with
first return time $T_0$ to $\Sigma$; in particular its minimal period is
$T_0$. The map $(s,z)\mapsto\phi_s(z)$ on $(\R/T_0\Z)\times\Sigma_0$ is
injective: if $\phi_s(z)=\phi_{s'}(z')$ with $0\le s'\le s<T_0$, then
$\phi_{s-s'}(z)=z'\in\Sigma$, and $0<s-s'<T_0$ would contradict the
first return time $T_0$, so $s=s'$ and $z=z'$. Its differential is
everywhere invertible, because $\Sigma_0$ is transverse to $u$ and
$\dd\phi_s$ maps $u$ to $u$. By the inverse function theorem it is a
diffeomorphism onto its image, which is open and contains $\gamma$.

\emph{Step 9: proof of~(e).} If $\Omegab\setminus\mathcal O$ is empty
there is nothing to prove. Otherwise it is closed in the compact set
$\Omegab$, hence compact, and $\psi\neq\psi_1$ on it; so
$\abs{\psi-\psi_1}$ has a positive minimum on $\Omegab\setminus\mathcal O$,
and every $\delta$ below this minimum has the stated property. For the
last assertion take $\psi_1=\psi_0$ and recall that
$\{\psi=\psi_0\}=\gamma$ by~(a).
\end{proof}

By Proposition~\ref{prop:axis}(c), the curvature and the torsion of
$\gamma$ are defined at every point of $\gamma$. Part~I shows that they
are constant, and the following elementary lemma then identifies
$\gamma$.

\begin{lemma}[Circle criterion]\label{lem:setting-circle}
Let $\Gamma\subset\R^3$ be a closed curve of class $C^3$ whose curvature
$\kappa_\Gamma$ is a positive constant and whose torsion $\tau_\Gamma$ is
constant. Then $\tau_\Gamma=0$, the binormal $Z_\Gamma$ of $\Gamma$ is
constant, $\Gamma$ lies in a plane orthogonal to $Z_\Gamma$, and $\Gamma$
is a round circle of radius $1/\kappa_\Gamma$.
\end{lemma}

\begin{proof}
Let $s\mapsto\Gamma(s)$ be a parametrisation by arclength, periodic with
period the length $L_\Gamma$ of $\Gamma$, and let
$(T_\Gamma,N_\Gamma,Z_\Gamma)$ be the Frenet frame, so that
$T_\Gamma=\Gamma'$ and
\[
  T_\Gamma'=\kappa_\Gamma N_\Gamma,\qquad
  N_\Gamma'=-\kappa_\Gamma T_\Gamma+\tau_\Gamma Z_\Gamma,\qquad
  Z_\Gamma'=-\tau_\Gamma N_\Gamma .
\]
Since $\kappa_\Gamma$ and $\tau_\Gamma$ are constant,
$(\tau_\Gamma T_\Gamma+\kappa_\Gamma Z_\Gamma)'
=\tau_\Gamma\kappa_\Gamma N_\Gamma-\kappa_\Gamma\tau_\Gamma N_\Gamma=0$,
so $V_\Gamma=\tau_\Gamma T_\Gamma+\kappa_\Gamma Z_\Gamma$ is a constant
vector. Its inner product with $T_\Gamma$ is $\tau_\Gamma$. Integrating
over one period and using
$\int_0^{L_\Gamma}T_\Gamma\,\dd s=\Gamma(L_\Gamma)-\Gamma(0)=0$ gives
$\tau_\Gamma L_\Gamma=V_\Gamma\cdot0=0$, so $\tau_\Gamma=0$. Then
$Z_\Gamma'=0$, so $Z_\Gamma$ is constant, and
$(Z_\Gamma\cdot\Gamma)'=Z_\Gamma\cdot T_\Gamma=0$: the curve lies in a
plane orthogonal to $Z_\Gamma$. Moreover
$(\Gamma+N_\Gamma/\kappa_\Gamma)'=T_\Gamma-T_\Gamma=0$, so $\Gamma$ lies on
the circle of radius $1/\kappa_\Gamma$, in this plane, about the constant
point $\Gamma+N_\Gamma/\kappa_\Gamma$. The parametrisation runs along
this circle with unit speed, so the image of $\Gamma$ is open in the
circle; it is also compact, hence it is the whole circle.
\end{proof}

\subsection{Normalisation and adapted coordinates}\label{sec:setting-coordinates}

The substitution
\begin{equation}\label{eq:setting-normalisation}
  (B,p,u,\psi)\longmapsto
  \bigl(B/\ell_0,\;p/\ell_0^2,\;\ell_0u/C_0,\;\psi/C_0\bigr)
\end{equation}
preserves all conditions of Definition~\ref{def:qs-equilibrium} and the
level sets of $\psi$. \emph{From now on we assume this normalisation},
so that $\ell=C=1$ and $u=B=b$ on $\gamma$. We also write $e=b$ for the
unit field, in particular when it acts as a derivation; this notation is
used in the rest of this section and in
Sections~\ref{sec:degenerate}--\ref{sec:nondeg-curves}. Let $s$ be the
time of the flow of $u$; on $\gamma$ it is arclength, and it is periodic
with period the length of $\gamma$.

\begin{proposition}[Adapted coordinates]\label{prop:coordinates}
On a sufficiently thin open tube around $\gamma$ there are smooth
functions $x,y$ with
\begin{equation}\label{eq:setting-xy}
  x=H-H|_\gamma,\qquad
  \dd x\wedge\dd y=\frac{\ell^2}{C}\,\ip_u\vol,\qquad
  (x,y)|_\gamma=(0,0),
\end{equation}
such that $(s,x,y)$ are coordinates on the tube and $u=\partial_s$.
Basic functions are independent of $s$. Write
\[
  \mu=C/\ell,\qquad \theta=B^\flat/C=\dd s+\alpha_x\,\dd x+\alpha_y\,\dd y,
  \qquad P_x=\partial_x-\alpha_x\partial_s,\quad
  P_y=\partial_y-\alpha_y\partial_s ,
\]
with basic functions $\alpha_x,\alpha_y$. Then $P_x,P_y$ span
$e^\perp$, and
\begin{equation}\label{eq:setting-D}
  \frac{C}{\ell^2}\,B=\partial_s-\psi_yP_x+\psi_xP_y,\qquad
  e=\frac1\mu\Bigl(\frac{C}{\ell^2}B\Bigr),\qquad e^\flat=\mu\,\theta .
\end{equation}
Let $U=\nabla_ee$, $\kappa=|U|$, $N=U/\kappa$, $Z=e\times N$ and
$F=e\times U$, and write $\dd\theta=\Theta\,\dd x\wedge\dd y$. On a
possibly thinner tube $\kappa>0$, and
\begin{gather}
  U=\frac{\nabla x-(ex)\,e}{\ell^2},\qquad
  \dd\log\mu=-\frac{\dd x}{\ell^2}-\Theta\,\dd\psi,\qquad
  e\cdot\curl e=C\Theta,\label{eq:setting-frame1}\\
  P_y=\ell\kappa Z=\ell F,\qquad
  P_x=\frac{N}{\ell^2\kappa}+\sigma P_y,\label{eq:setting-frame2}
\end{gather}
where $\sigma$ is smooth and periodic in $s$. The coordinates may be
chosen so that, in addition:
\begin{enumerate}[label=\textup{(\roman*)}]
\item $\psi_{xy}(0,0)=0$. We write $a_0=\psi_{yy}(0,0)$ and
  $c_0=\psi_{xx}(0,0)$; then $a_0c_0=\det D^2_{x,y}\psi(0,0)\ge0$.
\item $\alpha_y\equiv0$ and $\alpha_x(0,0)=0$, and $s$ is still the
  time of the flow of $u$.
\end{enumerate}
With these choices, on $\gamma$,
\[
  [e,P_y]=a_0P_x,\qquad [e,P_x]=-e-c_0P_y,\qquad
  U^\flat([e,F])=a_0 .
\]
\end{proposition}

\begin{proof}
\emph{Step 1: the coordinates.} The normalisation
\eqref{eq:setting-normalisation} multiplies $B,p,u,\psi$ by nonzero
constants, and all conditions of Definition~\ref{def:qs-equilibrium}
are preserved: $\divg B$ is multiplied by $\ell_0^{-1}$ and both sides
of the force balance in \hyp{E1} by $\ell_0^{-2}$, both sides of
\hyp{Q2} are multiplied by $C_0^{-1}$, \hyp{Q1} and \hyp{Q3} are linear
in $u$ and $b$ is unchanged, and \hyp{E2}, \hyp{E3}, \hyp{N1}, \hyp{N2}
are unaffected. Moreover $\ell=C=1$ on $\gamma$ by
Proposition~\ref{prop:axis}(c). Let $\Sigma_0$ and the tube be as in
Proposition~\ref{prop:axis}(d), and shrink them so that $C\neq0$ on the
tube. On $\gamma$ we have $\dd p=0$, so
$\dd x=\dd H=\tfrac12\dd(\ell^2)\neq0$ there. The $2$-form
$\Lambda=(\ell^2/C)\,\ip_u\vol$ restricts to a nondegenerate area form on
$\Sigma_0$; as in Step~7 of the proof of Proposition~\ref{prop:axis},
after shrinking $\Sigma_0$ one integration gives a function $y$ on
$\Sigma_0$ with $\dd x\wedge\dd y=\Lambda|_{\Sigma_0}$ and $y(P)=0$. Extend
$y$ to the tube so that it is constant along the orbits of $u$. Both
$\dd x\wedge\dd y$ and $\Lambda$ are invariant under the flow of $u$
(because $x$, $y$, $\ell$, $C$, $u$ and $\vol$ are; see
Lemma~\ref{lem:setting-basic}) and both vanish when contracted with $u$.
Since they agree on $\Sigma_0$, they agree on the whole tube, which
proves \eqref{eq:setting-xy}. Since $u$ is transverse to $\Sigma_0$ and
$(x,y)$ are coordinates on $\Sigma_0$, the diffeomorphism of
Proposition~\ref{prop:axis}(d) turns $(s,x,y)$ into coordinates on the
tube with $u=\partial_s$. A basic function $f$ satisfies $\partial_sf=uf=0$.

\emph{Step 2: the forms $\theta$ and the fields $P_x,P_y$.} We have
$\theta(u)=B^\flat(u)/C=1$, and $\Lie_u\theta=0$ because $\Lie_uB^\flat=0$
and $uC=0$. Hence $\theta=\dd s+\alpha_x\,\dd x+\alpha_y\,\dd y$ with
coefficients independent of $s$, that is, basic. Then
$\theta(P_x)=\theta(P_y)=0$, so $P_x,P_y$ span
$\ker\theta=\ker B^\flat=e^\perp$. Put $\widehat B=(C/\ell^2)B$. Then
$\theta(\widehat B)=1$, and
$\ip_{\widehat B}(\dd x\wedge\dd y)=\ip_B\ip_u\vol=-\dd\psi$, since
$(\ip_B\ip_u\vol)(Y)=\vol(u,B,Y)=(u\times B)\cdot Y=-\nabla\psi\cdot Y$ by
\hyp{Q2}. Writing
$\widehat B=\widehat B^s\partial_s+\widehat B^xP_x+\widehat B^yP_y$ and
using $\theta(\partial_s)=1$, $\dd x(P_x)=\dd y(P_y)=1$ and
$\dd x(P_y)=\dd y(P_x)=\dd x(\partial_s)=\dd y(\partial_s)=0$, we get
$\widehat B^s=\theta(\widehat B)=1$, $\widehat B^x=\dd x(\widehat B)$,
$\widehat B^y=\dd y(\widehat B)$, and
$\widehat B^x\dd y-\widehat B^y\dd x=-\dd\psi=-\psi_x\dd x-\psi_y\dd y$
(recall $\psi_s=0$). Hence $\widehat B^x=-\psi_y$ and
$\widehat B^y=\psi_x$, which is the first formula in
\eqref{eq:setting-D}; the other two follow from
$e=B/\ell=(\ell/C)\widehat B$ and $e^\flat=B^\flat/\ell=(C/\ell)\theta$.

\emph{Step 3: the frame.} Since $\kappa>0$ on $\gamma$
(Proposition~\ref{prop:axis}(c)), $\kappa>0$ on a thinner tube. From
$\nabla_BB=\ell\,(e\ell)\,e+\ell^2U$ and $\nabla_BB=\nabla H$
(Lemma~\ref{lem:setting-identities}(i)), taking the component along $e$
gives $eH=\ell\,e\ell$, hence $\ell^2U=\nabla H-(eH)\,e$; this is the
first formula in \eqref{eq:setting-frame1}, because $\nabla x=\nabla H$.

The form $\dd\theta=\dd\alpha_x\wedge\dd x+\dd\alpha_y\wedge\dd y$ has
basic coefficients, so $\dd\theta=\Theta\,\dd x\wedge\dd y$ with
$\Theta=\partial_x\alpha_y-\partial_y\alpha_x$. For the unit field $e$
we have $\ip_e\dd e^\flat=\Lie_ee^\flat=U^\flat$. Differentiating
$e^\flat=\mu\theta$ and using $\theta(e)=1/\mu$, $\dd x(e)=-\psi_y/\mu$
and $\dd y(e)=\psi_x/\mu$, we obtain
\[
  U^\flat=\ip_e\bigl(\dd\mu\wedge\theta+\mu\,\dd\theta\bigr)
  =(e\mu)\,\theta-\dd\log\mu-\Theta\,\dd\psi .
\]
By the first formula of \eqref{eq:setting-frame1},
$U^\flat(P_x)=(P_xx)/\ell^2=1/\ell^2$ and $U^\flat(P_y)=0$. Evaluating
the last display on $P_x$ and $P_y$ therefore shows that
$\dd\log\mu+\dd x/\ell^2+\Theta\,\dd\psi$ vanishes on $P_x$ and $P_y$; it
also vanishes on $u$, because $\mu$, $x$ and $\psi$ are basic. Since
$(\partial_s,P_x,P_y)$ is a frame, this is the second formula of
\eqref{eq:setting-frame1}. For the third,
$e^\flat\wedge\dd e^\flat=\mu^2\,\theta\wedge\dd\theta
=\mu^2\Theta\,\dd s\wedge\dd x\wedge\dd y$, while
$\dd s\wedge\dd x\wedge\dd y=(\ell^2/C)\,\dd s\wedge\ip_u\vol
=(\ell^2/C)\vol$ by \eqref{eq:setting-xy}. Since
$e^\flat\wedge\dd e^\flat=(e\cdot\curl e)\vol$ and $\mu^2=C^2/\ell^2$, we
get $e\cdot\curl e=C\Theta$.

For \eqref{eq:setting-frame2}: from the first formula of
\eqref{eq:setting-frame1}, $\dd x(N)=\ell^2\kappa$ and $\dd x(Z)=0$;
moreover $N\times Z=e$, so by \eqref{eq:setting-xy}
$(\dd x\wedge\dd y)(N,Z)=(\ell^2/C)\,u\cdot e=\ell$, and therefore
$\dd y(Z)=1/(\ell\kappa)$. The fields $P_x,P_y$ lie in
$e^\perp=\operatorname{span}(N,Z)$ and satisfy $\dd x(P_x)=\dd y(P_y)=1$,
$\dd x(P_y)=0$. Hence $P_y$ is a multiple of $Z$, namely $P_y=\ell\kappa
Z=\ell F$ (note $F=\kappa Z$), and $P_x=N/(\ell^2\kappa)+\sigma P_y$ for a
smooth function $\sigma$ on the tube, periodic in $s$ but in general not
basic.

\emph{Step 4: the choices (i) and (ii).} The function $\psi(x,y)$ has an
extremum at the origin, so its Hessian there is semi-definite. If
$a_0\neq0$, replace $y$ by $y'=y+\psi_{xy}(0,0)\,x/a_0$; then
$\dd x\wedge\dd y'=\dd x\wedge\dd y$, $y'$ is basic, and
$\partial_{x}|_{y'}\partial_{y'}\psi=\psi_{xy}-(\psi_{xy}/a_0)\psi_{yy}=0$
at the origin, while $\psi_{y'y'}(0,0)=a_0$. If $a_0=0$,
semi-definiteness already forces $\psi_{xy}(0,0)=0$. In both cases
$a_0c_0=\det D^2_{x,y}\psi(0,0)\ge0$. Next, in these coordinates, shrink
the tube so that its section is a rectangle in $(x,y)$ and put
\[
  s'=s+g(x,y),\qquad g(x,y)=\alpha_x(0,0)\,x+\int_0^y\alpha_y(x,t)\,\dd t .
\]
Then $us'=1$, $s'=s$ on $\gamma$, and
$\theta=\dd s'+(\alpha_x-\partial_xg)\,\dd x+(\alpha_y-\partial_yg)\,\dd y$;
the new coefficients satisfy $\alpha_y\equiv0$ and $\alpha_x(0,0)=0$.
This change does not affect $x$, $y$ or choice~(i). The fields $P_x,P_y$
do not depend on the choice of $s$: they are the vector fields in
$\ker\theta$ with $\dd x(P_x)=\dd y(P_y)=1$ and $\dd y(P_x)=\dd x(P_y)=0$.

\emph{Step 5: brackets on $\gamma$.} Since $\alpha_x,\alpha_y$ do not
depend on $s$, $[\partial_s,P_x]=[\partial_s,P_y]=0$ and
$[P_x,P_y]=-\Theta\,\partial_s$. On $\gamma$ we have $\psi_x=\psi_y=0$,
$\mu=1$, $\widehat B=e$, and $P_x\psi_x=c_0$, $P_x\psi_y=P_y\psi_x=0$,
$P_y\psi_y=a_0$. Expanding $[\widehat B,P]$ for $P=P_x,P_y$ with
$\widehat B=\partial_s-\psi_yP_x+\psi_xP_y$, all terms containing
$\psi_x$ or $\psi_y$ undifferentiated vanish on $\gamma$, and we obtain,
on $\gamma$,
\[
  [\widehat B,P_y]=(P_y\psi_y)P_x-(P_y\psi_x)P_y=a_0P_x,\qquad
  [\widehat B,P_x]=(P_x\psi_y)P_x-(P_x\psi_x)P_y=-c_0P_y .
\]
By the second formula of \eqref{eq:setting-frame1},
$P_y\log\mu=-(P_yx)/\ell^2-\Theta P_y\psi=0$ and
$P_x\log\mu=-1/\ell^2-\Theta P_x\psi=-1$ on $\gamma$. Since
$e=\widehat B/\mu$ and
$[\widehat B/\mu,P]=\mu^{-1}[\widehat B,P]+(P\log\mu)\,\mu^{-1}\widehat B$,
we obtain $[e,P_y]=a_0P_x$ and $[e,P_x]=-e-c_0P_y$ on $\gamma$; the
vertical term $-e$ comes from $P_x\log\mu=-1$.

On $\gamma$ we have $e\ell=0$ and $\ell=1$, so
$[e,F]=[e,\ell^{-1}P_y]=a_0P_x$ there, and $U^\flat([e,F])=a_0U^\flat(P_x)
=a_0/\ell^2=a_0$.
\end{proof}

\begin{remark}[Scaling]\label{rem:setting-scaling}
For $\rho\in\R\setminus\{0\}$ the map $X\mapsto\rho X$ of $\R^3$,
together with $B'=B$, $u'=u$, $p'=p$ and $\psi'=\rho\psi$ at
corresponding points, preserves all conditions and the normalisation.
It changes $s,x,y$ into $\rho s$, $x$, $\rho^2y$, the derivations $e,F$
into $e/\rho$, $F/\rho^2$, and the constants $a_0,c_0$ into $a_0/\rho^3$,
$\rho c_0$. In particular, if $a_0\neq0$ one may assume $a_0=-1$.
\end{remark}

\begin{proof}[Proof of Remark~\ref{rem:setting-scaling}]
Write $X'=\rho X$. Derivatives with respect to $X'$ are $\rho^{-1}$ times
derivatives with respect to $X$, while $B$, $u$, $p$ keep their
components and $\psi'=\rho\psi$. Hence $\divg'B'=\rho^{-1}\divg B$,
$(\curl'B')\times B'=\rho^{-1}(\curl B)\times B$,
$\nabla'p'=\rho^{-1}\nabla p$, $\nabla'\psi'=\nabla\psi$,
$u'\cdot\nabla'|B'|=\rho^{-1}u\cdot\nabla|B|$, and the components of
$\Lie_{u'}b'^\flat$ given in \hyp{Q3} are $\rho^{-1}$ times those of
$\Lie_ub^\flat$. So \hyp{E1}, \hyp{Q1}, \hyp{Q2} and \hyp{Q3} hold for
the new objects; the cross products are formed from the same components
in both cases, also for $\rho<0$. The outward normal of $\rho\Omega$ at
$\rho X$ is $\nu(X)$ for $\rho>0$ and $-\nu(X)$ for $\rho<0$, so
\hyp{E2} is preserved; \hyp{E3} holds because $|B'|=|B|$, and \hyp{N1}
and \hyp{N2} hold because the level sets of $\psi'$ are the images of
those of $\psi$.
Moreover $\ell$, $C$ and $H$ keep their values at corresponding points,
so the normalisation is preserved and $x'=x$. As a derivation $u'$ equals
$u/\rho$, so the time of the flow of $u'$ is $s'=\rho s$; since
$\vol'=\rho^3\vol$, we get $\ip_{u'}\vol'=\rho^2\ip_u\vol$, and
\eqref{eq:setting-xy} gives $y'=\rho^2y$. As derivations, $e'=e/\rho$;
the field $U'=\nabla_{e'}e'$ has components $\rho^{-1}U$, so
$F'=e'\times U'$ has components $\rho^{-1}F$ and equals $F/\rho^2$ as a
derivation. Since $x'=x$, $y'=\rho^2y$ and $\psi'=\rho\psi$, at the origin
$\psi'_{y'y'}=\psi_{yy}/\rho^3$, $\psi'_{x'x'}=\rho\psi_{xx}$ and
$\psi'_{x'y'}=\psi_{xy}/\rho=0$; thus $a_0'=a_0/\rho^3$, $c_0'=\rho c_0$,
and choice~(i) of Proposition~\ref{prop:coordinates} persists. Choice~(ii)
persists as well, because $\theta'=\rho\theta
=\dd s'+\rho\alpha_x\,\dd x'+\rho^{-1}\alpha_y\,\dd y'$. If $a_0\neq0$, the
real choice $\rho=(-a_0)^{1/3}$ gives $a_0'=-1$.

Proper Euclidean motions ($X'=QX+q$, $B'=QB$, $u'=Qu$, $\psi'=\psi$,
$Q\in SO(3)$) and the sign change $(B,u)\mapsto(-B,-u)$ also preserve
all conditions and the normalisation. Under the sign change
$e\mapsto-e$, $U\mapsto U$ and $F\mapsto-F$; moreover $\psi$ and $x$ are
unchanged and $s,y$ change sign, so $a_0$ and $c_0$ are unchanged. The
effect of the scaling and of the sign change on the frame used for
nondegenerate axes is recorded in Remark~\ref{rem:D1-scaling}.
\end{proof}

The constants $a_0$ and $c_0$ of Proposition~\ref{prop:coordinates}(i)
organise the case analysis of Part~I.

\begin{definition}[Transverse Hessian; degenerate and nondegenerate axes]\label{def:setting-cases}
Let the coordinates be chosen as in Proposition~\ref{prop:coordinates}.
The \emph{transverse Hessian} of $\psi$ on $\gamma$ is the matrix
\[
  D^2_{x,y}\psi(0,0)=\begin{pmatrix}c_0&0\\0&a_0\end{pmatrix}.
\]
The magnetic axis is \emph{degenerate} if $a_0=0$ and
\emph{nondegenerate} if $a_0\neq0$. According to the rank $0$, $1$ or
$2$ of the transverse Hessian we speak of the \emph{zero-Hessian case},
the \emph{rank-one case} and the \emph{full-rank case}. Thus a
degenerate axis falls under the zero-Hessian case ($c_0=0$) or the
rank-one case ($c_0\neq0$), and a nondegenerate axis under the rank-one
case ($c_0=0$) or the full-rank case ($c_0\neq0$, and then
$a_0c_0>0$).
\end{definition}

Since $\psi$ is basic, it is a function of $(x,y)$ alone, so the
transverse Hessian is the same at every point of $\gamma$. It is
semi-definite because $\psi$ attains its global extremum $\psi_0$ on
$\gamma$ (Proposition~\ref{prop:axis}(a)); in particular
$a_0c_0\ge0$. The number $a_0$ has a geometric meaning. At a point of
$\gamma$ we have $\dd\psi=0$, so the second derivative
$\psi_{yy}=P_y(P_y\psi)$ equals $\nabla^2\psi(P_y,P_y)$, where
$\nabla^2\psi$ is the Euclidean Hessian. Since $P_y=\ell\kappa Z$ by
\eqref{eq:setting-frame2} and $\ell=1$ on $\gamma$, this gives
\[
  a_0=\kappa^2\,\nabla^2\psi(Z,Z)\qquad\text{on }\gamma .
\]
Thus $a_0$ is a positive multiple of the second derivative of $\psi$ in
the direction of the binormal of $\gamma$, and the axis is degenerate
exactly when this second derivative vanishes. A nondegenerate axis may
fall under the rank-one case.

\begin{remark}\label{rem:setting-split}
Degenerate axes are treated in Sections~\ref{sec:degenerate}
and~\ref{sec:mixed}, nondegenerate axes in
Sections~\ref{sec:nondeg-reduction} and~\ref{sec:nondeg-curves}. For a
degenerate axis the third derivative $\psi_{xyy}(0,0)$ decides between
the first two of these sections. If $\psi_{xyy}(0,0)=0$, the axis is
treated in Section~\ref{sec:degenerate}: the zero-Hessian case in
Sections~\ref{sec:B2}--\ref{sec:B4} and the rank-one case in
Sections~\ref{sec:B5}--\ref{sec:B7}; Sections~\ref{sec:B5}
and~\ref{sec:B6} use Sections~\ref{sec:B3} and~\ref{sec:B4} again. If
$\psi_{xyy}(0,0)\neq0$, then
$c_0\neq0$, since in the zero-Hessian case all derivatives of $\psi$ of
order at most three vanish on $\gamma$ (Lemma~\ref{lem:B1-jets}(b)); so
the transverse Hessian has rank one, and the axis is treated in
Section~\ref{sec:mixed}. For a nondegenerate axis the rank-one and the
full-rank case are treated together, except that Section~\ref{sec:E5}
concerns only the rank-one case and
Sections~\ref{sec:E6}--\ref{sec:E10} only the full-rank case. The
complete case distinction is listed in Section~\ref{sec:roadmap}.
\end{remark}

\section{Proof roadmap}\label{sec:roadmap}

This section lists the complete case distinction of the proof and, for
each case, the statement that settles it. Its
purpose is to let the reader check that the cases are exhaustive and to
locate the argument for each of them.

\subsection{Overall structure}\label{sec:roadmap-structure}

The proof of Theorem~\ref{thm:main} is the chain
\[
\begin{aligned}
  &\text{Proposition~\ref{prop:axis} (structure of the axis)}
  \;\Longrightarrow\;
  \text{Theorem~\ref{thm:A} (the axis is a circle)}\\
  &\qquad\Longrightarrow\;
  \text{Theorem~\ref{thm:B} (local rigidity)}
  \;\Longrightarrow\;
  \text{Theorem~\ref{thm:C} (continuation)}
  \;\Longrightarrow\;
  \text{Theorem~\ref{thm:main}}.
\end{aligned}
\]
Here Proposition~\ref{prop:axis} is used in the proof of
Theorem~\ref{thm:A}; Theorem~\ref{thm:A} supplies the hypothesis of
Theorem~\ref{thm:B}, Theorem~\ref{thm:B} supplies the hypothesis of
Theorem~\ref{thm:C}, and Theorem~\ref{thm:C} gives the conclusion of
Theorem~\ref{thm:main} (Section~\ref{sec:proof}). Theorems~\ref{thm:B}
and~\ref{thm:C} are proved independently of Part~I and of each other.

Theorem~\ref{thm:A} contains the main case distinction. After the
normalisation of Section~\ref{sec:setting-coordinates}, the first split
is according to the constant $a_0=\psi_{yy}(0,0)$ of
Proposition~\ref{prop:coordinates}, a positive multiple of the second
derivative of $\psi$ on $\gamma$ in the direction of the binormal of
$\gamma$: the axis is degenerate if $a_0=0$ and nondegenerate if
$a_0\neq0$ (Definition~\ref{def:setting-cases}). The proof of
Theorem~\ref{thm:C} distinguishes three types of regular flux surfaces:
those on which $|B|$ is constant, those on which $|B|$ is not constant
and $C\neq0$, and those on which $|B|$ is not constant and $C=0$
(Sections~\ref{sec:F4-isodynamic}--\ref{sec:F4-Czero}). These types are
complementary because $C$ is constant on every regular flux surface:
$uC=BC=0$ (Lemma~\ref{lem:setting-identities}(vi)), the fields $B$ and
$u$ span the tangent planes of the surface, and the surface is connected
(Proposition~\ref{prop:axis}(a)).

Table~\ref{tab:roadmap} lists the preliminaries and the degenerate case,
Table~\ref{tab:roadmap2} the nondegenerate case and Part~II. In each row,
``Result'' is the statement that settles the node and ``Sect.'' the
section that contains its proof. The letters $a$, $f$, $g$, $r$, $t$, $y$
and $Y$ have different meanings in the two parts of Part~I. In
Sections~\ref{sec:degenerate} and~\ref{sec:mixed},
$a=\psi_{xx}(0,0)=c_0$, $f=\psi_{xyy}(0,0)$, $g=\psi_{yyyy}(0,0)$,
$r=\kappa^2$ and $t=2\tau-b\cdot\curl b$, where $\kappa$ and $\tau$ are
the curvature and the torsion of the field lines
(Notation~\ref{not:degenerate}); moreover $Y=rt$
(Lemma~\ref{lem:B2-reduction} and~\eqref{eq:C1-variables}), and $y$ is
the adapted coordinate of Proposition~\ref{prop:coordinates}. In
Sections~\ref{sec:nondeg-reduction} and~\ref{sec:nondeg-curves}, $a$
denotes the function $U^\flat([e,F])$, with $a=a_0$ on $\gamma$;
further $f=\kappa^2$, $r=a/\kappa^2$, $t=F\log\kappa$ and $Y=Fy$, where
$y$ is the scalar defined in~\eqref{eq:D1-scalars}; the letter $g$ has
no fixed meaning there (Section~\ref{sec:D1}).

\begin{table}[!tbp]
\centering
\small
\renewcommand{\arraystretch}{1.12}
\setlength{\tabcolsep}{4pt}
\begin{tabular}{@{}>{\raggedright}p{1.15cm}>{\raggedright}p{7.75cm}
                >{\raggedright}p{1.9cm}>{\raggedright}p{2.3cm}l@{}}
\toprule
Node & Case and statement & Conclusion & Result & Sect.\\
\midrule
\multicolumn{5}{@{}l}{\emph{Preliminaries}}\\
P.1 & Axis is a smooth closed field line and the level set of an
      extremum of $\psi$; $|B|$ and $B\cdot u$ constant on $\gamma$;
      $\kappa>0$; common period of $u$; adapted coordinates; circle
      criterion; case distinction
    & tools & Prop.~\ref{prop:axis}, \ref{prop:coordinates};
      Lemma~\ref{lem:setting-circle}; Def.~\ref{def:setting-cases}
    & \ref{sec:setting-axis}, \ref{sec:setting-coordinates}\\
P.2 & Axes that are continuous images of a circle containing no closed
      disc (for instance, rectifiable ones)
    & Thm.~\ref{thm:main} for them & Thm.~\ref{thm:A1-traces}
    & \ref{sec:A1-nodisc}\\
    & Axes that are arbitrary continuous images of a circle
    & structural results
    & Prop.~\ref{prop:G1-structure}, \ref{prop:G1-vanishing},
      \ref{prop:G1-period} & \ref{app:traces}\\
P.3 & Resultants, Puiseux expansions, derivations, choice of complex
      points & tools & --- & \ref{sec:algebra}\\
P.4 & Rearrangement of double series (used in Section~\ref{sec:D4})
    & tools & --- & \ref{app:series}\\
\midrule
\multicolumn{5}{@{}l}{\emph{Part I: the magnetic axis is a circle (Theorem~\ref{thm:A})}}\\
I.1 & $a_0=0$ (degenerate axis): compatibility equations along
      $\gamma$ for the jets of $\psi$ of order $3$ and $4$
    & axis equations & Prop.~\ref{prop:B1-compatibility}
    & \ref{sec:B1}\\
I.1.1 & \setlength{\leftskip}{1em}$\psi_{xyy}(0,0)=0$: & circle & Thm.~\ref{thm:degenerate}
    & \ref{sec:degenerate}\\
I.1.1.a & \setlength{\leftskip}{2em}$c_0=0$ (zero Hessian): $\mathcal K$
      constant, by an average over one period if $\psi_{yyyy}=0$,
      otherwise because $Y=rt$ is algebraic over $\C(r)$
    & circle & Prop.~\ref{prop:B2-zero-hessian};
      Lemmas~\ref{lem:B2-quartic}, \ref{lem:B3-algebraic},
      \ref{lem:B4-constant}
    & \ref{sec:B2}--\ref{sec:B4}\\
I.1.1.b & \setlength{\leftskip}{2em}$c_0\neq0$, $\psi_{yyyy}\neq0$ & circle
    & Prop.~\ref{prop:B5-rank-one} & \ref{sec:B5}\\
I.1.1.c & \setlength{\leftskip}{2em}$c_0\neq0$, $\psi_{yyyy}=0$, $\psi_{xyyy}\neq0$
    & circle & Prop.~\ref{prop:B6-mixed} & \ref{sec:B6}\\
I.1.1.d & \setlength{\leftskip}{2em}$c_0\neq0$, $\psi_{yyyy}=\psi_{xyyy}=0$
    & circle & Prop.~\ref{prop:B7-elastic} & \ref{sec:B7}\\
I.1.2 & \setlength{\leftskip}{1em}$\psi_{xyy}(0,0)\neq0$, hence
      $c_0\,\psi_{yyyy}\ge3\psi_{xyy}^2>0$: & circle
    & Thm.~\ref{thm:mixed-circle} & \ref{sec:mixed}\\
I.1.2.a & \setlength{\leftskip}{2em}$\kappa$ constant & circle & Lemma~\ref{lem:C1-constant}
    & \ref{sec:C1}\\
I.1.2.b & \setlength{\leftskip}{2em}$\kappa$ not constant: $\trdeg\mathcal F\le2$
    & reduction & Prop.~\ref{prop:C2-trdeg} & \ref{sec:C2}\\
 & \setlength{\leftskip}{3em}$\trdeg\mathcal F\le1$ & impossible
    & Prop.~\ref{prop:C3-curve} & \ref{sec:C3}\\
 & \setlength{\leftskip}{3em}$\trdeg\mathcal F=2$: growth exponents at $E=\infty$
      satisfy $\lambda<\max(1,\beta)$
    & reduction & Prop.~\ref{prop:C4-growth} & \ref{sec:C4}\\
 & \setlength{\leftskip}{4em}$\beta<1$ & impossible & Prop.~\ref{prop:C5-low}
    & \ref{sec:C5}\\
 & \setlength{\leftskip}{4em}$\beta=1$ & impossible & Prop.~\ref{prop:C6-sqrt}
    & \ref{sec:C6}\\
 & \setlength{\leftskip}{4em}$\beta>1$: $(\mathsf A_0,\mathsf B_0)$ is one of
      $(0,0)$, $(-1,\frac12)$, $(-2,0)$; the case $(0,0)$
    & impossible & Lemma~\ref{lem:C7-initial};
      Prop.~\ref{prop:C7-zero} & \ref{sec:C7}\\
 & \setlength{\leftskip}{5em}$(\mathsf A_0,\mathsf B_0)=(-1,\frac12)$
    & impossible & Prop.~\ref{prop:C8-intermediate} & \ref{sec:C8}\\
 & \setlength{\leftskip}{5em}$(\mathsf A_0,\mathsf B_0)=(-2,0)$
    & impossible & Prop.~\ref{prop:C9-minus-two} & \ref{sec:C9}\\
\bottomrule
\end{tabular}
\caption{The case distinction of the proof, part~1: preliminaries and
degenerate axes, $a_0=0$. The symbols are explained in
Section~\ref{sec:roadmap-structure}.}
\label{tab:roadmap}
\end{table}

\begin{table}[!tbp]
\centering
\small
\renewcommand{\arraystretch}{1.12}
\setlength{\tabcolsep}{4pt}
\begin{tabular}{@{}>{\raggedright}p{1.15cm}>{\raggedright}p{7.75cm}
                >{\raggedright}p{1.9cm}>{\raggedright}p{2.3cm}l@{}}
\toprule
Node & Case and statement & Conclusion & Result & Sect.\\
\midrule
\multicolumn{5}{@{}l}{\emph{Part I (continued): nondegenerate axes}}\\
I.2 & $a_0\neq0$ (nondegenerate axis): frame $(e,F,K)$ of basic vector
      fields; axis equations $\mathcal P=\mathcal H=e\mathcal P=0$ on
      $\gamma$ and $\mathcal C_2=0$ on arcs where $S\neq0$, for
      $r,m,j,y$; strain modulus $S=j^2+y^2$
    & axis equations & Prop.~\ref{prop:D1-axis-equations}
    & \ref{sec:D1}\\
I.2.1 & \setlength{\leftskip}{1em}On each open arc of $\gamma$ on which $S\neq0$ (axis
      states analytic; state field $\mathbb L$): & & & \\
 & \setlength{\leftskip}{2em}$\mathbb L$ algebraic over $\C(r,m,j,y)$; with $r,n,m$
      bounded, $j,y$ can tend to infinity only with $j/y\to\pm\iu$;
      hence $j$ algebraic over $\C(r,m,y)$
    & $\trdeg\mathbb L\le3$ & Prop.~\ref{prop:D2-main},
      \ref{prop:D3-charts} & \ref{sec:D2}, \ref{sec:D3}\\
 & \setlength{\leftskip}{2em}complex cancelling poles excluded; $\mathbb L$ algebraic over
      $\C(r,m)$ & $\trdeg\mathbb L\le2$ & Thm.~\ref{thm:D4-main}
    & \ref{sec:D4}\\
 & \setlength{\leftskip}{2em}assume $r,m$ algebraically independent
      (Hyp.~\ref{hyp:D5-independent}); pole orders $\pi_j,\pi_y$ at
      $r=0$: $\pi_j>0$ or $\pi_y>\frac12$ forces $j^2\sim-\kappa^2/4$,
      $y$ bounded (resonance); $\pi_j\le0$, $\pi_y<\frac12$;
      $\pi_j\le0$, $\pi_y=\frac12$; all excluded, so $r,m$ dependent
    & $\trdeg\mathbb L\le1$ & Cor.~\ref{cor:D5-summary};
      Prop.~\ref{prop:D6-resonance}, \ref{prop:D7-low},
      \ref{prop:D8-half}; Thm.~\ref{thm:D8-trdeg}
    & \ref{sec:D5}--\ref{sec:D-conclusion}\\
 & \setlength{\leftskip}{2em}$\trdeg\mathbb L=1$ (if $\trdeg\mathbb L=0$, the axis states
      are constant): bounded $\kappa$ at zeros of the derivation and at
      finite-time points, with $\kappa\to0$ or $0<\kappa<\infty$;
      moving poles of $\kappa^2$
    & local normal forms & Prop.~\ref{prop:E1-bounded},
      \ref{prop:E2-zero}, \ref{prop:E3-nonzero},
      \ref{prop:E4-moving-pole} & \ref{sec:E1}--\ref{sec:E4}\\
 & \setlength{\leftskip}{2em}stationary poles of $\kappa^2$ in the rank-one case, $c=0$:
      no moving poles, $S$ constant
    & $S$ constant & Prop.~\ref{prop:E5-constant} & \ref{sec:E5}\\
 & \setlength{\leftskip}{2em}stationary poles of $\kappa^2$ in the full-rank case,
      $ac<0$: classification; two possible limits of $j$; $j_*=0$;
      $j_*=m_*/3$ excluded; $y$ bounded
    & normal forms & Prop.~\ref{prop:E6-coexist};
      Lemma~\ref{lem:E7-two-cases}; Prop.~\ref{prop:E8-constants},
      \ref{prop:E9-third}, \ref{prop:E10-bounded}
    & \ref{sec:E6}--\ref{sec:E10}\\
 & \setlength{\leftskip}{2em}no configuration in which all poles of $\kappa^2$ are moving
      poles; $S$ constant on the arc; hence $S$ is a positive constant
      on $\gamma$ or $S\equiv0$
    & dichotomy & Prop.~\ref{prop:E11-no-moving},
      \ref{prop:E11-constant}; Lemma~\ref{lem:E11-gluing}
    & \ref{sec:E11}\\
I.2.2 & \setlength{\leftskip}{1em}$S$ a positive constant on $\gamma$ & circle
    & Thm.~\ref{thm:E12-circle} & \ref{sec:E12}\\
I.2.3 & \setlength{\leftskip}{1em}$S\equiv0$ on $\gamma$: $\kappa$ constant & circle
    & Thm.~\ref{thm:E13-circle} & \ref{sec:E13}\\
 & All nondegenerate axes & circle & Thm.~\ref{thm:nondeg-circle}
    & \ref{sec:E13}\\
\midrule
\multicolumn{5}{@{}l}{\emph{Part II: from a circular axis to global symmetry}}\\
II.1 & Circular axis: $u$ is a rotation field near $\gamma$; vanishing
      to infinite order, then weighted estimates
    & Thm.~\ref{thm:B} & Thm.~\ref{thm:F1-local} & \ref{sec:local}\\
II.2 & Continuation of $[\xi,B]=0$ and $\xi\psi=0$ across the regular
      flux surfaces: surfaces on which $|B|$ is constant, or $|B|$ is
      not constant and $C\neq0$, or $|B|$ is not constant and $C=0$;
      transversal continuation; Carleman estimate
    & Thm.~\ref{thm:C} & Thm.~\ref{thm:F4-continuation}
    & \ref{sec:continuation}\\
II.3 & Assembly; the rotation group & Thm.~\ref{thm:main}
    & --- & \ref{sec:proof}\\
\bottomrule
\end{tabular}
\caption{The case distinction of the proof, part~2: nondegenerate axes,
$a_0\neq0$, and Part~II. The symbols are explained in
Section~\ref{sec:roadmap-structure}.}
\label{tab:roadmap2}
\end{table}

The tables use the notation of Section~\ref{sec:setting} and the
following symbols. In Table~\ref{tab:roadmap}, the constants $a_0,c_0$
are those of Proposition~\ref{prop:coordinates}, and $\psi_{xyy}$,
$\psi_{yyyy}$, $\psi_{xyyy}$ are evaluated at $(0,0)$ in the adapted
coordinates. With Notation~\ref{not:degenerate}: $r=\kappa^2$;
$j=\langle\nabla_Zb,Z\rangle$, where $Z$ is the binormal of the field
lines; $t=2\tau-b\cdot\curl b$, where $\tau$ is their torsion; $Y=rt$;
$E=r+4j^2+t^2$; and $\mathcal K=4(tj'-jt')+(r-2E)t$, the prime denoting
$\dd/\dd s$. In node~I.1.2.b, $\mathcal F$ is the differential field
generated by the formal Taylor series, at a point at which
$\kappa'\neq0$, of the functions~\eqref{eq:C1-variables} on $\gamma$
(Section~\ref{sec:C1}); $\beta$ and $\lambda$ are the growth exponents
of Proposition~\ref{prop:C4-growth}; and $(\mathsf A_0,\mathsf B_0)$ are
the initial values of the normalised coefficients, defined before
Lemma~\ref{lem:C2-initial}.

Table~\ref{tab:roadmap2} uses the notation of Section~\ref{sec:D1}:
$e=b$, $U=\nabla_bb$, $F=b\times U$, $a=U^\flat([e,F])$ and
$K=[e,F]/a$; the structure function $c$ is defined by
$[e,K]=-e+cF-(\divg e)K$. On $\gamma$ we have $a=a_0$ and $c=-c_0$, so
the rank-one case is $c=0$ and the full-rank case is $ac<0$ on $\gamma$
(Definition~\ref{def:setting-cases}). The axis states are the
restrictions to $\gamma$ of the nine functions $r,n,m,j,y,L,t,X,Y$ of
Section~\ref{sec:D1}. Here $r=a/\kappa^2$, $n=1/r$, and $m$ is defined
by $U=\kappa^2K+(m/r)F$; up to sign, $j$ and $y$ are the entries of the
trace-free symmetric part of the endomorphism $V\mapsto\nabla_Vb$ of the
plane normal to $\gamma$, and the strain modulus $S=j^2+y^2$ is one half
of its squared norm. The axis
polynomials $\mathcal P,\mathcal H,\mathcal C_2$ are defined in
Proposition~\ref{prop:D1-axis-equations}. The state field $\mathbb L$
of an arc is the differential field generated by the axis states on the
arc (Definition~\ref{def:D1-state-field}). A complex cancelling pole is
an embedding of $\mathbb L$ into Puiseux series in $1/y$, with
coefficients in an algebraic closure of $\C(r,m)$, in which $j/y$ tends
to $\iu$ or $-\iu$ (Section~\ref{sec:D2}). In the third line of
node~I.2.1, $\pi_j$ and $\pi_y$ are the pole orders of $j$ and $y$ in
Puiseux series in $r$ at $r=0$ (that is, $\kappa\to\infty$), with
coefficients in an algebraic closure of $\C(m)$
(Section~\ref{sec:D5}); $j^2\sim-\kappa^2/4$ means that $j^2$ and
$-\kappa^2/4$ have the same leading term. The three cases listed there
cover all pairs $(\pi_j,\pi_y)$. In the first of them the expansion has
resonances, that is, orders at which the linearised equations for its
coefficients do not determine the next coefficient
(Section~\ref{sec:D6}). If $\trdeg\mathbb L=1$, a point of $\mathbb L$
is a common branch of its elements, that is, for a nonconstant
$g\in\mathbb L$, a value $g_0\in\C\cup\{\infty\}$ together with an
embedding of $\mathbb L$ into a field of Puiseux series in $g-g_0$ (in
$1/g$ if $g_0=\infty$) that is the identity on $\C(g)$
(Definition~\ref{def:A2-branch}). In a local parameter $\zeta$ at the
point write $e=\omega(\zeta)\,\dd/\dd\zeta$, where $e=\dd/\dd s$ is the
derivation of $\mathbb L$. The point is a zero of the derivation if
$\omega$ tends to zero there. Otherwise it is a finite-time point; there
a local time is defined, that is, a Puiseux series $s$ in $\zeta$ that
vanishes at the point and satisfies $es=1$, and every element of
$\mathbb L$ is a Puiseux series in $s$
(Definition~\ref{def:E1-points}). A pole of $\kappa^2$ is a moving pole
at a finite-time point and a stationary pole at a zero of the
derivation; $j_*$ and $m_*$ are the values of $j$ and $m$ at a
stationary pole.

\subsection{Exhaustiveness}

In Table~\ref{tab:roadmap}, the rows indented one level below a node of
Part~I are complementary cases; below ``$\beta>1$'', the case $(0,0)$
is settled in the parent row. In Table~\ref{tab:roadmap2}, row~I.2.1
and the lines below it are consecutive steps of the analysis on the arcs where
$S\neq0$, each using the conclusions of the preceding ones. The
complementary splits there are the three cases of pole orders in the
third line, the two lines on stationary poles ($c=0$ and $ac<0$), and
the dichotomy I.2.2/I.2.3 (item~(2) below); the row ``All nondegenerate
axes'' combines nodes I.2.2 and~I.2.3. The rows on preliminaries and on
Part~II are not case splits. The constants $a_0$, $c_0$,
$\psi_{xyy}(0,0)$, $\psi_{yyyy}(0,0)$ and $\psi_{xyyy}(0,0)$ are numbers,
the same at every point of $\gamma$, since $\psi$ is basic; so each of
the splits I.1/I.2, I.1.1/I.1.2 and I.1.1.a--d holds on the whole axis.
The transcendence degrees, growth exponents, initial values and pole
orders of the other splits refer to a chosen point, expansion or branch,
and every possibility leads to a contradiction or to the stated
conclusion. The two points where completeness is not purely a matter of
logic are the following.

\begin{enumerate}[label=(\arabic*)]
\item In node~I.1, the transverse Hessian of $\psi$ is semi-definite
  because $\psi$ has an extremum on $\gamma$, so $\psi_{xy}(0,0)=0$ when
  $a_0=0$ (Proposition~\ref{prop:coordinates}(i)). The extremum property
  also implies that all derivatives of $\psi$ of order at most three
  vanish on $\gamma$ when $c_0=a_0=0$, because the first nonzero
  homogeneous term of the Taylor expansion of $\psi$ at an extremum
  cannot have odd degree (Lemma~\ref{lem:B1-jets}(b)). In particular
  $\psi_{xyy}(0,0)=0$ in the zero-Hessian case, which is therefore
  contained in node~I.1.1, and node~I.1.2 belongs to the rank-one case.
  If $c_0\neq0$, restricting $\psi$ to the curve
  $x=-\psi_{xyy}(0,0)\,y^2/(2c_0)$ and using the extremum again gives
  $c_0\psi_{yyyy}(0,0)\ge3\psi_{xyy}(0,0)^2$ (Lemma~\ref{lem:B1-jets}(c));
  hence $\psi_{yyyy}(0,0)\neq0$ in node~I.1.2. In node~I.1.1 with
  $c_0\neq0$, a shear of the coordinates does not change
  $\psi_{yyyy}(0,0)$, and does not change
  $\psi_{xyyy}(0,0)$ when $\psi_{yyyy}(0,0)=0$
  (Lemma~\ref{lem:B1-normalise}(b)); so the split into the nodes
  I.1.1.b--d does not depend on the normalisations made in
  Section~\ref{sec:B1}. In node~I.2, the semi-definiteness gives
  $-ac=a_0c_0\ge0$ on $\gamma$, so either $c=0$ or $ac<0$ on $\gamma$.
\item In node~I.2, the analysis on arcs where $S\neq0$ shows that $S$ is
  constant on every connected component of the open set
  $\{S\neq0\}\subset\gamma$. The function $S$ is continuous on the
  closed curve $\gamma$. If a component were not all of $\gamma$, it
  would be an open arc with an endpoint at which $S=0$, and the nonzero
  constant value of $S$ on the arc could not tend to $0$ at that
  endpoint. Hence $\{S\neq0\}$ is empty or all of $\gamma$, that is,
  $S\equiv0$ or $S$ is a positive constant on $\gamma$
  (Lemma~\ref{lem:E11-gluing}); these are nodes~I.2.2 and~I.2.3.
\end{enumerate}

In every branch of Part~I the conclusion ``circle'' is reached by
showing that $\gamma$ has constant curvature and constant torsion; a
closed curve with these properties and nonzero curvature is a round
circle by Lemma~\ref{lem:setting-circle}.

\subsection{Inputs and outputs}

Each of Sections~\ref{sec:algebra}--\ref{sec:proof} begins with a
paragraph stating what it proves, which earlier results it uses and
where its results are used. Section~\ref{sec:algebra} is used throughout
Part~I, and Appendix~\ref{app:series} only in Section~\ref{sec:D4}.
Sections~\ref{sec:degenerate} and~\ref{sec:mixed} depend on
Section~\ref{sec:setting} and on the compatibility equations of
Section~\ref{sec:B1}; the algebraic reductions of Sections~\ref{sec:B3}
and~\ref{sec:B4} are used again in Sections~\ref{sec:B5}
and~\ref{sec:B6}. Sections~\ref{sec:nondeg-reduction}
and~\ref{sec:nondeg-curves} depend on Section~\ref{sec:setting} and on
the frame equations of Section~\ref{sec:D1}, and not on
Sections~\ref{sec:degenerate} and~\ref{sec:mixed}.
Section~\ref{sec:local} uses only Section~\ref{sec:setting} and the
hypothesis that $\gamma$ is a circle, and Section~\ref{sec:continuation}
uses only Section~\ref{sec:setting}; neither depends on Part~I.
Appendix~\ref{app:traces} uses only Section~\ref{sec:setting}, except
that Theorem~\ref{thm:A1-traces} concludes by applying
Theorem~\ref{thm:main}.
Section~\ref{sec:proof} combines Theorems~\ref{thm:A}, \ref{thm:B}
and~\ref{thm:C}.

\section{Differential-algebraic tools}\label{sec:algebra}

This section collects the algebraic and analytic facts on which the
arguments of Part~I rest. Section~\ref{sec:A2-resultants} contains the
criteria (resultants, greatest common divisors, ranks) through which the
exact computations of Appendix~\ref{app:verification} enter the proofs.
Section~\ref{sec:A2-analytic} shows that solutions of rational
differential equations along an arc are real-analytic, and records how
vanishing conditions behave under restriction to the magnetic axis and
under limits. Section~\ref{sec:A2-points} shows how to choose complex
points at which prescribed algebraic relations hold while a prescribed
transcendental element becomes large. Sections~\ref{sec:A2-puiseux}
and~\ref{sec:A2-derivations} treat expansions of algebraic functions in
Puiseux series, changes of the expansion variable, and the action of
derivations on such expansions. Section~\ref{sec:A2-constancy} proves
that these expansions converge in one variable, gives a criterion for an
element of a function field of one variable to be constant, and explains
how conclusions obtained at single points are combined along an arc.
Only standard algebra and analysis are used. The results are used in
Sections~\ref{sec:degenerate}--\ref{sec:nondeg-curves} and in
Appendix~\ref{app:series}.

\parhead{Conventions}
Apart from the prime fields $\mathbb F_p$ that arise from reduction
modulo a prime $p$, as in Lemma~\ref{lem:A2-rank}, all fields contain
$\Q$ and hence have characteristic zero. Derivations of
fields containing $\C$ are $\C$-linear; in particular they vanish on
$\C$. A formal expansion for which no convergence is stated is used only
through its coefficients: an identity between formal expansions means
equality of all coefficients. No real-analyticity of the magnetic field
is assumed. Analyticity of the relevant functions along the axis is
proved where it is needed (Lemma~\ref{lem:A2-analytic}), and function
fields of one variable are studied through their expansions at all
points (Section~\ref{sec:A2-constancy}). Two polynomials \emph{agree up to a
constant} if they differ by a nonzero constant factor.

In this section the letters $x,y,z,t_1,\dots,t_d,X,Y,Z,T$ denote
indeterminates or elements of fields, $c$ denotes an element of a field
of coefficients or the symbol $\infty$, and $D$ denotes a derivation;
they are unrelated to the adapted coordinates of
Proposition~\ref{prop:coordinates}, to the binormal $Z$, to the point
$c$ of Definition~\ref{def:axisymmetry} and to the Jacobian matrix $DX$.
Unless stated otherwise, $L,L_0,L_1,M$ denote fields, and from
Section~\ref{sec:A2-puiseux} on $\Bbbk$ denotes an algebraically closed
field. Lemmas~\ref{lem:A2-analytic} and~\ref{lem:A2-points} concern
finitely many functions of one variable, or their germs, which we call
\emph{states}. In Sections~\ref{sec:nondeg-reduction}
and~\ref{sec:nondeg-curves} they are the axis states of
Section~\ref{sec:D1}: restrictions to $\gamma$ of finitely many smooth
functions on a tube around $\gamma$, which in general vary along
$\gamma$. The coefficients of the differential equations that they
satisfy are values on $\gamma$ of basic functions
(see~\eqref{eq:D1-constants}), which are constant along $\gamma$ by
Lemma~\ref{lem:setting-basic}.

\subsection{Resultants, greatest common divisors and ranks}\label{sec:A2-resultants}

\begin{lemma}[Resultants]\label{lem:A2-resultant}
Let $R$ be an integral domain and let $f,g\in R[Z]$ be nonzero
polynomials of degrees $m$ and $n$ in $Z$ with $m+n>0$. Define
$\Res_Z(f,g)$ as the determinant, in the monomial bases, of the linear
map
\[
  (V_1,V_2)\longmapsto V_1f+V_2g,\qquad \deg V_1<n,\ \deg V_2<m,
\]
into the polynomials of degree $<m+n$ (a change of the order of the
columns changes only the sign). Let $\phi\colon R\to L$ be a
homomorphism into a field. If $\phi(f)$ and $\phi(g)$ have a common root
in $L$, then $\phi(\Res_Z(f,g))=0$. This holds even if the degrees drop
under $\phi$.
\end{lemma}

\begin{proof}
Applying $\phi$ to the entries of the matrix gives the matrix of the
specialised map $(V_1,V_2)\mapsto V_1\phi(f)+V_2\phi(g)$ of
$L$-vector spaces, whose source and target are still fixed by the
unspecialised degrees $m,n$; both have dimension $m+n$. If $z_0\in L$ is
a common root, the image of the specialised map lies in the kernel of
evaluation at $z_0$. This kernel is a proper subspace of the target,
because the target contains the constant polynomial $1$. So the
specialised map is not surjective, and its determinant
$\phi(\Res_Z(f,g))$ vanishes.
\end{proof}

If neither $f$ nor $g$ depends on $Z$ ($m=n=0$), no elimination is
performed and both polynomials are retained, since the empty determinant
equals $1$ and would wrongly exclude common zeros.

\begin{lemma}[Greatest common divisors]\label{lem:A2-gcd}
\begin{enumerate}[label=\textup{(\alph*)}]
\item Let $f_1,\dots,f_m$ be univariate polynomials over a field $k$,
  not all zero. Their greatest common divisor is a polynomial combination
  of them, and therefore vanishes at every common root in every
  extension field of $k$.
\item Let $P_1,\dots,P_m\in k[X,Y]$, not all zero, with greatest common
  divisor $G$. If $(x,y)$ is a common zero of the $P_i$ in an extension
  field of $k$ and $x$ or $y$ is transcendental over $k$, then
  $G(x,y)=0$.
\item In the setting of~(b), but without the transcendence assumption,
  suppose that every $P_i$ is weighted homogeneous for the same positive
  integer weights $(\alpha,\beta)$. Then every common zero
  $(x,y)\neq(0,0)$ of the $P_i$ in an extension field of $k$ satisfies
  $G(x,y)=0$. In particular, if $G=1$ the $P_i$ have no common zero
  other than $(0,0)$.
\end{enumerate}
In~(b) and~(c) the greatest common divisor may be computed over
$k=\Q$, and the conclusion applies to common zeros with complex
coordinates or in any extension field.
\end{lemma}

\begin{proof}
(a) The successive remainders of the Euclidean algorithm are polynomial
combinations of the inputs, and the last nonzero one divides all of
them.

(b) Assume that $x$ is transcendental over $k$, and write $P_i=GQ_i$, so
that the $Q_i$ have no nonconstant common factor in $k[X,Y]$. We claim
that the $Q_i$ are coprime in $k(X)[Y]$. Call $h\in k[X][Y]$ primitive
if its coefficients have no common factor of positive degree in $k[X]$.
A product of primitive polynomials is primitive: if an irreducible
$q\in k[X]$ divided all coefficients of the product, the reduction
modulo $q$ would give two nonzero polynomials over the field $k[X]/(q)$
with product zero. Suppose the $Q_i$ had a common factor of positive
degree in $k(X)[Y]$; clearing denominators and removing the content, we
may take it to be a primitive $h\in k[X][Y]$ of positive degree in $Y$.
Write $Q_i=(a_i/b_i)hR_i$ with $R_i\in k[X][Y]$ primitive and coprime
$a_i,b_i\in k[X]$. Then $b_iQ_i=a_ihR_i$, where $hR_i$ is primitive. An
irreducible factor of $b_i$ divides every coefficient of $a_ihR_i$ and
is coprime to $a_i$, so it divides every coefficient of $hR_i$, which is
impossible. So $b_i$ is a constant, and $h$ divides every $Q_i$ in
$k[X,Y]$, a contradiction. By~(a), applied over the field $k(X)$, there
are $A_i\in k(X)[Y]$ with $\sum_iA_iQ_i=1$. Since $x$ is transcendental
over $k$, no nonzero element of $k[X]$ vanishes at $x$, so the
denominators of the $A_i$ do not vanish at $x$ and we may substitute
$(x,y)$; this gives $\sum_iA_i(x,y)Q_i(x,y)=1$, so some $Q_i(x,y)\neq0$.
Since $G(x,y)Q_i(x,y)=P_i(x,y)=0$, we get $G(x,y)=0$.

(c) Let $T$ be transcendental over $k(x,y)$, and let $w_i$ be the
weighted degree of $P_i$, so that $P_i(T^\alpha X,T^\beta Y)
=T^{w_i}P_i(X,Y)$. Then $P_i(T^\alpha x,T^\beta y)=T^{w_i}P_i(x,y)=0$,
so $(T^\alpha x,T^\beta y)$ is a common zero of the $P_i$. Since
$(x,y)\neq(0,0)$, one of its coordinates is transcendental over $k$; for
instance, if $x\neq0$ and $T^\alpha x$ were algebraic over $k$, then $T$
would be algebraic over $k(x)$. By~(b),
$G(T^\alpha x,T^\beta y)=0$. As a factor of a nonzero weighted
homogeneous polynomial, $G$ is weighted homogeneous, of some weighted
degree $w_G$; hence $0=G(T^\alpha x,T^\beta y)=T^{w_G}G(x,y)$, and
$G(x,y)=0$.

The final sentence holds because the arguments only use that $k$ is a
subfield of the field containing the common zero.
\end{proof}

The same scaling argument shows: if a polynomial $Q\in k[X,Y]$, weighted
homogeneous for the weights $(\alpha,\beta)$, vanishes at every common
zero of the $P_i$ that has a coordinate transcendental over $k$, then
it vanishes at every common zero $(x,y)\neq(0,0)$.

\begin{lemma}[Ranks]\label{lem:A2-rank}
Let $M$ be a matrix with rational entries whose denominators are not
divisible by the prime $p$. Then the rank of the reduction of $M$ modulo
$p$ is a lower bound for the rank of $M$ over $\Q$. If $M$ has entries
in a field of rational functions $\Q(t_1,\dots,t_n)$, then the rank of
$M$ after substituting values at which no denominator vanishes is a lower
bound for its rank over $\Q(t_1,\dots,t_n)$.
\end{lemma}

\begin{proof}
A minor that is nonzero after reduction or substitution is the
reduction or the value of the corresponding minor of $M$, which is
therefore nonzero.
\end{proof}

Only these lower bounds are used.

\subsection{Analyticity on open arcs}\label{sec:A2-analytic}

\begin{lemma}[Analyticity on open arcs]\label{lem:A2-analytic}
Let $I$ be an open arc with parameter $s$, and let $e=\dd/\dd s$. Let
$Y=(Y_1,\dots,Y_n)$ be smooth functions on $I$ with $eY=V(Y)$, where $V$
is a rational vector field with constant coefficients whose
denominators do not vanish along $Y(I)$. Then $Y$ is real-analytic on
$I$. Taking germs of complex-analytic functions at any point of $I$,
$\C(Y_1,\dots,Y_n)$ is a finitely generated differential field with
derivation $e$, and an analytic expression in $Y$ that vanishes on a
nonempty open subarc of $I$ vanishes on $I$, together with all its
derivatives. The analyticity statement holds also for analytic vector
fields $V$; closedness of the field $\C(Y_1,\dots,Y_n)$ under $e$ then
requires $eY_i\in\C(Y_1,\dots,Y_n)$.
\end{lemma}

\begin{proof}
Let $s_0\in I$ and $Y_0=Y(s_0)$; translate so that $s_0=0$. Choose closed
complex polydiscs around $Y_0$ on which $V$ is given by a power series
converging on a slightly larger polydisc, with bounds $M_0$ for $\abs V$
and $M_1$ for its derivative. Choose a radius $h$ for the time disc with
$hM_0$ smaller than the radius of the state polydisc and $hM_1<1$. The
iteration
\[
  Y^{(k+1)}(s)=Y_0+\int_0^sV\bigl(Y^{(k)}(\zeta)\bigr)\,\dd\zeta ,
\]
started at the constant map $Y_0$ and integrated along segments, stays in
the state polydisc, and the supremum of successive differences decreases
by the factor $hM_1$. Hence it converges uniformly to the unique fixed
point. Every iterate is analytic (power series can be substituted and
integrated termwise on a slightly smaller disc), and so is the uniform
limit: on a circle of radius $\rho<h$ the $j$-th Taylor coefficient of
each iterate is the mean of the function times $e^{-\mathrm i j\vartheta}$,
divided by $\rho^j$, so the coefficients converge and are bounded by a
constant times $\rho^{-j}$, and the limit may be taken termwise on a
smaller disc. On a small closed real interval the real solution is also
a fixed point, hence coincides with the analytic solution. The field
statement follows by taking germs: for a rational function $\Phi$, the
chain rule gives $e\bigl(\Phi(Y)\bigr)=\sum_i(\partial_i\Phi)(Y)\,V_i(Y)$,
which lies in $\C(Y_1,\dots,Y_n)$. Finally, a nonzero power series has
isolated zeros (consider its lowest term). Hence, if an analytic
expression in $Y$ vanishes on a nonempty open subarc, the set of points
of $I$ near which it vanishes identically is open and closed in $I$; as
$I$ is connected, it is all of $I$.
\end{proof}

\begin{remark}[Restriction to the axis]\label{rem:A2-restriction}
Let functions be given on an open set of $\R^3$ containing the magnetic
axis. Differentiating along the axial field $e$ and then restricting to
the axis gives the same result as restricting first and then
differentiating along the axis, because $e$ is tangent to the axis. For
a transverse vector field such as $F$ (or the field $K$ of
Section~\ref{sec:D1}) this fails in general: the restriction of a
derivative along $F$ is not determined by the restriction of the
function. Algebraically, a derivation $X$ of a ring induces a derivation
of the quotient by an ideal $\mathfrak a$ if and only if
$X\mathfrak a\subset\mathfrak a$, because the difference of two
representatives of a class must again be mapped into $\mathfrak a$.
Accordingly, every condition involving transverse derivatives is
computed on the tube before restriction to the axis, or the stability of
the relevant ideal under the operations used is proved separately.
\end{remark}

\begin{remark}[Limits of vanishing conditions]\label{rem:A2-limits}
Let points $P_\nu\in\C^N$ converge to a point $P_*$, and let $V$ be a
vector field and $g$ a function, both holomorphic near $P_*$ as
functions of all coordinates, parameters included, in the coordinates
used. If $V^kg=0$ at every $P_\nu$ for all integers $k\ge0$, then the
same holds at $P_*$, because each fixed $V^kg$ is continuous. By the
proof of Lemma~\ref{lem:A2-analytic}, which applies to holomorphic
vector fields, the integral curve of $V$ starting at $P_*$ is
holomorphic; along it all derivatives of $g$ vanish at $P_*$, so $g$
vanishes identically on a short piece of this curve. The hypothesis is
preserved if $g$ is replaced by $hg$, or $V$ by $\rho V$, with $h$ and
$\rho$ holomorphic near $P_*$: by induction on $k$ and the product rule,
$V^k(hg)$ and $(\rho V)^kg$ are combinations of $g,Vg,\dots,V^kg$ with
holomorphic coefficients, so they vanish at every $P_\nu$. Before the
conclusion is applied at $P_*$, one checks that the new vector field and
the new function are holomorphic near $P_*$ in the coordinates used. If
$\rho$ is a constant, then $(\rho V)^kg=\rho^kV^kg$; if $\rho$ is a
function of the states, its derivatives along $V$ enter the coefficients
of these combinations.
\end{remark}

\begin{lemma}[Analytic implicit functions]\label{lem:A2-implicit}
Let $G(x,y)$ be complex-analytic near $(0,y_0)$, with $y\in\C^m$ and
values in $\C^m$, and suppose that $G(0,y_0)=0$ and that
$A=G_y(0,y_0)$ is invertible. Then there is a unique analytic solution
$y(x)$ of $G(x,y(x))=0$ near $x=0$ with $y(0)=y_0$. A formal power series
solution with constant term $y_0$ is unique, and therefore equals the
Taylor series of $y(x)$.
\end{lemma}

\begin{proof}
On a small polydisc the map $y\mapsto y-A^{-1}G(x,y)$ has derivative in
$y$ of norm less than $1/2$; shrinking the $x$-disc so that it moves the
centre by less than half the radius, the iteration converges uniformly
in the $y$-polydisc to the unique solution, which is analytic by the
averaging argument of the proof of Lemma~\ref{lem:A2-analytic}, applied
in each variable. If two formal solutions differ, their difference has a
lowest-degree term $\Delta$; then $A\Delta$ is the lowest-degree term of
the difference of the two values of $G$, because all other
contributions to this difference have higher degree. Since both values
of $G$ vanish, $A\Delta=0$ and $\Delta=0$, a contradiction.
\end{proof}

\subsection{Finitely generated fields and the choice of complex points}\label{sec:A2-points}

\begin{lemma}[Choice of complex points]\label{lem:A2-points}
Let $L=\C(Y_1,\dots,Y_n)$ be a field generated over $\C$ by states
$Y_1,\dots,Y_n$, let $Z_1,\dots,Z_d\in L$, and let $T\in L$ be
transcendental over $\C(Z_1,\dots,Z_d)$. Fix a countable family of
rational identities with complex coefficients among the $Y_i$ and a
countable family of rational expressions in the $Y_i$ that are nonzero
in $L$. Then there are a countable subfield $k\subset\C$ containing all
coefficients involved and field embeddings
$\sigma_m\colon k(Y_1,\dots,Y_n)\to\C$ over $k$, $m=1,2,\dots$, with the
following properties; we write
\[
  y^{(m)}=\bigl(\sigma_m(Y_1),\dots,\sigma_m(Y_n)\bigr)\in\C^n .
\]
\begin{enumerate}[label=\textup{(\roman*)}]
\item all the given identities hold at $y^{(m)}$, and all the given
  expressions are defined and nonzero at $y^{(m)}$;
\item all $\sigma_m$ coincide on $k(Z_1,\dots,Z_d)$; in particular the
  values $\sigma_m(Z_i)$ do not depend on $m$;
\item $\abs{\sigma_m(T)}\to\infty$;
\item each $\sigma_m$ is the identity on $k$; in particular every
  complex number occurring as a coefficient of the given identities and
  expressions is unchanged.
\end{enumerate}
One may also require that every polynomial relation with complex
coefficients satisfied by $Y_1,\dots,Y_n$ holds at every $y^{(m)}$.
\end{lemma}

\begin{proof}
Let $k\subset\C$ be the subfield generated by the coefficients of the
given identities and expressions and by the coefficients of rational
expressions of $Z_1,\dots,Z_d$ and $T$ in $Y_1,\dots,Y_n$. For the last
statement, for every degree bound $l$ choose a $\C$-basis of the space
of polynomials of degree at most $l$ in $n$ variables that vanish at
$Y$, and adjoin all their coefficients to $k$. This adds countably many
numbers. A relation with complex coefficients is a complex linear
combination of basis relations, so it holds wherever the basis
relations hold.

It suffices to construct embeddings of $k(Y_1,\dots,Y_n)$ into $\C$ over
$k$. First fix an embedding of $k(Z_1,\dots,Z_d)$: choose the images of a
maximal algebraically independent subset one at a time, each outside
the countable set of complex numbers algebraic over the countable field
already embedded (this is possible in every nonempty open disc), and
send each remaining algebraic generator to a complex root of its
minimal polynomial over the field already embedded; since this
polynomial is irreducible, any root gives a field embedding, and a root
exists by the fundamental theorem of algebra. Relative to the embedded
subfield, $T$ is still transcendental. Put $T$ first in a relative
transcendence basis; for the $m$-th embedding send $T$ to a number of
modulus greater than $m$ that is not algebraic over the embedded
subfield, and complete the embedding as before. This gives~(ii)
and~(iii), and (iv) holds by construction. Field embeddings map zero to
zero and nonzero elements to nonzero elements, which gives~(i).
\end{proof}

The countability of $k$ is essential: a field containing $\C$ and an
element $t$ transcendental over $\C$ admits no embedding $\sigma$ into
$\C$ over $\C$, since $\sigma$ would map the nonzero element
$t-\sigma(t)$ to $0$.

We also use the following standard facts. Finitely many elements that
are algebraic over a common subfield generate a finite extension of it,
since, when one algebraic element is adjoined at a time, its powers
below the degree of its minimal polynomial span the extension. Hence a
field generated over $\C$ by finitely many elements is a finite
extension of the subfield generated by any maximal algebraically
independent subset of these elements.

\subsection{Common Puiseux expansions}\label{sec:A2-puiseux}

Let $\Bbbk$ be an algebraically closed field of characteristic zero and
\[
  \PuiseuxField{\Bbbk}{x}=\bigcup_{N\ge1}\Bbbk\bigl(\bigl(x^{1/N}\bigr)\bigr);
\]
its elements are called Puiseux series in $x$. The exponents of every
element have a common denominator and are bounded below; finitely many
operations stay within one $\Bbbk((x^{1/N}))$. For
$g\in\PuiseuxField{\Bbbk}{x}$ we write $\ord_xg$ for its lowest exponent
($\ord_x0=+\infty$) and $[x^\lambda]g$ for the coefficient of
$x^\lambda$.

\begin{lemma}[Hensel lifting]\label{lem:A2-hensel}
Let $P\in\Bbbk[[x]][Z]$ be monic, and suppose that modulo $x$ it factors
as $g_0h_0$ with coprime monic $g_0,h_0\in\Bbbk[Z]$. Then $P=gh$ with
monic $g,h\in\Bbbk[[x]][Z]$ reducing to $g_0,h_0$, and the lift is
unique.
\end{lemma}

\begin{proof}
Suppose the factorisation has been lifted modulo $x^l$, with monic
partial sums $g_{<l},h_{<l}$ of degrees $\deg g_0,\deg h_0$. We add
$x^lg_l$ and $x^lh_l$ with $\deg g_l<\deg g_0$ and $\deg h_l<\deg h_0$;
the next order requires
\[
  g_lh_0+g_0h_l=[x^l]\bigl(P-g_{<l}h_{<l}\bigr),
\]
where the right-hand side has degree $<\deg P$, since $P$ and
$g_{<l}h_{<l}$ are monic of degree $\deg P$. The linear map
$(g_l,h_l)\mapsto g_lh_0+g_0h_l$ is injective: if the image is zero, then
$g_0\mid g_lh_0$, so $g_0\mid g_l$ because $g_0,h_0$ are coprime, and the
degree bound gives $g_l=0$ and then $h_l=0$. Source and target both have
dimension $\deg P$, so the map is bijective and the lift exists and is
unique.
\end{proof}

\begin{lemma}[Common Puiseux expansions]\label{lem:A2-puiseux}
\begin{enumerate}[label=\textup{(\alph*)}]
\item The field $\PuiseuxField{\Bbbk}{x}$ is algebraically closed.
\item Let $L$ be a finite extension of $\C(x,t_1,\dots,t_d)$, where
  $x,t_1,\dots,t_d$ are algebraically independent over $\C$, and let
  $\Bbbk$ be an algebraic closure of $\C(t_1,\dots,t_d)$. Then there is a
  field embedding $L\to\PuiseuxField{\Bbbk}{x}$ which is the identity on
  $\C(x,t_1,\dots,t_d)$. Finitely many elements of $L$ lie in a common
  $\Bbbk((x^{1/N}))$.
\item For $c\in\Bbbk$ the same holds with $x-c$ in place of $x$, and
  also with $1/x$ in place of $x$.
\end{enumerate}
\end{lemma}

\begin{proof}
(a) We show by induction on $n$ that every monic polynomial of degree
$n$ over $\PuiseuxField{\Bbbk}{x}$ splits into linear factors. Taking a
common denominator of the exponents of its coefficients, we may rename
some $x^{1/N}$ as $x$. The case $n=1$ is trivial. Translating the
unknown (characteristic zero) we remove the term of degree $n-1$ and
obtain $Z^n+\sum_{i=0}^{n-2}q_iZ^i$. If all $q_i$ vanish, the polynomial
is $Z^n$. Otherwise let
$\lambda_*=\min_{q_i\neq0}\ord_x(q_i)/(n-i)$, substitute
$Z=x^{\lambda_*}V$ and divide by $x^{n\lambda_*}$; after a further finite
root extraction all exponents are integers. The coefficient of $V^i$ is
now $q_ix^{-(n-i)\lambda_*}$, of order
$\ord_xq_i-(n-i)\lambda_*\ge0$ by the choice of $\lambda_*$, with
equality for an index $i$ at which the minimum is attained. So all
coefficients are power series, and the reduction at $x=0$ is a monic
polynomial without term of degree $n-1$ and with at least one nonzero
lower coefficient. It cannot have only one distinct root: it would equal
$(V-\zeta)^n$, and the vanishing of the coefficient $-n\zeta$ of
$V^{n-1}$ would give $\zeta=0$, contradicting the nonzero lower
coefficient. Since $\Bbbk$ is algebraically closed, the reduction
therefore splits into two coprime nonconstant monic factors.
Lemma~\ref{lem:A2-hensel} lifts this factorisation, and the induction
hypothesis applies to factors of smaller degree.

(b) Adjoin the generators of $L$ one at a time and send each to a root,
in $\PuiseuxField{\Bbbk}{x}$, of its minimal polynomial over the field
already embedded; such a root exists by~(a), and any root defines an
extension of the embedding because the minimal polynomial is
irreducible. Finitely many elements have exponents with a common
denominator.

(c) Apply~(b) after the change of variable.
\end{proof}

The lemma also gives a concrete algebraic closure of
$\C(t_1,\dots,t_d)$. Put $\Bbbk_0=\C$ and
$\Bbbk_i=\PuiseuxField{\Bbbk_{i-1}}{t_i}$. Then $\Bbbk_d$ is algebraically
closed and contains $\C(t_1,\dots,t_d)$, and its elements that are
algebraic over $\C(t_1,\dots,t_d)$ form an algebraic closure: a root of
an equation whose coefficients are finitely many such elements is
obtained by two finite extensions, hence is again algebraic over
$\C(t_1,\dots,t_d)$.

\begin{definition}[Branches]\label{def:A2-branch}
Let $L$ and $\Bbbk$ be as in Lemma~\ref{lem:A2-puiseux}(b), and let
$c\in\Bbbk$ or $c=\infty$. A \emph{branch} of $L$ above $x=c$ is a field
embedding of $L$ into $\PuiseuxField{\Bbbk}{x-c}$, respectively into
$\PuiseuxField{\Bbbk}{1/x}$ if $c=\infty$, that is the identity on
$\C(x,t_1,\dots,t_d)$; such embeddings exist by
Lemma~\ref{lem:A2-puiseux}(c). We also say \emph{common branch}, to
stress that one embedding is used for all elements of $L$ at once.
Through a branch, the order, the pole order and the leading term of an
element of $L$ are those of its image. If finitely many elements are
considered and $N$ is a common denominator of the exponents of their
images, then $t=(x-c)^{1/N}$, respectively $t=x^{-1/N}$, is called the
\emph{root parameter}, or \emph{local parameter}, of the branch; the
images of these elements are Laurent series in $t$.
\end{definition}

\begin{lemma}[Change of parameter and second expansions]\label{lem:A2-reparam}
\begin{enumerate}[label=\textup{(\alph*)}]
\item Suppose that $X\in\PuiseuxField{\Bbbk}{x}$ has the form
  $X=c_1x^\beta(1+o(1))$ with $c_1\in\Bbbk\setminus\{0\}$ and rational
  $\beta>0$, where $o(1)$ denotes a Puiseux series of positive order.
  Then $x$ is a Puiseux series in $X$ with coefficients in $\Bbbk$, and
  every element of $\PuiseuxField{\Bbbk}{x}$ is a Puiseux series in $X$.
  In particular, if the image of an element $X$ of $L$ under a branch
  above $x=c$ has this form, with $x-c$ or $1/x$ in place of $x$, then
  $X$ may be used as the expansion variable of the same branch.
\item Suppose that the coefficients in $\Bbbk$ of the expansions are to
  be expanded again, in Puiseux series in one of the variables $t_i$
  (or in $t_i-c$, or in $1/t_i$) with coefficients in an algebraic
  closure of the field generated by the other variables. For any
  countable family of elements of $\Bbbk$ this can be done by one field
  embedding of the field they generate, constructed by enumerating the
  elements and extending the embedding one element at a time, without
  changing the images already chosen. The second expansions of
  infinitely many coefficients need not have a common denominator.
\end{enumerate}
\end{lemma}

\begin{proof}
(a) With a common denominator $N$ of the exponents of $X$ and
$t=x^{1/N}$ we have $X=c_1t^{N\beta}w(t)$, where $N\beta$ is a positive
integer and $w$ is a power series with $w(0)=1$. After choosing an
$N\beta$-th root of $c_1$, an $N\beta$-th root of $w$ is obtained order
by order, each step dividing by a nonzero constant. So $X^{1/(N\beta)}$
is a power series in $t$ with nonzero linear term, and it can be
inverted order by order to express $t$ as a power series in
$X^{1/(N\beta)}$. Substituting this into a Laurent series in a root
$t^{1/N'}$ of $t$ gives a Laurent series in $X^{1/(NN'\beta)}$; hence
every element of $\PuiseuxField{\Bbbk}{x}$ is a Puiseux series in $X$.

(b) Each step is an application of Lemma~\ref{lem:A2-puiseux}(b),(c) to
a finitely generated field, in which the target field is algebraically
closed by Lemma~\ref{lem:A2-puiseux}(a), and the images already chosen
are kept.
\end{proof}

If the second expansion involves all coefficients of finitely many
algebraic series from the first step, these coefficients lie in a
single finite algebraic extension, and a common denominator can be
chosen (Lemma~\ref{lem:A3-coefficients} and
Corollary~\ref{cor:A3-denominators}). The conditions under which
iterated series may be rearranged according to new weights are given in
Lemma~\ref{lem:A3-rearrangement}.

\subsection{Derivations and leading terms}\label{sec:A2-derivations}

\begin{lemma}[Derivations on Puiseux fields]\label{lem:A2-derivation}
Let $M$ be a field, $L_0\subset M$ a subfield and $D\colon L_0\to M$ a
derivation. Then $D$ extends in exactly one way to a derivation
$L_1\to M$ of every algebraic extension $L_0\subset L_1\subset M$. Let
$L$ be as in Lemma~\ref{lem:A2-puiseux}(b), fix a branch of $L$ above
$x=0$, and let $D$ be a derivation of $L$ with values in $L$. Let
$\widehat{Dx}$ and $\widehat{Dt_i}$ be the images of $Dx$ and $Dt_i$.
Then the image of $Dg$, for every $g\in L$, is obtained from the image
of $g$ by the termwise formula
\begin{equation}\label{eq:A2-termwise}
  \widehat D=\widehat{Dx}\,\partial_x+\sum_{i=1}^d\widehat{Dt_i}\,\partial_{t_i},
\end{equation}
where $\partial_x$ acts on the powers of $x$ and $\partial_{t_i}$ acts on
the coefficients in $\Bbbk$ as the unique extension of
$\partial/\partial t_i$ from $\C(t_1,\dots,t_d)$. It is not required
that $D$ maps $\C(x,t_1,\dots,t_d)$ into itself. For branches above
other points, $x$ is replaced by $x-c$ or $1/x$.
\end{lemma}

\begin{proof}
Let $z$ be algebraic over $L_0$ with monic minimal polynomial
$P$. In characteristic zero $P_Z(z)\neq0$, since $P$ does not divide its
nonzero derivative of lower degree. Differentiating $P(z)=0$ gives
\[
  Dz=-\frac{(D_{\mathrm{coeff}}P)(z)}{P_Z(z)},
\]
where $D_{\mathrm{coeff}}$ differentiates the coefficients; this proves
uniqueness. Conversely, define $D$ on polynomial expressions in $z$ by
the product rule and this value of $Dz$. Then every multiple $QP$ of
$P$ is mapped to $(DQ)(z)P(z)+Q(z)\bigl((D_{\mathrm{coeff}}P)(z)
+P_Z(z)Dz\bigr)=0$, so the definition does not depend on the
representative; the quotient rule extends it to fractions. For finite
extensions we adjoin one element at a time; for an arbitrary algebraic
extension we use subfields generated by the finitely many elements at
hand, and uniqueness makes the definitions compatible. In particular
the partial derivatives $\partial_{t_i}$ extend uniquely to $\Bbbk$.
Formal series are differentiated termwise, and the product rule holds
termwise, because each power receives only finitely many contributions.
Thus \eqref{eq:A2-termwise} defines a derivation of
$\PuiseuxField{\Bbbk}{x}$ which agrees with $D$ on $\C(x,t_1,\dots,t_d)$,
hence, by uniqueness, on all elements of $L$.
\end{proof}

For $g\in\PuiseuxField{\Bbbk}{x}$ we write $\pi(g)=-\ord_xg$ for its pole
order. If $D\neq0$, put
\[
  h=\max\bigl\{\pi(Dx/x),\,\pi(Dt_1),\dots,\pi(Dt_d)\bigr\}.
\]
If $g=g_\alpha x^\alpha+\cdots$ with $g_\alpha\neq0$, then, writing
$\widehat{Dx}\,\partial_x=(Dx/x)\,x\partial_x$ in
\eqref{eq:A2-termwise} and comparing coefficients of $x^{\alpha-h}$, we
get $\ord_x(Dg)\ge\alpha-h$ and
\begin{equation}\label{eq:A2-leading}
  [x^{\alpha-h}]\,Dg=\alpha\,g_\alpha\,[x^{-h}](Dx/x)
  +\sum_{i=1}^d(\partial_{t_i}g_\alpha)\,[x^{-h}]\,Dt_i .
\end{equation}
If the right-hand side vanishes, then $\ord_x(Dg)>\alpha-h$, and
\eqref{eq:A2-leading} gives no further information. If $h\le0$, then $D$
does not increase pole orders, and for $g$ without negative powers
taking the constant term commutes with $D$ in the following sense: since
$x\partial_xg$ has no constant term,
$[x^0](Dg)=\sum_i([x^0]Dt_i)\,\partial_{t_i}([x^0]g)$. For $h>0$, $D$ may
increase pole orders, and the leading term of $Dg$ is given by
\eqref{eq:A2-leading} only when the right-hand side is nonzero. In
particular, if the leading terms of a sum cancel, the expansion of the
derivative of the sum cannot be read off from the derivatives of
truncations of the summands; in such cases the applications keep
sufficiently many terms or first prove a stronger bound on the
derivatives.

\begin{remark}[Two successive expansions]\label{rem:A2-double}
Let $m$ be transcendental over $\C$ and let $\Bbbk$ be an algebraic
closure of $\C(m)$. The elements of $\Bbbk$ that occur in an argument
can be expanded a second time, in Puiseux series in $1/m$, by one field
embedding into $\PuiseuxField{\C}{1/m}$
(Lemmas~\ref{lem:A2-puiseux}(c) and~\ref{lem:A2-reparam}(b)); all second
expansions are taken with respect to one and the same such embedding.
For $a\in\Bbbk$ let $\deg_ma$ be the pole order of its expansion at
$m=\infty$ and $[m^\mu]a$ the coefficient of $m^\mu$. A frequent
operation concerns series
$g=\sum_{\lambda\ge\lambda_0}g_\lambda x^\lambda\in\PuiseuxField{\Bbbk}{x}$
satisfying a bound
\[
  \deg_mg_\lambda\le d_g+\beta\lambda\qquad\text{for all }\lambda,
\]
with a fixed rational slope $\beta$ and a rational constant $d_g$. The
top coefficients singled out by the bound are recorded as the formal
series $\sum_\lambda\bigl([m^{d_g+\beta\lambda}]g_\lambda\bigr)\zeta^\lambda$
in a symbol $\zeta$, which stands for $m^\beta x$. If $g$ and $g'$
satisfy such bounds with the same slope, then $gg'$ satisfies the bound
with constant $d_g+d_{g'}$, and its recorded series is the product of
the recorded series of $g$ and $g'$, because a product of two terms one
of which lies strictly below its bound lies strictly below the sum of
the bounds. The operator $x\partial_x$ acts on recorded series as
$\zeta\partial_\zeta$, and $m\partial_m$, acting on the coefficients at
fixed $x$, acts as $d_g+\beta\zeta\partial_\zeta$. Each coefficient of
the recorded series of a product involves only finitely many
coefficients of the factors. When such a bound has to be established,
one argues by induction on $\lambda$, treating at each step the first
coefficient that could violate it.
\end{remark}

\begin{lemma}[One variable]\label{lem:A2-one-variable}
\begin{enumerate}[label=\textup{(\alph*)}]
\item Let $g$ be algebraic over $\Bbbk(x)$ with $\partial_xg=0$, where
  $\partial_x$ is extended from $\Bbbk(x)$ by
  Lemma~\ref{lem:A2-derivation}. Then $g\in\Bbbk$.
\item Let $L$ be a finite extension of $\C(x)$ (the case $d=0$,
  $\Bbbk=\C$, of Lemma~\ref{lem:A2-puiseux}(b)), let $D\neq0$ be a
  derivation of $L$, fix a branch of $L$ above $x=0$, and let
  $t=x^{1/N}$, where $N$ is a common denominator of the exponents of the
  image of $Dx$. Then $D=\omega(t)\,\partial_t$ on the images, with
  $\omega=t^\rho v(t)$, $\rho\in\Z$, $v(0)\neq0$. If $\rho\ge1$, then $D$
  does not increase pole orders, and for every element without negative
  powers all its derivatives $D^kg$, $k\ge1$, have positive order. If
  $\rho\le0$, then $s=\int_0^t\dd\tau/\omega(\tau)$ equals $t^{1-\rho}$
  times a power series with nonzero constant term, the images of all
  elements of $L$ are Puiseux series in $s$, and $D=\dd/\dd s$.
\end{enumerate}
\end{lemma}

\begin{proof}
(a) Differentiating the coefficients of the monic minimal polynomial of
$g$ over $\Bbbk(x)$ gives a polynomial of lower degree with root $g$,
which must vanish. So every coefficient is a rational function
$f_1/f_2$, with coprime $f_1,f_2\in\Bbbk[x]$, whose derivative vanishes:
$f_1'f_2=f_1f_2'$. Then $f_2$ divides $f_1f_2'$ and is coprime to $f_1$,
so it divides $f_2'$, which has smaller degree; hence $f_2'=0$, and then
$f_1'=0$. So every coefficient lies in $\Bbbk$, $g$ is algebraic over the
algebraically closed field $\Bbbk$, and $g\in\Bbbk$.

(b) If $Dx=0$, then $D$ vanishes on $\C(x)$ and, by the uniqueness in
Lemma~\ref{lem:A2-derivation}, on $L$; so $Dx\neq0$. By
Lemma~\ref{lem:A2-derivation} with $d=0$,
$D=\widehat{Dx}\,\partial_x=\omega\,\partial_t$ with
$\omega=Dt=\widehat{Dx}/(Nt^{N-1})$, a nonzero Laurent series in $t$ by
the choice of $N$; write $\omega=t^\rho v(t)$. If $\rho\ge1$, then $D$
maps $t^\lambda$ to $\lambda t^{\lambda-1+\rho}v(t)$: it raises orders by
at least $\rho-1\ge0$, annihilates constants and maps series of positive
order to series of positive order. If $\rho\le0$, then
$1/\omega=t^{-\rho}v(t)^{-1}$ contains only nonnegative integer powers,
so the termwise integral has no logarithmic term and equals $t^{1-\rho}$
times a power series with nonzero constant term;
Lemma~\ref{lem:A2-reparam}(a) allows us to use $s$ as expansion
variable, and $Ds=\omega\,\dd s/\dd t=1$.
\end{proof}

The two cases of Lemma~\ref{lem:A2-one-variable}(b) are the two kinds of
points used in Section~\ref{sec:nondeg-curves} for the field generated
by the axis states when it has transcendence degree one
(Definition~\ref{def:E1-points}): a zero of the derivation ($\rho\ge1$)
and a point at finite local time along the axis ($\rho\le0$).

\subsection{Convergence of branches and a constancy criterion}\label{sec:A2-constancy}

\begin{lemma}[Convergence and specialisation of branches]\label{lem:A2-branches}
\begin{enumerate}[label=\textup{(\alph*)}]
\item Let $g\in\PuiseuxField{\C}{x}$ be algebraic over $\C(x)$, and let
  $N$ be a common denominator of its exponents. Then $g$, as a Laurent
  series in $t=x^{1/N}$, converges on a punctured disc
  $0<\abs t<\varepsilon$. Consequently, on a branch of a finite extension
  of $\C(x)$, finitely many elements converge, as Laurent series in a
  common root parameter, on a common punctured disc.
\item Let $L$ and $\Bbbk$ be as in Lemma~\ref{lem:A2-puiseux}(b), with
  $d\ge1$, and fix a branch of $L$. Let a countable family of elements of
  $L$, a countable family of polynomial identities between the
  coefficients of their images, and countably many complex numbers (the
  prescribed parameters, among them the coefficients of these
  identities) be given. Then there is a field embedding into $\C$ of the
  subfield of $\Bbbk$ generated by all these coefficients, the
  coefficients of polynomial equations over $\C(x,t_1,\dots,t_d)$
  satisfied by the given elements, and the prescribed parameters, which
  is the identity on the parameters. It preserves the identities, maps
  nonzero coefficients (in particular nonzero leading coefficients) to
  nonzero numbers, and maps the images of the given elements to Puiseux
  series over $\C$ that are algebraic over $\C(x)$; by~(a), finitely many
  of them converge on a common punctured disc.
\end{enumerate}
\end{lemma}

\begin{proof}
(a) Replacing $g$ by $t^jg$ for a suitable integer $j$, we may assume
$g\in\C[[t]]$; it is algebraic over $\C(t)$. Multiplying the minimal
polynomial of $g$ over $\C(t)$ by a common denominator of its
coefficients, we obtain $P\in\C[t,Z]$ with $P(t,g)=0$ and
$P_Z(t,g)\neq0$, so $\delta=\ord_tP_Z(t,g)$ is finite. Fix an integer
$l>\delta$, let $g_{<l}$ be the truncation of $g$ below degree $l$,
substitute $Z=g_{<l}+t^lV$ and divide by $t^{\delta+l}$. The result
$Q(t,V)$ is again a polynomial. Indeed, the coefficient of $V$ is
$P_Z(t,g_{<l})t^{-\delta}$, which is nonzero at $t=0$ because
$P_Z(t,g_{<l})=P_Z(t,g)+O(t^l)$ and $l>\delta$ give
$\ord_tP_Z(t,g_{<l})=\delta$; the coefficient of $V^j$, $j\ge2$, contains
the factor $t^{(j-1)l-\delta}$ with positive exponent; and the constant
term $P(t,g_{<l})t^{-\delta-l}$ has no negative powers, since
\[
  0=P(t,g)=P(t,g_{<l})+P_Z(t,g_{<l})(g-g_{<l})+O\bigl((g-g_{<l})^2\bigr),
\]
where the middle term has order $\ge\delta+l$ and the remainder order
$\ge2l>\delta+l$. Thus $Q(0,V)$ is linear with nonzero slope. The series
$(g-g_{<l})t^{-l}$ is a formal solution of $Q(t,V)=0$. By
Lemma~\ref{lem:A2-implicit} there is a convergent solution $V(t)$ with
the same constant term, and by the uniqueness of formal solutions it
equals $(g-g_{<l})t^{-l}$; hence $g$ converges. The root extraction and
the inversion in Lemma~\ref{lem:A2-reparam}(a) converge by the same
argument. For finitely many elements on a branch we use a common root
parameter and the smallest of the radii; a nonzero convergent Laurent
series has only isolated zeros, so finitely many denominators are
nonzero on a smaller punctured disc.

(b) Let $k_0\subset\Bbbk$ be the field generated by the coefficients and
parameters listed in the statement; it is countable. Fix the identity
on the subfield generated by the parameters, and add the remaining
generators one at a time as in the proof of Lemma~\ref{lem:A2-points}: a
transcendental element is sent outside the countable set of complex
numbers algebraic over the field already embedded, an algebraic one to a
root of its minimal polynomial over that field. The resulting embedding
respects all field operations on coefficients, hence all identities
between coefficients; in particular each polynomial equation satisfied
by a given element is mapped to an equation satisfied by the specialised
series. It maps nonzero elements to nonzero elements.
\end{proof}

When identities obtained by differentiation along the axis are used
after the specialisation, they are included in the countable family: an
element that has been given a complex value is not a constant for the
derivation, so such identities cannot be recovered afterwards by
differentiating. If countably many nonzero rational expressions must
stay nonzero at the evaluation points, the numerator of each, after
clearing denominators, vanishes only at isolated points of the
punctured disc; one chooses points tending to the centre that avoid
these countably many zeros.

\begin{lemma}[Constancy on all branches]\label{lem:A2-constancy}
Let $L$ be a finite extension of $\C(x)$ and $g\in L$. Suppose that for
every $c\in\C$ and for $c=\infty$, every branch of $L$ above $x=c$ maps
$g$ to a series without negative powers. Then $g\in\C$. If only all
$c\in\C$ are checked, the minimal polynomial of $g$ over $\C(x)$ has
polynomial coefficients.
\end{lemma}

\begin{proof}
Fix $c$. The minimal polynomial of $g$ over $\C(x)$ splits in the
Puiseux field at $x=c$, which is algebraically closed. Each of its roots
there defines an embedding of $\C(x,g)$ that is the identity on
$\C(x)$, and this embedding extends to $L$, adjoining one generator at a
time, because the Puiseux field is algebraically closed. So every root
is the image of $g$ under a branch above $x=c$, and has no negative
powers. The coefficients of the minimal polynomial are, up to sign,
elementary symmetric functions of the roots, so they are rational
functions whose expansions at every $c\in\C\cup\{\infty\}$ have no
negative powers. A rational function without poles in
$\C\cup\{\infty\}$ is constant (respectively, without poles in $\C$, a
polynomial). Hence $g$ is algebraic over $\C$, and $g\in\C$ because $\C$
is algebraically closed.
\end{proof}

Accordingly, when in Part~I a statement is proved at every point of a
field $L$ finitely generated over $\C$ of transcendence degree one (for
instance the field generated by the axis states, in
Section~\ref{sec:nondeg-curves}), this means: for every
$c\in\C\cup\{\infty\}$, relative to a chosen nonconstant element $x$ of
$L$, and for every branch of $L$ above $x=c$. By
Lemma~\ref{lem:A2-constancy} such statements decide whether an element
is constant, and by Lemma~\ref{lem:A2-base-change} below the choice of
$x$ does not matter.

\begin{lemma}[Change of base variable]\label{lem:A2-base-change}
Let $L$ be a field finitely generated over $\C$ of transcendence degree
one, and let $x,T\in L\setminus\C$. Then $L$ is finite over $\C(x)$ and
over $\C(T)$, and for every $c\in\C\cup\{\infty\}$ there are branches
of $L$ above $T=c$, with $T$ as base variable. Every branch obtained
with $T$ as base variable becomes, after the change of expansion
variable of Lemma~\ref{lem:A2-reparam}(a), a branch obtained with $x$ as
base variable, and conversely.
\end{lemma}

\begin{proof}
An element of $L$ algebraic over $\C$ lies in $\C$, so $x$ and $T$ are
transcendental over $\C$. Since $L$ has transcendence degree one, $x$
and $T$ satisfy a nonzero polynomial relation, which shows that $x$ is
algebraic over $\C(T)$. As $L$ is finitely generated and algebraic over
$\C(x)$, it is finite over $\C(x)$, and hence also over $\C(T)$.
Branches above $T=c$ are obtained by expanding in $T-c$ or in $1/T$
(Lemma~\ref{lem:A2-puiseux}(c)). On such a branch either $x$ has a pole,
or $x-x_0$ has positive order, where $x_0$ is the constant term of $x$;
$x-x_0$ is not identically zero because the embedding is injective and
$x\notin\C$. By Lemma~\ref{lem:A2-reparam}(a) the branch can be
re-expanded in $1/x$, respectively in $x-x_0$, and it is then a branch
above $x=\infty$, respectively above $x=x_0$. The converse is proved in
the same way. So changing the base variable neither adds nor loses
branches.
\end{proof}

\begin{lemma}[From formal to local conclusions]\label{lem:A2-pointwise}
Let $g$ be a smooth function on an open interval $I$, and let
$I'\subset I$ be open. If at every point $s_0\in I'$ the formal Taylor
series of $g$ at $s_0$ is a constant, then $g$ is constant on every
connected component of $I'$. If, in addition, $I'$ is dense in $I$, then
$g$ is constant on $I$.
\end{lemma}

\begin{proof}
The coefficient of degree one of the Taylor series at $s_0$ is
$g'(s_0)$. Hence $g'=0$ on $I'$, and on its closure by continuity. So
$g$ is constant on every interval contained in the closure of $I'$; if
$I'$ is dense, this interval may be taken to be $I$.
\end{proof}

In Sections~\ref{sec:degenerate} and~\ref{sec:mixed}, where the functions
along the axis to which the algebraic arguments are applied are only
known to be smooth, these arguments are applied to their formal Taylor
series at single points. All case distinctions there (for instance on a
transcendence degree) are made separately at each point, and a
conclusion ``$g$ is constant'' obtained in a formal field is used only
in the form $g'(s_0)=0$. In Section~\ref{sec:degenerate},
Lemma~\ref{lem:A2-pointwise} turns these pointwise conclusions into
statements on $\gamma$; in Section~\ref{sec:mixed} the pointwise
argument leads to a contradiction at every point at which the derivative
of the squared curvature does not vanish. When pointwise conclusions are
combined with global information along $\gamma$, such as averages over a
period, only quantities that are constant along the whole axis, or
finitely many values determined algebraically by them, are used.


\section{Degenerate axes I: the compatibility system and the case
\texorpdfstring{$\psi_{xyy}=0$}{psi\_xyy=0}}\label{sec:degenerate}

In this section and the next, $\gamma$ is a degenerate axis, that is,
$a_0=\psi_{yy}(0,0)=0$ (Definition~\ref{def:setting-cases}). We first
derive, for every degenerate axis, the compatibility equations
(Proposition~\ref{prop:B1-compatibility}): a closed system of ordinary
differential equations along $\gamma$ for the curvature, the torsion
and finitely many transverse quantities, whose coefficients are
constants, namely derivatives at a point of $\gamma$ of the basic
functions $\psi$ and $e\cdot\curl e$. We then prove Theorem~\ref{thm:A}
under the additional assumption
$\psi_{xyy}(0,0)=0$. This is Theorem~\ref{thm:degenerate} below; it
settles the nodes I.1.1.a--d of Table~\ref{tab:roadmap} and is used in
Section~\ref{sec:proof}. The compatibility equations are also the
starting point of Section~\ref{sec:mixed}, which treats
$\psi_{xyy}(0,0)\neq0$. We use Propositions~\ref{prop:axis}
and~\ref{prop:coordinates}, Lemmas~\ref{lem:setting-identities}
and~\ref{lem:setting-basic}, the circle criterion of
Lemma~\ref{lem:setting-circle}, and the algebraic tools of
Section~\ref{sec:algebra}.

The compatibility equations express the flatness of $\R^3$ in the
orthonormal frame $(e,N,Z)$ of the field lines. Restricted to $\gamma$,
the curvature identities and their first derivatives transverse to
$\gamma$ become ordinary differential equations in the arclength $s$,
whose coefficients are derivatives of basic functions at $(0,0)$ and
therefore do not depend on the point of $\gamma$. If
$\psi_{xyy}(0,0)=0$, the quantity $E=r+4j^2+t^2$ of
Notation~\ref{not:degenerate} is constant along $\gamma$, and the main
step is to show that the function $\mathcal K=4(tj'-jt')+(r-2E)t$ is
constant. For a vanishing transverse Hessian this already forces the
curvature and the torsion to be constant
(Lemma~\ref{lem:B2-constant-K}); in the rank-one cases an additional
argument is needed, which is short unless
$\psi_{yyyy}(0,0)=\psi_{xyyy}(0,0)=0$. If
$\psi_{yyyy}(0,0)=\psi_{xyyy}(0,0)=0$, integrating the compatibility
equations over one period shows that $\mathcal K$ is constant
(Lemma~\ref{lem:B2-quartic}(a),(b) when the transverse Hessian
vanishes, and the beginning of the proof of
Proposition~\ref{prop:B7-elastic} in the rank-one case); when the
transverse Hessian vanishes, this ends the proof by
Lemma~\ref{lem:B2-constant-K}(c). In all other cases the constancy of
$\mathcal K$ is proved algebraically. At a point where $r'\neq0$ we pass
to formal Taylor series in $s$. Assuming that $r$ and $Y=rt$ are algebraically
independent, we expand at $Y=\infty$; the possible leading behaviours of
$\mathcal K$ reduce to three, and each is excluded by comparing
coefficients, using that the derivative of an algebraic function has no
residue and using relations between averages, over a period, of the
real functions on $\gamma$ (Section~\ref{sec:B3}). Hence $\mathcal K$ is
algebraic over $\C(r)$, and it is constant because it has no pole on
the resulting algebraic curve (Section~\ref{sec:B4}). In the rank-one
case with $\psi_{yyyy}(0,0)=\psi_{xyyy}(0,0)=0$
(Section~\ref{sec:B7}), the constancy of $\mathcal K$ does not force
constant curvature, and the rest of the argument is analytic: an energy
estimate on the surface $\{x=0\}$, which contains $\gamma$, compares the
unit field with an explicit solution $\Phi$ of
$\Phi_y=\Phi\times\Phi_{ss}$, the equation for the unit tangent of a
curve that moves by the vortex filament equation (defined in
Section~\ref{sec:B7}), and shows that $\psi$ would have critical points
off $\gamma$ unless the curvature of $\gamma$ is constant.

\parhead{Standing assumptions}
Throughout Sections~\ref{sec:degenerate} and~\ref{sec:mixed} the
equilibrium is normalised as in Section~\ref{sec:setting-coordinates},
$(s,x,y)$ are the coordinates of Proposition~\ref{prop:coordinates}
with the choices (i) and (ii) made there, and $a_0=0$. Adding a constant
to $\psi$ affects none of the conditions of
Definition~\ref{def:qs-equilibrium}, so we assume $\psi=0$ on $\gamma$.
Since $\psi$ is basic (Lemma~\ref{lem:setting-basic}), it is a function
of $(x,y)$ alone, and it has a local extremum at $(0,0)$ by
Proposition~\ref{prop:axis}(a). On $\gamma$ we have $\ell=\mu=C=1$,
$e=\partial_s$, and, because $\alpha_y\equiv0$ and $\alpha_x(0,0)=0$,
also $P_x=\partial_x$ and $P_y=\partial_y$; moreover $P_y=\partial_y$ on
the whole tube.

\begin{notation}[Notation for Sections~\ref{sec:degenerate}
and~\ref{sec:mixed}]\label{not:degenerate}
We write $e$ for the unit field $b$ (Section~\ref{sec:setting-coordinates})
and $r=\kappa^2$. Several of the letters below have other meanings in
Sections~\ref{sec:nondeg-reduction} and~\ref{sec:nondeg-curves}, where
they are declared anew.
\begin{enumerate}[label=\textup{(\alph*)}]
\item \emph{Constants.} $a=\psi_{xx}(0,0)$, which is the constant $c_0$
  of Proposition~\ref{prop:coordinates}, and
  \[
    \psi_3=\psi_{xxx},\quad D=\psi_{xxy},\quad f=\psi_{xyy},\quad
    d=\psi_{xxxy},\quad h=\psi_{xxyy},\quad g_1=\psi_{xyyy},\quad
    g=\psi_{yyyy},
  \]
  all evaluated at $(0,0)$.
\item \emph{Fields on the tube.} $\tau$ is the Frenet torsion of the
  integral curves of $e$, so that $\nabla_eN=-\kappa e+\tau Z$; on
  $\gamma$ it is the torsion of $\gamma$. Further,
  $j=\langle\nabla_Ze,Z\rangle$; $w=e\cdot\curl e$, which equals
  $C\Theta$ by \eqref{eq:setting-frame1}; $t=2\tau-w$; and
  $E=r+4j^2+t^2$. We put $X_N=N/(\ell^2\kappa)$ and
  $X_Z=Z/(\ell^2\kappa)$; by \eqref{eq:setting-frame2},
  \[
    X_N=P_x-\sigma P_y,\qquad X_Z=\frac{P_y}{\ell^3r}.
  \]
\item \emph{Restriction to $\gamma$.} $W=w|_\gamma$, a constant because
  $w$ is basic (Lemma~\ref{lem:setting-basic}). Unless stated otherwise,
  a prime denotes $\dd/\dd s$ along $\gamma$, and for a function $F$ on
  the tube, $F_x$, $F_y$, $F_{xy},\dots$ denote partial derivatives
  restricted to $\gamma$; they are functions of $s$. Since $w$ is basic,
  the restrictions of $w_x$, $w_{xy}$ and $w_{yy}$ to $\gamma$ are
  constants, which we denote again by $w_x$, $w_{xy}$ and $w_{yy}$. The
  functions $G$, $Y_*$, $\mathcal K$, $M$, $I_*$, $J_*$
  and $V_*$ on $\gamma$ are defined in
  Proposition~\ref{prop:B1-compatibility}; in particular
  $\mathcal K=4(tj'-jt')+(r-2E)t$.
\item $\avg{F}$ is the average of a function $F$ on $\gamma$ over one
  period of $s$.
\end{enumerate}
Further symbols are introduced in the subsections where they are used.
\end{notation}

\begin{theorem}\label{thm:degenerate}
Let $(\Omega,B,p,u,\psi,\gamma)$ be a quasisymmetric equilibrium whose
magnetic axis is degenerate, $a_0=0$, and assume that
$\psi_{xyy}(0,0)=0$. Then $\gamma$ is a round circle.
\end{theorem}

The proof is assembled at the end of Section~\ref{sec:B7}. The case
$a=0$, that is, the zero-Hessian case of
Definition~\ref{def:setting-cases}, is
Proposition~\ref{prop:B2-zero-hessian}. The rank-one case $a\neq0$
splits according to $\psi_{yyyy}(0,0)$ and $\psi_{xyyy}(0,0)$ into
Propositions~\ref{prop:B5-rank-one}, \ref{prop:B6-mixed}
and~\ref{prop:B7-elastic}.

\subsection{The compatibility equations}\label{sec:B1}

This subsection treats every degenerate axis; no assumption on $f$ is
made. We write the vanishing of the Euclidean curvature tensor in the
orthonormal frame $(e,N,Z)$, expand the resulting identities to first
order in the transverse coordinates $x,y$, and restrict them, together
with their first derivatives in $x$ and $y$, to $\gamma$. The result is
a closed system of ordinary differential equations along $\gamma$ for
the curvature, the torsion and finitely many transverse quantities,
with derivatives of $\psi$ and $w$ at $(0,0)$ as coefficients
(Proposition~\ref{prop:B1-compatibility}). We call these relations the
\emph{compatibility equations}.

\begin{lemma}\label{lem:B1-jets}
\begin{enumerate}[label=\textup{(\alph*)}]
\item $\psi_{xy}(0,0)=\psi_{yy}(0,0)=\psi_{yyy}(0,0)=0$.
\item If $a=0$, all derivatives of $\psi$ of order at most three vanish
  at $(0,0)$; in particular $D=f=0$.
\item If $a\neq0$, then $a\,g\ge3f^2$.
\end{enumerate}
\end{lemma}

\begin{proof}
(a) $\psi_{yy}(0,0)=a_0=0$, and $\psi_{xy}(0,0)=0$ by
Proposition~\ref{prop:coordinates}(i). Then
$\psi(0,y)=\psi_{yyy}(0,0)\,y^3/6+O(y^4)$, and the extremum at $y=0$
forces $\psi_{yyy}(0,0)=0$.
(b) If also $a=0$, the Hessian of $\psi$ at $(0,0)$ vanishes, and the
first nonzero homogeneous term of the Taylor expansion of $\psi$ at an
extremum cannot have odd degree.
(c) Put $x=-fy^2/(2a)$. By (a), the terms $ax^2/2$ and $fxy^2/2$ of the
Taylor expansion of $\psi$ contribute $f^2y^4/(8a)-f^2y^4/(4a)$, the
quartic term $gy^4/24$ contributes itself, and all other terms are
$O(y^5)$; hence $\psi=\bigl(g/24-f^2/(8a)\bigr)y^4+O(y^5)$ on this
curve. Since $\psi$ has the sign of $a$ near $(0,0)$ on the $x$-axis
and has an extremum at $(0,0)$, $a\bigl(g/24-f^2/(8a)\bigr)\ge0$, that
is, $ag\ge3f^2$.
\end{proof}

When $a\neq0$, the pressure and $C$ are smooth functions of $\psi$ up to
the extremal value (Lemma~\ref{lem:B1-profile}). For $a=0$ the derivatives $w_y(0,0)$, $w_{xy}$ and $w_{yy}$ are kept as
constants.

\begin{lemma}\label{lem:B1-profile}
Assume $a\neq0$ and put $\epsilon=\sgn a$. Then $\epsilon\psi\ge0$ near
$\gamma$, and there are $\delta>0$ and functions
$\tilde p,\tilde C\in C^\infty([0,\delta))$ such that $p=\tilde
p(\epsilon\psi)$ and $C=\tilde C(\epsilon\psi)$ on a tube around
$\gamma$. On this tube
\begin{equation}\label{eq:B1-w-profile}
  \ell^2=1+2x-2\bigl(\tilde p(\epsilon\psi)-\tilde p(0)\bigr),\qquad
  w=-\epsilon\Bigl(\tilde C'(\epsilon\psi)
     +\frac{\tilde C(\epsilon\psi)\,\tilde p'(\epsilon\psi)}{\ell^2}\Bigr)
\end{equation}
(here $\tilde p'$ and $\tilde C'$ denote the derivatives of these
functions of one variable), so that $w$ is a smooth function of
$(\psi,x)$. In particular $w_y(0,0)=w_{xy}=w_{yy}=0$.
\end{lemma}

\begin{proof}
On the segment $\{s=s_0,\ y=0,\ |x|<\delta_0\}$ we have
$\epsilon\psi=|a|x^2/2+O(x^3)$, so $\epsilon\psi\ge0$ there, and
$\varsigma=\sgn(x)(\epsilon\psi)^{1/2}$ is a smooth coordinate on the
segment. The two points with coordinates $\pm\varsigma$ have the same
value of $\psi$. For $\varsigma\neq0$ this value is a regular value,
and the level set is connected by Proposition~\ref{prop:axis}(a). The
functions $p$ and $C$ are constant on connected regular level sets, by
Lemma~\ref{lem:setting-identities}(iv),(vi), since $u$ and $B$ span
the tangent planes of these level sets. Hence their restrictions to the
segment are even smooth functions $q(\varsigma)$. For such a function
$q$ put $\tilde q(z)=q(\sqrt z)$, $z\ge0$. Then
$\tilde q'(z)=q_1(\sqrt z)$ for $z>0$, with
$q_1(\varsigma)=q'(\varsigma)/(2\varsigma)
=\tfrac12\int_0^1q''(\vartheta\varsigma)\,\dd\vartheta$, which is again
smooth and even (here primes denote derivatives in $\varsigma$ for $q$
and in $z$ for $\tilde q$). By induction $\tilde q\in C^\infty([0,\delta))$,
with one-sided derivatives at $0$. Since $\psi$ has an extremum on
$\gamma$ and $\epsilon\psi\ge0$ on the segment, $\epsilon\psi\ge0$ on a
tube; every value of $\epsilon\psi$ in $[0,\delta)$ is taken on the
segment, and the corresponding level set is connected. This gives
$\tilde p$ and $\tilde C$.

Since $x=H-H|_\gamma$, $H=p+\ell^2/2$ and $\ell|_\gamma=1$, we have
$\ell^2=2(H-p)=1+2x-2(p-p|_\gamma)$, which is the formula for $\ell^2$.
As $e\cdot\curl e=B\cdot J/\ell^2$, Lemma~\ref{lem:setting-identities}(v)
reads $\nabla C=-w\nabla\psi-(C/\ell^2)\nabla p$. On the regular set we
have $\nabla C=\epsilon\tilde C'(\epsilon\psi)\nabla\psi$ and
$\nabla p=\epsilon\tilde p'(\epsilon\psi)\nabla\psi$ with
$\nabla\psi\neq0$; comparing the coefficients of $\nabla\psi$ gives the
formula for $w$, and it extends to the tube by continuity. Finally,
write $w=\Phi_w(\psi,x)$ with $\Phi_w$ smooth. Then
$w_y=(\partial_\psi\Phi_w)\psi_y$,
$w_{xy}=(\partial_x\partial_\psi\Phi_w+\psi_x\partial_\psi^2\Phi_w)\psi_y
+(\partial_\psi\Phi_w)\psi_{xy}$ and
$w_{yy}=(\partial_\psi^2\Phi_w)\psi_y^2+(\partial_\psi\Phi_w)\psi_{yy}$; here
$\psi_y$ vanishes at $(0,0)$ because $\dd\psi=0$ on $\gamma$, and
$\psi_{xy}$, $\psi_{yy}$ vanish there by Lemma~\ref{lem:B1-jets}(a).
\end{proof}

\begin{proposition}[Compatibility equations]\label{prop:B1-compatibility}
Assume $a_0=0$. Define, on $\gamma$,
\begin{gather*}
  G=2\sigma f-D,\quad Y_*=\tfrac12\bigl(E-r-W^2\bigr),\quad
  \mathcal K=4(tj'-jt')+(r-2E)t,\quad M=(X_NE)|_\gamma,\\
  I_*=1+\frac{-j'+3\tau^2-2W\tau+j^2}{r},\quad
  J_*=\frac{-\tau'-2j\tau}{r},\quad
  V_*=\frac{j'-\tau^2+j^2}{r}.
\end{gather*}
Then $w_y(0,0)=0$, and the following hold along $\gamma$:
\begin{gather}
  r'=2rj,\qquad \sigma'=-\frac tr-a,\qquad E'=rG;\label{eq:B1-axis}\\[2pt]
  \begin{gathered}
  r_y=-r\bigl(t'+2j(t+W)\bigr),\qquad
  j_y=-\tfrac12t''-(t+W)j'-jt'+f,\\
  t_y=2j''+4jj'-(t+W)t'+r',\qquad
  \sigma_y=2+\frac{-2j'+t(t+W)}{r},\\
  E_y=\mathcal K'+(2t-W)E'+8fj;
  \end{gathered}\label{eq:B1-y}\\[2pt]
  \begin{gathered}
  r_x=2rI_*+\sigma r_y,\qquad
  j_x=I_*'+j-tJ_*-G+\sigma j_y,\\
  t_x=2J_*'+2W-2tV_*-w_x+\sigma t_y,\\
  M=2rI_*+8j\bigl(I_*'+j-tJ_*-G\bigr)+2t\bigl(2J_*'+2W-2tV_*-w_x\bigr),\\
  \sigma_x'=-\frac{t_x}{r}-\frac f{r^2}+\frac tr\Bigl(4+\frac{r_x}r\Bigr)
     -a\sigma_y-\psi_3+2\sigma D-\sigma^2f;
  \end{gathered}\label{eq:B1-x}\\[2pt]
  \bigl(\mathcal K'+3trG+12fj\bigr)'
   =r\bigl(2\sigma g_1-\sigma^2g-h\bigr)-\frac{g}r
    +f\bigl(4r-2ar(t+W)-Y_*\bigr)+w_{yy};\label{eq:B1-fourth-y}\\[2pt]
  \begin{aligned}
  (M+\sigma E_y)'={}&(r_x+2r)G+r\bigl(2\sigma h-\sigma^2g_1-d\bigr)
    -\frac{g_1}r+(\sigma f-D)Y_*\\
   &+\frac fr\bigl(-5t'+6jt-2jW\bigr)
    +fr\bigl(3\sigma_x-\sigma\sigma_y\bigr)-aE_y+w_{xy}.
  \end{aligned}\label{eq:B1-fourth-x}
\end{gather}
If $a\neq0$, then $w_{xy}=w_{yy}=0$ by Lemma~\ref{lem:B1-profile}; if
$a=0$, then $D=f=G=0$ and $w_{xy},w_{yy}$ are two further constants.
\end{proposition}

Before the proof we record the normalisations that the equations allow.

\begin{lemma}\label{lem:B1-normalise}
\begin{enumerate}[label=\textup{(\alph*)}]
\item If $f=0$, then $D=0$ and $E$ is constant on $\gamma$.
\item A shear $y\mapsto y+\lambda x$ ($\lambda\in\R$), followed by a
  change $s\mapsto s+\phi(x,y)$ as in
  Proposition~\ref{prop:coordinates}(ii), gives coordinates with the
  same properties, in which $a$, $f$ and
  $\psi_{xy}(0,0)=\psi_{yy}(0,0)=\psi_{yyy}(0,0)=0$ are unchanged and
  \[
    D\mapsto D-2\lambda f,\qquad g_1\mapsto g_1-\lambda g,\qquad
    h\mapsto h-2\lambda g_1+\lambda^2g .
  \]
\item Consequently we may assume $D=0$ if $f\neq0$; $g_1=0$ if $f=0$
  and $g\neq0$; and $h=0$ if $f=g=0$ and $g_1\neq0$.
\end{enumerate}
\end{lemma}

\begin{proof}
(a) If $f=0$, then $G=-D$ and \eqref{eq:B1-axis} gives $E'=-rD$.
Integrating over a period and using $r>0$ gives $D=0$, and then $E'=0$.

(b) The shear preserves $x$ and $\dd x\wedge\dd y$, and the new
coordinate $y+\lambda x$ is again basic. In the new coordinates
$\partial_x$ becomes $\partial_x-\lambda\partial_y$ and $\partial_y$ is
unchanged. Hence the new value of $\psi_{xx}$ at $(0,0)$ is
$a-2\lambda\psi_{xy}+\lambda^2\psi_{yy}=a$, that of $\psi_{xy}$ is
$\psi_{xy}-\lambda\psi_{yy}=0$, those of $\psi_{yy}$ and $\psi_{yyy}$ are
unchanged, and that of $\psi_{xyy}$ is $f-\lambda\psi_{yyy}=f$, all
derivatives being taken at $(0,0)$. In the same way the new values of
$D$, $g_1$ and $h$ are $D-2\lambda f+\lambda^2\psi_{yyy}=D-2\lambda f$,
$g_1-\lambda g$ and $h-2\lambda g_1+\lambda^2g$. The change of $s$
restores $\alpha_y\equiv0$ and $\alpha_x(0,0)=0$.

(c) Take $\lambda=D/(2f)$ if $f\neq0$; $\lambda=g_1/g$ if $f=0$ and
$g\neq0$; and $\lambda=h/(2g_1)$ if $f=g=0$ and $g_1\neq0$.
\end{proof}

\begin{proof}[Proof of Proposition~\ref{prop:B1-compatibility}]
All partial derivatives are taken on the open tube and then restricted
to $\gamma$.

\emph{Step 1: the frame.}
Put $\delta=\divg e$, and define the functions $z$, $\lambda_N$,
$\lambda_Z$ by $\langle\nabla_Ze,N\rangle=-\tau-z$,
$\lambda_N=\langle\nabla_NN,Z\rangle$,
$\lambda_Z=\langle\nabla_ZN,Z\rangle$. In the orthonormal frame
$(e,N,Z)$ the covariant derivatives are
\[
\begin{array}{c|ccc}
 & e & N & Z\\ \hline
 \nabla_e & (0,\kappa,0) & (-\kappa,0,\tau) & (0,-\tau,0)\\
 \nabla_N & (0,\delta-j,w-\tau-z) & (j-\delta,0,\lambda_N)
          & (\tau+z-w,-\lambda_N,0)\\
 \nabla_Z & (0,-\tau-z,j) & (\tau+z,0,\lambda_Z) & (-j,-\lambda_Z,0)
\end{array}
\]
(components with respect to $(e,N,Z)$). The first row is the Frenet
system; the other entries follow from orthonormality and from
$\divg e=\langle\nabla_Ne,N\rangle+\langle\nabla_Ze,Z\rangle$ and
$e\cdot\curl e=\langle\nabla_Ne,Z\rangle-\langle\nabla_Ze,N\rangle$.
Since $[X,Y]=\nabla_XY-\nabla_YX$ and $t=2\tau-w$, the table gives
\[
  [e,N]=-\kappa e+(j-\delta)N+(t+z)Z,\qquad [e,Z]=zN-jZ .
\]

Let $L=\ell^{-2}$, and put
\[
  \Pi_{xx}=\psi_{xx}+\Theta\psi_x^2,\qquad
  \Pi_{xy}=\psi_{xy}+\Theta\psi_x\psi_y,\qquad
  \Pi_{yy}=\psi_{yy}+\Theta\psi_y^2,\qquad
  d_0=\frac{\Pi_{yy}\sigma-\Pi_{xy}}{\mu}.
\]
By \eqref{eq:setting-D}, $\mu e=\partial_s-\psi_yP_x+\psi_xP_y$. Using
$[\partial_s,P_x]=[\partial_s,P_y]=0$, $[P_x,P_y]=-\Theta\partial_s$ and
then replacing $\partial_s$ by $\mu e+\psi_yP_x-\psi_xP_y$, we find
\[
  [\mu e,P_y]=\Theta\psi_y\,\mu e+\Pi_{yy}P_x-\Pi_{xy}P_y,\qquad
  [\mu e,P_x]=\Theta\psi_x\,\mu e+\Pi_{xy}P_x-\Pi_{xx}P_y .
\]
Since $[e,P]=\mu^{-1}[\mu e,P]+(P\log\mu)\,e$ for $P=P_x,P_y$, and since
$P_y\log\mu=-\Theta\psi_y$ and $P_x\log\mu=-L-\Theta\psi_x$ by
\eqref{eq:setting-frame1}, this gives
\[
  [e,P_y]=\mu^{-1}(\Pi_{yy}P_x-\Pi_{xy}P_y),\qquad
  [e,P_x]=-Le+\mu^{-1}(\Pi_{xy}P_x-\Pi_{xx}P_y).
\]
We write $P_y=\ell\kappa Z$ and $P_x=X_N+\sigma P_y$. By the table,
$[e,P_y]=e(\ell\kappa)Z+\ell\kappa[e,Z]=\ell\kappa zN
+\bigl(e(\ell\kappa)-\ell\kappa j\bigr)Z$, while the formula above gives
$[e,P_y]=\mu^{-1}\Pi_{yy}X_N+d_0P_y
=\mu^{-1}\Pi_{yy}N/(\ell^2\kappa)+d_0\ell\kappa Z$. Comparing the
components along $N$ and $Z$, and using $\mu\ell^3\kappa^2=C\ell^2r$, we
obtain
\[
  z=\frac{\Pi_{yy}}{C\ell^2r},\qquad j=e\log(\ell\kappa)-d_0 .
\]
Since $\divg B=0$, we have $\delta=\divg(B/\ell)=-e\log\ell$. As
$\ell^2=2(H-p)$, $ep=0$ and $H=x+H|_\gamma$, we get
$e\log\ell=(ex)/\ell^2=-\psi_y/(\mu\ell^2)$, where $ex=-\psi_y/\mu$ by
\eqref{eq:setting-D}; hence $\delta=\psi_y/(\mu\ell^2)$. Consequently
$e\log\kappa=j+\delta+d_0$ and
$e\log(L/\kappa)=2\delta-(j+\delta+d_0)=\delta-j-d_0$. Since
$X_N=(L/\kappa)N$ and $X_Z=(L/\kappa)Z$, the brackets $[e,N]$ and
$[e,Z]$ computed above give
\begin{equation}\label{eq:B1-bracket}
  [e,X_N]=-Le-d_0X_N+(t+z)X_Z,\qquad
  [e,X_Z]=zX_N-(2j-\delta+d_0)X_Z .
\end{equation}
On the other hand, $[e,X_N]=[e,P_x]-(e\sigma)P_y-\sigma[e,P_y]$.
Substituting the formulas for $[e,P_x]$ and $[e,P_y]$ and
$P_x=X_N+\sigma P_y$, we obtain
\[
  [e,X_N]=-Le-d_0X_N
  -\Bigl(e\sigma+\frac{\Pi_{xx}-2\sigma\Pi_{xy}+\sigma^2\Pi_{yy}}{\mu}\Bigr)P_y .
\]
In the frame $(e,X_N,P_y)$ we compare the coefficients of $P_y$ with
those of the first identity in \eqref{eq:B1-bracket}, in which
$(t+z)X_Z=(t+z)P_y/(\ell^3r)$. Since
$\Pi_{xx}-2\sigma\Pi_{xy}+\sigma^2\Pi_{yy}
=\psi_{xx}-2\sigma\psi_{xy}+\sigma^2\psi_{yy}+\Theta(\psi_x-\sigma\psi_y)^2$,
this gives
\begin{equation}\label{eq:B1-sigma}
  e\sigma=-\frac{t+z}{\ell^3r}
   -\frac1\mu\Bigl(\psi_{xx}-2\sigma\psi_{xy}+\sigma^2\psi_{yy}
     +\Theta(\psi_x-\sigma\psi_y)^2\Bigr).
\end{equation}
Next, $[X_N,P_y]=[P_x-\sigma P_y,P_y]=-\Theta\partial_s+(P_y\sigma)P_y$.
We pair both sides with $Z$ on $\gamma$, where $\ell=L=1$ and
$\partial_s=e$. The right side gives $\sigma_y\kappa$. On the left,
$[X_N,P_y]=X_N(\ell\kappa)Z+\ell\kappa[X_N,Z]$ and
$\langle[X_N,Z],Z\rangle=-\langle\nabla_ZX_N,Z\rangle=-(L/\kappa)\lambda_Z$,
so the left side gives $X_N(\ell\kappa)-\lambda_Z$. Hence
$\sigma_y=\bigl(X_N\log(\ell\kappa)-\lambda_Z/\kappa\bigr)|_\gamma$.

The Euclidean curvature tensor vanishes. We compute
$R(X,Y)V=\nabla_X\nabla_YV-\nabla_Y\nabla_XV-\nabla_{[X,Y]}V$ for $X,Y,V$
in the frame, taking the covariant derivatives from the table and
$[X,Y]=\nabla_XY-\nabla_YX$. The components along $N$ of $R(e,N)e$ and
$R(e,Z)e$ give the formulas for $N\kappa$ and $Z\kappa$ below; their
components along $Z$ give those for $\kappa\lambda_N$ and
$\kappa\lambda_Z$; and the components along $Z$ of $R(e,Z)N$, $R(e,N)N$
and $R(N,Z)e$ give those for $Z\tau$, $N\tau$ and $Nj$. With
$\rho=ew+\delta w$ the result is
\begin{equation}\label{eq:B1-curvature}
\begin{aligned}
  N\kappa&=-ej+3\tau^2-2w\tau+j^2+r+e\delta-2\delta j+\delta^2
          +z(4\tau-w)+z^2,\\
  Z\kappa&=-e(\tau+z)-2j\tau-\delta z,\qquad
  \kappa\lambda_N=Z\kappa+\rho,\qquad
  \kappa\lambda_Z=ej-\tau^2+j^2+z(z-w),\\
  Z\tau&=e\lambda_Z+\kappa j+j\lambda_Z-z\lambda_N,\\
  N\tau&=e\lambda_N+\kappa(w-z)-(j-\delta)\lambda_N-(t+z)\lambda_Z,\\
  Nj&=Z(w-\tau-z)+(t+2z)\lambda_N-(2j-\delta)\lambda_Z .
\end{aligned}
\end{equation}
Put $\mathcal I=N\kappa/r$, $\mathcal J=Z\kappa/r$ and
$\mathcal V=\lambda_Z/\kappa$, so that
$\lambda_N/\kappa=\mathcal J+\rho/r$ by the formula for
$\kappa\lambda_N$; moreover $X_N\log\kappa=N\kappa/(\ell^2\kappa^2)
=L\mathcal I$ and $X_Z\log\kappa=L\mathcal J$. On $\gamma$ the functions
$\delta,z,d_0,\rho$ vanish (by Lemma~\ref{lem:B1-jets}(a) and since
$ew=\partial_sw=0$ there), hence so do $e\delta$ and $ez$, and
$\mathcal I,\mathcal J,\mathcal V$ restrict to $I_*,J_*,V_*$. Since
$\ell^2=1+2x-2(p-p|_\gamma)$ and $\dd p=0$ on $\gamma$
(Proposition~\ref{prop:axis}(b)), also $X_N\log\ell=X_Nx=1$ on
$\gamma$; in particular $\sigma_y=1+I_*-V_*$.

Applying $X_N$ to $j=e\log\kappa-\delta-d_0$ and using
$X_N(e\log\kappa)=e(X_N\log\kappa)-[e,X_N]\log\kappa$ together with
\eqref{eq:B1-bracket}, we get
\[
  X_Nj=e(L\mathcal I)+L(j+\delta+d_0)+d_0L\mathcal I
       -(t+z)L\mathcal J-X_N(\delta+d_0).
\]
On the other hand, substituting the formula for $Z\tau$ into that for
$Nj$ in \eqref{eq:B1-curvature} gives
$Nj=Z(w-z)-e\lambda_Z-\kappa j+(t+3z)\lambda_N-(3j-\delta)\lambda_Z$.
Dividing by $\ell^2\kappa$ and using $\lambda_Z=\kappa\mathcal V$,
$\lambda_N=\kappa(\mathcal J+\rho/r)$ and
$e\lambda_Z=\kappa\bigl(e\mathcal V+(j+\delta+d_0)\mathcal V\bigr)$, we get
\[
  X_Nj=X_Z(w-z)+L\bigl[-e\mathcal V-(4j+d_0)\mathcal V-j
       +(t+3z)(\mathcal J+\rho/r)\bigr].
\]
We equate the two expressions, divide by $L$, and use
$e(L\mathcal I)=L\,e\mathcal I+2L\delta\mathcal I$, which follows from
$eL=-2L\,e\log\ell=2L\delta$. This gives
\begin{equation}\label{eq:B1-contracted}
\begin{split}
  e(\mathcal I+\mathcal V)+2j+4j\mathcal V-2t\mathcal J
  ={}&L^{-1}\bigl[X_N(\delta+d_0)+X_Z(w-z)\bigr]-2\delta\mathcal I
     -\delta-d_0\\
  &-d_0(\mathcal I+\mathcal V)+4z\mathcal J+(t+3z)\rho/r .
\end{split}
\end{equation}

\emph{Step 2: first-order expansion.}
For $m\ge1$ we write $O_m$ for a function on the tube whose Taylor
coefficients in $(x,y)$ of degree less than $m$ vanish identically in
$s$. The derivation $e$ preserves each class $O_m$. Since $\dd p$ and
$\dd C$ vanish on $\gamma$ (Proposition~\ref{prop:axis}(b)), the formula
$\ell^2=1+2x-2(p-p|_\gamma)$ gives $\ell=1+x+O_2$; moreover $C=1+O_2$
and $\mu=C/\ell=1-x+O_2$. If $a\neq0$, Lemma~\ref{lem:B1-profile}
gives $w=\Phi_w(\psi,x)$ with $\Phi_w$ smooth; hence $w_y=O_2$ and, as
$e\psi=0$ and $ex=-\psi_y/\mu$,
$ew=(\partial_x\Phi_w)(\psi,x)\,ex=O_2$. If $a=0$, then $\dd\psi=O_3$ by
Lemma~\ref{lem:B1-jets}(b), and since $w$ is basic,
$ew=\mu^{-1}(-\psi_yP_xw+\psi_xP_yw)=O_3$; in this case we keep $w_y$.
In both cases Lemma~\ref{lem:B1-jets}(a) and $\dd\psi=0$ on $\gamma$
give $\psi_y=O_2$, $\psi_x=ax+O_2$, $\psi_{yy}=fx+O_2$ and
$\psi_{xy}=Dx+fy+O_2$. With
\eqref{eq:setting-D}, $P_y=\partial_y$, $\delta=\psi_y/(\mu\ell^2)$, the
formulas for $z$ and $d_0$ in Step~1, $\Pi_{yy}=\psi_{yy}+O_4$,
$\Pi_{xy}=\psi_{xy}+O_3$, $ex=O_2$ and $er=2r(j+\delta+d_0)$, this gives
\begin{equation}\label{eq:B1-first-order}
\begin{gathered}
  e=\mu^{-1}(\partial_s+ax\,\partial_y)+O_2,\qquad
  \delta=O_2,\qquad \rho=O_2,\\
  z=\frac{fx}r+O_2,\qquad ez=-2jz+O_2,\qquad
  d_0=(\sigma f-D)x-fy+O_2 .
\end{gathered}
\end{equation}
Let $\mathcal Y=2j^2+(t^2-w^2)/2$; its restriction to $\gamma$ is
$Y_*$. By \eqref{eq:B1-curvature} and $\tau=(t+w)/2$,
$\mathcal I+\mathcal V=1+(\mathcal Y+2tz)/r+O_2$. Substituting this and
the expressions for $\mathcal V$ and $\mathcal J$ from
\eqref{eq:B1-curvature} into \eqref{eq:B1-contracted}, multiplying by
$r$ and using $er=2r(j+d_0)+O_2$, we obtain
\begin{equation}\label{eq:B1-energy}
  eE=r\ell^2\bigl[X_N(\delta+d_0)+X_Z(w-z)\bigr]+d_0\mathcal Y
     +(8jt-4\,et)\,z+O_2 .
\end{equation}
In this computation $d_0$ and $z$ are of first order. The terms of order
zero of $r$ times the left side of \eqref{eq:B1-contracted} add up to
$2rj+8j\,ej+2t\,et$, which is $eE$ computed with $er=2rj$, because
$\tau=(t+w)/2$ and $ew=O_2$. The terms linear in $d_0$ come from the
right side of \eqref{eq:B1-contracted} and from $er=2r(j+d_0)+O_2$ in
$eE$ and in $e(\mathcal I+\mathcal V)$; they add up to
$-rd_0(1+\mathcal I+\mathcal V)+2d_0(\mathcal Y+r)=d_0\mathcal Y+O_2$.
The terms linear in $z$ add up to
$4zr\mathcal J-2z\,et+4jtz+4jwz-4t\,ez=(8jt-4\,et)z+O_2$.

\emph{Step 3: restriction to $\gamma$.}
Keep $\sigma$ and $r$ as functions on the tube, and write
$\sigma_x=P_x\sigma$, $\sigma_y=P_y\sigma$ also on the tube. Since
$\Theta\psi_y^2=O_4$, $\Theta\psi_x\psi_y=O_3$ and $\mu^{-1}=1+x+O_2$,
we have $\delta=\psi_y+O_3$ and $d_0=(1+x)(\psi_{yy}\sigma-\psi_{xy})+O_3$.
Applying $X_N=P_x-\sigma P_y$ gives
\[
\begin{aligned}
  X_N\delta&=\psi_{xy}-\sigma\psi_{yy}+O_2,\\
  X_Nd_0&=(\psi_{yy}\sigma-\psi_{xy})+(1+x)\bigl(2\sigma\psi_{xyy}
  -\sigma^2\psi_{yyy}-\psi_{xxy}+\psi_{yy}(\sigma_x-\sigma\sigma_y)\bigr)
  +O_2 .
\end{aligned}
\]
The first-order terms of $X_N\delta$ cancel against the first term of
$X_Nd_0$. We insert $\psi_{yy}=fx+O_2$, $\psi_{xyy}=f+hx+g_1y+O_2$,
$\psi_{yyy}=g_1x+gy+O_2$, $\psi_{xxy}=D+d\,x+hy+O_2$ (by
Lemma~\ref{lem:B1-jets}(a)) and the first-order Taylor expansion of
$\sigma$ in $(x,y)$. For the second formula below, note that
$r\ell^2X_Z=P_y/\ell=\partial_y/\ell$, so that
$r\ell^2X_Z(w-z)=(w_y-\partial_yz)/\ell$; from $z=\Pi_{yy}/(C\ell^2r)$,
$\Pi_{yy}=fx+\frac12(hx^2+2g_1xy+gy^2)+O_3$ and $C\ell^2=1+2x+O_2$ we
get $\partial_yz=(g_1x+gy)/r-(f\,r_y/r^2)\,x+O_2$. Altogether
\[
\begin{aligned}
  X_N(\delta+d_0)={}&G+x\Bigl(G+2\sigma h-\sigma^2g_1-d
      +f(3\sigma_x-\sigma\sigma_y)\Bigr)\\
    &+y\Bigl(2\sigma g_1-\sigma^2g-h+2f\sigma_y\Bigr)+O_2,\\
  r\ell^2X_Z(w-z)={}&\frac{w_y}{\ell}-\frac{g_1x+gy}{r}
      +\frac{f\,r_y}{r^2}\,x+O_2,
\end{aligned}
\]
where on the right $G=2\sigma f-D$, $\sigma$, $\sigma_x$, $\sigma_y$,
$r$ and $r_y$ are evaluated on $\gamma$.

On $\gamma$ we have $eE=E'$, $z=d_0=0$ and $\ell=1$, so restricting
\eqref{eq:B1-energy} to $\gamma$ gives
$E'=rG+w_y(0,0)$. If $a\neq0$, then $w_y(0,0)=0$ by
Lemma~\ref{lem:B1-profile}, and $E'=rG$. If $a=0$,
then $G=0$, so $E'=w_y(0,0)$ is constant; as $E$ is periodic,
$w_y(0,0)=0$, and again $E'=rG$. Hence in both cases
$w_y/\ell=w_{xy}\,x+w_{yy}\,y+O_2$. Restricting \eqref{eq:B1-sigma} and
$er=2r(j+\delta+d_0)$ to $\gamma$ gives the other two equations in
\eqref{eq:B1-axis}.

\emph{Step 4: transverse derivatives.}
We restrict the formulas of Step~1 to $\gamma$, where $\ell=L=1$,
$e=\partial_s$, $P_x=\partial_x$, $P_y=\partial_y$, the functions
$\delta,z,d_0,\rho$ vanish, $\kappa'=j\kappa$ and $\tau=(t+W)/2$.

\emph{The derivatives of $r$.} Since $P_yr=2\ell\kappa^2\,Z\kappa
=2\ell r^2\mathcal J$ and $X_Nr=2\kappa\,X_N\kappa=2Lr\mathcal I$, we
have on $\gamma$
\[
  r_y=2r^2J_*,\qquad r_x=X_Nr+\sigma r_y=2rI_*+\sigma r_y .
\]
As $rJ_*=-\tau'-2j\tau=-\frac12t'-j(t+W)$, these are the first formulas
in \eqref{eq:B1-y} and in \eqref{eq:B1-x}.

\emph{The derivatives of $j$.} By Step~1, $j=e\log\kappa-\delta-d_0$. On
$\gamma$ the bracket $[e,P_y]=\mu^{-1}(\Pi_{yy}P_x-\Pi_{xy}P_y)$
vanishes, since $\Pi_{yy}=\Pi_{xy}=0$ there, and $e$ is tangent to
$\gamma$; hence $P_y(e\log\kappa)=\bigl(P_y\log\kappa\bigr)'$ on
$\gamma$, and $P_y\log\kappa=\ell\,Z\kappa=\ell r\mathcal J$ restricts
to $rJ_*$. Moreover $P_y\delta=0$ and $P_yd_0=-f$ on $\gamma$, by
$\delta=\psi_y/(\mu\ell^2)$, $\psi_{yy}(0,0)=\psi_{yyy}(0,0)=0$ and
$\psi_{xyy}(0,0)=f$. Therefore
\[
  j_y=(rJ_*)'+f=\Bigl(\frac{r_y}{2r}\Bigr)'+f ,
\]
which is the second formula in \eqref{eq:B1-y}. On $\gamma$ the first
expression for $X_Nj$ in Step~1 reduces to
$X_Nj=I_*'+j-tJ_*-G$, because $eL=2L\delta$ vanishes there and
$X_N(\delta+d_0)=G$ on $\gamma$ by Step~3. Hence
$j_x=X_Nj+\sigma j_y$ is the second formula in \eqref{eq:B1-x}.

\emph{The derivatives of $t$.} On $\gamma$ we have
$\lambda_Z=\kappa V_*$ and $\lambda_N=\kappa J_*$, so the formulas for
$Z\tau$ and $N\tau$ in \eqref{eq:B1-curvature} reduce to
\begin{gather*}
  Z\tau=(\kappa V_*)'+\kappa j+j\kappa V_*=\kappa(V_*'+2jV_*+j),\\
  N\tau=(\kappa J_*)'+\kappa W-j\kappa J_*-t\kappa V_*
  =\kappa(J_*'+W-tV_*).
\end{gather*}
Since $t=2\tau-w$, $w_y(0,0)=0$ (Step~3) and $X_Nw=w_x$ on $\gamma$, we
obtain on $\gamma$
\[
  t_y=2\ell\kappa\,Z\tau=2r(V_*'+2jV_*+j),\qquad
  X_Nt=\frac{2N\tau}{\ell^2\kappa}-X_Nw=2J_*'+2W-2tV_*-w_x,
\]
and $t_x=X_Nt+\sigma t_y$. Substituting $\tau=(t+W)/2$ in $V_*$ and
$J_*$ gives the formulas for $t_y$ in \eqref{eq:B1-y} and for $t_x$ in
\eqref{eq:B1-x}.

\emph{The remaining formulas.} The formula for $\sigma_y$ was obtained
in Step~1. Next, $E_y=r_y+8jj_y+2tt_y$; substituting the formulas for
$r_y,j_y,t_y$, replacing $r'$ by $2rj$ and computing $\mathcal K'$ from
the definition of $\mathcal K$, we obtain the last formula in
\eqref{eq:B1-y}. Since $X_Nr=2rI_*$ on $\gamma$,
$M=X_NE=2rI_*+8j\,X_Nj+2t\,X_Nt$ is the formula for $M$ in
\eqref{eq:B1-x}. Finally, by \eqref{eq:B1-first-order} and
$\partial_x\mu^{-1}=1$ on $\gamma$, the derivative $\partial_x(e\sigma)$
restricts to $\sigma'+\sigma_x'+a\sigma_y$. On the other hand,
differentiating the right side of \eqref{eq:B1-sigma} with respect to
$x$ and restricting to $\gamma$, using $\ell=1+x+O_2$,
$\partial_xz=f/r$ and $\psi_{xy}=\psi_{yy}=0$ at $(0,0)$, gives
\[
  -\frac{t_x}r-\frac f{r^2}+\frac tr\Bigl(3+\frac{r_x}r\Bigr)-a-\psi_3
  +2\sigma D-\sigma^2f .
\]
Subtracting $\sigma'=-t/r-a$ and $a\sigma_y$ gives the formula for
$\sigma_x'$ in \eqref{eq:B1-x}. When $a=0$ these computations are
unchanged: $w$ enters only through $t=2\tau-w$, $w_y(0,0)=0$ and the
constant $w_x$, and $d_0,z$ are $O_2$.

\emph{Step 5: the fourth-order equations.}
Since $\psi_{xy}=\psi_{yy}=0$ at $(0,0)$ and
$\partial_y\mu^{-1}=0$ on $\gamma$, the derivative $\partial_y(eE)$
restricts to $(E_y)'$. Differentiating \eqref{eq:B1-energy} with
respect to $y$ and restricting to $\gamma$ therefore gives, by Step~3,
\[
  (E_y)'=r_yG+2rf\sigma_y+r\bigl(2\sigma g_1-\sigma^2g-h\bigr)
   -\frac{g}r-fY_*+w_{yy}.
\]
Here $r_yG$ comes from $\partial_yr$ (note that $\partial_y(\ell^2)=0$
on $\gamma$); the terms $2rf\sigma_y$ and
$r(2\sigma g_1-\sigma^2g-h)$ from the coefficient of $y$ in
$X_N(\delta+d_0)$; the terms $-g/r$ and $w_{yy}$ from
$r\ell^2X_Z(w-z)$; and $-fY_*$ from $\partial_yd_0=-f$. The term
$(8jt-4\,et)z$ does not contribute, because $\partial_yz=0$ on $\gamma$.
Now $E_y=\mathcal K'+(2t-W)E'+8fj$ by \eqref{eq:B1-y} and
$E'=rG$, so that
$(\mathcal K'+3trG+12fj)'=(E_y)'+\bigl((t+W)rG\bigr)'+4fj'$. By the
formula for $r_y$ and $r'=2rj$ we have
$r_yG+\bigl((t+W)rG\bigr)'=(t+W)rG'$, where $G'=2f\sigma'=-2f(t/r+a)$;
and by the formula for $\sigma_y$,
$2rf\sigma_y+4fj'=4rf+2ft(t+W)$. Adding these expressions gives
\eqref{eq:B1-fourth-y}. Similarly $\partial_x(eE)$ restricts to
$E'+E_x'+aE_y$, because $\partial_x\mu^{-1}=1$ and $\psi_{xx}=a$ on
$\gamma$. The $x$-derivative of the right-hand side of
\eqref{eq:B1-energy} restricts to
\[
  (r_x+3r)G+fr(3\sigma_x-\sigma\sigma_y)
  +r\bigl(2\sigma h-\sigma^2g_1-d\bigr)-\frac{g_1}r+(\sigma f-D)Y_*
  +\frac fr\bigl(-5t'+6jt-2jW\bigr)+w_{xy}.
\]
Here $(r_x+3r)G$ collects $r_xG$, the term $2rG$ coming from
$\partial_x(\ell^2)=2$, and the term $rG$ of the coefficient of $x$ in
$X_N(\delta+d_0)$; the term $(\sigma f-D)Y_*$ comes from
$\partial_xd_0=\sigma f-D$; and the term $f\,r_y/r^2$ of Step~3 and the
term $(8jt-4t')f/r$ coming from $(8jt-4\,et)z$ and $\partial_xz=f/r$
have been combined, by the formula for $r_y$, into
$(f/r)(-5t'+6jt-2jW)$. Since $E_x=P_xE=M+\sigma E_y$ on $\gamma$,
subtracting $E'=rG$ and $aE_y$ gives \eqref{eq:B1-fourth-x}.
\end{proof}

\begin{remark}[Verification]\label{rem:B1-certificate}
Certificate~\cert{sec05_degenerate/sec05_01_compatibility}
(Appendix~\ref{app:verification}) verifies the following identities.
The seven identities \eqref{eq:B1-curvature} follow from the table of
Step~1 and the vanishing of the curvature tensor. The brackets
\eqref{eq:B1-bracket} follow from the table and
$e\log\kappa=j+\delta+d_0$, $e\log\ell=-\delta$. The two expressions for
$X_Nj$ in Step~1, with $e(L\mathcal I)=L\,e\mathcal I+2L\delta\mathcal
I$, differ by $L$ times the difference of the two sides of
\eqref{eq:B1-contracted}. Substituting the expressions
\eqref{eq:B1-curvature} for $\mathcal I$, $\mathcal J$, $\mathcal V$,
together with $\delta=\rho=O_2$, $er=2r(j+d_0)+O_2$ and
$ez=-2jz+O_2$, into \eqref{eq:B1-contracted} gives \eqref{eq:B1-energy}.
The jets of $X_N(\delta+d_0)$ and $r\ell^2X_Zz$ in Step~3 follow from
the formulas for $\delta$, $d_0$, $z$, from $\ell=1+x+O_2$,
$\mu=1-x+O_2$, $C=1+O_2$, and from the Taylor polynomial of $\psi$ of
degree four. The formula for $\sigma_x'$ in \eqref{eq:B1-x} follows from
the $x$-derivative of \eqref{eq:B1-sigma}, as in Step~4. Finally,
\eqref{eq:B1-y}, together with the two derivatives of
\eqref{eq:B1-energy} computed in Step~5, gives the formula for $E_y$
and, for $a\neq0$, equations \eqref{eq:B1-fourth-y}
and~\eqref{eq:B1-fourth-x}.
\end{remark}

\subsection{Zero transverse Hessian}\label{sec:B2}

From now on until the end of Section~\ref{sec:degenerate} we assume
$f=\psi_{xyy}(0,0)=0$. By Lemma~\ref{lem:B1-normalise}(a), $D=0$ and
$E$ is constant on $\gamma$, and \eqref{eq:B1-axis}--\eqref{eq:B1-y}
reduce to
\begin{equation}\label{eq:B2-system}
  r+4j^2+t^2=E,\qquad \mathcal K=4(tj'-jt')+(r-2E)t,\qquad
  r'=2rj,\qquad E_y=\mathcal K' .
\end{equation}
Here $\mathcal K$ is a priori a function on $\gamma$. Since $r>0$ by
Proposition~\ref{prop:axis}(c) and $E-r=4j^2+t^2$, we have $0<r\le E$
on $\gamma$. Differentiating the first equation and using the third
gives $4jj'=-rj-tt'$; multiplying the second equation by $j$ and
substituting this yields
\begin{equation}\label{eq:B2-tprime}
  (E-r)\,t'=-j(\mathcal K+2Et).
\end{equation}
We first show that the axis is determined once $\mathcal K$ is
constant (Lemma~\ref{lem:B2-constant-K}); part~(b) of that lemma is
used again for $a\neq0$ in Section~\ref{sec:B7}. Then we treat the case
$a=0$, in which the transverse Hessian of $\psi$ on $\gamma$ vanishes
(Proposition~\ref{prop:B2-zero-hessian}).

\begin{lemma}\label{lem:B2-constant-K}
Assume $f=0$ and that $\mathcal K$ is constant on $\gamma$.
\begin{enumerate}[label=\textup{(\alph*)}]
\item If $r\equiv E$, then $\gamma$ is a round circle.
\item If $r\not\equiv E$, then $\{r=E\}$ is a finite subset of
  $\gamma$, and there are real constants $A_*,D_*$ such that on all of
  $\gamma$
  \begin{equation}\label{eq:B2-first-integral}
    t=A_*+\frac{D_*}r,\qquad \mathcal K=-2EA_*-2D_*,\qquad
    j'=-\frac r4+\frac{D_*t}{2r}.
  \end{equation}
\item If moreover $a=0$, then $r\equiv E$; hence $\gamma$ is a round
  circle.
\end{enumerate}
\end{lemma}

\begin{proof}
(a) If $r\equiv E$, then $j=t=0$, so $\kappa=\sqrt E$ and
$\tau=(t+W)/2=W/2$ are constant; apply Lemma~\ref{lem:setting-circle}.

(b) On a connected component of the open set $\{r<E\}\subset\gamma$,
the derivative of $r(\mathcal K+2Et)/(E-r)$, multiplied by $(E-r)^2$, is
\[
  r'(\mathcal K+2Et)(E-r)+2Er(E-r)t'+r(\mathcal K+2Et)r'
  =2rj(\mathcal K+2Et)\bigl((E-r)-E+r\bigr)=0,
\]
by $r'=2rj$ and \eqref{eq:B2-tprime}. Hence this function is a constant,
which we write $2D_*$, and solving for $t$ gives the first two
relations in \eqref{eq:B2-first-integral} with $A_*$ determined by
$\mathcal K=-2EA_*-2D_*$. At points with $j\neq0$ the third relation
follows from $4jj'=-rj-tt'$ and $t'=-2D_*j/r$. At points with $j=0$ we
have $t\neq0$, since $E-r=4j^2+t^2>0$, and the second equation of
\eqref{eq:B2-system} gives $4tj'=\mathcal K-(r-2E)t=-rt+2D_*t^2/r$,
because $E=r+t^2$ there.

Let $q$ be an endpoint of such a component. Then $r(q)=E$, hence
$j(q)=t(q)=0$, and by continuity $j'(q)=-E/4$, so
$r''(q)=2r'j+2rj'=-E^2/2<0$. Thus $q$ is a strict local maximum of $r$:
it is an isolated point of $\{r=E\}$, and $r<E$ on both sides of $q$.
On each adjacent component, $t=A_*+D_*/r$ gives $t''(q)=D_*/2$ and
$t(q)=0$ gives $A_*=-D_*/E$; so the constants of the two adjacent
components coincide. All endpoints satisfy $r=E$, $r'=0$ and
$r''=-E^2/2$; so does every accumulation point of endpoints, which
would therefore be an isolated point of $\{r=E\}$, a contradiction.
Hence there are finitely many endpoints, and $\{r<E\}$ has finitely many
components. A point of $\{r=E\}$ that is not an endpoint is not in the
closure of $\{r<E\}$, hence lies in the interior of $\{r=E\}$. This
interior is open, and it is closed because the endpoints are isolated in
$\{r=E\}$; since $r\not\equiv E$, it is empty. Therefore $\{r=E\}$
consists of the finitely many endpoints, the constants are the same on
all components, and \eqref{eq:B2-first-integral} holds on $\gamma$ by
continuity.

(c) If $a=0$, then $\sigma'=-t/r$ by \eqref{eq:B1-axis}. If
$r\not\equiv E$, then by (b)
\[
  \Bigl(j+\frac{D_*}2\sigma\Bigr)'=-\frac r4+\frac{D_*t}{2r}
   -\frac{D_*t}{2r}=-\frac r4<0
\]
on $\gamma$, which contradicts periodicity. Hence $r\equiv E$, and (a)
applies.
\end{proof}

\parhead{The case $a=0$}
For the rest of this subsection $a=0$. By Lemma~\ref{lem:B1-jets}(b)
all derivatives of $\psi$ of order at most three vanish at $(0,0)$. Let
$\psi^{(4)}$ be the homogeneous quartic part of the Taylor expansion of
$\psi$ at $(0,0)$, and put $k=\mathcal K'$.

\begin{lemma}\label{lem:B2-quartic}
Assume $a=0$. Then
\begin{equation}\label{eq:B2-fourth}
  k'=r\bigl(2\sigma g_1-\sigma^2g-h\bigr)-\frac gr+w_{yy},\qquad
  (M+\sigma k)'=r\bigl(2\sigma h-\sigma^2g_1-d\bigr)-\frac{g_1}r+w_{xy}.
\end{equation}
Moreover:
\begin{enumerate}[label=\textup{(\alph*)}]
\item if $\psi^{(4)}=0$ (in particular, if $\psi$ vanishes to infinite
  order on $\gamma$), then $\mathcal K$ is constant;
\item if $\psi^{(4)}\neq0$ and $g=0$, then $g_1=h=w_{yy}=0$ and
  $\mathcal K$ is constant;
\item if $g\neq0$, then after a shear as in
  Lemma~\ref{lem:B1-normalise} we have $g_1=0$ and
  \begin{equation}\label{eq:B2-w}
    w_y(0,0)=w_{xy}=0 .
  \end{equation}
\end{enumerate}
\end{lemma}

\begin{proof}
Equations \eqref{eq:B2-fourth} are \eqref{eq:B1-fourth-y} and
\eqref{eq:B1-fourth-x} with $f=D=G=a=0$ and $E_y=k$.

(a) If $\psi^{(4)}=0$, then $g_1=g=h=0$, and \eqref{eq:B2-fourth} gives
$k'=w_{yy}$, a constant. As $k$ is periodic, $w_{yy}=0$ and $k$ is
constant, and as $\mathcal K$ is periodic with $\mathcal K'=k$, we get
$k=0$.

Now let $\psi^{(4)}\neq0$. Choose $\epsilon\in\{\pm1\}$ with
$\chi=\epsilon\psi\ge0$ near $\gamma$, and let
$\chi^{(4)}=\epsilon\psi^{(4)}$; then $\chi^{(4)}\ge0$, being the lowest
nonzero homogeneous part of $\chi$. If $g=0$, then on the lines
$x=\vartheta y$ we have
$\chi^{(4)}=\epsilon\bigl(4g_1\vartheta+O(\vartheta^2)\bigr)y^4/24$, so
$g_1=0$. If $g\neq0$, we make $g_1=0$ by
Lemma~\ref{lem:B1-normalise}(c). In both cases $\psi^{(4)}$ and
$\chi^{(4)}$ denote the quartic parts after the shear.

On the regular set, $C$ and $p$ are functions of $\chi$, and as in the
proof of Lemma~\ref{lem:B1-profile},
\[
  w=-\epsilon\Bigl(C_\chi+\frac{C\,p_\chi}{\ell^2}\Bigr),
\]
where the subscript $\chi$ denotes the derivative of these functions of
one variable. Choose a direction $v=(v_1,v_2)$ with $v_1\neq0$ and
$\chi^{(4)}(v)>0$. On the line $(x,y)=\vartheta v$ we have
$\chi=\vartheta^4\bigl(\chi^{(4)}(v)+O(\vartheta)\bigr)$, so
$\varsigma=\sgn(\vartheta)\chi^{1/4}$ is a smooth coordinate on the line
near $0$, with $\dd\varsigma/\dd\vartheta=\chi^{(4)}(v)^{1/4}>0$ at
$\vartheta=0$. The two points with coordinates $\pm\varsigma$ have the
same value of $\psi$, hence lie on the same level set, which is
connected by Proposition~\ref{prop:axis}(a). Therefore the restrictions
of $C$ and $p$ to the line are smooth even functions of $\varsigma$, and
since $\varsigma^4=\epsilon\psi$ these functions do not depend on the
direction $v$. Write their Taylor coefficients as $C_i,p_i$ ($i$ even),
with $C_0=1$. Then
\[
  C_\chi=\frac{C_2}{2\varsigma^2}+C_4+\frac32C_6\varsigma^2
  +O(\varsigma^4),\qquad
  p_\chi=\frac{p_2}{2\varsigma^2}+p_4+\frac32p_6\varsigma^2
  +O(\varsigma^4),
\]
and, since $x=H-H|_\gamma$ and $H=p+\ell^2/2$ give
$\ell^2=1+2x-2(p-p|_\gamma)$, we have
$\ell^{-2}=1-2v_1\varsigma/\chi^{(4)}(v)^{1/4}+O(\varsigma^2)$ on the
line. Since $w$ is smooth, the coefficients of $\varsigma^{-2}$ and
$\varsigma^{-1}$ in its expansion vanish. These coefficients are
$-\epsilon(C_2+p_2)/2$ and $\epsilon p_2v_1/\chi^{(4)}(v)^{1/4}$; hence
$C_2+p_2=0$ and $p_2v_1=0$, so that $C_2=p_2=0$. Then $C=1+O(\varsigma^4)$
and $p-p|_\gamma=O(\varsigma^4)$, so $\ell^{-2}=1-2x+4x^2+O(\varsigma^3)$
on the line, and
\[
  w=-\epsilon(C_4+p_4)+2\epsilon p_4\,x
  -\epsilon\Bigl(4p_4x^2+\tfrac32(C_6+p_6)\varsigma^2\Bigr)
  +O(\varsigma^3).
\]
Since $\varsigma^2=\sqrt{\chi^{(4)}(x,y)}+O(\vartheta^3)$ on the line, the
Taylor polynomial of $w$ of degree two at $(0,0)$ is
\[
  W+2\epsilon p_4\,x+w^{(2)},\qquad
  w^{(2)}=-\epsilon\Bigl(4p_4x^2+\tfrac32(C_6+p_6)
  \sqrt{\chi^{(4)}(x,y)}\Bigr),
\]
first on every line with $v_1\neq0$ and $\chi^{(4)}(v)>0$, and then on
all lines by continuity, since a nonzero binary quartic form has only
finitely many zero directions. In particular $w_y(0,0)=0$.

(b) If $g=0$, then $\chi^{(4)}(0,1)=\epsilon g/24=0$, so
$w^{(2)}(0,1)=0$, that is, $w_{yy}=0$. Now \eqref{eq:B2-fourth} gives
$k'=-rh$; integrating over a period gives $h=0$, so $k$ is constant, and
$k=0$ as in (a).

(c) If $C_6+p_6=0$, then $w^{(2)}=-4\epsilon p_4x^2$ has no $xy$-term.
Otherwise $\sqrt{\chi^{(4)}}$ is a quadratic form, by the formula for
$w^{(2)}$; write it as $q_{11}x^2+2q_{12}xy+q_{22}y^2$. Its square
$\chi^{(4)}$ has $y^4$-coefficient $q_{22}^2=\epsilon g/24\neq0$ and
$xy^3$-coefficient $4q_{12}q_{22}=\epsilon g_1/6=0$, so $q_{12}=0$, and
again $w^{(2)}$ has no $xy$-term. Hence $w_{xy}=0$.
\end{proof}

\begin{lemma}\label{lem:B2-reduction}
Assume $a=0$, $g\neq0$ and $g_1=0$, as in
Lemma~\ref{lem:B2-quartic}(c), and write
\[
  P=E-r=4j^2+t^2,\quad Y=rt,\quad v=r'=2rj,
\]
\[
  \eta=4W-2w_x,\qquad n_0=E(W^2-E),\qquad m_0=\tfrac12(7E-3W^2).
\]
Then on $\gamma$
\begin{equation}\label{eq:B2-reduced}
  k'=-r(g\sigma^2+h)-\frac gr+w_{yy},\qquad (M+\sigma k)'=r(2h\sigma-d),
\end{equation}
and on every arc where $P\neq0$
\begin{gather}
  v^2=r^2P-Y^2,\qquad r'=v,\qquad
  Y'=-\frac{v(\mathcal K+2Y)}{2P},\qquad \sigma'=-\frac Y{r^2},
  \label{eq:B2-ode}\\
  M=m_0+\frac1r\Bigl(\eta Y+n_0-W\mathcal K
     +\frac{\mathcal K(\mathcal K+2Y)}{2P}\Bigr).\label{eq:B2-M}
\end{gather}
\end{lemma}

\begin{proof}
Equations \eqref{eq:B2-reduced} are \eqref{eq:B2-fourth} with $g_1=0$
and \eqref{eq:B2-w}. In \eqref{eq:B2-ode}, $v^2=4r^2j^2=r^2(P-t^2)
=r^2P-Y^2$; \eqref{eq:B2-tprime} gives $t'=-2j(\mathcal K+2Et)/(2P)$,
hence $Y'=vt+rt'=\frac v{2P}\bigl(2Pt-\mathcal K-2Et\bigr)
=-v(\mathcal K+2Y)/(2P)$, because $2Pt-2Et=-2rt=-2Y$; and
$\sigma'=-t/r=-Y/r^2$ by \eqref{eq:B1-axis} with $a=0$. For
\eqref{eq:B2-M}, \eqref{eq:B1-x} with $G=0$ gives
$M=2rI_*+8j(I_*'+j-tJ_*)+2t(2J_*'+2W-2tV_*-w_x)$. We expand $I_*$,
$J_*$, $V_*$ and their derivatives with $\tau=(t+W)/2$, and use
$P=4j^2+t^2$; the difference between the resulting expression and the
right-hand side of \eqref{eq:B2-M} is
\[
  -\frac{E''}r-\frac{2\,(4jj'+jr+tt')\,(-16j^3-4jj'+jr-4jt^2-tt')}{rP},
\]
which vanishes because $E'=2(rj+4jj'+tt')=0$.
\end{proof}

Certificate~\cert{sec05_degenerate/sec05_02_axis_identities} verifies
the following identities, in which $r'=2rj$, $E=r+4j^2+t^2$ and
$\mathcal K=4(tj'-jt')+(r-2E)t$, and $E'$ is not assumed to vanish:
$(E-r)t'+j(\mathcal K+2Et)-tE'/2=0$, which is \eqref{eq:B2-tprime} when
$E'=0$; for $f=0$, the formulas $r_y=2r^2J_*$, $j_y=(rJ_*)'$ and
$t_y=2r(V_*'+2jV_*+j)$ of Step~4 of the proof of
Proposition~\ref{prop:B1-compatibility} give
$E_y=r_y+8jj_y+2tt_y=\mathcal K'+(2t-W)E'$; the expression for $M$ in
\eqref{eq:B1-x} with $G=0$ differs from the right-hand side of
\eqref{eq:B2-M} by the quantity displayed in the proof of
Lemma~\ref{lem:B2-reduction}; and $2PY'+v(\mathcal K+2Y)-rtE'=0$, which
is the equation for $Y'$ in \eqref{eq:B2-ode} when $E'=0$.

\parhead{The formal setting}
Under the assumptions of Lemma~\ref{lem:B2-reduction} put
\begin{gather*}
  \Lambda=\mathcal K+2Y,\qquad
  \mathcal F=\eta Y+n_0-W\mathcal K+\frac{\mathcal K\Lambda}{2P},\qquad
  \mathcal B=\mathcal K+Y-WP-\frac{YP}r,\\
  \mathcal R=r\bigl(g\sigma^3+3h\sigma-d\bigr)+\frac{g\sigma}r-w_{yy}\sigma .
\end{gather*}
Expanding $(M+\sigma k)'=M'+\sigma'k+\sigma k'$ and substituting $k'$
from \eqref{eq:B2-reduced}, we get $M'+\sigma'k=\mathcal R$. By
\eqref{eq:B2-M}, $M=m_0+\mathcal F/r$. Using \eqref{eq:B2-ode} and
$P'=-v$ one finds
$\mathcal F'=-\eta v\Lambda/(2P)+\bigl((\mathcal K+Y)/P-W\bigr)k$; the
terms containing $\mathcal KY'$ and $\mathcal KP'$ cancel. We multiply
$M'+\sigma'k=\mathcal R$, with $M'=\mathcal F'/r-v\mathcal F/r^2$ and
$\sigma'=-Y/r^2$, by $rP$ and obtain
\begin{equation}\label{eq:B2-k}
  \mathcal B\,k=\frac{vP}r\Bigl(\mathcal F+\frac{\eta r\Lambda}{2P}\Bigr)
  +rP\mathcal R .
\end{equation}
Certificate~\cert{sec05_degenerate/sec05_02_axis_identities} verifies
that $rP(M'+\sigma'k)=\mathcal Bk-(vP/r)\bigl(\mathcal F+\eta
r\Lambda/(2P)\bigr)$ when $M=m_0+\mathcal F/r$ and $r'$, $Y'$, $\sigma'$
are given by \eqref{eq:B2-ode}; with $M'+\sigma'k=\mathcal R$ this is
\eqref{eq:B2-k}.

Let $s_0\in\gamma$ be a point with $r'(s_0)\neq0$. Then $j(s_0)\neq0$
and $P(s_0)>0$. Taking Taylor series at $s_0$ is a homomorphism of
differential rings from germs of smooth functions at $s_0$, with
$\dd/\dd s$, to $\C[[s-s_0]]$, with $\dd/\dd s$; every identity valid
near $s_0$ therefore holds for the Taylor series. We regard the series
of $r,Y,v,\mathcal K,k,\sigma,M,\ldots$ as elements of the differential
field $\C((s-s_0))$ and denote the derivation by a dot. Since $r$ has a
nonzero linear term, it is not constant, and hence it is transcendental
over the algebraically closed field $\C$. No convergence is used; we
return to the original functions only through the value of a
derivative at $s_0$. The real constants satisfy $E>0$ and $g\neq0$, and
integrating \eqref{eq:B2-reduced} over a period of the real periodic
functions gives
\begin{equation}\label{eq:B3-averages}
  w_{yy}=\avg{g(r\sigma^2+1/r)+hr},\qquad 0=\avg{r(2h\sigma-d)},\qquad
  0<r\le E,\quad r\not\equiv E .
\end{equation}
These are relations between real numbers and may be combined with the
formal arguments. By the \emph{formal setting at $s_0$} we mean the
differential field $\C((s-s_0))$ with the derivation $\dd/\dd s$, the
Taylor series at $s_0$ of the functions above, which satisfy
$\dot{\mathcal K}=k$, \eqref{eq:B2-reduced}, \eqref{eq:B2-ode},
\eqref{eq:B2-M}, \eqref{eq:B2-k} and $\dot M+\dot\sigma k=\mathcal R$,
and the real relations \eqref{eq:B3-averages}.

\begin{proposition}\label{prop:B2-zero-hessian}
If $a_0=0$, $\psi_{xx}(0,0)=0$ and $\psi_{xyy}(0,0)=0$, then $\gamma$ is a
round circle.
\end{proposition}

\begin{proof}
By Lemma~\ref{lem:B2-quartic}, either $\mathcal K$ is constant, and
Lemma~\ref{lem:B2-constant-K}(c) applies, or, after a shear, $g\neq0$,
$g_1=0$ and Lemma~\ref{lem:B2-reduction} applies. In the second case let
$s_0$ be a point with $r'(s_0)\neq0$, and work in the formal setting at
$s_0$. By Lemma~\ref{lem:B3-algebraic} below, $Y$ is algebraic over
$\C(r)$. By \eqref{eq:B2-ode}, $\dd Y/\dd r=\dot Y/v=-\Lambda/(2P)$, so
$\mathcal K=-2P\,\dd Y/\dd r-2Y$ is algebraic over $\C(r)$; so is $v$,
since $v^2=r^2P-Y^2$, and so is $k=v\,\dd\mathcal K/\dd r$. Finally
$\sigma$ is algebraic, because \eqref{eq:B2-k} is a cubic equation for
$\sigma$ with leading coefficient $gr^2P\neq0$. By
Lemma~\ref{lem:B4-constant} below, $\mathcal K$ is a constant of the
formal setting, that is, the Taylor series of $\mathcal K$ at $s_0$ is
constant.

This holds at every point where $r'\neq0$. On an open arc where $r$ is
constant we have $j=0$, so $t^2=E-r$ is constant, and $t$ and
$\mathcal K=(r-2E)t$ are constant there. Hence the formal Taylor series
of $\mathcal K$ is constant at every point of the open dense set
$\{r'\neq0\}\cup\interior\{r'=0\}$, and Lemma~\ref{lem:A2-pointwise},
applied to $\mathcal K$ as a periodic function of $s$, shows that
$\mathcal K$ is constant. Lemma~\ref{lem:B2-constant-K}(c) then shows
that $\gamma$ is a round circle.
\end{proof}

\subsection{Algebraic reduction}\label{sec:B3}

In this subsection we work in the formal setting at a point $s_0$ with
$r'(s_0)\neq0$, under the assumptions of Lemma~\ref{lem:B2-reduction}.
We prove:

\begin{lemma}\label{lem:B3-algebraic}
In the formal setting at $s_0$, $Y$ is algebraic over $\C(r)$.
\end{lemma}

Apart from the averages \eqref{eq:B3-averages}, the proof uses only
algebraic identities and formal differentiation. We argue by
contradiction and assume, until the end of the proof of
Lemma~\ref{lem:B3-algebraic}, that \emph{$r$ and $Y$ are algebraically
independent over $\C$.} Under this assumption we first show that
$\mathcal K$ and $\sigma$ are algebraic over $\C(r,Y)$
(Lemma~\ref{lem:B3-K-algebraic}). We then expand at $Y=\infty$: only
three leading behaviours of $\mathcal K$ are possible
(Lemma~\ref{lem:B3-trichotomy}), and each of them is excluded
(Lemmas~\ref{lem:B3-caseI}, \ref{lem:B3-caseII}
and~\ref{lem:B3-caseIII}). Throughout we write
\[
  \phi=-r(g\sigma^2+h)-\frac gr+w_{yy},
\]
so that $\dot k=\phi$ by \eqref{eq:B2-reduced}.

\parhead{Expansion rules}
Let $X$ be an element that is transcendental over the field generated
by the other independent elements under consideration. We expand at
$X=\infty$ in Puiseux series with coefficients in an algebraic closure
of the field of rational functions in those other elements
(Lemma~\ref{lem:A2-puiseux}). We write $\deg F$ for the largest
exponent of $X$ occurring in $F$, with $\deg0=-\infty$; $F\sim cX^q$
means that $cX^q$ is the leading term of $F$; $O(X^q)$ and $o(X^q)$
denote terms of degree $\le q$ and $<q$; none of this refers to
convergence. If $\lambda$ is the expansion parameter, the coefficient of
a power $\lambda^\beta$ (or of a power of $\lambda^{-1}$) in $F$ is called
the corresponding \emph{layer} of $F$; for $F=O(1)$, the coefficient of
$\lambda^0$ is called the \emph{constant layer} of $F$. Derivations act
termwise by Lemma~\ref{lem:A2-derivation},
and we may change the parameter to any $\lambda=cX+o(X)$ with $c\neq0$
(Lemma~\ref{lem:A2-reparam}). These rules are applied only to elements
already shown to be algebraic over the chosen base field. When the
coefficients are algebraic functions of $r$, a prime denotes
$\dd/\dd r$ acting on them; this convention is in force from now until
the end of Section~\ref{sec:B6}. We use repeatedly:
\begin{enumerate}[label=\textup{(\Roman*)}]
\item \emph{Residue rule.} If $F$ is algebraic over $\C(r)$ and $F'$ is
  rational, then $F'$ has zero residue at every finite point, since the
  derivative of a Puiseux series in $r-r_0$ has no term $(r-r_0)^{-1}$.
  Hence, if $F'$ has at most simple poles at finite points, then $F'$
  is a polynomial, and so is $F$. An algebraic function with zero
  derivative is constant (Lemma~\ref{lem:A2-one-variable}(a)).
\item \emph{Constant leading coefficients.} Let $\lambda=cY(1+o(1))$ be
  a parameter at $Y=\infty$ with $\mathcal D\lambda=o(\lambda)$, where
  $\mathcal D$ is a derivation acting on coefficients by $\partial_r$.
  If $F\sim F_*\lambda^\beta$, the coefficient of $\lambda^\beta$ in
  $\mathcal DF$ is $F_*'$. Hence if $\mathcal DF=o(\lambda^\beta)$, then
  $F_*$ is constant.
\end{enumerate}

\begin{lemma}\label{lem:B3-K-algebraic}
If $r$ and $Y$ are algebraically independent, then $\mathcal K$ and
$\sigma$ are algebraic over $\C(r,Y)$.
\end{lemma}

\begin{proof}
If $\mathcal K$ is algebraic over $\C(r,Y)$, so is $k=\dot{\mathcal
K}$, because $\dot r=v$ and $\dot Y$ are algebraic over $\C(r,Y,\mathcal
K)$ by \eqref{eq:B2-ode}; then \eqref{eq:B2-k}, a cubic equation for
$\sigma$ with leading coefficient $gr^2P\neq0$, shows that $\sigma$ is
algebraic. So it suffices to exclude that $r,Y,\mathcal K$ are
algebraically independent.

Assume they are. Then $\mathcal B\neq0$, and \eqref{eq:B2-k} reads
\[
  k=L_0+L_1\sigma+L_3\sigma^3,\qquad L_3=\frac{gr^2P}{\mathcal B},\qquad
  L_i\in\C(r,Y,v,\mathcal K).
\]
Differentiate this identity, substitute $\dot{\mathcal K}=k$,
\eqref{eq:B2-ode} and $\dot k=\phi$, and regard the result as a
polynomial in $\sigma$. Its term of degree six is
$(\partial_{\mathcal K}L_3)L_3\sigma^6$, with nonzero coefficient, so
$\sigma$ is algebraic over $\C(r,Y,\mathcal K)$.

Now expand at $\mathcal K=\infty$, with coefficients algebraic over
$\C(r,Y)$, and let $\sigma\sim\sigma_*\mathcal K^{d_\sigma}$; note
$\sigma\neq0$ because $\dot\sigma=-Y/r^2\neq0$. From \eqref{eq:B2-k},
\[
  L_0=\frac v{2r}\mathcal K+O(1),\qquad L_1=O(\mathcal K^{-1}),\qquad
  L_3=\frac{gr^2P}{\mathcal K}+O(\mathcal K^{-2}).
\]
If $d_\sigma>1$, then $\dot{\mathcal K}=k\sim gr^2P\sigma_*^3\mathcal
K^{3d_\sigma-1}$. In the chain rule
$\dot\sigma=v\,\partial_r\sigma+\dot Y\,\partial_Y\sigma
+k\,\partial_{\mathcal K}\sigma$ the last term has degree
$4d_\sigma-2$, which exceeds the bound $d_\sigma+1$ for the other two;
this contradicts $\dot\sigma=-Y/r^2$. Hence $d_\sigma\le1$.

Next differentiate $k=L_0+L_1\sigma+L_3\sigma^3$ directly in time,
substituting $\dot\sigma=-Y/r^2$. If $d_\sigma\le2/3$, the only term of
degree two comes from $\frac{\partial_Yv}{2r}\,\dot Y\,\mathcal K
=\frac Y{4rP}\mathcal K^2+O(\mathcal K)$; it exceeds the bound
$2d_\sigma$ for the degree of $\dot k=\phi$, a contradiction. If
$2/3<d_\sigma\le1$, the possible terms of highest degree are
\[
  \frac Y{4rP}\mathcal K^2\qquad\text{and}\qquad
  -g^2r^4P^2\sigma_*^6\mathcal K^{6d_\sigma-3},
\]
the second coming from $(\partial_{\mathcal K}L_3)L_3\sigma^6$; all
other terms have degree at most $3d_\sigma-1$ or come after the leading
term of $\sigma^6$. Since $\phi$ has degree at most $2d_\sigma$, the two
terms must cancel, which forces $d_\sigma=5/6$ and
$Y/(4rP)=g^2r^4P^2\sigma_*^6$. But for $d_\sigma=5/6$ we have
$4d_\sigma-2<d_\sigma+1$, so in the chain rule for $\dot\sigma$ the
only term of degree $d_\sigma+1$ is
$-\frac v{2P}(\partial_Y\sigma_*)\mathcal K^{d_\sigma+1}$; hence
$\partial_Y\sigma_*=0$, which is incompatible with
$\sigma_*^6=Y/(4g^2r^5P^3)$.
\end{proof}

By Lemma~\ref{lem:B3-K-algebraic}, $\mathcal K,\sigma,k$ are algebraic
over $\C(r,Y)$, and we expand at $Y=\infty$ with coefficients in
$\overline{\C(r)}$. We fix the square root $\iu$ of $-1$ by
\[
  v=\iu Y\Bigl(1-\frac{r^2P}{2Y^2}+O(Y^{-4})\Bigr),
\]
and use the derivation $\mathcal D=v^{-1}\,\dd/\dd s$. By
\eqref{eq:B2-reduced} and \eqref{eq:B2-ode},
\begin{equation}\label{eq:B3-derivation}
  \mathcal Dr=1,\quad
  \mathcal DY=-\frac{\Lambda}{2P},\quad
  \mathcal D\mathcal K=\frac kv,\quad
  \mathcal Dk=\frac\phi v,\quad
  \mathcal D\sigma=-\frac{Y}{r^2v}=\frac{\iu}{r^2}+O(Y^{-2}),\quad
  \mathcal D^2Y=-\frac k{2Pv};
\end{equation}
the last formula follows from $\mathcal DP=-1$. Let
$d_{\mathcal K}=\deg\mathcal K$ and $d_\sigma=\deg\sigma$. If
$\mathcal K$ or $k$ vanishes we set its degree equal to $-\infty$ and
all its coefficients equal to zero.

\begin{lemma}\label{lem:B3-trichotomy}
If $r$ and $Y$ are algebraically independent, then exactly one of the
following holds at $Y=\infty$:
\begin{equation}\label{eq:B3-cases}
  \text{(I)}\ \ \mathcal K=O(1),\qquad
  \text{(II)}\ \ \mathcal K\sim-2Y,\qquad
  \text{(III)}\ \ \mathcal K\sim-Y .
\end{equation}
Moreover $d_\sigma\ge0$, and $3d_\sigma\le\max(2,d_{\mathcal K}+2)$.
\end{lemma}

\begin{proof}
\emph{Step 1: $d_{\mathcal K}\le1$.} Suppose $d_{\mathcal K}>1$ and
$\mathcal K\sim AY^{d_{\mathcal K}}$. Then $\mathcal DY\sim
-AY^{d_{\mathcal K}}/(2P)$, and in
$\mathcal D\mathcal K=\partial_r\mathcal K+(\mathcal DY)\partial_Y\mathcal
K$ the second term, of degree $2d_{\mathcal K}-1>d_{\mathcal K}$,
dominates. Hence $k=v\mathcal D\mathcal K\sim-\iu d_{\mathcal K}\mathcal
K^2/(2P)$ has degree $2d_{\mathcal K}$, and in the same way $\dot k$
has degree $3d_{\mathcal K}$. If $d_\sigma>0$, the term
$(\mathcal DY)\partial_Y\sigma$ of $\mathcal D\sigma$ has degree
$d_{\mathcal K}+d_\sigma-1>d_\sigma$ and nonzero leading coefficient,
while $\partial_r\sigma$ has degree at most $d_\sigma$; so
$\mathcal D\sigma$ would have positive degree, contradicting
\eqref{eq:B3-derivation}. Hence $d_\sigma\le0$, and then $\phi$ has
degree at most $0<3d_{\mathcal K}$, a contradiction.

\emph{Step 2: auxiliary bounds.} Now $d_{\mathcal K}\le1$, so
$\mathcal DY=O(Y)$ and $\mathcal D$ does not raise degrees. Since
$\mathcal D\sigma$ has degree $0$, $d_\sigma\ge0$. By \eqref{eq:B2-M},
$\deg M\le\max(1,d_{\mathcal K}+1)$; also $\deg k\le d_{\mathcal K}+1$;
since $\dot M=v\mathcal DM$ and $\dot\sigma k=-Yk/r^2$, the left-hand
side of $\dot M+\dot\sigma k=\mathcal R$ has degree at most
$\max(2,d_{\mathcal K}+2)$. If $d_\sigma>0$ and
$\sigma\sim\sigma_*Y^{d_\sigma}$, then $\mathcal R\sim
rg\sigma_*^3Y^{3d_\sigma}$. This proves the last assertion.

\emph{Step 3: $0<d_{\mathcal K}<1$ is impossible.} Take $\lambda=Y/P$;
then $\mathcal D\lambda=-\mathcal K/(2P^2)=o(\lambda)$, and we write
$\mathcal K\sim A\lambda^{d_{\mathcal K}}$. By Step~2,
$2d_\sigma\le\frac23(d_{\mathcal K}+2)<d_{\mathcal K}+2$, so the
coefficient of $\lambda^{d_{\mathcal K}+2}$ in $\dot k=\phi$ vanishes.
As $v=\iu P\lambda+O(\lambda^{-1})$, this coefficient equals
$-P(PA')'$. Hence $PA'$ is a constant $c$, and $A'=c/(E-r)$ has zero
residue at $r=E$ by rule~(I) only if $c=0$; so $A$ is a nonzero
constant. Then $\mathcal D\mathcal K=o(\lambda^{d_{\mathcal K}})$,
$k=o(\lambda^{d_{\mathcal K}+1})$, and $M\sim A\lambda^{d_{\mathcal
K}+1}/r$, coming from $\mathcal K\Lambda/(2Pr)$ with $\Lambda\sim
2P\lambda$. Therefore $\dot M+\dot\sigma k$ has leading term
$-\iu PA\lambda^{d_{\mathcal K}+2}/r^2$. If $d_\sigma>0$, the leading
coefficient of $\sigma$ with respect to $\lambda$ is a nonzero constant
$\sigma_*$ by rule~(II), since $\mathcal D\sigma=O(1)$; so a term of
$\mathcal R$ of the same degree has coefficient $rg\sigma_*^3$, which
is not $-\iu PA/r^2$. If $d_\sigma=0$, then $\mathcal R=O(1)$. Either
way we reach a contradiction.

\emph{Step 4: $d_{\mathcal K}=1$.} Write $\mathcal K\sim AY$ with
$A\neq0$, and put
\[
  L=\frac{A+2}{2P},\qquad R=A'-AL .
\]
Terms of $\mathcal K$ of degree less than one contribute $o(Y)$ to
$\mathcal D\mathcal K$, so $\mathcal D\mathcal K=RY+o(Y)$ and
$k=\iu RY^2+o(Y^2)$. By Step~2, $d_\sigma\le1$, so $\deg\dot k=\deg
\phi\le2$; since the coefficient of $Y^3$ in $\dot k=v\mathcal Dk$ is
$-(R'-2LR)$, we get $R'=2LR$.

\emph{Case $R\neq0$.} Let $T=R^{-1/2}$. Then $T'=-LT$, $(AT)'=1/T$ and
$AT=-2PT'-2T$; differentiating the last identity and using the second
gives
\[
  TT''=-\frac1{2P}.
\]
Expand $T$ at $r=E$ in powers of $P=E-r$, with leading term $cP^\alpha$,
$c\neq0$. If $\alpha=0$, then $T''=-1/(2PT)$ has a nonzero term
$P^{-1}$, which is impossible, because the derivative of a Puiseux
series in $P$ has no term $P^{-1}$ (the fact behind rule~(I)). If
$\alpha=1$, then $T''$ comes only from terms $c_\beta P^{\beta}$ of $T$
with $\beta>1$, so $TT''=O(P^{\beta-1})$, where $\beta>1$ is the
smallest such exponent, or $TT''=0$; neither equals $-1/(2P)$. For other $\alpha$, comparing leading terms
gives $c^2\alpha(\alpha-1)=-\frac12$ and $2\alpha-2=-1$, so
$\alpha=\frac12$ and $c^2=2$. If $T\neq c\sqrt P$, let
$c_1P^{1/2+\delta}$ ($\delta>0$ rational) be the leading term of
$T-c\sqrt P$; the coefficient of $P^{\delta-1}$ in $TT''+1/(2P)$ is
$cc_1(\delta^2-\frac12)$, which cannot vanish. Hence $T=c\sqrt P$, and
$AT=-2PT'-2T$ gives $A=-1$: this is case~(III).

\emph{Case $R=0$.} Then $A'=A(A+2)/(2P)$. Either $A=-2$, which is
case~(II), or $PA/(A+2)$ has zero derivative and is therefore a
constant $c$, so that $A=2c/(P-c)$. If $c=0$, then $A=0$, which is
excluded. If $c\neq0$, take $\lambda=Y/(P-c)$. Since $\mathcal K+2Y
=2PY/(P-c)+o(Y)$, we have $\mathcal D\lambda=o(\lambda)$, and then
$\mathcal K\sim2c\lambda$, $k=o(\lambda^2)$ and $M\sim2c\lambda^2/r$.
The coefficient of $\lambda^3$ in $\dot M+\dot\sigma k$ is
$-2\iu c(P-c)/r^2\neq0$, whereas by rule~(II) the coefficient of
$\lambda^3$ in $\mathcal R$ is either $0$ or $rg\sigma_*^3$ with
$\sigma_*$ constant. This is a contradiction.

\emph{Step 5.} The remaining possibility $d_{\mathcal K}\le0$ is
case~(I).
\end{proof}

\begin{lemma}\label{lem:B3-caseI}
Case~\textup{(I)} of Lemma~\ref{lem:B3-trichotomy} does not occur.
\end{lemma}

\begin{proof}
Put $\lambda=\Lambda/(2P)$, so that $Y=P\lambda-\mathcal K/2$ and, by
\eqref{eq:B3-derivation}, $\mathcal D\lambda=k/(2Pv)$. Let
$d_k=\deg k$; since $\mathcal K=O(1)$, $d_k\le1$. We take coefficients
with respect to powers of $\lambda$; then $v\sim\iu P\lambda$ and
$\mathcal D\lambda=O(\lambda^{d_k-1})=o(\lambda)$.

\emph{Step 1: $d_\sigma=0$ and $d_k\le-1$.} Suppose $d_\sigma>0$. By
rule~(II), $\sigma\sim\sigma_*\lambda^{d_\sigma}$ with $\sigma_*$ a
nonzero constant. Since $\mathcal Dk=\phi/v$ has degree $2d_\sigma-1$
and $\mathcal D$ does not raise degrees, $d_k\ge2d_\sigma-1$. If
$d_k>2d_\sigma-1$, the leading coefficient $k_*$ of $k$ satisfies
$k_*'=0$, so it is a nonzero constant; comparing the coefficients of
$\lambda^{d_k-1}$ in $\mathcal D\mathcal K=k/v$ gives
$\bigl(\text{coefficient of }\lambda^{d_k-1}\text{ in }\mathcal
K\bigr)'=k_*/(\iu P)$, because $(\mathcal D\lambda)\partial_\lambda
\mathcal K$ has degree less than $d_k-1$. The right-hand side has a
nonzero simple pole at $r=E$, contradicting rule~(I). If
$d_k=2d_\sigma-1$, comparing the coefficients of $\lambda^{d_k}$ in
$\mathcal Dk=\phi/v$ gives $k_*'=-gr\sigma_*^2/(\iu P)$, again with a
nonzero simple pole. Hence $d_\sigma=0$. If $d_k>-1$, then, since
$\phi/v=O(\lambda^{-1})$, $k_*$ is again a nonzero constant, and the
first argument applies. So $d_k\le-1$.

\emph{Step 2: the constant layer.} Comparing the coefficients of
$\lambda^0$ in $\mathcal D\sigma$ gives $\sigma=c_*-\iu/r+o(1)$ with a
constant $c_*\in\C$. Put
\[
  Q=gc_*^2+h,\qquad J_0=w_{yy}+2\iu gc_* ,
\]
and write $F_{[\beta]}$ for the coefficient of $\lambda^{-\beta}$ in
$F$. The coefficient of $\lambda^0$ in $\phi$ is $-Qr+J_0$, so
\eqref{eq:B3-derivation} gives
\[
  k_{[1]}'=\frac{-Qr+J_0}{\iu P},\qquad
  \mathcal K_{[2]}'=\frac{k_{[1]}}{\iu P}.
\]
Both left-hand sides are derivatives of algebraic functions, so by
rule~(I) their residues at $r=E$ vanish. For the first this gives
$J_0=EQ$, and then $k_{[1]}'=Q/\iu$, so that $k_{[1]}=-\iu Qr$ plus a
constant; for the second it gives $k_{[1]}(E)=0$. Hence
\[
  J_0=EQ,\qquad k_{[1]}=\iu QP,\qquad \mathcal K_{[2]}=Qr+c_2
\]
with a constant $c_2$. Moreover $\mathcal D\mathcal K=O(\lambda^{-2})$,
so every $\mathcal K_{[\beta]}$ with $\beta<2$ is constant.

\emph{Step 3: comparison with $\mathcal R$.} Put $\tilde W=W+\eta/2$,
$\tilde{\mathcal K}=\mathcal K+\eta E$ and $A_0=n_0+\tilde W\eta E$.
Substituting $Y=P\lambda-\mathcal K/2$ and $\Lambda=2P\lambda$ into
\eqref{eq:B2-M} gives
\[
  M=m_0-\eta\lambda+\frac{\tilde{\mathcal K}(\lambda-\tilde W)+A_0}r,
\]
and, since $\dot\lambda=k/(2P)$, $\dot{\mathcal K}=k$ and $\dot r=v$,
\[
  \dot M+\dot\sigma k=-\frac v{r^2}\bigl[\tilde{\mathcal
  K}(\lambda-\tilde W)+A_0\bigr]
  +\Bigl(\frac{\lambda-\tilde W}r-\frac Y{r^2}-\frac\eta{2P}
     +\frac{\tilde{\mathcal K}}{2Pr}\Bigr)k .
\]
The second term is bounded because $d_k\le-1$, and $\mathcal R$ is
bounded because $\sigma$ is. Since $v\sim\iu P\lambda$, it follows that
$\tilde{\mathcal K}(\lambda-\tilde W)+A_0=O(\lambda^{-1})$; by Step~2
its coefficient of $\lambda^{-1}$ is $Qr+c_3$ with a constant $c_3$.
Using $v=\iu P\lambda-\iu\mathcal K/2+O(\lambda^{-1})$,
$k_{[1]}=\iu QP$ and $\lambda/r-Y/r^2=\lambda(2r-E)/r^2+O(1)$, the
coefficient of $\lambda^0$ in $\mathcal R=\dot M+\dot\sigma k$ gives
\[
  -\frac{\iu P(c_3+PQ)}{r^2}
  =r\bigl(gc_*^3+3hc_*-d\bigr)-w_{yy} c_*-3\iu Q+\frac{\iu J_0}r .
\]
Since $P=E-r$, the left side equals
$-\iu Q+\iu(c_3+2EQ)/r-\iu E(c_3+EQ)/r^2$. Comparing the coefficients of
$r^1$ and $r^0$ gives the first two relations in \eqref{eq:B3-caseI}
below; the third is $J_0=EQ$ from Step~2 (the coefficients of $r^{-1}$
and $r^{-2}$ give $c_3=J_0-2EQ=-EQ$, consistently):
\begin{equation}\label{eq:B3-caseI}
  gc_*^3+3hc_*-d=0,\qquad -w_{yy} c_*=2\iu Q,\qquad
  w_{yy}+2\iu gc_*=EQ .
\end{equation}

\emph{Step 4: reality.} Now we use that $g,h,d,w_{yy},E$ are real and
\eqref{eq:B3-averages}. Write $c_*=c_{\mathrm r}+\iu c_{\mathrm i}$ with
$c_{\mathrm r},c_{\mathrm i}\in\R$. If $w_{yy}=0$, then
\eqref{eq:B3-caseI} gives $Q=0$, then $c_*=0$ and $h=0$, and the first
relation in \eqref{eq:B3-averages} becomes $0=g\avg{r\sigma^2+1/r}$,
which is impossible since $r>0$ and $g\neq0$. So $w_{yy}\neq0$. Then
$c_{\mathrm i}\neq0$: otherwise the second relation in
\eqref{eq:B3-caseI}, with a real left side and an imaginary right side,
gives $c_*=0=Q$, and the third gives $w_{yy}=0$. Taking the imaginary
part of the first relation, the imaginary part of the second and the
real part of the third, we obtain successively
\[
  h=g\bigl(c_{\mathrm i}^2/3-c_{\mathrm r}^2\bigr),\qquad
  w_{yy}=\tfrac43gc_{\mathrm i},\qquad Ec_{\mathrm i}=1,
\]
and the real part of the second gives $c_{\mathrm r}=0$. Hence
$h/g=1/(3E^2)$ and $w_{yy}/g=4/(3E)$. The function
$z\mapsto z/(3E^2)+1/z$ is strictly decreasing on $(0,E]$ and takes the
value $4/(3E)$ at $z=E$. Since $0<r\le E$ and $r\not\equiv E$,
\eqref{eq:B3-averages} gives
\[
  \frac{w_{yy}}g=\Bigl\langle r\sigma^2+\frac r{3E^2}+\frac1r\Bigr\rangle
  >\frac4{3E},
\]
a contradiction.
\end{proof}

Certificate~\cert{sec05_degenerate/sec05_02_axis_identities} verifies
the following identities used in this proof: $\dot\lambda=k/(2P)$ for
$\lambda=\Lambda/(2P)$, when $\dot r$, $\dot Y$ and $\dot{\mathcal K}$ are
given by \eqref{eq:B2-ode} and $\dot{\mathcal K}=k$; the expression for
$M$ in Step~3; and, for $\sigma=c_*-\iu/r$, the identities
$\phi=-Qr+J_0$ and
$\mathcal R=r(gc_*^3+3hc_*-d)-w_{yy} c_*-3\iu Q+\iu J_0/r$.

\begin{lemma}\label{lem:B3-caseII}
Case~\textup{(II)} of Lemma~\ref{lem:B3-trichotomy} does not occur.
\end{lemma}

\begin{proof}
Put
\[
  \lambda=-\frac{\mathcal K}2,\qquad \mathcal U=\frac{Y-\lambda}P,
  \qquad\text{so that}\qquad Y=\lambda+P\,\mathcal U,\quad
  \mathcal D\lambda=-\frac k{2v},\quad \mathcal D\,\mathcal U=\frac
  k{2Pv}.
\]
Since $\mathcal K\sim-2Y$, we have $\mathcal U=o(\lambda)$,
$v\sim\iu\lambda$, and $k=o(\lambda^2)$ (here $R=0$ in Step~4 of the
proof of Lemma~\ref{lem:B3-trichotomy}). Formula \eqref{eq:B2-M}
becomes
\begin{equation}\label{eq:B3-M-II}
  M=m_0+\frac{(\eta+2W-2\,\mathcal U)\lambda+n_0+\eta P\,\mathcal U}r .
\end{equation}
Let $d_k=\deg k$.

\emph{Step 1: $\sigma$ is bounded.} Suppose $d_\sigma>0$. By
\eqref{eq:B3-M-II} and $k=o(\lambda^2)$, $\mathcal R=o(\lambda^3)$, so
$d_\sigma<1$, and $\sigma\sim\sigma_*\lambda^{d_\sigma}$ with
$\sigma_*$ a nonzero constant by rule~(II). As in Step~1 of the proof of
Lemma~\ref{lem:B3-caseI}, $d_k\ge2d_\sigma-1$. If $d_k>2d_\sigma-1$, the
leading coefficient of $k$ is a nonzero constant $k_*$, and the
coefficient of $\lambda^{d_k-1}$ in $\mathcal D\,\mathcal U=k/(2Pv)$
forces a coefficient of $\mathcal U$ to have derivative
$k_*/(2\iu P)$ (the term $(\mathcal D\lambda)\partial_\lambda\mathcal U$
does not contribute, since $\partial_\lambda\mathcal U=o(1)$),
contradicting rule~(I). Hence $d_k=2d_\sigma-1$, so
$\mathcal D\,\mathcal U=O(\lambda^{2d_\sigma-2})$ and all coefficients of
$\mathcal U$ of degree greater than $2d_\sigma-2$ are constant. Write
$\dot M=v\,\partial_rM-\frac k2\partial_\lambda M$. Since
$\mathcal U=o(\lambda)$, the second term has degree less than
$2d_\sigma$, whereas $\dot\sigma k=-Yk/r^2$ has degree exactly
$2d_\sigma$. Hence $\mathcal R\sim rg\sigma_*^3\lambda^{3d_\sigma}$
forces the leading term of $\partial_rM$ to have degree $3d_\sigma-1$
and coefficient $rg\sigma_*^3/\iu$. But by \eqref{eq:B3-M-II} this
coefficient involves only the coefficients of $\mathcal U$ of degrees
$3d_\sigma-2$ and $3d_\sigma-1$, which are constant, and the constants
$\eta+2W$ and $n_0$; so it is a constant multiple of $r^{-2}$, a
contradiction. Therefore $d_\sigma=0$. If $d_k>-1$, then, since
$\phi/v=O(\lambda^{-1})$, $k_*$ is a nonzero constant, and the
coefficient of $\lambda^{d_k-1}$ in $\mathcal D\,\mathcal U=k/(2Pv)$
contradicts rule~(I) as above; hence $d_k\le-1$.

\emph{Step 2: the constant layer.} Put $\zeta=1/\lambda$ and let a
subscript $j$ denote the coefficient of $\zeta^j$ ($j$ rational). From
$v^2=r^2P-Y^2$,
\[
  v=\iu\zeta^{-1}\hat v,\qquad
  \hat v=1+P\,\mathcal U\zeta-\tfrac12r^2P\zeta^2+o(\zeta^2),\qquad
  \mathcal D\zeta=\frac{k\zeta^3}{2\iu\hat v}=O(\zeta^4);
\]
here only $\mathcal U=o(\zeta^{-1})$ is needed for the remainder. Since
$\mathcal D\,\mathcal U=O(\zeta^2)$, the coefficients $\mathcal U_j$
with $j<2$ are constant. As $\mathcal R=O(1)$, $\dot\sigma k=O(1)$ and
$\dot\zeta\,\partial_\zeta M=o(1)$, we get $\partial_rM=O(\zeta)$. By
\eqref{eq:B3-M-II} the coefficient of $\zeta^{j-1}$ in $\partial_rM$ is
a constant multiple of $r^{-2}$ determined by $\mathcal U_j$ and
$\mathcal U_{j-1}$. If $\mathcal U$ had a term of negative degree in
$\zeta$, its lowest one would produce, through $-2\,\mathcal U/(r\zeta)$,
a nonzero term of $\partial_rM$ of degree less than $1$, which is
impossible. Comparing the coefficients of $\zeta^{-1}$ and $\zeta^0$,
and excluding successively the exponents $0<j<1$ and $1<j<2$, we
obtain
\[
  \mathcal U=\mathcal U_0+\mathcal U_1\zeta+O(\zeta^2),\qquad
  \mathcal U_0=\tfrac12(\eta+2W),\qquad
  \mathcal U_1=\tfrac12\bigl(n_0+\eta E\,\mathcal U_0\bigr),
\]
and therefore $\hat v_1=P\,\mathcal U_0$ and
$\hat v_2=P\,\mathcal U_1-r^2P/2$.

As in Lemma~\ref{lem:B3-caseI}, $\sigma_0=c_*-\iu/r$, and we use the
same constants $Q$ and $J_0$. By \eqref{eq:B3-derivation},
\[
  k_1'=\frac{-Qr+J_0}{\iu},\qquad \mathcal U_2'=\frac{k_1}{2\iu P}.
\]
The first identity makes $k_1$ a polynomial, and the second, with
rule~(I), requires $k_1(E)=0$. Hence
\[
  k_1=\iu P\Bigl[J_0-\frac{(r+E)Q}2\Bigr],\qquad
  \mathcal U_2=\frac{J_0r}2-\frac{EQr}4-\frac{Qr^2}8+\mathrm{const}.
\]
Write $M=\sum_jM_j\zeta^j$. By \eqref{eq:B3-M-II} and the form of
$\mathcal U$ just obtained, $M$ has no terms of negative degree,
$M_j=(-2\,\mathcal U_{j+1}+\eta P\,\mathcal U_j)/r$ for $j>0$, and
$M_0=m_0-\eta\,\mathcal U_0$ does not depend on $r$. Since
$\dot M=v\,\partial_rM+\dot\zeta\,\partial_\zeta M$ with
$v=\iu\zeta^{-1}\hat v$ and $\dot\zeta=v\,\mathcal D\zeta=O(\zeta^3)$,
and since $\dot\sigma k=-Yk/r^2$ with $Y=\zeta^{-1}(1+P\,\mathcal U\zeta)$,
comparing the coefficients of $\zeta^0$ in
$\dot M+\dot\sigma k=\mathcal R$ gives
\[
  \iu\Bigl(\frac{-2\,\mathcal U_2+\eta P\,\mathcal U_1}r\Bigr)'
  -\frac{k_1}{r^2}
  =r\bigl(gc_*^3+3hc_*-d\bigr)-w_{yy} c_*-3\iu Q+\frac{\iu J_0}r .
\]
By the formulas for $\mathcal U_2$ and $k_1$, the first term on the left
differs from $\iu Q/4$, and $-k_1/r^2$ differs from
$-\iu Q/2+\iu J_0/r$, by constant multiples of $r^{-2}$. Hence the
left-hand side equals $-\iu Q/4+\iu J_0/r+c/r^2$ for a constant $c$, and
comparing the coefficients of $r^1$ and $r^0$ gives
\begin{equation}\label{eq:B3-caseII}
  gc_*^3+3hc_*-d=0,\qquad -w_{yy} c_*=\frac{11\iu Q}4 .
\end{equation}
Suppose $Q=0=w_{yy}$. Then $h=-gc_*^2$ and $d=2hc_*$, and $c_*$ is real
(if $h=0$ then $c_*=0$; otherwise $c_*=d/(2h)$). The second relation in
\eqref{eq:B3-averages} gives $h\avg{r(\sigma-c_*)}=0$, and substituting
into the first relation gives
\[
  0=g\Bigl\langle r(\sigma-c_*)^2+\frac1r\Bigr\rangle,
\]
a contradiction. Hence either $Q\neq0$, or $Q=0$ and $w_{yy}\neq0$; in
the latter case \eqref{eq:B3-caseII} gives $c_*=h=d=0$ and
$J_0=w_{yy}$.

\emph{Step 3: the top degree in $r$ of the $\zeta^2$-layer.} Let $m=2$
if $Q\neq0$ and $m=1$ if $Q=0\neq w_{yy}$. Then the polynomial $k_1$ has
leading term $c_mr^m$, with
\[
  c_2=\tfrac12\iu Q\quad(m=2),\qquad c_1=-\iu J_0\quad(m=1).
\]
For a polynomial in $r$ we write $\deg_r$ for its degree, and
$F\sim_r cr^n$ if $cr^n$ is its term of highest degree. From
$\mathcal D\sigma=\iu/r^2+\frac12\iu P\zeta^2+o(\zeta^2)$, the
coefficients $\sigma_j$ with $0<j<2$ are constant and
$\sigma_2=\iu(Er/2-r^2/4)+\mathrm{const}$. Since
$\phi_j=-gr\bigl(2\sigma_0\sigma_j+\sum_{0<\alpha<j}\sigma_\alpha
\sigma_{j-\alpha}\bigr)$ for $j=1,2$, and $\sigma_0=-\iu/r$ if $m=1$,
we have $\phi_0=-Qr+J_0$, $\deg_r\phi_1\le1$ and $\deg_r\phi_2\le m+1$;
products of terms with fractional exponents do not raise these bounds.
Comparing coefficients in $\mathcal Dk=\zeta\phi/(\iu\hat v)$ and
$\mathcal D\,\mathcal U=\zeta k/(2\iu P\hat v)$ gives
\begin{equation}\label{eq:B3-transport-II}
\begin{aligned}
  k_2'&=\frac{\phi_1-\hat v_1\phi_0}{\iu},\qquad
  k_3'=\frac{\phi_2-\hat v_1\phi_1+(\hat v_1^2-\hat v_2)\phi_0}{\iu},\\
  \mathcal U_3'&=\frac{k_2-\hat v_1k_1}{2\iu P},\qquad
  \mathcal U_4'=\frac{k_3-\hat v_1k_2+(\hat v_1^2-\hat v_2)k_1}{2\iu P}
     -\frac{k_1\,\mathcal U_1}{2\iu},
\end{aligned}
\end{equation}
where the last term comes from $(\mathcal D\zeta)\partial_\zeta\mathcal
U$. Since $\hat v$ has no terms with fractional exponents up to order
two, \eqref{eq:B3-transport-II} omits no product of fractional powers.
Thus $k_2'$ and $k_3'$ are polynomials, hence so are $k_2$ and $k_3$;
and $\mathcal U_3',\mathcal U_4'$ have at most a simple pole at $r=E$,
so by rule~(I) $\mathcal U_3,\mathcal U_4$ are polynomials. We have
$\hat v_2\sim_rr^3/2$, $\deg_r\hat v_1\le1$ and $\deg_r\phi_0=m-1$, and
$\phi_0=\iu k_1'$. Hence the leading terms come from
$k_3'\sim_r-\hat v_2\phi_0/\iu=-\hat v_2k_1'$,
$\mathcal U_2'\sim_rk_1/(-2\iu r)$ and
$\mathcal U_4'\sim_r(k_3-\hat v_2k_1)/(-2\iu r)$, all other terms in
\eqref{eq:B3-transport-II} having lower degree in $r$, and we obtain,
line by line,
\begin{gather*}
  \deg_rk_2,\ \deg_r\mathcal U_3\le m+1,\qquad
  k_3\sim_r-\frac{mc_m}{2(m+3)}r^{m+3},\\
  \mathcal U_2\sim_r-\frac{c_m}{2\iu m}r^m,\qquad
  \mathcal U_4\sim_r\frac{c_m(2m+3)}{4\iu(m+3)^2}r^{m+3}.
\end{gather*}
Now compare the coefficients of $\zeta^2$ in $\dot M+\dot\sigma k
=\mathcal R$. Since $\dot\zeta=O(\zeta^3)$, $M$ has no terms of negative
degree and $M_0$ does not depend on $r$, the left-hand side gives
\[
  \iu\bigl(M_3'+\hat v_1M_2'+\hat v_2M_1'\bigr)
  -\frac{k_3+P\,\mathcal U_0k_2+P\,\mathcal U_1k_1}{r^2}.
\]
Its coefficient of $r^{m+1}$ comes from $\iu M_3'$, $\iu\hat v_2M_1'$
and $-k_3/r^2$, and equals
\[
  c_m\Bigl[-\frac{(2m+3)(m+2)}{2(m+3)^2}+\frac{m-1}{2m}
  +\frac m{2(m+3)}\Bigr]
  =\begin{cases}-\frac{11}{200}\iu Q,&m=2,\\[2pt]
    \frac{11}{32}\iu J_0,&m=1.\end{cases}
\]
On the right-hand side the coefficient of $r^{m+1}$ comes from
$3rQ\sigma_2$ if $m=2$, giving $-\frac34\iu Q$, and from
$-w_{yy}\sigma_2$ if $m=1$, giving $\frac14\iu J_0$; all other terms,
including the products of fractional powers, have lower degree in $r$.
In both cases this is a contradiction.
\end{proof}

Certificate~\cert{sec05_degenerate/sec05_02_axis_identities} verifies
the following identities used in this proof: $\mathcal D\,\mathcal
U=k/(2Pv)$ for $\mathcal U=(Y+\mathcal K/2)/P$; the form
\eqref{eq:B3-M-II} of $M$; $k_1'=(-Qr+J_0)/\iu$ and
$\mathcal U_2'=k_1/(2\iu P)$ for the polynomials $k_1$ and $\mathcal U_2$
of Step~2 (with the constant in $\mathcal U_2$ taken to be zero); the
constancy of $r^2\bigl(\iu(-2\,\mathcal U_2/r)'-k_1/r^2+\iu Q/4
-\iu J_0/r\bigr)$, which gives the left-hand side of the comparison of
the coefficients of $\zeta^0$; and the two leading coefficients of
Step~3: for $k_1=c_mr^m$ and $\hat v_2=r^3/2$, with the monomials $k_3$,
$\mathcal U_2$, $\mathcal U_4$ defined by $k_3'=-\hat v_2k_1'$,
$\mathcal U_2'=k_1/(-2\iu r)$ and
$\mathcal U_4'=(k_3-\hat v_2k_1)/(-2\iu r)$, and with
$M_1=-2\,\mathcal U_2/r$ and $M_3=-2\,\mathcal U_4/r$, the expression
$\iu(M_3'+\hat v_2M_1')-k_3/r^2$ equals $-\frac{11}{200}\iu Qr^3$ for
$m=2$ and $\frac{11}{32}\iu J_0r^2$ for $m=1$.

\begin{lemma}\label{lem:B3-caseIII}
Case~\textup{(III)} of Lemma~\ref{lem:B3-trichotomy} does not occur.
\end{lemma}

\begin{proof}
Here $A=-1$ in Step~4 of the proof of Lemma~\ref{lem:B3-trichotomy}, so
$R=1/(2P)$ and $k\sim\iu Y^2/(2P)$. Put $\lambda^2=2k/\iu$ and choose
$\lambda\sim Y/\sqrt P$. Since $\mathcal D(\lambda^2)=2\phi/(\iu v)$
and $d_\sigma\ge0$, \eqref{eq:B3-derivation} gives
\begin{equation}\label{eq:B3-caseIII}
  \mathcal D\lambda=O(\lambda^{2d_\sigma-2}),\qquad
  \mathcal D^2Y=-\frac{\lambda^2}{4PY}\Bigl(1+\frac{r^2P}{2Y^2}
  +O(Y^{-4})\Bigr).
\end{equation}

\emph{Step 1.} We show $Y=\sqrt P\,\lambda+O(\lambda^{n_*})$ with
$n_*=\max(-1,2d_\sigma-2)$. Otherwise let $\vartheta_1(r)\lambda^\alpha$,
$n_*<\alpha<1$, be the first correction. The terms involving
$\mathcal D\lambda$ and $\mathcal D^2\lambda$ are
$O(\lambda^{2d_\sigma-2})$ and do not contribute to the coefficient of
$\lambda^\alpha$ in \eqref{eq:B3-caseIII}. On the left,
$\partial_r^2(\sqrt P\,\lambda)=-\lambda/(4P^{3/2})$ equals the leading
term of the right side, and the next term of the right side is
$\vartheta_1\lambda^\alpha/(4P^2)$. The coefficient of $\lambda^\alpha$
therefore gives $\vartheta_1''-\vartheta_1/(4P^2)=0$. At $P=0$ the
leading exponent $\beta$ of $\vartheta_1$ would satisfy
$\beta(\beta-1)=\frac14$, i.e. $\beta=(1\pm\sqrt2)/2$, which is not
rational. This is impossible for a Puiseux series.

\emph{Step 2.} From $\mathcal K+Y=-2P\,\mathcal DY-Y=O(\lambda^{n_*})$
and $\mathcal K\Lambda=(\mathcal K+Y)^2-Y^2$ we get
\[
  M=m_0-\frac{\lambda^2}{2r}+(\eta+W)\frac{\sqrt P}r\lambda
    +O\bigl(\lambda^{\max(0,2d_\sigma-1)}\bigr).
\]
The time derivative of $-\lambda^2/(2r)$ plus $\dot\sigma
k=-\iu Y\lambda^2/(2r^2)$ equals
\[
  \frac{(v-\iu Y)\lambda^2}{2r^2}-\frac{\lambda\dot\lambda}r
  =O\bigl(\lambda^{\max(1,2d_\sigma)}\bigr).
\]
By Lemma~\ref{lem:B3-trichotomy}, $d_\sigma\le1$, so
$\dot M+\dot\sigma k=O(\lambda^2)$ and $\mathcal R=\dot M+\dot\sigma k$
gives $3d_\sigma\le2$. If $d_\sigma>0$, the leading coefficient
$\sigma_*$ of $\sigma$ is constant by rule~(II). Since
$v\sim\iu\sqrt P\,\lambda$ and
$(\sqrt P/r)'=(r-2E)/(2\sqrt P\,r^2)$, the coefficient of $\lambda^2$ in
$\dot M+\dot\sigma k$ comes from the time derivative of
$(\eta+W)(\sqrt P/r)\lambda$ and equals $\iu(\eta+W)(r-2E)/(2r^2)$.
Comparing the coefficients of $\lambda^2$,
\[
  \iu(\eta+W)\frac{r-2E}{2r^2}=
  \begin{cases} rg\sigma_*^3,& d_\sigma=\frac23,\\ 0,& d_\sigma<\frac23.
  \end{cases}
\]
Hence $\eta+W=0$ and $d_\sigma<\frac23$. Then
$\dot M+\dot\sigma k=O(\lambda^{\max(1,2d_\sigma)})$, so
$3d_\sigma\le\max(1,2d_\sigma)$, that is, $d_\sigma\le\frac13$.

\emph{Step 3.} Write $Y=\sqrt P\,\lambda+\vartheta_2/\lambda
+o(\lambda^{-1})$. Since $2d_\sigma-2<-1$, the terms involving
$\mathcal D\lambda$ do not contribute to the coefficient of
$\lambda^{-1}$ in \eqref{eq:B3-caseIII}. That coefficient is
$\vartheta_2''$ on the left, and
$\vartheta_2/(4P^2)-r^2/(8P^{3/2})$ on the right, because
$1/Y=(\sqrt P\lambda)^{-1}\bigl(1-\vartheta_2/(\sqrt P\lambda^2)
+o(\lambda^{-2})\bigr)$ and $r^2P/(2Y^2)=r^2/(2\lambda^2)+o(\lambda^{-2})$.
Hence
\[
  \vartheta_2''-\frac{\vartheta_2}{4P^2}=-\frac{r^2}{8P^{3/2}},\qquad
  \vartheta_2=\sqrt P\Bigl(\frac{E^2}4+\frac{EP}2-\frac{P^2}{28}\Bigr);
\]
the displayed function is a solution, and it is the only algebraic one,
because by Step~1 the homogeneous equation has no nonzero algebraic
solution. Now $\eta+W=0$, $\mathcal K+Y=O(\lambda^{-1})$ and
$\mathcal K\Lambda/(2P)=-Y^2/(2P)+O(\lambda^{-2})
=-\lambda^2/2-\vartheta_2/\sqrt P+o(1)$, so that
\[
  M=m_0-\frac{\lambda^2}{2r}+\frac{n_0-\vartheta_2/\sqrt P}r+o(1).
\]
Since $v-\iu Y\sim-\iu r^2P/(2Y)$, the first term in the display of
Step~2 contributes $-\iu\sqrt P/4$ to the coefficient of $\lambda$ in
$\dot M+\dot\sigma k$, and the second term is $O(\lambda^{2d_\sigma})$
with $2d_\sigma<1$; the time derivative of
$(n_0-\vartheta_2/\sqrt P)/r$ contributes
$\iu\sqrt P\bigl((n_0-\vartheta_2/\sqrt P)/r\bigr)'$. Hence this
coefficient is
\[
  \iu\sqrt P\Bigl(\Bigl(\frac{n_0-\vartheta_2/\sqrt P}r\Bigr)'
  -\frac14\Bigr)
  =\iu\sqrt P\Bigl(-\frac{n_0-5E^2/7}{r^2}-\frac3{14}\Bigr).
\]
This coefficient is nonzero, and it is not of the form $rg\sigma_*^3$.
Hence $\mathcal R$ cannot match it, whether $d_\sigma<\frac13$ (then
$\mathcal R$ has no term of degree one) or $d_\sigma=\frac13$.
\end{proof}

Certificate~\cert{sec05_degenerate/sec05_02_axis_identities} verifies,
for the function $\vartheta_2$ of Step~3, the identities
\[
  \vartheta_2''-\frac{\vartheta_2}{4P^2}=-\frac{r^2}{8P^{3/2}},\qquad
  \Bigl(\frac{n_0-\vartheta_2/\sqrt P}r\Bigr)'-\frac14
  =-\frac{n_0-5E^2/7}{r^2}-\frac3{14}.
\]

\begin{proof}[Proof of Lemma~\ref{lem:B3-algebraic}]
If $r$ and $Y$ were algebraically independent,
Lemma~\ref{lem:B3-trichotomy} would leave only the cases (I)--(III),
which are excluded by Lemmas~\ref{lem:B3-caseI}, \ref{lem:B3-caseII}
and~\ref{lem:B3-caseIII}. Hence $r$ and $Y$ are algebraically dependent,
and since $r$ is transcendental over $\C$, $Y$ is algebraic over
$\C(r)$.
\end{proof}

\subsection{The algebraic curve}\label{sec:B4}

We keep the formal setting of Section~\ref{sec:B3}.

\begin{lemma}\label{lem:B4-constant}
In the formal setting at $s_0$, suppose that $Y$, and hence
$\mathcal K$, $v$, $k$ and $\sigma$, are algebraic over $\C(r)$. Then
$\mathcal K$ is constant.
\end{lemma}

All local branches below are expanded in Puiseux series
(Lemma~\ref{lem:A2-puiseux}), and we use rule~(I) of
Section~\ref{sec:B3}. In terms of $t=Y/r$ and $\Upsilon=v/r=2j$,
\eqref{eq:B2-ode} and \eqref{eq:B2-system} give
\begin{equation}\label{eq:B4-r}
  \dot F=v\frac{\dd F}{\dd r},\qquad v=r\Upsilon,\qquad
  \Upsilon^2=E-r-t^2,\qquad
  \mathcal K=-2(E-r)r\frac{\dd t}{\dd r}-2Et,\qquad
  \frac{\dd\sigma}{\dd r}=-\frac t{r^2\Upsilon}.
\end{equation}
We show, for every $r_0\in\C$, for $r_0=\infty$ and for every branch
over $r_0$, that $\mathcal K$ has no pole. Recall that
$\ddot{\mathcal K}=\dot k=\phi$ and
$(M+\sigma k)^{\boldsymbol\cdot}=r(2h\sigma-d)$ by
\eqref{eq:B2-reduced}.

\begin{proof}
\emph{Step 1: finite points $r_0\neq0$.} Let $\varrho=r-r_0$. Suppose
first that $t\sim T\varrho^{-\alpha}$ with $\alpha>0$. Then $\Upsilon$
has a pole of the same order, $\dd\sigma/\dd r$ is bounded, and so
$\sigma$ is bounded. If $r_0\neq E$, \eqref{eq:B4-r} shows that
$\mathcal K$ has a pole of order $\alpha+1$; if $r_0=E$, then
$\mathcal K\sim-2E(\alpha+1)T\varrho^{-\alpha}$. In both cases each
application of $v\,\dd/\dd r$ raises the pole order by $\alpha+1>0$, so
$\ddot{\mathcal K}$ is unbounded, whereas $\phi$ is bounded. Suppose now
that $t$ is bounded; then so is $\Upsilon$; let
$\Upsilon\sim\Upsilon_0\varrho^\lambda$. If $0\le\lambda<1$, then
$\dd\sigma/\dd r=O(\varrho^{-\lambda})$, so $\sigma$ is bounded and
$\phi$ is bounded; since $v\,\dd/\dd r$ raises pole orders by
$1-\lambda>0$, $\mathcal K$ has no pole. If $\lambda\ge1$, then
$(t^2)'=-1-2\Upsilon\Upsilon'$ is bounded. If $t(r_0)\neq0$, then $t'$ is
bounded; if $t(r_0)=0$, then $E-r_0=\Upsilon^2+t^2\to0$, so $r_0=E$,
$t=O(\varrho^{1/2})$ and $(E-r)t'$ is bounded. In both cases
$\mathcal K$ is bounded.

\emph{Step 2: the point $r_0=0$.} If $t$ is bounded, so is
$r\,\dd t/\dd r$, hence $\mathcal K$. Otherwise
\[
  t\sim Tr^{-\alpha},\qquad \Upsilon\sim\Upsilon_0r^{-\alpha},\qquad
  \alpha>0,\qquad \Upsilon_0^2=-T^2,
\]
and \eqref{eq:B4-r} gives $\sigma\sim(T/\Upsilon_0)/r$. If $\alpha\neq1$,
put $\mathcal K_0=2E(\alpha-1)T\neq0$; then
\[
  \mathcal K\sim\mathcal K_0r^{-\alpha},\qquad
  k\sim-\alpha\Upsilon_0\mathcal K_0r^{-2\alpha},
\]
and by \eqref{eq:B2-M} the leading term of $M$ is
$\mathcal K_0^2r^{-1-2\alpha}/(2E)$, so that
\[
  M+\sigma k\sim\Bigl(\frac{\mathcal K_0^2}{2E}-\alpha T\mathcal
  K_0\Bigr)r^{-1-2\alpha}=-T\mathcal K_0\,r^{-1-2\alpha}.
\]
Then $(M+\sigma k)^{\boldsymbol\cdot}$ has a pole, whereas
$r(2h\sigma-d)$ is bounded: a contradiction. If $\alpha=1$, then $v$
tends to a nonzero constant. From $\Upsilon^2=E-r-t^2$ we get
$t/\Upsilon=T/\Upsilon_0+O(r^2)$, hence $\sigma=(T/\Upsilon_0)/r+O(1)$.
Since $(T/\Upsilon_0)^2=-1$, the terms $r^{-1}$ in
$\phi=-rg\sigma^2-g/r+\dots$ cancel, so $\ddot{\mathcal K}$ is bounded;
as $v\,\dd/\dd r$ raises pole orders by one, $\mathcal K$ is bounded.

\emph{Step 3: the point $r_0=\infty$.} Here we expand in powers of
$r^{-1/N}$, and the \emph{degree} of an element is the largest exponent
of $r$ occurring in it, as in Section~\ref{sec:B3} with $X=r$. If $F$
has nonzero degree $\beta$, then $v\,\dd F/\dd r$ has degree
$\beta+\deg v-1$. Suppose
first that $t$ is bounded. Then $\Upsilon\sim\Upsilon_0\sqrt r$ and
$\dd\sigma/\dd r=O(r^{-5/2})$, so $\sigma$ is bounded. If $\mathcal K$
had positive degree $\alpha$, then $\ddot{\mathcal K}$ would have
degree $\alpha+1>1$, contradicting \eqref{eq:B2-reduced}. Now let
$t\sim Tr^\alpha$ with $\alpha>0$. By \eqref{eq:B4-r},
$\mathcal K\sim2\alpha Tr^{\alpha+1}$. Unless $\alpha=\frac12$ and
$T^2=-1$, $\Upsilon$ has degree $\max(\alpha,\frac12)$ and
$\dd\sigma/\dd r=O(r^{-2})$, so $\sigma$ is bounded and
$\ddot{\mathcal K}$ has degree greater than one, a contradiction.

It remains to treat $\alpha=\frac12$, $T^2=-1$. Write
$\Upsilon\sim\Upsilon_0r^\lambda$ with $\lambda<\frac12$. Then
\[
  \mathcal K\sim Tr^{3/2},\qquad k\sim\tfrac32T\Upsilon_0r^{3/2+\lambda}.
\]
If $\lambda=-\frac12$, then $\dd\sigma/\dd r$ has a nonzero term
$r^{-1}$, which is impossible for the derivative of a Puiseux series.
If $\lambda<-\frac12$, then $\sigma$ has a pole at infinity and
$\ddot{\mathcal K}=O(r^{3/2+2\lambda})$, whereas the leading term
$-rg\sigma^2$ of $\phi$ has degree $-2\lambda>\frac32+2\lambda$: a
contradiction. Hence
\[
  -\tfrac12<\lambda<\tfrac12,\qquad q=\tfrac12+\lambda>0,\qquad
  \sigma=\sigma_0+c_\sigma r^{-q}+o(r^{-q}),\qquad
  c_\sigma=\frac T{q\Upsilon_0}.
\]
By \eqref{eq:B2-M}, $M\sim\frac32r$, and therefore
\[
  \ddot{\mathcal K}\sim\tfrac32\bigl(\tfrac32+\lambda\bigr)T\Upsilon_0^2
  r^{3/2+2\lambda},\qquad
  \dot M+\dot\sigma k\sim3\Upsilon_0r^{1+\lambda}.
\]
The right-hand side $\phi$ of the first relation has degree at most
one, so $\lambda\le-\frac14$. Let $Q(z)=gz^3+3hz-d$, so that
$\mathcal R=rQ(\sigma)+g\sigma/r-w_{yy}\sigma$. Since the degree
$1+\lambda$ of $\dot M+\dot\sigma k$ is less than one, $Q(\sigma_0)=0$;
write $Q(z)=c_Q(z-\sigma_0)^m+\dots$ with $c_Q\neq0$ and
$m\in\{1,2,3\}$. Comparing the terms of positive degree in
$\dot M+\dot\sigma k=\mathcal R$ gives
\[
  \lambda=-mq,\qquad 3\Upsilon_0=c_Qc_\sigma^m .
\]
The terms of positive degree of $\phi$ come from
$-r(g\sigma^2+h)=-\frac r3\,\frac{\dd Q}{\dd z}(\sigma)$, whose leading
term is
$-\frac m3c_Qc_\sigma^{m-1}r^{1-(m-1)q}$. Comparing with
$\ddot{\mathcal K}$, and using $c_Qc_\sigma^{m-1}=3\Upsilon_0/c_\sigma$
and $T^2=-1$,
\[
  \tfrac32\bigl(\tfrac32+\lambda\bigr)T\Upsilon_0^2
  =-\frac m3c_Qc_\sigma^{m-1}=-\frac{m\Upsilon_0}{c_\sigma}
  =mqT\Upsilon_0^2 .
\]
Hence $\frac32(\frac32+\lambda)=mq=-\lambda$, that is,
$\lambda=-\frac9{10}$, which contradicts $\lambda>-\frac12$.

\emph{Step 4: constancy.} The arguments of Steps~1--3 apply to every
conjugate of $\mathcal K$ over $\C(r)$: a field embedding preserves
\eqref{eq:B4-r} and \eqref{eq:B2-reduced}--\eqref{eq:B2-k}, and the
derivation extends uniquely to algebraic extensions
(Lemma~\ref{lem:A2-derivation}). Hence $\mathcal K$ has no pole on any
branch over any point of $\C\cup\{\infty\}$, and
Lemma~\ref{lem:A2-constancy} shows that $\mathcal K$ is constant: the
coefficients of its monic minimal polynomial over $\C(r)$ are symmetric
functions of the conjugates, rational and without poles, hence
constant, and $\C$ is algebraically closed.
\end{proof}

\subsection{Rank one with \texorpdfstring{$\psi_{yyyy}\neq0$}{psi\_yyyy nonzero}}\label{sec:B5}

In this subsection and the next two, $a=\psi_{xx}(0,0)\neq0$, so the
transverse Hessian of $\psi$ on $\gamma$ has rank one (the rank-one case
of a degenerate axis in Definition~\ref{def:setting-cases}), and $f=0$.

\begin{proposition}\label{prop:B5-rank-one}
If $a_0=0$, $a\neq0$, $f=0$ and $\psi_{yyyy}(0,0)\neq0$, then $\gamma$
is a round circle.
\end{proposition}

\begin{proof}
\emph{Step 1: the equations.} By Lemma~\ref{lem:B1-normalise}, $D=0$,
$E$ is constant, and after a shear $g_1=0$; by
Lemma~\ref{lem:B1-profile}, $w_{xy}=w_{yy}=0$. We write a dot for
$\dd/\dd s$, put $k=\dot{\mathcal K}$, which equals $E_y$ by
\eqref{eq:B1-y}, and $Y=rt$. With $f=D=G=g_1=0$ and $w_{xy}=w_{yy}=0$,
equations \eqref{eq:B1-axis}, \eqref{eq:B1-fourth-y}
and~\eqref{eq:B1-fourth-x} give
\begin{equation}\label{eq:B5-axis}
  \dot k=-r(g\sigma^2+h)-\frac gr,\qquad
  (M+\sigma k)^{\boldsymbol\cdot}=r(2h\sigma-d)-ak,\qquad
  \dot\sigma=-\frac Y{r^2}-a .
\end{equation}
Expanding $(M+\sigma k)^{\boldsymbol\cdot}=\dot M+\dot\sigma k+\sigma\dot k$
and substituting $\dot k$ and $\dot\sigma$, the terms $-ak$ cancel, and
we obtain
\begin{equation}\label{eq:B5-M}
  \dot M-\frac Y{r^2}\,k=\mathcal R,\qquad
  \mathcal R=r\bigl(g\sigma^3+3h\sigma-d\bigr)+\frac{g\sigma}r .
\end{equation}
The formula \eqref{eq:B2-M} for $M$ holds as before (since $G=0$), and
so does \eqref{eq:B2-ode} except for $\dot\sigma$. Identity
\eqref{eq:B2-k} holds unchanged with $w_{yy}=0$, because its derivation
used only the relation $\dot M-(Y/r^2)k=\mathcal R$. The averages
\eqref{eq:B3-averages} hold with $w_{yy}=0$, because the additional term
$-ak=-a\dot{\mathcal K}$ has zero average.

Suppose that $\dot r(s_0)\neq0$ at some point, and work in the formal
setting at $s_0$, with the changes just listed. In
\eqref{eq:B3-derivation} only $\mathcal D\sigma$ changes:
\[
  \mathcal D\sigma=-\frac Y{r^2v}-\frac av .
\]

\emph{Step 2: $Y$ is algebraic over $\C(r)$.} We follow
Section~\ref{sec:B3}; wherever a comparison there is made in
$\dot M+\dot\sigma k=\mathcal R$, we use \eqref{eq:B5-M}, that is, the
second term is written $-Yk/r^2$. We check the places where
$\mathcal D\sigma$ or $\dot\sigma$ enters.

In the proof of Lemma~\ref{lem:B3-K-algebraic}, $\dot\sigma=-Y/r^2-a$
still has degree $0$ at $\mathcal K=\infty$, so the term of degree six
and the terms of highest degree are unchanged. In the proof of
Lemma~\ref{lem:B3-trichotomy}, the new term $-a/v$ of $\mathcal D\sigma$
has degree $-1$ at $Y=\infty$, so $\mathcal D\sigma\sim\iu/r^2$ is
unchanged; the bound $3d_\sigma\le\max(2,d_{\mathcal K}+2)$ and all
comparisons of leading terms are unchanged. Hence only the cases
(I)--(III) remain.

\emph{Case} (I). Step~1 of the proof of Lemma~\ref{lem:B3-caseI} uses
only $\mathcal D\sigma=O(1)$ and rule~(II), so $d_\sigma=0$ and
$d_k\le-1$. With $\lambda=\Lambda/(2P)$ we have $v\sim\iu P\lambda$ and
$\mathcal D\lambda=O(\lambda^{-2})$. Since $Y/v=-\iu\bigl(1+O(Y^{-2})\bigr)$,
we have $-Y/(r^2v)=\iu/r^2+O(\lambda^{-2})$, and
$-a/v=(\iu a/P)\lambda^{-1}+O(\lambda^{-2})$. Let $\sigma_{[1]}$ be the
coefficient of $\lambda^{-1}$ in $\sigma$, as in Step~2 of the proof of
Lemma~\ref{lem:B3-caseI}. Comparing the coefficients of $\lambda^{-1}$ in
$\mathcal D\sigma$ gives $\sigma_{[1]}'=\iu a/P$. This rational function
has a nonzero simple pole at $r=E$, contradicting rule~(I). So case~(I)
is impossible.

\emph{Case} (II). Step~1 of the proof of Lemma~\ref{lem:B3-caseII} uses
only comparisons of highest degree and \eqref{eq:B5-M}, so $d_\sigma=0$
and $d_k\le-1$. Step~2 involves only $\sigma_0=c_*-\iu/r$ and the
coefficient of $\zeta^0$ in \eqref{eq:B5-M}; the new term of
$\mathcal D\sigma$ starts at order $\zeta$. Hence \eqref{eq:B3-caseII}
holds, and with $w_{yy}=0$ it gives $Q=0$. This case is excluded by the
averaging argument that follows \eqref{eq:B3-caseII}; Step~3 is not
needed.

\emph{Case} (III). The proof of Lemma~\ref{lem:B3-caseIII} uses only the
estimate of $\mathcal D\lambda$ (which depends on $\dot k$ only),
$\mathcal D\sigma\sim\iu/r^2$, rule~(II) and \eqref{eq:B5-M}. The time
derivative of $-\lambda^2/(2r)$ plus $-Yk/r^2$ is still
$(v-\iu Y)\lambda^2/(2r^2)-\lambda\dot\lambda/r$. All comparisons are
unchanged, and we again reach a contradiction.

Hence $Y$ is algebraic over $\C(r)$. The argument in the proof of
Proposition~\ref{prop:B2-zero-hessian} that $\mathcal K,v,k,\sigma$ are
then algebraic uses only the equation for $\dot Y$ in \eqref{eq:B2-ode}
and \eqref{eq:B2-k}, so it applies.

\emph{Step 3: $\mathcal K$ has no poles.} We use the notation and the
proof of Lemma~\ref{lem:B4-constant}. In \eqref{eq:B4-r} only the last
formula changes:
\begin{equation}\label{eq:B5-sigma}
  \frac{\dd\sigma}{\dd r}=-\frac t{r^2\Upsilon}-\frac a{r\Upsilon}.
\end{equation}
At finite points $r_0\neq0$, the new term does not affect Step~1 of that
proof: if $t$ has a pole, $\Upsilon$ has a pole of the same order and the
new term is bounded; if $t$ is bounded and
$\Upsilon\sim\Upsilon_0\varrho^\lambda$ with $\lambda<1$, the new term is
$O(\varrho^{-\lambda})$, so $\sigma$ is still bounded. At $r_0=0$, if
$t\sim Tr^{-\alpha}$ with $\alpha>0$, the new term is $O(r^{\alpha-1})$,
so $\sigma\sim(T/\Upsilon_0)/r$ and, for $\alpha=1$,
$\sigma=(T/\Upsilon_0)/r+O(1)$ still hold. For $\alpha\neq1$ the leading
term of $(M+\sigma k)^{\boldsymbol\cdot}$ has a pole of order
$1+3\alpha$ at $r=0$, whereas the new term $-ak$ on the right of
\eqref{eq:B5-axis} has a pole of order $2\alpha$; since
$1+3\alpha>2\alpha$, they cannot cancel, and the contradiction persists.
Thus
$\mathcal K$ has no poles at finite points.

At infinity, if $t$ is bounded, then $\Upsilon\sim\Upsilon_0\sqrt r$ and
\eqref{eq:B5-sigma} gives $\dd\sigma/\dd r=O(r^{-3/2})$, so $\sigma$ is
bounded and $\ddot{\mathcal K}=O(r)$ excludes a positive degree of
$\mathcal K$. If $t\sim Tr^\alpha$ with $\alpha>0$ and not
($\alpha=\frac12$, $T^2=-1$), the degree of $\Upsilon$ is at least
$\frac12$ and at least $\alpha$, so again $\sigma$ is bounded and the
first part of Step~3 of the proof of Lemma~\ref{lem:B4-constant}
applies. Finally let $\alpha=\frac12$, $T^2=-1$ and
$\Upsilon\sim\Upsilon_0r^\lambda$ with $\lambda<\frac12$. Then
\[
  \mathcal K\sim Tr^{3/2},\qquad k\sim\tfrac32T\Upsilon_0r^{3/2+\lambda},
  \qquad \frac{\dd\sigma}{\dd r}\sim-\frac a{\Upsilon_0}r^{-1-\lambda}.
\]
If $\lambda=0$, the term $r^{-1}$ of $\dd\sigma/\dd r$ is impossible. If
$\lambda>0$, $\sigma$ is bounded and $\ddot{\mathcal K}$ has degree
$\frac32+2\lambda>1$, contradicting \eqref{eq:B5-axis}. If $\lambda<0$,
$\sigma$ has positive degree $-\lambda$; since $M\sim\frac32r$ by
\eqref{eq:B2-M}, the left side of \eqref{eq:B5-M} is $O(r^{1+\lambda})$,
whereas the leading term $gr\sigma^3$ of $\mathcal R$ has degree
$1-3\lambda>1+\lambda$. Hence $\mathcal K$ has no poles on any branch of
any conjugate, and by Step~4 of the proof of
Lemma~\ref{lem:B4-constant} it is constant.

\emph{Step 4: conclusion.} At $s_0$ we have $P\neq0$, and
\eqref{eq:B2-ode} gives $\dd Y/\dd r=-(\mathcal K+2Y)/(2P)$. With
$\mathcal K$ constant this linear equation has the solutions
$Y=-\mathcal K/2+c(E-r)$, so $Y=\beta_1r+\beta_0$ with constants
$\beta_0,\beta_1$. Since $k=0$, the first equation in \eqref{eq:B5-axis}
gives $g\sigma^2+h+g/r^2=0$, and differentiating this relation gives
\[
  \sigma^2+\frac1{r^2}=-\frac hg,\qquad \sigma\dot\sigma=\frac v{r^3}.
\]
Here $-h/g$ is a positive real number, by the first relation in
\eqref{eq:B3-averages} with $w_{yy}=0$ and $r>0$. Squaring the second
relation and substituting $\dot\sigma=-(a+\beta_1/r+\beta_0/r^2)$ and
$v^2=r^2P-Y^2$,
\[
  \Bigl(-\frac hg-\frac1{r^2}\Bigr)\Bigl(a+\frac{\beta_1}r
  +\frac{\beta_0}{r^2}\Bigr)^2=\frac{r^2(E-r)-(\beta_1r+\beta_0)^2}{r^6}.
\]
This is an identity between rational functions of the transcendental
element $r$. As $r\to\infty$ the left side tends to $(-h/g)a^2\neq0$ and
the right side to $0$, a contradiction.

Hence $\dot r=0$ everywhere on $\gamma$. Then $j=0$, $t^2=E-r$ is
constant, so $t$ and $\tau=(t+W)/2$ are constant, and $\gamma$ is a
round circle by Lemma~\ref{lem:setting-circle}.
\end{proof}

\subsection{Rank one with \texorpdfstring{$\psi_{xyyy}\neq0$}{psi\_xyyy nonzero}}\label{sec:B6}

\begin{proposition}\label{prop:B6-mixed}
If $a_0=0$, $a\neq0$, $f=0$, $\psi_{yyyy}(0,0)=0$ and
$\psi_{xyyy}(0,0)\neq0$, then $\gamma$ is a round circle.
\end{proposition}

Besides Sections~\ref{sec:B1}--\ref{sec:B2}, the proof uses the
expansion rules and the proofs of
Lemmas~\ref{lem:B3-K-algebraic}--\ref{lem:B3-caseIII} (with
\eqref{eq:B3-derivation}, \eqref{eq:B3-cases} and \eqref{eq:B3-M-II}),
the proof of Lemma~\ref{lem:B4-constant}, and the treatment of case~(I)
in the proof of Proposition~\ref{prop:B5-rank-one}.

\begin{proof}
\emph{Step 1: the equations.} By Lemma~\ref{lem:B1-normalise}, $D=0$,
$E$ is constant (and $E\ge r>0$), and after a shear $h=0$; by
Lemma~\ref{lem:B1-profile}, $w_{xy}=w_{yy}=0$. With a dot for
$\dd/\dd s$, $k=\dot{\mathcal K}$ and $Y=rt$, equations
\eqref{eq:B1-axis}, \eqref{eq:B1-fourth-y} and~\eqref{eq:B1-fourth-x},
with $f=D=G=g=h=0$ and $w_{xy}=w_{yy}=0$, give
\begin{equation}\label{eq:B6-axis}
  \dot\sigma=-\frac Y{r^2}-a,\qquad \dot k=2g_1r\sigma,\qquad
  \dot M-\frac Y{r^2}k=-3g_1r\sigma^2-dr-\frac{g_1}r=:\mathcal R_* ;
\end{equation}
for the last relation we expand
$(M+\sigma k)^{\boldsymbol\cdot}=\dot M+\dot\sigma k+\sigma\dot k$, and
the term $-aE_y=-ak$ in \eqref{eq:B1-fourth-x} cancels the term $-ak$ in
$\dot\sigma k$. Apart from $\dot\sigma$, \eqref{eq:B2-ode} and
\eqref{eq:B2-M} hold, and \eqref{eq:B2-k} holds with $\mathcal R$
replaced by $\mathcal R_*$. If $r$ is constant, then $j=0$,
$E=r+4j^2+t^2$ gives $t$ constant, and $\gamma$ is a round circle by
Lemma~\ref{lem:setting-circle}. Suppose that $\dot r(s_0)\neq0$ and
work in the formal setting at $s_0$.

\emph{Step 2: algebraic reduction.} (a) Suppose $r,Y$ algebraically
independent. If $\mathcal K$ is also independent, \eqref{eq:B2-k} gives
\[
  k=L_0+L_2\sigma^2,\qquad L_0=\frac v{2r}\mathcal K+O(1),\qquad
  L_2=-\frac{3g_1r^2P}{\mathcal K+Y-WP-YP/r}.
\]
Differentiating and substituting \eqref{eq:B6-axis}, the term of degree
four in $\sigma$ has the nonzero coefficient
$(\partial_{\mathcal K}L_2)L_2$, so $\sigma$ is algebraic over
$\C(r,Y,\mathcal K)$. At $\mathcal K=\infty$ let
$\sigma\sim\sigma_*\mathcal K^{d_\sigma}$. If $d_\sigma>\frac32$, the
term $\partial_{\mathcal K}\sigma\cdot\dot{\mathcal K}$ in the chain rule
for $\dot\sigma$ has degree $3d_\sigma-2>d_\sigma+1$, which is
incompatible with \eqref{eq:B6-axis}. If $d_\sigma\le1$, the only term of
degree two in the direct time derivative of $k$ is
$\frac Y{4rP}\mathcal K^2$, whereas $\dot k=2g_1r\sigma$ has degree at
most one. If $1<d_\sigma\le\frac32$, the possible terms of highest
degree are
\[
  \frac Y{4rP}\mathcal K^2\qquad\text{and}\qquad
  -9g_1^2r^4P^2\sigma_*^4\mathcal K^{4d_\sigma-3};
\]
as in the proof of Lemma~\ref{lem:B3-K-algebraic} they can cancel only
if $d_\sigma=\frac54$, but then $3d_\sigma-2<d_\sigma+1$, so
$\dot\sigma$ forces $\partial_Y\sigma_*=0$ and the two terms cannot
cancel. Hence $\mathcal K$ is algebraic over $\C(r,Y)$, then so is $k$,
and \eqref{eq:B2-k}, now quadratic in $\sigma$ with leading coefficient
$-3g_1r^2P$, makes $\sigma$ algebraic.

(b) At $Y=\infty$, with $\mathcal D=v^{-1}\dd/\dd s$,
\[
  \mathcal D\sigma=-\frac{Y/r^2+a}v\sim\frac\iu{r^2},\qquad
  \mathcal Dk=\frac{2g_1r\sigma}v .
\]
If $d_{\mathcal K}>1$, Step~1 of the proof of
Lemma~\ref{lem:B3-trichotomy} gives $d_\sigma\le0$, while $\dot k$ would
have degree $3d_{\mathcal K}>0$; impossible. If $d_{\mathcal K}\le1$,
then $d_\sigma\ge0$, and the last relation in \eqref{eq:B6-axis} gives
$2d_\sigma\le\max(2,d_{\mathcal K}+2)$. If $0<d_{\mathcal K}<1$, then
$\deg\dot k=d_\sigma<d_{\mathcal K}+2$, and Step~3 of the proof of
Lemma~\ref{lem:B3-trichotomy} gives $\mathcal K\sim A(Y/P)^{d_{\mathcal
K}}$ with $A$ a nonzero constant; the leading coefficient
$-\iu PA/r^2$ of $\dot M-Yk/r^2$ cannot match $-3g_1r\sigma_*^2$ (with
$\sigma_*$ a nonzero constant) or $0$. If $d_{\mathcal K}=1$, then
$d_\sigma\le\frac32<3$, so the cubic term of $\dot k$ vanishes and
$R'=2LR$. The analysis of Step~4 of that proof applies: the case
$R\neq0$ does not involve $\mathcal R$, and in the case $R=0$, $c\neq0$
the coefficient $-2\iu c(P-c)/r^2$ cannot match $-3g_1r\sigma_*^2$ or
$0$. So again only the cases (I)--(III) of \eqref{eq:B3-cases} remain.

(c) \emph{Case} (I). Let $\lambda=\Lambda/(2P)$ and $d_k=\deg k$. If
$d_\sigma>0$, then $\sigma\sim\sigma_*\lambda^{d_\sigma}$ with
$\sigma_*$ constant, and $d_k\ge d_\sigma-1$. If $d_k>d_\sigma-1$, the
leading coefficient of $k$ is constant, and $\mathcal D\mathcal K=k/v$
produces a nonzero simple pole as in Lemma~\ref{lem:B3-caseI}; if
$d_k=d_\sigma-1$, then $k_*'=2g_1r\sigma_*/(\iu P)$, again with a
nonzero simple pole. So $d_\sigma=0$, and in the same way $d_k\le-1$.
Then $\mathcal D\lambda=O(\lambda^{-2})$ and $v\sim\iu P\lambda$, and,
exactly as in case~(I) of the proof of
Proposition~\ref{prop:B5-rank-one}, the coefficient $\sigma_{[1]}$ of
$\lambda^{-1}$ in $\sigma$ satisfies $\sigma_{[1]}'=\iu a/P$, which has
a nonzero simple pole at $r=E$; this contradicts rule~(I).

(d) \emph{Case} (II). Let $\lambda=-\mathcal K/2$ and $\mathcal
U=(Y-\lambda)/P$; then \eqref{eq:B3-M-II} and
$\mathcal D\,\mathcal U=k/(2Pv)$ hold. If $d_\sigma>0$, then
\eqref{eq:B3-M-II} and $k=o(\lambda^2)$ give $\mathcal R_*=o(\lambda^3)$,
so $2d_\sigma<3$, and $\sigma\sim\sigma_*\lambda^{d_\sigma}$ with
$\sigma_*$ constant. The simple-pole argument with
$\mathcal D\,\mathcal U$ excludes $d_k>d_\sigma-1$, so $d_k=d_\sigma-1$,
and the coefficients of $\mathcal U$ of degree greater than
$d_\sigma-2$ are constant. In $\dot M=v\,\partial_rM-\frac
k2\partial_\lambda M$ the second term has degree less than $d_\sigma$,
while $Yk/r^2$ has degree $d_\sigma$; hence the leading term of
$\partial_rM$ has degree $2d_\sigma-1$ and coefficient
$-3g_1r\sigma_*^2/\iu$. But this coefficient involves only the
coefficients of $\mathcal U$ of degrees $2d_\sigma-2$ and $2d_\sigma-1$,
which are constant, so it is a constant multiple of $r^{-2}$: a
contradiction. Hence $d_\sigma=0$ and $d_k\le-1$.

With $\zeta=1/\lambda$ and $v=\iu\zeta^{-1}\hat v$ as in Step~2 of the
proof of Lemma~\ref{lem:B3-caseII}, we still have
$\mathcal U=\mathcal U_0+\mathcal U_1\zeta+O(\zeta^2)$,
$\hat v_1=P\,\mathcal U_0$, $\mathcal D\zeta=O(\zeta^4)$ and
$\sigma_0=c_*-\iu/r$. Put $Q=-2g_1c_*$ and $J_0=-2\iu g_1$; then the
coefficient of $\zeta$ in $\mathcal Dk$ is $(-Qr+J_0)/\iu$, as in
Lemma~\ref{lem:B3-caseII}, so the computation of $k_1$, $\mathcal U_2$
and of the $\zeta^0$-layer of $\dot M-Yk/r^2$ is unchanged: this layer
equals $-\iu Q/4+\iu J_0/r+c/r^2$. The $\zeta^0$-layer of $\mathcal R_*$
is $-(3g_1c_*^2+d)r+6\iu g_1c_*+2g_1/r$. Comparing,
\[
  3g_1c_*^2+d=0,\qquad 6\iu g_1c_*=-\frac{\iu Q}4=\frac{\iu g_1c_*}2,
\]
so $c_*=d=0$.

We next compare the coefficients of $\zeta^1$. First, $\sigma$ has no
term $\zeta^\delta$ with $0<\delta<1$. Otherwise let $\sigma_\delta\neq0$
be the first one. Since $\mathcal D\sigma=\iu/r^2+\iu a\zeta+O(\zeta^2)$,
$\sigma_\delta$ is constant, and the recursions of
Lemma~\ref{lem:B3-caseII} become
\[
  k_{1+\delta}'=\frac{2g_1r\sigma_\delta}\iu,\qquad
  \mathcal U_{2+\delta}'=\frac{k_{1+\delta}}{2\iu P},
\]
the second forcing $k_{1+\delta}(E)=0$. These are the equations for
$k_1,\mathcal U_2$ with $(Q,J_0)$ replaced by $(-2g_1\sigma_\delta,0)$.
Hence the coefficient of $\zeta^\delta$ in $\dot M-Yk/r^2$ has constant
term $\iu g_1\sigma_\delta/2$, whereas in $\mathcal R_*$ the
corresponding term, coming from $-6g_1r\sigma_0\sigma_\delta$, is
$6\iu g_1\sigma_\delta$: a contradiction. Therefore
$\sigma_1=\iu ar+\mathrm{const}$, and $k_1,\mathcal U_2$ are polynomials
of degree at most one. By the modified \eqref{eq:B3-derivation} and
rule~(I),
\[
\begin{aligned}
  k_2'&=\frac{2g_1r\sigma_1-2g_1r\sigma_0\hat v_1}\iu,&\qquad
  k_2&\sim_r\tfrac23ag_1r^3,\\
  \mathcal U_3'&=\frac{k_2-\hat v_1k_1}{2\iu P},&
  \mathcal U_3&\sim_r\tfrac19\iu ag_1r^3 .
\end{aligned}
\]
The coefficient of $\zeta^1$ in $\dot M-Yk/r^2$ is
$\iu(M_2'+\hat v_1M_1')-(k_2+P\,\mathcal U_0k_1)/r^2$ with
$M_j=(-2\,\mathcal U_{j+1}+\eta P\,\mathcal U_j)/r$; its coefficient of
$r^1$ is $\frac49ag_1-\frac23ag_1=-\frac29ag_1$. In $\mathcal R_*$ the
coefficient of $r^1$ in the $\zeta^1$-layer comes from
$-6g_1r\sigma_0\sigma_1$ and equals $-6ag_1$. Since $ag_1\neq0$, this is
a contradiction.

(e) \emph{Case} (III). Let $\lambda^2=2k/\iu$ with $\lambda\sim
Y/\sqrt P$. Now $\mathcal D\lambda=O(\lambda^{d_\sigma-2})$, so the
exponent $n_*$ of Lemma~\ref{lem:B3-caseIII} becomes
$\max(-1,d_\sigma-2)$. The same steps give $Y=\sqrt P\lambda
+O(\lambda^{n_*})$ and
\[
  M=m_0-\frac{\lambda^2}{2r}+(\eta+W)\frac{\sqrt P}r\lambda
  +O\bigl(\lambda^{\max(0,d_\sigma-1)}\bigr).
\]
Hence $\dot M-Yk/r^2=O(\lambda^{\max(2,d_\sigma)})$, and $d_\sigma\le1$.
The coefficient of $\lambda^2$ is still
$\iu(\eta+W)(r-2E)/(2r^2)$, which cannot match $-3g_1r\sigma_*^2$; so
$\eta+W=0$ and $d_\sigma<1$, and the degree comparison then gives
$d_\sigma\le\frac12$. Now $d_\sigma-2<-1$, so Step~3 of the proof of
Lemma~\ref{lem:B3-caseIII} applies unchanged: the coefficient of
$\lambda$ is nonzero and matches neither $-3g_1r\sigma_*^2$ nor $0$.

By (a)--(e), $Y$ is algebraic over $\C(r)$, and by \eqref{eq:B2-ode} and
\eqref{eq:B2-k} so are $\mathcal K$, $k$ and $\sigma$.

\emph{Step 3: $\mathcal K$ is constant.} We follow the proof of
Lemma~\ref{lem:B4-constant} with
\[
  \frac{\dd\sigma}{\dd r}=-\Bigl(\frac t{r^2}+\frac ar\Bigr)\frac1\Upsilon,
  \qquad \ddot{\mathcal K}=2g_1r\sigma .
\]
At finite points $r_0\neq0$ the bounds of Step~1 of that proof are
unchanged. At $r_0=0$: if $t$ is bounded, $\mathcal K$ is bounded; if
$t\sim Tr^{-\alpha}$ with $\alpha>0$, then $\sigma$ has at most a simple
pole, so $\ddot{\mathcal K}=2g_1r\sigma$ is bounded, and since $v$ has
order $1-\alpha$, each time derivative raises pole orders by $\alpha>0$;
hence $\mathcal K$ has no pole. At infinity, except when
$t\sim T\sqrt r$ with $T^2=-1$, we have $\dd\sigma/\dd r=O(r^{-3/2})$,
so $\sigma$ is bounded and Step~3 of that proof excludes poles of
$\mathcal K$. In the special case write
$\Upsilon\sim\Upsilon_0r^\lambda$ with $\lambda<\frac12$. If
$\lambda=0$, $\dd\sigma/\dd r$ has a nonzero term $r^{-1}$, which is
impossible. If $\lambda>0$, $\sigma$ is bounded and $\ddot{\mathcal K}$
has positive degree $\frac32+2\lambda>1$, too large. If $\lambda<0$,
then $\sigma\sim a\,r^{-\lambda}/(\lambda\Upsilon_0)$; the computation in
Step~3 of that proof gives $\dot M-Yk/r^2\sim3\Upsilon_0r^{1+\lambda}$,
whereas $\mathcal R_*$ has leading degree $1-2\lambda>1+\lambda$. Hence
$\mathcal K$ has no poles and is constant.

\emph{Step 4: conclusion.} Since $\mathcal K$ is constant, $k=0$, so
$2g_1r\sigma=\dot k=0$ and $\sigma=0$. Then $\dot\sigma=0$ gives
$Y=-ar^2$, i.e.\ $t=-ar$, and \eqref{eq:B4-r} gives
\[
  \mathcal K=-2(E-r)r\frac{\dd t}{\dd r}-2Et=4aEr-2ar^2 ,
\]
which is not constant, because $a\neq0$ and $r$ is transcendental. This
contradiction shows that $\dot r=0$ on $\gamma$, and $\gamma$ is a round
circle by Step~1.
\end{proof}

Certificate~\cert{sec05_degenerate/sec05_02_axis_identities} verifies
the identities used in Step~2(d). With $Q=-2g_1c_*$ and
$J_0=-2\iu g_1$, the coefficient $2g_1r\sigma_0/\iu$ of $\zeta$ in
$\mathcal Dk$ equals $(-Qr+J_0)/\iu$. The $\zeta^0$-layer of
$\mathcal R_*$ is $-(3g_1c_*^2+d)r+6\iu g_1c_*+2g_1/r$. For $c_*=0$, the
derivative of $\mathcal R_*$ with respect to $\sigma$ at
$\sigma_0=-\iu/r$ is $6\iu g_1$, which gives the terms
$6\iu g_1\sigma_\delta$ and $-6ag_1r$. Through
$k_2'\sim_r2g_1r\cdot\iu ar/\iu$ and
$\mathcal U_3'\sim_rk_2/(-2\iu r)$, the leading term $\iu ar$ of
$\sigma_1$ gives the leading terms $k_2\sim_r\frac23ag_1r^3$ and
$\mathcal U_3\sim_r\frac19\iu ag_1r^3$, and these give the coefficient
$-\frac29ag_1$ of $r$ on the left.

\subsection{The case \texorpdfstring{$\psi_{yyyy}=\psi_{xyyy}=0$}{psi\_yyyy=psi\_xyyy=0}}\label{sec:B7}

In the remaining case, by Lemma~\ref{lem:B1-jets}(a),
Lemma~\ref{lem:B1-normalise}(a) and the hypotheses, all transverse
derivatives of $\psi$ on $\gamma$ of order at most four vanish, except
$\psi_{xx}=a\neq0$ and possibly $\psi_{xxx}$, $\psi_{xxxx}$,
$\psi_{xxxy}$ and $\psi_{xxyy}$; we show below that $\psi_{xxyy}=0$. The
argument is analytic. We compare the unit field on the surface
$\{x=0\}$, which contains $\gamma$, with an explicit solution of
$\Phi_y=\Phi\times\Phi_{ss}$. This is the equation satisfied by the unit
tangent $\Phi=\partial_s\mathbf X$ of a family of curves
$\mathbf X(y,s)$, parametrised by arclength $s$, that moves by the
\emph{vortex filament equation}
$\partial_y\mathbf X=\partial_s\mathbf X\times\partial_s^2\mathbf X$;
indeed, differentiating the latter in $s$ gives
$\partial_y\partial_s\mathbf X=\partial_s\mathbf X\times\partial_s^3\mathbf
X$. On this surface near $\gamma$, the unit field satisfies the same
equation up to an error controlled by the transverse jets of $\psi$
(see \eqref{eq:B7-transport} below), and an energy estimate shows that
$\psi$ and its first derivatives vanish on this surface near $\gamma$,
which produces critical points of $\psi$ off $\gamma$. No Taylor series are
assumed to converge.

\begin{proposition}\label{prop:B7-elastic}
If $a_0=0$, $a\neq0$ and $\psi_{xyy}=\psi_{yyyy}=\psi_{xyyy}=0$ at
$(0,0)$, then $\gamma$ is a round circle.
\end{proposition}

\parhead{First integrals}
We begin the proof of Proposition~\ref{prop:B7-elastic} by showing that
$E$ and $\mathcal K$ are constant along $\gamma$, that is, first
integrals of the compatibility equations. By
Lemma~\ref{lem:B1-normalise}(a), $D=0$ and $E$ is constant. Equation
\eqref{eq:B1-fourth-y} with $f=g_1=g=0$ becomes $\mathcal K''=-rh$,
since $w_{yy}=0$ by Lemma~\ref{lem:B1-profile}; integrating over a
period gives $h=0$. Then $\mathcal K'$ is constant and $\mathcal K$ is
periodic, so $\mathcal K$ is constant. If $r$ is constant, then $j=0$,
$t^2=E-r$ is constant, $\kappa$ and $\tau=(t+W)/2$ are constant, and
$\gamma$ is a round circle by Lemma~\ref{lem:setting-circle}. Assume
from now on that $r$ is not constant. Lemma~\ref{lem:B2-constant-K}(b),
whose proof does not use the equation for $\sigma'$, gives constants
$A_*,D_*$ such that on $\gamma$
\begin{equation}\label{eq:B7-first-integral}
  t=A_*+\frac{D_*}r,\qquad j'=-\frac r4+\frac{D_*t}{2r},\qquad
  (r')^2=-r^3+(E-A_*^2)r^2-2A_*D_*r-D_*^2 ;
\end{equation}
the last relation is obtained by substituting the first one into
$(r')^2=4r^2j^2=r^2(E-r-t^2)$. Moreover $\sigma'=-a-t/r$ by
\eqref{eq:B1-axis}.

\begin{lemma}\label{lem:B7-independent}
Under the assumptions of Proposition~\ref{prop:B7-elastic}, with $r$
not constant, the three periodic functions
\begin{equation}\label{eq:B7-independent}
  1,\qquad \sigma,\qquad \sigma^2+r^{-2}
\end{equation}
on $\gamma$ are linearly independent.
\end{lemma}

\begin{proof}
If $\sigma$ is constant, then $0=\sigma'=-a-A_*/r-D_*/r^2$, i.e.
$ar^2+A_*r+D_*=0$, which is impossible since $r$ is not constant and
$a\neq0$. In any other nontrivial linear relation the coefficient of
$\sigma^2+r^{-2}$ is nonzero, and completing the square gives
$(\sigma-c)^2+r^{-2}=L_0$ with constants $c$ and $L_0>0$.
Differentiating, squaring and using
$\sigma'=-a-A_*/r-D_*/r^2$, we obtain
\[
  (L_0r^2-1)(ar^2+A_*r+D_*)^2=(r')^2 .
\]
The left side is a polynomial of degree six in $r$ with leading
coefficient $L_0a^2\neq0$, whereas by \eqref{eq:B7-first-integral} the
right side is a cubic polynomial in $r$. Since the values of $r$ fill an
interval, this is impossible.
\end{proof}

\parhead{A reference solution of the filament equation}
Let $T=e|_\gamma$ be the unit tangent of $\gamma$, so that $T'=\kappa N$,
$N'=-\kappa T+\tau Z$ and $Z'=-\tau N$ along $\gamma$. Put
\[
  \lambda_*=A_*+W,\qquad \mu_*=\tfrac14\bigl(E-A_*^2+\lambda_*^2\bigr).
\]
By \eqref{eq:B7-first-integral}, $\tau=(t+W)/2=\lambda_*/2+D_*/(2r)$,
and, since $\kappa'/\kappa=j$ and $j^2=(E-r-t^2)/4$,
\[
  \frac{\kappa''}\kappa=j'+j^2=-\frac r2+\frac{E-A_*^2}4+\frac{D_*^2}{4r^2}.
\]
Hence the vector
\[
  \omega=\bigl(\mu_*-\tfrac r2\bigr)T-\kappa'N+\kappa(\lambda_*-\tau)Z
\]
is constant along $\gamma$: by the Frenet equations its derivative has
the components $-r'/2+\kappa\kappa'=0$,
$(\mu_*-r/2)\kappa-\kappa''-\kappa\tau(\lambda_*-\tau)=0$ and
$\kappa'(\lambda_*-2\tau)-\kappa\tau'=0$ along $T$, $N$, $Z$. Let
$\hat\omega$ be the matrix with $\hat\omega X=\omega\times X$, and put
\[
  \Phi(s,y)=\exp(y\hat\omega)\,T(s-\lambda_*y).
\]
This is a unit vector, periodic in $s$, and it satisfies
\begin{equation}\label{eq:B7-filament}
  \Phi_y=\Phi\times\Phi_{ss} ,
\end{equation}
because both sides equal $\exp(y\hat\omega)$ applied to the value at
$s-\lambda_*y$ of $\omega\times T-\lambda_*T'=T\times T''
=\kappa'Z-\kappa\tau N$. Equivalently
$(T\times T'+\lambda_*T)'=\omega\times T$, which is the equilibrium
equation of an isotropic Kirchhoff elastic rod under the constant force
$\omega$. For a periodic unit vector
function $\Delta_0$
with $|\partial_s\Delta_0|>0$ define
\[
  \mathfrak E(\Delta_0)=|\Delta_{0,s}|^2
  +4\Bigl(\frac{\Delta_{0,s}\cdot\Delta_{0,ss}}{|\Delta_{0,s}|^2}\Bigr)^2
  +\Bigl(2\frac{(\Delta_0\times\Delta_{0,s})\cdot\Delta_{0,ss}}
       {|\Delta_{0,s}|^2}-W\Bigr)^2 .
\]
For $\Delta_0=T$ this is $r+4j^2+(2\tau-W)^2=E$. Since $\mathfrak E$
involves only quantities invariant under rotations and translations in
$s$, $\mathfrak E(\Phi)\equiv E$.

Certificate~\cert{sec05_degenerate/sec05_02_axis_identities} verifies
the following: $r^2(E-r-t^2)$ with $t=A_*+D_*/r$ equals the cubic in
\eqref{eq:B7-first-integral}; the identity obtained by clearing
denominators in the proof of Lemma~\ref{lem:B7-independent} holds; the
derivative of $\omega$ vanishes when $\tau$ and $\kappa''/\kappa$ are
given by the formulas above; and
$\omega\times T-\lambda_*T'=T\times T''$.

\parhead{Estimates on the surface $x=0$}
We now work on the annulus $\{x=0,\ |y|<y_0\}$ of a thin tube, which
contains $\gamma$; we call it the \emph{section}. It is parametrised by
$(s,y)$. Let $e(s,y)$ be the unit field there, written in a fixed
Euclidean frame, and put
\[
  \Psi(y)=\bigl(\psi,\ \psi_x,\ \psi_y,\ \psi_{xx}-a,\ \psi_{xy},\
  \psi_{yy}\bigr)\big|_{(x,y)=(0,y)}\in\R^6 ;
\]
it does not depend on $s$, and $\Psi(0)=0$. In the rest of this
subsection $M_e$ denotes a constant, not always the same, that depends
only on bounds for finitely many derivatives of the given smooth fields
on a closed tube. We write $\Ocal(\Psi)$ for any function on the section
whose modulus, together with that of each of its $s$-derivatives up to a
fixed order, is bounded by $M_e|\Psi(y)|$. We never differentiate an
$\Ocal(\Psi)$-term with respect to $x$ or $y$. By
Lemma~\ref{lem:B1-profile},
\[
  \ell,\ \mu,\ C=1+\Ocal(\Psi),\qquad w=W+\Ocal(\Psi),\qquad
  w_y=\Ocal(\Psi).
\]
Let $X(s,x,y)$ denote the coordinate embedding. By
\eqref{eq:setting-D} and \eqref{eq:setting-frame2},
\[
  X_s=\mu e+\psi_y\,P_xX-\psi_x\,P_yX,\qquad
  X_y=P_yX=\ell\kappa Z=\ell\,e\times\nabla_ee .
\]
Differentiating the first identity with respect to $y$ and using
$\mu_y,\psi_{yy},\psi_{xy}=\Ocal(\Psi)$, we get
$X_{sy}=e_y+\Ocal(\Psi)$. In the second identity,
$e=\mu^{-1}(\partial_s-\psi_yP_x+\psi_xP_y)=\partial_s+\Ocal(\Psi)$
coefficientwise as a differential operator on the section, so
$X_y=e\times e_s+\Ocal(\Psi)$. Differentiating this only in $s$ gives
\begin{equation}\label{eq:B7-transport}
  e_y=e\times e_{ss}+\mathcal G,\qquad
  \|\mathcal G(\cdot,y)\|_{H^3(\dd s)}\le M_e|\Psi(y)| ,
\end{equation}
where $\|\cdot\|_{H^3(\dd s)}^2$ is the sum of the squared $L^2$ norms
over one period of the $s$-derivatives of order $0$ to $3$.

\begin{lemma}\label{lem:B7-jet-bound}
If $y_0$ is small enough, then
\begin{equation}\label{eq:B7-jet-bound}
  |\Psi_y(y)|\le M_e\bigl(|\Psi(y)|+\|e-\Phi\|_{H^3(\dd s)}\bigr).
\end{equation}
\end{lemma}

\begin{proof}
On the tube we use the functions $\delta=\divg e$, $\rho=ew+\delta w$,
$z$, $d_0$, $\mathcal I$, $\mathcal J$, $\mathcal V$ of the proof of
Proposition~\ref{prop:B1-compatibility}. On the section,
$\delta,\rho,z,d_0=\Ocal(\Psi)$, and this persists after applying $e$,
because $e-\partial_s$ has coefficients in $\Ocal(\Psi)$ and the
functions involved have bounded first derivatives on the tube. Since
$\delta=\psi_y/(\mu\ell^2)$, also $X_N\delta=\Ocal(\Psi)$. From
$z=\Pi_{yy}/(C\ell^2r)$, $d_0=(\Pi_{yy}\sigma-\Pi_{xy})/\mu$,
$X_N=P_x-\sigma P_y$ and $X_Z=P_y/(\ell^3r)$, using only that the third
derivatives of $\psi$ are bounded,
\[
  X_Nd_0=-\psi_{xxy}+2\sigma\psi_{xyy}-\sigma^2\psi_{yyy}+\Ocal(\Psi),
  \qquad X_Zz=\frac{\psi_{yyy}}{r^2}+\Ocal(\Psi),
\]
where the third derivatives are evaluated at $(0,y)$. Now
\eqref{eq:B1-curvature} gives
$\mathcal I+\mathcal V=1+2(j^2+\tau^2-w\tau)/r+\Ocal(\Psi)$,
$r\mathcal J=-\partial_s\tau-2j\tau+\Ocal(\Psi)$ and
$r\mathcal V=\partial_sj-\tau^2+j^2+\Ocal(\Psi)$. We substitute these,
$er=2r(j+\delta+d_0)$ and $ew=\Ocal(\Psi)$ into \eqref{eq:B1-contracted}
and multiply by $r$. Since $t=2\tau-w$, the left side becomes
$2rj+8j\,\partial_sj+4t\,\partial_s\tau+\Ocal(\Psi)$. This is
$\partial_sE+\Ocal(\Psi)$, where $E=r+4j^2+(2\tau-w)^2$ is the function
on the tube (not yet known to be constant on the section), because
$\partial_sr=er+\Ocal(\Psi)=2rj+\Ocal(\Psi)$ and $\partial_sw=0$ ($w$
is basic). On the right side, $\delta,d_0,z,\rho$, $X_N\delta$ and
$X_Zw=w_y/(\ell^3r)$ are $\Ocal(\Psi)$, and $L^{-1}=1+\Ocal(\Psi)$; so the
right side becomes $r(X_Nd_0-X_Zz)+\Ocal(\Psi)$. Hence
\begin{equation}\label{eq:B7-Es}
  \partial_sE=-r\psi_{xxy}+2r\sigma\psi_{xyy}
   -\Bigl(r\sigma^2+\frac1r\Bigr)\psi_{yyy}+\Ocal(\Psi).
\end{equation}
On the other hand, $\kappa=|e_s|+\Ocal(\Psi)$,
$j=e\log(\ell\kappa)-d_0=\partial_s\log|e_s|+\Ocal(\Psi)$ and
\[
  \tau=\frac{(e\times\nabla_ee)\cdot\nabla_e(\nabla_ee)}{|\nabla_ee|^2}
  =\frac{(e\times e_s)\cdot e_{ss}}{|e_s|^2}+\Ocal(\Psi),
\]
so $E=\mathfrak E(e)+\Ocal(\Psi)$. After decreasing $y_0$, $|e_s|$
and $|\Phi_s|$ have a common positive lower bound, since both equal
$|T'|=\kappa>0$ at $y=0$. Differentiating in $s$ and subtracting
$\partial_s\mathfrak E(\Phi)=0$, we obtain
\[
  \|\partial_sE\|_{L^2(\dd s)}\le M_e\bigl(|\Psi|+\|e-\Phi\|_{H^3(\dd s)}\bigr);
\]
this is a term-by-term difference of smooth rational expressions in
$s$-derivatives of order at most three, whose coefficients involve only
bounded derivatives of the two given fields. By
Lemma~\ref{lem:B7-independent} and $r>0$, the coefficients $-r$,
$2r\sigma$ and $-(r\sigma^2+1/r)$ in \eqref{eq:B7-Es} have a positive
definite $L^2(\dd s)$ Gram matrix at $y=0$, hence a uniformly positive
definite one for $y_0$ small enough. As the three third derivatives at
$(0,y)$ do not depend on $s$, \eqref{eq:B7-Es} bounds them by
$M_e(\|\partial_sE\|_{L^2}+|\Psi|)$. The first three components of
$\Psi_y$ are components of $\Psi$, and this proves \eqref{eq:B7-jet-bound}.
\end{proof}

\begin{lemma}\label{lem:B7-energy}
Let $\Delta=e-\Phi$. Then
\begin{equation}\label{eq:B7-energy}
  \Bigl|\frac{\dd}{\dd y}\|\Delta\|_{H^3(\dd s)}^2\Bigr|
  \le M_e\bigl(\|\Delta\|_{H^3(\dd s)}^2+|\Psi|^2\bigr).
\end{equation}
\end{lemma}

\begin{proof}
By \eqref{eq:B7-filament} and \eqref{eq:B7-transport},
\[
  \Delta_y=e\times\Delta_{ss}+\Delta\times\Phi_{ss}+\mathcal G .
\]
We take the inner product of $\partial_s^m\Delta_y$ with
$\partial_s^m\Delta$, $m=0,1,2,3$, and integrate over a period. The
contributions of $\Delta\times\Phi_{ss}$ and $\mathcal G$ are bounded by
the right-hand side of \eqref{eq:B7-energy}, by the bounds on the
smooth fields and by \eqref{eq:B7-transport}. Put
$\Delta_m=\partial_s^m\Delta$. In $\partial_s^m(e\times\Delta_{ss})$ the
two terms of highest order are $e\times(\Delta_m)_{ss}$ and
$m\,e_s\times(\Delta_m)_s$; the others contain at most $m$ derivatives of
$\Delta$. Integrating by parts, these two terms contribute together
\[
  (m-1)\int(e_s\times(\Delta_m)_s)\cdot\Delta_m\,\dd s ,
\]
which is bounded by $M_e\|\Delta\|_{H^3}^2$ when $m<3$. For $m=3$ write
$\Delta_*=\Delta_3$ and $\chi=e\cdot\Delta_*$. From
$e\cdot e_{sss}=-3e_s\cdot e_{ss}$ and the same identity for $\Phi$,
\[
  \chi=-3\bigl(e_s\cdot e_{ss}-\Phi_s\cdot\Phi_{ss}\bigr)
     -\Delta\cdot\Phi_{sss},\qquad \|\chi\|_{H^1}\le M_e\|\Delta\|_{H^3}.
\]
Since $e_s\perp e$, decomposing $\Delta_*$ and $(\Delta_*)_s$ into their
components along $e$ and orthogonal to $e$ gives
\[
  (e_s\times(\Delta_*)_s)\cdot\Delta_*
  =\bigl(\chi_s-e_s\cdot\Delta_*\bigr)\,(e_s\times e)\cdot\Delta_*
   +\chi\,(e_s\times(\Delta_*)_s)\cdot e .
\]
The integral of the first term is bounded by $M_e\|\Delta\|_{H^3}^2$. In
the second, $(e_s\times(\Delta_*)_s)\cdot e=(e\times e_s)\cdot
(\Delta_*)_s$, and moving the $s$-derivative onto $\chi(e\times e_s)$
gives the same bound. This proves \eqref{eq:B7-energy}.
\end{proof}

\begin{proof}[End of the proof of Proposition~\ref{prop:B7-elastic}]
Let $\mathcal N(y)=\|\Delta(\cdot,y)\|_{H^3(\dd s)}^2+|\Psi(y)|^2$. By
\eqref{eq:B7-jet-bound} and \eqref{eq:B7-energy}, together with
$|\frac{\dd}{\dd y}|\Psi|^2|\le2|\Psi||\Psi_y|$, we have
$|\mathcal N'|\le M_e\mathcal N$, and $\mathcal N(0)=0$ because
$\Phi(\cdot,0)=T=e(\cdot,0)$ and $\Psi(0)=0$. The functions
$\exp(\mp M_ey)\,\mathcal N(y)$ are nonincreasing for $y>0$ and
nondecreasing for $y<0$, respectively, so $\mathcal N\equiv0$ for $|y|$
small. In particular $\psi_x(0,y)=\psi_y(0,y)=0$ for small $y$, so the
points $(s,0,y)$ with $y\neq0$ are critical points of $\psi$ off
$\gamma$. This contradicts \hyp{N1}, since $\Crit\psi=\gamma$ by
Proposition~\ref{prop:axis}(a). Hence $r$ is constant, and $\gamma$ is a
round circle.
\end{proof}

\begin{proof}[Proof of Theorem~\ref{thm:degenerate}]
Let $a=\psi_{xx}(0,0)$. If $a=0$, Proposition~\ref{prop:B2-zero-hessian}
applies. Let $a\neq0$. If $\psi_{yyyy}(0,0)\neq0$,
Proposition~\ref{prop:B5-rank-one} applies. If $\psi_{yyyy}(0,0)=0$, a
shear does not change $\psi_{xyyy}(0,0)$ by
Lemma~\ref{lem:B1-normalise}(b), and
Proposition~\ref{prop:B6-mixed} or Proposition~\ref{prop:B7-elastic}
applies according as $\psi_{xyyy}(0,0)\neq0$ or $=0$. In every case
$\gamma$ is a round circle.
\end{proof}


\section{Degenerate axes II: nonvanishing third mixed derivative}\label{sec:mixed}

In this section we prove that a degenerate magnetic axis, $a_0=0$, is
a round circle when $\psi_{xyy}(0,0)\neq0$
(Theorem~\ref{thm:mixed-circle}); this is node I.1.2 of
Table~\ref{tab:roadmap}. Together with Theorem~\ref{thm:degenerate},
which treats $a_0=0$ and $\psi_{xyy}(0,0)=0$, it proves
Theorem~\ref{thm:A} for degenerate axes
(Definition~\ref{def:setting-cases}), and it is used in this form in
Section~\ref{sec:proof}. We use Propositions~\ref{prop:axis}
and~\ref{prop:coordinates}, the compatibility equations of
Proposition~\ref{prop:B1-compatibility} together with the
normalisations of Section~\ref{sec:B1}, the circle criterion of
Lemma~\ref{lem:setting-circle}, and the algebraic tools of
Section~\ref{sec:algebra}.

\parhead{Standing assumptions}
Throughout this section $(\Omega,B,p,u,\psi,\gamma)$ is a
quasisymmetric equilibrium whose magnetic axis is degenerate,
$a_0=\psi_{yy}(0,0)=0$. The normalisations and the adapted coordinates
$(s,x,y)$ are those of the standing assumptions of
Section~\ref{sec:degenerate}; in particular $\psi=0$ on $\gamma$. We
assume moreover that
\[
  f=\psi_{xyy}(0,0)\neq0 .
\]
By Lemma~\ref{lem:B1-jets}(b), the constant $a=\psi_{xx}(0,0)=c_0$ is
then nonzero, and by Lemma~\ref{lem:B1-jets}(c),
\begin{equation}\label{eq:C1-semidefinite}
  ag\ \ge\ 3f^2\ >\ 0,\qquad g=\psi_{yyyy}(0,0).
\end{equation}
By Lemma~\ref{lem:B1-normalise}(b),(c) we may and do assume
$\psi_{xxy}(0,0)=0$; by Lemma~\ref{lem:B1-normalise}(b), the shear used
for this changes neither $a$ nor $f$.

\parhead{Notation}
We use Notation~\ref{not:degenerate}. Thus $a$, $f$, $g$, $g_1$,
$h$, $d$, $\psi_3=\psi_{xxx}(0,0)$, $W=w|_\gamma$ and $w_x$ are
real constants, and $r=\kappa^2$, $j$, $\tau$, $t=2\tau-W$, $\sigma$
and $E=r+4j^2+t^2$ are functions of the arclength $s$ of $\gamma$; a
prime or $D_s$ denotes $d/ds$. The quantities $I_*$, $J_*$, $V_*$,
$\Kc$ and $M$ are those of Proposition~\ref{prop:B1-compatibility}. In
addition we put
\[
  \chi=\frac{ag}{f^2}\ \ge\ 3,
\]
where the inequality is \eqref{eq:C1-semidefinite}, and
\begin{equation}\label{eq:C1-variables}
\begin{gathered}
  \mathsf U=2j,\quad v=r'=r\mathsf U,\quad Y=rt,\quad P=E-r=\mathsf U^2+t^2,\quad \mathsf F=2f\sigma,\\
  \Kc=2(t\mathsf U'-\mathsf Ut')+(r-2E)t,\qquad k=\Kc'+3Y\mathsf F+6f\mathsf U .
\end{gathered}
\end{equation}
Here $r'=2rj$ is the first equation of \eqref{eq:B1-axis}, and the
formula for $\Kc$ is that of Proposition~\ref{prop:B1-compatibility},
because $4(tj'-jt')=2(t\mathsf U'-\mathsf Ut')$. The sans-serif letters
distinguish the scalar functions $\mathsf U$ and $\mathsf F$ from the
vector fields $U$ and $F$ of Proposition~\ref{prop:coordinates};
likewise the normalised coefficients $\mathsf A$ and $\mathsf B$
introduced in Section~\ref{sec:C2} are unrelated to the magnetic field
$B$. In each argument below, $\iu$ denotes a square root of $-1$ that
is chosen at the beginning of the argument (for instance so that
$\iu Y/v\to1$); different arguments may use different choices. All
other letters are declared at the beginning of the subsection, lemma or
proof in which they occur and are local to it. For an element $X$ of a
field of Puiseux series in a variable $x$, $[x^\mu]X$ denotes the
coefficient of $x^\mu$ in $X$, as in Section~\ref{sec:A2-puiseux}.

\begin{theorem}\label{thm:mixed-circle}
Let $(\Omega,B,p,u,\psi,\gamma)$ be a quasisymmetric equilibrium whose
magnetic axis is degenerate, $a_0=0$, and assume that
$\psi_{xyy}(0,0)\neq0$. Then $\gamma$ is a round circle.
\end{theorem}

\parhead{Outline of the proof}
By Proposition~\ref{prop:B1-compatibility}, the seven functions $r$,
$P$, $v$, $Y$, $\mathsf F$, $\Kc$, $k$ satisfy a closed system of
ordinary differential equations along $\gamma$ whose right-hand sides
are rational functions with constant coefficients, together with one
further algebraic relation $\Phi=0$ that comes from the fourth-order
compatibility equation \eqref{eq:B1-fourth-x}
(Lemma~\ref{lem:C2-axis-equations}).
If $r$ is constant, a direct argument shows that $\gamma$ is a circle
(Lemma~\ref{lem:C1-constant}). Otherwise we take formal Taylor series
at a point where $r'\neq0$; they generate a differential field
$\mathcal F$, and we show that no such field exists. The method is to
send one algebraically independent element of $\mathcal F$ to infinity
in a Puiseux expansion, keeping the other elements of a transcendence
basis as parameters, and to compare the leading terms of the
expansions of the equations and of $\Phi=0$. In Section~\ref{sec:C2}
this bounds the transcendence degree of $\mathcal F$ by two. If the
transcendence degree is one, all data are algebraic functions on a
curve, and an analysis of their poles at all points of the curve
excludes this case (Section~\ref{sec:C3}). If it is two, all data are
algebraic over $\C(r,E)$; we expand at $E=\infty$, first restrict the
growth rates of $\mathsf U$ and $\mathsf F$ (Section~\ref{sec:C4}), and
then exclude each remaining range of growth rates
(Sections~\ref{sec:C5}--\ref{sec:C9}). The case distinction is
assembled in the proof of Theorem~\ref{thm:mixed-circle} at the end of
Section~\ref{sec:C1}.

Apart from algebra and the positivity of $r$ and $P$ at the point $s_0$
below, the argument uses only the reality of the constants
and the sign condition \eqref{eq:C1-semidefinite}, $ag\ge3f^2>0$, that
is, $\chi\ge3$, which comes from the extremum of $\psi$ on $\gamma$
(Lemma~\ref{lem:B1-jets}(c)). This condition excludes cases in Step~4
of the proof of Proposition~\ref{prop:C3-curve} (through $ag>0$), in
Lemmas~\ref{lem:C4-equal} and~\ref{lem:C4-dominant}, and in
Propositions~\ref{prop:C5-low} and~\ref{prop:C9-minus-two}. No averages
over a period are used: apart from the argument on a short interval in
the proof of Lemma~\ref{lem:C1-constant}, every contradiction is
obtained in the formal setting at one point $s_0$ with $r'(s_0)\neq0$,
and the closedness of $\gamma$ enters only through the circle criterion
in Lemma~\ref{lem:C1-constant}.

\subsection{Classification and constant curvature}\label{sec:C1}

In this subsection we derive the equation for $k'$ that is used
throughout the section, settle the case of constant curvature
(Lemma~\ref{lem:C1-constant}), describe the formal setting in which the
remaining case is studied, and assemble the proof of
Theorem~\ref{thm:mixed-circle} from the results of
Sections~\ref{sec:C2}--\ref{sec:C9}.

We use the following consequences of
Proposition~\ref{prop:B1-compatibility}. Since $\psi_{xxy}(0,0)=0$,
the function $G$ of that proposition equals $2\sigma f=\mathsf F$,
and since $a\neq0$, the constants $w_{xy}$ and $w_{yy}$ vanish
(Lemma~\ref{lem:B1-profile}). Thus \eqref{eq:B1-axis} reads
$r'=r\mathsf U$, $E'=r\mathsf F$, $\sigma'=-t/r-a$, and hence
$\mathsf F'=2f\sigma'=-2f(a+t/r)$. The left-hand side of
\eqref{eq:B1-fourth-y} is $(\Kc'+3Y\mathsf F+6f\mathsf U)'=k'$. On its
right-hand side we substitute $\sigma=\mathsf F/(2f)$,
$Y_*=\frac12(E-r-W^2)=\frac12(P-W^2)$ and $w_{yy}=0$, and obtain
\begin{equation}\label{eq:C1-kprime}
  k'=-r\Bigl(\frac{g\mathsf F^2}{4f^2}-\frac{g_1\mathsf F}{f}+h\Bigr)-\frac gr
     +f\Bigl(4r-2ar(t+W)-\frac{P-W^2}{2}\Bigr).
\end{equation}
The complete system satisfied by the functions \eqref{eq:C1-variables}
is given in Lemma~\ref{lem:C2-axis-equations}.

\begin{lemma}[Constant curvature]\label{lem:C1-constant}
If $r=\kappa^2$ is constant on $\gamma$, then $\gamma$ is a circle.
\end{lemma}

\begin{proof}
If $r$ is constant, then $j=0$, $E=r+t^2$ and $\mathsf F=E'/r=2tt'/r$. Hence
\[
  \Kc=-rt-2t^3,\qquad k=\Kc'+3rt\mathsf F=-rt',\qquad (tt')'=-f(ar+t),
\]
the last identity being $\mathsf F'=-2f(a+t/r)$. Suppose $t$ is not
constant and choose a short interval on which $tt'\neq0$. Multiplying
the last identity by $2tt'$ and integrating, we find a constant $c_1$
with
\[
  (tt')^2=c_1-fart^2-\tfrac23ft^3,\qquad t''=-\frac{c_1}{t^3}-\frac f3 ;
\]
the second formula follows from the first and from
$tt''=(tt')'-t'^2$. On the other hand \eqref{eq:C1-kprime} with
$k'=-rt''$, $\mathsf U=0$, $P=t^2$ reads
\[
  -rt''=-\frac{g(tt')^2}{f^2r}+\frac{2g_1}{f}\,tt'-rh-\frac gr
        +f\Bigl(4r-2ar(t+W)-\frac{t^2-W^2}{2}\Bigr).
\]
Isolate the term $\frac{2g_1}{f}tt'$ on one side, square, and
substitute the two preceding formulas. The side
$(4g_1^2/f^2)(tt')^2$ becomes a polynomial of degree at most three in
$t$. The other side is the square of a Laurent polynomial in $t$ with
leading term $-2gt^3/(3fr)$, so its coefficient of $t^6$ is
$\bigl(2g/(3fr)\bigr)^2\neq0$. The difference of the two sides is
therefore a nonzero Laurent polynomial in $t$; since $t$ takes
infinitely many values on the interval, this is impossible. Hence $t$
is constant, and so are $\kappa=\sqrt r$ and $\tau=(t+W)/2$. Thus
$\gamma$ is a closed curve with constant curvature $\kappa>0$ and
constant torsion, and it is a circle by Lemma~\ref{lem:setting-circle}.
\end{proof}

\parhead{Formal setting}
Suppose now that $r$ is not constant. Choose $s_0$ with
$v(s_0)=r'(s_0)\neq0$ and replace every axis function by its formal
Taylor series at $s_0$. These series lie in
$\R[[s-s_0]]\subset\C((s-s_0))$, and $D_s=d/ds$ acts on them; every
identity that holds for the smooth axis functions near $s_0$ holds for
the series, since taking Taylor series commutes with products and with
$d/ds$. The analyticity of the data is never used. At $s_0$ we have
$r>0$ and $P\ge \mathsf U^2>0$, so $r$ and $P$ are units of
$\R[[s-s_0]]$. Since $r$ has a nonzero linear term, it is
transcendental over $\C$. Let
\[
  \mathcal F=\C(r,P,v,Y,\mathsf F,\Kc,k)\subset\C((s-s_0)).
\]
By Lemma~\ref{lem:C2-axis-equations}, $\mathcal F$ is closed under
$D_s$. Transcendence degrees below are over $\C$.

Let $X\in\mathcal F$ be transcendental over $\C$. By an \emph{expansion
at the point at infinity of $X$} we mean the following: we complete $X$
to a transcendence basis $X,X_1,\dots,X_d$ of $\mathcal F$ and embed
$\mathcal F$, by a field embedding that is the identity on
$\C(X,X_1,\dots,X_d)$, into the field of Puiseux series in $1/X$ with
coefficients in the algebraic closure of $\C(X_1,\dots,X_d)$
(Lemma~\ref{lem:A2-puiseux}(b),(c)). Such an embedding is called a
\emph{branch}; there may be several. Expansions at a point where a
transcendental element tends to zero are defined in the same way. The
symbols $O$ and $o$ refer to the valuation of the Puiseux field,
\emph{bounded} means of nonnegative order, and the \emph{constant layer}
of a bounded element is its coefficient of degree zero; the constant
layers of the bounded elements form a field, the residue field of the
valuation.
The derivation $D_s$ extends uniquely to the algebraic extensions
involved (Lemma~\ref{lem:A2-derivation}); an expansion is
differentiated term by term only where the derivation in question has
been shown to preserve the valuation ring.

\begin{proof}[Proof of Theorem~\ref{thm:mixed-circle}]
By Lemma~\ref{lem:C1-constant} it suffices to show that $r$ is constant.
Suppose it is not, and use the formal setting just described.
Proposition~\ref{prop:C2-trdeg} gives $\trdeg\mathcal F\le2$, and
$\trdeg\mathcal F\le1$ if $r$ and $E$ are algebraically dependent.
\begin{enumerate}[label=\textup{(\roman*)}]
\item If $r$ and $E$ are algebraically dependent, every element of
  $\mathcal F$ is algebraic over $\C(r)$. This is excluded by
  Proposition~\ref{prop:C3-curve}.
\item If $r$ and $E$ are algebraically independent, every element of
  $\mathcal F$ is algebraic over $\C(r,E)$. Put $\varpi=\sqrt E$ and
  $z=r/E$, and expand at $\varpi=\infty$ with coefficients in
  $\overline{\C(z)}$, along any branch. Let $\beta$ and $\lambda$ be the
  growth exponents of $\mathsf U$ and $\mathsf F$, that is, their
  leading exponents in $\varpi$ (Proposition~\ref{prop:C4-growth}).
  Proposition~\ref{prop:C4-growth} gives $\lambda<\max(1,\beta)$. The
  case $\beta<1$ is excluded by Proposition~\ref{prop:C5-low}, and
  $\beta=1$ by Proposition~\ref{prop:C6-sqrt}. If $\beta>1$, the
  normalised coefficients $\mathsf A=\iu\Kc/v$ and $\mathsf B=\iu kP/v^2$
  tend to one of $(0,0)$, $(-1,\frac12)$, $(-2,0)$
  (Lemma~\ref{lem:C7-initial}); these three cases are excluded by
  Propositions~\ref{prop:C7-zero}, \ref{prop:C8-intermediate}
  and~\ref{prop:C9-minus-two}.
\end{enumerate}
Hence no point with $r'\neq0$ exists, $r$ is constant, and $\gamma$ is a
circle by Lemma~\ref{lem:C1-constant}.
\end{proof}

\subsection{The axis equations and a bound on the transcendence degree}\label{sec:C2}

In this subsection we rewrite the compatibility equations in the
variables \eqref{eq:C1-variables} (Lemma~\ref{lem:C2-axis-equations})
and prove that the axis data generate a field of transcendence degree
at most two (Proposition~\ref{prop:C2-trdeg}). The bound is proved by
contradiction: assuming that $r$, $P$ and $\mathsf F$ are algebraically
independent, we expand first at the point at infinity of $v$ and then
at the point at infinity of $\mathsf F$, and compare leading terms.
Throughout we use the formal setting of Section~\ref{sec:C1}.

\subsubsection*{The equations}

We use the quantities $I_*$, $J_*$, $V_*$ of
Proposition~\ref{prop:B1-compatibility}, written with $j=\mathsf U/2$
and $\tau=(t+W)/2$, and the formulas \eqref{eq:B1-y}, \eqref{eq:B1-x}
for the transverse derivatives, with $\psi_{xxy}(0,0)=0$. The
expression for $\sigma_y$ in
\eqref{eq:B1-y} equals $1+I_*-V_*$, because $4\tau^2-2W\tau=t(t+W)$.
Thus
\begin{equation}\label{eq:C2-B1-quantities}
\begin{aligned}
  I_*&=1+\frac{-j'+3\tau^2-2W\tau+j^2}{r},\qquad
  V_*=\frac{j'-\tau^2+j^2}{r},\qquad
  J_*=\frac{-\tau'-\mathsf U\tau}{r},\\
  r_y&=-r\bigl(t'+\mathsf U(t+W)\bigr),\qquad
  t_y=\mathsf U''+\mathsf U\mathsf U'-(t+W)t'+r',\qquad \sigma_y=1+I_*-V_*,\\
  r_x&=2rI_*+\sigma r_y,\qquad
  t_x=2J_*'+2W-2tV_*-w_x+\sigma t_y,\\
  \sigma_x'&=-\frac{t_x}{r}-\frac{f}{r^2}+\frac tr\Bigl(4+\frac{r_x}{r}\Bigr)
     -a\sigma_y-\psi_3-f\sigma^2 .
\end{aligned}
\end{equation}
Here $r_x,r_y,t_x,t_y,\sigma_y$ are the restrictions to $\gamma$ of the
transverse derivatives computed in the whole tube, expressed through
axis functions by Proposition~\ref{prop:B1-compatibility}, and
$\sigma_x'$ is the arclength derivative of the restriction of
$\partial_x\sigma$; no transverse derivative of an algebraic relation
along the axis is ever taken. Put further
\begin{equation}\label{eq:C2-constraint-parts}
\begin{aligned}
  E_y&=k-r(t+W)\mathsf F-2f\mathsf U,\qquad
  R_0=r\bigl(g\sigma^3-3g_1\sigma^2+3h\sigma-d\bigr)+\frac{g\sigma-g_1}{r},\\
  M&=\frac{7E-3W^2}{2}+2af
    +\frac{(4W-2w_x)Y+E(W^2-E)-W\Kc+\frac{\Kc(\Kc+2Y)}{2P}+2ft}{r}\\
   &\qquad+\mathsf F\Bigl(-3\mathsf U-\frac{r\mathsf U}{P}+\frac{r\mathsf F}{2P}\Bigr),\\
  \Pi&=M'-\frac trE_y-R_0-\mathsf Fr(1+V_*)-\frac34\mathsf F(P-W^2)
       +\frac fr\bigl(5t'-3\mathsf Ut+\mathsf UW\bigr),\\
  \Phi&=\Pi'-\mathsf U\Pi-3fr\,\sigma_x' .
\end{aligned}
\end{equation}
Here $E_y$ is the restriction of $\partial_yE$: by \eqref{eq:B1-y},
$E_y=\Kc'+(2t-W)E'+8fj$, which equals the expression above because
$E'=r\mathsf F$, $8fj=4f\mathsf U$ and $\Kc'=k-3Y\mathsf F-6f\mathsf U$.
The expression for $M$ is a simplified form of
$M=(X_NE)|_\gamma$, as explained in the proof of the next lemma.

\begin{lemma}[Axis equations]\label{lem:C2-axis-equations}
Along $\gamma$ the functions \eqref{eq:C1-variables} satisfy
\begin{equation}\label{eq:C2-axis}
\begin{aligned}
  &v^2+Y^2=r^2P,\qquad D_sr=v,\qquad D_sP=r\mathsf F-v,\qquad
   D_s\mathsf F=-2f\Bigl(a+\frac{Y}{r^2}\Bigr),\\
  &D_sv=rP-\frac{r^2}{2}+\frac{Y(\Kc+2Y)+r\mathsf Fv}{2P},\qquad
   D_sY=\frac{-v(\Kc+2Y)+r\mathsf FY}{2P},\\
  &D_s\Kc=k-3Y\mathsf F-\frac{6fv}{r},\\
  &D_sk=-r\Bigl(\frac{g\mathsf F^2}{4f^2}-\frac{g_1\mathsf F}{f}+h\Bigr)-\frac gr
    +f\Bigl(4r-2a(Y+rW)-\frac{P-W^2}{2}\Bigr),
\end{aligned}
\end{equation}
wherever $P\neq0$, and the constraint
\begin{equation}\label{eq:C2-constraint}
  \Phi=0 .
\end{equation}
Using \eqref{eq:C2-axis} to eliminate all derivatives, $\Phi$ becomes a
polynomial in $k,\Kc,\mathsf F,Y,v,r^{\pm1},P^{\pm1}$ and the constants
$a,f^{\pm1},W,w_x,g,g_1,h,d,\psi_3$, defined modulo $v^2+Y^2-r^2P$;
$\Phi=0$ and all its derivatives along \eqref{eq:C2-axis} hold. In
particular $\mathcal F$ is a differential field.
\end{lemma}

\begin{proof}
The first line consists of $v^2+Y^2=r^2(\mathsf U^2+t^2)$, which is the
definition of $P$, and of the equations $r'=r\mathsf U$,
$E'=r\mathsf F$ and $\mathsf F'=-2f(a+t/r)$ derived before
\eqref{eq:C1-kprime}, with $t=Y/r$ and $P'=E'-r'$. The last line is
\eqref{eq:C1-kprime}, which was derived from \eqref{eq:B1-fourth-y},
with $rt=Y$. The equation for $D_s\Kc$ is the definition of $k$,
since $6f\mathsf U=6fv/r$. The equations for $D_sv$ and $D_sY$ are
obtained by solving the linear system formed by the definition of
$\Kc$, rewritten as
\[
  \Kc=\frac{2(YD_sv-vD_sY)}{r^2}+\frac{(r-2E)Y}{r}
\]
(use $t\mathsf U'-\mathsf Ut'=(YD_sv-vD_sY)/r^2$), and the derivative
$2vD_sv+2YD_sY=D_s(r^2P)=2rvP+r^2(r\mathsf F-v)$ of the first relation.
Its determinant is $4(v^2+Y^2)=4r^2P$, and Cramer's rule, together with
$v^2=r^2P-Y^2$ and $E=r+P$, gives the stated formulas.

Equation \eqref{eq:B1-fourth-x} contains the term
$fr(3\sigma_x-\sigma\sigma_y)$, where $\sigma_x$ is the restriction of
$\partial_x\sigma$; in it $G=\mathsf F$ and, since $a\neq0$, $w_{xy}=0$
(Lemma~\ref{lem:B1-profile}). We solve \eqref{eq:B1-fourth-x} for
$3fr\sigma_x$, express the other transverse derivatives by
\eqref{eq:C2-B1-quantities} and $E_y$ as in
\eqref{eq:C2-constraint-parts}, and replace the expression for
$M=(X_NE)|_\gamma$ in \eqref{eq:B1-x} by the expression for $M$ in
\eqref{eq:C2-constraint-parts}. The result is $\Pi=3fr\,\sigma_x$.
Since $r'=r\mathsf U$, differentiating $\Pi/r=3f\sigma_x$ gives
$\Pi'-\mathsf U\Pi=3fr\,\sigma_x'$, which is \eqref{eq:C2-constraint}.

After all derivatives have been eliminated by \eqref{eq:C2-axis}, the
following are identities between polynomials in
$k,\Kc,\mathsf F,Y,v,r^{\pm1},P^{\pm1}$ and the constants, modulo
$v^2+Y^2-r^2P$: the derivative of $v^2+Y^2-r^2P$ along
\eqref{eq:C2-axis} vanishes, so that \eqref{eq:C2-axis} is compatible
with the first relation; the two expressions for $M$ agree; and
\eqref{eq:B1-fourth-x}, solved for $3fr\sigma_x$, becomes
$\Pi=3fr\,\sigma_x$. These identities are verified by
certificate~\cert{sec06_mixed/sec06_02_axis_equations}, which also
computes the polynomial $\Phi$ used by
certificates~\cert{sec06_mixed/sec06_02_transcendence_bound},
\cert{sec06_mixed/sec06_04_growth_restrictions},
\cert{sec06_mixed/sec06_08_intermediate_initial_value}
and~\cert{sec06_mixed/sec06_09_initial_value_minus_two}.
\end{proof}

\begin{proposition}\label{prop:C2-trdeg}
In the formal setting of Section~\ref{sec:C1}, $\trdeg\mathcal F\le2$.
If $r$ and $E$ are algebraically dependent, then $\trdeg\mathcal F\le1$.
\end{proposition}

The proof is given in Lemmas~\ref{lem:C2-reduction}--\ref{lem:C2-dependent}
and assembled at the end of this subsection. The first lemma reduces the
bound to the exclusion of
\begin{equation}\label{eq:C2-indep}
  r,\ P,\ \mathsf F\ \text{ algebraically independent.}
\end{equation}

\begin{lemma}\label{lem:C2-reduction}
If $r,P,\mathsf F$ are algebraically dependent, then $\trdeg\mathcal F\le2$.
\end{lemma}

\begin{proof}
We use repeatedly that $v\neq0$, so that the equation for $D_sY$ in
\eqref{eq:C2-axis} expresses $\Kc$ rationally through $r,P,v,Y,\mathsf F$ and
$D_sY$; then the equation for $D_s\Kc$ expresses $k$.

Suppose first that $r$ and $E$ are algebraically dependent, so that $E$
is algebraic over $\C(r)$; write $E_r$ for its derivative with respect
to $r$. Then $r\mathsf F=D_sE=E_rv$. If $E_r\neq0$, then $\mathsf F=E_rv/r$, and
differentiating this relation and using the equation for $D_s\mathsf F$ expresses
$D_sv$ through $r,v,Y$ without using $\Kc$. Hence $Y$ (from
$v^2+Y^2=r^2P$), $D_sY$, $\Kc$ and $k$ are algebraic over $\C(r,v)$, and
$\trdeg\mathcal F\le2$. If $E_r=0$, then $\mathsf F=0$, the equation for $D_s\mathsf F$
gives $Y=-ar^2$, i.e.\ $t=-ar$, and $v^2=r^2(E-r)-a^2r^4$ is algebraic
over $\C(r)$; so is $D_sv=v\,dv/dr$, and then $\Kc$ and $k$ are
algebraic over $\C(r)$.

Suppose next that $r,E$ are algebraically independent and $\mathsf F$ is
algebraic over $\C(r,E)$. Then
\[
  \mathsf F_rv+\mathsf F_E\,r\mathsf F=D_s\mathsf F=-2f\Bigl(a+\frac Y{r^2}\Bigr)
\]
expresses $Y$ as an affine function $Y=\alpha_1v+\alpha_0$ of $v$ with
coefficients algebraic over $\C(r,E)$ (note $f\neq0$). Substituting into
$v^2+Y^2=r^2P$ gives a quadratic equation for $v$ which is not
identically zero, because a nondegenerate conic contains no line
($r^2P\neq0$). Hence $v$, $Y$, $D_sY$ (computed from $D_sr=v$ and
$D_sE=r\mathsf F$), $\Kc$ and $k$ are algebraic over $\C(r,E)$.
\end{proof}

\subsubsection*{The first point at infinity}

Assume \eqref{eq:C2-indep}. In Lemma~\ref{lem:C2-first} we suppose that
$v$ is transcendental over $\C(r,P,\mathsf F)$, put $\zeta=1/v$ and
expand at $\zeta=0$, that is, at the point at infinity of $v$. The
coefficients lie in the algebraic closure $K$ of the field generated by
$r$, $P$, $\mathsf F$ and, if $\mathcal F$ is not algebraic over
$\C(r,P,\mathsf F,v)$, by one or both of $\Kc$, $k$, chosen so that
together with $r,P,\mathsf F,v$ they form a transcendence basis of
$\mathcal F$ (note that $Y$ is algebraic over $\C(r,P,v)$ because
$v^2+Y^2=r^2P$). Since $(\iu Y/v)^2=1-r^2P\zeta^2\to1$, we may choose
the square root $\iu$ of $-1$ so that $L=\iu Y/v\to1$. We set
\[
  L^2=1-r^2P\zeta^2,\qquad \mathsf A=\iu\Kc\zeta,\qquad \mathsf B=\iu kP\zeta^2,
  \qquad \partial=P\zeta D_s ,
\]
and call $\mathsf A$, $\mathsf B$ the \emph{normalised coefficients}.
In the variables $r$, $P$, $\mathsf F$, $\zeta$, $L$, $\mathsf A$,
$\mathsf B$, \eqref{eq:C2-axis} becomes
\begin{equation}\label{eq:C2-chart1}
\begin{aligned}
  \partial r&=P,\qquad \partial P=P(r\mathsf F\zeta-1),\qquad
  \partial \mathsf F=\frac{2\iu fPL}{r^2}-2faP\zeta,\qquad
  \partial\zeta=\zeta\Upsilon,\\
  \Upsilon&=\frac{L(\mathsf A+2L)}{2}-\frac{r\mathsf F\zeta}{2}-P\Bigl(rP-\frac{r^2}{2}\Bigr)\zeta^2,\\
  \partial \mathsf A&=\mathsf A\Upsilon+\mathsf B-P\zeta\Bigl(3L\mathsf F+\frac{6\iu f}{r}\Bigr),\qquad
  \partial \mathsf B=(2\Upsilon-1+r\mathsf F\zeta)\mathsf B+\iu P^2\zeta^3D_sk .
\end{aligned}
\end{equation}
This follows from \eqref{eq:C2-axis} by substituting $v=1/\zeta$,
$Y=-\iu L/\zeta$, $\Kc=-\iu\mathsf A/\zeta$ and
$k=-\iu\mathsf B/(P\zeta^2)$; for instance,
$\partial\zeta=-P\zeta^3D_sv=\zeta\Upsilon$. In $D_sk$ the only term
that is not a polynomial in $\zeta$, $\mathsf F$, $r^{\pm1}$, $P$ is
$-2afY=2\iu afL/\zeta$, so that $\iu P^2\zeta^3D_sk$ is divisible by
$\zeta^2$.

Let $Q=-4P^3r^3\zeta^4\Phi$. After the same substitution, $Q$ is a
polynomial in $\zeta$, $\mathsf F$, $L$, $\mathsf A$, $\mathsf B$,
$r^{\pm1}$, $P^{\pm1}$ and the constants. Expanding $L$ as a power
series in $\zeta$, the coefficient of $\zeta^n$ in $Q$ has degree at
most $n$ in $\mathsf F$; since $L-1=-r^2P\zeta^2/(1+L)$ does not
contain $\mathsf F$, the part of degree exactly $n$ in $\mathsf F$ is
the same as for $L=1$. Keeping in the coefficient of $\zeta^n$ only
this part and writing $\varphi=\mathsf F\zeta$, we obtain a polynomial
$\wh Q=\sum_{j=0}^4Q_j\varphi^j$ with
\begin{equation}\label{eq:C2-Qhat}
\begin{aligned}
  Q_0={}&\mathsf A^3Pr+\mathsf A^2(6P^2+4Pr)+\mathsf A(-10\mathsf BPr+2\mathsf Br^2+12P^2+4Pr)\\
        &+4\mathsf B^2r^2+\mathsf B(12P^2-8Pr),\\
  Q_1={}&\mathsf A^2(11Pr^2-2r^3)+\mathsf A(-8\mathsf Br^3+52P^2r+24Pr^2-4r^3)\\
        &+\mathsf B(-30Pr^2-6r^3)+24P^3+68P^2r+20Pr^2,\\
  Q_2={}&4\mathsf A^2r^4+\mathsf A(19Pr^3+8r^4)+38P^2r^2+12Pr^3-4r^4,\\
  Q_3={}&Pr^4+10r^5,\qquad Q_4=-4r^6 ,
\end{aligned}
\end{equation}
and the same operation applied to \eqref{eq:C2-chart1} gives the
derivation
\begin{equation}\label{eq:C2-dhat}
\begin{gathered}
  \wh\partial r=P,\quad \wh\partial P=P(r\varphi-1),\quad
  \wh\partial\varphi=\varphi\omega,\quad
  \wh\partial \mathsf A=\mathsf A\omega+\mathsf B-3P\varphi,\quad \wh\partial \mathsf B=(\mathsf A+1)\mathsf B,\\
  \omega=\tfrac12(\mathsf A+2-r\varphi).
\end{gathered}
\end{equation}

The polynomial $Q_0/P^2$ depends only on $R=r/P$, $\mathsf A$ and $\mathsf B$. Let
$\Delta$ be the derivation of $\Q[R,\mathsf A,\mathsf B]$ with
\[
  \Delta R=2(1+R),\qquad \Delta \mathsf A=\mathsf A(\mathsf A+2)+2\mathsf B,\qquad \Delta \mathsf B=2(\mathsf A+1)\mathsf B,
\]
and put $\mathcal W_j=\Delta^j(Q_0/P^2)$.

In each expansion at a point at infinity considered in this section,
the normalised coefficients $\mathsf A$ and $\mathsf B$ will be shown to
be bounded. Their constant layers $\mathsf A_0$, $\mathsf B_0$ are then
called the \emph{initial values} of $(\mathsf A,\mathsf B)$ at the point
at infinity under consideration. The next lemma restricts them; it is a
purely algebraic statement.

\begin{lemma}[Initial values]\label{lem:C2-initial}
Let $R,\mathsf A_0,\mathsf B_0$ be elements of a field containing $\C$, with $R$
transcendental over $\C$. If $\mathcal W_0,\mathcal W_1,\mathcal W_2$
vanish at $(R,\mathsf A_0,\mathsf B_0)$, then
\begin{equation}\label{eq:C2-initial}
  (\mathsf A_0,\mathsf B_0)=(0,0),\qquad (-1,\tfrac12)\qquad\text{or}\qquad (-2,0).
\end{equation}
\end{lemma}

\begin{proof}
The degrees of $\mathcal W_0,\mathcal W_1,\mathcal W_2$ in $\mathsf B$ are
$2,2,3$, and
\[
  \gcd_{\Q[R,\mathsf A]}\Bigl(\operatorname{Res}_{\mathsf B}(\mathcal W_0,\mathcal W_1),\,
  \operatorname{Res}_{\mathsf B}(\mathcal W_0,\mathcal W_2)\Bigr)
  =16R^2\mathsf A(\mathsf A+1)(\mathsf A+2)
\]
up to a nonzero rational factor. Both resultants vanish at
$(R,\mathsf A_0)$, because $\mathsf B_0$ is a common root
(Lemma~\ref{lem:A2-resultant}). Write each resultant as this gcd times
a cofactor. The two cofactors are coprime in $\Q(R)[\mathsf A]$, so a
combination of them with coefficients in $\Q[R,\mathsf A]$ is a nonzero
polynomial $c(R)\in\Q[R]$, and $c(R)\neq0$ because $R$ is
transcendental. If the gcd did not vanish at $(R,\mathsf A_0)$, both
cofactors would, and then $c(R)=0$. Hence the gcd vanishes at
$(R,\mathsf A_0)$ and $\mathsf A_0\in\{0,-1,-2\}$; this is the argument
of Lemma~\ref{lem:A2-gcd}(b), and no algebraicity of $\mathsf A_0$ over
$\Q(R)$ is needed. For these three values the monic gcd of
$\mathcal W_0$ and $\mathcal W_1$ in $\Q(R)[\mathsf B]$ is $\mathsf B$,
$\mathsf B-\frac12$ and $\mathsf B$, respectively; after dividing it
out, the two remaining linear polynomials have a coefficient
determinant which is nonzero already at $R=1$, hence nonzero at the
transcendental $R$. The leading coefficient of $\mathcal W_0$ in
$\mathsf B$ is $4R^2\neq0$, so no degenerate specialisation occurs, and
$\mathsf B_0$ is as stated. The resultants and greatest common divisors
used here are verified by
certificate~\cert{sec06_mixed/sec06_02_transcendence_bound}.
\end{proof}

\begin{lemma}\label{lem:C2-first}
Under \eqref{eq:C2-indep}, $v$ is algebraic over $\C(r,P,\mathsf F)$, and so
are $Y$, $\Kc$ and $k$.
\end{lemma}

\begin{proof}
\emph{Step 1: $\mathsf A$ and $\mathsf B$ are bounded.} The function $Q$
is regular at $\zeta=0$ and, as a polynomial in $\mathsf A,\mathsf B$,
contains only the monomials
$\mathsf A^3,\mathsf A^2,\mathsf A\mathsf B,\mathsf B^2,\mathsf A,\mathsf B,1$;
its coefficient of $\zeta^0$ is $Q_0$. The coefficients of these
monomials are polynomials in $\zeta$, $L$, $\mathsf F$, $r^{\pm1}$,
$P^{\pm1}$ and the constants, hence bounded; those of $\mathsf A^3$ and
$\mathsf B^2$ are $LPr$ and $4r^2$. Suppose $\mathsf A$ has a pole. Then
$Q=0$ forces the terms $LPr\mathsf A^3$ and $4r^2\mathsf B^2$ to cancel at
leading order, so $\mathsf B$ has a pole of $3/2$ times the order of
that of $\mathsf A$. By \eqref{eq:C2-chart1}, $\Upsilon=\frac12\mathsf
A(1+o(1))$, hence $\partial \mathsf A=\frac12\mathsf A^2(1+o(1))$ and
$\partial \mathsf B=\mathsf A\mathsf B(1+o(1))$. The variable $\mathsf A$
enters the derivatives of the coefficients of $Q$ only through
$\partial\zeta=\zeta\Upsilon$ and
$\partial L=-\partial(r^2P\zeta^2)/(2L)$, linearly and with a factor
$\zeta$; the derivatives of $r$, $P$, $\mathsf F$ are bounded. Hence
the derivatives of the coefficients, and the derivatives of the
monomials other than $\mathsf A^3$ and $\mathsf B^2$, contribute to
$\partial Q$ only terms of smaller pole order than $\mathsf A^4$. The
leading term of $\partial Q$ is therefore that of
$\frac32LPr\mathsf A^4+8r^2\mathsf A\mathsf B^2$, which is
$(\frac32-2)Pr\mathsf A^4=-\frac12Pr\mathsf A^4\neq0$ because
$4r^2\mathsf B^2\sim-Pr\mathsf A^3$. This contradicts $\partial Q=0$. If $\mathsf A$ is bounded and $\mathsf B$ has a pole,
the term $4r^2\mathsf B^2$ cannot be cancelled. So $\mathsf A$ and
$\mathsf B$ are bounded.

\emph{Step 2: the initial values.} Let $\mathsf A_0,\mathsf B_0$ be the
initial values, that is, the constant layers of $\mathsf A,\mathsf B$,
and put $R=r/P$. Since $\mathsf A$ and $\mathsf B$ are bounded,
$\Upsilon$ is bounded, $\partial\zeta$ is divisible by $\zeta$ and
$\partial L$ by $\zeta^2$. Consider power series in $\zeta$ whose
coefficients are polynomials in $\mathsf A$, $\mathsf B$, $L$,
$\mathsf F$, $r^{\pm1}$, $P^{\pm1}$ and the constants, where $L$ is
subject to $L^2=1-r^2P\zeta^2$ (so that $1/L=L(1-r^2P\zeta^2)^{-1}$ is
such a series). The formulas \eqref{eq:C2-chart1} define $\partial$ on
such series, and by the preceding remark $\partial$ maps the ideal
generated by $\zeta$ and $L-1$ into itself. Substituting the actual
expansions maps this ideal into the elements of positive order, and
commutes with $\partial$. Hence we may differentiate $Q/P^2=0$ any
number of times with $2\partial$ and then pass to constant layers. On
constant layers $L=1$, the constant layer of $Q/P^2$ is $Q_0/P^2$, and
\eqref{eq:C2-chart1} gives $2\partial R=2(1+R)$,
$2\partial \mathsf A=\mathsf A(\mathsf A+2)+2\mathsf B$ and
$2\partial \mathsf B=2(\mathsf A+1)\mathsf B$; that is, $2\partial$
induces $\Delta$. Therefore every $\mathcal W_j$ vanishes at
$(R,\mathsf A_0,\mathsf B_0)$. Here, as in Steps~1, 3 and~4, $\partial$
is applied only through \eqref{eq:C2-chart1}, to series of the kind
just described. Derivatives of the other elements of the transcendence
basis never occur, and Lemma~\ref{lem:C2-initial} allows
$\mathsf A_0,\mathsf B_0$ in any field containing $\C$. Since $R$ is
transcendental by \eqref{eq:C2-indep}, Lemma~\ref{lem:C2-initial} gives
\eqref{eq:C2-initial}.

\emph{Step 3: the part of top degree in $\mathsf F$.} In the
coefficient of $\zeta^n$, the degree of $Q$ in $\mathsf F$ is at most
$n$; keeping the part of degree exactly $n$ gives \eqref{eq:C2-Qhat}.
This operation is compatible with $\partial$: one has
$\partial \mathsf F=O(1)$, explicit differentiation with respect to
$\mathsf F$ lowers the degree, and in every other right-hand side of
\eqref{eq:C2-chart1} the coefficient of $\zeta^n$ also has degree at
most $n$ in $\mathsf F$. Applied to \eqref{eq:C2-chart1}, it gives
\eqref{eq:C2-dhat}; for instance, the part of top degree of $\Upsilon$
is $\omega$, that of $\partial\varphi=\zeta\,\partial\mathsf F+\mathsf
F\zeta\Upsilon$ is $\varphi\omega$, and the term
$\iu P^2\zeta^3D_sk$ of $\partial\mathsf B$ has degree at most two in
$\mathsf F$ and does not contribute.

At each initial value \eqref{eq:C2-initial}, the Jacobian determinant
of $(Q,\partial Q)$ with respect to $(\mathsf A,\mathsf B)$ at constant
order is, respectively,
\[
  16P^2r(r-3P),\qquad
  -r(-24P^3+28P^2r+30Pr^2+r^3),\qquad 48P^2r(2r-P),
\]
which is nonzero by \eqref{eq:C2-indep}. Hence the two equations
$Q=\partial Q=0$ determine $\mathsf A$ and $\mathsf B$ recursively as
power series in $\zeta$ whose $n$-th coefficients are polynomials of
degree at most $n$ in $\mathsf F$ over $\C(r,P)$. Any Puiseux solution
coincides with this one: at the first exponent where two solutions
differ, the invertible Jacobian annihilates the difference. In
particular $\mathsf A$ and $\mathsf B$ have coefficients in
$\C(r,P)[\mathsf F]$. Taking the parts of top degree in $\mathsf F$,
\eqref{eq:C2-Qhat} and its first two derivatives along
\eqref{eq:C2-dhat} have a common formal solution
$\mathsf A=\sum_n\mathsf A_n\varphi^n$, $\mathsf B=\sum_n\mathsf B_n\varphi^n$
with $(\mathsf A_0,\mathsf B_0)$ as in \eqref{eq:C2-initial}.

\emph{Step 4: the obstruction.} Regard the $n$-th coefficients
$\mathsf A_n,\mathsf B_n$ as unknowns. Take the coefficients of
$\varphi^n$ in $\wh Q$, $\wh\partial\wh Q$ and $\wh\partial^2\wh Q$,
with all lower coefficients already determined; each is affine in
$(\mathsf A_n,\mathsf B_n)$, and we write the three rows in the basis
$(\mathsf A_n,\mathsf B_n,1)$. The recursion is linear in the $n$-th
coefficients: let $\omega_0=(\mathsf A_0+2)/2$ be the constant term of
$\omega$; comparing the coefficients of $\varphi^n$ in
\eqref{eq:C2-dhat}, one finds that, modulo lower coefficients,
$\wh\partial$ acts on the $n$-th coefficients by
$\mathsf A_n\mapsto(\mathsf A_0+1-n\omega_0)\mathsf A_n+\mathsf B_n$ and
$\mathsf B_n\mapsto\mathsf B_0\mathsf A_n+(\mathsf A_0+1-n\omega_0)\mathsf B_n$.
Hence differentiating the $\varphi^n$-coefficient of $\wh Q$ recursively
gives the same rows up to a triangular transformation of determinant
one. The resulting $3\times3$ determinants are as follows.
\begin{center}
\footnotesize
\begin{tabular}{@{}lll@{}}
\toprule
$(\mathsf A_0,\mathsf B_0)$ & $(\mathsf A_n,\mathsf B_n)$ before the obstruction &
  determinant at the obstruction\\
\midrule
$(0,0)$ & $(-2P-5r,\,0)$ & $1024P^2r^3(-4P^3-9P^2r-3Pr^2+r^3)$\\
$(-1,\frac12)$ & none & $-8P^2r^3(-6P^2-15Pr+14r^2)$\\
$(-2,0)$ & $(6P+r,\,4P)$, $(6P(2P+r),\,6P(r-P))$ & $58752P^6r^3$\\
\bottomrule
\end{tabular}
\end{center}
By \eqref{eq:C2-indep} these determinants are nonzero, so the three
equations have no common solution: a contradiction. Thus $v$ is
algebraic over $\C(r,P,\mathsf F)$. Then so is $Y$, and since $D_sr$,
$D_sP$, $D_s\mathsf F$ lie in $\C(r,P,\mathsf F,v,Y)$, so are $D_sY$,
$\Kc$ (from the equation for $D_sY$, as $v\neq0$) and $k$ (from the
equation for $D_s\Kc$); no circularity occurs.

Certificate~\cert{sec06_mixed/sec06_02_transcendence_bound} verifies
the support of $Q$ in $(\mathsf A,\mathsf B)$ stated in Step~1, that
the part of $Q$ of top degree in $\mathsf F$ is \eqref{eq:C2-Qhat},
and that the Jacobian determinants of Step~3 and the entries and
determinants of the table are those obtained from \eqref{eq:C2-Qhat}
and its first two derivatives along \eqref{eq:C2-dhat}.
\end{proof}

Step~4 uses only the system \eqref{eq:C2-Qhat}--\eqref{eq:C2-dhat}
and not its origin. We record this as a separate lemma, which is used
in the proof of Lemma~\ref{lem:C2-second}.

\begin{lemma}\label{lem:C2-reduced}
Let $\mathcal G\supset\C$ be a differential field of characteristic
zero containing elements $r,P,\varphi,\mathsf A,\mathsf B$ which
satisfy \eqref{eq:C2-dhat} and $\wh Q=0$, with $\wh Q$ as in
\eqref{eq:C2-Qhat}. If $r$ and $P$ are algebraically independent over
$\C$ and $\mathsf A$, $\mathsf B$ are algebraic over
$\C(r,P,\varphi)$, then $\varphi$ is algebraic over $\C(r,P)$.
\end{lemma}

\begin{proof}
Otherwise $r,P,\varphi$ are algebraically independent, and we expand
at $\varphi=0$ with coefficients in $\overline{\C(r,P)}$. The proof of
Lemma~\ref{lem:C2-first} applies word for word with $\varphi$ in place
of $\zeta$ and $\wh\partial$ in place of $\partial$. The coefficients of
$\mathsf A^3$ and $\mathsf B^2$ in $\wh Q$ are $Pr$ and $4r^2$, and
$\mathsf A$ enters the derivatives of the coefficients of $\wh Q$ only
through $\wh\partial\varphi=\varphi\omega$, linearly and with a factor
$\varphi$; so Step~1 shows that $\mathsf A,\mathsf B$ are bounded. Then
$\wh\partial$ preserves the valuation ring and its maximal ideal, since
$\wh\partial r=P$, $\wh\partial P=P(r\varphi-1)$ and
$\wh\partial\varphi=\varphi\omega$. The constant layer of
\eqref{eq:C2-Qhat}--\eqref{eq:C2-dhat} is the system of Step~2, so
\eqref{eq:C2-initial} holds; and the recursion for the coefficients of
$\varphi^n$ is linear with the matrix of Step~4. The determinants in
the table are therefore exactly the obstructions, and they are
nonzero.
\end{proof}

\subsubsection*{The second point at infinity}

By Lemma~\ref{lem:C2-first}, under \eqref{eq:C2-indep} we may expand at
$\mathsf F=\infty$ with coefficients in $\overline{\C(r,P)}$. We distinguish
three cases for $v/\mathsf F$: it has a pole, it tends to a nonzero limit, or it
tends to zero.

\begin{lemma}\label{lem:C2-second}
Under \eqref{eq:C2-indep}, $v/\mathsf F\to0$ in every expansion at $\mathsf F=\infty$.
\end{lemma}

\begin{proof}
\emph{Case 1: $v/\mathsf F$ has a pole.} We use the chart
\eqref{eq:C2-chart1} again; now $\zeta\to0$ and
$\varphi=\mathsf F\zeta\to0$ with $\zeta=o(\varphi)$. Substituting
$\mathsf F=\varphi/\zeta$, the function $Q$ and the system
\eqref{eq:C2-chart1} are regular at the origin of the two small
variables $\zeta,\varphi$, and the analysis of initial values and
Jacobians of Lemma~\ref{lem:C2-first} applies. It remains to exclude
that low-order mixed terms in $\zeta$ cancel the obstruction of
Step~4. Solve $Q=\partial Q=0$ for $\mathsf A,\mathsf B$ and substitute
into $\partial^2Q$; this gives a power series
$\mathcal R(\zeta,\varphi)$. By the table, the first nonzero term of
$\mathcal R(0,\varphi)$ has degree $2$, $1$, $3$ in the three
branches $(\mathsf A_0,\mathsf B_0)=(0,0)$, $(-1,\frac12)$, $(-2,0)$.
A monomial $\zeta^i\varphi^j$ equals $\zeta^{i+j}\mathsf F^j$, so the
homogeneous part of $\mathcal R$ of total degree $m$ is the coefficient
of $\zeta^m$, read as a polynomial in the free variable $\mathsf F$. We
show that these parts vanish below the listed degrees. For the second
branch there is nothing to show. Put $\mathsf G=\mathsf F+2\iu f/r$. In the
first and third branches the coefficients of $\zeta$ in
$\mathsf A,\mathsf B$ are
\[
\begin{array}{c|cc}
  (\mathsf A_0,\mathsf B_0) & \mathsf A_1 & \mathsf B_1\\ \hline
  (0,0) & 2\iu(w_x-2W)(P+r)-2\mathsf GP-5\mathsf Gr+2\iu f & 0\\
  (-2,0) & (-2\iu w_x+6\iu W+6\mathsf G)P+\mathsf Gr-2\iu f & 4\mathsf GP
\end{array}
\]
and substituting them into $Q,\partial Q,\partial^2Q$ gives zero at
order $\zeta$; this settles the first branch. In the third branch,
with $\mathsf A=\mathsf A_0+\zeta \mathsf A_1+\zeta^2\mathsf A_2$ and
$\mathsf B=\mathsf B_0+\zeta \mathsf B_1+\zeta^2\mathsf B_2$, the
determinant of the coefficients of $\zeta^2$ of the three expressions
in the basis $(\mathsf A_2,\mathsf B_2,1)$ is zero, so these three
equations are consistent and the part of degree two of $\mathcal R$
vanishes. This computation needs \eqref{eq:C2-chart1} only modulo
$\zeta^3$, where $L=1-\frac12r^2P\zeta^2$ and
$\iu P^2\zeta^3D_sk=-2afP^2\zeta^2$. The two tables of coefficients
and the vanishing of these determinants are verified by
certificate~\cert{sec06_mixed/sec06_02_transcendence_bound}. Hence,
along any series with $\zeta=o(\varphi)$, the leading term of
$\mathcal R$ is still the pure $\varphi$-term of the table, which is
nonzero: a contradiction.

\emph{Case 2: $v/\mathsf F$ tends to a nonzero limit.} Use the same
$\zeta$ and $\varphi$; now $\varphi$ tends to a nonzero limit. As
$\zeta\to0$ with $\varphi$ fixed, $Q$ tends to $\wh Q$, and the
coefficients of $\mathsf A^3$ and $\mathsf B^2$ in $Q$ tend to $Pr$ and
$4r^2$; so if $\mathsf A$ or $\mathsf B$ has a pole, the argument of
Step~1 of Lemma~\ref{lem:C2-first} gives a contradiction. Since
$\partial r$, $\partial P$ are bounded and
$\partial(\mathsf F^{-1})=O(\mathsf F^{-2})$, the derivation $\partial$
preserves the valuation ring and its maximal ideal; passing to constant
layers term by term we obtain a solution of
\eqref{eq:C2-Qhat}--\eqref{eq:C2-dhat} in the residue field, with
$\varphi\neq0$ and with $r,P$ algebraically independent. We show that
such a solution does not exist. Put
\[
  V_1=\frac1\varphi,\qquad H_1=\mathsf AV_1,\qquad J_1=\frac{\mathsf BV_1^2}{P},\qquad
  \mathcal D=\frac{V_1}{P}\,\wh\partial .
\]
Then \eqref{eq:C2-dhat} becomes
\begin{equation}\label{eq:C2-D7}
  \mathcal Dr=V_1,\quad \mathcal DP=r-V_1,\quad
  2P\,\mathcal DV_1=V_1(r-H_1-2V_1),\quad
  \mathcal DH_1=J_1-3V_1,\quad \mathcal DJ_1=0 .
\end{equation}
With $X_1=P/r$, $X_2=V_1/r$, $X_3=H_1/r$, $X_4=J_1P/r^2$ and
$\mathcal T=(P/r)\mathcal D$ this gives
\begin{equation}\label{eq:C2-ratios}
\begin{aligned}
  \mathcal TX_1&=X_1\bigl(1-(1+X_1)X_2\bigr),&\quad
  \mathcal TX_2&=X_2\Bigl(\frac{1-X_3}{2}-(1+X_1)X_2\Bigr),\\
  \mathcal TX_3&=X_4-X_1X_2(3+X_3),&
  \mathcal TX_4&=X_4\bigl(1-(1+2X_1)X_2\bigr).
\end{aligned}
\end{equation}
After division by the common factor $r^2$, the constraint $\wh Q=0$
involves only $X_1,\dots,X_4$. The element $X_1$ is transcendental,
since $r$ and $P$ are algebraically independent. We claim that $X_2$
is algebraic over $\C(X_1)$. Otherwise $X_1,X_2$ are algebraically
independent; since $X_1,\dots,X_4$ lie in the algebraic closure of
$\C(r,P)$, which has transcendence degree two, $X_3$ and $X_4$ are
then algebraic over $\C(X_1,X_2)$. Adjoin to the field generated by
$X_1,\dots,X_4$ an element $r_\sharp$ transcendental over it, and
extend $\mathcal T$ by $\mathcal Tr_\sharp=X_1X_2r_\sharp$. The
elements $P_\sharp=X_1r_\sharp$, $V_\sharp=X_2r_\sharp$,
$H_\sharp=X_3r_\sharp$, $J_\sharp=X_4r_\sharp^2/P_\sharp$ then satisfy
\eqref{eq:C2-D7} with $\mathcal D_\sharp=(r_\sharp/P_\sharp)\mathcal T$
in place of $\mathcal D$; for instance
$\mathcal D_\sharp r_\sharp=X_2r_\sharp=V_\sharp$ and
$\mathcal D_\sharp P_\sharp=r_\sharp\bigl(1-(1+X_1)X_2\bigr)+X_1X_2r_\sharp
=r_\sharp-V_\sharp$. Hence $\varphi_\sharp=1/V_\sharp$,
$\mathsf A_\sharp=H_\sharp/V_\sharp$ and
$\mathsf B_\sharp=J_\sharp P_\sharp/V_\sharp^2$ satisfy
\eqref{eq:C2-Qhat}--\eqref{eq:C2-dhat}. Here
$\C(r_\sharp,P_\sharp,\varphi_\sharp)=\C(r_\sharp,X_1,X_2)$ has
transcendence degree three, so $r_\sharp,P_\sharp$ are algebraically
independent, $\varphi_\sharp$ is transcendental over
$\C(r_\sharp,P_\sharp)$, and $\mathsf A_\sharp=X_3/X_2$,
$\mathsf B_\sharp=X_4/X_2^2$ are algebraic over
$\C(r_\sharp,P_\sharp,\varphi_\sharp)$. This contradicts
Lemma~\ref{lem:C2-reduced}. Differentiating along
\eqref{eq:C2-ratios}, $X_3$ and $X_4$ are algebraic over $\C(X_1)$ as
well. Below, a \emph{constant} is an element annihilated by the
relevant derivation; it need not be a complex number in the large
field.

\emph{Case 2a: $J_1\neq0$.} Then $r/J_1=X_1/X_4$ and
$\vartheta:=(H_1+3r)/J_1$ are algebraic over $\C(X_1)$, and
$\mathcal D\vartheta=1$ by \eqref{eq:C2-D7}. In particular $\vartheta$
is not a complex number, since $\mathcal D$ annihilates $\C$. The field
generated by $X_1,\dots,X_4$ has transcendence degree one and is finite
over $\C(X_1)$, so by Lemma~\ref{lem:A2-base-change} it is finite over
$\C(\vartheta)$, and $R=(P+r)/J_1=(1+X_1)X_1/X_4$ is an algebraic
function of $\vartheta$. With primes denoting
$d/d\vartheta=\mathcal D$, it satisfies
\[
  2(R-R')R'''=R''(4R'-\vartheta-2R''),\qquad R''=V_1/J_1\neq0 ;
\]
indeed, by \eqref{eq:C2-D7}, $R'=r/J_1$ and $R''=V_1/J_1$, so that
$r=J_1R'$, $V_1=J_1R''$, $P=J_1(R-R')$ and $H_1=J_1(\vartheta-3R')$,
and the equation for $\mathcal DV_1$ becomes the displayed one. Let
$c\vartheta^m$ be the leading term of $R$ at $\vartheta=\infty$. If $m>2$,
comparing the coefficients of $\vartheta^{2m-3}$ in $2RR'''$ and
$4R'R''$ gives $2(m-2)=4m$, which is impossible. If $m<2$, divide by
$R''$: since the logarithmic derivative of a nonzero Puiseux series is
$O(1/\vartheta)$ (this covers $m=0,1$ as well), the left side is
$O(\vartheta^{m-1})$ while the right side has leading term $-\vartheta$.
Hence $m=2$ and $c=\frac18$. Since $R''\to\frac14$, a next term
$c_1\vartheta^\nu$ with $1<\nu<2$ would give, at order
$\vartheta^{\nu-1}$, $(\nu-1)(\nu-2)=4$, which has no rational root; so
the linear term is determined by the constant on the right and equals
$\vartheta/8$. After removing these two terms and the constant term, a
remaining leading term $c_1\vartheta^\nu$ would have $\nu<1$, $\nu\neq0$,
and again $(\nu-1)(\nu-2)=4$. Hence $R$ is a quadratic polynomial in
$\vartheta$,
$V_1=J_1/4$ is a nonzero constant, and $H_1=r-2V_1$ by \eqref{eq:C2-D7}.
Substituting $\varphi=1/V_1$, $\mathsf A=(r-2V_1)/V_1$ and $\mathsf B=4P/V_1$ into
$\wh Q$ gives $72P^3/V_1\neq0$: a contradiction.

\emph{Case 2b: $J_1=0$.} Then $H_1+3r$ is a constant $c_1$. If
$c_1\neq0$, then $r/c_1=1/(X_3+3)$, so $P/c_1$ and $V_1/c_1$ are
algebraic functions of $r/c_1$. Dividing $r,P,V_1$ by $c_1$ (and keeping
the letters) and differentiating with respect to $r$,
\[
  \frac{dP}{dr}=\frac r{V_1}-1,\qquad 2P\frac{dV_1}{dr}=4r-1-2V_1 .
\]
Let $V_1\sim cr^m$ at $r=\infty$. If $m>1$, then $P\sim-r$, and the
second equation forces $m=1$. If $m=1$, then $P/r\to1/c-1$ and the second
equation requires $2-2c=4-2c$. If $m<1$, then
$P\sim r^{2-m}/(c(2-m))$ and the second equation gives $2m/(2-m)=4$,
i.e.\ $m=\frac43$. All cases are impossible.

If $J_1=0$ and $c_1=0$, i.e.\ $H_1=-3r$, then $\wh Q=0$ becomes
\[
  \Psi:=-6X_1^3X_2^3-8X_1^2X_2^3+16X_1^2X_2^2-2X_1X_2^3+6X_1X_2^2
  -4X_1X_2-2X_2^2+8X_2-8=0 .
\]
The resultant with respect to $X_2$ of $\Psi$ and of its derivative
along \eqref{eq:C2-ratios} is
\[
  8192X_1^5(X_1+1)(3X_1-1)^2(147X_1^4-175X_1^3-71X_1^2-11X_1-1),
\]
which does not vanish since $X_1$ is transcendental. The value
$72P^3/V_1$, the polynomial $\Psi$ and this resultant are verified by
certificate~\cert{sec06_mixed/sec06_02_transcendence_bound}. This
excludes Case~2.
\end{proof}

\subsubsection*{The remaining branch}

Assume \eqref{eq:C2-indep} and $v/\mathsf F\to0$. Put $T=1/\mathsf F$,
$\partial=PTD_s/r$, and
\[
  \mathsf A=\frac{\iu\Kc T}{r},\qquad \mathsf B=\frac{\iu kPT^2}{r^2},\qquad
  \hat Y=\iu Y,\qquad X_\pm=v\pm\hat Y,\qquad X_+X_-=r^2P .
\]
These are the normalised coefficients of this branch. For the moment
$\iu$ may be either square root of $-1$. Since $Tv,TY\to0$,
\eqref{eq:C2-axis} gives $\partial P\to P$, $\partial r\to0$ and
$\partial T/T\to0$; for instance
$\partial T/T=2fPT^2(a+Y/r^2)/r$. Hence $\partial$ acts term by term on
Puiseux series in $T$ with coefficients in $\overline{\C(r,P)}$ without
lowering orders, and on leading coefficients it acts as $P\partial_P$
(Lemma~\ref{lem:A2-derivation}). We further put
\[
  \tilde{\mathsf B}=\frac{\mathsf B}P,\quad c_+=\frac{TX_+}{2r^2},\quad
  c_-=\frac{TX_-}{2r^2P},\quad m_\pm=c_+\pm Pc_-,\quad
  \varkappa=\frac{\iu g}{4f^2},\quad
  \eta=\frac{2fPT^2}{r}\Bigl(a-\frac{\iu m_-}{T}\Bigr),
\]
so that $v=r^2m_+/T$, $\hat Y=r^2m_-/T$ and $c_+c_-=T^2/(4r^2)$.
Finally let $\mathcal Q=P^3T^4\Phi/r^3$.

\begin{lemma}\label{lem:C2-normalise}
In this branch $\mathsf A,\mathsf B$ are bounded, and after a choice of the sign of
$\iu$ we have $\mathsf A\to1$, $\mathsf B\to0$; moreover $\tilde{\mathsf B},c_+,c_-,T\to0$, and
\begin{equation}\label{eq:C2-weighted-system}
\begin{aligned}
  \partial r&=Prm_+,\qquad \partial P=P(1-rm_+),\qquad \partial T=T\eta,\\
  \partial \mathsf A&=P\tilde{\mathsf B}-3Pm_--\frac{6\iu fPm_+T}{r}+\mathsf A(\eta-Pm_+),\\
  \partial\tilde{\mathsf B}&=2(\eta-Pm_+)\tilde{\mathsf B}+\frac{\iu PT^3D_sk}{r^3},\\
  \partial c_+&=c_+\Bigl(\frac{1-\mathsf A}{2}+\eta-2Pm_+-rm_-\Bigr)
     +\frac{T^2(P^2-rP/2)}{2r^2},\\
  \partial c_-&=c_-\Bigl(\frac{\mathsf A-1}{2}+\eta-2Pm_++rm_++rm_-\Bigr)
     +\frac{T^2(P-r/2)}{2r^2},
\end{aligned}
\end{equation}
where $D_sk$ is given by \eqref{eq:C2-axis}; its contribution of lowest
weight, for the weights introduced after the proof, to
$\partial\tilde{\mathsf B}$ is $-\varkappa PT/r^2$.
\end{lemma}

\begin{proof}
By \eqref{eq:C2-axis},
$\partial X_+=\frac12(1-\mathsf A)X_++T\bigl(P^2-\frac12rP-\hat YX_+/r\bigr)$.
The logarithmic derivative $\partial X_+/X_+$ is bounded, because
$\partial$ does not lower orders, and $T/X_+=TX_-/(r^2P)\to0$; hence
$\mathsf A$ is bounded, and then the equation for $\partial \mathsf A$
(the second line of \eqref{eq:C2-weighted-system}) shows that $\mathsf B$ is
bounded. Written in $T$, $v$, $\hat Y$, the function $\mathcal Q$ is a
polynomial of degree at most four in $T$ whose coefficient of $T^0$ is
$1-(\mathsf A-\mathsf B)^2$ and whose coefficient of $T^n$ has total
degree at most $n$ in $(v,\hat Y)$; this is verified by
certificate~\cert{sec06_mixed/sec06_02_transcendence_bound}. Since
$Tv,T\hat Y\to0$, the constant layer of $\mathcal Q$ is
$1-(\mathsf A-\mathsf B)^2$, and the constant layers of
$\partial \mathsf A$ and $\partial \mathsf B$ both equal $\mathsf B$.
Changing the sign of $\iu$ if necessary, $\mathsf A-\mathsf B\to1$. If
$\mathsf B$ had a nonzero constant layer $\mathsf B_0$, then
$P\partial_P\mathsf B_0=\mathsf B_0$, i.e.\ $\mathsf B_0=\rho(r)P$ for
some $\rho(r)$ independent of $P$, and the leading coefficient $X_0$ of
$X_+$ would satisfy $P\partial_PX_0/X_0=\frac12(1-\mathsf A_0)
=-\frac12\mathsf B_0$, that is, $\partial_PX_0/X_0=-\rho(r)/2$. A
nonzero algebraic function has logarithmic derivative $O(1/P)$ at
$P=\infty$, so $\rho=0$. Hence $\mathsf A\to1$ and $\mathsf B\to0$. The
system \eqref{eq:C2-weighted-system} is obtained by substituting
$v=r^2m_+/T$, $Y=-\iu r^2m_-/T$, $\Kc=-\iu r\mathsf A/T$,
$k=-\iu r^2\tilde{\mathsf B}/T^2$ and $\mathsf F=1/T$ into
\eqref{eq:C2-axis}, and the remaining assertions follow.
\end{proof}

\parhead{Weights}
Let
\[
  \delta=\min\Bigl(\ord\tilde{\mathsf B},\ \ord c_+,\ \tfrac12\ord c_-,\
  \tfrac12\ord T\Bigr)>0,
\]
where $\ord0=+\infty$, and give $P,\tilde{\mathsf B},c_+,c_-,T$ the
weights $-1,1,1,2,2$ and $r,\mathsf A$ the weight $0$. Then $m_\pm$ has
weight $1$ and every term of $\eta$ has weight at least $2$. Every
right-hand side of \eqref{eq:C2-weighted-system} has weight at least
that of the corresponding left-hand side, as one sees term by term, and
every monomial of $\mathcal Q$, written in these variables by means of
$v=r^2m_+/T$ and $\hat Y=r^2m_-/T$, has nonnegative weight. The latter
fact is verified by
certificate~\cert{sec06_mixed/sec06_02_transcendence_bound}.

The next lemma extracts the part of top weight. We introduce a new
formal parameter $\varsigma$ and the \emph{formal flow}
$X(\varsigma)=\sum_{n\ge0}\frac{\varsigma^n}{n!}\partial^nX$ of each
variable $X$. The flow is a ring homomorphism, so
\eqref{eq:C2-weighted-system} holds along it with $\partial$ replaced by
$d/d\varsigma$, and so do $\mathcal Q=0$ and $c_+c_-=T^2/(4r^2)$, all
of whose $\partial$-derivatives vanish. For each variable, the
coefficient of a fixed power of $T$ in the original Puiseux series
becomes, along the flow, a formal power series in $\varsigma$; its value
at $\varsigma=0$ is the original coefficient.

\begin{lemma}[Top exponents]\label{lem:C2-top}
For every variable of weight $w$ and every order $m$, the coefficient of
order $m$ of its flow is a finite linear combination of terms
$\varsigma^ie^{k\varsigma}$ with $i\ge0$ and integers $k$ satisfying
\begin{equation}\label{eq:C2-exponent-bound}
  k\ \le\ \frac m\delta-w ,
\end{equation}
and the terms attaining equality have $i=0$. In particular, the
coefficient of each of $\tilde{\mathsf B},c_+,c_-,T$ at order $w\delta$ is
independent of $\varsigma$; equivalently, the corresponding Puiseux
coefficient $X_m$ satisfies $P\partial_PX_m=0$.
\end{lemma}

\begin{proof}
We argue by induction on the order $m$. All orders that occur are
nonnegative integer multiples of $1/n_0$ for some fixed positive
integer $n_0$, so at a given order only finitely many products of
terms of positive order contribute.

At order $0$, the equations $\partial P=P(1-rm_+)$ and
$\partial r=Prm_+$, together with the fact that the right-hand side for
$\partial \mathsf A$ has positive order, give
$P(\varsigma)=P(0)e^\varsigma$ and constant $r,\mathsf A$. At
$\varsigma=0$, each of the four small variables
$\tilde{\mathsf B},c_+,c_-,T$ has order at least $w\delta$, $w$ its
weight, by the definition of $\delta$. At a positive order $m$ we solve
first for $T,c_+,c_-,\tilde{\mathsf B}$ and then for $r,\mathsf A,P$. Each coefficient satisfies a linear equation
$\frac{d}{d\varsigma}X_m=\lambda_XX_m+S_m$, where $S_m$ involves only
coefficients already determined, and the linear coefficient $\lambda_X$
is as follows: $\lambda_T=0$ because $\eta$ has positive order;
$\lambda_{c_\pm}=0$ because $\mathsf A_0=1$ and $\eta,m_\pm$ have positive order;
$\lambda_{\tilde{\mathsf B}}=0$, the source of $\tilde{\mathsf B}$ possibly containing the
coefficient of $T$ of the same order, which is already known;
$\lambda_r=\lambda_{\mathsf A}=0$; and $\lambda_P=1$. Thus the system is
triangular within each order.

Products preserve \eqref{eq:C2-exponent-bound}: if $X_i$ has weight
$w_i$ and the exponents of its order-$m_i$ coefficient satisfy
$k_i\le m_i/\delta-w_i$, then a monomial of weight $w'=\sum w_i$ has
exponents at most $m/\delta-w'$ at order $m=\sum m_i$, and
$w'\ge w$ for the right-hand side of a variable of weight $w$. The
inverse $r^{-1}$ preserves the bound through the geometric series; a
factor $P^{-1}$, which occurs in $\mathcal Q$ but not in
\eqref{eq:C2-weighted-system}, is handled by first extracting
$P(0)e^\varsigma$, which changes its weight to $+1$. Integration of
$\varsigma^ie^{k\varsigma}$ in the equation with linear coefficient
$\lambda_X$ produces terms $\varsigma^{i'}e^{k\varsigma}$, $i'\le i$, and a
multiple of $e^{\lambda_X\varsigma}$, except at the resonance
$k=\lambda_X$, where it produces $\varsigma^{i+1}e^{k\varsigma}$. The
homogeneous term $X_m(0)e^{\lambda_X\varsigma}$ satisfies the bound
because the coefficients at $\varsigma=0$ do. All exponents $k$ that
occur are nonnegative: this holds at order $0$ and at $\varsigma=0$,
the right-hand sides of \eqref{eq:C2-weighted-system} contain no
negative power of $P$, and the integrations just described do not
create negative exponents.

Resonance occurs only at $k=0$, or at $k=1$ for $P$. For the four small
variables it lies at the top exponent $m/\delta-w$ only at the least
order $m=w\delta$ allowed by the definition of $\delta$; there the
source vanishes. Indeed, a monomial of strictly larger weight than the
left-hand side has, at order $w\delta$, only exponents $<0$ by
\eqref{eq:C2-exponent-bound}, hence contributes nothing. The monomials
of the same weight as the left-hand side are
$c_\pm\cdot\frac{\pm(1-\mathsf A)}{2}$, $-2Pm_+c_\pm$ and, in the
equation for $\tilde{\mathsf B}$, $-2Pm_+\tilde{\mathsf B}$ and
$-\varkappa PT/r^2$. At order $w\delta$ the first contribute only
$[c_\pm]_{w\delta}(1-\mathsf A_0)/2=0$, where $[c_\pm]_{w\delta}$ is
the coefficient of order $w\delta$. The products $-2Pm_+c_\pm$ and
$-2Pm_+\tilde{\mathsf B}$ contain $m_+$, of order at least $\delta$,
times the variable itself, of order at least $w\delta$. The term
$-\varkappa PT/r^2$ has order at least $\ord T\ge2\delta>\delta$. Hence
none of them contributes at order $w\delta$. For $r$ and $\mathsf A$
the top exponent at order $m>0$ is $m/\delta>0$, and for $P$ it is
$m/\delta+1>1$. Hence no positive power of $\varsigma$ multiplies a
term of top exponent. Finally, exponential polynomials with distinct
exponents are linearly independent (apply $d/d\varsigma-k$
repeatedly), so the decomposition is unique.

For the last assertion, at the order $m=w\delta$ the source vanishes
and $\lambda_X=0$, so the coefficient equals its value at
$\varsigma=0$; it is constant along the flow, and $d/d\varsigma$ acts
on Puiseux coefficients of this order as $P\partial_P$.
\end{proof}

\parhead{The top-weight system}
Keeping only the terms that attain equality in
\eqref{eq:C2-exponent-bound} amounts to keeping, in every line of
\eqref{eq:C2-weighted-system}, the terms of the same weight as the
left-hand side, and in $\mathcal Q$ the terms of weight zero. Let
$\varrho$ be a formal variable standing for $P(0)e^\varsigma$. For a
variable of weight $w$, replace the coefficient of $e^{k\varsigma}$ at
order $m=\delta(k+w)$ by its product with $\varrho^k/P(0)^k$ and sum over
$m$. This map is multiplicative on products of equal total weight and
turns $d/d\varsigma$ into $\varrho\,\partial_\varrho$. We keep the old
letters for the images and write $\dot X=\varrho\,\partial_\varrho X$.
Then $P=\varrho$; the relation $c_+c_-=T^2/(4r^2)$ has weight $3$ on the
left and $4$ on the right, so $c_+c_-=0$; $\dot T=0$ since
$\partial T=T\eta$ has weight $>2$; and by the choice of $\delta$ at
least one of $\tilde{\mathsf B},c_+,c_-,T$ has a nonzero constant term.

If $c_-=0$ put $\Lambda=Pc_+$ and $\Gamma=\varkappa P^2T/r^2$. If $c_+=0$ put
$\Lambda=P^2c_-$ and replace $(\mathsf A,\mathsf B,\Gamma)$ by
$(-\mathsf A,-\mathsf B,-\varkappa P^2T/r^2)$, where
$\mathsf B=P\tilde{\mathsf B}$. In both cases the top-weight parts of
\eqref{eq:C2-weighted-system} become
\begin{equation}\label{eq:C2-top-system}
  \dot{\mathsf A}=\mathsf B-(3+\mathsf A)\Lambda,\quad \dot{\mathsf B}=(1-2\Lambda)\mathsf B-\Gamma,\quad
  \dot\Lambda=\tfrac12\Lambda(3-\mathsf A-4\Lambda),\quad
  \dot \Gamma=2(1-\Lambda)\Gamma .
\end{equation}
Indeed, at top weight $\dot P=P$, $\dot T=0$ and $\dot r=Prm_+$. In the
case $c_-=0$ we have $Pm_\pm=Pc_+=\Lambda$, so $\dot r=r\Lambda$, and
the terms of the same weight as the left-hand side are
$P\tilde{\mathsf B}-3Pm_--\mathsf APm_+$ for $\partial\mathsf A$,
$-2Pm_+\tilde{\mathsf B}-\varkappa PT/r^2$ for $\partial\tilde{\mathsf B}$,
and $c_+\bigl(\frac{1-\mathsf A}{2}-2Pm_+\bigr)$ for $\partial c_+$.
With $\dot{\mathsf B}=\dot P\tilde{\mathsf B}+P\dot{\tilde{\mathsf B}}$,
$\dot\Lambda=\dot Pc_++P\dot c_+$ and
$\dot \Gamma/\Gamma=2\dot P/P+\dot T/T-2\dot r/r$ this gives
\eqref{eq:C2-top-system}. In the case $c_+=0$ we have
$Pm_\pm=\pm P^2c_-=\pm\Lambda$, the term of top weight in $\partial c_-$
is $c_-\bigl(\frac{\mathsf A-1}{2}-2Pm_+\bigr)$, and the same
computation gives \eqref{eq:C2-top-system} after the change of signs.
The weight-zero part of $\mathcal Q$ is, in both cases,
\begin{equation}\label{eq:C2-top-constraint}
\begin{aligned}
  \mathcal H_0={}&1-(\mathsf A-\mathsf B)^2+\Gamma(\mathsf A-4\Lambda)\\
  &-\tfrac14\Lambda\bigl(\mathsf A^3+11\mathsf A^2+19\mathsf A+1-10\mathsf B(\mathsf A+3)\bigr)\\
  &-\tfrac12\Lambda^2(3\mathsf A^2+26\mathsf A+6\mathsf B+19)-6\Lambda^3=0 .
\end{aligned}
\end{equation}
That the weight-zero part of $\mathcal Q$ is \eqref{eq:C2-top-constraint}
in both cases is verified by
certificate~\cert{sec06_mixed/sec06_02_transcendence_bound}.

\begin{lemma}\label{lem:C2-weighted}
In the remaining branch,
\begin{equation}\label{eq:C2-remaining}
  \ord\tilde{\mathsf B}=\delta,\qquad c_+=o(\tilde{\mathsf B}),\qquad
  c_-=o(\tilde{\mathsf B}^2),\qquad T=o(\tilde{\mathsf B}^2).
\end{equation}
\end{lemma}

\begin{proof}
Let $\mathfrak D$ be the derivation defined by the right-hand sides of
\eqref{eq:C2-top-system}, $\mathcal H_j=\mathfrak D^j\mathcal H_0$,
$\mathcal M=\mathsf A-4\Lambda$ and $\mathcal N=-\mathcal H_0|_{\Gamma=0}$. The
constraint $\mathcal H_0=0$ gives $\Gamma=\mathcal N/\mathcal M$ when
$\mathcal M\neq0$; put
$\mathcal Z_j=\mathcal M^{\deg_\Gamma\mathcal H_j}\mathcal H_j(\mathsf A,\mathsf B,\Lambda,\mathcal N/\mathcal M)$.
The degrees of $\mathcal Z_1,\mathcal Z_2,\mathcal Z_3$ in $\mathsf B$ are
$3,4,4$, and
\[
  \gcd\Bigl(\operatorname{Res}_{\mathsf B}(\mathcal Z_1,\mathcal Z_2),\,
  \operatorname{Res}_{\mathsf B}(\mathcal Z_1,\mathcal Z_3)\Bigr)
  =\Lambda^2(\mathsf A-4\Lambda)^4
\]
up to a nonzero rational factor. This greatest common divisor is
verified by certificate~\cert{sec06_mixed/sec06_02_transcendence_bound}.
Here a \emph{constant} is an element annihilated by $\mathfrak D$, that
is, a series in $\varrho$ reduced to its constant term; a nonconstant
element is transcendental over $\Q$.

If $\Lambda$ is not constant and $\mathcal M\neq0$, then
$\Gamma=\mathcal N/\mathcal M$, all $\mathcal Z_j$ vanish, and the two
resultants vanish at $(\mathsf A,\Lambda)$ by
Lemma~\ref{lem:A2-resultant}; by Lemma~\ref{lem:A2-gcd}(b), applied in
$\Q[\Lambda,\mathsf A]$ with $\Lambda$ transcendental, their common
factor $\Lambda^2(\mathsf A-4\Lambda)^4$ vanishes as well, which forces
$\mathcal M=0$, a contradiction. If $\Lambda$ is not constant and
$\mathcal M=0$, then $\mathsf A=4\Lambda$, and comparing
$\dot{\mathsf A}=4\dot\Lambda=2\Lambda(3-8\Lambda)$ with the first
equation of \eqref{eq:C2-top-system} gives
$\mathsf B=9\Lambda-12\Lambda^2$; then \eqref{eq:C2-top-constraint}
becomes a polynomial in $\Lambda$ with constant term $1$, which cannot
vanish at the transcendental $\Lambda$. If $\Lambda$ is a nonzero
constant, then \eqref{eq:C2-top-system} gives successively
$\mathsf A=3-4\Lambda$, $\mathsf B=(3+\mathsf A)\Lambda=(6-4\Lambda)\Lambda$,
$\Gamma=(1-2\Lambda)\mathsf B$ and $(1-\Lambda)\Gamma=0$. Hence $\Lambda=1$, or
$\Gamma=0$ and then $\Lambda=\frac12$ or $\mathsf B=0$, that is,
$\Lambda=\frac32$. For $\Lambda=1,\frac12,\frac32$ the left-hand side
$\mathcal H_0$ of \eqref{eq:C2-top-constraint} equals
$4,-\frac94,\frac74$, respectively, which is impossible. Hence
$\Lambda=0$. Then \eqref{eq:C2-top-system} reads
$\dot{\mathsf A}=\mathsf B$, $\dot{\mathsf B}=\mathsf B-\Gamma$, $\dot \Gamma=2\Gamma$
and gives $\Gamma=c_\Gamma\varrho^2$, $\mathsf B=c_{\mathsf B}\varrho-\Gamma$ and
$\mathsf A=\mathsf A_0+c_{\mathsf B}\varrho-\Gamma/2$ with constants
$c_\Gamma,c_{\mathsf B}$. Then $\mathsf A-\mathsf B=\mathsf A_0+c_\Gamma\varrho^2/2$,
and the coefficient of $\varrho^4$ in \eqref{eq:C2-top-constraint} is
$-\frac34c_\Gamma^2$, so $c_\Gamma=0$. Since $\varkappa\neq0$, the top parts of
$T$ and of $c_\pm$ vanish, so only $\tilde{\mathsf B}$ attains
$\delta$; this is \eqref{eq:C2-remaining}.
\end{proof}

\begin{lemma}\label{lem:C2-final}
The branch \eqref{eq:C2-remaining} does not occur.
\end{lemma}

\begin{proof}
Put $\omega_-=X_-/P=r^2/X_+$. By \eqref{eq:C2-remaining},
$T/\omega_-=o(\tilde{\mathsf B})$, $T\omega_-=o(\tilde{\mathsf B}^2)$ and $T=o(\tilde{\mathsf B}^2)$.
Regard $\mathcal Q=0$ as an equation for $\mathsf A$, with $\omega_-,\mathsf B$ as
parameters. At $T=0$ it has the root $\mathsf A=1+\mathsf B$, at which its derivative
in $\mathsf A$ is $-2$; hence it has a unique solution
\[
  \mathsf A_*=1+\mathsf B+\sum_{n\ge1}\alpha_nT^n .
\]
By the degree bound in the proof of Lemma~\ref{lem:C2-normalise} (the
coefficient of $T^n$ in $\mathcal Q$ has total degree at most $n$ in
$(v,\hat Y)$) and by $v=(r^2/\omega_-+P\omega_-)/2$,
$\hat Y=(r^2/\omega_--P\omega_-)/2$, which follow from $X_+=r^2/\omega_-$ and
$X_-=P\omega_-$, the coefficient $\alpha_n$ is a Laurent polynomial in
$\omega_-$ with exponents in $[-n,n]$ and coefficients polynomial in
$\mathsf B$. Under \eqref{eq:C2-remaining} the
series converges in the valuation topology and, by simplicity of the
root, equals $\mathsf A$. If
$\mathcal Q=1-(\mathsf A-\mathsf B)^2+\sum_{n=1}^4T^nQ_n^*$, then, with all terms
evaluated at $\mathsf A=1+\mathsf B$,
\[
  2\alpha_1=Q_1^*,\quad 2\alpha_2=Q_2^*+\partial_{\mathsf A}Q_1^*\alpha_1-\alpha_1^2,\quad
  2\alpha_3=Q_3^*+\partial_{\mathsf A}Q_2^*\alpha_1+\partial_{\mathsf A}Q_1^*\alpha_2
   +\tfrac12\partial_{\mathsf A}^2Q_1^*\alpha_1^2-2\alpha_1\alpha_2 .
\]
Substitute $\mathsf A_*$ into the equation for $\partial \mathsf A$ and into the chain
rule for $\partial \mathsf A_*$, and let
\[
  \mathcal S=\frac{(\partial \mathsf A)_{\mathrm{rhs}}-\partial \mathsf A_*}{TP^3}
  =\sum_{n\ge0}T^n\mathcal S_n ,
\]
which must vanish. The exponents of $\omega_-$ in $\mathcal S_n$ lie in
$[-n-1,n+1]$, and $\mathcal S_n$ is polynomial in $\tilde{\mathsf B}$;
this follows from \eqref{eq:C2-weighted-system} by induction, or, as
for $\alpha_n$, from the degree bound in $(v,\hat Y)$ and the
expressions of $v$ and $\hat Y$ in terms of $\omega_-$. The needed
coefficients are
\begin{equation}\label{eq:C2-S}
\begin{aligned}
  \mathcal S_0={}&\frac{\tilde{\mathsf B}(4\omega_--\frac32\varkappa)}{r^2}
   +\tilde{\mathsf B}^2\Bigl(\frac{P\omega_-}{8r^2}-\frac{\omega_-}{8r}+\frac5{8\omega_-}\Bigr)\\
   &+\tilde{\mathsf B}^3\Bigl(-\frac{3P^2\omega_-}{8r^2}+\frac P{8\omega_-}\Bigr)
   +\tilde{\mathsf B}^4\Bigl(-\frac{P^3\omega_-}{32r^2}-\frac{P^2}{32\omega_-}\Bigr),\\
  [\omega_-^{-2}]\mathcal S_1={}&\tfrac7{16}\tilde{\mathsf B}+O(\tilde{\mathsf B}^2),\qquad
  [\omega_-^{-1}]\mathcal S_1=\frac{53\varkappa}{8r^2}+O(\tilde{\mathsf B}),\qquad
  [\omega_-^{-3}]\mathcal S_2=O(\tilde{\mathsf B});
\end{aligned}
\end{equation}
they require only $\alpha_1,\alpha_2,\alpha_3$. These coefficients,
computed from $\mathcal Q$ and \eqref{eq:C2-weighted-system}, are
verified by certificate~\cert{sec06_mixed/sec06_02_transcendence_bound}.

If $\omega_-$ has a pole, the leading term of $\mathcal S$ is
$4\tilde{\mathsf B}\omega_-/r^2$: the other terms of $\mathcal S_0$ are smaller, and
$T\omega_-=o(\tilde{\mathsf B}^2)$ controls the terms with $n\ge1$. If $\omega_-$ is a
unit, then necessarily $\omega_-\to\frac38\varkappa$. By
\eqref{eq:C2-weighted-system} (or from $\omega_-=r^2/X_+$),
\[
  \partial r=o(\tilde{\mathsf B}^2),\quad \partial P=P+o(\tilde{\mathsf B}^2),\quad
  \frac{\partial\omega_-}{\omega_-}=\tfrac12P\tilde{\mathsf B}+o(\tilde{\mathsf B}^2),\quad
  \partial\tilde{\mathsf B}=o(\tilde{\mathsf B}^2),
\]
so that $\partial\mathcal S=\frac{17}{8}P\tilde{\mathsf B}^2\omega_-/r^2+o(\tilde{\mathsf B}^2)$,
which cannot vanish; differentiating term by term is legitimate since
$\partial$ preserves the valuation. Finally let $\omega_-\to0$. By
\eqref{eq:C2-S},
\[
  \mathcal S=-\frac{3\varkappa\tilde{\mathsf B}}{2r^2}+\frac{5\tilde{\mathsf B}^2}{8\omega_-}
  +o(\tilde{\mathsf B})+o(\tilde{\mathsf B}^2/\omega_-);
\]
for instance the negative powers in $T\mathcal S_1$ are
$O(T/\omega_-+\tilde{\mathsf B}T/\omega_-^2)$, and the terms with $n\ge2$ are
$O((T/\omega_-)^n/\omega_-)$. Hence $\omega_-$ has the same order as
$\tilde{\mathsf B}$, and then
\[
  \partial r=o(\tilde{\mathsf B}),\quad \partial P=P+o(\tilde{\mathsf B}),\quad
  \frac{\partial\omega_-}{\omega_-}=\tfrac12P\tilde{\mathsf B}+o(\tilde{\mathsf B}),\quad
  \partial\tilde{\mathsf B}=o(\tilde{\mathsf B}^2),\quad \frac{\partial T}{T}=o(\tilde{\mathsf B}).
\]
In $T\mathcal S_1$ only
$T\bigl(\frac{7\tilde{\mathsf B}}{16\omega_-^2}+\frac{53\varkappa}{8r^2\omega_-}\bigr)$
might fail to be $o(\tilde{\mathsf B}^2)$; its coefficients do not contain $P$
explicitly, so its derivative is $o(\tilde{\mathsf B}^2)$. By the last item of
\eqref{eq:C2-S}, $T^2\mathcal S_2=o(\tilde{\mathsf B}^2)$, and for $n\ge3$ the
degree bound gives $T^n\mathcal S_n=o(\tilde{\mathsf B}^2)$. Therefore
\[
  \partial\mathcal S=-\frac{5P\tilde{\mathsf B}^3}{16\omega_-}+\frac{P\tilde{\mathsf B}^3}{8\omega_-}
  +o(\tilde{\mathsf B}^2)=-\frac{3P\tilde{\mathsf B}^3}{16\omega_-}+o(\tilde{\mathsf B}^2),
\]
which again contradicts $\mathcal S=0$.
\end{proof}

\subsubsection*{The case of dependent \texorpdfstring{$r$}{r} and \texorpdfstring{$E$}{E}}

\begin{lemma}\label{lem:C2-dependent}
If $r$ and $E$ are algebraically dependent, then every element of
$\mathcal F$ is algebraic over $\C(r)$.
\end{lemma}

\begin{proof}
If $E_r=0$, the proof of Lemma~\ref{lem:C2-reduction} shows that $v$,
and then every element of $\mathcal F$, is algebraic over $\C(r)$.
Let $E_r\neq0$ and suppose that $v$ is transcendental over $\C(r)$.
Since $P=E-r$ is algebraic over $\C(r)$, $Y$ is algebraic over
$\C(r,v)$ by $v^2+Y^2=r^2P$; differentiating $\mathsf F=E_rv/r$ and
using $D_s\mathsf F=-2f(a+Y/r^2)$ expresses $D_sv$, and then $\Kc$ and
$k$, as in the proof of Lemma~\ref{lem:C2-reduction}. Hence all
elements of $\mathcal F$ are algebraic over $\C(r,v)$. Expand at
$v=\infty$ with coefficients in $\overline{\C(r)}$ and choose $\iu$
with $L=\iu Y/v\to1$. Now $\varphi=\mathsf F/v=E_r/r$ is a nonzero
unit. Differentiating $\mathsf F=E_rv/r$ gives $D_sv=O(v^2)$, and the
equations for $D_sv$ and $D_s\Kc$ give $\Kc=O(v)$ and $k=O(v^2)$.
Hence $\partial=(P/v)D_s$ preserves the valuation (since $\partial r=P$
and $\partial v/v=PD_sv/v^2$ are bounded), and the normalised
coefficients $\mathsf A=\iu\Kc/v$, $\mathsf B=\iu kP/v^2$ are bounded;
passing to constant layers in \eqref{eq:C2-chart1} and in $Q=0$ gives
\eqref{eq:C2-Qhat}--\eqref{eq:C2-dhat}, since $\zeta=1/v\to0$ while
$\varphi=\mathsf F\zeta$ is fixed.

Define $V_1,H_1,J_1$, $\mathcal D$, $X_1,\dots,X_4$ and $\mathcal T$ as
in Case~2 of Lemma~\ref{lem:C2-second}; here $X_2=V_1/r=1/E_r$. If
$X_1$ is not constant, it is transcendental over $\C$, and the four
constant layers, which lie in $\overline{\C(r)}$, are algebraic over
$\C(X_1)$; then Cases~2a and~2b of the proof of
Lemma~\ref{lem:C2-second} apply verbatim. The independence of $r$ and
$P$ was used in Case~2 only to show that $X_2,X_3,X_4$ are algebraic
over $\C(X_1)$, which is now automatic. If $X_1$ is constant, then
$X_1\neq0$ and
\eqref{eq:C2-ratios} successively forces
\[
  X_2=\frac{1}{1+X_1},\qquad X_3=-1,\qquad X_4=2X_1X_2\neq0,
\]
whereas the last equation of \eqref{eq:C2-ratios} requires
$X_4\bigl(1-(1+2X_1)X_2\bigr)=0$; a contradiction. Hence $v$ is algebraic
over $\C(r)$, and then so is every element of $\mathcal F$, as in the
proof of Lemma~\ref{lem:C2-reduction}.
\end{proof}

\begin{proof}[Proof of Proposition~\ref{prop:C2-trdeg}]
By Lemma~\ref{lem:C2-reduction} it suffices to exclude
\eqref{eq:C2-indep}. Under \eqref{eq:C2-indep}, $v$ is algebraic over
$\C(r,P,\mathsf F)$ by Lemma~\ref{lem:C2-first}, so every expansion at
$\mathsf F=\infty$ is defined; Lemma~\ref{lem:C2-second} leaves only the branch
$v/\mathsf F\to0$, which is excluded by Lemmas~\ref{lem:C2-normalise},
\ref{lem:C2-weighted} and~\ref{lem:C2-final}. Since $\mathsf F$ is
transcendental over $\C(r,P)$ under \eqref{eq:C2-indep}, it has a point
at infinity, and we obtain a contradiction. The second assertion is
Lemma~\ref{lem:C2-dependent}.
\end{proof}

\subsection{Transcendence degree one}\label{sec:C3}

In this subsection we exclude the case in which all axis data are
algebraic over $\C(r)$ (Proposition~\ref{prop:C3-curve}); this is
case~(i) of the proof of Theorem~\ref{thm:mixed-circle}. All elements
of $\mathcal F$ are then algebraic functions of $r$. We study their
Puiseux expansions at all points of the corresponding curve: $E$ has no
poles at finite points, and the behaviour at $r=0$ and at $r=\infty$
is determined by comparing leading terms in \eqref{eq:C1-kprime} and in
the constraint $\Phi=0$. Two combinations of the data then have no
poles at all, hence are constant, and they determine all data
explicitly; the explicit formulas contradict \eqref{eq:C1-kprime}.

\begin{proposition}\label{prop:C3-curve}
In the formal setting of Section~\ref{sec:C1}, it is impossible that
every element of $\mathcal F$ is algebraic over $\C(r)$.
\end{proposition}

\parhead{Notation and rules}
In this subsection $\mathsf U=r'/r$, $P=\mathsf U^2+t^2$, $E=r+P$, $\mathsf F=2f\sigma$ and $\Kc$
are as in \eqref{eq:C1-variables}, $\iu$ is a square root of $-1$, and
a subscript $r$ denotes the derivative with respect to $r$ of an element
algebraic over $\C(r)$, i.e.\ $X_r=X'/r'$. Thus
\begin{equation}\label{eq:C3-eqs}
  E'=r\mathsf F,\qquad \mathsf F'=-2f\Bigl(a+\frac tr\Bigr),\qquad k=\Kc'+3rt\mathsf F+6f\mathsf U,
\end{equation}
$k'$ is given by \eqref{eq:C1-kprime}, and
\begin{equation}\label{eq:C3-identities}
  \mathsf F=\mathsf UE_r,\qquad \mathsf F_r=-\frac{2f}{r\mathsf U}\Bigl(a+\frac tr\Bigr),\qquad
  \Kc=(rE_r-2E)t-2(E-r)rt_r ;
\end{equation}
the third identity follows from $2\mathsf U(t\mathsf U'-\mathsf Ut')=tP'-2Pt'$. Near two kinds of
poles we also use the constraint \eqref{eq:C2-constraint}, written as
\begin{equation}\label{eq:C3-constraint}
  \Pi'-\mathsf U\Pi=3fr\,\sigma_x'
\end{equation}
with \eqref{eq:C2-B1-quantities}--\eqref{eq:C2-constraint-parts}.

By a \emph{point of the curve} we mean a value $r_0\in\C\cup\{\infty\}$
of $r$ together with a branch, that is, an embedding of $\mathcal F$
into the field of Puiseux series in $r-r_0$ (in $1/r$ if $r_0=\infty$)
with complex coefficients; it gives a Puiseux expansion of all elements
of $\mathcal F$ at $r_0$ (Lemmas~\ref{lem:A2-puiseux}
and~\ref{lem:A2-derivation}). The \emph{growth order} of a nonzero
element at a finite point $r_0$ is minus its order in $r-r_0$, that is,
its pole order when it is positive; at $r_0=\infty$ it is the degree of
the element, the largest exponent of $r$ that occurs in it. If an element
has no pole at any finite point and at any branch over $\infty$, then the
coefficients of its monic minimal polynomial over $\C(r)$, being
elementary symmetric functions of its conjugates, are rational functions
without poles, hence constants, and the element is constant
(Lemma~\ref{lem:A2-constancy}). On these expansions
$D_s=d/ds$ acts as $r\mathsf U\partial_r$. At $r=0$ or
$r=\infty$, if a nonzero element has leading term $cr^\mu$ with
$\mu\neq0$, then the leading term of its derivative is $\mu cr^\mu \mathsf U$; if
$\mu=0$, the derivative is $o(\mathsf U)$. Only these rules of termwise
differentiation are used.

\begin{proof}[Proof of Proposition~\ref{prop:C3-curve}]
\emph{Step 0: $E$ is not constant.} If $E$ were constant, then $\mathsf F=0$,
$t=-ar$, $\mathsf U^2=E-r-a^2r^2$ and $\Kc=4aEr-2ar^2$. Hence $\mathsf U'=-r/2-a^2r^2$,
and $k'=\Kc''+6f\mathsf U'$ is a polynomial in $r$, whereas the right-hand side
of \eqref{eq:C1-kprime} contains the nonzero term $-g/r$. So $E$ is not
constant.

\emph{Step 1: $E$ has no pole at a finite point $r_0\neq0$.} Let
$\rho=r-r_0$ be the local parameter. Suppose $E\sim c_E\rho^{-\delta}$
with $\delta>0$ and $\mathsf U\sim u_0\rho^{-m}$. Then $\mathsf F=\mathsf UE_r$ has growth order
$m+\delta+1$. If this is not positive, then $m<-1$, $t$ has a pole and
$\mathsf F'$ is bounded, contradicting \eqref{eq:C3-eqs}. If it is positive and
$m\ge-1$, the pole order $2m+\delta+2$ of $\mathsf F'$ exceeds $m$ and is at least
$\delta$, so $t$ must have this pole order, which contradicts
$E=r+\mathsf U^2+t^2$. If $m<-1$, then $t\sim t_0\rho^{-n}$ with $\delta=2n$,
$n>0$, and comparing in $\mathsf F'$ gives $m=-1-n/2$. Then $\mathsf F$ has pole order
$3n/2$, and $D_s$ lowers growth orders by at least $n/2$. The definition of
$\Kc$ gives $\Kc=O(\rho^{-3n})$, hence $k'=O(\rho^{-2n})$, whereas the term
$-gr\mathsf F^2/(4f^2)$ in \eqref{eq:C1-kprime} alone has pole order $3n$.

Still at $r_0\neq0$, $E$ is now bounded. If $\mathsf U\sim u_0\rho^{-m}$ with
$m>0$, then $t\sim\iu \mathsf U$. By \eqref{eq:C3-identities}, $\mathsf F_r=O(1)$, so
$\mathsf F$ is bounded and $E_r=O(\rho^m)$. If $P(r_0)\neq0$, then $\Kc$ has pole
order $m+1$ by \eqref{eq:C3-identities}; if $P(r_0)=0$, then $P\sim-\rho$
and $\Kc\sim-2r_0(1+m)t$. In both cases $\Kc''$ has strictly larger pole
order than every other term of \eqref{eq:C1-kprime}. Hence $\mathsf U$ and $t$ are
bounded. Finally $\mathsf F$ is bounded: if $\mathsf U=O(\rho)$ this follows from
$\mathsf F=\mathsf UE_r$, and otherwise a pole of $\mathsf F$ would give a pole of $\mathsf F'$,
contradicting the boundedness of $\mathsf F'$.

\emph{Step 2: $E$ has no pole at $r=0$.} Suppose $E\sim c_Er^{-\delta}$,
$\delta>0$, and $\mathsf U\sim u_0r^{-m}$. If $m>0$, the pole order of $\mathsf F'$ is
$2m+\delta+1$, which forces $t$ to have pole order $2m+\delta$,
contradicting the definition of $E$. If $m\le0$, then $t\sim t_0r^{-n}$
with $\delta=2n$, $n>0$. Since $\mathsf F'$ has a pole, so has $\mathsf F$, and comparing
pole orders gives $m=-n/2$. Then $\mathsf F$ has pole order $1+3n/2$ and
$k'=O(r^{-2n})$, whereas $-gr\mathsf F^2/(4f^2)$ alone has the highest pole
order $1+3n$. Hence $E$ is bounded at $r=0$.

\emph{Step 3: at $r=0$,}
\begin{equation}\label{eq:C3-F-at-zero}
  \mathsf F=\frac{2f\iu}{r}+O(1),\qquad \iu^2=-1 .
\end{equation}
If $\mathsf U$ is bounded, then $t$ is bounded, $r\mathsf F=E'\to0$, and $\Kc,k,k'$ are
bounded; then the term $-g/r$ in \eqref{eq:C1-kprime} cannot be
cancelled. So let
\[
  \mathsf U\sim u_0r^{-m},\quad m>0,\qquad t=\iu \mathsf U(1-P/\mathsf U^2)^{1/2}
\]
with the branch of the square root tending to $1$. By
\eqref{eq:C3-identities},
\[
  \mathsf F\sim\frac{2f\iu}{r},\quad
  E=E_0+\frac{2f\iu}{m \mathsf U}(1+o(1)),\quad
  \tilde{\mathsf F}:=\mathsf F-\frac{2f\iu}{r},\quad
  \tilde{\mathsf F}_r=\frac{f\iu P}{r^2\mathsf U^2}(1+o(1))-\frac{2fa}{r\mathsf U}.
\]
If $E_0\neq0$, then $m>\frac12$ already gives
\eqref{eq:C3-F-at-zero}, while $m=\frac12$ would give $\tilde{\mathsf F}_r$ a
nonzero term in $r^{-1}$, which the derivative of an algebraic function
cannot have. If $E_0=0$, then $P=O(r^m+r)$; $m>\frac13$ gives
\eqref{eq:C3-F-at-zero}, and $m=\frac13$ is impossible for the same
reason. It remains to treat two branches with small exponents. In
both, $m<\frac12$, $P=O(1)$ and $\sigma=\mathsf F/(2f)\sim\iu/r$. Since
$D_s=r\mathsf U\partial_r$ and $\mathsf U\sim u_0r^{-m}$, the
differentiation rules above give
\[
  \mathsf U'\sim-m\mathsf U^2,\quad \mathsf U''\sim2m^2\mathsf U^3,\quad
  j'\sim-\tfrac12m\mathsf U^2,\quad \tau\sim\tfrac12\iu\mathsf U,\quad
  \tau'\sim-\tfrac12\iu m\mathsf U^2,\quad t'\sim-\iu m\mathsf U^2,
\]
and $r'=r\mathsf U=o(\mathsf U^3)$. Hence
$-j'+3\tau^2+j^2\sim\frac12(m-1)\mathsf U^2$,
$j'-\tau^2+j^2\sim\frac12(1-m)\mathsf U^2$,
$-\tau'-\mathsf U\tau\sim\frac12\iu(m-1)\mathsf U^2$,
$r_y\sim-r(-\iu m\mathsf U^2+\iu\mathsf U^2)$ and
$t_y=\mathsf U''+\mathsf U\mathsf U'-(t+W)t'+r'\sim(2m^2-m-m)\mathsf U^3$.
These are the first two lines of
\begin{equation}\label{eq:C3-small-estimates}
\begin{gathered}
  I_*\sim\frac{(m-1)\mathsf U^2}{2r},\qquad V_*\sim\frac{(1-m)\mathsf U^2}{2r},\qquad
  J_*\sim\frac{\iu(m-1)\mathsf U^2}{2r},\\
  r_y\sim-\iu(1-m)r\mathsf U^2,\qquad t_y\sim2m(m-1)\mathsf U^3,\\
  r_x=o(\mathsf U^2),\qquad t_x=o(\mathsf U^3/r),\qquad \sigma_x'=o(\mathsf U^3/r^2).
\end{gathered}
\end{equation}
In $r_x=2rI_*+\sigma r_y$ the two leading terms are $(m-1)\mathsf U^2$
and $(1-m)\mathsf U^2$, which cancel. In $t_x$ the terms $2J_*'$,
$-2tV_*$ and $\sigma t_y$ have the leading terms
$\iu(1-m)(2m+1)\mathsf U^3/r$, $-\iu(1-m)\mathsf U^3/r$ and
$-2\iu m(1-m)\mathsf U^3/r$ (for $J_*'$ note that $J_*$ has order
$-2m-1$ in $r$), and the sum of their coefficients is
$(1-m)(2m+1)-(1-m)-2m(1-m)=0$. In $\sigma_x'$, the terms $-t_x/r$ and
$tr_x/r^2$ are $o(\mathsf U^3/r^2)$; the terms
$-f/r^2-f\sigma^2=-f(\sigma^2+r^{-2})$ are $o(r^{-2})$ because
$\sigma\sim\iu/r$; and the remaining terms are $O(\mathsf U^2/r)$. All
of these are $o(\mathsf U^3/r^2)$, since $\mathsf U\to\infty$ and
$r/\mathsf U\to0$. When $\tilde{\mathsf F}$ has a pole,
\eqref{eq:C1-kprime} and the definition of $R_0$ give
\begin{equation}\label{eq:C3-kR0}
  k'\sim-\frac{g\iu\tilde{\mathsf F}}{f},\qquad R_0\sim-\frac{g\tilde{\mathsf F}}{fr},
\end{equation}
using $\sigma^2+r^{-2}=\iu\tilde{\mathsf F}/(fr)+\tilde{\mathsf F}^2/(4f^2)$ and the
leading term of $gr\sigma(\sigma^2+r^{-2})$ in $R_0$; the terms
containing $g_1$ are only $O(1/r)$.

\emph{Case $E_0\neq0$, $m<\frac12$.} Here $P\to E_0$, so the formula
for $\tilde{\mathsf F}_r$ gives
$\tilde{\mathsf F}_r\sim f\iu E_0/(r^2\mathsf U^2)$, of order $2m-2$
in $r$, and $\tilde{\mathsf F}$ has order $2m-1$, that is, pole order
$1-2m$. In \eqref{eq:C3-identities} we have $rE_r-2E\to-2E_0$ and
$rt_r\sim-mt$, so $\Kc\sim-2E_0t+2mE_0t=2(m-1)E_0t$. In
$k=\Kc'+3rt\mathsf F+6f\mathsf U$ the last two terms give
$3rt\tilde{\mathsf F}+6f(\mathsf U+\iu t)=o(\mathsf U)$, because
$\mathsf U+\iu t=O(P/\mathsf U)$ and $rt\tilde{\mathsf F}\to0$. With
$t\sim\iu\mathsf U$ and the differentiation rules we obtain
\[
  \Kc\sim2\iu(m-1)E_0\mathsf U,\qquad k\sim\Kc'\sim-2\iu m(m-1)E_0\mathsf U^2,
  \qquad k'\sim4\iu m^2(m-1)E_0\mathsf U^3 .
\]
The orders of $k'$ in $r$ given by this formula and by
\eqref{eq:C3-kR0} are $-3m$ and $2m-1$, so $m=\frac15$. The function
$M$ is dominated by its term
$\Kc^2/(2Pr)\sim-2(m-1)^2E_0\mathsf U^2/r$, and in
$E_y=k-r(t+W)\mathsf F-2f\mathsf U$ the last two terms give $O(1)$, so
$E_y\sim k$. In $\Pi$ only $M'$, $-tE_y/r$ and $-R_0$ contribute to
the coefficient of $E_0\mathsf U^3/r$: by the differentiation rules
$M'\sim-(2m+1)\mathsf UM$, further $-tE_y/r\sim-\iu\mathsf Uk/r$, and
$-R_0\sim\iu k'/r$ by \eqref{eq:C3-kR0}. The three coefficients are
$2(1+2m)(m-1)^2$, $-2m(m-1)$ and $-4m^2(m-1)$, and their sum is
$-2(m-1)(1+2m)$. Since $\Pi$ has order $-3m-1$ in $r$, we have
$\Pi'\sim-(3m+1)\mathsf U\Pi$, so the left-hand side of
\eqref{eq:C3-constraint} divided by $E_0\mathsf U^4/r$ tends to
$2(m-1)(1+2m)(3m+2)=-\frac{728}{125}$, whereas the right-hand
side divided by the same quantity tends to zero by
\eqref{eq:C3-small-estimates}.

\emph{Case $E_0=0$, $m<\frac13$.} Put $\vartheta=2f\iu/m$. Then
$E\sim P\sim\vartheta/\mathsf U$, so
$\tilde{\mathsf F}_r\sim f\iu\vartheta/(r^2\mathsf U^3)$ and
$\tilde{\mathsf F}$ has pole order $1-3m$. In
\eqref{eq:C3-identities}, $rE_r-2E\sim(m-2)E\sim2f\iu(1-\frac2m)/\mathsf U$
and $-2(E-r)rt_r\sim2m\iu\vartheta=-4f$; together with
$t\sim\iu\mathsf U$ this gives
\[
  \Kc\to\Kc_0=-2f\Bigl(3-\frac2m\Bigr),\qquad 3rt\mathsf F+6f\mathsf U=o(\mathsf U),\qquad
  k=o(\mathsf U),\qquad k'=o(\mathsf U^2),
\]
where $3rt\mathsf F+6f\mathsf U=o(\mathsf U)$ as in the previous case, and
$\Kc'=o(\mathsf U)$ because $\Kc$ tends to a constant. Since
$\tilde{\mathsf F}$ has order $3m-1$ and $\mathsf U^2$ has order $-2m$,
the relation $k'\sim-g\iu\tilde{\mathsf F}/f=o(\mathsf U^2)$ of
\eqref{eq:C3-kR0} first gives $m>\frac15$, and then
$R_0\sim-g\tilde{\mathsf F}/(fr)=o(\mathsf U^2/r)$. In $M$, the terms
$\Kc^2/(2Pr)$ and $r\mathsf F^2/(2P)$ together give
$(\Kc_0^2-4f^2)\mathsf U/(2\vartheta r)$, the terms $-3\mathsf U\mathsf F$
and $2ft/r$ give $-4f\iu\mathsf U/r$, and all other terms are
$o(\mathsf U/r)$; as in the previous case $E_y=O(1)$. Thus
\[
  M=\Bigl(\frac{\Kc_0^2-4f^2}{2\vartheta}-4f\iu+o(1)\Bigr)\frac{\mathsf U}r,
  \qquad E_y=o(\mathsf U).
\]
Since $M$ has order $-m-1$, $M'\sim-(1+m)\mathsf UM$. Besides $M'$, the
terms of $\Pi$ of the same order are $-\mathsf Fr(1+V_*)$ and
$f(5t'-3\mathsf Ut+\mathsf UW)/r$, contributing $-f\iu(1-m)$ and
$-f\iu(5m+3)$ times $\mathsf U^2/r$; the terms in $f\iu$ cancel because
$4(1+m)=(1-m)+(5m+3)$. Therefore
\[
  \Pi=\Bigl[-\frac{(1+m)(\Kc_0^2-4f^2)}{2\vartheta}+o(1)\Bigr]\frac{\mathsf U^2}{r}.
\]
Here $\Pi'-\mathsf U\Pi\sim-2(1+m)\mathsf U\Pi$, while by
\eqref{eq:C3-small-estimates} the right-hand side of
\eqref{eq:C3-constraint} is $o(\mathsf U^3/r)$. Hence $\Kc_0^2=4f^2$,
that is, $3-\frac2m=\pm1$, which requires $m=\frac12$ or $m=1$: a
contradiction. This proves \eqref{eq:C3-F-at-zero}.

\emph{Step 4: the leading behaviour at $r=\infty$.}
Let $r\to\infty$ and write $\mathsf U\sim u_0r^m$, $t\sim t_0r^n$ (with
$n=-\infty$ if $t=0$). Suppose first that $E$ is bounded,
$E=E_0+c_Er^{-\delta}(1+o(1))$ with $\delta>0$. If $m\le\frac12$, then
$n\le\frac12$, $\mathsf F=O(r^{m-1-\delta})$ and $\mathsf F'=o(1)$, contradicting
$\mathsf F'\to-2fa\neq0$. If $m>\frac12$, then $n=m$ and $P\sim-r$, so
$\Kc\sim2nrt$ by \eqref{eq:C3-identities}, and $\Kc''$ has growth order
$1+n+2m$, higher than all other terms of \eqref{eq:C1-kprime}. Hence
$E\sim c_Er^\delta$ with $\delta>0$, and
$\mathsf F\sim\delta u_0c_Er^{m+\delta-1}$. We show that necessarily
\begin{equation}\label{eq:C3-infinity-type}
  m=\delta=\tfrac12,\qquad u_0^2=-1,\qquad n\le0 .
\end{equation}

\emph{Case $n>1$.} If $m\ge n$, then $\mathsf F'$ has growth order
$2m+\delta-1>n-1$, a contradiction. Otherwise $E\sim t^2$ and $\delta=2n$.
If $m+\delta-1=0$, then $m<0$ and $\mathsf F'\to0$, impossible. Hence
$2m+\delta=n$, i.e.\ $m=-n/2$. Then $\Kc=O(r^{3n})$ and $k'=O(r^{2n})$,
while $-gr\mathsf F^2/(4f^2)$ alone has growth order $3n-1>2n$.

\emph{Case $n=1$.} Since $\mathsf F'=O(1)$, $m<1$; hence $E\sim t^2$, $\delta=2$,
and then $m\le-\frac12$. If $m<-\frac12$, then $\mathsf F'\to0$, $t_0=-a$,
$\mathsf F=o(\sqrt r)$ and $k'=O(r^{3+2m})=o(r^2)$, whereas the right-hand side of
\eqref{eq:C1-kprime} has the nonzero coefficient $\frac32fa^2$ of $r^2$.
Let $m=-\frac12$ and put $\varpi_0=\sqrt r$, $\mathsf F\sim L_1\varpi_0$,
$\sigma\sim\sigma_0\varpi_0$. Since $D_s=(\frac{u_0}2+o(1))\partial_{\varpi_0}$
and $E\sim t_0^2\varpi_0^4$, the equations $E'=r\mathsf F$ and
$\mathsf F'=-2f(a+t/r)$ of \eqref{eq:C3-eqs} give
\[
  L_1=2u_0t_0^2,\qquad u_0L_1=-4f(a+t_0),\qquad \sigma_0=\frac{L_1}{2f};
\]
in particular $u_0^2t_0^2=-2f(a+t_0)$. Then
$\Kc\sim(r-2E)t\sim-2t_0^3\varpi_0^6$, because $2(t\mathsf U'-\mathsf Ut')$
is bounded. In $\Kc'+3rt\mathsf F$ the terms in $\varpi_0^5$, namely
$-6u_0t_0^3$ and $3t_0L_1=6u_0t_0^3$, cancel, so that
$k=o(\varpi_0^5)$ and $k'=o(\varpi_0^4)$. On the right-hand side of
\eqref{eq:C1-kprime} the coefficient of $\varpi_0^4$ is
$-g\sigma_0^2-2aft_0-\frac12ft_0^2$, and it must vanish. Since
$\sigma_0^2=u_0^2t_0^4/f^2=-2t_0^2(a+t_0)/f$, this coefficient equals
$\frac{t_0}{2f}\bigl(4g(a+t_0)t_0-f^2(4a+t_0)\bigr)$, and $t_0\neq0$
gives
\begin{equation}\label{eq:C3-nine}
  4g(a+t_0)t_0=f^2(4a+t_0).
\end{equation}
We also need \eqref{eq:C3-constraint}. We use $\tau\sim\frac12t_0\varpi_0^2$,
$\tau'\sim\frac12u_0t_0\varpi_0$, $t'\sim u_0t_0\varpi_0$,
$j'=O(\varpi_0^{-2})$ and $r'=r\mathsf U=O(\varpi_0)$ in
\eqref{eq:C2-B1-quantities}; in \eqref{eq:C2-constraint-parts} the
dominant terms are $M\sim(-E^2+\Kc^2/(2P))/r$, $E_y\sim-rt\mathsf F$,
$R_0\sim rg\sigma^3$ and
$\Pi\sim M'-tE_y/r-R_0-\mathsf FrV_*-\frac34\mathsf FP$. This gives the
leading terms
\[
\begin{gathered}
  \frac{I_*}{\varpi_0^2}\to\frac34t_0^2,\quad
  \frac{V_*}{\varpi_0^2}\to-\frac14t_0^2,\quad J_*=O(\varpi_0^{-1}),\quad
  \frac{r_y}{\varpi_0^3}\to-2u_0t_0,\quad
  \frac{t_y}{\varpi_0^3}\to-u_0t_0^2,\\
  \frac{r_x}{\varpi_0^4}\to\frac32t_0^2-2\sigma_0u_0t_0,\quad
  \frac{t_x}{\varpi_0^4}\to\frac12t_0^3-\sigma_0u_0t_0^2,\quad
  \frac{\sigma_x'}{\varpi_0^2}\to t_0^2(t_0-a-\sigma_0u_0)-f\sigma_0^2
  =t_0^2(5t_0+3a),\\
  \frac{M}{\varpi_0^6}\to t_0^4,\quad
  \frac{E_y}{\varpi_0^5}\to-t_0L_1,\quad
  \frac{R_0}{\varpi_0^5}\to g\sigma_0^3,\quad
  \frac{\Pi}{\varpi_0^5}\to3u_0t_0^4+\frac12t_0^2L_1-g\sigma_0^3
  =2t_0^2L_1-g\sigma_0^3 .
\end{gathered}
\]
Here $M/\varpi_0^6\to-t_0^4+2t_0^4$, and the simplifications of
$\sigma_x'/\varpi_0^2$ and $\Pi/\varpi_0^5$ use $L_1=2u_0t_0^2$,
$\sigma_0=L_1/(2f)$ and $u_0^2t_0^2=-2f(a+t_0)$. Since
$\Pi'-\mathsf U\Pi\sim(\frac52-1)u_0\Pi/\varpi_0$,
\eqref{eq:C3-constraint} becomes
\[
  \tfrac32u_0\bigl(2t_0^2L_1-g\sigma_0^3\bigr)=3ft_0^2(5t_0+3a).
\]
After substituting $L_1$ and $\sigma_0$ and using
$u_0^2t_0^2=-2f(a+t_0)$, the difference of the two sides is
$-3t_0^2/f$ times $f^2(7a+9t_0)+2g(a+t_0)^2$, so
\[
  f^2(7a+9t_0)+2g(a+t_0)^2=0 .
\]
Subtracting $(a+t_0)$ times the difference of the two sides of
\eqref{eq:C3-nine} from $2t_0$ times the left-hand side of this
equation gives $f^2(4a^2+19at_0+19t_0^2)=0$. Both roots of
$4a^2+19at_0+19t_0^2$ have $t_0/a=(-19\pm\sqrt{57})/38\in(-1,0)$, and
then the two sides of \eqref{eq:C3-nine} have opposite signs because
$ag>0$: a contradiction.

\emph{Case $n<1$.} Now $\mathsf F'\to-2fa\neq0$. If $m+\delta-1\neq0$, then
$2m+\delta=1$, $m<\frac12$ and $m\neq0$. If $m>0$, then $\delta<1$,
$P\sim-r$, $t^2\sim-r$, so $\Kc\sim rt$ and $\Kc''$ has growth order
$\frac32+2m$, exceeding all other terms of \eqref{eq:C1-kprime}. If $m<0$,
then $\delta>1$, $E\sim t^2$, $n=\delta/2>\frac12$ and $m=\frac12-n$; by
\eqref{eq:C3-identities}, $\mathsf F\sim2nu_0t_0^2r^{-m}$ and $\Kc\sim-2t^3$, so
the leading terms of $\Kc'$ and $3rt\mathsf F$ cancel and
$k'=o(r^{3n+2m})=o(r^{1+n})$, while $-2afrt$ alone has the highest growth
order $1+n$ on the right of \eqref{eq:C1-kprime}. There remains
$m+\delta=1$. Since $\mathsf F$ tends to a nonzero constant and so does $\mathsf F'$, we
have $m>0$, hence $\delta<1$ and $P\sim-r$. If $n>0$, then $\Kc\sim2nrt$
and $\Kc''$ has growth order $1+n+2m$, exceeding the other terms. Hence
$n\le0$, $\mathsf U^2\sim-r$, and \eqref{eq:C3-infinity-type} holds.

\emph{Step 5: two constants obtained from pole comparisons.} At a branch
over $\infty$ let $z=r^{-1/2}$ and write
\[
  E=\frac{\tilde E(z)}{z},\qquad \mathsf U=\frac{\tilde{\mathsf U}(z)}{z},\qquad
  \mathsf F(0)=L\neq0,\qquad \tilde E(0)=e_0,\qquad \tilde{\mathsf U}(0)=u_0,\quad
  u_0^2=-1,
\]
working with Puiseux expansions in $z$ (we do not assume that $z$ is a
local parameter). By \eqref{eq:C3-identities},
\[
  \tilde{\mathsf U}^2=-1+z\tilde E-z^2t^2,\qquad
  \mathsf F_z=\frac{4f(a+z^2t)}{\tilde{\mathsf U}},\qquad z\tilde E_z=\tilde E-\frac{2\mathsf F}{\tilde{\mathsf U}}.
\]
Hence $\tilde{\mathsf U}=u_0(1-\frac12e_0z+o(z))$,
$\mathsf F=L+(4fa/u_0)z+o(z)$ and $e_0=2L/u_0$. In the last equation the
coefficient of $z$ in $z\tilde E_z-\tilde E$ vanishes identically, so
\[
  \frac{4fa}{u_0}+\frac{Le_0}{2}=0,\qquad L^2=-4fa,\qquad e_0^2=16fa .
\]
Moreover $2\mathsf F/\tilde{\mathsf U}$ has no exponents in $(0,1)$, hence neither has
$\tilde E$; substituting back into the equations for $\tilde{\mathsf U}^2$ and
$\mathsf F_z$ shows that $2\mathsf F/\tilde{\mathsf U}$, and hence $\tilde E$, has no exponents in
$(1,2)$ either. Consequently
\begin{equation}\label{eq:C3-ten}
  E=\frac{e_0}{z}+e_1+O(z),\qquad
  \mathsf F=L-\frac{Le_0}{2}z-\frac{Le_0^2}{8}z^2+O(z^3).
\end{equation}
Define
\[
  \mathcal G=r\mathsf F^2+\frac{4f^2}{r}-4fa(E-r).
\]
By Step~1, $\mathcal G$ has no pole at finite $r\neq0$; by
\eqref{eq:C3-F-at-zero} and Step~2 the polar parts at $r=0$ cancel
exactly; and by Step~4 and \eqref{eq:C3-ten}, in which the coefficient
of $z^2$ in $\mathsf F^2$ vanishes, $\mathcal G\to-4fae_1$ at every branch over
$\infty$. By Lemma~\ref{lem:A2-constancy}, $\mathcal G$ is constant; in
particular all branches over $\infty$ have the same value
$e_1=E_*:=-\mathcal G/(4fa)$. Next,
$r-(E-E_*)^2/(16fa)$ has no pole at finite points and is bounded at every
branch over $\infty$ by \eqref{eq:C3-ten}. It is therefore a constant,
which we call $\rho_0$.

\emph{Step 6: substitution into the equation for $k'$.} Let $X=E-E_*$,
which is not constant. Step~5 gives
\[
  r=\frac{X^2}{16fa}+\rho_0,\qquad
  \mathsf F^2=4fa\Bigl(\frac Xr-1\Bigr)-\frac{4f^2}{r^2},\qquad
  \mathsf U=\frac{X\mathsf F}{8fa},\qquad X'=r\mathsf F .
\]
From $\mathsf F'=\frac r2\,\frac{d(\mathsf F^2)}{dX}$ and \eqref{eq:C3-eqs},
\[
  t=-2a\rho_0-\frac{X}{4ar},\qquad E_*=\rho_0+4a^2\rho_0^2,
\]
the second relation following from $E=r+\mathsf U^2+t^2$. Since
$r=X^2/(16fa)+\rho_0$, we have $dX/dr=8fa/X$, so $rE_r=8far/X$ and
$rt_r=(8far/X)\,dt/dX$. Inserting these, $E=X+E_*$ and
$t=-2a\rho_0-X/(4ar)$ into the third identity of
\eqref{eq:C3-identities} gives
\[
  \Kc=\frac{64a^4\rho_0^3+16a^2\rho_0^2+12a^2\rho_0X+8af+X}{4a},
\]
so that $d\Kc/dX=(12a^2\rho_0+1)/(4a)$. Since
$\Kc'=(d\Kc/dX)\,X'=(d\Kc/dX)\,r\mathsf F$ and
$6f\mathsf U=3X\mathsf F/(4a)$, the definition of $k$ in
\eqref{eq:C3-eqs} gives
\[
  k=r\mathsf F\Bigl(\frac{d\Kc}{dX}+3t+\frac{3X}{4ar}\Bigr)
   =r\mathsf F\Bigl(\frac{d\Kc}{dX}-6a\rho_0\Bigr)
   =-\frac{12a^2\rho_0-1}{4a}\,r\mathsf F .
\]
Multiplying the formula for $\mathsf F^2$ by $r^2$, and using
$X'=r\mathsf F$, we also obtain
\[
  (r\mathsf F)^2=-4fa\Bigl(r-\frac X2\Bigr)^2+faX^2-4f^2,\qquad
  (r\mathsf F)'=\frac12\,\frac{d}{dX}(r\mathsf F)^2 .
\]
Thus $k'$, if nonzero, is a polynomial of degree exactly three in $X$.
The right-hand side of \eqref{eq:C1-kprime} grows at most quadratically:
$r\mathsf F^2+4f^2/r=4fa(X-r)$, the functions $rt$, $P$, $r$ are polynomials of
degree at most two in $X$, and $r\mathsf F=O(X^2)$. Hence $12a^2\rho_0=1$ and
$k=0$. If $g_1\neq0$, \eqref{eq:C1-kprime} forces $r\mathsf F$ to be a polynomial
in $X$; but $(r\mathsf F)^2$ is not a perfect square, since comparing the terms
of degree four and three would give $r\mathsf F=\pm\sqrt{-4fa}\,(r-X/2)+c$, the
linear term would give $c=0$, and the remainder $faX^2-4f^2$ is nonzero.
So $g_1=0$. Then the coefficient of $X$ on the right-hand side of
\eqref{eq:C1-kprime} is $-ag/f\neq0$ (the linear terms of $-2afrt$ and
$-fP/2$ cancel), while the left-hand side vanishes: a contradiction.
\end{proof}

Certificate~\cert{sec06_mixed/sec06_03_transcendence_degree_one}
verifies the following identities used above: the cancellation in
$t_x$; the sum of the three coefficients in the case $E_0\neq0$ and the
value $-\frac{728}{125}$; in the case $E_0=0$, the cancellation
$4(1+m)=(1-m)+(5m+3)$ of the terms in $f\iu$; in the case $n=1$, using
$u_0^2t_0^2=-2f(a+t_0)$, the simplifications of
$\sigma_x'/\varpi_0^2$ and $\Pi/\varpi_0^5$, the reduction of the
comparison of the coefficients of $\varpi_0^4$ to \eqref{eq:C3-nine}
and of \eqref{eq:C3-constraint} to $f^2(7a+9t_0)+2g(a+t_0)^2=0$, and
the elimination leading to $4a^2+19at_0+19t_0^2$; and the identities of
Steps~5 and~6.

\subsection{Growth restrictions on the algebraic surface}\label{sec:C4}

From now on until the end of the section we assume that $r$ and $E$ are
algebraically independent and that every element of $\mathcal F$ is
algebraic over $\C(r,E)$; this is case~(ii) of the proof of
Theorem~\ref{thm:mixed-circle}. We put
\[
  \varpi=\sqrt E,\qquad z=\frac rE,
\]
and use Puiseux expansions at $\varpi=\infty$ with coefficients in
$\overline{\C(z)}$, that is, expansions at the point at infinity of $E$
in the sense of Section~\ref{sec:C1}; here $\varpi$ is only an
expansion parameter. For a nonzero element $X$ we write $\deg X$ for
its leading exponent in $\varpi$, that is, the largest exponent of
$\varpi$ that occurs in $X$. Note $\mathsf F\neq0$, since otherwise
$E'=0$. In this subsection we show that $\mathsf F$ cannot grow faster
than both $\varpi$ and $\mathsf U$ (Proposition~\ref{prop:C4-growth});
the remaining ranges of growth are excluded in
Sections~\ref{sec:C5}--\ref{sec:C9}.

\begin{proposition}\label{prop:C4-growth}
Let $r$ and $E$ be algebraically independent, and consider any
expansion of the elements of $\mathcal F$ at $\varpi=\sqrt E=\infty$
with coefficients in $\overline{\C(z)}$, $z=r/E$. Let
$\beta=\deg\mathsf U$ and $\lambda=\deg\mathsf F$ be the leading
exponents of $\mathsf U$ and $\mathsf F$ in $\varpi$ (the \emph{growth
exponents}). Then
\begin{equation}\label{eq:C4-growth}
  \lambda<\max(1,\beta).
\end{equation}
\end{proposition}

\parhead{Homogeneity}
The equations \eqref{eq:C2-axis}--\eqref{eq:C2-constraint} are
homogeneous for the \emph{homogeneity degree} $\operatorname{hd}$, which
is additive on products and is given by $\operatorname{hd}=-1$ on
$a,\psi_3$; $1$ on $\mathsf U,t,\mathsf F,W,w_x,d$; $2$ on $r,E,P$; $3$
on $v,Y,\Kc,f,h$; $4$ on $k$; $5$ on $g_1$; $7$ on $g$. The
homogeneity degree is unrelated to $\deg$, the leading exponent in
$\varpi$. The derivation $D_s$ raises $\operatorname{hd}$ by one, and $\Phi$ is homogeneous with
$\operatorname{hd}\Phi=4$: every monomial of $\Phi$ has homogeneity
degree $4$, and its factor formed by the constants
$a,f,f^{-1},W,w_x,g,g_1,h,d,\psi_3$ has nonnegative homogeneity degree;
both facts are verified by
certificate~\cert{sec06_mixed/sec06_04_growth_restrictions}. When we
normalise every quantity by the power of $\varpi$ given by its
homogeneity degree, a combination of constants of positive homogeneity
degree is multiplied by a negative power of $\varpi$ and disappears in
the limit, while the combinations of homogeneity degree zero, such as
$\chi=ag/f^2$, survive. To see the role of $\mathsf F/f$ in the limits
below, put $\Pi_*=\Pi+R_0$; then
\[
  \Phi=(D_s-\mathsf U)\Pi_*-(D_s-\mathsf U)R_0-3fr\,\sigma_x' ,
\]
where the term $rg\mathsf F^3/(8f^3)$ of $R_0$ contributes
$3gr\mathsf F^2(a+t/r)/(4f^2)$ to the second term, and the last term is
\begin{equation}\label{eq:C4-sigmax}
\begin{aligned}
  -3fr\,\sigma_x'={}&3f(2J_*'+2W-2tV_*-w_x)+\frac{3f^2}{r}-3ft(4+2I_*)
   +3fr(a\sigma_y+\psi_3)\\
  &+\tfrac32\mathsf F\Bigl(t_y-\frac{tr_y}{r}\Bigr)+\tfrac34r\mathsf F^2,\qquad
  t_y-\frac{tr_y}{r}=\mathsf U''+\mathsf U\mathsf U'+r\mathsf U+\mathsf Ut^2+W\mathsf Ut-Wt' .
\end{aligned}
\end{equation}
Using $\varpi_0=\sqrt r$ and $P/r$ as variables instead of $\varpi$ and
$z$ does not change leading exponents, since $\varpi_0/\varpi=\sqrt z$ is
a unit.

The complement of \eqref{eq:C4-growth} consists of the three disjoint
cases $\lambda=1\ge\beta$, $\lambda=\beta>1$ and $\lambda>\max(1,\beta)$,
which we treat in turn.

\begin{lemma}\label{lem:C4-equal}
The case $\lambda=1\ge\beta$ does not occur.
\end{lemma}

\begin{proof}
Let $\mathsf F\sim c_{\mathsf F}(z)\varpi$. Then $D_s/\mathsf F$ preserves the valuation and
$D_s\mathsf F/\mathsf F^2=-2f(a+t/r)/\mathsf F^2=o(1)$. Divide every
variable by the power of $\mathsf F$ given by its homogeneity degree and
pass to constant layers; we keep the old letters for the constant
layers, except that the constant layer of $r/\mathsf F^2$ is called
$R$, and we let $\mathfrak d$ be the derivation induced by
$D_s/\mathsf F$. The constant layers of $R,E,P$ are nonzero, and the
normalised $\Kc$ and $k$ are bounded, by the definitions of $\Kc$ and
$k$. We obtain
\[
  \mathfrak dE=R,\quad \mathfrak dR=R\mathsf U,\quad \mathsf U^2+t^2=P=E-R,\quad
  \Kc=2(t\,\mathfrak d\mathsf U-\mathsf U\,\mathfrak dt)+(R-2E)t,
\]
\[
  \mathfrak d\Kc=k-3Rt,\qquad \mathfrak dk=0 .
\]
Since $\mathfrak dE\neq0$, these constant layers are algebraic functions
of $E$, and $k$ is constant. With subscripts denoting derivatives with
respect to $E$,
\begin{equation}\label{eq:C4-curve}
  \mathsf U=R_E,\qquad t^2=E-R-R_E^2,\qquad
  \Kc=2R(t\mathsf U_E-\mathsf Ut_E)+(R-2E)t,\qquad \Kc_E+3t=\frac kR .
\end{equation}
Passing to constant layers in \eqref{eq:C4-sigmax} and in
\eqref{eq:C2-constraint-parts}, after division by the power of
$\mathsf F$ given by the homogeneity degree, gives in addition
\begin{equation}\label{eq:C4-curve-constraint}
\begin{aligned}
  M_0&=\frac{7E}2+\frac{-E^2+\Kc(\Kc+2Rt)/(2P)}{R}-3\mathsf U-\frac{R\mathsf U}P+\frac R{2P},\\
  \Pi_0&=\mathfrak dM_0-\frac tR(k-Rt)-R-\Bigl(\frac{\mathfrak d\mathsf U}2-\frac{t^2}4+\frac{\mathsf U^2}4\Bigr)
     -\frac{3P}4,\\
  0&=(\mathfrak d-\mathsf U)\Pi_0+\tfrac32\bigl(\mathfrak d^2\mathsf U+\mathsf U\,\mathfrak d\mathsf U+R\mathsf U+\mathsf Ut^2\bigr)+\tfrac34(\chi+1)R ,
\end{aligned}
\end{equation}
where $M_0$ and $\Pi_0$ are the constant layers of $M/\mathsf F^2$ and
$\Pi_*/\mathsf F^3$. The last line is the constant layer of
$\Phi/\mathsf F^4$. In it, $\frac34\chi R$ is the constant layer of the
term $3gr\mathsf F^2(a+t/r)/(4f^2)$ of $-(D_s-\mathsf U)R_0$, whose
$a$-part divided by $\mathsf F^4$ is $\frac34\chi\,r/\mathsf F^2$; the
terms
$\frac32(\mathfrak d^2\mathsf U+\mathsf U\,\mathfrak d\mathsf U+R\mathsf U+\mathsf Ut^2)$
and $\frac34R$ come from $\frac32\mathsf F(t_y-tr_y/r)$ and
$\frac34r\mathsf F^2$ in \eqref{eq:C4-sigmax}. Every other term contains
a combination of constants of positive homogeneity degree and vanishes
after division by $\mathsf F^4$. Let $R\sim cE^m$ at $E=\infty$; we
treat all rational $m$.

If $m<1$, then $t=\varepsilon_1E^{1/2}\bigl(1-\frac R{2E}+o(\frac RE)\bigr)$
with $\varepsilon_1=\pm1$, so
\[
  \Kc=\varepsilon_1\bigl(-2E^{3/2}+2RE^{1/2}+o(RE^{1/2})\bigr),\qquad
  k=R(\Kc_E+3t)=\varepsilon_1R^2E^{-1/2}\bigl(2m-\tfrac12+o(1)\bigr).
\]
If $m\neq\frac14$ this contradicts the constancy of $k$. If $m=\frac14$,
then $M_0\sim E^2/R$ and $\Pi_0\sim(\frac52-m)E$; dividing the last line
of \eqref{eq:C4-curve-constraint} by $R$ and taking leading terms gives
$(1-m)(\frac52-m)+\frac32m+\frac34(\chi+1)=0$, which is impossible since
every term is positive.

If $m=1$ and $c\neq1$, then $t^2\sim(1-c)E$ and $\Kc_E+3t\sim\frac32ct$,
contradicting \eqref{eq:C4-curve}. If $m=1$ and $c=1$, then $\mathsf U\to1$. If
$t\neq0$ has degree $n$, then $n<\frac12$, $\Kc\sim-Et$ and
$\Kc_E+3t\sim(2-n)t$, so $t=O(1/E)$; this also covers $t=0$. Hence
$P\to1$, $M_0\sim2E$, $\Pi_0\sim E$, and the last line of
\eqref{eq:C4-curve-constraint} divided by $R$ gives
$\frac32+\frac34(\chi+1)=0$, impossible.

If $1<m<2$, then $t^2\sim-R$ and $\Kc\sim Rt$, so $\Kc_E$ has larger
degree than both $3t$ and $k/R$. If $m>2$, then $t^2\sim-\mathsf U^2$; using
$t\mathsf U_E-\mathsf Ut_E=(P\mathsf U_E-\frac12\mathsf UP_E)/t$ one finds $\Kc\sim(2-2/m)Rt$, with the
same contradiction.

If $m=2$ and $c\neq-\frac14$, then $t$ and $\mathsf U$ both have degree one, the
leading terms of $t\mathsf U_E-\mathsf Ut_E$ cancel, and again $\Kc\sim Rt$, impossible.
If $c=-\frac14$, write $R=-\frac14E^2+R_1$. Then
$t^2=E+ER_{1,E}-R_1-R_{1,E}^2$. If $\deg R_1\in(1,2)$, the term
$ER_{1,E}-R_1$ dominates; if $\deg R_1\le1$, the term $E$ cannot be
cancelled. Hence $t$ has degree $n$ with $\frac12\le n<1$. Since
$1+2\mathsf U_E=o(1)$, we get $\Kc\sim REt_E\sim nRt$, again a contradiction.
\end{proof}

\begin{lemma}\label{lem:C4-comparable}
The case $\lambda=\beta>1$ does not occur.
\end{lemma}

\begin{proof}
Since $\beta>1$, $t^2=P-\mathsf U^2\sim-\mathsf U^2$, and we choose
$\iu$ with $\iu t/\mathsf U\to1$. Put
\[
  X_1=\frac Pr,\qquad X_2=\frac{\mathsf U}{\mathsf F},\qquad X_3=\frac{\iu\Kc}{r\mathsf F},\qquad
  X_4=\frac{\iu kP}{r^2\mathsf F^2},\qquad \partial=\frac{P\,D_s}{r\mathsf F}.
\]
The derivation $\partial$ preserves the valuation, because
$\partial\log\varpi_0=\frac12X_1X_2$,
$\partial X_1=X_1(1-(1+X_1)X_2)$ and $D_s\mathsf F/\mathsf F^2=o(1)$. The
equations for $D_sY$ and $D_s\Kc$ in \eqref{eq:C2-axis} show
successively that $X_3$ and $X_4$ are bounded. Their constant layers satisfy
\eqref{eq:C2-ratios}, with $\mathcal T$ the derivation induced by
$\partial$ on the residue field, and \eqref{eq:C2-Qhat} holds with
$r=1$, $P=X_1$, $\mathsf A=X_3/X_2$, $\mathsf B=X_4/X_2^2$ and
$\varphi=1/X_2$. Indeed, normalise every variable by the power of
$\varpi_0$ given by its homogeneity degree and use the chart
\eqref{eq:C2-chart1} with $\zeta=\varpi_0/\mathsf U\to0$ and
$\varphi=\mathsf F\zeta$, which
becomes $\mathsf F/\mathsf U$ after normalisation: all terms of lower
order than $\wh Q$ disappear, and all combinations of constants are
bounded. This can also be checked directly in \eqref{eq:C4-sigmax} and
\eqref{eq:C2-constraint-parts} after eliminating
$\sigma=\mathsf F/(2f)$: the terms containing $a$ and $\psi_3$ occur
only in combinations such as $af$, $\psi_3f$, $ag_1/f$, $ag/f^2$ of
nonnegative homogeneity degree.

Here $X_1=P/r=1/z-1$ generates $\C(z)$, so the constant layers $X_2$, $X_3$,
$X_4$, which lie in $\overline{\C(z)}$, are algebraic over $\C(X_1)$.
Since $r$ has been normalised to $1$, the quantities $r,P,V_1,H_1,J_1$
used in Cases~2a and~2b of the proof of Lemma~\ref{lem:C2-second} are
not available directly, and we rebuild them as follows. Adjoin an
element $r_\sharp$ transcendental over $\C(X_1,\dots,X_4)$, extend
$\mathcal T$ by $\mathcal Tr_\sharp=X_1X_2r_\sharp$, and put
$P_\sharp=X_1r_\sharp$, $V_\sharp=X_2r_\sharp$, $H_\sharp=X_3r_\sharp$,
$J_\sharp=X_4r_\sharp^2/P_\sharp$. As in Case~2 of that proof, these
satisfy \eqref{eq:C2-D7} with $\mathcal D_\sharp=(r_\sharp/P_\sharp)\mathcal T$
in place of $\mathcal D$, and \eqref{eq:C2-Qhat} holds with
$\varphi_\sharp=1/V_\sharp$, $\mathsf A_\sharp=H_\sharp/V_\sharp$,
$\mathsf B_\sharp=J_\sharp P_\sharp/V_\sharp^2$ in place of
$\varphi,\mathsf A,\mathsf B$ and $r_\sharp,P_\sharp$ in place of
$r,P$. Since $X_1$ is transcendental, Cases~2a and~2b of the proof of
Lemma~\ref{lem:C2-second} apply verbatim to
$r_\sharp,P_\sharp,V_\sharp,H_\sharp,J_\sharp$ and give a
contradiction.
\end{proof}

\parhead{The case $\lambda>\max(1,\beta)$: normalisation}
Now $\partial=PD_s/(r\mathsf F)$ preserves the valuation,
$\partial\log\varpi_0=o(1)$ and $\partial X_1=X_1+o(1)$, where
$X_1=P/r$; on leading coefficients $\partial$ acts as $X_1\partial_{X_1}$.
We normalise every quantity by the power of $\varpi_0$ given by its
homogeneity degree, with the value of $\varpi_0$ at $\varsigma=0$ only:
along the formal flow defined by $\partial$ (as before
Lemma~\ref{lem:C2-top})
the scaling factor is frozen at its value at $\varsigma=0$. Hence the
equations keep their form, and each constant $c$ is multiplied by
$\rho^{\operatorname{hd}c}$, where $\rho=1/\varpi_0$ has positive
order. We keep the old letters for the normalised quantities; at
$\varsigma=0$ we have $r=1$ and $P=X_1$, and $T=1/\mathsf F\to0$,
$Tv\to0$, $TY\to0$. Since $\partial\log\varpi_0=o(1)$, the scaling at
$\varsigma=0$ and the scaling frozen along the flow induce the same
derivation at constant order.

We use all the notation of the remaining branch in
Section~\ref{sec:C2}
($\mathsf A,\mathsf B,\hat Y,X_\pm,\tilde{\mathsf B},c_\pm,m_\pm,\eta$).
Since $\partial X_+/X_+$ is bounded, $\mathsf A$ and then $\mathsf B$ are
bounded; by the degree bound in the proof of
Lemma~\ref{lem:C2-normalise}, the constant layer of $\mathcal Q$ is
again $1-(\mathsf A-\mathsf B)^2$; and choosing the sign of $\iu$ with
$\mathsf A-\mathsf B\to1$, the logarithmic-derivative argument of
Lemma~\ref{lem:C2-normalise} gives $\mathsf A\to1$, $\mathsf B\to0$. The
system \eqref{eq:C2-weighted-system} holds. Put
\[
  \hat \Gamma=\frac{\varkappa T}{r^2},\qquad \varkappa=\frac{\iu g}{4f^2},
\]
where $\varkappa$ now carries the factor $\rho^{7-6}=\rho$ coming from the
normalisation. Then $\partial\hat \Gamma=\hat \Gamma(\eta-2Pm_+)$. Let
\[
  \delta=\min\Bigl(\ord\tilde{\mathsf B},\ \ord c_+,\ \tfrac12\ord c_-,\
  \tfrac12\ord\hat \Gamma\Bigr)>0 .
\]
Since $c_+c_-=T^2/(4r^2)$, $\ord T\ge\frac32\delta$. Give
$P,\tilde{\mathsf B},c_+,c_-,\hat \Gamma,T$ the weights $-1,1,1,2,2,\frac32$ and all
other quantities the weight $0$. In each monomial, pair factors $\rho$ and
$T$ as long as possible and replace each pair $\rho T$ by $\hat \Gamma$ times
$r^2$ and a nonzero constant; this is an exact identity, since
$\varkappa$ is proportional to $\rho$. After this, the powers of $\rho$
in all coefficients are nonnegative, because the constant combinations
have nonnegative homogeneity degree; an unpaired factor $\rho$ raises the order
without raising the weight, so terms containing it have
$m-\delta(k+w)\ge\ord\rho>0$ in the notation below and never enter the
top part. Every right-hand side of \eqref{eq:C2-weighted-system} has
weight at least that of its left-hand side, as one sees term by term.
After the pairing, every monomial of $\mathcal Q=P^3T^4\Phi/r^3$ has
nonnegative weight, and the weight-zero part of $\mathcal Q$ is
\eqref{eq:C4-top-constraint} below; this is verified by
certificate~\cert{sec06_mixed/sec06_04_growth_restrictions}.

For any variable of the flow, a term of order $m$ and exponent $k$ has
\emph{defect} $\Delta=m-\delta(k+w)$, $w$ the weight of the variable. By
the induction of Lemma~\ref{lem:C2-top}, $\Delta\ge0$, and terms with
$\Delta=0$ carry no positive power of the flow parameter; the new
equation for $\hat \Gamma$ has a right-hand side at least quadratic in the
small quantities, and the weight $\frac32$ of $T$ does not affect the
argument. Write the terms with $\Delta=0$ as power series in
$\varrho=P(0)e^\varsigma$, put
\[
  \Lambda_+=Pc_+,\qquad \Lambda_-=P^2c_-,\qquad \Gamma=P^2\hat \Gamma,\qquad \mathsf B=P\tilde{\mathsf B},
\]
and let $\dot X=\varrho\,\partial_\varrho X$. The relation
$c_+c_-=T^2/(4r^2)$ now has equal weights, so both factors are kept.
Substituting it into the equal-weight parts of
\eqref{eq:C2-weighted-system} gives
\begin{equation}\label{eq:C4-top-system}
\begin{aligned}
  \dot{\mathsf A}&=\mathsf B-3(\Lambda_+-\Lambda_-)-\mathsf A(\Lambda_++\Lambda_-),\qquad
  \dot{\mathsf B}=(1-2\Lambda_+-2\Lambda_-)\mathsf B-\Gamma,\\
  \dot\Lambda_+&=\Lambda_+\Bigl(\frac{3-\mathsf A}{2}-2\Lambda_+\Bigr),\qquad
  \dot\Lambda_-=\Lambda_-\Bigl(\frac{3+\mathsf A}{2}-2\Lambda_-\Bigr),\qquad
  \dot \Gamma=2(1-\Lambda_+-\Lambda_-)\Gamma .
\end{aligned}
\end{equation}
The computation is the same as for \eqref{eq:C2-top-system}, now with
$Pm_\pm=\Lambda_+\pm\Lambda_-$, with the term $-\varkappa PT/r^2$ of
$\partial\tilde{\mathsf B}$ written as $-P\hat \Gamma$, and with the terms
$T^2P^2/(2r^2)$ of $\partial c_+$ and $T^2P/(2r^2)$ of $\partial c_-$,
which now have the weight of the left-hand side; by
$c_+c_-=T^2/(4r^2)$ they contribute $2\Lambda_+\Lambda_-$ to
$\dot\Lambda_+$ and to $\dot\Lambda_-$, and these contributions cancel
the terms $-2\Lambda_+\Lambda_-$ coming from $-2Pm_+c_\pm$. After
eliminating $T^2P^3/r^2=4\Lambda_+\Lambda_-$, the weight-zero part of
$\mathcal Q$ is
\begin{equation}\label{eq:C4-top-constraint}
\begin{aligned}
  \mathcal H={}&1-(\mathsf A-\mathsf B)^2+\Gamma(\mathsf A-4\Lambda_++4\Lambda_-)
  +\tfrac14\mathsf A^3(\Lambda_--\Lambda_+)\\
  &+\mathsf A^2\bigl[-\tfrac32(\Lambda_+^2+\Lambda_-^2)-\Lambda_+\Lambda_-
     -\tfrac{11}4(\Lambda_++\Lambda_-)\bigr]\\
  &+\mathsf A\bigl[\tfrac52\mathsf B(\Lambda_++\Lambda_-)-2\Lambda_+^2\Lambda_-
     +2\Lambda_+\Lambda_-^2-13\Lambda_+^2+13\Lambda_-^2
     -\tfrac{19}4(\Lambda_+-\Lambda_-)\bigr]\\
  &+\mathsf B\bigl[-3\Lambda_+^2+3\Lambda_-^2+\tfrac{15}2(\Lambda_+-\Lambda_-)\bigr]
   -12(\Lambda_+^3\Lambda_-+\Lambda_+\Lambda_-^3)-8\Lambda_+^2\Lambda_-^2\\
  &-6(\Lambda_+^3+\Lambda_-^3)+28(\Lambda_+^2\Lambda_-+\Lambda_+\Lambda_-^2)
   -\tfrac{19}2(\Lambda_+^2+\Lambda_-^2)\\
  &+(16+3\chi)\Lambda_+\Lambda_-
   -\tfrac14(\Lambda_++\Lambda_-)=0 .
\end{aligned}
\end{equation}

\begin{lemma}\label{lem:C4-dominant}
The case $\lambda>\max(1,\beta)$ does not occur.
\end{lemma}

\begin{proof}
\emph{Step 1: the top system.} We have $\mathsf A_0=1$. Denote by
$\mathsf x,\mathsf y$ the coefficients of $\varrho$ in $\Lambda_+$ and
$\mathsf B$, and by $\mathsf u,\mathsf z$ the coefficients of $\varrho^2$ in
$\Lambda_-$ and $\Gamma$; all lower coefficients of these series vanish, and
at least one of $\mathsf x,\mathsf y,\mathsf u,\mathsf z$ is nonzero.
The system \eqref{eq:C4-top-system} then determines all coefficients
recursively; with $i$ the order being computed, one solves for
$\Lambda_+,\Lambda_-,\Gamma,\mathsf B,\mathsf A$ in this order, dividing after moving the
linear terms to the left by $i-1$, $i-2$, $i-2$, $i-1$ and $i$
respectively (the resonances are at the coefficients
$\mathsf x,\mathsf u,\mathsf z,\mathsf y$). Let
$\mathcal H_{[i]}=[\varrho^i]\mathcal H$.

If $\mathsf x=0$, then $\Lambda_+=0$. Replacing $\mathsf A,\mathsf B,\Gamma$ by their
negatives and writing $\Lambda$ for $\Lambda_-$, the system
\eqref{eq:C4-top-system}--\eqref{eq:C4-top-constraint} becomes
\eqref{eq:C2-top-system}--\eqref{eq:C2-top-constraint}, so
$\Lambda_-=\Gamma=0$ by the proof of Lemma~\ref{lem:C2-weighted}.

If $\mathsf x\neq0$, rescale $\varrho$ so that $\mathsf x=1$. Then
\[
  \mathcal H_{[3]}=-\tfrac16\bigl(32\mathsf u\mathsf y-60\mathsf u+5\mathsf y^2
   -6\mathsf y\mathsf z+7\mathsf y+53\mathsf z\bigr)+3\chi\mathsf u .
\]
For $j=4,5,6,7$, $\mathcal H_{[j]}$ is linear in $\chi$ and its coefficient
of $\chi$ is a multiple of $\mathsf u$. Put
\[
  \mathcal E_j=\mathcal H_{[j]}-\frac{[\chi]\mathcal H_{[j]}}{3\mathsf u}\,\mathcal H_{[3]},
\]
where the fraction is a polynomial, so that the definition also makes
sense for $\mathsf u=0$; the $\mathcal E_j$ do not involve $\chi$.
Eliminating $\mathsf z$ and then $\mathsf u$, put
$\mathcal R_j=\operatorname{Res}_{\mathsf z}(\mathcal E_4,\mathcal E_j)$
for $j=5,6,7$ and
$\mathcal D_j=\operatorname{Res}_{\mathsf u}(\mathcal R_5,\mathcal R_j)$
for $j=6,7$. The degrees of $\mathcal R_5,\mathcal R_6,\mathcal R_7$ in
$\mathsf u$ are $4,6,6$; the degrees of $\mathcal D_6,\mathcal D_7$ in
$\mathsf y$ are $56$ and $64$, and their monic gcd is $\mathsf y$. For
$\mathsf y=0$ the monic gcd of the three $\mathcal R_j$ is $\mathsf u+2$,
and for $\mathsf y=0$, $\mathsf u=-2$,
\[
  \mathcal E_4=-\tfrac1{12}\mathsf z(9\mathsf z+134),\qquad
  \mathcal E_5=\tfrac1{80}\mathsf z(183\mathsf z+4360).
\]
Hence a common zero has $\mathsf y=\mathsf z=0$ and $\mathsf u=-2$, where
$\mathcal H_{[3]}=-2(10+3\chi)\neq0$ because $\chi\ge3$. The recursion, the
formula for $\mathcal H_{[3]}$, the dependence of
$\mathcal H_{[4]},\dots,\mathcal H_{[7]}$ on $\chi$, these resultants and
greatest common divisors, and the values at $\mathsf y=0$,
$\mathsf u=-2$ are verified in exact rational arithmetic by
certificate~\cert{sec06_mixed/sec06_04_growth_restrictions}.

Consequently $\mathsf x=\mathsf u=\mathsf z=0$ and $\mathsf y\neq0$.

\emph{Step 2: a second extraction.} Return to the original series and
let
\[
  \mu=\min\bigl(\ord c_+-\delta,\ \ord c_--2\delta,\
  \ord\hat \Gamma-2\delta\bigr)>0 ;
\]
by $c_+c_-=T^2/(4r^2)$, also $\ord T-\frac32\delta\ge\mu$. Subtract the
exact background flow
\[
  P=P(0)e^\varsigma,\quad r=1,\quad \tilde{\mathsf B}=\tilde{\mathsf B}(0),\quad
  \mathsf A=1+P\tilde{\mathsf B}(0),\quad c_+=c_-=\hat \Gamma=T=0,
\]
where $\tilde{\mathsf B}(0)$ keeps all terms of the original expansion. It
satisfies \eqref{eq:C2-weighted-system} and $\mathcal Q=0$, the latter
read, for $T=c_\pm=\hat \Gamma=0$, as the polynomial obtained after clearing
denominators. After the subtraction every term of every variable has
defect at least $\mu$: at $\varsigma=0$, the variables
$c_\pm,\hat \Gamma,T$ satisfy this bound by the definition of $\mu$; at
$\varsigma=0$, the difference $\mathsf A-1-P\tilde{\mathsf B}(0)$ has
order at least $\mu+\delta$, because
$\partial_{\mathsf A}\mathcal Q=-2+o(1)$ at
$\mathsf A=1+P\tilde{\mathsf B}(0)$ and every source term contains one
of $c_\pm,\hat \Gamma,T$; and after subtraction each term of the right-hand
sides contains at least one difference. When solving for a variable of
weight $w_0$, a product has defect
$\sum_i\Delta_i+\delta(\sum_iw_i-w_0)\ge\mu$. In the equation for
$\tilde{\mathsf B}$ the linear source $-P\hat \Gamma$ does not contribute at
the least order $\mu+\delta$ allowed for $\tilde{\mathsf B}$, since
$\hat \Gamma$ has order at least $\mu+2\delta$. Hence the induction of
Lemma~\ref{lem:C2-top} gives defect $\ge\mu$ for all differences.
Resonances produce powers of the flow parameter only where the
inequality is strict: the perturbations at $\varsigma=0$ have strictly
positive order, $c_\pm,\hat \Gamma,T$ have no driving term at the least
order allowed for them, and the driving terms of $r,\mathsf A,P$
contain a factor of order at least $\mu+\delta$.

In the part of defect exactly $\mu$, each product contributes only
through one difference, all other factors having defect zero, and only
the equal-weight equations enter. This is the first variation of
\eqref{eq:C4-top-system}--\eqref{eq:C4-top-constraint} at
$\mathsf x=\mathsf u=\mathsf z=0$, $\mathsf y\neq0$, and the variation of
$\mathsf y$ vanishes because $\tilde{\mathsf B}(0)$ was subtracted completely.
Rescale so that $\mathsf y=1$. The Jacobian matrix of
$\mathcal H_{[3]},\mathcal H_{[4]},\mathcal H_{[5]}$ with respect to
$(\mathsf x,\mathsf u,\mathsf z)$ is
\[
  \begin{pmatrix}
  -5/6&-16/3&1\\
  3/16&-17/8&0\\
  1/80&-3/20&0
  \end{pmatrix},
\]
with determinant $-\frac1{640}\neq0$; this matrix is also verified by
certificate~\cert{sec06_mixed/sec06_04_growth_restrictions}. Hence the
three variations vanish, contradicting the definition of $\mu$.
\end{proof}

\begin{proof}[Proof of Proposition~\ref{prop:C4-growth}]
Combine Lemmas~\ref{lem:C4-equal}, \ref{lem:C4-comparable}
and~\ref{lem:C4-dominant}.
\end{proof}

\subsection{Low growth}\label{sec:C5}

We keep the assumptions of Section~\ref{sec:C4} and treat the case
$\beta<1$; by Proposition~\ref{prop:C4-growth}, then also $\lambda<1$.
This subsection uses the formulas \eqref{eq:C3-eqs},
\eqref{eq:C1-kprime} and \eqref{eq:C3-constraint}, but not the
assumption of Section~\ref{sec:C3}. We compare the terms of top degree
in \eqref{eq:C1-kprime} and in the constraint \eqref{eq:C3-constraint};
this gives two differential equations in $\omega=E/r$ for the leading
coefficients of $\mathsf U$ and $\mathsf F$, which are incompatible
with $\chi\ge3$.

\begin{proposition}\label{prop:C5-low}
In no expansion at $\varpi=\infty$ as in Section~\ref{sec:C4} can one
have $\mathsf U=o(\varpi)$.
\end{proposition}

\parhead{Local notation}
Put
\[
  \varpi_0=\sqrt r,\qquad \omega=\frac Er,\qquad T^2=\omega-1,\qquad
  \chi_1=\frac{13+3\chi}{4}\ \ge\ \frac{11}{2},
\]
and expand in $1/\varpi_0$ with coefficients in the algebraic closure of
$\C(\omega)$; since $\varpi_0/\varpi=\sqrt z$ and $\omega=1/z$, the
exponents $\beta,\lambda$ are those of Section~\ref{sec:C4}. Thus
$\deg\varpi_0=1$, $\deg r=\deg E=2$, $\deg\omega=0$. Write
\[
  \mathsf U\sim\hat u\,\varpi_0^{\beta},\qquad \mathsf F\sim\hat f\,\varpi_0^{\lambda},
  \qquad \beta<1,\quad\lambda<1,\quad \hat u\hat f\neq0 .
\]
From $E=r+\mathsf U^2+t^2$ we may choose the sign of $T$ so that
$t\sim T\varpi_0$. The arclength derivative is
\begin{equation}\label{eq:C5-D}
  D_s=\frac{\mathsf U}2\,\varpi_0\partial_{\varpi_0}+(\mathsf F-\omega \mathsf U)\partial_\omega,
  \qquad D_s\mathsf F=-2fa-\frac{2ft}{r} .
\end{equation}
The derivation on the right agrees with the original one on
$\varpi_0$ and $\omega$, hence, in characteristic zero, on their algebraic
extension; so \eqref{eq:C5-D} may be applied term by term. In particular
$D_s$ raises degrees by at most $\max(\beta,\lambda)$, and since $D_s\mathsf F$ has a
nonzero term of degree zero, $\max(\beta,\lambda)\ge0$. Dividing
\eqref{eq:C3-constraint} by $r$ gives the second comparison
\begin{equation}\label{eq:C5-second-identity}
  D_s\Bigl(\frac\Pi r\Bigr)=3f\,\sigma_x' .
\end{equation}

\begin{proof}[Proof of Proposition~\ref{prop:C5-low}]
\emph{Case $\lambda>\beta$.} Then $\lambda\ge0$, and at top degree $D_s$
acts as $\hat f\varpi_0^\lambda\partial_\omega$. Since $\beta+\lambda<2$,
only the term $(r-2E)t$ of $\Kc$ survives, so
\[
  \Kc\sim(1-2\omega)T\varpi_0^3,\qquad
  k\sim-\frac{\hat f}{2T}\,\varpi_0^{3+\lambda},
\]
the second relation coming from $((1-2\omega)T)_\omega+3T=-1/(2T)$. If
$\lambda>0$, \eqref{eq:C5-D} gives $\hat f_\omega=0$; then $D_sk$ has the
nonzero coefficient $\hat f^2/(4T^3)$ in degree $3+2\lambda$, while the
right-hand side of \eqref{eq:C1-kprime} has degree at most
$\max(3,2+2\lambda)<3+2\lambda$. If $\lambda=0$, then
$\hat f\hat f_\omega=-2fa$, and comparing the terms of degree three in
$D_sk$ gives $fa/T+\hat f^2/(4T^3)=-2faT$. This requires
$\hat f^2=-4fa(\omega-1)-8fa(\omega-1)^2$, which contradicts
$\hat f\hat f_\omega=-2fa$.

\emph{The principal part when $\beta\ge\lambda$.} Then $0\le\beta<1$.
Let $\hat f_0=\hat f$ if $\beta=\lambda$ and $\hat f_0=0$ otherwise. If
$c(\omega)$ is the coefficient of $\varpi_0^n$ in some element, the
coefficient of $\varpi_0^{n+\beta}$ in its derivative is
$(\hat f_0-\omega\hat u)c_\omega+\frac n2\hat uc$. Put
$\mathcal D=(\hat f_0-\omega\hat u)\partial_\omega$ and
\[
  \hat u_*=\mathcal D\hat u+\tfrac12\beta\hat u^2,\qquad
  \hat f_*=\mathcal D\hat f_0+\tfrac12\beta\hat u\hat f_0 .
\]
By \eqref{eq:C5-D}, $\hat f_*=-2fa$ if $\beta=0$ and $\hat f_*=0$
otherwise; in particular $\beta=0$ implies $\lambda=0$. Let $\delta_0=1$
if $\beta=0$ and $\delta_0=0$ otherwise.

Since $\beta<1$, still $\Kc\sim(1-2\omega)T\varpi_0^3$, and
\eqref{eq:C5-D} with the definition of $k$ gives
\[
  k=\frac{\varpi_0^3}{2T}\bigl[(4\omega-3)\mathsf U-\mathsf F\bigr]+o(\varpi_0^{3+\beta}).
\]
The coefficient of $\varpi_0^{3+2\beta}$ in $D_sk$, multiplied by $2T$, is
\[
  (4\omega-3)\hat u_*+4(\hat f_0-\omega\hat u)\hat u-\hat f_*
  +\frac{[(4\omega-3)\hat u-\hat f_0]^2}{2(\omega-1)},
\]
and the right-hand side of \eqref{eq:C1-kprime} contributes, in the same
normalisation, $-4fa(\omega-1)$ only when $\beta=0$. Multiplying by
$2T^2$, the comparison in degree $3+2\beta$ reads
\begin{equation}\label{eq:C5-first}
  2(\omega-1)(4\omega-3)\hat u_*+(8\omega^2-16\omega+9)\hat u^2
  -2\hat u\hat f_0+\hat f_0^2+4\delta_0fa(\omega-1)(2\omega-1)=0 .
\end{equation}

Next we take the terms of degree $2\beta$ in
\eqref{eq:C5-second-identity}. The needed leading terms are
\[
\begin{gathered}
  I_*=1+\tfrac34T^2+o(1),\qquad V_*=-\tfrac14T^2+o(1),\qquad
  J_*=O(\varpi_0^{\beta-1}),\\
  M=\varpi_0^2\bigl(\omega^2-\tfrac12\omega+\tfrac32\bigr)+o(\varpi_0^2),\\
  \frac\Pi r=\mathfrak B(\omega)\mathsf U+\mathfrak C(\omega)\mathsf F-\frac{R_0}r+o(\varpi_0^\beta),\\
  \mathfrak B(\omega)=(1-\omega)(3+\omega),\qquad
  \mathfrak C(\omega)=\tfrac12(5\omega-3),\\
  \sigma_x'=-\sigma\omega \mathsf U-f\sigma^2-a(1+\omega)-\psi_3+o(\varpi_0^{2\beta}).
\end{gathered}
\]
The coefficient of $\varpi_0^2$ in $M$ is
$\frac72\omega-\omega^2+\frac12(1-2\omega)(3-2\omega)$. In $\Pi/r$, the
term $M'/r$ contributes $(\frac32-\omega^2)\mathsf U+(2\omega-\frac12)\mathsf F$, the term
$-tE_y/r^2$ contributes $-\frac12(4\omega-3)\mathsf U+(\omega-\frac12)\mathsf F$, and
the remaining terms contribute $-\frac12(\omega+1)\mathsf F$. The term
$-\sigma\omega \mathsf U$ of $\sigma_x'$ comes from
$\sigma(-t_y/r+tr_y/r^2)$, in which the terms with $tt'$ cancel. We also
use
\[
  -D_s\Bigl(\frac{R_0}r\Bigr)=a\bigl(3g\sigma^2-6g_1\sigma+3h\bigr)
  +o(\varpi_0^{2\beta}).
\]
Hence the coefficient of $\varpi_0^{2\beta}$ in
\eqref{eq:C5-second-identity} gives
\begin{equation}\label{eq:C5-second}
  \mathfrak B(\omega)\hat u_*+2\omega(1+\omega)\hat u^2-(2+3\omega)\hat u\hat f_0
  +\chi_1\hat f_0^2
  +\delta_0\Bigl[-\frac{3ag_1\hat f_0}{f}+3ah+3f\psi_3+fa(6-2\omega)\Bigr]=0 .
\end{equation}

\emph{Case $\beta>0$.} Adding \eqref{eq:C5-first} times $3+\omega$ and
\eqref{eq:C5-second} times $2(4\omega-3)$ eliminates $\hat u_*$:
\begin{equation}\label{eq:C5-elim}
  3(8\omega^3+4\omega^2-17\omega+9)\hat u^2+(6-24\omega^2)\hat u\hat f_0
  +\bigl[\omega+3+2\chi_1(4\omega-3)\bigr]\hat f_0^2=0 .
\end{equation}
Hence $\hat f_0\neq0$, i.e.\ $\beta=\lambda$. Put $\hat d=\hat u/\hat f_0$;
since $\hat f_*=0$, $\hat u_*/\hat f_0^2=(1-\omega\hat d)\hat d_\omega$.
Take any branch at $\omega=\infty$ of the coefficient field. The three
terms of \eqref{eq:C5-elim} force $\hat d\sim c/\omega$ with $c\neq0$
and $24c^2-24c+1+8\chi_1=0$. On the other hand, \eqref{eq:C5-first}
divided by $\hat f_0^2$ gives at constant order
$-8c(1-c)+8c^2+1=(4c-1)^2=0$. Hence $\chi_1=\frac7{16}$, contradicting
$\chi_1\ge\frac{11}2$.

\emph{Case $\beta=0$.} Then $\lambda=0$, $\hat f_0=\hat f$, and
\begin{equation}\label{eq:C5-six}
  (\hat f-\omega\hat u)\hat f_\omega=-2fa .
\end{equation}
Eliminating $\hat u_*$ as before, the left-hand side of
\eqref{eq:C5-elim} plus
\begin{equation}\label{eq:C5-extra}
  4fa(\omega+3)(\omega-1)(2\omega-1)
  +2(4\omega-3)\Bigl[-\frac{3ag_1\hat f}{f}+3ah+3f\psi_3+fa(6-2\omega)\Bigr]
\end{equation}
vanishes. Let $\hat f\sim V_0\omega^m$, $V_0\neq0$, at $\omega=\infty$. If
$m\le0$, then $\hat f_\omega=o(1/\omega)$, so $\hat u$ is unbounded by
\eqref{eq:C5-six}, and the term with $\hat u^2$ in \eqref{eq:C5-elim}
alone has the highest degree. If $0<m<1$, then
$\hat u=(\hat f+2fa/\hat f_\omega)/\omega=o(1)$, and the term
$8fa\omega^3$ of \eqref{eq:C5-extra} alone has the highest degree. If
$m>1$, then $\hat u\sim\hat f/\omega$, and division by
$\omega\hat f^2$ gives $1+8\chi_1=0$. Finally let $m=1$. Then
$\hat u\to V_0$ and $\hat f-\omega\hat u\to-2fa/V_0$, so
$\hat u_*=(\hat f-\omega\hat u)\hat u_\omega=o(1)$. The leading terms of
the eliminated equation and of \eqref{eq:C5-first} give
\[
  (1+8\chi_1)V_0^2+8fa=0,\qquad 9V_0^2+8fa=0,
\]
so $\chi_1=1$, again a contradiction. All branches are exhausted.
\end{proof}

Certificate~\cert{sec06_mixed/sec06_05_low_growth} verifies the
leading terms of $k$, of the right-hand side of \eqref{eq:C1-kprime},
of $\sigma_x'$ and of $(\Pi+R_0)/r$ used in the proof, both for
$\max(\beta,\lambda)=0$ and for $0<\max(\beta,\lambda)<1$, the
coefficient of $D_sk$ used in the case $\lambda>\beta$, and the
identities \eqref{eq:C5-first}, \eqref{eq:C5-second},
\eqref{eq:C5-elim} and \eqref{eq:C5-extra}.

\subsection{Growth comparable to \texorpdfstring{$\sqrt E$}{sqrt E}}\label{sec:C6}

We keep the assumptions of Section~\ref{sec:C4} and treat $\beta=1$; by
Proposition~\ref{prop:C4-growth}, $\lambda<1$. Put $P_0=1-z$. On
constant layers the axis equations reduce to an ordinary differential
equation in $z$; the constraint then gives a first integral, and the
contradiction comes from the absence of algebraic primitives of
$1/\mathcal V$ and $z/\mathcal V$ (Lemma~\ref{lem:C6-primitive}), where
$\mathcal V=z\upsilon$, with $\upsilon$ the limit of $\mathsf U/\varpi$,
is the constant layer of $v/\varpi^3$ (see the local notation below).

\begin{proposition}\label{prop:C6-sqrt}
In no expansion at $\varpi=\infty$ as in Section~\ref{sec:C4} can one
have simultaneously $\mathsf U/\varpi\to\upsilon\neq0$ and
$\mathsf F=o(\varpi)$.
\end{proposition}

\parhead{Local notation}
In this subsection we write
\[
  \mathfrak d=\varpi^{-1}D_s,\quad \hat v=\frac v{\varpi^3}=\frac{z\mathsf U}{\varpi},\quad
  \hat Y=\frac Y{\varpi^3},\quad \hat\Kc=\frac\Kc{\varpi^3},\quad
  \hat k=\frac k{\varpi^4},\quad \hat{\mathsf F}=\frac{\mathsf F}\varpi,\quad \mathcal V=z\upsilon,
\]
and $\hat Y_0,\hat\Kc_0,k_0$ for the constant layers of
$\hat Y,\hat\Kc,\hat k$; the constant layer of $\hat v$ is
$\mathcal V$. A prime on a function of $z$ alone denotes $d/dz$.

\begin{proof}[Proof of Proposition~\ref{prop:C6-sqrt}]
\emph{Step 1: the leading system.} By \eqref{eq:C2-axis},
\begin{equation}\label{eq:C6-one}
  \mathfrak d\log\varpi=\tfrac12z\hat{\mathsf F},\qquad \mathfrak dz=\hat v-z^2\hat{\mathsf F},\qquad
  \hat v^2+\hat Y^2=z^2P_0 .
\end{equation}
Thus $\mathfrak d$ does not raise degrees in $\varpi$, and on constant layers it is
$\mathcal V\,d/dz$ with $\mathcal V\neq0$; precisely,
$\mathfrak d=(\hat v-z^2\hat{\mathsf F})\partial_z+\frac12z\hat{\mathsf F}\,\varpi\partial_\varpi$,
which agrees with the original derivation on a transcendence basis and
hence on its algebraic extension. From $t=Y/r=O(\varpi)$ and the
definitions of $\Kc$ and $k$ we get $\hat\Kc,\hat k=O(1)$. The remaining
equations of \eqref{eq:C2-axis} become
\begin{equation}\label{eq:C6-two}
\begin{aligned}
  \mathfrak d\hat Y&=-\frac{\hat v(\hat\Kc+2\hat Y)}{2P_0}+\frac{z\hat{\mathsf F}\hat Y}{2P_0}
          -\frac32z\hat{\mathsf F}\hat Y,\qquad
  \mathfrak d\hat\Kc=\hat k-3\hat Y\hat{\mathsf F}-\frac32z\hat{\mathsf F}\hat\Kc-\frac{6f\mathsf U}{\varpi^4},\\
  \mathfrak d\hat k&=\varpi^{-5}D_sk-2z\hat{\mathsf F}\hat k,\qquad
  \mathfrak d\mathsf F=-2f\Bigl(\frac a\varpi+\frac{\hat Y}{z^2\varpi^2}\Bigr).
\end{aligned}
\end{equation}
Since $D_sk=O(\varpi^2\mathsf F^2)+O(\varpi^3)$, the constant layer $k_0$ is a
complex constant, and
\begin{equation}\label{eq:C6-three}
  \mathcal V^2=z^2(1-z)-\hat Y_0^2,\qquad
  \hat\Kc_0=-2(P_0\hat Y_0'+\hat Y_0),\qquad \mathcal V\hat\Kc_0'=k_0 .
\end{equation}
By \eqref{eq:C2-constraint-parts}, the constant layer of $M/\varpi^2$ is
\[
  M_0=\frac72+\frac{-1+\hat\Kc_0(\hat\Kc_0+2\hat Y_0)/(2P_0)}{z}
     =\frac72-\frac{1+\hat\Kc_0\hat Y_0'}{z},
\]
and $E_y/\varpi^4\to k_0$. To keep the cubic term in $\mathsf F$ of $R_0$ under
control we separate $R_0$; from the same formulas,
\begin{equation}\label{eq:C6-four}
  \frac{\Pi+R_0}{\varpi r}\longrightarrow
  \frac{\mathcal VM_0'}{z}-\frac{k_0\hat Y_0}{z^3}.
\end{equation}
Here $V_*=O(1)$, and the other terms containing $\mathsf F$ explicitly are of lower
degree after division by $\varpi$; specifically
\[
  \frac{D_sM}{\varpi r}=\frac1z\Bigl(\mathfrak d\frac M{\varpi^2}+z\hat{\mathsf F}\frac M{\varpi^2}\Bigr),
  \qquad \frac{tE_y}{\varpi r^2}=\frac{\hat Y}{z^3}\,\frac{E_y}{\varpi^4}.
\]
Since $\sigma=\mathsf F/(2f)=o(\varpi)$ and $D_s\sigma=-a-t/r=O(1)$,
\[
  D_s\Bigl(\frac{R_0}r\Bigr)=D_s\Bigl(g\sigma^3-3g_1\sigma^2+3h\sigma-d
  +\frac{g\sigma-g_1}{r^2}\Bigr)=o(\varpi^2).
\]
Moreover $\sigma_x'=o(\varpi^2)$: in \eqref{eq:C2-B1-quantities},
$I_*,J_*,V_*,\sigma_y$ are bounded, $r_y/r=O(\varpi^2)$ and $t_y=O(\varpi^3)$,
hence $r_x/r=o(\varpi^3)$ and $t_x=o(\varpi^4)$. Therefore
\eqref{eq:C2-constraint}, in the form $D_s(\Pi/r)=3f\sigma_x'$, gives
\[
  \mathfrak d\Bigl(\frac{\Pi+R_0}{\varpi r}\Bigr)
  =\frac{3f\sigma_x'+D_s(R_0/r)}{\varpi^2}
   -\frac{z\hat{\mathsf F}}{2}\,\frac{\Pi+R_0}{\varpi r}=o(1),
\]
so the right-hand side of \eqref{eq:C6-four} has zero derivative in $z$.
An element of $\overline{\C(z)}$ with zero derivative is a constant:
differentiating its monic minimal polynomial coefficientwise gives a
polynomial of lower degree that vanishes at it, hence the zero
polynomial. So there is $c_*\in\C$ with
\begin{equation}\label{eq:C6-five}
  \mathcal VM_0'-\frac{k_0\hat Y_0}{z^2}=c_*z .
\end{equation}

\emph{Step 2: $k_0=0$.} Suppose $k_0\neq0$. By \eqref{eq:C6-three},
\begin{equation}\label{eq:C6-six}
  \hat Y_0''=-\frac{k_0}{2P_0\mathcal V}.
\end{equation}
Take a branch at $z=\infty$ and write $\hat Y_0\sim y_*z^m$. If
$m>\frac32$, then $\mathcal V$ has the same degree, and the two sides of
\eqref{eq:C6-six} have degrees $m-2$ and $-1-m$, which differ. If
$m=\frac32$, then \eqref{eq:C6-six} gives $\mathcal V\sim\mathcal V_*z^{-1/2}$,
hence $y_*^2=-1$; then $\hat\Kc_0\sim y_*z^{3/2}$,
$k_0=\frac32y_*\mathcal V_*$ and $M_0\sim\frac32z$, and the leading term of
the left side of \eqref{eq:C6-five} is $3\mathcal V_*z^{-1/2}$, which is
impossible. If $m<\frac32$, then $\mathcal V\sim\iu z^{3/2}$, and
integrating \eqref{eq:C6-six} term by term,
\[
  \hat Y_0=\alpha_1z+\alpha_0+cz^{-1/2}+o(z^{-1/2}),\qquad
  c=\frac{2k_0}{3\iu}\neq0 .
\]
Hence $\mathcal V=\iu z^{3/2}(1+O(z^{-1}))$,
$\hat\Kc_0=-2(\alpha_1+\alpha_0)-3cz^{-1/2}+o(z^{-1/2})$ and
\[
  M_0=\frac72-\frac{1-2\alpha_1(\alpha_1+\alpha_0)}{z}+3\alpha_1cz^{-3/2}
  +o(z^{-3/2}).
\]
Then \eqref{eq:C6-five} gives successively $c_*=0$ and
$1-2\alpha_1(\alpha_1+\alpha_0)=0$; in particular $\alpha_1\neq0$.
Comparing the terms in $z^{-1}$, the left side has the coefficient
$-\frac92\iu\alpha_1c-k_0\alpha_1=-4k_0\alpha_1\neq0$, again impossible.

Hence $k_0=0$. By \eqref{eq:C6-three}, $\hat\Kc_0$ is constant and
$\hat Y_0=\alpha_1z+\alpha_0$, and \eqref{eq:C6-five} becomes
$\mathcal V(1+\alpha_1\hat\Kc_0)=c_*z^3$. Since $\mathcal V^2$ is a
polynomial of degree exactly three, $\mathcal V$ is not rational, so
\begin{equation}\label{eq:C6-seven}
\begin{gathered}
  \hat\Kc_0=-2(\alpha_1+\alpha_0),\qquad 2\alpha_1(\alpha_1+\alpha_0)=1,\\
  \mathcal V^2=Q(z):=-z^3+(1-\alpha_1^2)z^2-2\alpha_1\alpha_0z-\alpha_0^2 .
\end{gathered}
\end{equation}

\emph{Step 3: algebraic primitives.} The cubic $Q$ has no triple root.
Otherwise $Q=-(z-z_0)^3$, i.e.\ $1-\alpha_1^2=3z_0$,
$2\alpha_1\alpha_0=3z_0^2$ and $\alpha_0^2=-z_0^3$. The value $z_0=0$
contradicts \eqref{eq:C6-seven}; if $z_0\neq0$, squaring the second
relation and using the other two gives $z_0=\frac43$, while
\eqref{eq:C6-seven} requires $3z_0^2-6z_0+1=0$.

\begin{lemma}[Primitives]\label{lem:C6-primitive}
In the situation of \eqref{eq:C6-seven}, $1/\mathcal V$ has no algebraic
primitive with respect to $z$, and if $z/\mathcal V$ has an algebraic
primitive, then $\alpha_0=0$.
\end{lemma}

\begin{proof}
Suppose $p_1/\mathcal V$ has an algebraic primitive, where $p_1=1$ or
$p_1=z$. Averaging the conjugates of the primitive over
$\C(z,\mathcal V)$ gives a primitive in this field: the average is
minus the subleading coefficient of the monic minimal polynomial divided
by its degree, and averaging commutes with differentiation because the
extension of a derivation to an algebraic extension is unique in
characteristic zero. Since the cubic $Q$ is not the square of a rational
function, write the average as $R_1(z)+R_2(z)\mathcal V$ with
$R_1,R_2$ rational. Comparing the coefficients of $\mathcal V$ gives
\[
  QR_2'+\tfrac12Q'R_2=p_1 .
\]
At a point that is not a root of $Q$ the term $QR_2'$ alone has the
highest pole order, so $R_2$ can have poles only at roots of $Q$. At a
simple root, a pole of order $n\ge1$ produces a leading coefficient with
the nonzero factor $\frac12-n$. At a double root, a pole must be simple,
because the leading coefficient carries the factor $1-n$. If $R_2$ has
degree $m\in\Z$ at infinity, the left side has degree exactly $m+2$ with
leading factor $-(m+\frac32)\neq0$. Hence for $p_1=1$ one needs $m=-2$,
which cannot be achieved with at most one simple pole. For $p_1=z$ one
needs $m=-1$, so $R_2=c_1/(z-z_0)$ with $z_0$ a double root; substituting
shows that the left side is proportional to $z-z_0$, hence $z_0=0$,
i.e.\ $\alpha_0=0$.
\end{proof}

\emph{Step 4: the leading term of $\mathsf F$ and the final contradiction.} By
\eqref{eq:C6-two} and $af\neq0$, $\mathsf F\neq0$; write $\mathsf F\sim c_{\mathsf F}\varpi^\lambda$
with $\lambda<1$, where $c_{\mathsf F}$ may a priori depend on $z$. If
$\lambda<-1$, the last equation of \eqref{eq:C6-two} is violated. If
$-1\le\lambda\le0$, comparing $\mathfrak d\mathsf F$ degree by degree shows that the
coefficients of $\mathsf F$ of degree $>-1$ are constants: indeed
$\mathfrak d\log\varpi=O(\varpi^{\lambda-1})$, and for $\lambda=0$ the derivative of
the term of degree zero vanishes exactly. Hence these coefficients do not
contribute in degree $-1$ either, and
\[
  \mathcal V\bigl([\varpi^{-1}]\mathsf F\bigr)'=-2af,
\]
contradicting Lemma~\ref{lem:C6-primitive}.

There remains $0<\lambda<1$. Then \eqref{eq:C6-two} shows that $c_{\mathsf F}$ is a
nonzero constant and that all coefficients of $\mathsf F$ of degree strictly
larger than $2\lambda-1$ are constants. Comparing the terms of degree
$2\lambda-1$,
\[
  \mathcal V\bigl([\varpi^{2\lambda-1}]\mathsf F\bigr)'=-\tfrac12\lambda c_{\mathsf F}^2z ,
\]
so Lemma~\ref{lem:C6-primitive} gives $\alpha_0=0$. By \eqref{eq:C6-seven},
\begin{equation}\label{eq:C6-eight}
  \alpha_1^2=\tfrac12,\qquad \hat Y_0=\alpha_1z,\qquad \hat\Kc_0=-2\alpha_1,
  \qquad \mathcal V=z\upsilon,\qquad \upsilon^2=\tfrac12-z .
\end{equation}
Let $\delta_1=1-\lambda>0$, so that $\hat{\mathsf F}\sim c_{\mathsf F}\varpi^{-\delta_1}$. By
\eqref{eq:C6-two} and $\hat k=o(1)$, $\mathfrak d\hat k=o(\varpi^{-\delta_1})$; since
$3\hat Y_0+\frac32z\hat\Kc_0=0$, also $\mathfrak d\hat\Kc=\hat k+o(\varpi^{-\delta_1})$.
Let a subscript $j$ denote the coefficient of $\varpi^{-j}$. For the
exponents $0<j\le\delta_1$ (with a common denominator), successive
comparison gives
\[
  \mathcal V\hat k_j'=0,\qquad \mathcal V\hat\Kc_j'=\hat k_j ;
\]
the coefficients with lower indices are already known to be constants,
and $\mathfrak d\log\varpi=O(\varpi^{-\delta_1})$ produces no further terms. By
Lemma~\ref{lem:C6-primitive}, each step forces $\hat k_j=0$ and
$\hat\Kc_j$ constant.

Finally we use the complete equation for $\mathfrak d\hat Y$. By \eqref{eq:C6-one}
and \eqref{eq:C6-two},
\[
  \hat v\Bigl(\partial_z\hat Y+\frac{\hat\Kc+2\hat Y}{2P_0}\Bigr)
  =\hat{\mathsf F}\Bigl(z^2\partial_z\hat Y+\frac{z\hat Y}{2P_0}-\frac32z\hat Y
   -\frac z2\,\varpi\partial_\varpi\hat Y\Bigr).
\]
The leading term of $\hat v$ is $\mathcal V\neq0$, so the coefficients of
the bracket on the left vanish for $j<\delta_1$. Taking $j=\delta_1$ and
using \eqref{eq:C6-eight} and the constancy of $\hat\Kc_{\delta_1}$,
\[
  \Bigl(\frac{\hat Y_{\delta_1}+\hat\Kc_{\delta_1}/2}{1-z}\Bigr)'
  =\frac{c_{\mathsf F}\alpha_1z^2}{2\upsilon(1-z)^2}.
\]
On any branch at $z=1$ we have $\upsilon(1)^2=-\frac12$, and the
coefficient of $(z-1)^{-1}$ on the right is
$-c_{\mathsf F}\alpha_1/(4\upsilon(1)^3)\neq0$. The derivative of a Puiseux series
has no such term: a contradiction.
\end{proof}

\subsection{High growth: leading terms and the case
\texorpdfstring{$(\mathsf A_0,\mathsf B_0)=(0,0)$}{(A0,B0)=(0,0)}}\label{sec:C7}

We keep the assumptions of Section~\ref{sec:C4} and treat $\beta>1$, so
that $\lambda<\beta$ by Proposition~\ref{prop:C4-growth}. In this
subsection we show that the normalised coefficients have one of the
three initial values of Lemma~\ref{lem:C2-initial}
(Lemma~\ref{lem:C7-initial}) and exclude the first of them
(Proposition~\ref{prop:C7-zero}); the other two are excluded in
Sections~\ref{sec:C8} and~\ref{sec:C9}. Since $\beta>1$,
$t^2=P-\mathsf U^2\sim-\mathsf U^2$; we choose the square root $\iu$ of
$-1$ so that $L=\iu Y/v=\iu t/\mathsf U\to1$, that is,
$t/\mathsf U\to-\iu$. We put
\[
  \epsilon=\frac Pv,\qquad \mathsf A=\frac{\iu\Kc}{v},\qquad
  \mathsf B=\frac{\iu kP}{v^2},\qquad \partial=\epsilon D_s ,
\]
so that $\deg\epsilon=-\beta$ and $(\mathsf A,\mathsf B,\partial)$ are the quantities of
the chart \eqref{eq:C2-chart1} with $\zeta=1/v$. One has
\begin{equation}\label{eq:C7-derivation}
  \partial=(1-z-z^2\mathsf F\epsilon)\partial_z+\tfrac12z\mathsf F\epsilon\,\varpi\partial_\varpi .
\end{equation}
In particular $\partial$ preserves the valuation and acts on leading
coefficients as $(1-z)\partial_z$. In this subsection and the next, a
prime on a function of $z$ alone denotes $d/dz$.

\begin{lemma}\label{lem:C7-initial}
In this situation $\mathsf A$ and $\mathsf B$ are bounded, their initial
values satisfy
\begin{equation}\label{eq:C7-initial}
  (\mathsf A_0,\mathsf B_0)\in\bigl\{(0,0),\ (-1,\tfrac12),\ (-2,0)\bigr\},
\end{equation}
and if $v\sim\varpi^{\beta+2}v_0(z)$, then
$v_0(z)=c\,(1-z)^{1+\mathsf A_0/2}$ with a nonzero constant $c$.
\end{lemma}

\begin{proof}
By \eqref{eq:C2-chart1},
\[
  \partial\log(v^{-1})=\Upsilon
  =\frac{L(\mathsf A+2L)}2-\frac{r\mathsf F}{2v}-\frac{P(rP-r^2/2)}{v^2}.
\]
The left side is bounded, hence so is $\mathsf A$, and then the equation for
$\partial \mathsf A$ shows that $\mathsf B$ is bounded. In \eqref{eq:C2-chart1} the terms
$P\mathsf F/v=\mathsf F\epsilon$, $Pf/(rv)$ and $(P^2/v^3)D_sk$ tend to zero, because
$\beta>1$ and $\lambda<\beta$. With $R=z/(1-z)=r/P$, the constant layers
therefore satisfy
\[
  \partial R=1+R,\qquad \partial \mathsf A_0=\tfrac12\mathsf A_0(\mathsf A_0+2)+\mathsf B_0,\qquad
  \partial \mathsf B_0=(\mathsf A_0+1)\mathsf B_0,
\]
where $\partial$ now denotes the induced derivation of the residue field.
The constraint gives $Q_0/P^2=0$ on constant layers, with $Q_0$ as in
\eqref{eq:C2-Qhat}. To see this, normalise every quantity by the power
of $\varpi$ given by its homogeneity degree, treating $\varpi$ as a
constant as in
Section~\ref{sec:C4}, and use, in the notation of Section~\ref{sec:C2},
the normalised variables $\zeta_*=\varpi^3/v\to0$ and
$\mathsf F_*\zeta_*=\mathsf F\varpi^2/v\to0$, where
$\mathsf F_*=\mathsf F/\varpi$ (the limit is zero because
$\lambda<\beta$). The other quantities $\mathsf A$, $\mathsf B$,
$r/\varpi^2$, $P/\varpi^2$ are bounded, the last two being units, and
all combinations of constants are bounded after the normalisation
because their homogeneity degrees are nonnegative. Hence only $Q_0/P^2$ survives on
constant layers, and so do its derivatives. Since $R=z/(1-z)$ is
transcendental, Lemma~\ref{lem:C2-initial} gives \eqref{eq:C7-initial}.
Finally $\partial\log(v^{-1})\to1+\mathsf A_0/2$, i.e.\
$-(1-z)v_0'/v_0=1+\frac12\mathsf A_0$, which gives the formula for $v_0$.
\end{proof}

\begin{proposition}\label{prop:C7-zero}
The case $(\mathsf A_0,\mathsf B_0)=(0,0)$ does not occur.
\end{proposition}

\begin{proof}
Now $\epsilon\sim c^{-1}\varpi^{-\beta}$, with leading coefficient
independent of $z$. Put $\mathsf G=\mathsf F+2\iu f/r$. From \eqref{eq:C2-axis} and
$L^2=1-r^2P/v^2$ one obtains exactly
\begin{equation}\label{eq:C7-G}
  \partial \mathsf G=-2af\epsilon+\frac{2\iu fP(L-1)}{r^2}
  =-2af\epsilon-\frac{2\iu f\epsilon^2}{L+1};
\end{equation}
in particular the leading term of the right side is
$-2afc^{-1}\varpi^{-\beta}$. Let $\mathsf G_j(z)$ be the coefficient of $\varpi^j$
in $\mathsf G$ (zero if absent).

If $\lambda>0$, the leading term of $\mathsf G$ is that of $\mathsf F$, and the top
degree of \eqref{eq:C7-derivation}, \eqref{eq:C7-G} shows that $\mathsf G_\lambda$
is a nonzero constant. Compare the coefficients of $\varpi^{2\lambda-\beta}$.
The top degree of $\mathsf F\epsilon$ is $\lambda-\beta$, so among the two terms
of \eqref{eq:C7-derivation} containing this factor only $\mathsf G_\lambda$ can
contribute, and the right side of \eqref{eq:C7-G} has lower degree. Hence
\[
  (1-z)\mathsf G_{2\lambda-\beta}'(z)=-\frac{\lambda \mathsf G_\lambda^2}{2c}\,z .
\]
The derivative of an algebraic function would then have a nonzero
coefficient of $(z-1)^{-1}$ at $z=1$, whereas the derivative of any
Puiseux series has no such term.

If $\lambda\le0$, the top degree of $\mathsf G$ is at most zero and $\mathsf G_0$ is
constant. In degree $-\beta$ the two terms of \eqref{eq:C7-derivation}
containing $\mathsf F\epsilon$ do not contribute, so
\[
  (1-z)\mathsf G_{-\beta}'(z)=-\frac{2af}{c},
\]
and the same contradiction at $z=1$ arises.
\end{proof}

\subsection{High growth: the case
\texorpdfstring{$(\mathsf A_0,\mathsf B_0)=(-1,\frac12)$}{(A0,B0)=(-1,1/2)}}\label{sec:C8}

We keep the assumptions of Section~\ref{sec:C7} and its $L$,
$\mathsf A$, $\mathsf B$ and $\partial$; thus $\beta>1$ and
$\mathsf F=o(\mathsf U)$. Put $P_0=1-z$. In this subsection we exclude
the initial value $(-1,\frac12)$ by linearising the constraint and its
first two derivatives around it; the linearisation determines the
leading term of $\mathsf F$, which is incompatible with the equation
for $D_s\mathsf F$.

\begin{proposition}\label{prop:C8-intermediate}
The case $(\mathsf A_0,\mathsf B_0)=(-1,\frac12)$ does not occur.
\end{proposition}

\parhead{Local notation}
Let $\zeta=1/v$ and $\partial=P\zeta D_s$ as in \eqref{eq:C2-chart1},
and
\[
  \epsilon_1=\varpi^3\zeta,\qquad \vartheta=\varpi^2\mathsf F\zeta .
\]
Both have positive order, and $\deg\epsilon_1=1-\beta$.

\begin{proof}[Proof of Proposition~\ref{prop:C8-intermediate}]
\emph{Step 1: the leading derivation.} By \eqref{eq:C2-chart1},
\[
  \partial\log\varpi=\tfrac12zP_0\vartheta,\qquad
  \partial z=P_0(1-z^2\vartheta),\qquad \partial\log v=-\Upsilon .
\]
Hence $\partial$ induces $P_0\partial_z$ on the leading coefficient of any
degree in $\varpi$. If $v\sim\varpi^{\beta+2}c(z)$, then
\begin{equation}\label{eq:C8-c}
  P_0\frac{c'(z)}{c(z)}=-\frac12,\qquad c(z)=c_*\sqrt{1-z},\quad
  c_*\in\C^\times .
\end{equation}

\emph{Step 2: low-order remainders of the constraint.} Let
\[
  Q=-4P^3r^3\zeta^4\Phi,\qquad Q^{(j)}=\partial^jQ,\qquad
  \mathcal Q^{(j)}=\varpi^{-4}Q^{(j)}\qquad(j=0,1,2),
\]
and substitute $v=\zeta^{-1}$, $Y=-\iu L/\zeta$, $\Kc=-\iu \mathsf A/\zeta$,
$k=-\iu \mathsf B/(P\zeta^2)$. Apart from inverses of $P,r,f$, each $Q^{(j)}$ is a
polynomial in these quantities and in $\zeta,\mathsf F,\mathsf A,\mathsf B,L$. Treat $\mathsf A,\mathsf B,L$ and
the constants as coefficients. Expanding directly, every monomial
$\zeta^l\mathsf F^{n_{\mathsf F}}r^{n_r}P^{n_P}$ satisfies
\[
  l\ge n_{\mathsf F},\qquad 4+3l-n_{\mathsf F}-2(n_r+n_P)\ge0,
\]
and $n_r+n_P=2$ when $l=0$, where $n_r,n_P\in\Z$; this is verified by
certificate~\cert{sec06_mixed/sec06_08_intermediate_initial_value}.
Substituting $r=\varpi^2z$, $P=\varpi^2P_0$,
$\zeta=\epsilon_1\varpi^{-3}$ and $\mathsf F\zeta=\vartheta\varpi^{-2}$,
and dividing by $\varpi^4$, such a monomial becomes
\[
  \epsilon_1^{l-n_{\mathsf F}}\vartheta^{n_{\mathsf F}}z^{n_r}P_0^{n_P}\,
  (\varpi^{-1})^{4+3l-n_{\mathsf F}-2(n_r+n_P)} .
\]
Moreover $L=(1-z^2P_0\epsilon_1^2)^{1/2}$ with constant term $1$. Hence
each $\mathcal Q^{(j)}$ is a regular formal series in the small quantities
$\epsilon_1,\vartheta,\varpi^{-1}$ with coefficients polynomial in $\mathsf A,\mathsf B$,
and it does not depend on $\varpi^{-1}$ when $\epsilon_1=\vartheta=0$.

Put $\mathsf A_*=-1$, $\mathsf B_*=\frac12$, and let $\mathcal M$ be the $3\times2$
matrix of the linear parts in $(\mathsf A,\mathsf B)$ of the three rows $\mathcal Q^{(j)}$
at $(\mathsf A,\mathsf B,\epsilon_1,\vartheta)=(\mathsf A_*,\mathsf B_*,0,0)$. All three rows vanish at
this point, and the minor of the first two rows is
\[
  -z\bigl(z^3+30z^2P_0+28zP_0^2-24P_0^3\bigr)\neq0 .
\]
Therefore the actual solution satisfies
$\mathsf A-\mathsf A_*,\,\mathsf B-\mathsf B_*=O(\epsilon_1,\vartheta)$, where $O(x_1,\dots,x_n)$ denotes a
sum of the listed small quantities times bounded elements: if one of the
differences were larger than both small quantities, the coefficient
vector of the larger difference in the first two rows would lie in the
kernel of an invertible $2\times2$ matrix. Consider the augmented
determinant
\[
  \mathcal R=\det\Bigl[\,\mathcal M\ \Big|\
  \bigl(\mathcal Q^{(j)}(\mathsf A_*,\mathsf B_*)\bigr)_{j=0}^2\Bigr].
\]
Expanding $\mathcal Q^{(j)}$ from $(\mathsf A_*,\mathsf B_*)$ to the actual solution, the
change produced by the linear matrix at order zero is a combination of
the first two columns and disappears from the determinant; the rest is
of second order. Hence $\mathcal R=O(\epsilon_1^2,\epsilon_1\vartheta,\vartheta^2)$.
Define the binary forms
\[
  D_2(R,T)=14R^2-15RT-6T^2,\qquad
  D_4(R,T)=R^4-18R^3T+108R^2T^2+360RT^3+256T^4 .
\]
By direct expansion, the part of $\mathcal R$ that is linear in
$\epsilon_1,\vartheta$ is
\begin{equation}\label{eq:C8-linear}
  -P_0^2z^3D_2(z,P_0)\Bigl(8\vartheta+\epsilon_1\,\iu(5W-2w_x)\varpi^{-1}
  +16\epsilon_1\,\iu fz^{-1}\varpi^{-3}\Bigr),
\end{equation}
and the coefficient of $\epsilon_1^2\vartheta^0$ at $\varpi^{-1}=0$ is
\begin{equation}\label{eq:C8-quadratic}
  -\tfrac32P_0^2z^3D_4(z,P_0) .
\end{equation}
To compute $Q^{(1)}$ and $Q^{(2)}$ we apply $\partial$ by means of
\eqref{eq:C2-chart1} and of
$\partial L=-\frac12(\mathsf A+2L)+\frac12r\mathsf F\zeta L+L\Upsilon$,
which follows from $L=\iu Y\zeta$ and the equation for $D_sY$; modulo
$\zeta^3$ we may put $L=1-\frac12r^2P\zeta^2$. In the unscaled
variables the two statements above read as follows: the determinant
formed by the linear matrix of the constant layers of the $Q^{(j)}$ in
$(\mathsf A,\mathsf B)$ and by the coefficients of $\zeta$ of the rows
at $(\mathsf A_*,\mathsf B_*)$ is
$-P^2r^3D_2(r,P)\bigl(8\mathsf F+\iu(5W-2w_x)+16\iu f/r\bigr)$; and the
corresponding determinant with the coefficients of $\zeta^2$ has total
degree at most $9$ in $r,P$, its homogeneous part of degree $9$ being
$-\frac32P^2r^3D_4(r,P)$. Dividing by $\varpi^4$ gives
\eqref{eq:C8-linear} and \eqref{eq:C8-quadratic}. The vanishing of the
three rows at $(\mathsf A_*,\mathsf B_*,0,0)$, the value of the minor
and these two determinants are verified by
certificate~\cert{sec06_mixed/sec06_08_intermediate_initial_value}.

\emph{Step 3: a transport equation.} Since $D_2(z,P_0)\neq0$,
\eqref{eq:C8-linear} first gives
$\vartheta=O(\epsilon_1/\varpi,\epsilon_1^2)=o(\epsilon_1)$. If $\vartheta=0$, then
$\mathsf F=0$, which is impossible. Otherwise $\epsilon_1\vartheta$ and $\vartheta^2$
have lower degree than $\vartheta$ and can be moved to the left without
changing leading coefficients. In the linear equations given by the
first two rows, the first-order terms contain only bounded multiples of
$\vartheta$ and of $\epsilon_1/\varpi$: for $l=1$, $n_{\mathsf F}=0$ the nonnegative
exponent $7-2(n_r+n_P)$ of $\varpi^{-1}$ is odd, hence positive. Thus
$\mathsf A-\mathsf A_*,\,\mathsf B-\mathsf B_*=o(\epsilon_1)$. Returning to the augmented determinant, the
second-order remainder from the translation of $(\mathsf A,\mathsf B)$ is now
$o(\epsilon_1^2)$, because it contains a factor $\mathsf A-\mathsf A_*$ or $\mathsf B-\mathsf B_*$; and with
$(\mathsf A_*,\mathsf B_*)$ fixed, the only quadratic term of $\mathcal R$ that is not
$o(\epsilon_1^2)$ is \eqref{eq:C8-quadratic} times $\epsilon_1^2$. By
\eqref{eq:C8-linear}--\eqref{eq:C8-quadratic},
\[
  \tilde{\mathsf F}:=\mathsf F+\frac{\iu(5W-2w_x)}{8}+\frac{2\iu f}{r}
  \ \sim\ -\frac{3D_4(z,P_0)}{16D_2(z,P_0)}\,\frac{\varpi^4}{v}.
\]
By \eqref{eq:C8-c}, the coefficient of $\varpi^{2-\beta}$ in $\tilde{\mathsf F}$ is
not constant: at $z=1$, $D_4(z,P_0)/D_2(z,P_0)\to\frac1{14}$, and division
by $c(z)$ produces a pole of order one half. Hence $\partial\tilde{\mathsf F}$ has
degree exactly $2-\beta$ in $\varpi$. On the other hand,
\[
  D_s\tilde{\mathsf F}=-2fa-\frac{2f(Y+\iu v)}{r^2}=O(1),
\]
since $Y+\iu v=\iu v(1-L)=\iu r^2P/[v(1+L)]$. Therefore
$\partial\tilde{\mathsf F}=(P/v)D_s\tilde{\mathsf F}=O(\varpi^{-\beta})$, a contradiction.
\end{proof}

\subsection{High growth: the case
\texorpdfstring{$(\mathsf A_0,\mathsf B_0)=(-2,0)$}{(A0,B0)=(-2,0)}}\label{sec:C9}

We keep the assumptions of Section~\ref{sec:C7} and exclude the last
initial value $(-2,0)$ (Proposition~\ref{prop:C9-minus-two}). First,
with the scale $\varpi$ frozen, we solve the constraint and its first
two derivatives for $\mathsf A$, $\mathsf B$ and a rescaled version $\mathsf G$
of $\mathsf F$ as formal series; then we let the scale move along the
axis, which gives a transport equation for these series, and a
comparison of degrees in $z$ yields the contradiction. To avoid confusion
between scaled and unscaled quantities, the unscaled axis quantities of
Section~\ref{sec:C1} carry a subscript $\mathrm o$ in this subsection
($r_{\mathrm o},P_{\mathrm o},v_{\mathrm o},Y_{\mathrm o},\Kc_{\mathrm o},
k_{\mathrm o},\mathsf F_{\mathrm o},E_{\mathrm o},\mathsf U_{\mathrm o}$); the constants
$a,f,g,g_1,h,\psi_3,W,w_x$ carry no subscript. Put
\[
  \varpi=\sqrt{E_{\mathrm o}},\qquad \epsilon=\frac1\varpi,\qquad
  z=\frac{r_{\mathrm o}}{E_{\mathrm o}},
\]
and expand in Puiseux series in $\epsilon$ with coefficients in
$\overline{\C(z)}$.

\begin{proposition}\label{prop:C9-minus-two}
The following situation does not occur: $\deg \mathsf U_{\mathrm o}=\beta>1$,
$\deg \mathsf F_{\mathrm o}<\beta$, $\iu Y_{\mathrm o}/v_{\mathrm o}\to1$,
$\mathsf A=\iu\Kc_{\mathrm o}/v_{\mathrm o}\to-2$ and
$\mathsf B=\iu k_{\mathrm o}P_{\mathrm o}/v_{\mathrm o}^2\to0$. Here either sign of
$\iu$ is allowed.
\end{proposition}

\parhead{Local notation}
Let
\[
  \zeta=\frac{\varpi^3}{\iu v_{\mathrm o}},\qquad
  \mathsf G=\frac{\iu \mathsf F_{\mathrm o}-2f/r_{\mathrm o}}{\varpi},\qquad
  \tilde{\mathsf G}=\mathsf G+\frac{2f\epsilon^3}{z}=\frac{\iu \mathsf F_{\mathrm o}}{\varpi},\qquad
  L=\frac{\iu Y_{\mathrm o}}{v_{\mathrm o}} .
\]
Then $\ord_\epsilon\zeta=\beta-1>0$, $\zeta \mathsf G=o(1)$ and
$L^2=1+z^2(1-z)\zeta^2$. We first eliminate algebraically at a fixed
scale, and only afterwards use the scale that moves along the axis.

\subsubsection*{Algebra at a fixed scale}

In the axis equations we first treat $\varpi$ as a constant that is not
differentiated, and divide every quantity by the power of $\varpi$ given
by its homogeneity degree (Section~\ref{sec:C4}): $r=r_{\mathrm o}/\varpi^2$,
$P=P_{\mathrm o}/\varpi^2$, $v=v_{\mathrm o}/\varpi^3$, and so on, while the
constants become
\[
  a_s=\frac a\epsilon,\quad f_s=f\epsilon^3,\quad g_s=g\epsilon^7,\quad
  g_{1,s}=g_1\epsilon^5,\quad h_s=h\epsilon^3,
\]
\[
  d_s=d\epsilon,\quad \psi_{3,s}=\frac{\psi_3}{\epsilon},\quad W_s=W\epsilon,\quad
  w_{x,s}=w_x\epsilon .
\]
In this part $r$ and $P$ are independent (we do not impose $r+P=1$),
$\tilde{\mathsf G}=\mathsf G+2f_s/r$ and $L^2=1+r^2P\zeta^2$. Let $\Phi$ now denote the
constraint after this constant scaling, and put
\[
  Q=-4P^3r^3\zeta^4\Phi,\qquad
  \partial=\frac{P_{\mathrm o}}{v_{\mathrm o}}\,D_s .
\]
In $\Phi$ we substitute
\[
  v=-\frac\iu\zeta,\quad Y=-\frac L\zeta,\quad \Kc=-\frac{\mathsf A}\zeta,\quad
  k=\frac{\iu \mathsf B}{P\zeta^2},\quad \mathsf F=-\iu\tilde{\mathsf G},
\]
and put
$\Upsilon=\frac12L(\mathsf A+2L)-\frac12r\tilde{\mathsf G}\zeta+P(rP-\frac12r^2)\zeta^2$.
The scaled axis equations read
\begin{equation}\label{eq:C9-system}
\begin{aligned}
  \partial r&=P,\qquad \partial P=P(r\tilde{\mathsf G}\zeta-1),\qquad
  \partial\zeta=\zeta\Upsilon,\qquad
  \partial \mathsf G=2a_sf_sP\zeta+\frac{2f_sP(1-L)}{r^2},\\
  \partial \mathsf A&=\mathsf A\Upsilon+\mathsf B-P\zeta\Bigl(3L\tilde{\mathsf G}-\frac{6f_s}{r}\Bigr),\qquad
  \partial \mathsf B=(2\Upsilon-1+r\tilde{\mathsf G}\zeta)\mathsf B+P^2\zeta^3k',\\
  k'&=r\Bigl(\frac{g_s\tilde{\mathsf G}^2}{4f_s^2}+\frac{g_{1,s}\tilde{\mathsf G}}{\iu f_s}-h_s\Bigr)
     -\frac{g_s}r+f_s\Bigl[4r-2a_srW_s-\frac{P-W_s^2}{2}\Bigr]
     +\frac{2a_sf_sL}{\zeta},
\end{aligned}
\end{equation}
where $k'$ is the derivative of the scaled $k$ with respect to the scaled
time; the scaled time derivation is $\varpi^{-1}D_s$ with $\varpi$ frozen,
and $\partial$ is $P/v$ times it. The functions $Q$, $\partial Q$ and
$\partial^2Q$ are regular power series in $\epsilon,\zeta,\zeta \mathsf G$ with
coefficients in $\C(r,P)[\mathsf A,\mathsf B]$. For $Q$ this holds
because every monomial of $Q$ has nonnegative degree in $\epsilon$ and
degree in $\zeta$ at least its degree in $\mathsf G$; this is verified, monomial
by monomial, by
certificate~\cert{sec06_mixed/sec06_09_initial_value_minus_two}. For
the two derivatives it follows because the derivative of $\zeta \mathsf G$
along \eqref{eq:C9-system} is regular. The negative powers of
$\epsilon$ in $a_s$ and $\psi_{3,s}$ cause no harm: in $\Phi$ the
constants occur only in combinations of nonnegative homogeneity degree, such as
$a_sf_s=af\epsilon^2$, $f_s\psi_{3,s}=f\psi_3\epsilon^2$ or
$a_sh_s=ah\epsilon^2$ (Section~\ref{sec:C4};
certificate~\cert{sec06_mixed/sec06_04_growth_restrictions}).

At $\zeta=\zeta \mathsf G=0$, $\mathsf A=-2$, $\mathsf B=0$,
\[
  \Delta_0=\det\frac{\partial(Q,\partial Q)}{\partial(\mathsf A,\mathsf B)}
  =48rP^2(2r-P)\neq0 .
\]
Hence $Q=\partial Q=0$ determine $\mathsf A$ and $\mathsf B$ there as
unique formal power series, and the actual Puiseux solution coincides
with them (compare the first differing coefficient). Define
\[
  \mathcal R=\frac{\Delta_0}{144r^3P^6\zeta^3}\,
  \partial^2Q\big|_{\mathsf A,\mathsf B\ \text{solved}} .
\]
From now on we put $r=z$ and $P=1-z$ in all coefficients. In the scaled
variables, $\zeta=1/(\iu v)$ is $-\iu$ times the variable $\zeta$ of
Section~\ref{sec:C2}.

Write $\mathcal R=\sum_{m\ge0}\zeta^m\mathcal R_m$; there are no negative
powers, and $\deg_{\mathsf G}\mathcal R_m\le m+3$. Put $\hat g_1=g_1/\iu$. A
computation, verified by
certificate~\cert{sec06_mixed/sec06_09_initial_value_minus_two}, gives
\begin{equation}\label{eq:C9-R0}
\begin{aligned}
  \mathcal R_0={}&408\mathsf G^3-76\mathsf G+\Bigl(\frac{11g}{f^2}-840W+328w_x\Bigr)\epsilon \mathsf G^2\\
  &-4\Bigl(64af-\frac{11\hat g_1}{f}-114W^2+84Ww_x-16w_x^2\Bigr)\epsilon^2\mathsf G\\
  &+2\bigl(196afW-80afw_x+199f-22h\bigr)\epsilon^3 .
\end{aligned}
\end{equation}
Each $\mathcal R_m$ has coefficients that are rational functions of $z$;
measuring their growth at $z=\infty$ by the degree, the coefficients of
$\mathcal R_1$ have degree at most $2$ and those of $\mathcal R_2$ at most
$4$. With $\mathfrak m=(\epsilon,\mathsf G)$,
\begin{equation}\label{eq:C9-three}
  \mathcal R_1\in\mathfrak m^2,\qquad \mathcal R_2(\epsilon,0)=O(\epsilon^3),
  \qquad \mathcal R_m(\epsilon,0)=O(\epsilon^2)\quad(m\ge0).
\end{equation}
The first two statements and the degree bounds concern finitely many
coefficients and are verified by
certificate~\cert{sec06_mixed/sec06_09_initial_value_minus_two}. The
last one concerns all orders and is proved as follows.

Set $\mathsf G=0$ and work modulo $\epsilon^2$. Then $\mathsf F=O(\epsilon^3)$ and
$\partial \mathsf G=O(\epsilon^2)$, and by \eqref{eq:C9-system} we may use, in this
quotient ring, the simplified system with $\mathsf F=0$ and $k'=0$. The same
simplification applies to $\Phi$, which becomes
$(\mathfrak d-\mathsf U)(\mathfrak dM-tk/r)$, with $\mathfrak d$ the
scaled axis derivative. Indeed, in \eqref{eq:C4-sigmax} every term
containing $f_s$ or $\mathsf F$ explicitly contains at least $\epsilon^2$; and in
$(\mathfrak d-\mathsf U)R_0=r\,\mathfrak d(R_0/r)$ the constant $d_s$
disappears, while the remaining terms still contain at least
$\epsilon^2$ because $\mathfrak d\sigma=-a_s-t/r$ and the
constants pair as above. (Here $R_0$ is the function of
\eqref{eq:C2-constraint-parts}.)

In the simplified system $E=r+P$ is constant. Take $\Kc$ to be a large
constant and put $\eta=4W_s-2w_{x,s}$,
\[
  \varphi_1=\frac{E(W_s^2-E)-(\eta/2+W_s)\Kc}{\Kc+\eta E},\qquad
  \varphi_0=-\frac\Kc2-\varphi_1E,\qquad Y=\varphi_1r+\varphi_0,\qquad k=0,
\]
and take the branch of $v^2=r^2P-Y^2$ with $\iu Y/v\to1$. Direct
differentiation, using $\Kc+2Y=-2\varphi_1P$, shows that the simplified
equations hold. Apart from constants, $M$ then reduces to
$[\eta\varphi_0+E(W_s^2-E)-W_s\Kc-\Kc\varphi_1]/r=0$, so $Q$ and all its
derivatives vanish. Since $1/(\iu v)$ has a nonzero linear leading term
in $1/\Kc$, this family gives a formal solution in $\zeta$ with
$\mathsf A\to-2$ and $\mathsf B=0$. By uniqueness of the solution, the last statement
of \eqref{eq:C9-three} follows.

\subsubsection*{The remaining roots and the moving scale}

\begin{proof}[Proof of Proposition~\ref{prop:C9-minus-two}]
\emph{Step 1: $\mathsf G$ is bounded and tends to zero.} If $\mathsf G\to\infty$, divide
$\zeta^3\mathcal R$ by $(\zeta \mathsf G)^3$; since $\zeta \mathsf G\to0$ and
$\deg_{\mathsf G}\mathcal R_m\le m+3$, the leading term is $408$ by
\eqref{eq:C9-R0}, a contradiction. So $\mathsf G$ is bounded, and its limit
$\mathsf G_{\mathrm c}$ satisfies $\mathsf G_{\mathrm c}=0$ or $\mathsf G_{\mathrm c}^2=\frac{19}{102}$.
These are simple roots of \eqref{eq:C9-R0} at $\epsilon=0$, and the formal
implicit function recursion solves $\mathcal R=0$ as
\[
  \mathsf G_*=\varphi(\epsilon)+\sum_{j\ge1}\zeta^jC_j(\epsilon,z),\qquad
  \varphi(0)=\mathsf G_{\mathrm c},
\]
where $\varphi$ is independent of $z$ by \eqref{eq:C9-R0}. Hence $\mathsf G=\mathsf G_*$
on the actual expansion.

Now use the moving scale $\varpi=\sqrt{E_{\mathrm o}}$ and the derivation
$\delta=(P_{\mathrm o}/v_{\mathrm o})D_s$. It differs from the fixed-scale
computation only through the derivatives of $\epsilon$ and of the
normalising powers. With $P=1-z$ and
$\rho=\delta\log\varpi=\frac12zP\tilde{\mathsf G}\zeta$,
\[
  \delta z=P(1-z^2\tilde{\mathsf G}\zeta),\quad \delta\epsilon=-\rho\epsilon,\quad
  \delta\zeta=(\Upsilon+3\rho)\zeta,\quad
  \delta \mathsf G=2afP\epsilon^2\zeta+\frac{2fP\epsilon^3(1-L)}{z^2}-\rho \mathsf G .
\]
Therefore, on the actual expansion,
\begin{equation}\label{eq:C9-transport}
  \cJ:=(1-z^2\tilde{\mathsf G}\zeta)\frac{\partial_z\mathsf G_*}{\zeta}
   -\frac{\epsilon z\tilde{\mathsf G}}{2}\,\partial_\epsilon \mathsf G_*
   +\frac{\Upsilon+3\rho}{P}\,\partial_\zeta \mathsf G_*
   +\frac{z\tilde{\mathsf G}\mathsf G_*}{2}-2af\epsilon^2+\frac{2f\epsilon^3(L-1)}{z^2\zeta}=0,
\end{equation}
where $\mathsf A,\mathsf B,\mathsf G$ are replaced by the implicit series and $\partial_z$ keeps
$\epsilon,\zeta$ fixed: this is the difference of the two expressions for
$\delta \mathsf G$, divided by $P\zeta$. The identities $\partial_z\varphi=0$ and
$L-1=O(\zeta^2)$ make $\cJ$ regular, and since the moving-scale
derivation preserves the valuation, term-by-term differentiation is
legitimate.

If $\mathsf G_{\mathrm c}\neq0$, then $\partial_{\mathsf G}\mathcal R_0(0,\mathsf G_{\mathrm c})
=1224\mathsf G_{\mathrm c}^2-76=152$, and
\[
  C_1(0,z)=-\frac{\mathcal R_1(0,\mathsf G_{\mathrm c})}{152},\qquad
  \cJ|_{\epsilon=\zeta=0}=\partial_zC_1(0,z)+\frac{z\mathsf G_{\mathrm c}^2}{2}
  =\frac2{51}(\chi+4)(3z-1),
\]
a nonzero rational function since $\chi\ge3$; the last equality is
verified by
certificate~\cert{sec06_mixed/sec06_09_initial_value_minus_two}. Hence
$\mathsf G_{\mathrm c}=0$.

\emph{Step 2: the small root.} Now
\[
  \varphi=O(\epsilon^3),\qquad C_1=O(\epsilon^2),\qquad C_2=O(\epsilon^3),
  \qquad C_j=O(\epsilon^2)\quad(j\ge1),
\]
by \eqref{eq:C9-R0} and \eqref{eq:C9-three}, the last statement by the
implicit recursion modulo $\epsilon^2$. As to growth in $z$, the
coefficients of $C_1$ have degree at most $2$ and those of $C_2$ at most
$4$: since $\partial_{\mathsf G}\mathcal R_0(\epsilon,\varphi)$ is a unit independent of
$z$, these bounds follow from those for $\mathcal R_1,\mathcal R_2$ and
$C_1^2$.

The coefficient of $\epsilon^2\mathsf G^0$ in $\mathcal R_1$ is $-4\mathcal B(z)$,
where
\[
\begin{aligned}
  \mathcal B(z)={}&\bigl(23af-24(ah+f\psi_3)\bigr)z^2
  +\bigl(16(ah+f\psi_3)-72af\bigr)z(1-z)\\
  &+\bigl(22af-8(ah+f\psi_3)\bigr)(1-z)^2 ,
\end{aligned}
\]
and $\partial_{\mathsf G}\mathcal R_0(0,0)=-76$; since $\varphi=O(\epsilon^3)$ and
$\mathcal R_1\in\mathfrak m^2$, the implicit recursion gives
$[\epsilon^2]C_1=-4\mathcal B(z)/76=-\mathcal B(z)/19$. All terms of
\eqref{eq:C9-transport} are $O(\epsilon^2)$, so the constant term of
$\cJ/\epsilon^2$ must vanish:
\[
  0=-\frac1{19}\,\frac{d\mathcal B}{dz}-2af
  =\frac{\bigl(48(ah+f\psi_3)-117af\bigr)(6z-2)}{57}.
\]
Hence $ah+f\psi_3=\frac{39}{16}af$ and
$[\epsilon^2]C_1=af(2z-\frac5{38})$. The coefficient $-4\mathcal B(z)$
and these two identities are verified by
certificate~\cert{sec06_mixed/sec06_09_initial_value_minus_two}.

Write
\[
  \cJ=\cJ_0^*(\epsilon,z)+\zeta\,\cJ_1^*(\epsilon,z)
  +\zeta^2\epsilon^2\bigl[\cJ_2^*(z)+O(\epsilon,\zeta)\bigr].
\]
Each coefficient of a power of $\epsilon$ in $\cJ_0^*$ has degree at most
$1$ at $z=\infty$, each in $\cJ_1^*$ has degree at most $3$, and
$\cJ_1^*=O(\epsilon^3)$. In detail, with
$\tilde\varphi=\varphi+2f\epsilon^3/z$ (the value of $\tilde{\mathsf G}$ for
$\mathsf G=\varphi$),
\[
\begin{aligned}
  \cJ_0^*&=\partial_zC_1-\tfrac12\epsilon z\tilde\varphi\varphi_\epsilon
     +\tfrac12z\tilde\varphi\varphi-2af\epsilon^2,\\
  \cJ_1^*&=\partial_zC_2-z^2\tilde\varphi\partial_zC_1
   -\tfrac12\epsilon z\bigl(\tilde\varphi\partial_\epsilon C_1+C_1\varphi_\epsilon\bigr)
   +\frac{[\zeta](\Upsilon+3\rho)}{P}\,C_1+\tfrac12zC_1(\tilde\varphi+\varphi)
   +fP\epsilon^3,
\end{aligned}
\]
and the first-order implicit solution
\[
  [\zeta]\mathsf A=(z+6P)\varphi+2P(w_x-3W)\epsilon+2f\epsilon^3,\qquad
  [\zeta]\Upsilon=P\bigl(3\varphi+(w_x-3W)\epsilon\bigr)
\]
shows the degree bounds and the orders in $\epsilon$.

Finally, at $\epsilon=\mathsf G=0$ one has $[\zeta^2]\mathsf A=-2z^2P-2zP^2-P^3$, hence
$[\zeta^2]\Upsilon=-P(z^2+\frac12P^2)$. Let
$\mathcal D_j=[\epsilon^2]C_j$. From the corresponding coefficients of
$\mathcal R_2$ and $\mathcal R_3$,
\begin{equation}\label{eq:C9-five}
\begin{aligned}
  \mathcal D_3&=\frac{[\epsilon^2]\mathcal R_3(\epsilon,0)
     +\partial_{\mathsf G}\mathcal R_2(0,0)\,\mathcal D_1}{76},\\
  \cJ_2^*&=\partial_z\mathcal D_3-\bigl(z^2+\tfrac12P^2\bigr)\mathcal D_1\\
  &=\frac{af(3z-1)}{103968}\bigl(2090475z^3-3425463z^2+2054067z-590167\bigr),
\end{aligned}
\end{equation}
a polynomial of degree four with nonzero leading coefficient.

\emph{Step 3: the final comparison of degrees.} The element $\zeta$ is a
Puiseux series in $\epsilon$. On the actual expansion,
$\Upsilon+3\rho=O(\zeta\epsilon,\zeta^2)$ and $\rho=O(\zeta\epsilon^2)$.
From $\delta\log\zeta=\Upsilon+3\rho$, $\delta\epsilon/\epsilon=-\rho$
and $\delta z=P(1+o(1))$ we obtain
\[
  \partial_z\log\bigl(\zeta/\epsilon^{\beta-1}\bigr)
  =O\bigl(\epsilon^{\beta},\epsilon^{2\beta-2}\bigr),
\]
where $\partial_z$ keeps $\epsilon$ fixed and acts on the actual
Puiseux coefficients. Since an element of an algebraic extension of
$\C(z)$ with zero derivative is constant, the leading coefficient
$c_*$ of $\zeta/\epsilon^{\beta-1}$ is a nonzero complex constant, and
so are all its coefficients of exponent strictly less than
$\min(\beta,2\beta-2)$.

Now take the coefficient of $\epsilon^{2\beta}$ in $\cJ$. The term
$\zeta^2\epsilon^2\cJ_2^*$ contributes $c_*^2\cJ_2^*$, which grows like
$z^4$ at $z=\infty$. Since $\cJ_1^*=O(\epsilon^3)$, the term
$\zeta\cJ_1^*$ can contribute only through coefficients of
$\zeta/\epsilon^{\beta-1}$ of exponent at most $\beta-2$, which are
constants, so its contribution has degree at most $3$. The contribution
of $\cJ_0^*$ has degree at most $1$. Hence the term of degree four
cannot cancel, contradicting $\cJ=0$.
\end{proof}

Certificate~\cert{sec06_mixed/sec06_09_initial_value_minus_two}
verifies in exact rational arithmetic the regularity of $Q$ in
$\epsilon,\zeta,\zeta \mathsf G$, the value of $\Delta_0$, the finite parts of
\eqref{eq:C9-R0} and \eqref{eq:C9-three}, the degree bounds, the value
of $\cJ$ at $\epsilon=\zeta=0$ when $\mathsf G_{\mathrm c}\neq0$, the
coefficient $-4\mathcal B(z)$ and the identities following it, and
\eqref{eq:C9-five}. This completes the proof of
Theorem~\ref{thm:mixed-circle}, which was assembled at the end of
Section~\ref{sec:C1}.


\section{Nondegenerate axes I: frame equations and reduction of
transcendence degree}\label{sec:nondeg-reduction}

This section and Section~\ref{sec:nondeg-curves} treat nondegenerate
axes, that is, the case $a_0\neq0$ of
Definition~\ref{def:setting-cases}. Section~\ref{sec:D1} constructs a
frame of basic vector fields near $\gamma$, expresses the flatness of
Euclidean space through the brackets of this frame and restricts the
resulting identities to $\gamma$. The outcome is the system of axis
equations (Proposition~\ref{prop:D1-axis-equations}): ordinary
differential equations and polynomial constraints along $\gamma$ for
finitely many scalar functions on $\gamma$, the axis states, whose
coefficients are real constants, namely values on $\gamma$ of basic
functions. The axis states, among them the functions $r,m,j,y$, are
defined in Section~\ref{sec:D1}. On every open arc of
$\gamma$ on which the strain modulus $S=j^2+y^2$ does not vanish (on
$\gamma$, $S$ is one half of the squared norm of the trace-free
symmetric part of the map $V\mapsto\nabla_Ve$ on the normal plane), the
axis states are real-analytic and generate a differential field, the
state field of the arc (Definition~\ref{def:D1-state-field}). The main
result of this section is that the state field has transcendence degree
at most one over $\C$ (Theorem~\ref{thm:D8-trdeg}). The method is the
following. If the transcendence degree were larger,
Lemma~\ref{lem:A2-points} would produce complex points at which all the
axis equations and all their derivatives along $\gamma$ hold, some
states take fixed values and one state tends to infinity; comparing the
leading terms of the equations at such points gives a contradiction.
Sections~\ref{sec:D2}--\ref{sec:D4} apply this to $j$ and $y$ and show
that the axis states are algebraic over $\C(r,m)$
(Theorem~\ref{thm:D4-main}). Sections~\ref{sec:D2} and~\ref{sec:D3} show
that $j$ and $y$ can escape to infinity only along complex cancelling
poles, along which $y/j\to\pm\iu$, so that the leading terms of $j^2$
and $y^2$ cancel in $S$ (the precise definition is given in
Section~\ref{sec:D2}); Section~\ref{sec:D4} excludes them.
Sections~\ref{sec:D5}--\ref{sec:D-conclusion} show that $r$ and $m$ are
algebraically dependent. We use Propositions~\ref{prop:axis}
and~\ref{prop:coordinates}, Lemmas~\ref{lem:setting-identities},
\ref{lem:setting-current} and~\ref{lem:setting-basic}, the algebraic
tools of Section~\ref{sec:algebra} and Appendix~\ref{app:series}. The
axis equations and the bound on the transcendence degree are the input
of Section~\ref{sec:nondeg-curves}, where it is shown that $\gamma$ is a
circle. In Table~\ref{tab:roadmap2} this section covers node~I.2 and the
first three lines of node~I.2.1.

\parhead{Standing assumptions}
Throughout Sections~\ref{sec:nondeg-reduction} and~\ref{sec:nondeg-curves},
$(\Omega,B,p,u,\psi,\gamma)$ is a quasisymmetric equilibrium, normalised
as in Section~\ref{sec:setting-coordinates}, and the adapted coordinates
of Proposition~\ref{prop:coordinates} are chosen so that (i) and (ii) of
that proposition hold. We assume that the axis is nondegenerate,
$a_0\neq0$, where $a_0$ and $c_0$ are the second derivatives of $\psi$
on $\gamma$ introduced in Proposition~\ref{prop:coordinates}(i). The
rank-one case $c_0=0$ of Definition~\ref{def:setting-cases} is allowed.
Apart from $a_0\neq0$, no general-position assumption is made on the
transverse data of the equilibrium. Derivatives in directions
transverse to $\gamma$ are always computed on the open tube and only
then restricted to $\gamma$. The identities between
axis states obtained in this way hold on the real axis; they are used
in the state field of an arc (Definition~\ref{def:D1-state-field}), in
its embeddings into fields of Puiseux series, and at complex points
obtained from field embeddings into $\C$ (Section~\ref{sec:algebra}).
Neither the real solution nor the three-dimensional field is continued
to complex values.

\parhead{Notation}
In Sections~\ref{sec:nondeg-reduction} and~\ref{sec:nondeg-curves} the
unit field $b=B/\ell$ is written $e$ and is used as a derivation; on
$\gamma$ it is $\dd/\dd s$, where $s$ is arclength. A prime denotes
$\dd/\dd s$ along $\gamma$, unless another meaning is declared locally.
The vector fields $U=\nabla_ee$, $F=e\times U$ and $K=[e,F]/a$, the
structure functions $a,c,h,i,q,G$, the scalars $f=\kappa^2$, $r=a/f$,
$n=1/r$, $m,z,y,j,L,t,p_*,\tau,I,A$, $\Delta_*$, $X=Fj$, $Y=Fy$, the
strain modulus $S=j^2+y^2$, the axis states, the basic constants, the
bracket defects, the axis polynomials
$\mathcal P,\mathcal H,\mathcal C_F,\mathcal C_U,\mathcal C_2$ and the
state field $\mathbb L$ are defined in Section~\ref{sec:D1}. Several
letters have a different meaning elsewhere in the paper; for
$a,f,g,r,t,y,Y$ in Sections~\ref{sec:degenerate} and~\ref{sec:mixed} see
Section~\ref{sec:roadmap-structure}. The matrix $K$ and the point $c$ of
Definition~\ref{def:axisymmetry} do not occur in
Sections~\ref{sec:nondeg-reduction} and~\ref{sec:nondeg-curves}, so $K$
always denotes the frame field and $c$ the structure function; and $y$
always denotes the scalar of
\eqref{eq:D1-scalars}, never the adapted coordinate of
Proposition~\ref{prop:coordinates}. The product of $a$ and $c$ is always
written $ac$, and $A=e\log\abs a$, except in Section~\ref{sec:D4}, where
another meaning of $A$ is declared. The italic letter $i$ denotes either
the structure function of \eqref{eq:D1-brackets}, which vanishes on
$\gamma$, or an index or exponent; the imaginary unit is the upright
$\iu$. Complex cancelling poles are defined at the beginning of
Section~\ref{sec:D2}. Further letters are introduced at the beginning
of the subsection, lemma or proof in which they are used and are local
to it.

\subsection{The frame and the axis equations}\label{sec:D1}

We first work in an open tube around $\gamma$. There we use a frame
$(e,F,K)$ of basic vector fields of volume one and the orthonormal frame
$(e,N,Z)$, and we express the flatness of Euclidean space through their
brackets. Restricting to $\gamma$ then gives ordinary differential
equations along the axis together with a few algebraic constraints. A
single closed curve does not determine the transverse geometry, so the
derivatives of basic functions in directions transverse to $\gamma$
survive on $\gamma$ as constants. Recall from
Lemma~\ref{lem:setting-basic} that brackets of basic vector fields and
derivatives of basic functions along basic vector fields are basic, and
that a basic function is constant along $\gamma$, which is an orbit of
$u$.

We also use the functions $\ell=|B|$ of \eqref{eq:setting-notation} and
$\mu=C/\ell$ of Proposition~\ref{prop:coordinates}. Brackets and
derivatives are always computed in the open tube and only then
restricted to $\gamma$.

\parhead{The frame $(e,F,K)$}
By Lemma~\ref{lem:setting-basic}, the field $e$, the $1$-forms $e^\flat$
and $U^\flat=(\nabla_ee)^\flat=\Lie_ee^\flat$, the volume form and the
field $F$, which is determined by $\ip_F\vol=e^\flat\wedge U^\flat$, are
basic. Put
\begin{equation}\label{eq:D1-structure-def}
  a=U^\flat([e,F]),\qquad q=e\cdot\curl e,\qquad G=\divg e .
\end{equation}
These functions are basic: $a$ because $U^\flat$, $e$ and $F$ are basic,
$q$ by Lemma~\ref{lem:setting-basic}, and $G$ because
$\Lie_e\vol=G\vol$ with $e$ and $\vol$ basic. By
Proposition~\ref{prop:coordinates}, $a=a_0\neq0$ on $\gamma$; shrinking
the tube we may assume $a\neq0$ on it, and we put $K=[e,F]/a$.

\begin{lemma}[Structure equations]\label{lem:D1-structure}
On the tube, $e^\flat(K)=0$, $U^\flat(K)=1$ and $\vol(e,K,F)=1$; in
particular $(e,F,K)$ is a frame. There are basic functions $c,h,i$ such
that
\begin{equation}\label{eq:D1-brackets}
  [e,F]=aK,\qquad [e,K]=-e+cF-GK,\qquad [F,K]=q\,e+hF+iK .
\end{equation}
The Jacobi identity and force balance give
\begin{equation}\label{eq:D1-jacobi}
\begin{gathered}
  i=eq+Gq,\qquad Fc=eh+Gh+ic,\qquad Ka=a(1-h)-ei-FG,\\
  eq=-2\ell^{-2}Fp,\qquad FG=a-G\,eq,\qquad Ka=-ah-e^2q-q\,eG .
\end{gathered}
\end{equation}
Moreover $e\mu=G\mu$, $\mu\neq0$ near $\gamma$, and
\begin{equation}\label{eq:D1-u}
  u=\mu\Bigl(e-\frac{eG}{a}\,F+GK\Bigr),\qquad KG=-\frac{(eG)(eq)}{a}.
\end{equation}
All structure functions and their derivatives of any order along
$e,F,K$ are basic.
\end{lemma}

\begin{proof}
Since $e^\flat(e)=1$ and $e^\flat(F)=0$, we have
$e^\flat([e,F])=-\dd e^\flat(e,F)=-(\ip_e\dd e^\flat)(F)=-U^\flat(F)=0$,
because $\ip_e\dd e^\flat=\Lie_ee^\flat=U^\flat$ and $U\perp F$. Hence
$e^\flat(K)=0$, and $U^\flat(K)=1$ by the definition of $a$. Since
$(e\times U)\times e=U$, we get
$\vol(e,K,F)=K\cdot(F\times e)=K\cdot U=1$. Thus $(e,F,K)$ is a frame,
and $c,h,i$ are defined as the indicated components of $[e,K]$ and
$[F,K]$; they are basic because $e,F,K$ are.

If $e^\flat(V)$ and $e^\flat(W)$ are constant, then
$e^\flat([V,W])=-\dd e^\flat(V,W)$. This gives the $e$-components of
$[e,K]$ and $[F,K]$ from $\dd e^\flat(e,K)=U^\flat(K)=1$ and
$\dd e^\flat(F,K)=-q$. The latter holds because
$\dd e^\flat=\ip_{\curl e}\vol$, the component of $\curl e$ orthogonal
to $e$ lies in the span of $F$ and $K$, $\vol(e,F,K)=-1$ and
$e\cdot\curl e=q$. Applying $e$ to $\vol(e,K,F)=1$ and using
$\Lie_e\vol=G\vol$ and $[e,F]=aK$ gives
$0=G+\vol(e,[e,K],F)+a\,\vol(e,K,K)=G+\vol(e,[e,K],F)$, so the
$K$-component of $[e,K]$ is $-G$. This proves \eqref{eq:D1-brackets}.

By \eqref{eq:D1-brackets},
\[
\begin{gathered}
  [e,[F,K]]=(eq-i)\,e+(eh+ic)\,F+(ah+ei-Gi)\,K,\\
  [F,[K,e]]=Gq\,e+(Gh-Fc)\,F+(FG+Gi-a)\,K,\qquad
  [K,[e,F]]=(Ka)\,K .
\end{gathered}
\]
By the Jacobi identity the sum of these three brackets vanishes; its
$e$-, $F$- and $K$-components are the three identities of the first line
of \eqref{eq:D1-jacobi}.

For the second line we use force balance. By
Lemma~\ref{lem:setting-identities}(iv), $ep=0$, and
$0=\divg B=\divg(\ell e)=e\ell+\ell G$ gives $e\log\ell=-G$. The
component of
$\nabla_BB=\ell(e\ell)\,e+\ell^2U$ orthogonal to $e$ equals that of
$\nabla H=\nabla p+\ell\nabla\ell$
(Lemma~\ref{lem:setting-identities}(i)); hence
$\ell^2U=\nabla p+\ell\nabla\ell-\ell(e\ell)\,e$, and
\[
  U^\flat=\dd\log\ell+\ell^{-2}\dd p+G\,e^\flat,\qquad
  \dd U^\flat=-2\ell^{-2}\,\dd\log\ell\wedge\dd p+\dd G\wedge e^\flat
  +G\,\dd e^\flat .
\]
On the pairs $(e,F)$ and $(F,K)$ the left-hand side $\dd U^\flat$ takes
the values $-U^\flat([e,F])=-a$ and $-U^\flat([F,K])=-i$, because
$U^\flat(e)=U^\flat(F)=0$ and $U^\flat(K)=1$. Using $ep=0$,
$e\log\ell=-G$, $e^\flat(F)=e^\flat(K)=0$, $\dd e^\flat(e,F)=U^\flat(F)=0$
and $\dd e^\flat(F,K)=-q$, the right-hand side takes the values
$2\ell^{-2}G\,Fp-FG$ and $2\ell^{-2}Fp-Gq$. For the last value we used
$(F\log\ell)\,Kp-(K\log\ell)\,Fp=-Fp$, which follows from
$U^\flat(F)=F\log\ell+\ell^{-2}Fp=0$ and
$U^\flat(K)=K\log\ell+\ell^{-2}Kp=1$. The equation on $(F,K)$, together
with $i=eq+Gq$, gives $eq=-2\ell^{-2}Fp$. The equation on $(e,F)$ then
gives $FG=a+2\ell^{-2}G\,Fp=a-G\,eq$. Finally, substituting
$ei=e^2q+q\,eG+G\,eq$ and $FG=a-G\,eq$ into $Ka=a(1-h)-ei-FG$ gives
$Ka=-ah-e^2q-q\,eG$.

The function $\mu=e^\flat(u)=C/\ell$ equals $1$ on $\gamma$ by the
normalisation, hence is nonzero near $\gamma$, and
$e\mu=-\mu\,e\log\ell=G\mu$ because $eC=0$
(Lemma~\ref{lem:setting-identities}(vi)). From $\Lie_ue^\flat=0$ and
Cartan's formula, $\ip_u\dd e^\flat=-\dd\mu$; hence
$U^\flat(u)=\dd e^\flat(e,u)=e\mu=G\mu$. Since $U^\flat(e)=U^\flat(F)=0$
and $U^\flat(K)=1$, the $K$-component of $u$ is $G\mu$, and its
$e$-component is $e^\flat(u)=\mu$. Write $u=\mu e+\beta F+\mu GK$. By
\eqref{eq:D1-brackets}, the $K$-component of $[e,u]=0$ is
$\beta a+e(\mu G)-\mu G^2=0$, and $e(\mu G)=\mu G^2+\mu\,eG$; hence
$\beta=-\mu\,eG/a$, which is the formula for $u$ in \eqref{eq:D1-u}.
Since $G$ is basic,
$0=uG=\mu\bigl(eG-(eG/a)\,FG+G\,KG\bigr)=\mu G\,\bigl(KG+(eG)(eq)/a\bigr)$,
by $FG=a-G\,eq$. Hence the last identity of \eqref{eq:D1-u} holds where
$G\neq0$. At zeros of $G$ we have $FG=a\neq0$, so the zero set of $G$
has empty interior, and the identity extends by continuity.
\end{proof}

\begin{lemma}[Values on the axis]\label{lem:D1-axis-values}
\begin{enumerate}[label=\textup{(\alph*)}]
\item On $\gamma$ we have $e=u$, and $eT=0$ for every basic function $T$.
  In particular, on $\gamma$,
  \[
    G=0,\quad FG=a,\quad KG=0,\quad i=0,\quad Fc=0,\quad Ka=-ah,
  \]
  and $a=a_0$, $K=P_x$, $c=-c_0$, so that $-ac=a_0c_0\ge0$.
\item Near $\gamma$, the functions $p$ and $C$ are smooth one-sided
  functions of $\psi$: there are $\varepsilon>0$ and smooth functions
  $\hat p,\hat C$ on $[0,\varepsilon)$ with $p=\hat p(\pm(\psi-\psi_0))$
  and $C=\hat C(\pm(\psi-\psi_0))$, where $\psi_0=\psi|_\gamma$ and the
  sign is that of $a_0$.
\item Near $\gamma$, $q=-C'(\psi)-(C/\ell^2)\,p'(\psi)$, where
  $C'=\dd C/\dd\psi$ and $p'=\dd p/\dd\psi$ as in
  Lemma~\ref{lem:setting-current}. By (b) these equal
  $\sigma\hat C'(\sigma(\psi-\psi_0))$ and
  $\sigma\hat p'(\sigma(\psi-\psi_0))$, where $\sigma=\pm1$ is the sign
  of $a_0$, so the right-hand side extends smoothly to a neighbourhood
  of $\gamma$. On $\gamma$, $F\ell=0$ and $Fq=0$.
\end{enumerate}
\end{lemma}

\begin{proof}
(a) On $\gamma$, $u=e$ by the normalisation of
Section~\ref{sec:setting-coordinates}, and a basic function is constant
along the orbit $\gamma$ of $u$; hence $eT=uT=0$ on $\gamma$. In
particular $eG=e^2q=eq=0$ on $\gamma$. Since $e\log\ell=-G$ and $\ell$
is basic, $G=0$ on $\gamma$. Then \eqref{eq:D1-jacobi} and
\eqref{eq:D1-u} give, on $\gamma$, $FG=a-G\,eq=a$,
$KG=-(eG)(eq)/a=0$, $i=eq+Gq=0$, $Fc=eh+Gh+ic=0$ and
$Ka=-ah-e^2q-q\,eG=-ah$.

By Proposition~\ref{prop:coordinates}, on $\gamma$ we have
$[e,P_y]=a_0P_x$, $[e,P_x]=-e-c_0P_y$ and $U^\flat([e,F])=a_0$; thus
$a=a_0$ on $\gamma$. Since $P_y=\ell F$ by \eqref{eq:setting-frame2}, and
$\ell=1$, $e\ell=0$ on $\gamma$, we get
$[e,F]=\ell^{-1}[e,P_y]-\ell^{-2}(e\ell)\,P_y=a_0P_x$ on $\gamma$, hence
$K=[e,F]/a=P_x$ on $\gamma$. The field $K-P_x$ vanishes on $\gamma$ and
$e$ is tangent to $\gamma$, so
$[e,K-P_x]=\nabla_e(K-P_x)-\nabla_{K-P_x}e=0$ on $\gamma$. Therefore
$[e,K]=[e,P_x]=-e-c_0F$ on $\gamma$, where we used $P_y=F$ on $\gamma$.
Comparing with $[e,K]=-e+cF-GK$ and $G=0$ on $\gamma$ gives $c=-c_0$ on
$\gamma$. Finally $a_0c_0\ge0$ by Proposition~\ref{prop:coordinates}(i),
so $-ac=a_0c_0\ge0$ on $\gamma$.

(b) Fix $s_1$ and consider the curve $\{s=s_1,\ x=0\}$ in the adapted
coordinates; let $\eta$ be the restriction to this curve of the second
transverse adapted coordinate, so that $\eta=0$ on $\gamma$. Since
$\dd\psi=0$ on $\gamma$, the restriction of $\psi$ to the curve has a
critical point at $\eta=0$, with second derivative $a_0\neq0$
(Proposition~\ref{prop:coordinates}(i)). Hence
$\psi-\psi_0=\eta^2g(\eta)$ with $g$ smooth and $g(0)=a_0/2\neq0$, and
$v=\eta\sqrt{\abs{g(\eta)}}$ is a smooth parameter on the curve near
$\gamma$ with $\psi=\psi_0\pm v^2$, the sign being that of $a_0$. The
level sets of $\psi$ near $\gamma$ are connected
(Proposition~\ref{prop:axis}(a)), and $p$ and $C$ are constant on each
of them (\hyp{N2} and Lemma~\ref{lem:setting-identities}(vi)). So the
restrictions of $p$ and $C$ to the curve are smooth even functions of
$v$. A smooth even function $g_0$ of $v$ is a smooth function of $v^2$.
Indeed, for a smooth even function $g_k$ the function
$g_{k+1}(v)=g_k'(v)/(2v)=\tfrac12\int_0^1g_k''(\lambda v)\,\dd\lambda$ is
again smooth and even; hence the function $w\mapsto g_0(\sqrt w)$ on
$w\ge0$ has the $k$-th derivative $g_k(\sqrt w)$ for $w>0$, and all
these derivatives extend continuously to $w=0$. Every level set near
$\gamma$ meets the curve, which proves (b).

(c) Off $\gamma$, $\curl e=\ell^{-1}J+\nabla(\ell^{-1})\times B$, so
$q=e\cdot\curl e=\ell^{-2}B\cdot J$, and
Lemma~\ref{lem:setting-current} gives
$B\cdot J=-C'\ell^2-p'C$, that is, $q=-C'-(C/\ell^2)p'$. By (b) this
expression extends smoothly to a neighbourhood of $\gamma$. Since
$\nabla H=\nabla_BB=\ell^2U+\tfrac12e(\ell^2)\,e$ and $F\perp U,e$, we
have $FH=Fp+\ell F\ell=0$ everywhere. On $\gamma$, $\dd\psi=0$, $\dd p=0$
and $\dd C=0$ (Proposition~\ref{prop:axis}(b)); hence $F\ell=0$ there.
Differentiating the formula for $q$ along $F$ gives
$Fq=-C''(\psi)\,F\psi-F(C\ell^{-2})\,p'(\psi)-C\ell^{-2}p''(\psi)\,F\psi$,
and each term vanishes on $\gamma$ because $F\psi=FC=F\ell=0$ there.
\end{proof}

\begin{remark}[Scaling]\label{rem:D1-scaling}
Under the scaling of Remark~\ref{rem:setting-scaling} by
$\rho\in\R\setminus\{0\}$, the functions $a$ and $c$ and the field $K$
change into $a/\rho^3$, $\rho c$ and $K$. Under the sign change
$(B,u)\mapsto(-B,-u)$, the field $K$ and the functions $a$ and $c$ are
unchanged. In particular, if $a_0\neq0$, the scaling with
$\rho=(-a_0)^{1/3}$ gives $a=-1$ on $\gamma$.
\end{remark}

\begin{proof}
For the scaling $X'=\rho X$ we compare vector fields as derivations; a
vector field with components $V$ acts in the new variables as
$\rho^{-1}V\cdot\nabla$, and a derivation has, in the new variables,
$\rho$ times its old components. Since $B'=B$ at corresponding points,
the field $e'$ has the components of $e$ and equals $e/\rho$ as a
derivation. The curvature vector $U'=\nabla'_{e'}e'$ has the components
of $U/\rho$, so $F'=e'\times U'$ has the components of $F/\rho$ and
equals $F/\rho^2$ as a derivation. Hence $[e',F']=[e,F]/\rho^3$ as
derivations, and as a vector $[e',F']$ has the components of
$[e,F]/\rho^2$. Therefore $a'=U'\cdot[e',F']=a/\rho^3$ and
$K'=[e',F']/a'=[e,F]/a=K$ as derivations. Finally
\[
  [e',K']=\frac{[e,K]}\rho=-\frac e\rho+\frac c\rho\,F-\frac G\rho\,K
  =-e'+\rho c\,F'-\frac G\rho\,K',
\]
and comparison with $[e',K']=-e'+c'F'-G'K'$ gives $c'=\rho c$. Under the
sign change, $e\mapsto-e$, $U=\nabla_ee\mapsto U$ and
$F=e\times U\mapsto-F$. Hence $[e,F]$, $a=U^\flat([e,F])$ and
$K=[e,F]/a$ are unchanged, and $-[e,K]=e-cF+GK=-e'+cF'+GK'$ with
$e'=-e$, $F'=-F$, $K'=K$; comparison with $[e',K']=-e'+c'F'-G'K'$ gives
$c'=c$. If $a_0\neq0$, the real number $\rho=(-a_0)^{1/3}$ gives
$a_0'=a_0/\rho^3=-1$, and $a'=a_0'$ on $\gamma$ by
Lemma~\ref{lem:D1-axis-values}(a).
\end{proof}

\parhead{Geometric variables}
Let $f=|U|^2$, $\kappa=\sqrt f$, $N=U/\kappa$ and $Z=F/\kappa$, so that
$(e,N,Z)$ is a positively oriented orthonormal frame
(Proposition~\ref{prop:coordinates}); $\kappa$, $N$ and $Z$ are the
curvature, the principal normal and the binormal of the field lines.
Since $U\perp e$, the field $U$ lies in the span of $F$ and $K$; if
$U=\alpha F+\beta K$, then taking the inner product with $U$ and using
$U^\flat(F)=0$, $U^\flat(K)=1$ gives $\beta=f$. We define $r,n,m$ and
the scalars $z,y,j,L,t$ by
\begin{equation}\label{eq:D1-scalars}
\begin{gathered}
  r=\frac af,\qquad n=\frac1r,\qquad U=fK+nm\,F,\\
  z=-\langle\nabla_Ze,N\rangle,\qquad y=z-\frac q2,\qquad
  j=\langle\nabla_Ze,Z\rangle,\qquad
  L=\langle\nabla_FN,Z\rangle,\qquad t=F\log\kappa .
\end{gathered}
\end{equation}
Taking the inner product of $U=fK+nmF$ with $F$ and using $F\cdot F=f$
gives $K\cdot F=-nm$, that is, $m/a=-(K\cdot F)/f$. We also write
\[
  p_*=U\log\kappa,\qquad \tau=\langle\nabla_eN,Z\rangle,\qquad
  I=\frac{Fa}{a},\qquad A=\frac{ea}{a},\qquad
  \omega(V)=\langle\nabla_VN,Z\rangle ,
\]
so that $\omega$ is the connection $1$-form of the normal plane. The
scalar $p_*$ is unrelated to the pressure, and $\tau$ is the Frenet
torsion of the field lines, so that $\nabla_eN=-\kappa e+\tau Z$; since
$\gamma$ is a field line (Proposition~\ref{prop:axis}(a)), on $\gamma$
it is the torsion of $\gamma$. All these functions are smooth on the
tube.

\begin{lemma}[Connection and brackets]\label{lem:D1-connection}
In the basis $(N,Z)$ of $e^\perp$, the map $W\mapsto\nabla_We$ has the
matrix
\[
  \mathcal M=\begin{pmatrix}G-j&-z\\ q-z&j\end{pmatrix}.
\]
Moreover
\begin{equation}\label{eq:D1-connection}
\begin{gathered}
  \tau=z-r,\qquad e\log\kappa=j-m,\qquad [e,F]=rU-mF,\\
  [e,U]=-fe+(2j-m-G)U+(2y-r)F,\qquad
  [F,U]=fq\,e+(2t+i)U+(L-p_*)F,\\
  \omega(e)=\tau,\qquad \omega(U)=t+i,\qquad \omega(F)=L,
\end{gathered}
\end{equation}
and
\begin{equation}\label{eq:D1-derivatives}
\begin{array}{ll}
  er=r(A-2j+2m), & em=m(A-G)+m^2+2ry-r^2-ac,\\[2pt]
  Fr=r(I-2t), & Fm=m(I+i)+r(L-p_*)-ah,\\[2pt]
  Ur=-ah-e^2q-q\,eG+mI-2rp_* . &
\end{array}
\end{equation}
\end{lemma}

\begin{proof}
The trace of $\mathcal M$ is $\divg e=G$, and
$\dd e^\flat(N,Z)=\langle\nabla_Ne,Z\rangle-\langle\nabla_Ze,N\rangle=q$
gives the lower left entry; the other entries are the definitions of
$z$ and $j$. Thus $\nabla_Ue=(G-j)U+(q-z)F$ and $\nabla_Fe=-zU+jF$. For
every vector $V$,
\[
  \nabla_VU=(V\log\kappa)\,U+\omega(V)\,F-\langle U,\nabla_Ve\rangle e,
  \qquad
  \nabla_VF=(V\log\kappa)\,F-\omega(V)\,U-\langle F,\nabla_Ve\rangle e .
\]
The relations $\omega(e)=\tau$ and $\omega(F)=L$ are the definitions of
$\tau$ and $L$. Since the connection is torsion free,
$[V,W]=\nabla_VW-\nabla_WV$, and the last two displays give
\[
\begin{gathered}
  [e,F]=(e\log\kappa-j)\,F+(z-\tau)\,U,\qquad
  [e,U]=-fe+(e\log\kappa+j-G)\,U+(\tau+z-q)\,F,\\
  [F,U]=fq\,e+\bigl(t+\omega(U)\bigr)\,U+(L-p_*)\,F .
\end{gathered}
\]
On the other hand, $U=fK+nmF$, $rn=1$ and \eqref{eq:D1-brackets} give
$[e,F]=aK=rU-mF$. Comparing the two expressions for $[e,F]$ gives
$\tau=z-r$ and $e\log\kappa=j-m$; then $\tau+z-q=2y-r$, and the second
expression is the formula for $[e,U]$ in \eqref{eq:D1-connection}. The
formulas for $er$ and $Fr$ in \eqref{eq:D1-derivatives} are the
logarithmic derivatives of $r=a/f$, since $e\log f=2(j-m)$ and
$F\log f=2t$; in particular $Fn=-n(I-2t)$ and $en=-n(A-2j+2m)$.

Next, by \eqref{eq:D1-brackets}, $Ff=2tf$ and $K=(U-nmF)/f$,
\[
  [F,fK+nmF]=fq\,e+(2t+i)\,U+\bigl(fh+F(nm)-(2t+i)nm\bigr)F .
\]
Comparison with the third bracket above gives $\omega(U)=t+i$, which
proves the formula for $[F,U]$, and, by $F(nm)=n\,Fm+m\,Fn$,
\[
  L-p_*=fh+n\,Fm-nm(I+i) .
\]
In the same way
\[
  [e,fK+nmF]=-fe+(2j-m-G)\,U+\bigl(fc+e(nm)-(2j-m-G)nm\bigr)F ,
\]
and comparison of the $F$-components with $[e,U]$ gives, by
$e(nm)=n\,em+m\,en$,
\[
  2y-r=fc+n\,em+(G-A-m)nm .
\]
Multiplying the last two identities by $r$ and using $rn=1$ and $rf=a$
gives the formulas for $Fm$ and $em$ in \eqref{eq:D1-derivatives}.
Finally $U\log\abs a=f\,K\log\abs a+nm\,F\log\abs a=n(Ka+mI)$, hence
$Ur=r\,U\log\abs a-2r\,U\log\kappa=Ka+mI-2rp_*$, and $Ka$ is given by
\eqref{eq:D1-jacobi}.
\end{proof}

Let $\mathbb J=\left(\begin{smallmatrix}0&-1\\1&0\end{smallmatrix}\right)$.
Since $y=z-q/2$,
\[
  [\mathbb J,\mathcal M]=\begin{pmatrix}2y&G-2j\\ G-2j&-2y\end{pmatrix}.
\]
We put
\begin{equation}\label{eq:D1-S}
  \Delta_*=j^2+y^2-\frac{q^2}4,\qquad X=Fj,\qquad Y=Fy,\qquad
  S=j^2+y^2,
\end{equation}
and call $S$ the \emph{strain modulus}. On $\gamma$, where $G=0$
(Lemma~\ref{lem:D1-axis-values}(a)), the symmetric part of $\mathcal M$
is $\left(\begin{smallmatrix}-j&-y\\-y&j\end{smallmatrix}\right)$, since
$(q-2z)/2=-y$; it has trace zero. Thus, on $\gamma$, $S$ is one half of
the squared norm of the trace-free symmetric part of the endomorphism
$V\mapsto\nabla_Ve$ of the normal plane $e^\perp$. The restrictions to
$\gamma$ of the functions $r,n,m,j,y,L,t,X,Y$ are the \emph{axis states}.

\begin{lemma}[Flatness]\label{lem:D1-flatness}
On the tube,
\begin{equation}\label{eq:D1-flatness}
\begin{aligned}
  ej&=L-j^2+z^2-2ry, &
  ey&=-t-2(z-r)j-rG-\tfrac12eq,\\
  p_*&=eG+G^2-2Gj+f+2\Delta_*-L, &&\\
  Uj&=\tfrac12Fq-Y+(G-2j)L+2y(t+i), &&\\
  Uy&=X+fq-FG-2yL+(G-2j)(t+i)-\tfrac12Uq, &&
\end{aligned}
\end{equation}
\begin{equation}\label{eq:D1-eLt}
\begin{gathered}
  eL=Y+\tfrac12Fq-rI+3rt+ri-mL-fj,\\
  et=X+ah-m(I+i)+r(2p_*-L)-mt,
\end{gathered}
\end{equation}
and
\begin{equation}\label{eq:D1-Um}
  Um=-f(j-m)+(2j-m-G)p_*+(2y-r)t-ep_*+Uj .
\end{equation}
After substitution of \eqref{eq:D1-flatness} and \eqref{eq:D1-eLt},
the variables $X$ and $Y$ cancel from \eqref{eq:D1-Um}, so that $Um$
involves only $r,n,m,j,y,L,t$ and basic coefficients. On $\gamma$,
\[
  Um=-e\bigl(f+4\Delta_*\bigr)-2m\Delta_*-Fr .
\]
\end{lemma}

\begin{proof}
By the formula for $\nabla_VU$ in the proof of
Lemma~\ref{lem:D1-connection} and by \eqref{eq:D1-connection}, the
matrix of $W\mapsto(\nabla_WU)^\perp$ in the basis $(N,Z)$ is
$\left(\begin{smallmatrix}p_*&t\\ t+i&L\end{smallmatrix}\right)$; for
instance $(\nabla_NU)^\perp=(N\log\kappa)\,U+\omega(N)\,F
=p_*N+(t+i)Z$. Take the normal components of the flatness identity
$\nabla_e\nabla_We-\nabla_W\nabla_ee-\nabla_{[e,W]}e=0$ for $W=N,Z$, and
write them as the two columns of a $2\times2$ matrix. The first term
contributes $e\mathcal M+\tau\mathbb J\mathcal M$, because
$(\nabla_eN)^\perp=\tau Z$ and $(\nabla_eZ)^\perp=-\tau N$. The second
term contributes
$-\left(\begin{smallmatrix}p_*&t\\ t+i&L\end{smallmatrix}\right)$. For
the third term we use $[e,N]=-\kappa e+\tau Z-\nabla_Ne$ and
$[e,Z]=-\tau N-\nabla_Ze$; with its sign, it contributes
$-\tau\mathcal M\mathbb J+\mathcal M^2+\operatorname{diag}(f,0)$. Hence
\[
  \begin{pmatrix}p_*&t\\ t+i&L\end{pmatrix}
  =e\mathcal M+\tau[\mathbb J,\mathcal M]+\mathcal M^2
   +\operatorname{diag}(f,0).
\]
The lower right entry, the upper right entry and the trace give, in
turn,
\[
\begin{gathered}
  L=ej+j^2-z(q-z)-2(z-r)y,\qquad t=-ez-2(z-r)j-rG,\\
  p_*+L=eG+(G-j)^2+j^2-2z(q-z)+f .
\end{gathered}
\]
Since $y=z-\frac q2$, we have $j^2-z(q-z)-2(z-r)y=j^2-z^2+2ry$,
$2j^2-2z(q-z)=2\Delta_*$ and $ez=ey+\frac12eq$. Hence these are the
first three identities of \eqref{eq:D1-flatness}.

Similarly, take the normal components of
$\nabla_F\nabla_Ue-\nabla_U\nabla_Fe-\nabla_{[F,U]}e=0$ and divide by
$\kappa$. In the basis $(N,Z)$, $\nabla_Ue$ and $\nabla_Fe$ are $\kappa$
times the first and the second column of $\mathcal M$; below a subscript
$\cdot1$ or $\cdot2$ denotes a column. Since $F\log\kappa=t$,
$U\log\kappa=p_*$, $\omega(F)=L$ and $\omega(U)=t+i$, the first two
terms contribute
\[
  \bigl(t\mathcal M+F\mathcal M+L\,\mathbb J\mathcal M\bigr)_{\cdot1}
  -\bigl(p_*\mathcal M+U\mathcal M+(t+i)\,\mathbb J\mathcal M\bigr)_{\cdot2}.
\]
By the formula for $[F,U]$ in \eqref{eq:D1-connection}, the third term,
with its sign, contributes
\[
  -(fq,0)^\T-(2t+i)\,\mathcal M_{\cdot1}-(L-p_*)\,\mathcal M_{\cdot2}.
\]
Since $(\mathcal M\mathbb J)_{\cdot1}=\mathcal M_{\cdot2}$ and
$(\mathcal M\mathbb J)_{\cdot2}=-\mathcal M_{\cdot1}$, the sum of the
contributions is
\[
  F\mathcal M_{\cdot1}-U\mathcal M_{\cdot2}
  +L\,[\mathbb J,\mathcal M]_{\cdot1}-(t+i)\,[\mathbb J,\mathcal M]_{\cdot2}
  -(fq,0)^\T=0 .
\]
Here $F\mathcal M_{\cdot1}=(FG-X,\ \tfrac12Fq-Y)^\T$ and
$U\mathcal M_{\cdot2}=(-Uy-\tfrac12Uq,\ Uj)^\T$, because $z=y+q/2$. The
first row of the last identity is the formula for $Uy$, and the second
row is the formula for $Uj$.

Since the Riemann tensor of Euclidean space vanishes, the curvature of
the normal connection is
\[
  \dd\omega(V,W)=\langle\nabla_WN,\nabla_VZ\rangle
   -\langle\nabla_VN,\nabla_WZ\rangle=-\vol(e,\nabla_Ve,\nabla_We).
\]
For the pairs $(e,F)$ and $(e,U)$, using \eqref{eq:D1-connection} on
the left and $\nabla_ee=U$, $\nabla_Fe=-zU+jF$, $\nabla_Ue=(G-j)U+(q-z)F$
and $\vol(e,U,F)=f$ on the right, this gives
\[
\begin{gathered}
  eL-F(z-r)-r(t+i)+mL=-fj,\\
  et+ei-U(z-r)+f(z-r)-(2j-m-G)(t+i)-(2y-r)L=-f(q-z).
\end{gathered}
\]
In the first identity we substitute $F(z-r)=Y+\frac12Fq-Fr$ and
$Fr=r(I-2t)$ from \eqref{eq:D1-derivatives}; this gives the formula for
$eL$ in \eqref{eq:D1-eLt}. In the second we substitute
$U(z-r)=Uy+\frac12Uq-Ur$, with $Uy$ from \eqref{eq:D1-flatness} and $Ur$
from \eqref{eq:D1-derivatives}. After collecting terms, what remains
besides the formula for $et$ in \eqref{eq:D1-eLt} is
$-ei-FG+e^2q+q\,eG+fr$. This vanishes: $fr=a$, and the two expressions
for $Ka$ in \eqref{eq:D1-jacobi} give $a=ei+FG-e^2q-q\,eG$.

Finally, \eqref{eq:D1-Um} is the bracket $[e,U]$ of
\eqref{eq:D1-connection} applied to $\log\kappa$: the left-hand side is
$e(U\log\kappa)-U(e\log\kappa)=ep_*-Uj+Um$, and the right-hand side is
$-f(j-m)+(2j-m-G)p_*+(2y-r)t$. Substituting \eqref{eq:D1-flatness} and
\eqref{eq:D1-eLt}, the variable $Y$ cancels between $Uj$ and $ep_*$
(through $-eL$), and the variable $X$ does not occur. On $\gamma$, where
$G=eG=e^2G=i=Fq=eq=0$ by Lemma~\ref{lem:D1-axis-values}(a),(c), we have
\[
\begin{gathered}
  p_*=f+2\Delta_*-L,\qquad ep_*=2f(j-m)+2e\Delta_*-eL,\\
  Uj=-Y-2jL+2yt,\qquad eL=Y-rI+3rt-mL-fj,
\end{gathered}
\]
where $ef=2f(j-m)$. Substituting these into \eqref{eq:D1-Um}, the
variable $Y$ cancels and
\[
  Um=-2f(j-m)-2e\Delta_*+(4j-2m)\Delta_*-4jL+(4y+2r)t-rI .
\]
By \eqref{eq:D1-flatness} and $z=y+q/2$,
$e\Delta_*=2j\,ej+2y\,ey=2jL-2j\Delta_*-2yt$ on $\gamma$. Together with
$ef=2f(j-m)$ and $Fr=r(I-2t)$, this turns the last display into
$Um=-e(f+4\Delta_*)-2m\Delta_*-Fr$.
\end{proof}

\parhead{The equations on the axis}
Restricted to $\gamma$, where $G=A=i=eq=eG=0$ and $Fq=0$ by
Lemma~\ref{lem:D1-axis-values}(a),(c), the identities
\eqref{eq:D1-derivatives} give $r'=-2r(j-m)$ and
$m'=m^2+2ry-r^2-ac$, and \eqref{eq:D1-flatness}, \eqref{eq:D1-eLt}
give, with $z=y+q/2$ and $f=a/r=an$,
\begin{equation}\label{eq:D1-on-axis}
\begin{aligned}
  L&=j'+j^2-z^2+2ry, & t&=-y'-2(z-r)j,\\
  p_*&=an+2\Delta_*-L, &&\\
  X&=t'-ah+mI-r(2p_*-L)+mt, & Y&=L'+rI-3rt+mL+anj .
\end{aligned}
\end{equation}
The first two formulas are the expressions for $ej$ and $ey$ solved for
$L$ and $t$, the third is the expression for $p_*$, and the last two are
the expressions for $et$ and $eL$ solved for $X$ and $Y$.

\parhead{Transverse derivatives of basic functions on the axis}
The value on $\gamma$ of a basic function is a real number, which does
not depend on the point of $\gamma$ (Lemma~\ref{lem:setting-basic}). We
call these numbers \emph{basic constants}. Derivatives of basic
functions along $e$, $F$ and $K$ are again basic, so their values on
$\gamma$ are basic constants as well; those along $e$ vanish on $\gamma$
by Lemma~\ref{lem:D1-axis-values}(a). The axis equations below contain
derivatives along $F$ and $K$ of basic functions, evaluated on
$\gamma$. The following lemma expresses all those that occur through a
fixed list of basic constants.

\begin{lemma}[Derivative table]\label{lem:D1-table}
On $\gamma$, for every basic function $T$,
\begin{equation}\label{eq:D1-table-rules}
  F(eT)=-a\,KT,\qquad K(eT)=-c\,FT .
\end{equation}
Moreover, on $\gamma$,
\[
  KI=-Fh-hI,\qquad F(Kc)=-c\,Fh,\qquad K(Fq)=F(Kq),
\]
and on the tube
\[
  K\log|a|=-h-\frac{e^2q+q\,eG}{a},\qquad
  U\log|a|=n(Ka+mI),
\]
\[
  UA=e\bigl\{n(Ka+mI)\bigr\}+fA-(2j-m-G)\,n(Ka+mI)-(2y-r)I .
\]
Consequently all derivatives along $e,F,K,U$ that occur in the axis
equations of Proposition~\ref{prop:D1-axis-equations} are polynomials
in the axis states, $n$ and the basic constants
\begin{equation}\label{eq:D1-constants}
  a,\ c,\ h,\ I,\ q,\ Kq,\ Kc;\qquad
  F^2q,\ FI,\ Fh,\ Kh,\ K^2c,\ K^2q,\ FKq;
\end{equation}
for instance $F(e^2G)=a^2c$ and $K(e^3G)=-a^2c^2$ on $\gamma$. The basic
constants \eqref{eq:D1-constants} are kept as independent parameters;
no relation among them is assumed.
\end{lemma}

\begin{proof}
On $\gamma$, $e(FT)=e(KT)=eT=0$ and $G=0$, so the brackets
\eqref{eq:D1-brackets} give $F(eT)=e(FT)-[e,F]T=-a\,KT$ and
$K(eT)=e(KT)-[e,K]T=-c\,FT$, which is \eqref{eq:D1-table-rules}. The
formula for $K\log|a|$ is the last identity of \eqref{eq:D1-jacobi}
divided by $a$. Apply $F$ to it and restrict to $\gamma$: since
$F(e^2q)=-a\,K(eq)=ac\,Fq=0$, $F(eG)=-a\,KG=0$ and $e^2q=eG=0$ there,
$F(K\log|a|)=-Fh$ on $\gamma$. On $\gamma$,
$[F,K]\log|a|=q\,A+hI+i\,K\log|a|=hI$, and therefore
$KI=K(F\log|a|)=F(K\log|a|)-[F,K]\log|a|=-Fh-hI$. On $\gamma$ we have
$Ki=K(eq)+(KG)q+G\,Kq=-c\,Fq=0$. Since $ec=Fc=i=0$ on $\gamma$, we get
$[F,K]c=q\,ec+h\,Fc+i\,Kc=0$ there; and since $G=KG=i=Ki=0$ on
$\gamma$, applying $K$ to $Fc=eh+Gh+ic$ gives $K(Fc)=K(eh)=-c\,Fh$.
Hence $F(Kc)=K(Fc)+[F,K]c=-c\,Fh$. Next,
$K(Fq)-F(Kq)=-[F,K]q=-(q\,eq+h\,Fq+i\,Kq)=0$ on $\gamma$, by
Lemma~\ref{lem:D1-axis-values}. The formula for $U\log|a|$ follows from
$U=fK+nmF$ and $f/a=n$, and the formula for $UA=U(e\log|a|)$ from
$U(e\log\abs a)=e(U\log\abs a)-[e,U]\log\abs a$ and the bracket $[e,U]$
in \eqref{eq:D1-connection}. Using the rules \eqref{eq:D1-table-rules}
repeatedly, every derivative along $F$ and $K$ of an $e$-derivative of a
basic function is reduced on $\gamma$ to the basic constants
\eqref{eq:D1-constants}; for instance $F(e^2G)=-aK(eG)=ac\,FG=a^2c$ and
$K(e^3G)=-c\,F(e^2G)=-a^2c^2$. Only the ratio $Ka/a$ enters, so $a>0$
is not needed.
\end{proof}

\parhead{The axis equations}
For a smooth function $T$ on the tube we define the \emph{bracket
defects}
\begin{equation}\label{eq:D1-defects}
\begin{aligned}
  \mathcal B_{eU}T&=e(UT)-U(eT)+f\,eT-(2j-m-G)\,UT-(2y-r)\,FT,\\
  \mathcal B_{FU}T&=F(UT)-U(FT)-fq\,eT-(2t+i)\,UT-(L-p_*)\,FT,\\
  \mathcal B_{eF}T&=e(FT)-F(eT)-r\,UT+m\,FT .
\end{aligned}
\end{equation}
Each defect is the difference of the two sides of one of the bracket
identities \eqref{eq:D1-connection} applied to $T$, so
$\mathcal B_{eU}T=\mathcal B_{FU}T=\mathcal B_{eF}T=0$ identically. When
the derivatives occurring in a defect are evaluated by
\eqref{eq:D1-derivatives}--\eqref{eq:D1-Um} and
Lemma~\ref{lem:D1-table}, the defect becomes an explicit polynomial in
the states and the basic constants, and its vanishing is a nontrivial
relation. All derivatives are taken on the tube before restriction to
$\gamma$. The derivation $e$ commutes with restriction to $\gamma$
because it is tangent to $\gamma$; the transverse fields $F,K,U$ do
not, and they are never treated as derivations of the field generated
by the axis states (see Remark~\ref{rem:A2-restriction}).

We put
\[
  \mathcal P=\tfrac18\,\mathcal B_{eU}m,\qquad
  \mathcal H=\tfrac18\,\mathcal B_{FU}m .
\]
To expand $\mathcal H$ we need $FL$ and $Ft$, which we obtain from
$\mathcal B_{eF}j=\mathcal B_{eF}y=0$, and $UL$ and $Ut$, which we obtain
from $\mathcal B_{eU}j=\mathcal B_{eU}y=0$. These four relations involve,
besides the quantities already introduced, only $eX$ and $eY$. On
$\gamma$ the polynomials $\mathcal P$, $\mathcal H$ and $e\mathcal P$
then involve the axis states $r,n,m,j,y,L,t,X,Y$, the derivatives $eX$,
$eY$ and the basic constants \eqref{eq:D1-constants}.

\begin{proposition}[Axis equations]\label{prop:D1-axis-equations}
On $\gamma$,
\begin{equation}\label{eq:D1-axis-linear}
  \mathcal P=yX-jY+\mathcal P^\circ,\qquad
  \mathcal H=-j\,eX-y\,eY+\mathcal H^\circ,\qquad
  e\mathcal P=y\,eX-j\,eY+(e\mathcal P)^\circ ,
\end{equation}
where $\mathcal P^\circ$ does not involve $X,Y$, and $\mathcal H^\circ$
and $(e\mathcal P)^\circ$ do not involve $eX,eY$ and are affine in
$X,Y$. Moreover:
\begin{enumerate}[label=\textup{(\alph*)}]
\item $\mathcal P=\mathcal H=0$ on $\gamma$, together with all their
  derivatives along $e$, and $rn=1$.
\item On every open arc of $\gamma$ on which $S=j^2+y^2\neq0$,
  \begin{equation}\label{eq:D1-solve}
    eX=\frac{N_X}{S},\quad eY=\frac{N_Y}{S},\qquad
    N_X=j\mathcal H^\circ-y(e\mathcal P)^\circ,\quad
    N_Y=y\mathcal H^\circ+j(e\mathcal P)^\circ .
  \end{equation}
  Together with \eqref{eq:D1-derivatives}--\eqref{eq:D1-eLt} restricted
  to $\gamma$, this is an autonomous system of ordinary differential
  equations for $(r,n,m,j,y,L,t,X,Y)$, whose right-hand side is rational
  with constant coefficients and denominators powers of $S$. The axis
  states are real-analytic on such an arc, although $B$ is only smooth.
\item Let $\mathcal C_F$ and $\mathcal C_U$ be the restrictions to
  $\gamma$ of $F\mathcal P$ and $U\mathcal P$, computed on the tube and
  expressed through the axis states, $eX,eY,e^2X,e^2Y$ and the basic
  constants, without substituting the values of $eX,eY$ given by
  \eqref{eq:D1-solve}; nothing is divided by $S$. Then
  $\mathcal C_F=\mathcal C_U=0$ on $\gamma$, and $\mathcal C_F$,
  $\mathcal C_U$ are of degree at most one jointly in
  $eX,eY,e^2X,e^2Y$. On every open arc of $\gamma$ on which $S\neq0$,
  substitute \eqref{eq:D1-solve} and
  \[
    S^2e^2X=S\,eN_X-N_X\,eS,\qquad S^2e^2Y=S\,eN_Y-N_Y\,eS
  \]
  into $\mathcal C_F$ and $\mathcal C_U$, and multiply by $S^2$. The
  result for $\mathcal C_F$ is $S^2(2t+I)\mathcal P$; the result for
  $\mathcal C_U$ is $S\,\mathcal C_2$ for a polynomial $\mathcal C_2$ in
  the axis states and the basic constants \eqref{eq:D1-constants}. In
  particular $\mathcal C_2=0$ on the arc, together with all its
  derivatives along $e$.
\end{enumerate}
\end{proposition}

\begin{proof}
The form \eqref{eq:D1-axis-linear} is obtained by expanding the defects
with Lemmas~\ref{lem:D1-connection}--\ref{lem:D1-table}; we derive the
coefficients displayed there. By \eqref{eq:D1-derivatives},
\eqref{eq:D1-flatness} and \eqref{eq:D1-eLt}, among the $e$-derivatives
of the axis states only $eL=Y+\cdots$ and $et=X+\cdots$ contain $X$ and
$Y$; here and below the dots stand for terms free of $X,Y$. Applying $e$
to the formulas for $ej$ and $ey$ on $\gamma$ gives $e^2j=eL+\cdots$ and
$e^2y=-et+\cdots$. On $\gamma$,
$Um=-e(f+4\Delta_*)-2m\Delta_*-Fr$ (Lemma~\ref{lem:D1-flatness}), and
$e^2\Delta_*=2j\,e^2j+2y\,e^2y+\cdots$, $e(Fr)=-2r\,et+\cdots$. Hence
\[
  e(Um)=-8j\,e^2j-8y\,e^2y-e(Fr)+\cdots=8yX-8jY+2rX+\cdots .
\]
Moreover $U(em)=2r\,Uy+\cdots=2rX+\cdots$, because $Um$, $Ur$, $UA$ and
the derivatives of basic functions are free of $X,Y$ and $A=G=0$ on
$\gamma$. The remaining terms $f\,em$, $(2j-m-G)\,Um$ and $(2y-r)\,Fm$
of $8\mathcal P$ are free of $X,Y$. This gives
$\mathcal P=yX-jY+\mathcal P^\circ$.

For $\mathcal H$ the dots stand for terms free of $eX,eY$. By the proof
of Lemma~\ref{lem:D1-flatness}, $e\Delta_*=2jL-2j\Delta_*-2yt$ on
$\gamma$, so $Um=-2f(j-m)-8jL+8j\Delta_*-2m\Delta_*+8yt+2rt-rI$ there;
and $Fm=mI+r(2L-f-2\Delta_*)-ah$ on $\gamma$. Hence, on $\gamma$,
$\partial_L(Um)=-8j$, $\partial_t(Um)=8y+2r$, $\partial_L(Fm)=2r$ and
$\partial_t(Fm)=0$. The relations
$\mathcal B_{eF}j=\mathcal B_{eF}y=\mathcal B_{eU}j=0$ give
$FL=eX+\cdots$, $Ft=-eY+\cdots$ and $UL=-eY+\cdots$; for instance
$\mathcal B_{eF}j=eX-F(ej)-r\,Uj+m\,X$ and $F(ej)=FL+\cdots$. In
$8\mathcal H=F(Um)-U(Fm)-fq\,em-(2t+i)\,Um-(L-p_*)\,Fm$ the derivatives
$eX,eY$ enter only through $FL$, $Ft$ in $F(Um)$ and through $UL$ in
$U(Fm)$. Hence
\[
  8\mathcal H=-8j\,eX-(8y+2r)\,eY+2r\,eY+\cdots ,
\]
that is, $\mathcal H=-j\,eX-y\,eY+\mathcal H^\circ$. Finally,
differentiating $\mathcal P=yX-jY+\mathcal P^\circ$ along $\gamma$ gives
$e\mathcal P=y\,eX-j\,eY+(e\mathcal P)^\circ$ with
$(e\mathcal P)^\circ=X\,ey-Y\,ej+e\mathcal P^\circ$; it is affine in
$X,Y$ because $\mathcal P^\circ$ involves $L$ and $t$ but not $X,Y$, and
$eL$, $et$ are affine in $X,Y$. The coefficients in
\eqref{eq:D1-axis-linear} are verified by
certificate~\cert{sec07_nondegenerate/sec07_01_axis_equations_rederived},
and, together with the fact that $\mathcal H^\circ$ is affine in $X,Y$,
by certificate~\cert{sec07_nondegenerate/sec07_02_leading_terms_at_infinity}.

(a) The defects vanish identically on the tube, hence on $\gamma$; the
$e$-derivatives of their restrictions vanish because $e$ is tangent to
$\gamma$.

(b) By (a), $\mathcal H=0$ and $e\mathcal P=0$ on $\gamma$, that is,
$j\,eX+y\,eY=\mathcal H^\circ$ and $y\,eX-j\,eY=-(e\mathcal P)^\circ$.
The determinant of this linear system in $(eX,eY)$ is $-j^2-y^2=-S$,
and Cramer's rule gives \eqref{eq:D1-solve}. The derivatives $er$, $em$,
$ej$, $ey$, $eL$, $et$ are given on $\gamma$ by
\eqref{eq:D1-derivatives}--\eqref{eq:D1-eLt}, where
$G=A=i=Fq=eq=e^2q=eG=0$ by Lemma~\ref{lem:D1-axis-values}; and
$en=-n^2\,er$. The coefficients are values on $\gamma$ of basic
functions, hence constants. The only denominators are powers of $S$;
$r=a/f$ is finite and nonzero on $\gamma$ because $a\neq0$ and
$\kappa>0$ (Proposition~\ref{prop:axis}(c)), so $n=1/r$ is a state like
the others. The axis states are smooth on $\gamma$, and
Lemma~\ref{lem:A2-analytic} gives their analyticity on every arc on
which $S\neq0$.

(c) The derivatives $FX,FY$ are obtained from
$\mathcal B_{eF}t=\mathcal B_{eF}L=0$, which express $F(et)$ and $F(eL)$
and hence, by \eqref{eq:D1-eLt}, $FX$ and $FY$; and $UX,UY$ are
obtained from $\mathcal B_{FU}j=\mathcal B_{FU}y=0$. On $\gamma$ these
four derivatives are affine in $eX,eY,e^2X,e^2Y$, and $\mathcal C_F$,
$\mathcal C_U$ are obtained by applying $F$ and $U$ to the expression
of $\mathcal P$ on the tube. Since $\mathcal P$ vanishes identically on
the tube, so do $F\mathcal P$ and $U\mathcal P$; hence
$\mathcal C_F=\mathcal C_U=0$ on $\gamma$. The degree statement and the
two identities obtained after the substitution are polynomial
identities in the axis states and the basic constants, after reduction
by $rn=1$; they are verified by
certificate~\cert{sec07_nondegenerate/sec07_01_axis_equations_rederived}.
Since $\mathcal C_U=0$, we get $S\,\mathcal C_2=0$ on the arc, and
$\mathcal C_2=0$ there because $S\neq0$; as $\mathcal C_2$ vanishes
identically on the arc, so do its derivatives along $e$. No inference
is drawn at points where $S=0$.
\end{proof}

The three relations $\mathcal P=0$, $\mathcal H=0$ and
$\mathcal C_2=0$, together with their $e$-derivatives, are the
\emph{axis equations}; where $S\neq0$, the relation $\mathcal H=0$
together with $e\mathcal P=0$ is equivalent to \eqref{eq:D1-solve}.
Sections~\ref{sec:D2}--\ref{sec:D-conclusion} use the axis equations
only on open arcs of $\gamma$ on which $S\neq0$, where by
Proposition~\ref{prop:D1-axis-equations}(b) the axis states are
analytic; they argue with germs of analytic functions, algebraic
functions and formal series on such arcs and never use analyticity of
$B$ in the transverse directions.

\begin{definition}\label{def:D1-state-field}
Let $\mathcal I\subset\gamma$ be an open arc on which $S\neq0$. The
\emph{state field} of $\mathcal I$ is the field $\mathbb L$ generated
over $\C$ by the germs, at a point of $\mathcal I$, of the axis states
$r,n,m,j,y,L,t,X,Y$; these germs are complex-analytic by
Proposition~\ref{prop:D1-axis-equations}(b).
\end{definition}

By Proposition~\ref{prop:D1-axis-equations}(b), the derivative $e$ of
each axis state is a rational function of the axis states with constant
coefficients, whose denominator is a power of $S\neq0$; so $\mathbb L$
is closed under $e=\dd/\dd s$ and is a differential field
(Lemma~\ref{lem:A2-analytic}). It does not depend on the point: a
polynomial relation among the germs at one point holds on all of the
connected arc $\mathcal I$, because the axis states are real-analytic
there, so the germs at any two points generate isomorphic differential
fields. By \eqref{eq:D1-on-axis}, $\mathbb L$ is also the differential
field generated over $\C$ by $r$, $m$, $j$ and $y$: we have $n=1/r$, the
first two formulas of \eqref{eq:D1-on-axis} express $L$ and $t$, and the
last two express $X$ and $Y$.

\begin{remark}[Comparison with the near-axis count]\label{rem:D1-near-axis}
The constraint $\mathcal P=0$ is a second-order condition. On
$\gamma$, $\mathcal P$ involves, besides the axis states, only the
basic constants $a,c,h,I,q,Kq,Kc$ of \eqref{eq:D1-constants}; counting,
as in the near-axis expansion, only derivatives transverse to $\gamma$,
these involve at most two derivatives of the field at $\gamma$. The
states $X,Y$ are expressed on $\gamma$, through \eqref{eq:D1-eLt}, by
the other axis states, their first $e$-derivatives and these basic constants.
Thus $\mathcal P=0$ is a single differential relation along $\gamma$
between the curvature, the torsion and the transverse quantities of the
frame, and it already restricts the shape of the axis. This is in
agreement with the count of Garren and Boozer~\cite{GB91b} and of
Landreman and Sengupta~\cite{LS19}: at second order in the distance
from the axis, the equations of exact quasisymmetry contain exactly one
condition more than can be satisfied for an arbitrary axis, namely that
the second-order coefficient $B_{20}$ of the field strength be
constant. Since the axis shape supplies two free functions, the count
suggests that this condition can be met by a suitable choice of the
axis, leaving a family of admissible axes that depends on one free
function; Landreman and Sengupta note that this has not been proved
rigorously, although their numerical solutions suggest that the
toroidal variation of $B_{20}$ can be made arbitrarily
small~\cite{LS19}. The basic constants $F^2q,FI,Fh,Kh,K^2c,K^2q,FKq$
involve three transverse derivatives; $F^2q,FI,Fh,Kh$ enter
$\mathcal H$, $N_X$, $N_Y$ and $\mathcal C_2$, while $K^2c,K^2q,FKq$
enter only $\mathcal C_2$. It is the relations $\mathcal H=0$ and
$\mathcal C_2=0$ that close the system along the axis and make it
overdetermined; this corresponds to the overdetermination at third
order found in~\cite{GB91b}.
\end{remark}

\parhead{Certificates}
Certificate~\cert{sec07_nondegenerate/sec07_01_frame_equations}
verifies the identities of Lemmas~\ref{lem:D1-structure},
\ref{lem:D1-connection} and~\ref{lem:D1-flatness} on the tube, treating
the basic functions and their derivatives as independent symbols, so
that every identity it verifies holds for the given equilibrium. It
verifies the three projections of the Jacobi identity, the values of
$\dd U^\flat$ on $(e,F)$ and $(F,K)$ and the identities
\eqref{eq:D1-jacobi}, the projection of $[e,u]=0$ that gives
\eqref{eq:D1-u}, the comparison of the two frames that gives
\eqref{eq:D1-connection} and \eqref{eq:D1-derivatives}, and the
cancellation of $X,Y$ in \eqref{eq:D1-Um} together with the value of
$Um$ on $\gamma$. For \eqref{eq:D1-flatness} and \eqref{eq:D1-eLt} it
verifies the following fact: the components of the curvature of the
Euclidean connection, written in the frame $(e,N,Z)$ by means of
\eqref{eq:D1-connection}, along the pairs $(e,F)$, $(e,U)$ and $(F,U)$
contain seven entries that are linear in $(ej,ey,p_*,Uj,Uy,eL,et)$, the
square of the determinant of the coefficient matrix is $1$, and
\eqref{eq:D1-flatness}--\eqref{eq:D1-eLt} is the solution of the system
obtained by setting these entries equal to zero.

Certificate~\cert{sec07_nondegenerate/sec07_01_axis_equations_rederived}
computes the polynomials $\mathcal P$, $\mathcal H$, $e\mathcal P$,
$N_X$, $N_Y$, $\mathcal C_F$, $\mathcal C_U$ and $\mathcal C_2$ from
\eqref{eq:D1-brackets}--\eqref{eq:D1-Um} and Lemma~\ref{lem:D1-table},
and verifies the coefficients in \eqref{eq:D1-axis-linear}, the
formulas for $N_X,N_Y$ in \eqref{eq:D1-solve}, and the degree statement
and the two identities of Proposition~\ref{prop:D1-axis-equations}(c).
Certificate~\cert{sec07_nondegenerate/sec07_02_leading_terms_at_infinity}
also verifies \eqref{eq:D1-axis-linear}, including the facts that
$\mathcal P^\circ$ is free of $X,Y$ and that $\mathcal H^\circ$ and
$(e\mathcal P)^\circ$ are affine in $X,Y$, and the identity for
$\mathcal C_F$ in Proposition~\ref{prop:D1-axis-equations}(c).

\subsection{Angular variables and leading terms at infinity}\label{sec:D2}

This subsection takes the first step in bounding the transcendence
degree of the state field. On an arc of $\gamma$ on which $S\neq0$ we
show that all axis states are algebraic over $\C(r,m,j,y)$. We also show
that, along complex solutions of the axis equations with $r,m,n$
bounded, the quantities $j$ and $y$ can escape to infinity only in such
a way that $j\sim\pm\iu y$, that is, $y/j\to\pm\iu$; then the leading
terms of $j^2$ and $y^2$ cancel in $S=j^2+y^2$. The corresponding
expansions are the following. A \emph{complex cancelling pole} is an
embedding of the state field $\mathbb L$ of an arc
(Definition~\ref{def:D1-state-field}) into a field of Puiseux series in
$1/y$, with coefficients in an algebraic closure of $\C(r,m)$, in which
$j/y$ tends to $\iu$ or to $-\iu$. Together with the two charts at
infinity of Section~\ref{sec:D3}, the results of this subsection bound
the transcendence degree by three. Complex cancelling poles are
excluded in Section~\ref{sec:D4}. The polynomial identities, weight
bounds, determinants and minors used in this subsection are verified by
certificate~\cert{sec07_nondegenerate/sec07_02_leading_terms_at_infinity};
they are listed at the end of the subsection.

\parhead{Local notation}
We keep the notation of Section~\ref{sec:D1}: the axis states
$r,n,m,j,y,L,t,X,Y$ with $rn=1$; the basic constants, such as
$a,c,h,I,q$; $z=y+q/2$, $f=a/r$ and $S=j^2+y^2$; and the polynomials
$\mathcal P,\mathcal H,\mathcal C_2,\mathcal P^\circ,\mathcal
H^\circ,(e\mathcal P)^\circ,N_X,N_Y$ of
Proposition~\ref{prop:D1-axis-equations}. We also write $e$ for the
rational vector field on $\C^9$, with coordinates $(r,n,m,j,y,L,t,X,Y)$,
defined by the axis equations of that proposition; it is regular where
$S\neq0$. New in this subsection are the angular variables $\rho,d,k$
and the polynomial $W$ of \eqref{eq:D2-angular}, the numerators
$\mathcal N_\rho,\mathcal N_d,\mathcal N_k$ of \eqref{eq:D2-derivatives}
and the polynomials $P_*,Q_*$ of \eqref{eq:D2-PQ}. The letters $R_0$,
$\varepsilon$, $D$, $V$, $c_D$, $c_V$, $\mathcal V$, $\lambda$, $c_1$,
$c_2$, $h_\nu$, $\partial$, $\omega$, $\zeta$ and the hatted quantities
are introduced in the proofs and are local to them. The structure
function $i$ of Section~\ref{sec:D1} does not occur here.

\begin{definition}\label{def:D2-axis-point}
Fix the basic constants at their values for the given equilibrium. A
\emph{complex axis point} is a point of $\C^9$ with $rn=1$ and
$S\neq0$ at which all the rational functions $e^k\mathcal P$ and
$e^k\mathcal C_2$, $k\ge0$, vanish.
\end{definition}

By Proposition~\ref{prop:D1-axis-equations}, at every point of an open
arc of $\gamma$ on which $S\neq0$ the values of the axis states form a
complex axis point.

\begin{proposition}\label{prop:D2-main}
Let $\mathcal I\subset\gamma$ be an open arc on which $S\neq0$, and let
$\mathbb L$ be its state field (Definition~\ref{def:D1-state-field}).
\begin{enumerate}[label=\textup{(\roman*)}]
\item Every element of $\mathbb L$ is algebraic over $\C(r,m,j,y)$.
\item Let $(P_\nu)$ be a sequence of complex axis points along which
  $r$, $n$ and $m$ are bounded and $\max(|j|,|y|)\to\infty$. Then, along
  a subsequence, $j\neq0$ and $y/j$ tends to $\iu$ or to $-\iu$; that
  is, $j\sim\pm\iu y$.
\item The element $j$ is algebraic over $\C(r,m,y)$. Hence $\mathbb L$
  is algebraic over $\C(r,m,y)$ and $\trdeg_\C\mathbb L\le3$.
\end{enumerate}
\end{proposition}

Statement~(ii) concerns complex points only and uses no transverse
regularity of the magnetic field. Its proof uses
Proposition~\ref{prop:D3-charts}, which does not depend on the present
subsection. Theorem~\ref{thm:D4-main} excludes complex cancelling poles
and lowers the bound in~(iii) to two.

\parhead{Choice of complex points}
We regard the axis states as germs of analytic functions at a point of
$\mathcal I$ (Proposition~\ref{prop:D1-axis-equations}). Let
$\mathbb K_0\subset\C$ be the algebraic closure of the field generated
over $\Q$ by all the basic constants and $\iu$; it is countable.
Suppose that $T\in\mathbb L$ is transcendental over the field generated
over $\mathbb K_0$ by finitely many elements $Z_1,\dots,Z_d$ of
$\mathbb L$. We apply Lemma~\ref{lem:A2-points} in the following form.
First fix an embedding of $\mathbb K_0(Z_1,\dots,Z_d)$ into $\C$ which
is the identity on $\mathbb K_0$. Thus the basic constants keep their
values, and the non-constant germs among the $Z_i$ are sent to complex
numbers which are the same for every point of the sequence to be
constructed. Next put $T$ into a transcendence basis relative to this
subfield and send the basis to complex numbers that are algebraically
independent over the image, with $|T|$ arbitrarily large; each choice
only has to avoid a countable set. The remaining finite algebraic
extension is embedded by choosing, one at a time, complex roots of
minimal polynomials. In this way we obtain a sequence of complex points
at which every identity of a prescribed countable family holds and
every prescribed nonzero element is nonzero. We always include in the
family the identities $rn=1$, $e^k\mathcal P=0$ and $e^k\mathcal C_2=0$
for all $k\ge0$, and among the nonzero elements $S$; the points obtained
are therefore complex axis points. Finally, if $T$
is transcendental over $\C(Z_1,\dots,Z_d)$, then it is transcendental
over the smaller field $\mathbb K_0(Z_1,\dots,Z_d)$, so the procedure
applies.

\parhead{Angular variables}
We put
\begin{equation}\label{eq:D2-angular}
  \rho=\frac{j\,ej+y\,ey}{S},\qquad
  d=\frac{j\,ey-y\,ej}{S},\qquad
  k=\frac{jX+yY}{S},\qquad
  W=yX-jY .
\end{equation}
For real states, $\rho=e\log|j+\iu y|$, $d=e\arg(j+\iu y)$ and
$k=F\log|j+\iu y|$. By Proposition~\ref{prop:D1-axis-equations},
$\mathcal P=yX-jY+\mathcal P^\circ$ with $\mathcal P^\circ$ free of
$X,Y$; since $\mathcal P=0$, the function $W=-\mathcal P^\circ$ is a
polynomial in $r,n,m,j,y,L,t$ and the basic constants. In the following
display, the first line follows directly from the definitions of $\rho$
and $d$, the second from the axis equations $L=ej+j^2-z^2+2ry$ and
$t=-ey-2(z-r)j$ of \eqref{eq:D1-on-axis}, and the third from the
definitions of $k$ and $W$:
\begin{equation}\label{eq:D2-states}
\begin{gathered}
  ej=j\rho-yd,\qquad ey=y\rho+jd,\\
  L=j\rho-yd+j^2-z^2+2ry,\qquad t=-y\rho-jd-2(z-r)j,\\
  X=jk+\frac{yW}{S},\qquad Y=yk-\frac{jW}{S},
\end{gathered}
\end{equation}
where in the last line $W$ is expressed through $r,n,m,j,y,\rho,d$ by
the second line. Hence $\mathbb L=\C(r,m,j,y,\rho,d,k)$, and
\eqref{eq:D2-states} identifies the complex axis points with points of
the space of the variables $(r,n,m,j,y,\rho,d,k)$, $rn=1$, $S\neq0$.

Applying $e$ to $\rho,d,k$ and using the axis equations for
$e^2j,e^2y,eX,eY$, we obtain
\begin{equation}\label{eq:D2-derivatives}
  e\rho=\frac{\mathcal N_\rho}{S},\qquad
  ed=\frac{\mathcal N_d}{S},\qquad
  ek=\frac{\mathcal N_k}{S^2},
\end{equation}
with polynomials $\mathcal N_\rho,\mathcal N_d,\mathcal N_k$ in
$r,n,m,j,y,\rho,d,k$ and the basic constants. They are computed from
\[
  e\rho=\frac{j\,e^2j+y\,e^2y}{S}+d^2-\rho^2,\qquad
  ed=\frac{j\,e^2y-y\,e^2j}{S}-2\rho d,\qquad
  ek=\frac{(ej)X+(ey)Y+\mathcal H^\circ}{S}-2\rho k,
\]
which follow from the definitions of $\rho,d,k$, from $eS=2S\rho$ and
from $(ej)^2+(ey)^2=S(\rho^2+d^2)$; the last formula uses
$j\,eX+y\,eY=\mathcal H^\circ$, that is, $\mathcal H=0$.
All substitutions take place in polynomial rings over $\Q$; the only
negative powers that occur are those of $r$ (written as powers of $n$)
and of $S$.

Substituting \eqref{eq:D2-states} into $-\mathcal C_2/2$ gives a
polynomial $P_*$ in $r,n,m,j,y,\rho,d,k$ and the basic constants (the
denominators $S$ introduced by $X$ and $Y$ cancel); its
coefficient of $k^2$ is $S^2$. Let $[k^2]G$ denote the coefficient of
$k^2$ in a polynomial $G$, and put
\begin{equation}\label{eq:D2-PQ}
  R_*=S^2\bigl(eP_*+4\rho P_*\bigr),\qquad
  Q_*=\frac1S\Bigl(R_*-\frac{[k^2]R_*}{S^2}\,P_*\Bigr).
\end{equation}
The division is exact, so $Q_*$ is a polynomial. Since $P_*$ and $Q_*$
come from $\mathcal C_2$ and $e\mathcal C_2$, they vanish, together with
all their $e$-derivatives, at every complex axis point.

\parhead{Weights}
Give $\rho,d,k$ the weights $1,1,2$ and all other variables and the
basic constants the weight $0$; for a polynomial $G$ let $G_{[w]}$ be its part
of weight $w$. Then $e\rho$ and $ed$ have weight at most two, $ek$ at
most three, $P_*$ and $Q_*$ at most four, and
\begin{equation}\label{eq:D2-top}
  (e\rho)_{[2]}=-2\rho^2,\qquad (ed)_{[2]}=-2\rho d-k,\qquad
  (ek)_{[3]}=-2\rho k,\qquad
  (P_*)_{[4]}=S^2\bigl((k+2\rho d)^2+4\rho^4\bigr),
\end{equation}
\[
  (Q_*)_{[4]}\big|_{\rho=k=0}=jS^3d^4 .
\]
We shall also use the \emph{total weight}, in which $j,y,\rho,d,k$ have
weights $1,1,1,1,2$ and $r,n,m$ and the basic constants weight $0$. The
total weights of $\mathcal N_\rho,\mathcal N_d,\mathcal N_k,P_*,Q_*$ are
at most $4,4,7,8,11$. Only the two highest weight layers of each
expression enter below.

\begin{lemma}\label{lem:D2-bounded}
\begin{enumerate}[label=\textup{(\alph*)}]
\item Let $(P_\nu)$ be a sequence of complex axis points at which
  $r,m,j,y$ take fixed values, with $S\neq0$. Assume that either $j\neq0$
  or $d=0$ at every $P_\nu$. Then $\rho$, $d$ and $k$ are bounded along
  $(P_\nu)$.
\item Let $(P_\nu)$ be a sequence of complex axis points along which
  $r,n,m$ are bounded, and let $h_\nu\in\C$ with $|h_\nu|\to\infty$ be
  such that $j/h_\nu$ and $S/h_\nu^2$ converge to nonzero limits. Then
  $\rho/h_\nu$, $d/h_\nu$ and $k/h_\nu^2$ are bounded.
\end{enumerate}
\end{lemma}

\begin{proof}
(a) \emph{Step 1: the principal part has $\rho\neq0$.} Suppose that
$\rho,d,k$ are unbounded. Passing to a subsequence, we may assume that
$R_0=\max(|\rho|,|d|,|k|^{1/2})\to\infty$ and that
$(\rho/R_0,d/R_0,k/R_0^2)$ converges to a limit
$(\bar\rho,\bar d,\bar k)$ with $\max(|\bar\rho|,|\bar d|,|\bar
k|^{1/2})=1$. Since $r,m,j,y$ and the basic constants are fixed,
$R_0^{-4}P_*$ and $R_0^{-4}Q_*$ converge to $(P_*)_{[4]}$ and
$(Q_*)_{[4]}$ evaluated at $(\bar\rho,\bar d,\bar k)$, and these values
vanish. If $\bar\rho=0$, then $(P_*)_{[4]}=0$ gives $\bar k=0$, and then
$(Q_*)_{[4]}=0$ gives $jS^3\bar d^4=0$. If $j\neq0$ this forces $\bar
d=0$; if $d=0$ along the sequence, then $\bar d=0$ directly. In both
cases $(\bar\rho,\bar d,\bar k)=0$, a contradiction. Hence
$\bar\rho\neq0$, so $|\rho|\to\infty$ while $d/\rho$ and $k/\rho^2$ stay
bounded.

\emph{Step 2: the second scaling.} We use the coordinates
\[
  \varepsilon=1/\rho,\qquad D=d/\rho,\qquad V=k/\rho^2 ,
\]
in which $\varepsilon\to0$ along the sequence. By the weight bounds,
all components of the vector field $e/\rho$ in the coordinates
$(r,n,m,j,y,\varepsilon,D,V)$ are regular at $\varepsilon=0$; the
components on $r,n,m$ vanish at $\varepsilon=0$; and, by
\eqref{eq:D2-top}, $(e/\rho)\varepsilon=2\varepsilon+O(\varepsilon^2)$.
The functions $\varepsilon^4P_*$ and $\varepsilon^4Q_*$ are regular at
$\varepsilon=0$, and they vanish at every $P_\nu$ together with all their
$(e/\rho)$-derivatives. By Remark~\ref{rem:A2-limits}, all these
derivatives vanish at the limit point as well, and both functions vanish
identically along the local analytic integral curve of $e/\rho$ through
the limit point (Lemma~\ref{lem:A2-analytic}). This uses only local solutions of the
regular rescaled vector field; it does not require the original
solution to extend to the limit point. Along this curve $\varepsilon=0$,
the variables $r,n,m$ are constant, and
\[
  \varepsilon^4P_*=S^2\bigl((V+2D)^2+4\bigr),\qquad
  \varepsilon^4Q_*=(Q_*)_{[4]}(1,D,V).
\]

\emph{Step 3: the case $D\neq\iu$.} The first equation gives
$V=-2D\pm2\iu$. We treat the sign $+$; the other sign is obtained by
replacing $\iu$ with $-\iu$. By \eqref{eq:D2-states} and
\eqref{eq:D2-top}, on $\{\varepsilon=0\}$ the vector field $e/\rho$ acts
on $j,y,D$ by
\[
  (e/\rho)j=j-yD,\qquad (e/\rho)y=y+jD,\qquad (e/\rho)D=2(D-\iu).
\]
Suppose that $\lambda=D-\iu\neq0$ at the limit point. Along the
integral curve $(e/\rho)\lambda=2\lambda$, so $\lambda$ covers an open
set, and integration gives
\[
  j+\iu y=c_1\exp(\iu\lambda/2),\qquad
  j-\iu y=c_2\,\lambda\exp(-\iu\lambda/2),\qquad c_1c_2\neq0,
\]
the last because $S\neq0$. On the other hand, at
$(\rho,d,k)=(1,D,-2D+2\iu)$,
\begin{multline*}
  \frac{(Q_*)_{[4]}}{S^3}
  =r\bigl[-8D-16D^3+\iu(12+20D^2)\bigr]+24m(1+\iu D)^2
   +\frac{f}{2S}(j-\iu y)(1+\iu D)^2\\
   +j\bigl(49+18D^2+D^4+32\iu D\bigr)
   +y\bigl(56D+8D^3-\iu(64+16D^2)\bigr),
\end{multline*}
with $r,m,f$ constant along the curve. Substituting $D=\lambda+\iu$ and
the expressions for $j\pm\iu y$, and clearing denominators, we obtain a
function $G_0(\lambda)+G_+(\lambda)e^{\iu\lambda/2}+G_-(\lambda)
e^{-\iu\lambda/2}$ with polynomials $G_0,G_\pm$. The coefficient $G_+$
has the nonzero term $\tfrac12c_1\lambda^4$ of degree four, coming from
$jD^4$. This function cannot vanish identically. Indeed, applying
$\partial_\lambda$ sufficiently often and then
$(\partial_\lambda+\iu/2)$ sufficiently often removes the terms
$G_0$ and $G_-e^{-\iu\lambda/2}$. Each operator $\partial_\lambda-\alpha$
used here maps $G_+e^{\iu\lambda/2}$ to $\widetilde G_+
e^{\iu\lambda/2}$, where $\widetilde G_+=G_+'+(\iu/2-\alpha)G_+$ is a
nonzero polynomial of the same degree, because $\alpha\neq\iu/2$. We
would obtain a nonzero function vanishing on an open set, which is
absurd. Hence $D=\iu$, and then $V=0$, at the limit point.

\emph{Step 4: the case $D=\iu$.} At $\varepsilon=0$, $D=\iu$, $V=0$
the Jacobian determinant of $(\varepsilon^4P_*,\varepsilon^4Q_*)$ with
respect to $(D,V)$ equals $256(j-\iu y)S^5\neq0$. By the analytic
implicit function theorem (Lemma~\ref{lem:A2-implicit}), near the
limit point the common zero set of the two functions is a graph
\[
  D=\iu+\varepsilon\,\frac{c_D}{S}+O(\varepsilon^2),\qquad
  V=\varepsilon\,\frac{c_V}{S}+O(\varepsilon^2)
\]
over the coordinates $(r,n,m,j,y,\varepsilon)$. Implicit
differentiation gives
\begin{align*}
  128\,c_D&=S(204r-164\iu m-24\iu j-80y-24q)+11f(\iu j+y),\\
  64\,c_V&=S(148r+68\iu m-168\iu j+16y-40q)+5f(\iu j+y).
\end{align*}
For large $\nu$ the points $P_\nu$ lie on this graph. Since
$(e/\rho)(\varepsilon^4P_*)$ and $(e/\rho)(\varepsilon^4Q_*)$ also vanish
there, $e/\rho$ is tangent to the graph at these points. On
$\{\varepsilon=0,\ D=\iu\}$ the $(j,y)$-components of $e/\rho$ form the
vector field
\[
  \mathcal V=(j-\iu y)\partial_j+(y+\iu j)\partial_y,\qquad
  \mathcal VS=2S .
\]
We compare the $D$-components of $e/\rho$ and of the tangent vector of
the graph to first order in $\varepsilon$ and multiply by $S$. Using
$(e/\rho)\varepsilon=2\varepsilon+O(\varepsilon^2)$ and
$(ed)_{[2]}-D(e\rho)_{[2]}=-V$, this gives the necessary condition
\[
  -c_V+(\mathcal N_d)_{[1]}(1,\iu,0)-\iu\,(\mathcal N_\rho)_{[1]}(1,\iu,0)
  -\mathcal Vc_D=0 ,
\]
where $(\mathcal N_d)_{[1]}(1,\iu,0)$ is the part of weight one of
$\mathcal N_d$ evaluated at $(\rho,d,k)=(1,\iu,0)$, and similarly for
$\mathcal N_\rho$. Substitution shows that the left-hand side equals
$-\tfrac3{16}(\iu j+y)S$. Since $\iu j+y=\iu(j-\iu y)\neq0$ and
$S\neq0$, this is a contradiction, which proves~(a).

(b) We repeat the argument of~(a) for the scaled variables
\[
  (j/h_\nu,\ y/h_\nu,\ \rho/h_\nu,\ d/h_\nu,\ k/h_\nu^2)
\]
and the derivation $e/h_\nu$; here $h_\nu$ is a constant, so its
derivative is zero, and $h_\nu$ may be complex. The variables $r,n,m$
need only be bounded. By the bounds $4,4,7,8,11$ on the total weights,
$\mathcal N_\rho,\mathcal N_d,\mathcal N_k,P_*,Q_*$, divided by the
corresponding powers of $h_\nu$, are polynomial in $1/h_\nu$ and in the
scaled variables; together with the nonzero limit of $S/h_\nu^2$ this
makes the scaled vector field regular. In the second scaling of Step~2
the components of the derivation on $r,n,m$ vanish at $\varepsilon=0$.
Setting $1/h_\nu=0$ replaces every expression by its part of top total
weight. At this level the limiting flow, the Jacobian determinant, the
coefficients $c_D,c_V$ and the first-order residual of Steps~3--4 are
obtained by putting $r,m,q,f$ equal to zero; in particular the
determinant $256(j-\iu y)S^5$ and the residual $-\tfrac3{16}(\iu j+y)S$
are unchanged. For small $1/h_\nu$ the implicit graph is also analytic in
this parameter, and at $\varepsilon=0$ it is $D=\iu$, $V=0$ for every
value of the parameter. Therefore the first-order coefficients of the
graph and of the tangency condition differ from their values at
$1/h_\nu=0$ only by terms $O(\varepsilon/h_\nu)$, which do not affect
the limit after division by $\varepsilon$. The contradiction persists.
Step~1 uses the nonzero limits of the scaled $j$ and $S$ in place of the
fixed values in~(a).
\end{proof}

\begin{lemma}\label{lem:D2-first-layer}
Let $(P_\nu)$ be a sequence of complex axis points along which $r,n,m$
are bounded, $|j|\to\infty$, and $y/j$ converges in $\C$ to a limit
different from $0$, $\iu$ and $-\iu$. Put $h_\nu=j(P_\nu)$. Then, along a
subsequence, the scaled quantities
\[
  \Bigl(\frac{j}{h_\nu},\frac{y}{h_\nu},\frac{\rho}{h_\nu},
  \frac{d}{h_\nu},\frac{k}{h_\nu^2},\frac{L}{h_\nu^2},\frac{t}{h_\nu^2},
  \frac{X}{h_\nu^3},\frac{Y}{h_\nu^3},r,n,m\Bigr)
\]
converge. Their limit, still denoted by the same letters, satisfies
$j\neq0$, $S\neq0$, and one of the following:
\begin{align}
  &\rho=k=0,\qquad d=\omega-2y,\qquad \omega^2=2S; \label{eq:D2-branch-A}\\
  &145j^2+117y^2=0,\qquad \rho=\tfrac23j,\qquad d=0,\qquad k=-2y\rho .
  \label{eq:D2-branch-B}
\end{align}
\end{lemma}

The configuration \eqref{eq:D2-branch-A} is the point
\eqref{eq:D3-finite-points} of Section~\ref{sec:D3}, written in the
angular variables, with $\varpi=-\omega$.

\begin{proof}
\emph{Step 1: limits.} The scaled $j$ equals $1$, and the scaled $S$
tends to $1+\lim(y/j)^2\neq0$. By Lemma~\ref{lem:D2-bounded}(b) the
scaled $\rho,d,k$ are bounded. Since $W=-\mathcal P^\circ$ is a polynomial of weight
at most four for the weights $(1,1,2,2,3,3)$ on $(j,y,L,t,X,Y)$,
\eqref{eq:D2-states} shows that the scaled $L,t,X,Y$ are bounded as
well. We pass to a convergent subsequence.

\emph{Step 2: the limit derivation.} As $1/h_\nu\to0$ the derivation
$e/h_\nu$, acting on the scaled variables, tends to the derivation
$\partial$ given by
\[
\begin{gathered}
  \partial j=j\rho-yd,\qquad \partial y=y\rho+jd,\qquad
  \partial\rho=2\rho(j-\rho),\\
  \partial d=-2jd-2y\rho-2\rho d-k,\qquad
  \partial k=-2\rho(2jy+jd+y\rho+k),
\end{gathered}
\]
with $r,n,m$ constant. As in Lemma~\ref{lem:D2-bounded}, the
principal-part equations, that is, the parts of top total weight of
$P_*$, $Q_*$ and their derivatives, vanish identically along the local
analytic integral curve of $\partial$ through the limit point. We may
add to them the equations $\mathcal P=Q_0=\dots=Q_5=0$ of
Proposition~\ref{prop:D3-charts}. Indeed, $\mathcal P$ has weight at
most four for the weights $(1,1,2,2,3,3)$ on $(j,y,L,t,X,Y)$; by the
formulas for $L$ and $t$ in \eqref{eq:D2-states}, by $W=-\mathcal P^\circ$ and since
the scaled $S$ has a nonzero limit, the scaled $X$ and $Y$ are regular
functions of the scaled angular variables. Hence each equation of
Proposition~\ref{prop:D3-charts}, multiplied by the corresponding
negative power of $h_\nu$, is regular, and all its $e$-derivatives
vanish along the original sequence. So Remark~\ref{rem:A2-limits}
applies to these equations too, and their top-weight parts vanish along
the integral curve.

\emph{Step 3: nonconstant ratio.} Suppose that $y/j$ is not constant
along the integral curve. The image of a small disc under a nonconstant
analytic function is uncountable, while $\overline\Q$ is countable.
Hence points of the curve at which $y/j$ is transcendental over $\Q$
accumulate at the initial point. At such a point we normalise by $j$,
as in the first chart of Section~\ref{sec:D3}, with ratio
$\varsigma=y/j$. The top parts of $\mathcal P,Q_0,\dots,Q_5$ vanish
there, at a finite point. By the general-ratio part of
Lemma~\ref{lem:D3-rank}, the point is one of the two points
\eqref{eq:D3-finite-points}. Substituting \eqref{eq:D2-states} at top
weight shows that this means \eqref{eq:D2-branch-A} with
$\omega=-\varpi$. The conditions $\rho=k=0$ and $(d+2y)^2=2S$ are
closed, so \eqref{eq:D2-branch-A} holds at the initial point by
continuity.

\emph{Step 4: constant ratio.} Suppose that $y/j$ is constant along the
curve. Since $\partial(y/j)=Sd/j^2$, we get $d=0$, and then $\partial
d=0$ gives $k=-2y\rho$. Substituting $d=0$, $k=-2y\rho$ into the part of
top total weight of $P_*$, dividing by $S^2$ and changing the sign, we
obtain
\[
  0=8j^4-22j^3\rho-8j^2y^2+14jy^2\rho+j\rho^3-16y^2\rho^2-4\rho^4 .
\]
After division by $j^4$ this is a nonzero polynomial equation for
$\rho/j$ with constant coefficients, so $\rho/j$ is constant as well.
Since $\partial(\rho/j)=\rho(2j-3\rho)/j$, either $\rho=0$ or
$\rho=2j/3$. If $\rho=0$, the quartic gives $8j^2(j^2-y^2)=0$, so
$y^2=j^2$; together with $\rho=d=k=0$ this is \eqref{eq:D2-branch-A}
with $\omega=2y$. If $\rho=2j/3$, the quartic equals
$-\tfrac4{81}j^2(145j^2+117y^2)$, which gives \eqref{eq:D2-branch-B}.
\end{proof}

\begin{lemma}\label{lem:D2-branches-impossible}
Neither \eqref{eq:D2-branch-A} nor \eqref{eq:D2-branch-B} occurs at a
limit point as in Lemma~\ref{lem:D2-first-layer}.
\end{lemma}

\begin{proof}
\emph{Case \eqref{eq:D2-branch-A}. Step 1: normalisation.} Along the
original sequence choose square roots $\omega$ of $2S$ consistently with
\eqref{eq:D2-branch-A}, so that $\omega/h_\nu$ tends to the value of
$\omega$ in \eqref{eq:D2-branch-A}. We normalise by powers of $\omega$:
from now on $j$ and $y$ denote $j/\omega$ and $y/\omega$, so that
$j^2+y^2=\tfrac12$, and we use the derivation $e/\omega$, denoted by a
prime. Put
\[
  \hat\rho=\rho/\omega,\quad \hat d=d/\omega-1+2y,\quad
  \hat k=k/\omega^2,\quad \hat r=r/\omega,\quad \hat m=m/\omega,\quad
  \hat q=q/\omega .
\]
By \eqref{eq:D2-branch-A} and $|\omega|\to\infty$, these six small
quantities tend to zero. At the limit $j\neq0$: by the choice of
$h_\nu$ in Lemma~\ref{lem:D2-first-layer}, the scaled $j$ and $S$ have
nonzero limits, hence so does $j/\omega$.

\emph{Step 2: the linearised system.} The derivatives of $j,y$ and of
$\hat r,\hat m,\hat q$ follow directly from $e\log\omega=\rho$,
\eqref{eq:D2-states}, and the identities $er=r(2m-2j)$,
$em=m^2+2ry-r^2-ac$ and $eq=0$ on $\gamma$:
\[
\begin{gathered}
  j'=-y\,(d/\omega),\qquad y'=j\,(d/\omega),\qquad
  \hat r'=\hat r\,(2\hat m-2j-\hat\rho),\\
  \hat m'=\hat m^2+2y\hat r-\hat r^2-ac\,\omega^{-2}-\hat m\hat\rho,
  \qquad \hat q'=-\hat q\hat\rho .
\end{gathered}
\]
Since $d/\omega=1-2y+\hat d$, the zeroth-order derivatives of $j,y$ are
$-y(1-2y)$ and $j(1-2y)$. The state $n$ and every basic constant other
than $q$ occur only in terms that carry a factor $\omega^{-2}$ or a
higher power of $\omega^{-1}$, so they do not enter the first-order
parts. The first-order parts of the derivatives of the small quantities
are therefore
\begin{align*}
  \hat\rho'&=2j\hat\rho+\tfrac12(y+1)\hat r+\tfrac12j\hat m, &
  \hat k'&=-\hat\rho',\\
  \hat d'&=(4y-3)\hat\rho-\hat k-5j\hat r+(y-1)\hat m, &
  \hat r'&=-2j\hat r,\quad \hat m'=2y\hat r,\quad \hat q'=0 ;
\end{align*}
the first three are the first-order parts of \eqref{eq:D2-derivatives}
in the normalised variables, and the last three are read off from the
previous display. The coefficients depend on the zeroth-order coordinates $j,y$, which
must be differentiated as well: if one row is a linear form $G$ in the
small quantities, the next row is obtained by applying the normalised
derivation to $G$ once and reducing with $j^2=\tfrac12-y^2$. All terms
of order at least two remain of order at least two. Indeed, the
normalised derivation preserves the ideal generated by the small
quantities, the derivative of $1/\omega$ is $-\hat\rho/\omega$ because
$e\log\omega=\rho$, and the normalised derivatives of the bounded
unscaled variables $r,n,m$ are bounded. (The constant scale $h_\nu$ of
Lemma~\ref{lem:D2-first-layer} has been replaced here by the
state-dependent scale $\omega$; this is where $e\log\omega=\rho$ is
used.)

The rows used in Step~3 are $P_*/(\omega^8S_{\mathrm{norm}}^2)$, with
$S_{\mathrm{norm}}=\tfrac12$, and its first four normalised derivatives.
Their parts of order zero vanish identically on the circle
$j^2+y^2=\tfrac12$, and not only at the limit point, which matters
because $(j,y)$ varies along the sequence. At
$\hat\rho=\hat d=\hat k=\hat r=\hat m=\hat q=0$ and $\omega^{-1}=0$ the
configuration is \eqref{eq:D2-branch-A}, which is the point
\eqref{eq:D3-finite-points} written in the angular variables (remark
after Lemma~\ref{lem:D2-first-layer}), for every $(j,y)$ on the circle.
The top part of $Q_0=\mathcal C_2$ vanishes at
\eqref{eq:D3-finite-points} for every $(j,y)$
(Section~\ref{sec:D3}), and $P_*$ is obtained by substituting
\eqref{eq:D2-states} into $-\mathcal C_2/2$. Hence the part of order
zero of $P_*/(\omega^8S_{\mathrm{norm}}^2)$ vanishes on the circle. The
normalised derivatives of the six small quantities have no part of
order zero on the circle: for $\hat r,\hat m,\hat q$ this is read off
from the display above, and for $\hat\rho,\hat d,\hat k$ it is verified,
together with their first-order parts, by
certificate~\cert{sec07_nondegenerate/sec07_02_leading_terms_at_infinity}
(see the list at the end of this subsection). Moreover, the zeroth-order
derivatives
$-y(1-2y)$, $j(1-2y)$ of $j,y$ are tangent to the circle. Hence the
parts of order zero of the four normalised derivatives vanish on the
circle as well, and each row is its first-order part plus terms of
order at least two.

\emph{Step 3: the coefficient matrix.} Consider the first-order parts of
the five rows $P_*/(\omega^8S_{\mathrm{norm}}^2)$ and its first four
normalised derivatives; we order the columns as
$(\hat\rho,\hat d,\hat k,\hat r,\hat m,\hat q)$.
The determinant of the first five columns is $216j(2y-1)^2$, and the
last column is half the second. Since $j\neq0$ at the limit, the first
five columns are independent unless $y\to\tfrac12$. If
$y\to\tfrac12$, the minor formed by the first four rows and columns
tends to $12(8y^4+272y^3-428y^2+237y-47)=-12$, while the determinant
obtained from it by replacing the fourth column with the fifth tends
to zero.

\emph{Step 4: conclusion.} In both cases of Step~3 the first three
columns are linearly independent, since they belong to a set of
independent columns: the first five columns if $y\not\to\frac12$ (the
determinant $216j(2y-1)^2$ is nonzero because $j\neq0$), and the first
four columns of the first four rows if $y\to\frac12$ (that minor tends
to $-12$). So a fixed nonzero $3\times3$ minor of these columns has a
uniformly bounded inverse near the limit. The five quantities vanish
along the sequence, and $\hat r,\hat m,\hat q=O(|\omega|^{-1})$. Hence
\[
  |(\hat\rho,\hat d,\hat k)|\le C\bigl(|\omega|^{-1}
  +|(\hat\rho,\hat d,\hat k)|^2\bigr),
\]
and since the deviations tend to zero, the quadratic term is absorbed:
$(\hat\rho,\hat d,\hat k)=O(|\omega|^{-1})$. We multiply the five
relations by $\omega$ and pass to a subsequence along which
$\omega(\hat\rho,\hat d,\hat k)$, $r$ and $m$ converge; the quadratic
terms multiplied by $\omega$ tend to zero. The limit vector
\[
  \bigl(\lim\omega\hat\rho,\ \lim\omega\hat d,\ \lim\omega\hat k,\
  \lim r,\ \lim m,\ q\bigr)
\]
lies in the kernel of the coefficient matrix. If
$y\not\to\tfrac12$, this kernel is spanned by $(0,1,0,0,0,-2)$. If
$y\to\tfrac12$, then in the first four rows the fifth and sixth columns
lie in the span of the first three, while the first four columns are
independent. In both cases the $\hat r$-component of the limit vector
vanishes, that is, $\lim r=0$. This contradicts $rn=1$ with $n$
bounded.

\emph{Case \eqref{eq:D2-branch-B}.} We normalise by $j$, write
$\zeta$ for the limit of $y/j$, so that $\zeta^2=-145/117$, and put
\[
\begin{gathered}
  \hat y=y/j-\zeta,\quad \hat\rho=\rho/j-\tfrac23,\quad \hat d=d/j,\\
  \hat k=k/j^2+\tfrac43\zeta,\quad \hat r=r/j,\quad \hat m=m/j,\quad
  \hat q=q/j .
\end{gathered}
\]
These tend to zero by \eqref{eq:D2-branch-B}. With the derivation
$e/j$, denoted by a prime, the first-order system is
\begin{align*}
  \hat y'&=-\tfrac{28}{117}\hat d,\qquad
  \hat\rho'=\tfrac32\zeta\hat r+\tfrac56\hat m+\tfrac23\zeta\hat d-2\hat\rho,\\
  \hat d'&=-\tfrac53\hat r-\zeta\hat m-\tfrac43\hat y-\tfrac23\hat q
           -2\zeta\hat\rho-4\hat d-\hat k,\\
  \hat k'&=-\tfrac{50}9\hat r+\tfrac23\zeta\hat m-\tfrac{32}9\hat y
           -\tfrac43\hat q-\tfrac43\zeta\hat\rho+\tfrac{692}{351}\hat d
           -\tfrac83\hat k,\\
  \hat r'&=-\tfrac83\hat r,\qquad \hat m'=2\zeta\hat r-\tfrac23\hat m,
           \qquad \hat q'=-\tfrac23\hat q .
\end{align*}
Here $e\log j=\rho-(y/j)d$ by \eqref{eq:D2-states}, which gives the
equations for $\hat r,\hat m,\hat q$ as in the previous case; for
instance $\hat r'=\hat r\bigl(2\hat m-2-\rho/j+(y/j)\hat d\bigr)$, whose
first-order part is $-\frac83\hat r$. Moreover
$(y/j)'=(1+y^2/j^2)\,\hat d$, which gives the equation for $\hat y$,
since $1+\zeta^2=-\frac{28}{117}$. The equations for
$\hat\rho,\hat d,\hat k$ are the first-order parts of
\eqref{eq:D2-derivatives} in the normalised variables. Take the
first-order parts of $P_*/j^8$ and of its first five
derivatives, with the columns ordered as
$(\hat y,\hat\rho,\hat d,\hat k,\hat r,\hat m,\hat q)$. The determinant
of the first six columns is
\[
  -\frac{9990522894830942265316919575465361177313280000}
        {349836544875473858184668010755604624459616191},
\]
and the seventh column is $\tfrac23$ of the fourth. As in the previous
case we first absorb the quadratic terms, using that the first four
columns are independent, which follows from the nonvanishing of the
$6\times6$ determinant above; this gives $(\hat y,\hat\rho,\hat d,\hat
k)=O(|j|^{-1})$. Then we multiply by $j$ and pass to the limit. The
kernel of the $6\times7$ matrix is spanned by $(0,0,0,2,0,0,-3)$, whose
$\hat r$-component vanishes. Hence again $\lim r=0$, a contradiction.
\end{proof}

\begin{proof}[Proof of Proposition~\ref{prop:D2-main}]
(i) Since $\mathbb L=\C(r,m,j,y,\rho,d,k)$, it suffices to show that
$\rho$, $d$ and $k$ are algebraic over $\C(r,m,j,y)$. Suppose that one of
them is transcendental over this field. The choice of complex points,
with $Z_1,\dots,Z_4=r,m,j,y$, gives complex axis points at which
$r,m,j,y$ take fixed values, $S$ is a fixed nonzero number, and the
chosen element tends to infinity. If $j\neq0$ in $\mathbb L$, we include
$j$ among the nonzero elements, so $j$ is a fixed nonzero number at the
points. If $j=0$ in $\mathbb L$, then $ej=0$, hence $d=0$ in
$\mathbb L$ and $d=0$ at the points. This contradicts
Lemma~\ref{lem:D2-bounded}(a).

(ii) Passing to a subsequence, the ratio $(j:y)\in\mathbb P^1(\C)$
converges. If $y/j\to0$ or $j/y\to0$, the sequence is of one of the two
types excluded by Proposition~\ref{prop:D3-charts}, which applies
because complex axis points satisfy $\mathcal P=Q_0=\dots=Q_5=0$ (each
$Q_k=(Se)^k\mathcal C_2$ is $S^k$ times $e^k\mathcal C_2$ plus a
combination of $e^l\mathcal C_2$, $l<k$). Otherwise $j\neq0$
for large $\nu$, $y/j$ converges in $\C\setminus\{0\}$, and both $|j|$
and $|y|$ tend to infinity. If the limit is not $\pm\iu$, then
Lemmas~\ref{lem:D2-first-layer} and~\ref{lem:D2-branches-impossible}
give a contradiction. Hence $y/j\to\pm\iu$.

(iii) Suppose that $j$ is transcendental over $\C(r,m,y)$. The choice of
complex points, with $Z_1,Z_2,Z_3=r,m,y$, gives complex axis points at
which $r,n,m,y$ are fixed and $|j|\to\infty$. Then $y/j\to0$,
contradicting~(ii). Hence $j$ is algebraic over $\C(r,m,y)$, and by~(i)
so is every element of $\mathbb L$.
\end{proof}

\parhead{Certificate}
Certificate~\cert{sec07_nondegenerate/sec07_02_leading_terms_at_infinity}
verifies, in exact arithmetic over $\Q$, over $\Q(\iu)$ and, in
case~\eqref{eq:D2-branch-B}, over $\Q(\zeta)$ with $\zeta^2=-145/117$,
the following facts used in this subsection:
\begin{itemize}
\item the form \eqref{eq:D1-axis-linear} of $\mathcal P$, $\mathcal H$
  and $e\mathcal P$, with $\mathcal P^\circ$ free of $X,Y$ and
  $\mathcal H^\circ$, $(e\mathcal P)^\circ$ affine in $X,Y$; the identity
  for $\mathcal C_F$ in Proposition~\ref{prop:D1-axis-equations}(c);
  and that $\mathcal C_2$ has degree at most two in $(X,Y)$;
\item that $P_*$, defined by substituting \eqref{eq:D2-states} into
  $-\mathcal C_2/2$, is a polynomial with $[k^2]P_*=S^2$, and that the
  division in \eqref{eq:D2-PQ} is exact;
\item the weight bounds $2,2,3,4,4$ and the total weight bounds
  $4,4,7,8,11$ of $\mathcal N_\rho,\mathcal N_d,\mathcal N_k,P_*,Q_*$,
  the top parts \eqref{eq:D2-top}, and the formula for $(Q_*)_{[4]}/S^3$
  at $(1,D,-2D+2\iu)$ used in Step~3 of the proof of
  Lemma~\ref{lem:D2-bounded};
\item the Jacobian determinant $256(j-\iu y)S^5$, the coefficients
  $c_D,c_V$, and the value $-\tfrac3{16}(\iu j+y)S$ of the tangency
  residual;
\item the quartic of Step~4 of the proof of
  Lemma~\ref{lem:D2-first-layer} and its values at $\rho=0$ and
  $\rho=2j/3$;
\item the vanishing on the circle $S=\tfrac12$ of the parts of order
  zero of $P_*/(\omega^8S_{\mathrm{norm}}^2)$ and of the equations for
  $\hat\rho,\hat d,\hat k$ in case~\eqref{eq:D2-branch-A}; the
  first-order equations for $\hat\rho,\hat d,\hat k$ in
  case~\eqref{eq:D2-branch-A} and for $\hat y,\hat\rho,\hat d,\hat k$ in
  case~\eqref{eq:D2-branch-B} of Lemma~\ref{lem:D2-branches-impossible},
  the minors $216j(2y-1)^2$ and $12(8y^4+272y^3-428y^2+237y-47)$, the
  vanishing at $y=\tfrac12$ of the minor with the fifth column in place
  of the fourth, the two column relations, and the $6\times6$
  determinant of case~\eqref{eq:D2-branch-B}.
\end{itemize}

\subsection{Two charts at infinity and a rank condition}\label{sec:D3}

This subsection supplies the two charts at infinity and the algebraic
criterion for general ratios $y/j$ that were used in
Section~\ref{sec:D2}. It uses only the axis equations of
Section~\ref{sec:D1} and does not depend on Section~\ref{sec:D2}. The
algebraic input consists of exact polynomial computations over $\Q$ and
two rank computations over a finite field; a rank over a finite field
is used only as a lower bound for the rank over $\Q$
(Lemma~\ref{lem:A2-rank}). These facts are verified by
certificate~\cert{sec07_nondegenerate/sec07_03_charts_at_infinity} and
are listed at the end of the subsection.

\parhead{Local notation}
We keep the axis states, basic constants and polynomials of
Section~\ref{sec:D1}, and write $Se$ for the polynomial vector field
$S\cdot e$ on $\C^9$ (the factor $S$ clears the denominators of the axis
equations). We put
\begin{equation}\label{eq:D3-Qk}
  Q_k=(Se)^k\,\mathcal C_2,\qquad 0\le k\le5 .
\end{equation}
In the charts below, $\varepsilon$ is the inverse of the large variable,
$\varsigma$ is the ratio of the small variable to the large one, and $V$
denotes the variable kept after elimination by $\mathcal P$. The letter
$\varpi$ denotes a square root of $2S$; the letters $c_L,c_t,c_V$,
$\widetilde Q_k$, $w$, $T$, $\Xi$, $\delta$, $\lambda$, $\mathcal
A_2,\mathcal A_3,\mathcal A_4$, $\Delta$ and $g_1,g_2$ are local to the
proofs in which they appear.

\begin{proposition}\label{prop:D3-charts}
Fix the basic constants, and let $(P_\nu)$ be a sequence of points of $\C^9$
with $rn=1$ at which $\mathcal P=Q_0=\dots=Q_5=0$. Suppose that $r$,
$n$ and $m$ are bounded along $(P_\nu)$. Then neither of the following
occurs:
\[
  |j|\to\infty\ \text{and}\ y/j\to0;\qquad
  |y|\to\infty\ \text{and}\ j/y\to0 .
\]
\end{proposition}

Only the smaller of $j,y$ is required to be small relative to the larger
one; both may be unbounded.

\parhead{First normalisation}
Give $(j,y,L,t,X,Y)$ the weights $(1,1,2,2,3,3)$ and $r,n,m$ and the
basic constants the weight $0$. Then $\mathcal P$ and $Q_k$ have weighted
degree at most $4$ and $8+3k$, and for every state variable $v$ the
polynomial $Se(v)$ has weight at most $\operatorname{wt}(v)+3$. The part
of top weight of $\mathcal P$ is
\[
  -5j^4-4j^2y^2+6j^2L-6jyt-jY+y^4+yX-L^2-t^2 ,
\]
and that of $\mathcal C_2$ has $48$ terms. Both involve only the six
variables $j,y,L,t,X,Y$. Moreover, for each of these six variables $v$,
the part of weight $\operatorname{wt}(v)+3$ of $Se(v)$ involves only the
same six variables. (This is not true for the variables of weight zero;
for instance $Se(r)=Sr(2m-2j)$ has top part $-2jrS$. It is not needed
for them, because the top parts of $\mathcal P$ and $\mathcal C_2$ do not
contain $r,n,m$.) Consequently the top parts of the $Q_k$ involve only
the six variables and can be computed recursively: the top part of
$Q_{k+1}$ is the sum over the six variables $v$ of the derivative of the
top part of $Q_k$ with respect to $v$, multiplied by the part of weight
$\operatorname{wt}(v)+3$ of $Se(v)$. No derivatives with respect to
variables of weight zero are needed.

In the \emph{first chart} we put $\varepsilon=1/j$, in the \emph{second}
$\varepsilon=1/y$. In both, each of the six variables is multiplied by
$\varepsilon^{\operatorname{wt}(v)}$, and $\mathcal P$, $Q_k$ are
multiplied by $\varepsilon^4$, $\varepsilon^{8+3k}$; we keep the same
letters for the normalised quantities. The two charts are
$(j,y)=(1,\varsigma)$ and $(j,y)=(\varsigma,1)$, and the sequences of
Proposition~\ref{prop:D3-charts} correspond to $\varsigma\to0$,
$\varepsilon\to0$. The normalised equations are polynomials in
$\varepsilon$; at $\varepsilon=0$ they reduce to the top parts, which
contain no lower-order data. At $\varsigma=0$ the polynomial $\mathcal P$
becomes, in the two charts,
\[
  -Y-L^2+6L-t^2-5\qquad\text{and}\qquad X-L^2-t^2+1 .
\]
For every $(j,y)$ the top parts of $\mathcal P,Q_0,\dots,Q_5$ have the
two common zeros
\begin{equation}\label{eq:D3-finite-points}
  (L,t,X,Y)=\bigl(S+\varpi y,\ \varpi j,\ 2y(S+\varpi y),\
  -2j(S+\varpi y)\bigr),\qquad \varpi^2=2S ,
\end{equation}
as direct substitution shows. In the second chart there is also the
point
\begin{equation}\label{eq:D3-root-v0}
  \mathbf v_0:\quad (L,t,X,Y)=(-1,0,0,0)\qquad (\varsigma=0).
\end{equation}

\parhead{Elimination and second weight}
In the first chart we eliminate $Y$ by means of $\mathcal P$ and put
$V=X$; in the second we eliminate $X$ and put $V=Y$. The coefficient of
the eliminated variable in $\mathcal P$ is $-1$, respectively $+1$. We
give $(L,t,V)$ the \emph{second weights} $(1,1,2)$. After elimination
and at $\varepsilon=0$, $Q_0$ is quadratic in $V$ with coefficient of
$V^2$ equal to $-2(1+\varsigma^2)^2$, and its other terms have second
weight at most four; hence replacing $V^2$ by means of $Q_0$ does not
raise the second weight. Dividing $Q_1,\dots,Q_5$ by $Q_0$ as
polynomials in $V$, we obtain remainders $R_1,\dots,R_5$ of degree at
most one in $V$ and of second weights at most $4,5,6,7,8$.

\begin{lemma}\label{lem:D3-rank}
Let $\varepsilon=0$.
\begin{enumerate}[label=\textup{(\alph*)}]
\item In the first chart with $\varsigma=0$, the only finite common zeros
  of the top parts of $\mathcal P,Q_0,\dots,Q_5$ are the two points
  \eqref{eq:D3-finite-points}.
\item In the second chart with $\varsigma=0$, the only finite common
  zeros are the two points \eqref{eq:D3-finite-points} and $\mathbf v_0$.
\item In the first chart with $\varsigma$ an indeterminate, the only
  finite common zeros over the algebraic closure of $\Q(\varsigma)$, or over any
  extension field of it, are the two points \eqref{eq:D3-finite-points}.
  In particular this holds at every point at which $\varsigma$ is
  transcendental over $\Q$.
\item In both charts with $\varsigma=0$, the only common zeros
  $(c_L,c_t,c_V)\neq0$ of the parts of second weight $4$ of $Q_0$ and of
  second weights $4,5,6,7,8$ of $R_1,\dots,R_5$ are those with
  $c_L^2+c_t^2=0$, $c_L\neq0$, $c_V=0$; that is, the only points at
  infinity for the second weight are $(1:\pm\iu:0)$.
\end{enumerate}
\end{lemma}

\begin{proof}
\emph{Step 1: the Macaulay matrices.} Let $\varsigma=0$. As columns we
take all monomials $L^at^bV^c$ with $c\in\{0,1\}$ and second weight
$a+b+2c\le12$; there are $91+66=157$ of them. As rows we take the
products of each remainder $R_k$ with the monomials $L^at^bV^c$,
$c\in\{0,1\}$, for which the product has second weight at most $12$,
reduced by $Q_0$ so that $V^2$ no longer occurs; the row is the
coefficient vector. There are $73+57+43+31+21=225$ rows. Row reduction
modulo the prime $32003$ gives rank $153$ in the first chart and rank
$149$ in the second. The entries are rational numbers whose denominators
are prime to $32003$, so by Lemma~\ref{lem:A2-rank} the rank over
$\mathbb F_{32003}$ is a lower bound for the rank over $\Q$. Hence the
space of linear functionals on the column space that annihilate all rows
has dimension at most $157-153=4$, respectively $157-149=8$.

\emph{Step 2: annihilating functionals.} We exhibit $4$, respectively
$8$, linearly independent annihilating functionals; they therefore span
the space of annihilating functionals, and the ranks over $\Q$ equal
$153$ and $149$.
\begin{enumerate}[label=(\arabic*)]
\item \emph{Two functionals at infinity, in both charts.} Take the part
  of second weight exactly $12$ and evaluate it at
  $(L,t,V)=(1,\pm\iu,0)$. The part of weight four of $Q_0$ and the
  parts of the specified weights of the remainders vanish at these
  points. Multiplication by monomials and reduction of $V^2$ preserve
  this vanishing in weight $12$, so the rows are annihilated. The two
  functionals are independent on $L^{12}$ and $L^{11}t$.
\item \emph{Two evaluations, in both charts}, at the two points
  \eqref{eq:D3-finite-points}. They annihilate the rows because the top
  parts of all equations, and $Q_0$, vanish there.
\item \emph{Four more functionals in the second chart.} Substitute
  \[
    L=-1+8t^2,\qquad X=-15t^2,\qquad Y=2t+80t^3\pmod{t^4}.
  \]
  All top parts of the equations vanish modulo $t^4$, and we take the
  coefficients of $t^0,t^1,t^2,t^3$. These four functionals are
  independent, as their values on $1,t,t^2,t^3$ show. At the two points
  \eqref{eq:D3-finite-points} of the second chart, $t=0$ and
  $L=1\pm\sqrt2$. The polynomials $(L+1)^2$ and $L(L+1)^2$ are killed by
  the four new functionals, since $L+1\equiv8t^2$, and their values at
  the two affine points form a nonsingular $2\times2$ matrix. Hence the
  six finite functionals of the second chart are independent.
\end{enumerate}
All test polynomials used for the finite functionals have weight less
than $12$, so the finite functionals remain independent on the subspace
of weight less than $12$, on which the functionals at infinity vanish.
Together with the independence of the functionals at infinity in weight
$12$, this proves the claimed independence.

\emph{Step 3: proof of (a) and (b).} Let $(L_0,t_0,V_0)$ be a finite
common zero. Evaluation at it annihilates all rows, so it is a
combination of the functionals of Step~2. On polynomials of weight less
than $12$ the functionals at infinity vanish, so there it is a
combination of the finite functionals. In the first chart we apply this
to $L-1$, $t^2-2$ and $V=X$, which vanish at both points
\eqref{eq:D3-finite-points}; this excludes any other zero. In the
second chart we first apply it to $t^4$ and obtain $t_0=0$; then to
$Y-2t-80t^3$ and to $(L+1)^2\bigl((L-1)^2-2\bigr)$, which gives
$Y_0=0$ and $L_0\in\{-1,1\pm\sqrt2\}$. The eliminated variable is
determined by $\mathcal P$. Hence the only finite zeros are the points
\eqref{eq:D3-finite-points} and, in the second chart, $\mathbf v_0$.

\emph{Step 4: general ratio, proof of (c).} The same matrix for the
first chart, with $\varsigma$ an indeterminate, has rank at least $153$
over $\Q(\varsigma)$, by Lemma~\ref{lem:A2-rank} applied to the
substitution $\varsigma=0$ followed by reduction modulo $32003$: the
minor that is nonzero modulo $32003$ at $\varsigma=0$ is a nonzero
element of $\Q(\varsigma)$. The weight bounds
of the remainders, the two functionals at infinity and the points
\eqref{eq:D3-finite-points} are valid for indeterminate $\varsigma$. So
over the algebraic closure of $\Q(\varsigma)$, and over any extension
field, the annihilating functionals are spanned by the two functionals
at infinity and the two evaluations at \eqref{eq:D3-finite-points}.
Suppose there were a third finite common zero. Choose polynomials
$g_1,g_2$ of degree one in $(L,t,V)$ such that $g_1$ vanishes at one
point \eqref{eq:D3-finite-points}, $g_2$ at the other, and both are
nonzero at the third zero. The product $g_1g_2$ has second weight at most
four; if it contains $V^2$, we reduce by $Q_0$, which preserves the
three values and the weight bound. Its value at the third zero is
nonzero, whereas the two evaluations at \eqref{eq:D3-finite-points} kill
it. So evaluation at the third zero is not a combination of these two
on weights below $12$, a contradiction.

\emph{Step 5: points at infinity, proof of (d).} Let $(c_L,c_t,c_V)$ be a
common zero of the indicated parts. Evaluating the part of weight $12$
at $(c_L,c_t,c_V)$ annihilates all rows, by the argument of Step~2(1).
This functional vanishes on weights below $12$, so it is a combination
of the two functionals at infinity. Applying it to the weight-$12$
polynomials $(L^2+t^2)L^{10}$, $(L^2+t^2)t^{10}$, $VL^{10}$, $Vt^{10}$,
which are killed by both functionals at infinity, gives
\[
  (c_L^2+c_t^2)c_L^{10}=(c_L^2+c_t^2)c_t^{10}=c_Vc_L^{10}=c_Vc_t^{10}=0 .
\]
Hence either $c_L^2+c_t^2=0=c_V$, or $c_L=c_t=0$. In the latter case the
term $-2V^2$ of the weight-four part of $Q_0$ forces $c_V=0$, so this is
not a point of the weighted projective plane.
\end{proof}

\begin{lemma}\label{lem:D3-infinity}
Let $(P_\nu)$ be a sequence as in Proposition~\ref{prop:D3-charts}, of
the first type in the first chart or of the second type in the second
chart. Then the normalised variables $L,t,X,Y$ are bounded along
$(P_\nu)$.
\end{lemma}

\begin{proof}
\emph{Step 1: the top parts dominate.} After elimination by $\mathcal P$,
the polynomial $Q_0$ has second weight at most four, and
\[
  \widetilde Q_k=Q_k-\bigl[4(yt-jL)\bigr]^kQ_0,\qquad 1\le k\le5,
\]
has second weight at most $3+k$. These are weight bounds for the full
normalised equations, valid identically in $\varepsilon$, $\varsigma$,
$r,n,m$ and the basic constants. At $\varepsilon=0$, reducing $V^2$ by $Q_0$
turns $\widetilde Q_k$ into the remainder $R_k$. If the parts of second
weight $3+k$ of $\widetilde Q_k$ and of second weight four of $Q_0$
vanish at a point, then so does the part of weight $3+k$ of $R_k$:
each step of the division subtracts a multiple of $Q_0$ without raising
the weight, and in the specified weight this multiple contributes only
a multiple of the weight-four part of $Q_0$. Moreover, the part of
weight $3+k$ of $\widetilde Q_k$ and the part of weight four of $Q_0$
vanish at $(L,t,V)=(1,\pm\iu,0)$ for all values of the low-order
parameters. These two statements concern the full normalised equations;
to verify them it suffices to keep the two highest layers in second
weight, because $Se$ raises the second weight by at most one.

\emph{Step 2: no escape to infinity.} Suppose that $(L,t,V)$ is
unbounded. Divide $L,t,V$ by the first, first and second power of
$M=\max\{|L|,|t|,|V|^{1/2}\}$ and pass to a convergent subsequence. By
Step~1 the limit is a common zero of the parts of top second weight,
and it is nonzero. By Lemma~\ref{lem:D3-rank}(d), $|L|\to\infty$,
$t/L\to\pm\iu$ and $V/L^2\to0$. Put
\[
  w=1/L,\qquad T=t/L,\qquad \Xi=V/L^2 ,
\]
and homogenise $Q_0$, $\widetilde Q_1$, $\widetilde Q_2$ to second
weights $4,4,5$, that is, multiply them by $w^4,w^4,w^5$. The results
are polynomials in $(T,\Xi,w)$ and the parameters, they vanish along
the sequence, and by Step~1 they vanish at $(T,\Xi,w)=(\pm\iu,0,0)$
identically in the parameters. At $\varepsilon=0$ the product over the
two signs of the Jacobian determinants with respect to $(T,\Xi,w)$ at
$(\pm\iu,0,0)$ equals
\[
  24576^2\,(1+\varsigma^2)^{11},
\]
which is nonzero at $\varsigma=0$. Pass to a subsequence along which
$r,n,m$ also converge. By the implicit function theorem, near the limit
point the only solution of the three equations is
$(T,\Xi,w)=(\pm\iu,0,0)$, for all nearby values of the parameters. This
contradicts $w=1/L\neq0$. Hence $L,t,V$ are bounded, and then so is the
eliminated variable, by $\mathcal P$.
\end{proof}

\begin{lemma}\label{lem:D3-affine}
Let $(P_\nu)$ be as in Lemma~\ref{lem:D3-infinity}. Then the normalised
$(L,t,X,Y)$ do not converge to a point \eqref{eq:D3-finite-points}.
\end{lemma}

\begin{proof}
Number the equations $\mathcal P,Q_0,Q_1,\dots,Q_5$ as rows
$0,1,\dots,6$. Near each point \eqref{eq:D3-finite-points} we solve the
four rows listed in Table~\ref{tab:D3-affine} for $(L,t,X,Y)$ by the
implicit function theorem; the table gives the Jacobian determinant at
$\varsigma=\varepsilon=0$, which is nonzero. At $\varepsilon=0$ the
solution is \eqref{eq:D3-finite-points}, for every $\varsigma$, so the
check row listed in the table vanishes identically at $\varepsilon=0$.
On the solution, the check row is therefore $\varepsilon$ times an
analytic function of the parameters. The table gives its value at
$\varsigma=\varepsilon=0$, computed after the first-order corrections of
$(L,t,X,Y)$ have been eliminated by means of the four rows. In the second
chart the square root in \eqref{eq:D3-finite-points} is replaced by its
negative, which we again denote by $\varpi$. At $\varsigma=0$ we have
$S=1$ and $\varpi^2=2$, and the limit of $r$ is nonzero because $rn=1$
with $n$ bounded. Hence both entries in the last column are nonzero.
For large $\nu$ the points lie on the implicit solution, and the check
row vanishes there; dividing by $\varepsilon$ and passing to the limit
gives a contradiction. Since the vanishing at $\varepsilon=0$ holds for
every $\varsigma$, the argument allows $\varsigma$ to tend to zero at
any rate relative to $\varepsilon$.
\end{proof}

\begin{table}[ht]
\centering
\renewcommand{\arraystretch}{1.15}
\begin{tabular}{@{}ccccc@{}}
\toprule
Chart & Rows solved & Jacobian determinant & Check row &
Coefficient of $\varepsilon$\\
\midrule
$j=1$ & $0,1,2,3$ & $-80896$ & $5$ & $-144\,\varpi r$\\
$y=1$ & $0,1,2,4$ & $912384\,\varpi-1294336$ & $3$ & $-24(2+\varpi)r$\\
\bottomrule
\end{tabular}
\caption{The first-order obstruction at the points
\eqref{eq:D3-finite-points}, at $\varsigma=0$, with $\varpi^2=2$. Rows
$0,\dots,6$ are $\mathcal P,Q_0,\dots,Q_5$.}
\label{tab:D3-affine}
\end{table}

\begin{lemma}\label{lem:D3-root-v0}
Let $(P_\nu)$ be a sequence of the second type, in the second chart, as
in Lemma~\ref{lem:D3-infinity}. Then the normalised $(L,t,X,Y)$ do not
converge to $\mathbf v_0$.
\end{lemma}

\begin{proof}
In the second chart write $\delta=j$ for the chart coordinate
($\delta=\varsigma$), keep $t$, and put $L=-1+\lambda$. The Jacobian
matrix of rows $0,1,2$ with respect to $(\lambda,X,Y)$ at $\mathbf v_0$
is
\[
  \begin{pmatrix}2&1&0\\4&0&0\\0&0&4\end{pmatrix},
\]
so these rows can be solved for $\lambda,X,Y$ as analytic functions of
$(\delta,t,\varepsilon)$ and the remaining parameters. Give
$\delta,t,\varepsilon$ the weights $1,1,4$. Rows $0$ and $1$ have no
terms linear in $(\delta,t)$, so $\lambda$ and $X$ have weight at least
two. The truncations to weight two are
\[
  \lambda=49\delta^2+38\delta t+8t^2,\qquad
  X=-84\delta^2-68\delta t-15t^2,\qquad
  Y=4\delta+2t .
\]
Substituting into $Q_2,Q_3,Q_4$ we find that their parts of lowest
weight have weights $4,5,6$. Direct polynomial elimination gives these
parts as
\begin{align*}
  \mathcal A_2={}&20r\varepsilon-293088\delta^4-448944\delta^3t
     -260936\delta^2t^2-68132\delta t^3-6752t^4,\\
  \mathcal A_3={}&-(1624\delta+692t)r\varepsilon+1368384\delta^5
     +3297984\delta^4t\\
     &{}+3052768\delta^3t^2+1389008\delta^2t^3+315044\delta t^4
     +28864t^5,\\
  \mathcal A_4={}&(32208\delta^2+32752\delta t+7704t^2)r\varepsilon
     +118190208\delta^6+280704960\delta^5t+278612576\delta^4t^2\\
     &{}+147763632\delta^3t^3+44039488\delta^2t^4+6957176\delta t^5
     +450592t^6 .
\end{align*}
Using $\mathcal A_2=0$ to eliminate $r\varepsilon$ from $\mathcal A_3$
and $\mathcal A_4$, we obtain two binary forms in $(\delta,t)$ whose
greatest common divisor in $\Q[\delta,t]$ is a constant. By
Lemma~\ref{lem:A2-gcd} they have no common nonzero complex zero. Hence
$\mathcal A_2=\mathcal A_3=\mathcal A_4=0$ forces $\delta=t=0$, then
$r\varepsilon=0$, and so $\varepsilon=0$ because $r\neq0$.

Suppose now that the normalised points converge to $\mathbf v_0$. Put
$\Delta=\max\{|\delta|,|t|,|\varepsilon|^{1/4}\}\to0$, divide
$\delta,t,\varepsilon$ by $\Delta,\Delta,\Delta^4$ and pass to a
convergent subsequence; the limit $(\bar\delta,\bar t,\bar\varepsilon)$
is nonzero. Dividing the three equations by $\Delta^4,\Delta^5,\Delta^6$,
the terms of higher weight tend to zero, and $r$ tends to a nonzero
limit. So $(\bar\delta,\bar t,\bar\varepsilon)$ is a nonzero common zero
of $\mathcal A_2,\mathcal A_3,\mathcal A_4$, a contradiction.
\end{proof}

\begin{proof}[Proof of Proposition~\ref{prop:D3-charts}]
Suppose that a sequence of the first type exists; we use the first chart
(the second type is treated in the second chart). Then
$\varepsilon\to0$ and $\varsigma\to0$, and by
Lemma~\ref{lem:D3-infinity} the normalised variables are bounded. Pass
to a subsequence along which they and $r,n,m$ converge. As
$\varepsilon,\varsigma\to0$ the normalised equations tend to the top
parts at $\varsigma=0$, so the limit is a finite common zero of these
top parts. By Lemma~\ref{lem:D3-rank}(a),(b) it is a point
\eqref{eq:D3-finite-points} or, in the second chart, $\mathbf v_0$.
Lemmas~\ref{lem:D3-affine} and~\ref{lem:D3-root-v0} exclude both.
\end{proof}

\parhead{Certificate}
Certificate~\cert{sec07_nondegenerate/sec07_03_charts_at_infinity}
verifies the following facts used in this subsection, in exact
arithmetic over $\Q$, $\Q(\varsigma)$ and $\Q(\varpi)$ with
$\varpi^2=2$, and with $\iu^2=-1$; the rank modulo $32003$ is used only
as a lower bound for the rank over $\Q$:
\begin{itemize}
\item the weight bounds of the first normalisation, the top part of
  $\mathcal P$ and the recursion for the top parts of the $Q_k$;
\item the coefficient $-2(1+\varsigma^2)^2$ of $V^2$ in $Q_0$ and the
  second-weight bounds $4,5,6,7,8$ of the remainders;
\item the $225\times157$ matrices of Lemma~\ref{lem:D3-rank} and their
  ranks $153$ and $149$ modulo $32003$;
\item that the parts of top second weight of $Q_0$ and of the remainders
  vanish at $(1,\pm\iu,0)$, and that the top parts of
  $\mathcal P,Q_0,\dots,Q_5$ vanish at the points
  \eqref{eq:D3-finite-points} and, modulo $t^4$, along the jet of
  Step~2(3) of the proof of Lemma~\ref{lem:D3-rank} (at $\varsigma=0$ in
  both charts and, in the first chart, for indeterminate $\varsigma$);
  the annihilation of all rows by the functionals of Step~2 follows from
  these facts, as explained there;
\item the second-weight bounds of $Q_0$ and $\widetilde Q_k$ for the full
  normalised equations, the vanishing of their specified parts at
  $(1,\pm\iu,0)$ for all parameters, and the Jacobian product
  $24576^2(1+\varsigma^2)^{11}$;
\item the determinants and coefficients of Table~\ref{tab:D3-affine};
\item the truncations at $\mathbf v_0$; it computes
  $\mathcal A_2,\mathcal A_3,\mathcal A_4$ and verifies the vanishing of
  the terms of lower weight, the coefficient $20r$ of $\varepsilon$ in
  $\mathcal A_2$, and that the greatest common divisor of the two binary
  forms is constant.
\end{itemize}

\subsection{Exclusion of complex cancelling poles}\label{sec:D4}

This subsection removes the one configuration left open by
Proposition~\ref{prop:D2-main}: complex cancelling poles, defined at the
beginning of Section~\ref{sec:D2}, that is, expansions of the state
field in which $y$ is transcendental over $\C(r,m)$ and $j\sim\pm\iu y$.
Its result, Theorem~\ref{thm:D4-main}, lowers the bound on the
transcendence degree of the state field from three to two, and it is
the starting point of Sections~\ref{sec:D5}--\ref{sec:D-conclusion}.
The argument uses the expansions and formal derivations of
Lemmas~\ref{lem:A2-puiseux}, \ref{lem:A2-reparam}
and~\ref{lem:A2-derivation}, and the results on coefficient fields and
rearrangements of Appendix~\ref{app:series}. The polynomial identities,
resultants, greatest common divisors and determinants used in this
subsection are verified by
certificate~\cert{sec07_nondegenerate/sec07_04_cancelling_poles}; they
are listed at the end of the subsection.

\parhead{Local notation}
We use the axis equations of Proposition~\ref{prop:D1-axis-equations}
and the angular variables $\rho,d,k$ of Section~\ref{sec:D2}, together
with $f=a/r$. The letters $a,c,h,q$ and $Kq$, $FI$, $Kh$ denote basic
constants (Lemma~\ref{lem:D1-table}); in particular $a=a_0\neq0$. The
constants of the computation are the basic constants of the given
equilibrium and the imaginary unit $\iu$. We write $\mathbb L$ for the
state field of the given open arc (Definition~\ref{def:D1-state-field})
and $\Bbbk$ for an algebraic closure of $\C(r,m)$. The following letters
are local to this subsection:
\[
\begin{gathered}
  J_\pm=j\pm\iu y,\qquad S=J_+J_-,\qquad w=\frac1{J_+},\qquad
  E=\frac{J_-}{J_+},\qquad A=\frac{f}{8S},\qquad z=m-\iu r,\\
  \Lambda_\pm=e\log J_\pm=\rho\pm\iu d,\qquad
  \phi_\pm=w\Lambda_\pm,\qquad \chi=\iu w^2k,\qquad D=we .
\end{gathered}
\]
Logarithmic derivatives only denote quotients, $\Lambda_\pm=eJ_\pm/J_\pm$.
The function $z$ is not the function of the same name in
Section~\ref{sec:D1}, $A$ is not $e\log\abs{a}$, and $D$ is a
derivation. Further we put
\[
  \Phi_\pm=w^2e\Lambda_\pm,\qquad \Phi_\chi=\iu w^3ek,\qquad
  \widetilde P=\frac{w^4P_*}{S^2},
\]
with $P_*$ the polynomial of \eqref{eq:D2-PQ}. For a Puiseux series $g$
we write $\ord g$ for its order and $\pi(g)=-\ord g$ for its pole order,
as in Section~\ref{sec:A2-derivations}; the \emph{residue} of an element
of nonnegative order is its constant term, and $O(g_1,\dots,g_l)$
denotes a sum of the $g_i$ multiplied by elements of the valuation
ring. From Part~2 on, $N$ denotes an index in $\{0,1,2\}$; the principal
normal $N$ does not occur in this subsection. The proof is divided into
Parts~1--6 below; letters used in only one part are declared in that
part.

\begin{theorem}\label{thm:D4-main}
Assume $a\neq0$ and $S=j^2+y^2\neq0$ on the open arc. Then the state
field $\mathbb L$ is algebraic over $\C(r,m)$.
\end{theorem}

The proof occupies the rest of this subsection; it is assembled at the
end, after Lemma~\ref{lem:D4-endpoint}.

\parhead{Reduction to cancelling poles}
Suppose that $\mathbb L$ is not algebraic over $\C(r,m)$. By
Proposition~\ref{prop:D2-main}(iii), $\mathbb L$ is algebraic over
$\C(r,m,y)$; hence $y$ is transcendental over $\C(r,m)$, and every state
is algebraic over $\Bbbk(y)$. By Lemma~\ref{lem:A2-puiseux}, applied
over the coefficient field $\Bbbk$ with expansion variable $1/y$,
$\mathbb L$ embeds into a field of Puiseux series in $1/y$. Suppose
that in such an expansion the principal part of $S=j^2+y^2$ does not
cancel, that is, $j/y$ does not tend to $\pm\iu$. By
Lemma~\ref{lem:A2-branches} the fixed parameters and finitely many of
these algebraic series can be realised in $\C$, in such a way that the
countable family of identities obtained from the axis equations by
differentiation along the axis, and the nonzero leading coefficients,
are preserved. Choosing points of a common punctured disc that tend to
its centre, we obtain complex points at which all these identities hold,
$r,m,n$ stay bounded and $y\to\infty$, while $j/y$ does not tend to
$\pm\iu$ along any subsequence. This contradicts
Proposition~\ref{prop:D2-main}(ii). It therefore remains to exclude the
expansions with $j\sim\pm\iu y$, that is, the complex cancelling poles.
The two signs differ only in the choice of a square root of $-1$. All
axis equations have real coefficients, so we may and do write $\iu$ for
the square root for which $j\sim\iu y$.

\parhead{Outline}
The proof has two main steps. First we find coordinates in which, on
the cancelling branch, the derivation and one constraint remain
polynomial on most of the boundary (Part~1). Then we choose a weight,
according to the pole order, that confines the motion at the boundary
to an explicit algebraic surface (Parts~2--4). Some branches are
excluded directly by a transverse determinant on this surface
(Part~4); the others require a second expansion (Part~5). The second
expansion is designed so that two quantities that tended to zero still
tend to zero, while a ratio acquires a nonconstant residue. The final
contradiction is then a polynomial identity between two independent
elements (Part~6).

\parhead{Part 1: regular coordinates and first estimates}
In this part we use only $r,m,a,f=a/r,j,y,\rho,d,k$ and the fixed basic
constants. The sign of $\iu$ has been chosen so that $J_-/J_+\to0$.
Since $J_+$ has a pole, it does not lie in $\Bbbk$; as $\Bbbk$ is
algebraically closed, $J_+$ is transcendental over $\Bbbk$. The field
generated by $\mathbb L$ over $\Bbbk$ has transcendence degree one,
because $\mathbb L$ is algebraic over $\C(r,m,y)$ and $y$ is
transcendental over $\Bbbk$; so every state is algebraic over
$\Bbbk(J_+)$, and we may use $w=1/J_+$ as Puiseux parameter
(Lemma~\ref{lem:A2-reparam}(a)). Thus $\ord w=1$, and
\[
  \pi_-:=\pi(J_-)=-\ord J_-<1 .
\]

\begin{lemma}[Regular coordinates]\label{lem:D4-coordinates}
\begin{enumerate}[label=\textup{(\alph*)}]
\item The following identities hold:
\begin{equation}\label{eq:D4-system1}
\begin{gathered}
  w^2=\frac{8rAE}{a},\qquad Dw=-\phi_+w,\qquad DE=E(\phi_--\phi_+),\\
  Dr=-r(1+E-2mw),\qquad Dm=(m^2-r^2-ac)w-\iu r(1-E),\\
  Dz=(z^2-ac)w+2\iu rE,\qquad DA=A(1+E-\phi_+-\phi_--2mw).
\end{gathered}
\end{equation}
\item The function $r$ is not constant, and $r,z$ are algebraically
  independent over $\C$.
\item On the Puiseux field, $D=Dr\,\partial_r+Dz\,\partial_z
  -\phi_+w\,\partial_w$, where $\partial_r,\partial_z$ act on the
  coefficients in $\Bbbk=\overline{\C(r,z)}$. For elements of $\Bbbk$
  the values of $D$ have nonnegative order. If $\phi_+$ is bounded, $D$
  does not lower the order, and on residues it acts as $-r\partial_r$
  with $z$ fixed.
\item $\Phi_+,\Phi_-,\Phi_\chi$ and $\widetilde P$ are polynomials in
  $r,m,w,A,E,\phi_+,\phi_-,\chi$ whose coefficients are polynomials in
  the basic constants and $a^{-1}$, and
\begin{equation}\label{eq:D4-system2}
  D\phi_+=\Phi_+-\phi_+^2,\qquad D\phi_-=\Phi_--\phi_+\phi_-,\qquad
  D\chi=\Phi_\chi-2\phi_+\chi,\qquad \widetilde P=0 .
\end{equation}
\end{enumerate}
\end{lemma}

\begin{proof}
(a) On $\gamma$ we have $er=r(2m-2j)$ and $em=m^2+2ry-r^2-ac$ by
\eqref{eq:D1-derivatives}, since $e\log\abs a$ and $G$ vanish on $\gamma$; $e\log\sqrt f=j-m$ by
\eqref{eq:D1-connection}, and $e\log\sqrt S=\rho$ by \eqref{eq:D2-angular}.
Moreover $j=(J_++J_-)/2=(1+E)/(2w)$ and $y=(J_+-J_-)/(2\iu)=(1-E)/(2\iu w)$.
Hence $Dw=w\,e(1/J_+)=-w^2\Lambda_+=-\phi_+w$, $DE=wE(\Lambda_--\Lambda_+)
=E(\phi_--\phi_+)$, $Dr=wr(2m-2j)=-r(1+E-2mw)$ and
$Dm=w(m^2-r^2-ac)+2rwy=(m^2-r^2-ac)w-\iu r(1-E)$. The formula for $Dz=Dm-\iu
Dr$ follows from $z^2=m^2-2\iu rm-r^2$. Next
$DA=Aw(2j-2m-2\rho)=A(1+E-2mw-\phi_+-\phi_-)$, since
$\phi_++\phi_-=2w\rho$. Finally $8rAE/a=fr J_-/(SJ_+a)=1/J_+^2=w^2$.

(b) The leading term of $Dr$ is $-r\neq0$, so $r$ is not constant.
Suppose that $m$ is algebraic over $\C(r)$. The derivation $d/dr$ of
$\C(r)$ extends uniquely to $\C(r,m)$ (Lemma~\ref{lem:A2-derivation}),
and by uniqueness $Dm=(dm/dr)\,Dr$. The element $dm/dr$ lies in $\Bbbk$
and is therefore equal to the residue of $Dm/Dr$, which is $\iu$ by
\eqref{eq:D4-system1}. Hence $d(m-\iu r)/dr=0$. In an algebraic
extension of a field of rational functions in one variable, an element
with vanishing derivative is algebraic over the constants: differentiate
the coefficients of its monic minimal polynomial and use that the degree
drops. So $m-\iu r$ is constant, which is impossible on the real arc,
where $r$ and $m$ are real and $r$ is not constant. Thus $r,m$, and
hence $r,z$, are algebraically independent.

(c) The formula for $D$ is the termwise formula \eqref{eq:A2-termwise}
of Lemma~\ref{lem:A2-derivation}, with the partial derivatives defined
first on $\C(r,z,w)$ and then extended to the algebraic extension. By
\eqref{eq:D4-system1}, $Dr$ and $Dz$ have nonnegative order, since
$\ord E=1-\pi_->0$. If $\phi_+$ is bounded, the term $-\phi_+w\partial_w$
does not lower the order either, and modulo elements of positive order
$Dr\equiv-r$ and $Dz\equiv0$.

(d) The four expressions are computed by the following exact rule. In
the numerators $\mathcal N_\rho,\mathcal N_d,\mathcal N_k$ of
\eqref{eq:D2-derivatives} and in $P_*$ substitute simultaneously
\[
  j=\frac{J_++J_-}2,\qquad y=\frac{J_+-J_-}{2\iu},\qquad
  \rho=\frac{\Lambda_++\Lambda_-}2,\qquad d=\frac{\Lambda_+-\Lambda_-}{2\iu}.
\]
Divide $\mathcal N_\rho+\iu\mathcal N_d$, $\mathcal N_\rho-\iu\mathcal N_d$,
$\iu\mathcal N_k$ and $P_*$ by $(J_+J_-)^lJ_+^o$, where
$(l,o)=(1,2),(1,2),(2,3),(2,4)$ respectively; since
$e\Lambda_\pm=(\mathcal N_\rho\pm\iu\mathcal N_d)/S$ and
$ek=\mathcal N_k/S^2$, this gives $\Phi_+,\Phi_-,\Phi_\chi,\widetilde P$.
Then substitute $J_+=w^{-1}$, $J_-=E/w$, $\Lambda_\pm=\phi_\pm/w$ and
$k=-\iu\chi/w^2$. A monomial may now contain negative powers of $r$ (from
$n=1/r$) or of $E$. In each monomial $r^{l_1}E^{l_2}w^{l_3}M$, with $M$ a
monomial in the other variables, replace the smallest possible number of
factors $w^2$ by $8rAE/a$ that removes these negative powers. This
number is $\delta_0=\max(0,-l_1,-l_2)$, and the replacement is possible
if and only if $l_3\ge2\delta_0$. This inequality holds for every
monomial; this is verified by
certificate~\cert{sec07_nondegenerate/sec07_04_cancelling_poles}. The
identities \eqref{eq:D4-system2} follow from
\eqref{eq:D4-system1}: for instance
$D\phi_+=(Dw)\Lambda_++w^2e\Lambda_+=-\phi_+^2+\Phi_+$ and
$D\chi=2\iu w(Dw)k+\iu w^3ek=-2\phi_+\chi+\Phi_\chi$.
\end{proof}

From now on the constraints $\widetilde P,D\widetilde P,D^2\widetilde
P,\dots$ are always generated with the polynomial vector field
\eqref{eq:D4-system1}--\eqref{eq:D4-system2}; local coordinates and
truncations are taken only at the end of each computation.

\begin{lemma}[First estimates]\label{lem:D4-bounded}
The functions $\phi_+$ and $\phi_-$ are bounded, and $-1\le\pi_-<1$.
Consequently $A$ and $\chi$ are bounded.
\end{lemma}

\begin{proof}
\emph{Step 1: $\phi_+$ is bounded.} Let $d_*=\pi(\Lambda_+)$ and suppose
$d_*>1$. The derivation $e=w^{-1}D$ raises the pole order of the
coefficients in $\Bbbk$ by at most one, and $e\log w=-\Lambda_+$.
Differentiating leading terms therefore gives
\[
  \Lambda_-=\pi_-\Lambda_++o(\Lambda_+),\qquad
  e\Lambda_+=d_*\Lambda_+^2+o(\Lambda_+^2),\qquad
  e\Lambda_-=\pi_-d_*\Lambda_+^2+o(\Lambda_+^2):
\]
the contribution of $e$ acting on the coefficients carries at most one
extra factor $w^{-1}$, which is of lower order than the contribution of
$e$ acting on the powers of $w$. These formulas also hold when
$\pi_-=0$; then $\Lambda_-=o(\Lambda_+)$, and the leading-term formula
\eqref{eq:A2-leading} gives $e\Lambda_-=o(\Lambda_+^2)$.

Give $(\phi_+,\phi_-,\chi,A)$ the weights $(1,1,2,1)$. Then
$\Phi_+,\Phi_-,\Phi_\chi,\widetilde P$ have weighted degree at most
$2,2,3,4$; the first two contain $\chi$ with coefficients $-1$ and $1$
and are at most linear in $A$. At $E=w=0$ their top quadratic parts are
\[
  -\phi_+^2-\phi_+\phi_--\phi_+A-\chi,\qquad
  -\phi_+\phi_--\phi_-^2-\phi_+A+\chi .
\]
Now $\Phi_++\Phi_-=w^2e(\Lambda_++\Lambda_-)=O(\phi_+^2)$. If
$A/\phi_+$ were unbounded, the term $-2\phi_+A$ would dominate
$\Phi_++\Phi_-$ alone, a contradiction. Hence $A/\phi_+$ is bounded,
and then so is $\chi/\phi_+^2$, because $\Phi_+=d_*\phi_+^2+o(\phi_+^2)$.
Let $c_A$ and $c_\chi$ be the residues of $A/\phi_+$ and
$\chi/\phi_+^2$. Comparing residues of $\Phi_\pm/\phi_+^2$ gives
\[
  d_*=-1-\pi_--c_A-c_\chi,\qquad
  \pi_-d_*=-\pi_-(1+\pi_-)-c_A+c_\chi .
\]
Since $\ord(A/\phi_+)=(1+\pi_-)-(1-d_*)=\pi_-+d_*$, only two cases
remain. If $\pi_-+d_*>0$, then $c_A=0$; adding the two equations gives
$(1+\pi_-)(d_*+1+\pi_-)=0$, and since $d_*+\pi_-=-1$ contradicts
$\pi_-+d_*>0$, we get $\pi_-=-1$ and $c_\chi=-d_*$. If $\pi_-+d_*=0$,
then $c_A=(d_*-1)/2$ and $c_\chi=-(d_*+1)/2$. Substituting these values
into the top part of $\widetilde P/\phi_+^4$ gives the residues
\[
  -d_*^2\qquad\text{and}\qquad -\tfrac12\,d_*^2(d_*+1),
\]
respectively. Both are nonzero, whereas $\widetilde P=0$. Hence
$d_*\le1$, so $\phi_+=w\Lambda_+$ is bounded. Then $\phi_-$ is bounded as
well, since $\Lambda_-=eJ_-/J_-$ and, by differentiation of the Puiseux
expansion of $J_-$, $w\Lambda_-=D\log J_-$ is bounded.

\emph{Step 2: $\pi_-\ge-1$.} Suppose $\pi_-<-1$, so that $A$ has a pole,
since $\ord A=1+\pi_-$. Substitute $E=aw^2/(8rA)$ into
\eqref{eq:D4-system2}. Positive powers of $A$ then occur at most
linearly, and we define $\phi_0,\chi_0$ by the coefficients of $A^1$:
\[
  [A]\,D\phi_+=\phi_0-\phi_++\chi_0,\qquad
  [A]\,D\phi_-=\phi_0-\phi_+-\chi_0 .
\]
Here $\phi_0,\chi_0$ depend only on $r^{\pm1},m,w$ and basic constants, and in
the remaining terms $\chi$ occurs only as $-\chi$ and $+\chi$,
respectively. Since $D(\phi_++\phi_-)$ and $D\phi_+$ are bounded, the
quantities
\[
  \hat\phi=A(\phi_+-\phi_0),\qquad \hat\chi=\chi-A\chi_0
\]
are bounded. Differentiating them and substituting back, positive
powers of $A$ still occur at most linearly, with coefficients at $w=0$
\[
  [A]\,D\hat\phi=-\hat\phi+\tfrac12\phi_--\hat\chi,\qquad
  [A]\,D\hat\chi=-\hat\phi+\tfrac12\phi_--\hat\chi-2 .
\]
Since these coefficients were computed at $w=0$, in general
$D(\hat\phi-\hat\chi)=(2+O(w))A+O(1)$. This is unbounded, since $A$ has
a pole, although $\hat\phi-\hat\chi$ is bounded and $D$ does not lower
the order of bounded elements. This contradiction shows $\pi_-\ge-1$.

For $-1\le\pi_-<1$ the function $A$ is bounded, since $\ord A=1+\pi_-\ge0$,
and then $\chi$ is bounded by the expression of $\Phi_+=D\phi_++\phi_+^2$,
in which $\chi$ occurs with coefficient $-1$.
\end{proof}

\parhead{Part 2: principal curves and neighbouring orders}
Restricting \eqref{eq:D4-system1}--\eqref{eq:D4-system2} to $w=0$ gives
an autonomous system in the five variables $(\phi_+,\phi_-,\chi,A,E)$
and a polynomial $P^{(0)}=\widetilde P|_{w=0}$; we write $D_0$ for this
vector field and call it the \emph{homogeneous system}. At $w=0$
neither $r$, $m$ nor any basic parameter occurs.
The hyperplane $E=0$ is invariant, since $D_0E=E(\phi_--\phi_+)$. For
$N\in\{0,1,2\}$ put
\[
  \mathbf h_N(A)=\bigl(-1-NA,\ 1+(N-2)A,\ -N(N-1)A^2\bigr).
\]
For each $N$ the curve given by $(\phi_+,\phi_-,\chi)=\mathbf h_N(A)$
and $E=0$ is called the \emph{principal curve}~$N$; the three principal
curves lie in the hyperplane $E=0$ of the space of the variables
$(\phi_+,\phi_-,\chi,A,E)$. At $A=0$ all three pass through the point
\[
  O=(\phi_+,\phi_-,\chi,A,E)=(-1,1,0,0,0).
\]

\begin{lemma}[Classification on $E=0$]\label{lem:D4-curves}
Let $\mathfrak F$ be a differential field of characteristic zero, with
derivation $D_0$ and field of constants $\mathbb K\supseteq\C$, and let
$(\phi_+,\phi_-,\chi,A)\in\mathfrak F^4$ be a solution of the system $D_0$
restricted to $E=0$ with $P^{(0)}=0$. Then for some $N\in\{0,1,2\}$
\begin{equation}\label{eq:D4-curves}
  (\phi_+,\phi_-,\chi)=\mathbf h_N(A),\qquad D_0A=A(1+2A).
\end{equation}
\end{lemma}

\begin{proof}
On $E=0$ the polynomial $P^{(0)}$ is quadratic in $\chi$ with leading
coefficient $-1$. Put $\varrho_0=P^{(0)}$ and let $\varrho_{i+1}$ be the
remainder of $D_0\varrho_i$ after division by $\varrho_0$ with respect to
$\chi$ (so that $\chi^2$ and higher powers are removed), for $i\le2$.
Write $R_{ij}=\operatorname{Res}_\chi(\varrho_i,\varrho_j)$. For each of
the two directions $(\delta_1,\epsilon_1)=(2,3)$ and $(1,1)$ replace
$\phi_-,A$ by $\phi_-+\delta_1\phi_+$, $A+\epsilon_1\phi_+$, and eliminate
$\phi_+$ between $R_{12}$ and each of $R_{01}$, $R_{13}$, $R_{23}$. Up to nonzero constants, the
greatest common divisor of the three results is
\[
\begin{array}{c|l}
  (\delta_1,\epsilon_1) & \text{greatest common divisor}\\ \hline
  (2,3) & (4\phi_--A-9)(7\phi_--4A-9)^2(\phi_-+2A-9)^3\\
  (1,1) & (\phi_--2)(3\phi_--2A-4)^2(\phi_-+2A-4)^3
\end{array}
\]
where, in each row, $\phi_-$ and $A$ stand for the projected coordinates
$\phi_--\delta_1\phi_+$ and $A-\epsilon_1\phi_+$.

\emph{Constant exceptions.} Suppose that in some row both
$\phi_--\delta_1\phi_+=v_0$ and $A-\epsilon_1\phi_+=A_0$ are constants.
Substitute $\phi_-=\delta_1\phi_++v_0$, $A=\epsilon_1\phi_++A_0$ into
$(1+\delta_1)D_0A-\epsilon_1(D_0\phi_++D_0\phi_-)=0$. The result does
not contain $\chi$ and is a quadratic polynomial in $\phi_+$ with leading
coefficient $\epsilon_1(1+\delta_1+2\epsilon_1)\neq0$. Hence
$\phi_+,\phi_-,A$ are constants, and so is $\chi$, solved from
$D_0\phi_+=0$. Then $D_0A=0$ gives $A=0$ or $\phi_-=1-\phi_+$. After
elimination of $\chi$, the first branch has
$D_0\phi_-=-(\phi_++\phi_-)(2\phi_++\phi_--1)$ and the second
$D_0\phi_-=-\phi_+(2A+1)$. Substituting the four resulting subbranches
in turn into $D_0\chi$ and $P^{(0)}$, the univariate greatest common
divisors are $\phi_++1$, $1$, $A+\tfrac12$ and
$\phi_+(\phi_++1)(\phi_++\tfrac12)$; substituting back, each solution
belongs to \eqref{eq:D4-curves}.

\emph{General case.} Otherwise, in each row at least one coordinate of
the projected pair is not a constant, and hence is transcendental over
$\mathbb K$: an element $x$ algebraic over $\mathbb K$ is itself a
constant, since applying $D_0$ to its minimal polynomial $P$ over
$\mathbb K$ gives $P'(x)\,D_0x=0$ with $P'(x)\neq0$. Then the greatest common
divisor of that row vanishes at the projected point. Indeed, after
dividing by the greatest common divisor, the criterion of
Lemma~\ref{lem:A2-gcd}, with the transcendental coordinate as variable
of a rational function field, shows that the three remaining polynomials
are coprime and have no common root. Returning to the coordinates
$\phi_--\delta_1\phi_+$, $A-\epsilon_1\phi_+$, at least one linear factor
vanishes in each row; choose one factor $l_1$ from the first row and one
factor $l_2$ from the second. If they occupy the same column, solving
$l_1=l_2=D_0l_1=0$ gives \eqref{eq:D4-curves}, the columns corresponding
to $N=1,2,0$ in this order. If they occupy different columns,
$l_1=l_2=0$ expresses $\phi_-$ and $A$ as affine functions of $\phi_+$;
eliminating $\chi$ between $\varrho_0$ and each of $\varrho_1$,
$\varrho_2$, $D_0l_1$, $D_0l_2$ gives in each case the greatest common
divisor $\phi_++1$. Hence $\phi_+=-1$, $\phi_-=1$, $A=0$, and $D_0l_1=0$
gives $\chi=0$; this point lies on \eqref{eq:D4-curves}. All equalities
used hold in the field $\mathfrak F$, and the chosen linear factors may be
differentiated; no smoothness of the point is assumed.
\end{proof}

Thus the solutions with $E=0$ and $P^{(0)}=0$ lie on the principal
curves and satisfy $D_0A=A(1+2A)$, that is,
$D_0\bigl(A/(1+2A)\bigr)=A/(1+2A)$. The rest points of this equation
are $A=0$, which is the point $O$, and
$A=-\frac12$, where $A/(1+2A)$ has a pole. In this sense the point $O$
and the point with $A=-\frac12$ are the two ends of each principal
curve.

\parhead{Neighbouring orders}
Let $N\in\{0,1,2\}$ and write
\[
  \mathbf d=(d_1,d_2,d_3)=(\phi_+,\phi_-,\chi)-\mathbf h_N(A) .
\]
Assume that $\mathbf d$, $w$ and $E$ have positive order (so they tend to
zero), that $r,m$ are bounded, and that the residue of $A$ is
transcendental over the field of constants, or equal to $-1/2$ in the
computations below. Put
\[
  \widetilde P_i=D^i\widetilde P,\qquad
  \widetilde P_i^0=\widetilde P_i\big|_{\mathbf d=w=E=0};
\]
all $\widetilde P_i^0$ vanish. After translating by $\mathbf h_N$ in the
original coordinates, give $\mathbf d$ and $w$ formal degree one and $E$
formal degree two; the vector field respects this filtration, so
truncating before differentiating changes nothing. In the first $k_N$
rows $\widetilde P_0,\dots,\widetilde P_{k_N-1}$ take the linear
coefficients with respect to $\mathbf d$ in the columns listed below, and
let $M_N$ be their determinant:
\[
\begin{array}{c|c|c|l}
  N & k_N & \text{columns} & M_N\\ \hline
  0 & 2 & d_2,d_3 & -9(4A-1)A^2\\
  1 & 3 & d_1,d_2,d_3 & 2(28A^2-15A-3)A^7\\
  2 & 2 & d_2,d_3 & (2A-3)(6A+1)A^2
\end{array}
\]
Adding the row of linear coefficients of $\widetilde P_{k_N}$ and the
column formed by the full constraints $\widetilde P_0,\dots,\widetilde
P_{k_N}$ gives a determinant $R_N$. The determinants $M_N$ are used only
when the residue of $A$ is transcendental over the constants or equal to
$-1/2$; in this range they are invertible, since
$M_0(-\tfrac12)=\tfrac{27}4$, $M_1(-\tfrac12)=-\tfrac{23}{128}$ and
$M_2(-\tfrac12)=2$. If the residue of $A$ depends on $r$, we use below
that its limit as $r\to0$ is $-1/2$, so these denominators remain
invertible in that limit.

\begin{lemma}[Branch determinants]\label{lem:D4-branch}
In the situation just described the following hold.
\begin{enumerate}[label=\textup{(\alph*)}]
\item For $N=1$, solving the first three rows for $\mathbf d$ gives
  $\mathbf d=O(E,w)$. The determinant $R_1$ has no linear term, and the
  coefficient of $E$ in $R_1$ at $\mathbf d=w=0$ is
  \begin{equation}\label{eq:D4-R1}
    -24A^{12}(28A^3-157A^2-286A-83) .
  \end{equation}
\item For $N=0,2$ write $d_1=M_N\hat d$ and $w=M_N\hat w$, and solve the
  first two rows successively for $d_2,d_3$. Then $R_N$ has no linear
  term. After substitution of the solved linear terms, the coefficient
  of $\hat d^{\,2}$ in $R_2$ is
  \[
    -128(6A+1)(4A^3-6A^2-9A-2)(2A-3)^2A^{10}.
  \]
  For $N=0$ all quadratic terms vanish, including the term in $E$; after
  setting $E=\hat w=0$, solving for the quadratic terms of $d_2,d_3$ and
  substituting, the coefficient of $\hat d^{\,3}$ in $R_0$ is
  $148716(4A-1)^3A^{11}$.
\item For $N=0,2$: if $\ord w\ge\varepsilon$ and $\ord E\ge2\varepsilon$
  for some $\varepsilon>0$, then every component of $\mathbf d$ has order
  at least $\varepsilon$.
\end{enumerate}
\end{lemma}

\begin{proof}
Only finitely many coefficients are needed, since the linear matrices of
the rows that are solved are invertible; successive substitution and the
formal implicit function theorem give the same result. The determinants
and coefficients in (a) and (b) are computed from the truncated rows and
are verified by
certificate~\cert{sec07_nondegenerate/sec07_04_cancelling_poles}. For
(c), suppose some component of
$\mathbf d$ has order less than $\varepsilon$. The two solved linear
equations then force $d_1$ to have the smallest order, and the nonzero
pure-power term in $\hat d$ of (b) dominates $R_N$ alone, contradicting
$R_N=0$.
\end{proof}

\parhead{Part 3: homogeneous orbits from $O$}
In this part we study the homogeneous system $D_0$ of Part~2 near the
point
\[
  O=(\phi_+,\phi_-,\chi,A,E)=(-1,1,0,0,0).
\]
By a \emph{formal orbit from $O$} we mean a Puiseux solution of $D_0$ in
a parameter $t$ with $D_0t=t$ and constant term $O$; its coefficients
lie in an algebraically closed field $\mathbb K$ of characteristic zero,
which contains the residue of $m$ when $m$ occurs. Since they are
orbits of the homogeneous system, we also call formal orbits from $O$
\emph{homogeneous orbits}. The letter $t$ is
local to this part and to Part~5. The linearisation of $D_0$ at $O$, in the order
$(\phi_+,\phi_-,\chi,A,E)$, is
\[
  \begin{pmatrix}
    5/2&3/2&-1&3&1\\
    -1/2&1/2&1&-1&-1\\
    0&0&2&0&0\\
    0&0&0&1&0\\
    0&0&0&0&2
  \end{pmatrix}.
\]
Its eigenvalues are $1$ and $2$. Hence only integer powers of $t$ occur:
if a non-integer exponent occurred first, its vector coefficient would
have to be an eigenvector for that non-integer eigenvalue. We write
\[
\begin{gathered}
  \phi_+=-1+(\omega_1-a_1)t+\cdots,\qquad
  \phi_-=1+(-\omega_1-a_1)t+\cdots,\\
  A=a_1t+\cdots,\qquad \chi=z_2t^2+\cdots,\qquad E=e_2t^2+\cdots .
\end{gathered}
\]
At second order, $A$ is determined by $D_0A$; the second-order part of
$\phi_++\phi_-$ by $P^{(0)}$, whose linear coefficients in $\phi_+$ and
$\phi_-$ are both $-9/4$; then $\phi_+$ by $D_0\phi_+$, and hence
$\phi_-$. From the third order on, all coefficients are determined
uniquely by invertible linear matrices. Hence $\omega_1,a_1,z_2,e_2$
determine the whole orbit.

If $E\equiv0$, Lemma~\ref{lem:D4-curves} applies; in particular there is
no nonconstant orbit in $A=E=0$. Assume $E\not\equiv0$. Then
$D_0E=E(\phi_--\phi_+)$ forces $e_2\neq0$. Define
\begin{equation}\label{eq:D4-surface}
\begin{gathered}
  Q(A,E)=A^2(1+E)^2-2E(6A^2+4A+1),\qquad \omega^2=Q(A,E),\\
  \phi_+^f=E-1-A(1+E)+\omega,\qquad
  \phi_-^f=1-E-A(1+E)-\omega,\\
  \chi^f=A(1+E)\bigl(\omega+A(E-1)\bigr).
\end{gathered}
\end{equation}

\begin{lemma}[Homogeneous orbits]\label{lem:D4-orbit}
Every formal orbit from $O$ with $E\not\equiv0$ lies on the surface
\eqref{eq:D4-surface}, that is,
$(\phi_+,\phi_-,\chi)=(\phi_+^f,\phi_-^f,\chi^f)$ for a solution $\omega$
of $\omega^2=Q(A,E)$, and its second-order coefficients satisfy
$e_2=(a_1^2-\omega_1^2)/2$ and $z_2=a_1(\omega_1-a_1)$.
\end{lemma}

\begin{proof}
Substitute the orbit into $P^{(0)}$ and let $\mathfrak q_i$ be the
coefficient of $t^i$. We use the first nine of them; for instance
\[
\begin{aligned}
  3\mathfrak q_4={}&\omega_1^4-7\omega_1^3a_1+6\omega_1^2z_2
   +11\omega_1^2a_1^2-3\omega_1^2e_2-14\omega_1z_2a_1-5\omega_1a_1^3
   -7\omega_1a_1e_2\\
  &+5z_2^2+2z_2a_1^2+5z_2e_2+4a_1^2e_2-10e_2^2 .
\end{aligned}
\]
As shown before the lemma, the coefficients of the orbit are determined
recursively by linear equations;
certificate~\cert{sec07_nondegenerate/sec07_04_cancelling_poles}
verifies that the resulting truncation to order nine satisfies all five
equations to that order, and it verifies the divisibility and greatest
common divisor statements in (1) and~(2) below. All $\mathfrak q_i$
vanish on the orbit, so every resultant
$\operatorname{Res}_{z_2}(\mathfrak q_4,\mathfrak q_i)$ vanishes at its
coefficients (Lemma~\ref{lem:A2-resultant}).
\begin{enumerate}[label=(\arabic*)]
\item Each nonzero resultant $\operatorname{Res}_{z_2}(\mathfrak
  q_4,\mathfrak q_i)$, $5\le i\le9$, is divisible by
  $\omega_1^2-a_1^2+2e_2$. Eliminating $\omega_1$ between the first
  quotient and each of the others gives polynomials with greatest common
  divisor $e_2^5$. If $\omega_1^2-a_1^2+2e_2$ were nonzero, all quotients,
  and hence all these polynomials, would vanish at
  $(a_1,e_2)$, which is excluded by the homogeneity argument below.
  Hence $\omega_1^2-a_1^2+2e_2=0$.
\item Substituting $e_2=(a_1^2-\omega_1^2)/2$ in
  $\mathfrak q_4,\dots,\mathfrak q_9$, each becomes divisible by
  $\omega_1a_1-z_2-a_1^2$. Eliminating $z_2$ between the first quotient
  and each of the others gives polynomials with greatest common divisor
  $1$. If $\omega_1a_1-z_2-a_1^2$ were nonzero, these polynomials would
  vanish at $(\omega_1,a_1)$, which is again excluded below. Hence
  $z_2=a_1(\omega_1-a_1)$.
\end{enumerate}
Both conclusions rest on homogeneity, through Lemma~\ref{lem:A2-gcd}.
After the first elimination the polynomials are homogeneous for the
weights $1,2$ of $a_1,e_2$. If they vanish together at a point with
$e_2\neq0$, then, after division by a power of $\sqrt{e_2}$, the value
of $a_1/\sqrt{e_2}$ is a common root, a constant $\beta_0$. If
$\beta_0=0$, then $a_1$ is a common factor; otherwise
$a_1^2-\beta_0^2e_2$ is a common factor. Both contradict the greatest common divisor $e_2^5$. After the
second elimination the polynomials are homogeneous in $\omega_1,a_1$ in
the ordinary sense, and $e_2\neq0$ ensures $(\omega_1,a_1)\neq(0,0)$; a
common zero would therefore give a common linear factor, contradicting
the greatest common divisor $1$. The homogeneity of both eliminations is
verified by certificate~\cert{sec07_nondegenerate/sec07_04_cancelling_poles}.

Substituting \eqref{eq:D4-surface} directly gives
\[
  P^{(0)}=0,\qquad D_0A=A(1+2A)(1+E),\qquad D_0E=2E(1-E-\omega).
\]
Computing $D_0\omega$ from $\omega=\phi_+^f+1-E+A(1+E)$, one finds
$D_0(\omega^2-Q)\equiv0$ modulo $\omega^2-Q$, and the derivatives of
$\phi_+^f,\phi_-^f,\chi^f$ agree with the five-dimensional system. Near
$O$, that is, near $A=E=\omega=0$, the surface has coordinates
$(A,\omega)$, since
$\partial_EQ(0,0)=-2$, and on it $D_0A=A+O(2)$, $D_0\omega=\omega+O(2)$.
Hence for any $A=a_1t+\cdots$, $\omega=\omega_1t+\cdots$ there is a unique
formal orbit in the surface, and its second-order coefficients are
$e_2=(a_1^2-\omega_1^2)/2$ and $z_2=a_1(\omega_1-a_1)$. Since an orbit
from $O$ is determined by $(\omega_1,a_1,z_2,e_2)$, it coincides with the
orbit in the surface with the same $(a_1,\omega_1)$.
\end{proof}

We also need a transverse determinant, used to return from the
homogeneous orbit to the original system:
\[
  \mathcal J=\det\frac{\partial(\widetilde P,D\widetilde P,D^2\widetilde
  P,D^3\widetilde P)}{\partial(\phi_+,\phi_-,\chi,w)}
  \bigg|_{r=w=0,\ (\phi_+,\phi_-,\chi)=(\phi_+^f,\phi_-^f,\chi^f)} .
\]

\begin{lemma}[Transverse determinant]\label{lem:D4-jacobian}
On a formal orbit from $O$ with $E\not\equiv0$, if the residue of $m$ is
nonzero, then $\mathcal J\neq0$.
\end{lemma}

\begin{proof}
The derivatives are taken of the original polynomials. Since $r=0$ is
invariant, we may set $r=0$ beforehand; then $Dm=(m^2-ac)w$. The part of
order zero in $w$ of each row is independent of $m$, so the term
$Dm\,\partial_m$ does not contribute to the parts linear in $w$, and
each row is needed only up to first order in $w$. Finally the result is
reduced on \eqref{eq:D4-surface} using $\omega^2=Q$. For the weights
$\deg A=\deg\omega=1$, $\deg E=2$, its lowest degree is $13$. Along the
formal orbit we compute the coefficients of $t^{13}$ and $t^{14}$; this
requires only
\[
\begin{gathered}
  A=a_1t+2a_1^2t^2+\cdots,\qquad E=e_2t^2-2\omega_1e_2t^3+\cdots,\\
  \omega=\omega_1t+\bigl(-\tfrac12(\omega_1-a_1)(3\omega_1-a_1)-e_2
  +2a_1^2\bigr)t^2+\cdots .
\end{gathered}
\]
The two coefficients are $m$ times homogeneous polynomials in
$a_1,\omega_1$, and their greatest common divisor is, up to a nonzero
constant,
\begin{equation}\label{eq:D4-jacobian}
  m(a_1+\omega_1)^2(a_1-\omega_1)^3 .
\end{equation}
Binary homogeneous polynomials over an algebraically closed field split
into linear factors. Since $e_2=(a_1^2-\omega_1^2)/2\neq0$, we have
$a_1\neq\pm\omega_1$; so, if the residue of $m$ is nonzero, the two
coefficients have no common zero at $(a_1,\omega_1)$. Hence
$\mathcal J\neq0$ on the orbit.
\end{proof}

\parhead{Part 4: the first combined valuation}
By Lemma~\ref{lem:D4-bounded}, $-1\le\pi_-<1$. In this part we assume
$-1<\pi_-<1$ and put $\lambda=1+\pi_-\in(0,2)$. Then $A$ and $E$ have
positive order in $w$, and Lemma~\ref{lem:D4-curves}, applied to the
residues (with the derivation $-r\partial_r$ of
Lemma~\ref{lem:D4-coordinates}(c)), shows that the residue of
$(\phi_+,\phi_-,\chi,A,E)$ is $O$. The residues of $DA/A$ and $DE/E$ are
$1$ and $2$. Comparing coefficients, with $D\equiv-r\partial_r$ on
coefficients and $D(w^\lambda)\equiv\lambda w^\lambda$, gives
\begin{equation}\label{eq:D4-leading}
  A=A^\circ(z)\,r^{\lambda-1}w^\lambda+\cdots,\qquad
  E=E^\circ(z)\,r^{-\lambda}w^{2-\lambda}+\cdots,\qquad
  A^\circ E^\circ=\frac a8 ,
\end{equation}
the last identity by $w^2=8rAE/a$. We now expand the coefficients of the
$w$-series a second time, at $r=0$, with coefficient field
$\overline{\C(z)}$. The states are algebraic Puiseux series, their
$w$-exponents have a common denominator, and all $w$-coefficients lie in
one finite algebraic extension of $\C(r,z)$; so the $r$-exponents of the
second expansion also have a common denominator
(Corollary~\ref{cor:A3-denominators}, applied with $(X,Y)=(w,r)$). To a
monomial $w^ir^l$ we assign the
weight
\begin{equation}\label{eq:D4-weight}
  W_\alpha(i,l)=(1-\alpha)i+\alpha l,\qquad
  \alpha_*=\min\bigl(\lambda,1-\tfrac\lambda2\bigr)>0 .
\end{equation}
The weight $W_\alpha$ combines the orders in $w$ and in $r$. On series
whose weight is bounded below on the support, the least weight of a term
is $\alpha$ times the order of a valuation, namely the order in
$\varrho=r$ after the rearrangement of
Lemma~\ref{lem:A3-rearrangement} (first row of
Table~\ref{tab:A3-rearrangements}); we call this valuation the
\emph{first combined valuation}. Part~5 uses two further valuations
obtained in the same way from other weights. In this part the states
are $(\phi_+,\phi_-,\chi,A,E)$.

\begin{lemma}[First combined valuation]\label{lem:D4-first-valuation}
Assume $-1<\pi_-<1$. For $\alpha=\alpha_*$ the states have no terms of
negative weight, and their parts of weight zero form a nonconstant
formal orbit from $O$ in the sense of Part~3. Moreover $\lambda<2/3$.
\end{lemma}

\begin{proof}
Since the series may have infinite support, we take a minimum over
finitely many candidate terms: let $\alpha$ be the minimum of $i/(i-l)$
over all terms that actually occur, with nonzero
coefficient, in the five series and satisfy $i>0$, $l<0$,
$i-l\in\{1,2\}$. There are only finitely many candidates, since $i<2$
and the denominators are bounded. By \eqref{eq:D4-leading} the leading
term of $E$ is a candidate, and $\alpha\le\alpha_*$.

Suppose there are terms of negative weight $W_\alpha$. Let $i$ be the
smallest $w$-exponent at which such a term occurs, and $l$ the smallest
$r$-exponent at this level. Since the level $i=0$ consists of the
residue $O$, we have $i>0$, and then $l<0$. In the equations,
\[
  D=-r(1+E-2mw)\,\partial_r+\bigl((z^2-ac)w+2\iu rE\bigr)\partial_z
    -\phi_+w\,\partial_w .
\]
Hence the linear equation for the undetermined coefficient at this level
has $i-l$ on the left and the matrix of Part~3 on the right. All products
of known levels have nonnegative weight, because $r\partial_r$,
$\partial_z$ and $w\partial_w$ do not lower the weight and the
coefficients of \eqref{eq:D4-system1}--\eqref{eq:D4-system2} are regular
at $r=0$; the constant level is exactly $O$ and contains no $r$ or $z$.
Hence $i-l$ is an eigenvalue, $i-l\in\{1,2\}$, and since the weight is
negative, $i/(i-l)<\alpha$, contradicting the minimality of $\alpha$.

We may now rearrange the series by Lemma~\ref{lem:A3-rearrangement}
(first row of Table~\ref{tab:A3-rearrangements}). Put
$T=w^\alpha r^{\alpha-1}$. A series of
weight zero is a Puiseux series in $T$: a monomial $w^ir^l$ of weight
zero equals $T^{i/\alpha}$. The derivation of the weight-zero part is
$D_0$, and
\[
  \frac{D_0T}{T}=-\alpha\phi_++(1-\alpha)(1+E)
\]
takes the value $1$ at $T=0$. To change the parameter formally to
$t=T+\cdots$ with $D_0t=t$, integrate $(D_0T/T)^{-1}-1$ termwise with
respect to $dT/T$, exponentiate and multiply by $T$. The weight-zero
orbit obtained is nonconstant, because the minimal candidate term
actually occurs. If $\alpha<\alpha_*$, the first possible weight-zero
term of $A$ has $w$-exponent $i=\alpha$ and that of $E$ has $i=2\alpha$,
as the constant terms $1,2$ of $D_0A/A$ and $D_0E/E$ show. Both precede
the leading $w$-terms in \eqref{eq:D4-leading}, so neither occurs, and
the orbit lies in $A=E=0$, contradicting Lemma~\ref{lem:D4-curves}.
Hence $\alpha=\alpha_*$.

Suppose $\lambda\ge2/3$. Then $\alpha_*=1-\lambda/2$, and the weight-zero
part of $E$ is nonzero. By Lemma~\ref{lem:D4-orbit} the weight-zero part
lies on \eqref{eq:D4-surface}, and $\mathcal J\neq0$ by
Lemma~\ref{lem:D4-jacobian}, because the weight-zero part of $m$ is
$z\neq0$ (the weight of $r$ is $\alpha>0$). For the actual $A,E$ choose
the root of $\omega^2=Q(A,E)$ whose weight-zero part is the orbit. This
root exists in the rearranged Puiseux field by Lemma~\ref{lem:A3-sqrt}
(see Remark~\ref{rem:A3-first}), since $\omega$ is nonzero on the
orbit: if $\omega_1\neq0$ there is a linear term, and if $\omega_1=0$
the quadratic term in the expansion of $\omega$ in the proof of
Lemma~\ref{lem:D4-jacobian} is $a_1^2\neq0$, since
$e_2=a_1^2/2\neq0$. With the same $A,E,r,m$, the four polynomials
$\widetilde P,D\widetilde P,D^2\widetilde P,D^3\widetilde P$ have two
zeros in the variables $(\phi_+,\phi_-,\chi,w)$: the actual values, and
$(\phi_+^f,\phi_-^f,\chi^f,0)$. The latter is a zero because $w=0$ is
invariant, the five-dimensional system at $w=0$ does not involve $r,m$,
and it preserves \eqref{eq:D4-surface}. Writing the differences of each
polynomial at the two zeros as a matrix of divided differences times the
difference of the zeros, the residue of this $4\times4$ matrix is the
Jacobian $\mathcal J$, hence it is invertible. So the two zeros
coincide (Lemma~\ref{lem:A3-difference}), which forces $w=0$, a contradiction. (We compare zeros of four
polynomials; the second zero need not satisfy $w^2=8rAE/a$.) Hence
$\lambda<2/3$.
\end{proof}

\parhead{Part 5: two valuations leading to $A=-1/2$}
By Lemmas~\ref{lem:D4-bounded} and~\ref{lem:D4-first-valuation}, either
$\pi_-=-1$ or $0<\lambda=1+\pi_-<2/3$. In both cases we construct a new
valuation. Its value table involves the two polynomial solutions
$\mathbf Y_N^*(E)$, $N=0,2$, of the five-dimensional system given by
\begin{equation}\label{eq:D4-endpoints}
\begin{array}{c|cccc}
  N & \phi_+ & \phi_- & \chi & A\\ \hline
  0 & -1+2E & 2-E & 0 & -1/2\\
  2 & E & 1 & (E^2-1)/2 & -1/2
\end{array}
\end{equation}
They are obtained from \eqref{eq:D4-surface} with $A=-1/2$, where
$Q(-\frac12,E)=(1-E)^2/4$, and along them $D_0E=(3-N)E(1-E)$. Since
$\mathbf Y_N^*(0)=\bigl(\mathbf h_N(-\frac12),-\frac12\bigr)$, the
solution $\mathbf Y_N^*$ meets the hyperplane $E=0$ at the end
$A=-\frac12$ of the principal curve $N$, the end different from $O$. We
call $\mathbf Y_0^*$ and $\mathbf Y_2^*$ the two \emph{endpoints}, and
we say that a valuation is \emph{at the endpoint} $\mathbf Y_N^*$ if, as
in Lemma~\ref{lem:D4-two-valuations} below, the residue of
$(\phi_+,\phi_-,\chi,A)$ is $\mathbf Y_N^*$ evaluated at the residue of
$E$. We also
use the linearisation of the four equations for $(\phi_+,\phi_-,\chi,A)$
with respect to these four variables, at $E=0$ and at the point
$\mathbf Y_N^*(0)$. By direct differentiation of \eqref{eq:D4-system2},
its characteristic polynomials are
\begin{equation}\label{eq:D4-charpoly}
  (\zeta+1)(\zeta-1)^3\quad(N=0),\qquad \zeta(\zeta+1)^3\quad(N=2).
\end{equation}
For $N=0$ the vector $(0,-2,0,1)$, the tangent vector of the principal
curve $N=0$, has eigenvalue $-1$; this can also be seen by
differentiating along \eqref{eq:D4-curves}.

\begin{lemma}[Valuations at the endpoints]\label{lem:D4-two-valuations}
Assume $\pi_-=-1$ or $0<\lambda<2/3$. Then there is a valuation, on a
field of rearranged series containing the states, in which $r$ and $w$
have positive order, $E$ has order zero and its residue is
transcendental over $\overline{\C(z)}$, the residue of $m$ is $z$, and
for $N=0$ or $N=2$ the residue of $(\phi_+,\phi_-,\chi,A)$ is
$\mathbf Y_N^*$ evaluated at the residue of $E$, as in
\eqref{eq:D4-endpoints}.
\end{lemma}

\begin{proof}
Write $\mathbf Y=(\phi_+,\phi_-,\chi,A)$.

\emph{Case $\pi_-=-1$.}
Here $E$ has $w$-order $2$, and the residue $A_0$ of $A$ is nonzero. By
Lemma~\ref{lem:D4-curves} and the action of $D$ on residues,
\[
  -r\partial_rA_0=A_0(1+2A_0),\qquad A_0=\frac1{c_*(z)r-2},
\]
where the case $c_*(z)=0$ is included. If $N=1$, the first three rows of
Part~2 give $\mathbf d=O(w)$, and the coefficient of $w$ is regular at
$r=0$: the solution only divides by $M_1(A_0)$, and all other
coefficients are polynomials in $r,m$. Hence, in the coefficient of
$R_1$ at the level $w^2$, only \eqref{eq:D4-R1} multiplied by
$a/(8rA_0)$, coming from $E=aw^2/(8rA)$, can produce a pole at $r=0$.
It does produce one, since the value of \eqref{eq:D4-R1} at $A=-1/2$ is
$-207/2048\neq0$; but $R_1=0$, a contradiction. So $N=0$ or $N=2$, and
Lemma~\ref{lem:D4-branch}(c) gives $\mathbf d=O(w)$.

Expand all $w$-coefficients at $r=0$, and use instead the weight
\[
  W(w^ir^l)=i+2l,\qquad E_*=-\frac{aw^2}{4r}
\]
(second row of Table~\ref{tab:A3-rearrangements}); $E_*$ has weight
zero. Put $\mathbf G=\mathbf Y-\mathbf Y_N^*(E_*)$. We
show that all terms of $\mathbf G$ have positive weight. At $w$-order
zero, $\mathbf G=O(r)$. Moreover $E=-E_*/(2A)$, and $1/A_0$ is regular
at $r=0$. Suppose that $i>0$ is the first $w$-exponent at which a term of
nonpositive weight occurs, and let $l$ be the smallest $r$-exponent at
this level; then $l\le-i/2$.

Substitute $\mathbf Y=\mathbf Y_N^*(E_*)+\mathbf G$ and expand, using
$E=-E_*/(2A)$ and $DE_*/E_*=1+E-2mw-2\phi_+$. The terms produced purely
by $\mathbf Y_N^*(E_*)$, after the explicit factors $w$ are set to zero,
cancel completely, because $\phi_++\phi_-=1+E$ in
\eqref{eq:D4-endpoints} and $\mathbf Y_N^*$ is an exact solution of the
homogeneous system. All lower $w$-levels of $\mathbf G$, their
derivatives by $r\partial_r$, $\partial_z$, $w\partial_w$, and the
explicit factors $w$ have positive weight. Although $E_*$ has weight
zero, it contains $w^2$, so its products with the level being determined
do not affect the current level. Thus the coefficient at $w^ir^l$ is an
eigenvector of the linearisation \eqref{eq:D4-charpoly} with eigenvalue
\[
  -l-i\,\phi^*_{N,+}(0),
\]
where $\phi^*_{N,+}$ is the first component of $\mathbf Y_N^*$. More
precisely: in the linear coefficient matrix of the current $w$-level,
the corrections involving $\mathbf G|_{w=0}=O(r)$ do not affect the
smallest $r$-exponent; $-r\partial_r$ contributes $-l$,
$-\phi_+w\partial_w$ contributes $-i\,\phi^*_{N,+}(0)$, and $Dz$ has no
term of $w$-order zero.

For $N=2$ this eigenvalue is at least $i/2>0$, which is impossible by
\eqref{eq:D4-charpoly}. For $N=0$ and $i\ge1$ it is at least $3i/2>1$,
again impossible. For $N=0$ and $i<1$, the relation $\mathbf d=O(w)$
allows only the tangent vector $(0,-2,0,1)$ of \eqref{eq:D4-curves} at
this level, whose eigenvalue is $-1$; a contradiction once more. Hence
$\mathbf G$ has positive weight. In particular the weight-zero part of
$E$ is exactly $E_*$, a formal monomial independent of the coefficient
field, and \eqref{eq:D4-endpoints} holds for the residues.

\emph{Case $0<\lambda<2/3$.}
Take $\alpha=\lambda$ in Part~4 (so $\alpha=\alpha_*$). Then the
weight-zero part of $A$ is nonzero and that of $E$ is zero. By
Lemma~\ref{lem:D4-curves} there are $N$ and $A_0$, where $A_0$ is a
nonconstant series in $T$ with initial term $A^\circ(z)T$. Put
\[
  \delta=\frac2\lambda-3>0 .
\]
Write $w=T^{1/\lambda}r^{(1-\lambda)/\lambda}$ and rearrange in $r$. By
Lemma~\ref{lem:D4-first-valuation} (for $\alpha=\lambda$ the states have
no terms of negative weight \eqref{eq:D4-weight}), the common
denominators and Lemma~\ref{lem:A3-rearrangement}, the result is a
Puiseux series in $r$ whose coefficients are Puiseux series in $T$. The $r$-orders are
\begin{equation}\label{eq:D4-orders}
  \ord_rw=\frac{\delta+1}2,\qquad \ord_rE=\delta,\qquad
  [r^\delta]E=\frac{aT^{2/\lambda}}{8A_0}.
\end{equation}
If $N=1$, the first three rows give $\mathbf d=O(w,E)$. Since the
$r$-order of $w^2$ is strictly larger than that of $E$, the leading term
of $R_1$ is \eqref{eq:D4-R1} times $E$, which is nonzero; a
contradiction. Hence $N=0$ or $2$, and by Lemma~\ref{lem:D4-branch}(c)
\begin{equation}\label{eq:D4-deviation}
  (\phi_+,\phi_-,\chi)-\mathbf h_N(A)=O(r^{\delta/2}).
\end{equation}

We now use $r,z,t$ as independent variables, where
\[
  \sigma_N=\delta+3-N,\qquad t=\Bigl(\frac{r^\delta}E\Bigr)^{1/\sigma_N},
  \qquad E=r^\delta t^{-\sigma_N};
\]
this $t$ is unrelated to the parameter of Part~3. By
\eqref{eq:D4-orders}, the $r$-order-zero term of $t$, as a series in
$T$, has the nonzero order $(1-2/\lambda)/\sigma_N$, so $T$ can be
solved for formally (Lemma~\ref{lem:A3-parameter}(a),(b)): take a suitable root of the reciprocal of this
term, so that it has a nonzero linear term, and then proceed recursively
in the positive powers of $r$; the derivatives by which one divides are
nonzero. This change of variables preserves $r$-orders, so
\eqref{eq:D4-orders} and \eqref{eq:D4-deviation} remain valid. Since $E$
has positive order as a series in $w$, $t$ is transcendental over
$\C(r,z)$, and all states are algebraic over $\C(r,z,t)$; hence after
rearrangement all $r$-coefficients lie in one finite algebraic
extension of $\C(z,t)$ (Lemma~\ref{lem:A3-parameter}(c)).

In the residue field of $r$, Lemma~\ref{lem:D4-curves} and
$Dt/t=(\delta\,Dr/r-DE/E)/\sigma_N$ give
\begin{equation}\label{eq:D4-t}
\begin{gathered}
  DA_0=A_0(1+2A_0),\qquad
  D\log t=-\frac{\delta+2+2(N-1)A_0}{\sigma_N},\\
  t=c_\sharp(z)\,(1+2A_0)\,A_0^{-(\delta+2)/\sigma_N}.
\end{gathered}
\end{equation}
For the last identity raise it to an integer power; differentiation then
shows that the corresponding ratio is constant. Since $A_0$ is
nonconstant, $D$ is a nonzero derivation of $\overline{\C(z)}(A_0)$ in
one variable, and algebraic extensions add no transcendental constants;
hence $0\neq c_\sharp(z)\in\overline{\C(z)}$. Expand each
$r$-coefficient a second time, as a Puiseux series above $A_0=-1/2$;
this uses a new embedding of the same finite algebraic extension
(Lemma~\ref{lem:A3-parameter}(d) and Remark~\ref{rem:A3-reembedding}). By \eqref{eq:D4-t}, $t$ is $A_0+\frac12$
times a unit, so $t$ may serve as parameter and $A_0+\frac12=O(t)$.

To a monomial $r^lt^i$ assign the weight
\[
  W=l+\vartheta i,\qquad \vartheta=\frac\delta{\sigma_N}\in(0,1)
\]
(third row of Table~\ref{tab:A3-rearrangements}).
Now $E=r^\delta t^{-\sigma_N}$ is a monomial of weight zero. Put
$\mathbf G=\mathbf Y-\mathbf Y_N^*(E)$; its $r$-order-zero part is
$O(t)$. We have
\[
  w=\mathrm{const}\cdot r^{(\delta+1)/2}t^{-\sigma_N/2}\sqrt A,\qquad
  D=\frac{Dr}r\,r\partial_r+\frac{Dt}t\,t\partial_t+Dz\,\partial_z .
\]
The explicit monomial in $w$ has weight $1/2$, and $\sqrt A$ can be
expanded about $A_0$ level by level in $r$.

Suppose that $l>0$ is the first $r$-level at which $\mathbf G$ has a
term of nonpositive weight, and let $i$ be the smallest $t$-exponent at
this level. As in the case $\pi_-=-1$, after the exact solution is
subtracted, the terms with an explicit factor $w$ have positive weight,
and the terms produced purely by the exact solution without explicit $w$
cancel. $E$ contains positive powers of $r$ and does not affect the
linear matrix of the current level. Both $Dr/r$ and $Dt/t$ have leading
term $-1$ at $r=t=0$, and $Dz$ vanishes at $r=0$. The undetermined
coefficient in $Dt/t$ multiplies $t\partial_t(\mathbf G|_{r=0})=O(t)$
and does not affect the smallest $t$-exponent of this level. Hence
\eqref{eq:D4-charpoly} must have the eigenvalue
\[
  -l-i\ \ge\ l\Bigl(\frac1\vartheta-1\Bigr)=\frac{l(3-N)}\delta>0 .
\]
For $N=2$ there is no positive eigenvalue. For $N=0$ and $l\ge\delta/2$
the right-hand side is at least $3/2$, which is impossible; for
$l<\delta/2$, \eqref{eq:D4-deviation} allows only the tangent vector
$(0,-2,0,1)$, whose eigenvalue is $-1$. This contradiction shows that
$\mathbf G$ has positive weight throughout; $w$ has weight $1/2$, and
\eqref{eq:D4-endpoints} holds for the residues.

\emph{Justification of the inductions.} Both inductions use only
identities between coefficients. The supports have bounded denominators;
after rearrangement by the new weight
(Lemma~\ref{lem:A3-rearrangement}), each coefficient of fixed weight is
a formal Laurent or Puiseux series, and since the outer exponents are
bounded below, a product has only finitely many contributions at any
given pair of exponents. The weight bounds themselves are proved in the
original arrangement, as explained in Remark~\ref{rem:A3-support}.
Under the new valuation $D$ does not lower the weight, because the
logarithmic derivatives and $Dz$ have no terms of negative weight.
Hence residues may be differentiated
(Corollary~\ref{cor:A3-residue}).
\end{proof}

\parhead{Part 6: the common contradiction at the two endpoints}
We are in the situation of Lemma~\ref{lem:D4-two-valuations}: $r$ and $w$
have positive weight, the residue of $E$ is a monomial of weight zero
transcendental over $\overline{\C(z)}$, and the residue of $m$ is $z$. In
the coefficients of the formulas of this part we keep the letters $E$ and
$m$ for these residues. Put $\eta=A+\frac12$, which has positive weight.
Choose the branch of $\omega$ in \eqref{eq:D4-surface} that agrees with
\eqref{eq:D4-endpoints}; since $Q(-\frac12,E)=(1-E)^2/4$ is a unit, this
gives a regular formal solution in $\eta$. Write
\[
  (\phi_+,\phi_-,\chi)=(\phi_+^f,\phi_-^f,\chi^f)+\mathbf c .
\]
The constraints $\widetilde P,D\widetilde P,D^2\widetilde P,D^3\widetilde
P$ vanish identically at $\mathbf c=w=0$, for all nearby $A,E$. Since
$r=aw^2/(8AE)$, we may set $r=0$ in these constraints when computing
truncations of second order, because their terms of order zero in $w$
do not depend on $r$.

\begin{lemma}[Endpoint obstruction]\label{lem:D4-endpoint}
The situation of Lemma~\ref{lem:D4-two-valuations} is impossible.
\end{lemma}

\begin{proof}
The truncations below are valid for any positive orders of $\eta$ and
$w$, by Lemma~\ref{lem:A3-truncation} (see
Remark~\ref{rem:A3-endpoints}).

\emph{Step 1: linear part.} Take the columns of linear coefficients of
the four constraints with respect to $\mathbf c$, evaluated at
$\eta=w=\mathbf c=0$. The $3\times3$ determinants of the first three rows
are
\[
\begin{array}{c|l}
  N & \Delta_N\\ \hline
  0 & \tfrac{1215}{2}\,(E+1)E^2(E-1)^6\\
  2 & -\tfrac92\,(E+1)(3E^2+2E+3)E^2(E-1)^4
\end{array}
\]
They are nonzero, so $\mathbf c=O(w)$, and the terms linear in $w$ give
\[
  \mathbf c=w\,\boldsymbol\pi_N+O(w\eta,w^2),
\]
where
\[
\begin{aligned}
  \boldsymbol\pi_0&=\Bigl(\frac m5-3\iu q+\iu Kq,\ \
    \frac m5+3\iu q-\iu Kq,\ \
    \frac{(1-E)m}2+(1+E)\iu\Bigl(q-\frac{Kq}2\Bigr)\Bigr),\\
  \boldsymbol\pi_2&=\Bigl(-\frac{2m}3,\ -\frac{2m}3,\ -\frac{(1+E)\iu q}2\Bigr).
\end{aligned}
\]
These are obtained directly from polynomial differences, since the
linear coefficient matrix has a unit determinant and $\mathbf c=0$ is an
exact solution at $w=0$ (Lemma~\ref{lem:A3-truncation}(b)).

\emph{Step 2: the quadratic obstruction.} Form the determinant of the
three columns above together with a fourth column consisting of the four
complete constraints. To compute its quadratic coefficients we
substitute $\mathbf c=w\boldsymbol\pi_N$; the undetermined quadratic
corrections lie in the linear columns and cancel in the determinant.
Since there is an exact solution at $w=0$ for every nearby $A$, this
determinant, evaluated at the actual solution, can be written as
\begin{equation}\label{eq:D4-truncation}
  0=w\bigl(R_\eta\,\eta+R_w\,w+O(\eta^2,w\eta,w^2)\bigr)
\end{equation}
(Lemma~\ref{lem:A3-truncation}(c)); here $R_\eta$ and $R_w$ denote the
coefficients of $w\eta$ and $w^2$.
For the coefficients of $w\eta$ and $w^2$ the first-order truncation of
\eqref{eq:D4-surface} in $\eta$ suffices; it may be replaced by the
following polynomials, which agree with \eqref{eq:D4-surface} modulo
$\eta^2$:
\[
\begin{array}{c|ccc}
  N & \phi_+^f & \phi_-^f & \chi^f\\ \hline
  0 & E-1-2AE & 1-2A-E & 0\\
  2 & E-1-2A & 1-2AE-E & 2A^2(E^2-1)
\end{array}
\]
The cross coefficients are
\[
\begin{array}{c|l}
  N & R_\eta\\ \hline
  0 & -3402\,(13E^2+14E+13)\,mE^3(E+1)^3(E-1)^6\\
  2 & -\tfrac{513}{2}\,mE^3(E+1)^3(E-1)^8
\end{array}
\]
Both are units. Hence $\eta=O(w)$, and the residue of $\eta/w$ is
$\mathcal Y=-R_w/R_\eta$ (Lemma~\ref{lem:A3-truncation}(d)).

\emph{Step 3: a differential equation for $\mathcal Y$.} On the surface,
$\phi_+^f+\phi_-^f=-2A(1+E)$. Hence, by \eqref{eq:D4-system1},
\[
  D\eta=-(1+E)\eta+b_Nmw+O(\eta^2,\eta w,w^2),\qquad
  b_Nm=m+\tfrac12(\pi_{N,1}+\pi_{N,2}),
\]
where $\pi_{N,1},\pi_{N,2}$ are the first two components of
$\boldsymbol\pi_N$. Computing the residue of $D(\eta/w)$ with
$Dw/w=-\phi_+$ gives
\[
  (3-N)E(1-E)\,\partial_E\mathcal Y=b_Nm-g_N\mathcal Y,\qquad
  (b_0,g_0)=\bigl(\tfrac65,\,2-E\bigr),\qquad (b_2,g_2)=\bigl(\tfrac13,\,1\bigr).
\]
Here $DE=(3-N)E(1-E)$ and $Dm=0$ hold for residues, and $\mathcal Y$ is a
rational function of $E$ and $m$.

\emph{Step 4: the polynomial identity.} Put $\hat R_\eta=R_\eta/m$,
which does not depend on $m$, and $\hat R_w=[m^2]R_w$. Since $R_w$ is a
polynomial in $m$, $\mathcal Y=-R_w/(\hat R_\eta m)$ is a Laurent
polynomial in $m$ over $\C(E)$, and its coefficient of $m^1$ is
$-\hat R_w/\hat R_\eta$. The residue $z$ of $m$ and
$E$ are algebraically independent, so we may compare coefficients of
powers of $m$ in the differential equation of Step~3. Comparing the
coefficients of $m^1$ and multiplying by $\hat R_\eta^2$ (equivalently:
multiplying by $\hat R_\eta^2m$ and comparing the coefficients of $m^2$)
gives
\begin{equation}\label{eq:D4-ode-identity}
  (3-N)E(1-E)\bigl(\hat R_w\hat R_\eta'-\hat R_\eta\hat R_w'\bigr)
  -b_N\hat R_\eta^2-g_N\hat R_w\hat R_\eta=0,
\end{equation}
where the prime denotes $\partial_E$. Only the coefficient $\hat R_w$
of $R_w$ enters. Since $z$ and $E$ are algebraically independent,
\eqref{eq:D4-ode-identity} is a polynomial identity in $E$. Divide it by
$E^6(1+E)^2(E-1)^{12}$, and multiply by $5/1240029$ if $N=0$ and by
$-4/[1539(3E^2+2E+3)]$ if $N=2$. The coefficients of the three lowest
terms $1,E,E^2$ are then the three rows of the matrix
\[
  \begin{pmatrix}
    20800&6630&46540\\
    -286150&157110&656543\\
    51400&-371460&-1250684
  \end{pmatrix}\quad(N=0),\qquad
  \begin{pmatrix}
    36&33&57\\
    -180&-246&-312\\
    -36&111&-139
  \end{pmatrix}\quad(N=2),
\]
multiplied by the column vector
\[
  \Bigl(\frac{c\,FI}a+cq-c\,Kq-Kh,\ \ h,\ \ 1\Bigr)^{\T};
\]
here $FI$ and $Kh$ are the values on $\gamma$ of the basic functions
$F(I)$ and $K(h)$, with $K$ the frame field. The determinants of the two
matrices are $3407627410200000$ and $379080$, both nonzero. Hence the
column vector vanishes, which is absurd because its last entry is $1$.
\end{proof}

\begin{proof}[Proof of Theorem~\textup{\ref{thm:D4-main}}]
Suppose that $\mathbb L$ is not algebraic over $\C(r,m)$. By the
reduction at the beginning of this subsection there is a complex
cancelling pole, $j\sim\iu y$, to which Parts~1--6 apply. By
Lemma~\ref{lem:D4-bounded}, $-1\le\pi_-<1$. If $-1<\pi_-<1$, then
$\lambda=1+\pi_-<2/3$ by Lemma~\ref{lem:D4-first-valuation}. Hence
$\pi_-=-1$ or $0<\lambda<2/3$, and Lemma~\ref{lem:D4-two-valuations}
produces a valuation that Lemma~\ref{lem:D4-endpoint} shows to be
impossible. Hence there are no complex cancelling poles, and
$\mathbb L$ is algebraic over $\C(r,m)$. The basic constants are kept
throughout as they occur in the axis equations; apart from $a\neq0$, no
condition of general position is imposed.
\end{proof}

\parhead{Certificate}
Certificate~\cert{sec07_nondegenerate/sec07_04_cancelling_poles}
verifies the following facts used in this subsection, in exact rational
polynomial arithmetic with $\iu^2=-1$ and without numerical
specialisation; we list them in the order of the proof:
\begin{itemize}
\item Part~1: the inequality $l_3\ge2\delta_0$ for every monomial in the
  computation of $\Phi_\pm,\Phi_\chi,\widetilde P$; the top-weight parts
  used in Lemma~\ref{lem:D4-bounded}, including the residues $-d_*^2$
  and $-\frac12d_*^2(d_*+1)$; the coefficients of $A^1$ in the exclusion
  of $\pi_-<-1$;
\item Part~2: that at $w=0$ the system involves only
  $\phi_\pm,\chi,A,E$; the remainders $\varrho_i$, the resultants
  $R_{ij}$, the projections and the greatest common divisors in the proof
  of Lemma~\ref{lem:D4-curves}, including the constant exceptions; the
  branch rows, the determinants $M_N$, the coefficient
  \eqref{eq:D4-R1} and the coefficients in Lemma~\ref{lem:D4-branch}(b);
\item Part~3: the linearisation at $O$; the orbit coefficients up to
  order nine and the fact that they satisfy all five equations to this
  order; the two divisions and the greatest common divisors $e_2^5$ and
  $1$, together with the homogeneity of the eliminations; the identities
  on the surface \eqref{eq:D4-surface}; and the greatest common divisor
  \eqref{eq:D4-jacobian};
\item Part~5: the characteristic polynomials \eqref{eq:D4-charpoly};
\item Part~6: the determinants $\Delta_N$, the vectors
  $\boldsymbol\pi_N$, the form \eqref{eq:D4-truncation} of the
  truncated determinant, the coefficients $R_\eta$, and the two
  $3\times3$ matrices with their determinants.
\end{itemize}


\subsection{Poles of \texorpdfstring{$j$}{j}, and poles of \texorpdfstring{$y$}{y} of order above one half}\label{sec:D5}

Sections~\ref{sec:D5}--\ref{sec:D-conclusion} complete the reduction of
the transcendence degree begun in Sections~\ref{sec:D1}--\ref{sec:D4}. We
show that on every open arc of $\gamma$ on which the strain modulus
$S=j^2+y^2$ (Section~\ref{sec:D1}) has no zero, the functions $r$ and
$m$ are algebraically dependent. Since the state field of such an arc is
algebraic over $\C(r,m)$ (Theorem~\ref{thm:D4-main}), it follows that the
state field has transcendence degree at most one; this is
Theorem~\ref{thm:D8-trdeg} in Section~\ref{sec:D-conclusion}. The proof
uses the axis equations of Proposition~\ref{prop:D1-axis-equations} and
the algebraic tools of Section~\ref{sec:algebra}. Theorem~\ref{thm:D8-trdeg}
is used in Section~\ref{sec:nondeg-curves}. Lemma~\ref{lem:D8-c-zero},
which does not depend on the hypothesis made in
Sections~\ref{sec:D5}--\ref{sec:D8}, is used in Section~\ref{sec:E5}.

The proof is by contradiction. If $r$ and $m$ were algebraically
independent, the state field could be embedded into a field of Puiseux
series in $r$ whose coefficients are algebraic functions of $m$.
Informally, the curvature $\kappa=(a/r)^{1/2}$ tends to infinity while
$m$ remains a free parameter. In such an expansion the axis polynomials
$\mathcal P,\mathcal H,\mathcal C_U$ vanish identically. We classify the
expansions by the pole orders of $j$ and $y$ at $r=0$. In each case the
comparison of leading terms gives equations for the leading coefficients,
which are algebraic functions of $m$; in
Sections~\ref{sec:D6}--\ref{sec:D8} these coefficients are expanded a
second time, at $m=\infty$. Each case ends in a
contradiction of one of three kinds: a leading coefficient that must
vanish but does not, a polynomial system without solution, or, in one
case, a non-real value of the real structure constant $h$. In this
subsection we show that a pole of $j$, or a pole
of $y$ of order larger than $\frac12$, forces $j^2\sim-f/4$ with $y$
bounded; this case is excluded in Section~\ref{sec:D6}. Bounded $j$
with $y$ of pole order less than $\frac12$ is excluded in
Section~\ref{sec:D7}, and bounded $j$ with $y$ of pole order exactly
$\frac12$ in Section~\ref{sec:D8}. Section~\ref{sec:D-conclusion}
assembles the cases.

\parhead{Standing assumptions}
Throughout Sections~\ref{sec:D5}--\ref{sec:D8} we assume $a_0\neq0$ and
fix an open arc $\mathcal I\subset\gamma$ on which $S$ has no zero. By
Proposition~\ref{prop:D1-axis-equations}(b) the axis states are
real-analytic on $\mathcal I$. We write $\mathbb L$ for the state field
of $\mathcal I$ (Definition~\ref{def:D1-state-field}), that is, the
field generated over $\C$ by the germs of the axis states at a point of
$\mathcal I$; it is a differential field with the derivation $e=d/ds$.
By Theorem~\ref{thm:D4-main}, $\mathbb L$ is algebraic over $\C(r,m)$.

\begin{hypothesis}\label{hyp:D5-independent}
The functions $r$ and $m$ are algebraically independent over $\C$.
\end{hypothesis}

Hypothesis~\ref{hyp:D5-independent} is assumed in
Sections~\ref{sec:D5}--\ref{sec:D8} and refuted in
Section~\ref{sec:D-conclusion}. Under it, $\mathbb L$ is a finitely
generated algebraic, hence finite, extension of $\C(r,m)$. Let
$\Bbbk$ be an algebraic closure of $\C(m)$ (in
Sections~\ref{sec:D5}--\ref{sec:D8} this letter does not denote the
field of Section~\ref{sec:D4}) and
$\PuiseuxField{\Bbbk}{r}=\bigcup_{N\ge1}\Bbbk((r^{1/N}))$ the field of
Puiseux series. By Lemma~\ref{lem:A2-puiseux}(b), applied with $x=r$,
$d=1$ and $t_1=m$, there is a field embedding
$\mathbb L\hookrightarrow\PuiseuxField{\Bbbk}{r}$ which is the identity
on $\C(r,m)$. We fix such an embedding and identify every element of
$\mathbb L$ with its image; finitely many elements have a common
denominator $N$ of exponents. The embedding is the identity on $\C$, so
the values on $\gamma$ of basic functions keep their given real values;
leading coefficients of other elements may be non-real. Every
comparison of orders in Sections~\ref{sec:D5}--\ref{sec:D8} concerns
identities in $\PuiseuxField{\Bbbk}{r}$; no limit in physical space is
taken.

\parhead{Notation for Sections~\ref{sec:D5}--\ref{sec:D8}}
\begin{itemize}
\item $D=e$ is the derivation of $\mathbb L$; we also write $g'=Dg$,
  and $j_i=D^ij$, $y_i=D^iy$ ($i\ge0$).
\item $f=a/r=\kappa^2$, $\eta=1/f=r/a$ and $D_0=(m^2-ac)\,d/dm$. On
  $\gamma$ we have $ea=0$ and $G=0$ (Lemma~\ref{lem:D1-axis-values}(a)),
  so the formulas \eqref{eq:D1-derivatives} for $er$ and $em$ read
  \begin{equation}\label{eq:D5-derivation}
  \begin{gathered}
    Dr=2(m-j)\,r,\qquad D\eta=2(m-j)\,\eta,\\
    Dm=m^2-ac+2ry-r^2=m^2-ac+2a\eta y-a^2\eta^2 .
  \end{gathered}
  \end{equation}
\item $p_*=f+2(j^2+y^2)-\tfrac12q^2-L$ is the restriction to $\gamma$ of
  the function $p_*=U\log\kappa$ of Section~\ref{sec:D1}.
\item $a,c,h,q$ are the values on $\gamma$ of the structure functions of
  Lemma~\ref{lem:D1-structure}, and $I=Fa/a$. For a basic function $T$
  and $V\in\{F,K\}$ we write $VT$ for the value on $\gamma$ of the
  derivative of $T$ along $V$; thus $Kc$, $K^2c=K(Kc)$, $Kq$, $K^2q$,
  $Kh$, $Fh$, $FI=F(I)$ and $F^2q=F(Fq)$ are real constants (they are
  among the basic constants \eqref{eq:D1-constants}). We put
  \[
    \mathcal K=Kh-c\,\bigl(q-Kq+FI/a\bigr).
  \]
\item For $g\in\PuiseuxField{\Bbbk}{r}$ let $\pi(g)=-\ord_r g$ be its
  pole order, with $\pi(0)=-\infty$; for a nonzero constant
  $\pi=0$. We write $\pi_j=\pi(j)$, $\pi_y=\pi(y)$, and, for
  $\sigma\in\mathbb Q$, $[r^{\sigma}]g$ for the coefficient of
  $r^{\sigma}$ in $g$. We write $g\sim g_1$ if $\pi(g-g_1)<\pi(g_1)$.
  For $\pi(g)\le0$, $(g)_0=[r^0]g\in\Bbbk$ is the constant term. In
  Section~\ref{sec:D5}, where only pole orders are compared, ``order''
  means pole order: a term $g_\sigma r^{-\sigma}$ has order $\sigma$, and
  $[r^{-\sigma}]g$ is the coefficient of order $\sigma$ of $g$.
\item \emph{Second valuation.} When coefficients in $\Bbbk$ are studied
  at $m=\infty$, we fix once and for all an embedding of the countably
  many coefficients involved into Puiseux series in $1/m$, as allowed
  by Lemma~\ref{lem:A2-reparam}(b). All statements at $m=\infty$ refer
  to this one branch, except in Lemmas~\ref{lem:D7-constant}
  and~\ref{lem:D8-w-constant}, where all branches of an element of
  $\Bbbk$ over a point of the projective $m$-line are considered
  explicitly; the rules of Remark~\ref{rem:A2-double} apply. For
  $g\in\Bbbk$, $\deg_mg$ is its pole order at $m=\infty$
  ($\deg_m0=-\infty$) and, if $\deg_mg\le0$, $\lim g$ is its constant
  term.
\item \emph{Parts of top weight.} When weights are assigned to the
  variables of a polynomial, its part of top weight (briefly, its top
  part) is the sum of its monomials of largest weight; the part of top
  degree in $m$ of an element of $\Bbbk$, or of a series with
  coefficients in $\Bbbk$, is defined in the same way with $\deg_m$.
\end{itemize}

\begin{lemma}[The axis polynomials]\label{lem:D5-polynomials}
There are Laurent polynomials $\mathcal P,\mathcal H,\mathcal C_U$ in $r$,
with coefficients that are polynomials in $m$, $j_0,j_1,\dots$,
$y_0,y_1,\dots$ and the constants of the notation above, such that
\[
  \mathcal P=\mathcal H=\mathcal C_U=0\quad\text{in }\mathbb L .
\]
They are obtained from the axis polynomials $\mathcal P$ and $\mathcal
H$ and from the polynomial $\mathcal C_U$ of
Proposition~\ref{prop:D1-axis-equations} (the restriction to $\gamma$ of
$U\mathcal P$, in which the solved values of $eX,eY$ are not
substituted, so that nothing is divided by $S$) by substituting the
expressions \eqref{eq:D1-on-axis} for $L,t,X,Y$, which in the present
notation read
\begin{equation}\label{eq:D5-substitution}
\begin{gathered}
  L=j_1+j^2-\bigl(y+\tfrac q2\bigr)^2+2ry,\qquad
  t=-y_1-2\bigl(y+\tfrac q2-r\bigr)j,\\
  Y=DL+rI-3rt+mL+fj,\qquad X=Dt-ah+mI-r(2p_*-L)+mt,
\end{gathered}
\end{equation}
together with the first and second $D$-derivatives of these expressions
for $X$ and $Y$, and by reducing with $rn=1$. The exponents of $r$ in
$\mathcal P$, $\mathcal H$, $\mathcal C_U$ lie in $[-1,2]$, $[-1,3]$ and
$[-2,4]$, respectively.
\end{lemma}

\begin{proof}
The formulas \eqref{eq:D5-substitution} are the restrictions to $\gamma$
of the formulas \eqref{eq:D1-flatness} and \eqref{eq:D1-eLt} for $ej$,
$ey$, $eL$ and $et$, in which $G=eq=Fq=i=0$ on $\gamma$
(Lemma~\ref{lem:D1-axis-values}) and $z=y+q/2$. Only derivatives along
$\gamma$ are taken: all transverse derivatives were computed on the tube
in Section~\ref{sec:D1} before restriction. The polynomials $\mathcal P$
and $\mathcal H$ vanish by Proposition~\ref{prop:D1-axis-equations}(a),
and $\mathcal C_U$ vanishes by
Proposition~\ref{prop:D1-axis-equations}(c), because $\mathcal P$
vanishes identically on the tube. The stated ranges of exponents are
verified by
certificate~\cert{sec07_nondegenerate/sec07_05_high_pole_order}.
\end{proof}

\begin{lemma}[The derivation on expansions]\label{lem:D5-derivation}
\begin{enumerate}[label=\textup{(\alph*)}]
\item On $\PuiseuxField{\Bbbk}{r}$ the derivation $D$ acts termwise by
  $D=(Dr)\,\partial_r+(Dm)\,\partial_m$, with $Dr$ and $Dm$ as in
  \eqref{eq:D5-derivation}, where $\partial_m$ acts on coefficients
  through the unique extension of $d/dm$ to $\Bbbk$.
\item If $\pi_j\le0$ and $\pi_y\le1$, then $D$ does not increase pole
  orders; on constant terms it acts as $\bigl(m^2-ac+2(ry)_0\bigr)\,d/dm$,
  that is, $(Dg)_0=(m^2-ac+2(ry)_0)\,(g)_0'$ for $\pi(g)\le0$, where the
  prime on $(g)_0\in\Bbbk$ denotes $d/dm$. If moreover $\pi_y<1$, this
  operator is $D_0$.
\item If $\pi_j>0$ and $\pi(Dm)<\pi_j$, then for every $g\neq0$
  \[
    Dg=2\pi(g)\,j\,g+(\text{terms of pole order}<\pi(g)+\pi_j).
  \]
  In particular $\pi(Dg)\le\pi(g)+\pi_j$.
\end{enumerate}
\end{lemma}

\begin{proof}
(a) This is formula \eqref{eq:A2-termwise} of
Lemma~\ref{lem:A2-derivation}, applied with $x=r$, $d=1$ and $t_1=m$:
the right-hand side is a derivation of
$\PuiseuxField{\Bbbk}{r}$ that agrees with $D$ on $\C(r,m)$, and the
extension of a derivation to an algebraic extension is unique.

Let $h_D=\max\{\pi(Dr/r),\pi(Dm)\}$. This is the quantity denoted $h$
in the paragraph following Lemma~\ref{lem:A2-derivation}; we write $h_D$
to distinguish it from the structure constant $h$. Since $Dr/r=2(m-j)$,
$Dm=m^2-ac+2ry-r^2$ and $\pi(ry)=\pi_y-1$, we have
$\pi(Dr/r)\le\max(0,\pi_j)$ and $\pi(Dm)\le\max(0,\pi_y-1)$.

(b) Under the hypotheses of (b) we get $h_D\le0$. By the statement for
$h\le0$ in the paragraph following Lemma~\ref{lem:A2-derivation}, $D$
does not increase pole orders, taking constant terms commutes with $D$,
and on constant terms $D$ acts as $([r^0]Dm)\,d/dm$. Here
$[r^0]Dm=m^2-ac+2(ry)_0$, because $r^2$ has no constant term; if
$\pi_y<1$, then $(ry)_0=0$ and the operator is $D_0$.

(c) Under the hypotheses of (c), the leading term of $Dr/r=2m-2j$ is
that of $-2j$, so $\pi(Dr/r)=\pi_j>\pi(Dm)$. Hence $h_D=\pi_j$,
$[r^{-\pi_j}]Dm=0$ and $[r^{-\pi_j}](Dr/r)=-2[r^{-\pi_j}]j$. Let $g\neq0$
have the leading term $g_\alpha r^\alpha$, $\alpha=-\pi(g)$. By
\eqref{eq:A2-leading}, $Dg$ has pole order at most $\pi(g)+\pi_j$, and
its coefficient of $r^{\alpha-\pi_j}$ is
$\alpha g_\alpha(-2[r^{-\pi_j}]j)=2\pi(g)\,g_\alpha\,[r^{-\pi_j}]j$,
which is the coefficient of the same power in $2\pi(g)\,j\,g$. This
proves (c).
\end{proof}

The cases to be excluded are organised by $(\pi_j,\pi_y)$:
\begin{center}
\begin{tabular}{lll}
\toprule
Region & Pole orders & Treated in\\
\midrule
I & $\pi_j>\max(0,\pi_y-1)$ & Proposition~\ref{prop:D5-direct}\\
II & $\tfrac12<\pi_y\le1$, $\pi_j\le0$ & Proposition~\ref{prop:D5-moderate}\\
III & $\pi_y>1$, $\pi_j\le\pi_y-1$ & Proposition~\ref{prop:D5-steep}\\
--- & $j^2\sim-f/4$, $\pi_y\le0$ (left over from I) & Proposition~\ref{prop:D6-resonance}\\
IV & $\pi_j\le0$, $\pi_y<\tfrac12$ (including $y=0$) & Proposition~\ref{prop:D7-low}\\
V & $\pi_j\le0$, $\pi_y=\tfrac12$ & Proposition~\ref{prop:D8-half}\\
\bottomrule
\end{tabular}
\end{center}
Regions I--III together are the set where $\pi_j>0$ or $\pi_y>\frac12$
(Corollary~\ref{cor:D5-summary}); with IV and V every pair
$(\pi_j,\pi_y)$ is covered.

\parhead{Region I: $\pi_j>\max(0,\pi_y-1)$}
We first show that the pole order of $S$ is forced to be one.

\begin{lemma}\label{lem:D5-sigma}
Assume $\pi_j>\max(0,\pi_y-1)$. Then $\pi(S)=1$ and $S\sim-f/4$.
\end{lemma}

\begin{proof}
Put $W=jy'-yj'$. Substituting \eqref{eq:D5-substitution} into
$\mathcal P$ gives the exact identity
\begin{equation}\label{eq:D5-P}
\begin{split}
  \mathcal P={}&f\Bigl[-\frac{(h+2)m^2}{8}+\frac{3mj}{4}+\frac{mcI}{4}
     +\frac{a(Kc-c(h+3))}{8}-\frac{j'}{4}\Bigr]\\
  &+\Bigl(\frac{mj}{2}+\frac{ac}4\Bigr)S+\Bigl(j+\frac m4\Bigr)S'-\frac{S''}2\\
  &-\frac{mjq^2}{8}-\frac{myI}{2}+\frac{ya(h+3)}{2}-\frac{acq^2}{16}
     -\frac{aq}4+\frac{aKq}{8}\\
  &+r\Bigl[\Bigl(\frac{3y}2+\frac q2\Bigr)S+\frac{jI}2-\frac{yq^2}8
     +\frac W2-\frac{a(h+2)}8\Bigr]-r^2S .
\end{split}
\end{equation}
This identity is verified by
certificate~\cert{sec07_nondegenerate/sec07_05_high_pole_order}.

Since $\pi(Dm)\le\max(0,\pi_y-1)<\pi_j$,
Lemma~\ref{lem:D5-derivation}(c) applies. Put $\pi_S=\pi(S)$; note that
$S\neq0$ in $\mathbb L$, because $S$ has no zero on $\mathcal I$. We
claim $\pi(W)\le\pi_S+\pi_j$. If $\pi_y=\pi_j$ and the
leading terms of $j^2$ and $y^2$ cancel, this follows from
$yW=\frac12jS'-Sj'$ and $\pi(S')\le\pi_S+\pi_j$, $\pi(j')\le2\pi_j$.
Otherwise $\pi_S=2\max(\pi_j,\pi_y)$, and directly
$\pi(W)\le2\pi_j+\pi_y\le\pi_S+\pi_j$.

By Lemma~\ref{lem:D5-derivation}(c), $j'\sim2\pi_jj^2$, $S'=2\pi_SjS
+(\text{order}<\pi_S+\pi_j)$ and $S''=4\pi_S(\pi_S+\pi_j)j^2S
+(\text{order}<\pi_S+2\pi_j)$. Hence two groups of terms in
\eqref{eq:D5-P} have the largest possible orders:
\begin{gather*}
  jS'-\tfrac12S''=2\pi_S(1-\pi_S-\pi_j)\,j^2S+\dotsb
  \qquad(\text{order }\pi_S+2\pi_j),\\
  -\tfrac14fj'=-\tfrac12\pi_j\,fj^2+\dotsb
  \qquad(\text{order }1+2\pi_j).
\end{gather*}
Every other term of \eqref{eq:D5-P} has order strictly less than
$\max(\pi_S+2\pi_j,1+2\pi_j)$. Indeed, using $\pi_j>0$,
$\pi_y-1<\pi_j$ and the bound on $W$: the terms $(mj/2+ac/4)S$ and
$\frac m4S'$ have order at most $\pi_S+\pi_j$; the terms of the third
line at most $\max(\pi_j,\pi_y,0)<1+2\pi_j$; the remaining terms in the
first bracket at most $1+\pi_j$; and the terms with $r$ or $r^2$ at most
$\max\bigl(\pi_S+\max(\pi_y,0)-1,\ \pi_S+\pi_j-1,\ \max(\pi_j,\pi_y,0)-1,\
\pi_S-2\bigr)$.
If $\pi_S>1$, the coefficient of order $\pi_S+2\pi_j$ is
$2\pi_S(1-\pi_S-\pi_j)$ times the product of the leading coefficients
of $j^2$ and $S$, which is nonzero; this contradicts $\mathcal P=0$. If
$\pi_S<1$, the term $-\frac12\pi_jfj^2$ alone has the top order $1+2\pi_j$,
again a contradiction. Hence $\pi_S=1$, and the coefficient of order
$1+2\pi_j$ is $-2\pi_j\,([r^{-\pi_j}]j)^2\,\bigl([r^{-1}]S+a/4\bigr)$.
It vanishes, so $[r^{-1}]S=-a/4$, that is, $S\sim-f/4$.
\end{proof}

\begin{proposition}\label{prop:D5-direct}
Assume $\pi_j>\max(0,\pi_y-1)$. Then $\pi_j=\frac12$, $\pi_y\le0$ and
$j^2\sim-f/4$.
\end{proposition}

\begin{proof}
By Lemma~\ref{lem:D5-sigma}, $\pi(S)=1$. If $\pi_j>\frac12$, then
$\pi(j^2)>1$, so the leading terms of $j^2$ and $y^2$ cancel:
$\pi_y=\pi_j$, and we choose the square root $\iu$ of $-1$ for which $y\sim\iu j$. If $\pi_j=\frac12$,
then $\pi(y^2)\le1$. If $0<\pi_j<\frac12$, then $\pi(j^2)<1$ forces
$\pi_y=\frac12$. Thus exactly one of the following holds:
\begin{enumerate}[label=(\alph*)]
\item $\pi_j>\frac12$, $\pi_y=\pi_j$ and $y\sim\iu j$;
\item $0<\pi_j\le\frac12$ and $\pi_y=\frac12$;
\item $\pi_j=\frac12$ and $0<\pi_y<\frac12$;
\item $\pi_j=\frac12$ and $\pi_y\le0$.
\end{enumerate}
In case (d), $S\sim-f/4$ and $\pi(y^2)\le0$ give $j^2\sim-f/4$, which
is the assertion. We show that (a)--(c) contradict $\mathcal H=0$.

\emph{Structure of $\mathcal H$.} Write
$\mathcal H=f\mathcal H_f+\mathcal H_0+r\mathcal H_r+r^2\mathcal
H_{r^2}+r^3\mathcal H_{r^3}$, where the five coefficients
$\mathcal H_f,\mathcal H_0,\mathcal H_r,\mathcal H_{r^2},\mathcal H_{r^3}$
of $f,1,r,r^2,r^3$ are polynomials in $m,j_i,y_i$ and the constants.
Give $j_i$ and $y_i$ the weight $i+1$, and $m$ and the constants the
weight $0$; let $\mathcal H_\bullet^{[k]}$ denote the part of weight $k$
of $\mathcal H_\bullet$, and $\mathcal H_\bullet^{[\le k]}$ the sum of its
parts of weight at most $k$. The weights of $\mathcal H_f,\mathcal
H_0,\mathcal H_r,\mathcal H_{r^2},\mathcal H_{r^3}$ are at most
$3,5,4,3,2$, and
\begin{equation}\label{eq:D5-H-parts}
\begin{aligned}
  \mathcal H_f^{[3]}&=-2j^2y-\tfrac12(jy'+yj')+\tfrac14y'',\\
  \mathcal H_0^{[5]}&=(y'-2jy)S'+2Sy''+W'',\\
  \mathcal H_0^{[4]}&=-mjyS+m\bigl(\tfrac72Sy'+yS'\bigr)+\tfrac52mW'
     +q\bigl(\tfrac12S''-jS'\bigr),\\
  \mathcal H_r^{[4]}&=(2y^2-13j^2)S+12jS'-\tfrac12Sj'
     -\tfrac{13}2(jj''+yy'')-\tfrac{11}2\bigl((j')^2+(y')^2\bigr);
\end{aligned}
\end{equation}
moreover $\mathcal H_f^{[2]}$ has degree at most one in $y$, and
$\mathcal H_f^{[3]}$ contains neither $y^3$ nor $jy^2$. These facts,
and the polynomial identities used below to evaluate the limits in
Cases (a)--(c), are verified by
certificate~\cert{sec07_nondegenerate/sec07_05_high_pole_order}.

In each of the Cases (a)--(c) we determine an order, the \emph{target
order}, such that
no part of $\mathcal H$ has larger order, and we show that the
coefficient of $\mathcal H$ at the target order is nonzero; this
contradicts $\mathcal H=0$. In each case a monomial of weight $k$
in the $j_i,y_i$ has order at most $k\max(\pi_j,\pi_y)$, by
Lemma~\ref{lem:D5-derivation}(c).

\emph{Case (a).} Here $\pi_y=\pi_j=:\varpi>\frac12$, $\pi(S)=1$, and by
Lemma~\ref{lem:D5-derivation}(c), $S'\sim2jS$, $j'\sim2\varpi j^2$,
$y'\sim2\varpi jy$ and $y''\sim2(2\varpi)j\,y'\sim8\varpi^2j^2y$. From
$yW=\frac12jS'-Sj'\sim(1-2\varpi)j^2S$ and $y\sim\iu j$ we get
$W\sim\iu(2\varpi-1)jS$, of order $\varpi+1$. The target order is $3\varpi+1$.
Because of the cancellation in $S$, the bound by the weight is too weak
for the parts of weight four, and we use the identities
\[
  S\bigl((j')^2+(y')^2\bigr)=\tfrac14(S')^2+W^2,\qquad
  jj''+yy''=\tfrac12S''-\bigl((j')^2+(y')^2\bigr).
\]
They show that $\mathcal H_r^{[4]}$ and $\mathcal H_0^{[4]}$ have order
at most $2\varpi+1$, so that $r\mathcal H_r^{[4]}$ and $\mathcal H_0^{[4]}$
are below the target (the first identity is needed for $\varpi\ge2$, where
the bound $4\varpi-1$ given by the weight for $r\mathcal H_r^{[4]}$ is not
below $3\varpi+1$). The parts of lower weight are also below the target:
$\mathcal H_0^{[\le3]}$ has order at most $3\varpi$, $f\mathcal H_f^{[\le2]}$
at most $1+2\varpi$, and $r\mathcal H_r^{[\le3]}$, $r^2\mathcal H_{r^2}$,
$r^3\mathcal H_{r^3}$ at most $3\varpi-1$. For the leading parts we use, in
addition, $y'-2jy=2(\varpi-1)jy+(\text{terms of order}<2\varpi)$ and, since
$W'\sim2(\varpi+1)jW$ by Lemma~\ref{lem:D5-derivation}(c),
$W''\sim2(2\varpi+1)j\,W'\sim4(\varpi+1)(2\varpi+1)j^2W$. Inserting these
asymptotics into \eqref{eq:D5-H-parts} term by term gives
\begin{gather*}
  \frac{f\mathcal H_f^{[3]}}{\iu j^3f}\to-2-2\varpi+2\varpi^2,\\
  \frac{\mathcal H_0^{[5]}}{\iu j^3S}\to4(\varpi-1)+16\varpi^2
  +4(\varpi+1)(2\varpi+1)(2\varpi-1)=16\varpi^3+32\varpi^2-8 .
\end{gather*}
With $S\sim-f/4$ this gives
\[
  \frac{\mathcal H}{\iu j^3f}\longrightarrow
  -2-2\varpi+2\varpi^2-\tfrac14(16\varpi^3+32\varpi^2-8)
  =-2\varpi(2\varpi+1)(\varpi+1)\neq0,
\]
a contradiction.

\emph{Case (b).} Here $\pi_y=\frac12$, $0<\pi_j=:\varpi\le\frac12$, so
$y'\sim jy$ and $y''\sim(1+2\varpi)j^2y$. The target order is that of
$fj^2y$, namely $2\varpi+\frac32$. If $\varpi<\frac12$, then $W\sim(1-2\varpi)j^2y$
and $W''$ has order at most $4\varpi+\frac12<2\varpi+\frac32$; if $\varpi=\frac12$,
the leading terms of $jy'$ and $yj'$ cancel, so again $W''$ is below
the target. Estimating \eqref{eq:D5-H-parts} term by term, all other
contributions are below the target as well; here it matters that
$\mathcal H_f^{[2]}$ contains no $y^2$ and $\mathcal H_f^{[3]}$ no
$y^3$ and no $jy^2$, since $fy^2$ would exceed the target when
$\varpi<\frac14$, and $fy^3$, $fjy^2$ would exceed it when $\varpi<\frac12$ (and
reach it when $\varpi=\frac12$). With $j'\sim2\varpi j^2$, $S'\sim2jS$ and
$S\sim-f/4$ we obtain
\[
  \frac{f\mathcal H_f^{[3]}}{fj^2y}\to-2-\frac{1+2\varpi}{2}+\frac{1+2\varpi}{4},
  \qquad
  \frac{\mathcal H_0^{[5]}}{fj^2y}\to-\frac{-2+2(1+2\varpi)}{4},
\]
the second limit coming from $(y'-2jy)S'\sim-2j^2yS$ and
$2Sy''\sim2(1+2\varpi)j^2yS$. Hence
\[
  \frac{\mathcal H}{fj^2y}\longrightarrow
  -2-\frac{1+2\varpi}{2}+\frac{1+2\varpi}{4}-\frac{-2+2(1+2\varpi)}{4}
  =-\frac94-\frac{3\varpi}2\neq0 ,
\]
a contradiction.

\emph{Case (c).} Here $\pi_j=\frac12$ and $0<\pi_y<\frac12$. Put
$\beta=2\pi_y$. Since $S\sim j^2$ and $S\sim-f/4$, we have $f\sim-4j^2$;
moreover $j'\sim j^2$, $y'\sim\beta jy$, $y''\sim\beta(\beta+1)j^2y$,
$S'\sim2j^3$, $W\sim(\beta-1)j^2y$ and $W''\sim(\beta+2)(\beta+3)j^2W$, all by
Lemma~\ref{lem:D5-derivation}(c). The target order is that of $j^4y$,
namely $2+\pi_y$. Every monomial of $\mathcal H_f^{[3]}$ contains exactly
one factor $y_i$, so $f\mathcal H_f^{[3]}$ has order at most $2+\pi_y$,
and
\[
  \frac{f\mathcal H_f^{[3]}}{j^4y}\to8+2(\beta+1)-\beta(\beta+1),\qquad
  \frac{\mathcal H_0^{[5]}}{j^4y}\to2(\beta-2)+2\beta(\beta+1)
  +(\beta-1)(\beta+2)(\beta+3),
\]
with sum $\beta(\beta+2)(\beta+3)$. The remaining parts have order at most
$2<2+\pi_y$: a monomial of weight $k$ has order at most $k/2$, so
$f\mathcal H_f^{[\le2]}$ and $\mathcal H_0^{[\le4]}$ have order at most
$2$, and $r\mathcal H_r$, $r^2\mathcal H_{r^2}$, $r^3\mathcal H_{r^3}$
order at most $1$. Hence
\[
  \frac{\mathcal H}{j^4y}\longrightarrow\beta(\beta+2)(\beta+3)
  =2\pi_y(2\pi_y+2)(2\pi_y+3)\neq0 ,
\]
a contradiction.
\end{proof}

\parhead{Region II: $\frac12<\pi_y\le1$, $\pi_j\le0$}

\begin{proposition}\label{prop:D5-moderate}
There is no expansion with $\frac12<\pi_y\le1$ and $\pi_j\le0$.
\end{proposition}

\begin{proof}
\emph{Step 1: the constant-term system.} By
Lemma~\ref{lem:D5-derivation}(b), $D$ does not increase pole orders,
and on constant terms it acts as $(Dm)_0\,d/dm$. Put $\varphi=y'/y$;
then $\pi(\varphi)\le0$. Define the elements of $\Bbbk$
\[
  \tilde x=(j/m)_0,\qquad \tilde\varphi=(\varphi/m)_0,\qquad
  \tilde z=(ry/m^2)_0,\qquad \tilde c=ac/m^2,\qquad
  V=1-\tilde c+2\tilde z .
\]
Then $(Dm)_0=m^2-ac+2(ry)_0=m^2V$, and the derivation
$\dot{}=m^{-1}(Dm)_0\,d/dm=mV\,d/dm$ of $\Bbbk$ satisfies
$(Dg)_0=m\,(g)_0^{\textstyle\cdot}$ for $\pi(g)\le0$. Consider the
identities $\mathcal P/y^2=0$, $(\mathcal H+2y\mathcal P)/y^3=0$ and
$\mathcal C_U/y^4=0$. Each of the three quotients differs from the
corresponding expression
\begin{gather*}
  \tfrac32ry+\tfrac12m(j+\varphi)+2j\varphi+\tfrac14ac-\varphi'-2\varphi^2,
  \qquad
  5ry+\tfrac12\bigl(5m^2+13m\varphi-ac\bigr),\\
  \tfrac{21}2m^2+10mj+13m\varphi-16j^2+24j\varphi-ac+4j'-32\varphi^2
\end{gather*}
by terms of negative order, so that the constant terms of the quotients
are those of these expressions. Indeed, every other monomial, divided by
the power of $y$, has pole order at most $k\pi_y+d$ for integers $k,d$
with $k+d<0$ and $k+2d\le0$; this linear function of $\pi_y$ is negative
on $(\frac12,1]$. (Here $y_2/y=\varphi'+\varphi^2$ was used.) These
monomial bounds are verified by
certificate~\cert{sec07_nondegenerate/sec07_05_high_pole_order}.

Take constant terms and divide by $m^2$, using $(\varphi')_0=m^2(V\tilde\varphi
+\dot{\tilde\varphi})$, $(j')_0=m^2(V\tilde x+\dot{\tilde x})$ and
$D(ry)/(ry)=2m-2j+\varphi$; constant terms of products of bounded
elements are the products of their constant terms. This gives
\begin{equation}\label{eq:D5-moderate-system}
\begin{aligned}
  \tilde c&=13\tilde\varphi+5+10\tilde z,\\
  \dot{\tilde\varphi}&=-\tilde\varphi V-2\tilde\varphi^2+(2\tilde x+\tfrac12)\tilde\varphi
     +\tfrac12\tilde x+\tfrac14\tilde c+\tfrac32\tilde z,\\
  \dot{\tilde x}&=-\tilde xV-\tfrac14\bigl(\tfrac{21}2+10\tilde x+13\tilde\varphi
     -16\tilde x^2+24\tilde x\tilde\varphi-32\tilde\varphi^2-\tilde c\bigr),\\
  \dot{\tilde z}&=\tilde z\,(\tilde\varphi+2-2\tilde x-2V),
\end{aligned}
\end{equation}
valid also when $\tilde z=0$ or $V=0$.

\emph{Step 2: elimination.} Substitute the first equation of
\eqref{eq:D5-moderate-system} for $\tilde c$ in the others. Then the
last three equations of \eqref{eq:D5-moderate-system} define a
derivation $\mathfrak d$ of the polynomial ring
$\Q[\tilde x,\tilde\varphi,\tilde z]$ such that
$\bigl(F(\tilde x,\tilde\varphi,\tilde z)\bigr)^{\textstyle\cdot}
=(\mathfrak dF)(\tilde x,\tilde\varphi,\tilde z)$ for every polynomial $F$:
both sides are derivations of $\Q[\tilde x,\tilde\varphi,\tilde z]$ into
$\Bbbk$ along the evaluation map, and they agree on $\tilde
x,\tilde\varphi,\tilde z$ by \eqref{eq:D5-moderate-system}. Since $ac$ is constant,
$\dot{\tilde c}=mV\,d(ac/m^2)/dm=-2V\tilde c$. Hence the polynomial
\[
  R_0:=\mathfrak d(13\tilde\varphi+5+10\tilde z)
     +2V(13\tilde\varphi+5+10\tilde z),\qquad V=1-(13\tilde\varphi+5+10\tilde z)
     +2\tilde z,
\]
vanishes at the point $(\tilde x,\tilde\varphi,\tilde z)$, and so do the
polynomials $R_i=\mathfrak d^iR_0$ ($i\ge1$), whose values are the
iterated $\dot{}$-derivatives of the value of $R_0$. These are
polynomials in $\tilde x,\tilde\varphi,\tilde z$ over $\Q$. Let
$\Sigma_i=\resultant_{\tilde x}(R_0,R_i)$ for $i=1,2,3$ and
$\Sigma_{12}=\resultant_{\tilde x}(R_1,R_2)$. By
Lemma~\ref{lem:A2-resultant} all of them vanish at $(\tilde\varphi,\tilde
z)$; only the existence of the common root $\tilde x$ is used, not the
non-vanishing of leading coefficients. Up to nonzero rational factors,
\begin{align*}
  \gcd\bigl(\resultant_{\tilde z}(\Sigma_1,\Sigma_2),
     \resultant_{\tilde z}(\Sigma_1,\Sigma_3)\bigr)
  &=(4\tilde\varphi+1)(6344\tilde\varphi^2+3484\tilde\varphi+527)^6,\\
  \gcd\bigl(\resultant_{\tilde\varphi}(\Sigma_1,\Sigma_2),
     \resultant_{\tilde\varphi}(\Sigma_1,\Sigma_3)\bigr)
  &=\tilde z\,(19520\tilde z^2+1248\tilde z+273)^6 .
\end{align*}
The four resultants on the left vanish at $\tilde\varphi$, resp.\ at $\tilde
z$, by Lemma~\ref{lem:A2-resultant}, so the two greatest common divisors
vanish there by Lemma~\ref{lem:A2-gcd}(a). Hence $\Pi_\varphi(\tilde\varphi)=0$ and
$\Pi_z(\tilde z)=0$ for the squarefree polynomials
$\Pi_\varphi=(4\tilde\varphi+1)(6344\tilde\varphi^2+3484\tilde\varphi+527)$ and
$\Pi_z=\tilde z(19520\tilde z^2+1248\tilde z+273)$. Moreover, up to
nonzero constants,
\[
  \gcd\bigl(\Pi_\varphi,\resultant_{\tilde z}(\Sigma_{12},\Pi_z)\bigr)=4\tilde\varphi+1,
  \qquad
  \gcd\bigl(\Pi_z,\Sigma_{12}|_{\tilde\varphi=-1/4}\bigr)=\tilde z .
\]
By the same two lemmas, applied first to $\Sigma_{12}$ and $\Pi_z$ as
polynomials in $\tilde z$ and then to the polynomials in $\tilde z$ on
the right, $\tilde\varphi=-\frac14$ and $\tilde z=0$. But at these values
$R_0=-\frac{21}8$ (independently of $\tilde x$), a contradiction. All
resultants and greatest common divisors in this step, and the value of
$R_0$, are verified by
certificate~\cert{sec07_nondegenerate/sec07_05_high_pole_order}.
\end{proof}

\parhead{Region III: $\pi_y>1$, $\pi_j\le\pi_y-1$}
Assume now $\pi_y>1$ and $\pi_j\le\pi_y-1$, and put
\[
  \lambda=\pi_y-1>0,\qquad \zeta=ry,\qquad \varphi=y'/y,\qquad
  T=\max\{\pi_j,\pi(\varphi),\lambda/2\} .
\]
Here $\pi(\zeta)=\lambda$ and $\pi(Dm)=\lambda$, since
$Dm=m^2-ac+2\zeta-r^2$. In the notation of the proof of
Lemma~\ref{lem:D5-derivation} we have $h_D=\max(\pi_j,0,\lambda)=\lambda$,
so $D$ raises pole orders by at most $\lambda$ (by the bound
$\ord(Dg)\ge\ord(g)-h$ stated after Lemma~\ref{lem:A2-derivation}); in
particular $\pi(\varphi)\le\lambda$, and hence $T\le\lambda$. Since $Dm$
has a pole, the bounds on $j$ and $\varphi$ do not by themselves control
their derivatives, and we first prove a sharper bound.

\emph{Formal weights.} For $\rho\in[\lambda/2,\lambda]$ define
\[
  \wt_\rho(D^ij)=\wt_\rho(D^i\varphi)=(i+1)\rho,\quad
  \wt_\rho(m)=\lambda-\rho,\quad \wt_\rho(y)=\pi_y,\quad
  \wt_\rho(r)=-1,
\]
weight $0$ for the constants, and the opposite weights for $r^{-1}$
and $y^{-1}$; weights are extended additively to monomials. The quotients $y_i/y$ are polynomials in
$\varphi$ and its derivatives, by $y_{i+1}/y=D(y_i/y)+\varphi\,y_i/y$, so
$\wt_\rho(y_i)=\pi_y+i\rho$. Formal differentiation raises $\wt_\rho$ by
at most $\rho$: the terms of $Dm=m^2-ac+2\zeta-r^2$ have weights
$2(\lambda-\rho),0,\lambda,-2$, all at most $\lambda=\wt_\rho(m)+\rho$
because $\rho\ge\lambda/2$, and $\wt_\rho(Dr)=-1+\max(\lambda-\rho,\rho)
=-1+\rho$.

\begin{lemma}\label{lem:D5-derivative-bounds}
Assume $\pi_y>1$ and $\pi_j\le\pi_y-1$. Then
\begin{enumerate}[label=\textup{(\roman*)}]
\item the identities $\mathcal P/y^2=0$ and $\mathcal C_U/y^4=0$ can be
  written as
  \begin{equation}\label{eq:D5-steep-system}
  \begin{aligned}
    \varphi'&=2j\varphi-2\varphi^2+\tfrac32\zeta+\tfrac12m(j+\varphi)+E_1,\\
    j'&=4j^2-6j\varphi+8\varphi^2-\tfrac14\bigl(10mj+13m\varphi
       +\tfrac{21}2m^2\bigr)+E_2,
  \end{aligned}
  \end{equation}
  where $E_1,E_2$ are polynomials (possibly in higher derivatives) each
  of whose monomials has weight $\wt_\rho<2\rho$ for every
  $\rho\in[\lambda/2,\lambda]$; for fixed $\lambda$ there is $\delta>0$
  such that all these weights are at most $2\rho-\delta$;
\item for all $i\ge0$,
  \begin{equation}\label{eq:D5-derivative-bounds}
    \pi(D^ij)\le(i+1)T,\qquad \pi(D^i\varphi)\le(i+1)T ;
  \end{equation}
\item for every $k\ge0$ the derivatives $D^kE_1,D^kE_2$ have pole order
  at most $(k+2)T-\delta$.
\end{enumerate}
\end{lemma}

\begin{proof}
(i) Collect $\mathcal P/y^2$ and $\mathcal C_U/y^4$; the displayed terms
have weight at most $2\rho$ (note $\wt_\rho(\zeta)=\wt_\rho(m j)=\lambda
\le2\rho$). Every remaining monomial has weight $k_1\lambda+k_2\rho+k_3$
with integers $k_i$ satisfying $2-2k_1-k_2\ge0$, $2-k_1-k_2\ge0$,
$k_3\le0$, and either $k_3<0$ or both of the first two inequalities
strict. These are the conditions for the weight to be $<2\rho$ at both
endpoints $\rho=\lambda/2$ and $\rho=\lambda$ for every $\lambda>0$,
hence on the whole interval. That every remaining monomial satisfies
them is verified by
certificate~\cert{sec07_nondegenerate/sec07_05_high_pole_order}. Since
there are finitely many monomials and the interval is compact, a
uniform gap $\delta>0$ exists.

(ii) We prove by induction on $l=0,1,2,\dots$ that for all $i\ge0$
\[
  \pi(D^ij),\ \pi(D^i\varphi)\ \le\ \max\{(i+1)T,\,(i+1)\lambda-l\delta\}.
\]
For $l=0$ this holds because $\pi(j),\pi(\varphi)\le T\le\lambda$ and
each application of $D$ raises pole orders by at most $\lambda$.
Assume the bound for $l$; we prove it for $l+1$ by induction on $i$.
For $i=0$ it holds by definition of $T$. For $i=k+1$, differentiate
\eqref{eq:D5-steep-system} formally $k$ times, replacing $m'$, $r'$ and
$y'$ by their explicit expressions. Each monomial coming from $D^kE_1$
or $D^kE_2$ has $\wt_\rho\le(k+2)\rho-\delta$ for every $\rho$. If every
factor $D^{k'}j$, $D^{k'}\varphi$ in it has pole order at most its
$\wt_T$, we use $\rho=T$ and obtain pole order $\le(k+2)T-\delta$.
Otherwise some factor exceeds its $T$-weight; by the induction
hypothesis for $l$ it has pole order at most its $\wt_\lambda$ minus
$l\delta$, while all factors have pole order at most their
$\wt_\lambda$; with $\rho=\lambda$ we obtain pole order
$\le(k+2)\lambda-(l+1)\delta$. (For $\rho=T$ and $\rho=\lambda$ the
actual pole orders of $m$, $y$, $r$, $\zeta$ are at most their weights.)
The $k$-th derivative of the explicit part of
\eqref{eq:D5-steep-system} involves only $D^{k'}j,D^{k'}\varphi$ with
$k'\le k$, which satisfy the bound for $l+1$ by the inner induction;
the same two cases give pole order at most
$\max\{(k+2)T,(k+2)\lambda-(l+1)\delta\}$. This completes the
induction. For fixed $i$, letting $l\to\infty$ gives
\eqref{eq:D5-derivative-bounds}.

(iii) With \eqref{eq:D5-derivative-bounds}, the first case of the
argument in (ii) applies to every monomial of $D^kE_1$ and $D^kE_2$.
\end{proof}

\begin{proposition}\label{prop:D5-steep}
There is no expansion with $\pi_y>1$ and $\pi_j\le\pi_y-1$.
\end{proposition}

\begin{proof}
\emph{Step 1: the top weight of $(\mathcal H+2y\mathcal P)/y^3$.} With
the weights $\wt_\rho$, the only monomials of $(\mathcal H+2y\mathcal
P)/y^3$ that can have weight $\max(\lambda,4\rho-2\pi_y)$ are those of
\begin{equation}\label{eq:D5-steep-top}
  5\zeta+\frac{13}2m\varphi+\frac52m^2
  +\frac{2j^2y''-2jyj''+2jy'j'+jy'''-2y(j')^2-yj'''-y'j''+y''j'}{y^3} .
\end{equation}
Every other monomial has weight $k_1\lambda+k_2\rho+k_3$ with integers
$k_i$ satisfying
\begin{gather*}
  \text{(w1)}\ 2-2k_1-k_2\ge0,\qquad \text{(w2)}\ k_3\le0,\qquad
  \text{(w3)}\ 2-2k_1-2k_2-k_3>0,\\
  \text{(w4)}\ 4-4k_1-3k_2\ge0,\qquad \text{(w5)}\ 2-k_1-k_2\ge0,
\end{gather*}
where (w1) and (w2) are not both equalities. That every remaining
monomial satisfies these conditions is verified by
certificate~\cert{sec07_nondegenerate/sec07_05_high_pole_order}. The
conditions say that the weight is strictly below
$\max(\lambda,4\rho-2\pi_y)=\max(\lambda,4\rho-2\lambda-2)$ on the whole
region $\lambda>0$, $\lambda/2\le\rho\le\lambda$. Indeed, the line
$4\rho=3\lambda+2$ meets $\rho=\lambda$ at $(\lambda,\rho)=(2,2)$ and
divides the region into the part where the maximum is $\lambda$
(vertices $(0,0)$, $(2,2)$, directions at infinity $\rho/\lambda=\frac12$,
$\frac34$) and the part where it is $4\rho-2\pi_y$ (vertex $(2,2)$,
directions $\frac34$, $1$). On each part, the maximum minus the weight
is an affine function of $(\lambda,\rho)$; it is nonnegative on the
part if it is nonnegative at the vertices and nondecreasing in the
directions at infinity. Conditions (w1), (w4), (w5) are the tests in
the directions $\rho/\lambda=\frac12,\frac34,1$, and (w2), (w3) are the
tests at the vertices $(0,0)$, $(2,2)$. Every point of the region off
the edge $\rho=\lambda/2$ is a combination of the vertices and
directions with positive coefficient of the vertex $(2,2)$, so, since
(w3) is strict, the inequality is strict there; on the edge
$\rho=\lambda/2$ strictness follows from the requirement that (w1) and
(w2) are not both equalities. By Lemma~\ref{lem:D5-derivative-bounds}, for $\rho=T$ all
actual pole orders are bounded by the weights, so the coefficient of
order $\max(\lambda,4T-2\pi_y)$ of $(\mathcal H+2y\mathcal P)/y^3$ is
that of \eqref{eq:D5-steep-top}.

\emph{Step 2: $T>\lambda/2$.} If $T=\lambda/2$, the last term of
\eqref{eq:D5-steep-top} has weight $4T-2\pi_y=-2$, and
$\pi(m\varphi)\le T<\lambda$, $\pi(m^2)=0<\lambda$. So at order
$\lambda$ only $5\zeta$ remains; but $\zeta$ has a nonzero coefficient
of order $\lambda$, a contradiction. Hence $T>\lambda/2$, and at least
one of $j$, $\varphi$ has a nonzero coefficient of order $T$. Denote by
$j_T=[r^{-T}]j$ and $\varphi_T=[r^{-T}]\varphi$ these coefficients.

\emph{Step 3: the homogeneous derivation.} For $T>\lambda/2$ the terms
$\frac32\zeta$, $\frac12m(j+\varphi)$ and the $m$-terms in
\eqref{eq:D5-steep-system} have weight $\lambda$ or $2(\lambda-T)$,
both $<2T$. Hence, by Lemma~\ref{lem:D5-derivative-bounds}, in every
derivative of \eqref{eq:D5-steep-system} the top-weight part is obtained
by applying the homogeneous derivation
\[
  \mathcal D=(4j^2-6j\varphi+8\varphi^2)\,\partial_j
       +(2j\varphi-2\varphi^2)\,\partial_\varphi
\]
of $\Q[j,\varphi]$. Applying it to the last term of
\eqref{eq:D5-steep-top} (with $y_i/y$ expressed through $\varphi$) gives
$-R_4/y^2$, where
\[
  R_4=480j^4-1680j^3\varphi+3548j^2\varphi^2-3529j\varphi^3+1688\varphi^4 .
\]

\emph{Step 4: a linear system.} Let $\mathbf v=(\zeta,\,m\varphi,\,y^{-2})^\T$,
whose components have formal weights $\lambda,\lambda,-2\pi_y$, and
$\mathbf r_0=(5,\tfrac{13}2,-R_4)$. After the replacement of Step~3,
the part of \eqref{eq:D5-steep-top} of top weight equals
$\mathbf r_0\mathbf v$; the term $\frac52m^2$ has weight
$2(\lambda-T)<\lambda$ and does not contribute. On the parts of top
weight, $D\mathbf v=M\mathbf v$ with
\[
  M=\begin{pmatrix}\varphi-2j&0&0\\ 2\varphi&2j-2\varphi&0\\ 0&0&-2\varphi\end{pmatrix},
\]
each component gaining weight $T$: indeed $D\zeta=\zeta(2m-2j+\varphi)$,
$D(m\varphi)=(Dm)\varphi+m\varphi'$ whose top part is
$2\zeta\varphi+m(2j\varphi-2\varphi^2)$, and $D(y^{-2})=-2\varphi y^{-2}$.
The component $m\varphi$ must be kept although its formal weight may
exceed its actual pole order, because its derivative contains
$2\zeta\varphi$ of the same weight. If $\lambda>4T-2\pi_y$ we keep only
the first two components (and the corresponding $2\times2$ block of
$M$), if $\lambda<4T-2\pi_y$ only the last one, and if they are equal
all three. Let $n$ be the number of kept components. Define rows
\[
  \mathbf r_{i+1}=\mathcal D\mathbf r_i+\mathbf r_iM\qquad(i\ge0),
\]
restricted to the kept components. Differentiating the identity
\eqref{eq:D5-steep-top}$\,=\,$(lower weight) $i$ times and taking the
part of top weight, Lemma~\ref{lem:D5-derivative-bounds} shows that
$\mathbf r_i(j_T,\varphi_T)\,\mathbf c=0$ for all $i$, where $\mathbf c$
is the vector of coefficients of the kept components of $\mathbf v$ at
their formal weights. This vector is nonzero, because $\zeta$ and
$y^{-2}$ have nonzero coefficients at orders $\lambda$ and $-2\pi_y$.

\emph{Step 5: conclusion.} Let $\Delta\in\Q[j,\varphi]$ be the
determinant of the rows $\mathbf r_0,\dots,\mathbf r_{n-1}$. By Step~4,
$\Delta(j_T,\varphi_T)=0$, and also
$\det(\mathbf r_0,\dots,\mathbf r_{n-2},\mathbf r_n)$ vanishes at
$(j_T,\varphi_T)$. The polynomial identity
\[
  \mathcal D\Delta=\det(\mathbf r_0,\dots,\mathbf r_{n-2},\mathbf r_n)
  -(\operatorname{tr}M)\,\Delta
\]
then shows that $\mathcal D\Delta$ vanishes at $(j_T,\varphi_T)$; this
uses only polynomial identities, not that $\mathcal D$ acts as a
derivation on leading coefficients. For each of the three choices of
components, $\gcd(\Delta,\mathcal D\Delta)$ is a nonzero constant (for
$n=2$, for instance, $\Delta=26(5j-7\varphi)$). Both polynomials are
homogeneous in $(j,\varphi)$, so by Lemma~\ref{lem:A2-gcd}(c) they have
no common zero other than $(0,0)$. This contradicts
$(j_T,\varphi_T)\neq0$. The formula for $R_4$, the identity for
$\mathcal D\Delta$ and the three greatest common divisors are verified
by certificate~\cert{sec07_nondegenerate/sec07_05_high_pole_order}.
\end{proof}

\begin{corollary}\label{cor:D5-summary}
If $\pi_j>0$ or $\pi_y>\frac12$, then $\pi_j=\frac12$, $\pi_y\le0$ and
$j^2\sim-f/4$.
\end{corollary}

\begin{proof}
If $\pi_j>0$, then either $\pi_j>\pi_y-1$ (Region~I) or $\pi_y\ge\pi_j+1>1$
(Region~III). If $\pi_j\le0$ and $\pi_y>\frac12$, then either
$\pi_y\le1$ (Region~II) or $\pi_y>1\ge\pi_j+1$ (Region~III). Apply
Propositions~\ref{prop:D5-direct}, \ref{prop:D5-moderate}
and~\ref{prop:D5-steep}.
\end{proof}

\subsection{A pole of order one half of \texorpdfstring{$j$}{j}: resonance}\label{sec:D6}

In this subsection we exclude the case left open by
Corollary~\ref{cor:D5-summary}, in which $j^2\sim-f/4$ and $y$ is
bounded. We use the polynomials $\mathcal P,\mathcal H,\mathcal C_U$ of
Lemma~\ref{lem:D5-polynomials} and the second valuation at $m=\infty$
(Section~\ref{sec:D5}); apart from algebra, the only property of the
equilibrium used is that the structure constant $h$ is real. The
mechanism is as follows. We expand in a square root $\varepsilon$ of
$-4/f$, normalised so that $\varepsilon j\to1$. The equations $\mathcal
P=\mathcal H=0$ then determine the expansions of $\varepsilon j$ and
$\varepsilon y$ in powers of $\varepsilon$ from five free coefficients,
at the orders $1,2$ for $\varepsilon j$ and $1,3,4$ for $\varepsilon y$;
these are the orders at which the linearised equations do not determine
the next coefficient, called resonances (Lemma~\ref{lem:D6-indicial}).
The third polynomial $\mathcal C_U$ adds one compatibility condition at
every order. The equations of low order express $h$ and $\mathcal K$
through the limit $\alpha$ at $m=\infty$ of the first free coefficient of
$\varepsilon j$, divided by $m$ (Lemma~\ref{lem:D6-low}). If the free
coefficients at the orders $2,3,4$ grow at most like $m^2,m^3,m^4$,
three compatibility conditions are inconsistent
(Lemma~\ref{lem:D6-bounded}); otherwise $\alpha$ is a root of the
quadratic polynomial $T(\alpha)=8734\alpha^2-9999\alpha+4500$, which has
no real root, whereas $h=1-5\alpha-2\alpha^2$ is real
(Lemma~\ref{lem:D6-growth}).

\begin{proposition}\label{prop:D6-resonance}
Under Hypothesis~\ref{hyp:D5-independent} there is no expansion with
$j^2\sim-f/4$ and $y=O(1)$.
\end{proposition}

The proof occupies the rest of this subsection.

\parhead{Normalisation and resonances}
Choose $\varepsilon\in\PuiseuxField{\Bbbk}{r}$ with $\varepsilon^2=-4/f$,
of order $\frac12$, with the sign for which $\varepsilon j\to1$; then
\[
  r=-\tfrac14a\varepsilon^2,\qquad f=-4/\varepsilon^2,
\]
and $\varepsilon$ may be used as Puiseux parameter
(Lemma~\ref{lem:A2-reparam}(a)). Write
\[
  \Phi=\varepsilon j=1+\Phi_1\varepsilon+\Phi_2\varepsilon^2+\cdots,\qquad
  \Psi=\varepsilon y=\Psi_1\varepsilon+\Psi_2\varepsilon^2+\Psi_3\varepsilon^3
     +\Psi_4\varepsilon^4+\cdots,
\]
with coefficients in $\Bbbk$; a priori fractional exponents are allowed.
Let $D_\varepsilon =\varepsilon D$. From \eqref{eq:D5-derivation},
\[
  D_\varepsilon \varepsilon=(m\varepsilon-\Phi)\,\varepsilon,\qquad
  D_\varepsilon m=\varepsilon\bigl(m^2-ac-\tfrac12a\varepsilon\Psi
     -\tfrac1{16}a^2\varepsilon^4\bigr).
\]
Put $\Phi^{(i)}=\varepsilon^{i+1}j_i$ and $\Psi^{(i)}=\varepsilon^{i+1}y_i$,
so $\Phi^{(0)}=\Phi$, $\Psi^{(0)}=\Psi$; both families satisfy
\[
  \Phi^{(i+1)}=D_\varepsilon \Phi^{(i)}-(i+1)(m\varepsilon-\Phi)\,\Phi^{(i)},
  \qquad
  \Psi^{(i+1)}=D_\varepsilon \Psi^{(i)}-(i+1)(m\varepsilon-\Phi)\,\Psi^{(i)} .
\]
Substituting $r=-a\varepsilon^2/4$, $f=-4/\varepsilon^2$,
$j_i=\varepsilon^{-i-1}\Phi^{(i)}$ and $y_i=\varepsilon^{-i-1}\Psi^{(i)}$,
the products $\varepsilon^4\mathcal P$, $\varepsilon^5\mathcal H$,
$\varepsilon^6\mathcal C_U$ contain no negative power of $\varepsilon$.
Let $\mathcal P_k,\mathcal H_k,\mathcal C_{U,k}$ be their coefficients of
$\varepsilon^k$.

\begin{lemma}\label{lem:D6-indicial}
Let $k>0$. Given the coefficients of order $<k$, the unknowns $\Phi_k$
and $\Psi_k$ enter $\mathcal P_k,\mathcal H_k,\mathcal C_{U,k}$ linearly,
with the coefficients
\begin{equation}\label{eq:D6-indicial}
  \begin{array}{c|cc}
        &\Phi_k&\Psi_k\\ \hline
  \mathcal P_k &-(k-1)(k-2)&0\\
  \mathcal H_k &0&-(k-1)(k-3)(k-4)\\
  \mathcal C_{U,k} &(k-1)(k-2)(k^2-7k+24)&0
  \end{array}
\end{equation}
Consequently: all exponents in $\Phi$ and $\Psi$ are integers; all
coefficients are determined by $\mathcal P=\mathcal H=0$ from the five
free coefficients $\Phi_1,\Phi_2,\Psi_1,\Psi_3,\Psi_4$ and their
$m$-derivatives; and for every $k$
\begin{equation}\label{eq:D6-resonance}
  \mathcal E_k:=\mathcal C_{U,k}+(k^2-7k+24)\,\mathcal P_k=0,
\end{equation}
where $\mathcal E_k$ does not involve $\Phi_k$.
\end{lemma}

\begin{proof}
Linearise at $\Phi=1$, $\Psi=0$ in the direction
$(\Phi_k\varepsilon^k,\Psi_k\varepsilon^k)$ and keep the terms of order
$\varepsilon^k$. In the recursion for $\Phi^{(i)},\Psi^{(i)}$ only the
part $-\Phi\varepsilon\partial_\varepsilon$ of $D_\varepsilon$ contributes
at this order, since $m\varepsilon^2\partial_\varepsilon$ and
$(D_\varepsilon m)\partial_m$ raise the order in $\varepsilon$. This gives
\eqref{eq:D6-indicial}; the table is verified by
certificate~\cert{sec07_nondegenerate/sec07_06_half_order_resonance}.
If $k$ is the first non-integer exponent, products of the earlier
(integer) terms produce no $\varepsilon^k$, and the first two rows have
nonzero coefficients, so $\Phi_k=\Psi_k=0$; by induction no non-integer
exponent occurs. For integer $k$ the first row determines $\Phi_k$
unless $k\in\{1,2\}$, the second determines $\Psi_k$ unless
$k\in\{1,3,4\}$. The combination \eqref{eq:D6-resonance} eliminates
$\Phi_k$.
\end{proof}

An order $k$ at which the coefficient of the unknown in a row of
\eqref{eq:D6-indicial} vanishes is called a \emph{resonance} of that
row: $k\in\{1,2\}$ for $\mathcal P_k$ and $k\in\{1,3,4\}$ for $\mathcal
H_k$. At a resonance the corresponding coefficient $\Phi_k$ or $\Psi_k$
is not determined by $\mathcal P_k=0$, resp.\ $\mathcal H_k=0$; these are
the five free coefficients.

\parhead{Constraints on $\Phi_1$ and $\Psi_1$}

\begin{lemma}\label{lem:D6-low}
At $m=\infty$ we have $\Phi_1=O(m)$; with $\alpha=\lim\Phi_1/m$,
\begin{equation}\label{eq:D6-constraints}
  h=1-5\alpha-2\alpha^2,\qquad Fh=-\tfrac12hI,\qquad
  \mathcal K=\tfrac16\bigl[(-12h+102)\alpha+26h-8\bigr].
\end{equation}
Moreover $\Psi_1=O(1)$ and $\Psi_2=O(m)$.
\end{lemma}

\begin{proof}
The equation $\mathcal P_2=0$ reads
\[
  2\Phi_1^2+5m\Phi_1+(h-1)m^2-2cIm+ac\bigl(h+\tfrac32\bigr)-aKc=0 .
\]
So $\Phi_1$ is a root of a quadratic polynomial with constant leading
coefficient and coefficients of degree at most two in $m$; hence
$\Phi_1=O(m)$, and dividing by $m^2$ gives $2\alpha^2+5\alpha+h-1=0$.
The combination $\mathcal C_{U,2}+48\mathcal P_2$ contains neither
$\Phi_1^2$ nor derivatives of $\Phi_1$, nor $\Psi_1,\Psi_2,\Phi_2$; it is a
polynomial in $m$ and $\Phi_1$ of total degree at most three whose only
cubic monomial is $m^3$, with coefficient a nonzero constant multiple of
$hI+2Fh$. Since $\Phi_1=O(m)$, all other monomials are $O(m^2)$, so this
coefficient vanishes, that is, $Fh=-\frac12hI$. Then the limit of
$(\mathcal C_{U,2}+48\mathcal P_2)/m^2$, computed with
$\Phi_1/m\to\alpha$, is a nonzero constant multiple of
$(-12h+102)\alpha+26h-8-6\mathcal K$; its vanishing is the formula for
$\mathcal K$.

The equation $\mathcal H_2=0$ gives
$\Psi_2=(m^2-ac)\,\partial_m\Psi_1+3(m-\Phi_1)\Psi_1$. Substitute this
and its derivatives into $\mathcal H_3$ and into
$\mathcal H_4+(q+2\Psi_1)\mathcal P_3$. Both become affine in
$\Psi_1,\partial_m\Psi_1$, with coefficients depending only on
$\Phi_1$, its derivatives and the constants. Give $m$ and $\Phi_1$ the
weight one and $\partial_m\Phi_1$ the weight zero; then the
$\Psi_1$-free parts and the coefficients of $\Psi_1$ have weight at most
two, resp.\ three, and the coefficients of $\partial_m\Psi_1$ at most
three, resp.\ four. Suppose $d_1:=\deg_m\Psi_1>0$. Dividing the two
expressions by $m^2\Psi_1$ and $m^3\Psi_1$ and letting $m\to\infty$,
with $\Phi_1/m\to\alpha$, $\partial_m\Phi_1\to\alpha$ and
$m\,\partial_m\Psi_1/\Psi_1\to d_1$, gives
\[
  \Lambda_1(\alpha):=16\alpha^2-23\alpha+4=0,\qquad
  d_1\Lambda_1(\alpha)+\Lambda_2(\alpha)=0,\quad
  \Lambda_2(\alpha):=24\alpha^3+21\alpha^2-51\alpha+10 .
\]
Since $\gcd(\Lambda_1,\Lambda_2)=1$, this is impossible. Hence
$\Psi_1=O(1)$, and the formula for $\Psi_2$ gives $\Psi_2=O(m)$. All
statements on $\mathcal P_2$, $\mathcal C_{U,2}+48\mathcal P_2$, $\mathcal
H_2$, $\mathcal H_3$, $\mathcal H_4+(q+2\Psi_1)\mathcal P_3$, the
weights and the limits, and the coprimality of $\Lambda_1$ and
$\Lambda_2$, are verified by
certificate~\cert{sec07_nondegenerate/sec07_06_half_order_resonance}.
\end{proof}

\parhead{Counting degrees in $m$}
Put $\tau=m\varepsilon$; dividing the coefficient of $\varepsilon^k$ by
$m^k$ is the same as taking the coefficient of $\tau^k$. Let
\[
  \hat\Phi_2=\Phi_2/m^2,\qquad \hat\Psi_3=\Psi_3/m^3,\qquad
  \hat\Psi_4=\Psi_4/m^4,
\]
and let $d_2=\deg_m\hat\Phi_2$, $d_3=\deg_m\hat\Psi_3$ and
$d_4=\deg_m\hat\Psi_4$. These degrees are rational or $-\infty$; no bound on them is assumed.
In the coordinates $(\tau,m)$,
\[
  D_\varepsilon =(\tau-\Phi+\Upsilon)\,\tau\partial_\tau+\Upsilon\,m\partial_m,
  \qquad
  \Upsilon=\tau\Bigl(1-\frac{ac}{m^2}-\frac{a\tau\Psi}{2m^3}
     -\frac{a^2\tau^4}{16m^6}\Bigr).
\]

\begin{lemma}\label{lem:D6-counting}
\begin{enumerate}[label=\textup{(\roman*)}]
\item Each $\mathcal E_k/m^k$ is a polynomial in $\hat\Phi_2$,
  $\hat\Psi_3$, $\hat\Psi_4$ and their derivatives $(m\partial_m)^i$,
  with coefficients bounded at $m=\infty$. A monomial containing
  $n_2,n_3,n_4$ factors from these three families satisfies
  \begin{equation}\label{eq:D6-counting}
    2n_2+3n_3+4n_4\le k,\qquad
    \deg_m\le n_2d_2+n_3d_3+n_4d_4 .
  \end{equation}
\item (Parity.) If $n_3+n_4$ is odd, the degree bound in
  \eqref{eq:D6-counting} improves by one.
\item (Equality.) If $2n_2+3n_3+4n_4=k$, the coefficient of the
  monomial is a rational constant, obtained by setting every explicit
  factor $\tau$ to zero, that is, by computing with
  $D_\varepsilon =-\Phi\,\tau\partial_\tau$.
\end{enumerate}
\end{lemma}

\begin{proof}
The three families first occur at $\tau^2,\tau^3,\tau^4$, the operator
$m\partial_m$ does not raise degrees, and the recursion of
Lemma~\ref{lem:D6-indicial} divides only by nonzero integers; this gives
\eqref{eq:D6-counting} once the coefficients are known to be bounded.
For boundedness give $j_i,y_i$ the weight $i+1$, $m$ the weight one,
$f$ the weight two and $r$ the weight $-2$. After the substitution
$Fh=-hI/2$ of \eqref{eq:D6-constraints}, $\mathcal P,\mathcal H,\mathcal
C_U$ have weight at most $w_0=4,5,6$, respectively. A monomial containing
$m^{k_1}$, $r^{k_2}$ ($k_2\in\Z$) and factors $j_i,y_i$ of total weight
$k_3$ contributes, after multiplication by $\varepsilon^{w_0}$ and the
substitution of $r$, $j_i$, $y_i$, the explicit factor
\[
  m^{k_1}\varepsilon^{w_0+2k_2-k_3}=\tau^{w_0+2k_2-k_3}\,m^{k_1+k_3-w_0-2k_2}
\]
times a constant, and the weight bound is exactly
$k_1+k_3-2k_2\le w_0$. So no positive power of $m$ arises except through
$\hat\Phi_2,\hat\Psi_3,\hat\Psi_4$.

To compute the coefficients at the bound \eqref{eq:D6-counting}, take
the parts of top weight of the three polynomials, substitute
$\varepsilon^2f=-4$ and $m\varepsilon=\tau$, and put $\Upsilon=\tau$,
$\Phi_1/m=\alpha$, $\Psi_1/m=\Psi_2/m^2=0$; these replacements amount to
taking constant terms of bounded coefficients
(Lemma~\ref{lem:D6-low}). In the parts of top weight, $Kh$ occurs only
through $\mathcal K$, and the parts of $\mathcal P$ and $\mathcal C_U$ are
even, that of $\mathcal H$ odd, in the family $(\Psi^{(i)})$. These
parities hold for arbitrary $\Phi_1/m$ and are preserved by
$m\partial_m$; so terms breaking them come only from $\Psi_1/m$,
$\Psi_2/m^2$ (which are $O(1/m)$) or from parts of weight lower by at
least one, which carry one power of $m$ less. This proves (ii); the
coefficient $\Phi_1/m-\alpha$, which may decay only at a fractional
rate, does not break the parity. If $2n_2+3n_3+4n_4=k$, the whole power
$\tau^k$ is used by the factors from the three families, so neither an
explicit positive power of $\tau$ nor a term of $\Upsilon$ can occur;
equivalently, a coefficient containing $m^{k_1}$ carries at least $k_1$
explicit factors $\tau$, and terms without explicit $\tau$ contain no
correction in $m$. This proves (iii). The weight bounds, the dependence
on $Kh$ only through $\mathcal K$ and the parities are verified by
certificate~\cert{sec07_nondegenerate/sec07_06_half_order_resonance}.
\end{proof}

\parhead{Bounded free coefficients}

\begin{lemma}\label{lem:D6-bounded}
It is impossible that $d_2,d_3,d_4\le0$.
\end{lemma}

\begin{proof}
Let $w=\lim\hat\Phi_2$. Insert $h$ and $\mathcal K$ from
\eqref{eq:D6-constraints} and compute, with the recursion of the proof
of Lemma~\ref{lem:D6-counting}, the constant terms $\rho_3,\rho_4,\rho_5$
of $\mathcal E_3/m^3$, $\mathcal E_4/m^4$, $\mathcal E_5/m^5$; derivatives
$(m\partial_m)^i\hat\Phi_2$ with $i\ge1$ tend to zero, because
$\hat\Phi_2$ is bounded at $m=\infty$ and $m\partial_m$ annihilates its
constant term. These constant terms do not involve $\lim\hat\Psi_3$ and
$\lim\hat\Psi_4$: by Lemma~\ref{lem:D6-counting}(ii) a contribution needs
an even number of such factors, which first happens at order six. The
result is
\begin{align*}
  \tfrac12\rho_3&=12\alpha^4+9\alpha^3-14\alpha^2+17\alpha+(12\alpha+8)w,\\
  -2\rho_4&=24\alpha^5-108\alpha^4+97\alpha^3+68\alpha^2+56\alpha+3
     -(408\alpha^2+112\alpha+155)w-96w^2,\\
  3\rho_5&=24\alpha^6+589\alpha^5+1050\alpha^4+543\alpha^3+935\alpha^2+63\alpha\\
  &\quad+(-24\alpha^4+1550\alpha^3+1697\alpha^2+41\alpha+537)w
     +(1080\alpha+888)w^2 .
\end{align*}
By \eqref{eq:D6-resonance}, $\rho_3=\rho_4=\rho_5=0$, so
$\resultant_w(\rho_3,\rho_4)$ and $\resultant_w(\rho_3,\rho_5)$ vanish at
$\alpha$ (Lemma~\ref{lem:A2-resultant}). But these two polynomials are
coprime in $\Q[\alpha]$, a contradiction by Lemma~\ref{lem:A2-gcd}(a).
The three formulas and the coprimality are verified by
certificate~\cert{sec07_nondegenerate/sec07_06_half_order_resonance}.
\end{proof}

\parhead{Growth beyond the weight bound}

\begin{lemma}\label{lem:D6-growth}
It is impossible that one of $d_2,d_3,d_4$ is positive.
\end{lemma}

\begin{proof}
\emph{Step 1: the equality terms.} By Lemma~\ref{lem:D6-counting}(iii)
the terms attaining equality in \eqref{eq:D6-counting} are computed
exactly: for $k=4,6,7,8$ they are
\[
  48\hat\Phi_2^2,\qquad 128\hat\Phi_2^3,\qquad
  -24\hat\Psi_3\hat\Psi_4,\qquad -84\hat\Psi_4^2,
\]
respectively. In particular the coefficients of $\hat\Psi_4$ at $k=4$,
of $\hat\Phi_2^2\hat\Psi_4$, $\hat\Phi_2^4$ and $\hat\Phi_2\hat\Psi_3^2$
at $k=8$ vanish, and the coefficient of $\hat\Psi_3^3$ at $k=9$ vanishes
by parity. These equality terms are verified by
certificate~\cert{sec07_nondegenerate/sec07_06_half_order_resonance}.

\emph{Step 2: $d_3>0$, $d_4\le d_3$ and $2\max(0,d_2)<d_3$.} Suppose
$d_2>0$. At $k=4$ the term $48\hat\Phi_2^2$ has degree $2d_2$ and must
be cancelled. The term linear in $\hat\Psi_4$ attains equality at $k=4$,
so its coefficient is the exact constant computed in Step~1, which is
zero (it also vanishes by parity). Terms linear in $\hat\Phi_2$ have
degree at most $d_2<2d_2$, constant terms degree $0$, and the term linear
in $\hat\Psi_3$ has $3<4$ and, by parity, degree at most $d_3-1$. Hence
$2d_2\le d_3-1$. Next, if $d_4>\max(0,d_3)$, then at $k=8$ only
$-84\hat\Psi_4^2$ reaches the maximal degree $2d_4$: by
\eqref{eq:D6-counting} and parity, the other admissible monomials
($\hat\Phi_2\hat\Psi_4$, $\hat\Phi_2^2\hat\Psi_4$, $\hat\Phi_2^2\hat\Psi_3$,
$\hat\Phi_2^4$, $\hat\Phi_2\hat\Psi_3^2$, $\hat\Psi_3\hat\Psi_4$,
$\hat\Psi_3^2$, and those of lower order) either have smaller degree or
have zero coefficient by Step~1. This is a contradiction. If $d_3\le0$,
then $d_2\le0$ by the first part and $d_4\le0$ by the second, contrary
to the assumption. So $d_3>0$, $d_4\le d_3$ and $2\max(0,d_2)<d_3$.

\emph{Step 3: the terms of degree $2d_3$ at $k=7,8$.} At $k=7$ and $k=8$
the degree $2d_3$ is attained only by monomials with exactly two
factors from the families $\hat\Psi_3,\hat\Psi_4$: monomials with fewer
such factors have smaller degree because $2\max(0,d_2)<d_3$, three
factors need order at least $9$, and $\hat\Phi_2\hat\Psi_3^2$, which
might have larger degree at $k=8$, has zero coefficient. Let
$\delta=\lim\hat\Psi_4/\hat\Psi_3$, which exists because $d_4\le d_3$.
Since
\[
  \lim\,(m\partial_m)^l\hat\Psi_3/\hat\Psi_3=d_3^{\,l},\qquad
  \lim\,(m\partial_m)^l\hat\Psi_4/\hat\Psi_3=\delta\,d_3^{\,l}\qquad(l\ge0),
\]
these terms may be computed by replacing the free part of $\Psi$ by
$\lambda(\tau^3+\delta\tau^4)$, with a formal parameter $\lambda$,
working to order $\lambda^2$, and letting $m\partial_m$ act on $\lambda$
as multiplication by $d_3$. The two-factor terms at $k=8$ contain no
$\hat\Phi_2$ or derivative of it, since such a term would attain
equality in \eqref{eq:D6-counting}, where the coefficient is zero. This
computation gives
\[
  \lim\frac{\mathcal E_7}{m^7\hat\Psi_3^2}=24\,(d_3+12-6\alpha-\delta),
\]
so $\delta=d_3+12-6\alpha$, and then
\[
  \lim\frac{\mathcal E_8}{m^8\hat\Psi_3^2}=-\frac{T(\alpha)}{10},\qquad
  T(\alpha)=8734\alpha^2-9999\alpha+4500 .
\]
These limits are verified by
certificate~\cert{sec07_nondegenerate/sec07_06_half_order_resonance}.
Hence $T(\alpha)=0$.

\emph{Step 4: realness.} The discriminant of $T$ is $-57231999<0$, so
$\operatorname{Im}\alpha\neq0$ and
$\operatorname{Re}\alpha=9999/(2\cdot8734)=909/1588$.
By \eqref{eq:D6-constraints},
\[
  \operatorname{Im}h=-(5+4\operatorname{Re}\alpha)\operatorname{Im}\alpha\neq0 .
\]
But $h$ is the value on $\gamma$ of a real structure function of the real
frame $(e,F,K)$ and is fixed by the embedding; only the coefficient
$\alpha$ is allowed to be non-real. This contradiction proves the
lemma.
\end{proof}

\begin{proof}[Proof of Proposition~\ref{prop:D6-resonance}]
By Lemmas~\ref{lem:D6-bounded} and~\ref{lem:D6-growth}.
\end{proof}

\begin{remark}[The growth case over $\C$]\label{rem:D6-crosscheck}
Lemma~\ref{lem:D6-growth} can also be proved without using that $h$ is
real. From $T(\alpha)=0$ one has
$12\alpha+8\neq0$. At
order three the term linear in $\hat\Psi_3$ attains equality in
\eqref{eq:D6-counting} and vanishes by parity, so the top part of
$\mathcal E_3/m^3$ is at most linear in $\hat\Phi_2$ and its derivatives.
Computing it with an arbitrary constant $\omega_2$ in
$m\partial_m\hat\Phi_2=\omega_2\hat\Phi_2$ (the leading behaviour if
$\hat\Phi_2$ has a pole) gives again $\rho_3$, independently of
$\omega_2$. Since the coefficient $2(12\alpha+8)$ of $w$ in $\rho_3$ is
nonzero, $\hat\Phi_2$ cannot grow, so $d_2\le0$ and
$\rho_3(\alpha,w)=0$. At order nine the degree $2d_3$ again comes only
from terms with exactly two factors from $\hat\Psi_3,\hat\Psi_4$, and,
with $w=\lim\hat\Phi_2$ and after inserting $\delta$, the limit of
$\mathcal E_9/(m^9\hat\Psi_3^2)$ is
\[
  \tfrac{12}{7}\alpha^4-\tfrac{359622}{35}\alpha^3
  +\tfrac{7815599}{210}\alpha^2-\tfrac{3289599}{70}\alpha
  +\tfrac{79416}{5}+\bigl(-812\alpha+\tfrac{3752}{5}\bigr)w-\tfrac{d_3}5T(\alpha).
\]
Its resultant with $\rho_3$ with respect to $w$ is coprime to $T$, which
excludes the growth case without reference to the realness of $h$. The
formula for this limit and the two coprimality statements are verified
by certificate~\cert{sec07_nondegenerate/sec07_06_half_order_resonance}.
\end{remark}

\subsection{Bounded \texorpdfstring{$j$}{j} and pole order of \texorpdfstring{$y$}{y} below one half}\label{sec:D7}

In this subsection we exclude all expansions in which $j$ is bounded and
$y$ has pole order less than $\frac12$, including $y=0$. We use
Lemmas~\ref{lem:D5-polynomials} and~\ref{lem:D5-derivation} and the
weight bound established in the proof of Lemma~\ref{lem:D6-counting}.
The mechanism is as follows. The equations of order zero in $\eta=1/f$
determine the constant term of $j$, namely $\hat hm$ with
$\hat h=(h+2)/4$, and impose relations among the basic constants
(Lemma~\ref{lem:D7-constant}). The equations of the next order, read at
$m=\infty$, restrict $\hat h$ to finitely many values
(Lemmas~\ref{lem:D7-subcritical} and~\ref{lem:D7-bounded-first}). In
each remaining case we keep, in the coefficients of the successive
powers of $\eta$, only the parts of top degree in $m$; they form formal
series in one variable, which must satisfy three equations although
only two series are unknown, and a coefficient that must vanish turns
out to be nonzero (Lemmas~\ref{lem:D7-subcritical},
\ref{lem:D7-bounded-first} and~\ref{lem:D7-final}).

\begin{proposition}\label{prop:D7-low}
Under Hypothesis~\ref{hyp:D5-independent} there is no expansion with
$\pi_j\le0$ and $\pi_y<\frac12$.
\end{proposition}

The proof occupies the rest of this subsection. By
Lemma~\ref{lem:D5-derivation}(b), $D$ does not increase pole orders and
acts on constant terms as $D_0$. Throughout, the symbol $\deg_m$ and
the limits at $m=\infty$ refer to the second valuation fixed in
Section~\ref{sec:D5}; when we use them, we first take a coefficient of
an expansion in $r$ (or in $\eta$, or in a parameter obtained from it by
a change of variable), and then the degree of this coefficient.

\parhead{Expansion in $\eta$}
Treating $j_i,y_i$ as independent variables, write
\[
  \mathcal P/f=\sum_{k\ge0}\eta^k\mathcal P^{(k)},\qquad
  \mathcal H/f=\sum_{k\ge0}\eta^k\mathcal H^{(k)},\qquad
  \mathcal C_U/f^2=\sum_{k\ge0}\eta^k\mathcal C_U^{(k)}
\]
(finite sums), where $\mathcal P^{(k)},\mathcal H^{(k)},\mathcal C_U^{(k)}$
are polynomials in $m$, the $j_i$, the $y_i$ and the constants. Their
total degrees in the $y_i$ are at most $2k$, $2k+1$ and $2k$,
respectively; these degree bounds are verified by
certificate~\cert{sec07_nondegenerate/sec07_07_low_pole_order}. Since
$\pi(\eta)=-1$ and $\pi_y<\frac12$, a term $\eta^k$ times a monomial of
degree at most $2k$ in the $y_i$ has negative pole order if $k\ge1$. In
particular $\mathcal P^{(0)}$ and $\mathcal C_U^{(0)}$ do not involve
$y$, and $\mathcal H^{(0)}$ is affine in the $y_i$.

\begin{lemma}[Constant order]\label{lem:D7-constant}
Put $j_*=(j)_0$, $\hat h=(h+2)/4$ and $E=FI/a-Kq+q$. Then
$j_*=\hat hm$, and
\begin{equation}\label{eq:D7-constant}
\begin{gathered}
  Fh=-\tfrac12hI,\qquad cI=0,\qquad Kc=c(2\hat h+1),\\
  Kh=cE+4\hat h(\hat h-1),\qquad
  K^2c=c\bigl[c(E+Kq-q)+4\hat h^2+6\hat h\bigr].
\end{gathered}
\end{equation}
Moreover $\mathcal C_U^{(0)}-2\mathcal P^{(0)}$ does not involve $j_1$, and
its derivative with respect to $j$ at $j=j_*$ is $-m/2$. Consequently
the coefficients of $j-j_*$ are determined one after the other by
$\mathcal C_U/f^2-2\mathcal P/f=0$, each in terms of earlier coefficients.
\end{lemma}

\begin{proof}
By the remarks above, the constant terms of $\mathcal P/f$ and
$\mathcal C_U/f^2$ are $\mathcal P^{(0)}$ and $\mathcal C_U^{(0)}$ evaluated
at $j_i=D_0^ij_*$. Their vanishing gives
\begin{equation}\label{eq:D7-jstar}
\begin{gathered}
  D_0j_*=3mj_*-2\hat hm^2+cIm+\tfrac12a\bigl(Kc-c(h+3)\bigr),\\
  -\tfrac32j_*^2+\bigl((\tfrac34h+\tfrac52)m-\tfrac34cI\bigr)j_*
  -\tfrac12D_0j_*+\Gamma(m)=0,
\end{gathered}
\end{equation}
where $\Gamma$ is a polynomial of degree at most three, independent of
$j$ and $y$. Inserting the first equation into the second, $j_*$
satisfies a quadratic equation with constant leading coefficient
$-\frac32$ and coefficients that are polynomials in $m$ of degree at
most one and three. Hence $j_*$ has no pole at finite $m$ and grows at
most like $m^{3/2}$ on every branch at $m=\infty$.

Suppose $ac\neq0$. The first equation of \eqref{eq:D7-jstar} has a
unique particular solution of the form
$\lambda_3m^3+\lambda_1m+\lambda_0$: indeed
$(D_0-3m)(\lambda_3m^3+\lambda_1m+\lambda_0)
=(-3ac\lambda_3-2\lambda_1)m^2-3\lambda_0m-ac\lambda_1$. The function
$(m^2-ac)^{3/2}$ is annihilated by $D_0-3m$. If $j_*$ is any solution,
the quotient of its difference with the particular solution by
$(m^2-ac)^{3/2}$ has derivative zero, hence is a constant $k$ by
Lemma~\ref{lem:A2-one-variable}(a). Since $m^2-ac$ has two simple zeros,
it is not the square of a rational function, so $(m^2-ac)^{3/2}$ takes
opposite signs on the two branches at $m=\infty$, where it equals
$\pm(m^3+O(m))$. The coefficient of $m^3$ is $\lambda_3+k$ on one
branch and $\lambda_3-k$ on the other; both vanish by the growth
bound, so $\lambda_3=k=0$. Comparing coefficients then gives
$j_*=\hat hm-cI/3$ and $-ac\hat h=\frac12a(Kc-c(h+3))$, that is,
$Kc=c(2\hat h+1)$ (recall $h=4\hat h-2$). If $ac=0$, then $c=0$ (as
$a\neq0$) and the solutions are $\hat hm-aKc/(8m)+km^3$; the growth
bound gives $k=0$, and the absence of a pole at $m=0$ gives $Kc=0$.
In both cases $j_*=\hat hm-cI/3$ and $Kc=c(2\hat h+1)$.

Now insert $j_*=\hat hm-cI/3$ and $Kc=c(2\hat h+1)$ into the second
equation of \eqref{eq:D7-jstar} and compare the coefficients of
$m^3,m^2,m^1,m^0$. The coefficient of $m^3$ is $-(hI+2Fh)/(8a)$, so
$Fh=-\frac12hI$. After this substitution the coefficient of $m^1$ is
$\frac23cI$, so $cI=0$, and therefore $j_*=\hat hm$. The coefficient of
$m^2$ is $\frac38\bigl(cE+4\hat h(\hat h-1)-Kh\bigr)$, which gives the
formula for $Kh$. Finally, after $cI=0$ and this formula for $Kh$, the
coefficient of $m^0$ is
$\frac a8\bigl(K^2c-c[c(E+Kq-q)+4\hat h^2+6\hat h]\bigr)$, which gives
the formula for $K^2c$. This proves \eqref{eq:D7-constant}.

For the last statement, note that $\mathcal P^{(0)}$ is one quarter of
the right-hand side minus the left-hand side of the first equation of
\eqref{eq:D7-jstar}, and $\mathcal C_U^{(0)}$ is the left-hand side of
the second equation, in both cases with $j_*$ and $D_0j_*$ replaced by
$j$ and $j_1$. Hence the terms with $j_1$ cancel in $\mathcal
C_U^{(0)}-2\mathcal P^{(0)}$, and its derivative with respect to $j$ is
$-3j+(\frac34h+1)m-\frac34cI$, which at $j=j_*$ equals
$-m/2+cI/4=-m/2$. All coefficients stated in this proof are verified by
certificate~\cert{sec07_nondegenerate/sec07_07_low_pole_order}.
\end{proof}

\begin{lemma}[Leading equations for $y$ and the first correction of $j$]\label{lem:D7-leading}
\begin{enumerate}[label=\textup{(\alph*)}]
\item Suppose $0<\pi_y<\frac12$, and write $y\sim y_*\eta^{-\pi_y}$ with
  $0\neq y_*\in\Bbbk$. Put $\varphi=(Dy/y)_0=D_0y_*/y_*+2\pi_y(\hat h-1)m$.
  Then
  \begin{equation}\label{eq:D7-B}
    D_0\varphi=-\varphi^2-(1-2\hat h)m\varphi+2\hat h(m^2-ac)-4\hat hm^2
       +8\hat h^2m^2,
  \end{equation}
  and $j=\hat hm+\eta y^2T+(\text{higher order})$ with $T\in\Bbbk$
  satisfying
  \begin{equation}\label{eq:D7-subcritical}
  \begin{aligned}
    0&=D_0T+\bigl[2(\varphi+(1-\hat h)m)-3m\bigr]T-4P^\sharp\\
     &=\frac{2(3\hat h-1)}{m^2}\Bigl[-(ac)^2-2ac\,\varphi m+3ac\,m^2
       +2\varphi^2m^2-(4\hat h+6)\varphi m^3+(20\hat h^2-2\hat h)m^4\Bigr].
  \end{aligned}
  \end{equation}
  Here $P^\sharp,Q^\sharp$ denote the parts of $\mathcal P^{(1)},\mathcal
  C_U^{(1)}$ quadratic in the $y_i$, evaluated at $y=1$, $y_1=\varphi$,
  $y_2=D_0\varphi+\varphi^2$ and $j_i=D_0^i(\hat hm)$, and
  $T=2(Q^\sharp-2P^\sharp)/m$.
\item Suppose $\pi_y\le0$, and put $y_*=(y)_0$, $V=D_0y_*$. Then
  \begin{equation}\label{eq:D7-bounded}
  \begin{aligned}
    D_0V={}&(2\hat h-1)mV+\bigl[(8\hat h^2-2\hat h)m^2-2\hat h\,ac\bigr]y_*
     +\bigl(\tfrac12E+(\tfrac12-2\hat h)q\bigr)m^2\\
     &+(1-3\hat h)Im+(6\hat h^2-2\hat h)a+ac\bigl(-\tfrac12E+\hat hq-\tfrac12q\bigr),
  \end{aligned}
  \end{equation}
  and $j=\hat hm+\eta T+(\text{higher order})$, where now $P^\sharp,Q^\sharp$
  denote $\mathcal P^{(1)},\mathcal C_U^{(1)}$ evaluated at $y=y_*$,
  $y_1=V$, $y_2=D_0V$, $j_i=D_0^i(\hat hm)$, and
  \begin{equation}\label{eq:D7-R}
    T=2(Q^\sharp-2P^\sharp)/m,\qquad
    R:=D_0T-(1+2\hat h)mT-4P^\sharp+2a\hat hy_*=0 .
  \end{equation}
  Giving $m,y_*,V$ the weights $1,1,2$, $R$ is a Laurent polynomial in
  $m$, of degree at most two in $(y_*,V)$, of weight at most four, with
  part of weight four
  \begin{equation}\label{eq:D7-R4}
  \begin{aligned}
    R_4={}&2\hat h(\hat h-1)(2\hat h-1)(2\hat h^2+4\hat h+3)\,m^4
     +(120\hat h^3-52\hat h^2+4\hat h)\,m^2y_*^2\\
     &+(-24\hat h^2-28\hat h+12)\,my_*V+(12\hat h-4)\,V^2 .
  \end{aligned}
  \end{equation}
  The part of $R$ quadratic in $(y_*,V)$ agrees with
  \eqref{eq:D7-subcritical}.
\end{enumerate}
\end{lemma}

\begin{proof}
(a) Since $\pi(\eta)=-1$, the formula for $\varphi$ follows from
$(D\eta/\eta)_0=2(m-j_*)=2(1-\hat h)m$. The constant term of $\mathcal
H/(fy)$ comes only from the part of $\mathcal H^{(0)}$ linear in the
$y_i$, evaluated with $(y_i/y)_0$ (thus $(y_2/y)_0=D_0\varphi+\varphi^2$)
and $j_i=D_0^i(\hat hm)$; this gives \eqref{eq:D7-B}. The first
correction of $j$ comes from the terms of $\eta\mathcal C_U^{(1)}-
2\eta\mathcal P^{(1)}$ quadratic in the $y_i$, which have order
$\eta y^2$; by Lemma~\ref{lem:D7-constant} it is $\eta y^2T$ with
$-\frac m2T+Q^\sharp-2P^\sharp=0$. The coefficient of $\eta y^2$ in
$\mathcal P/f$ then gives the first line of \eqref{eq:D7-subcritical}:
$\mathcal P^{(0)}$ contains $\frac34mj-\frac14j_1$, and
$D(\eta y^2T)=\eta y^2\bigl(D_0T+2((1-\hat h)m+\varphi)T\bigr)+\dotsb$.

(b) The constant term of $\mathcal H/f$ is $\mathcal H^{(0)}$ at
$y_i=D_0^iy_*$, $j_i=D_0^i(\hat hm)$; its vanishing is
\eqref{eq:D7-bounded}. As in (a), the first correction of $j$ is $\eta T$,
and the coefficient of $\eta$ in $\mathcal P/f$ gives $R=0$; the last
term of $R$ comes from the term $2a\eta y$ of $Dm$, which enters through
$j_1=D(\hat hm)+\dotsb$. The explicit forms of \eqref{eq:D7-B},
\eqref{eq:D7-subcritical}, \eqref{eq:D7-bounded}, \eqref{eq:D7-R4}, the
degree and weight statements on $R$ and the agreement of the quadratic
parts are verified by
certificate~\cert{sec07_nondegenerate/sec07_07_low_pole_order}.
\end{proof}

\parhead{Exclusion of $0<\pi_y<\frac12$}

\begin{lemma}\label{lem:D7-subcritical}
It is impossible that $0<\pi_y<\frac12$.
\end{lemma}

\begin{proof}
\emph{Step 1: $\hat h\in\{0,\frac49\}$, $c=0$ and $\varphi=\hat hm$.}
Let $w=\lim\varphi/m$ at $m=\infty$. Since $y_*\neq0$ is algebraic over
$\C(m)$, $D_0y_*/(my_*)$ tends to the leading exponent of $y_*$, a
rational number; hence $w-2\pi_y(\hat h-1)\in\Q$. Dividing
\eqref{eq:D7-B} by $m^2$ and the bracket of \eqref{eq:D7-subcritical} by
$m^4$ and letting $m\to\infty$ gives
\[
  w^2+(2-2\hat h)w+2\hat h-8\hat h^2=0,\qquad
  (3\hat h-1)\bigl(w^2-(2\hat h+3)w+10\hat h^2-\hat h\bigr)=0 .
\]
We call these two equations, which express the vanishing of the
coefficients of the highest powers of $m$, the \emph{indicial
equations} of \eqref{eq:D7-B} and \eqref{eq:D7-subcritical} at
$m=\infty$. If $\hat h=\frac13$, the first equation is $9w^2+12w-2=0$, whose roots are
irrational, while $w\in\Q$ because $\hat h$ and $\pi_y$ are rational; this
is impossible. Otherwise $w$ is a common root of the two quadratics, and
their resultant gives $\hat h(9\hat h-4)(36\hat h^2-16\hat h-5)=0$. If
$36\hat h^2-16\hat h-5=0$, then $\hat h$ is irrational and the common
root is $w=\hat h+\frac12$ (the difference of the two quadratics is
$5(w-\hat h-\frac12)$ modulo $36\hat h^2-16\hat h-5$); then
$w-2\pi_y(\hat h-1)=(1-2\pi_y)\hat h+\frac12+2\pi_y$ is irrational because
$\pi_y\neq\frac12$, a contradiction. Hence $\hat h\in\{0,\frac49\}$, and
for these values the greatest common divisor of the two quadratics is
$w-\hat h$, so $w=\hat h$.

For $\hat h\in\{0,\frac49\}$ we have $3\hat h-1\neq0$, so the bracket of
\eqref{eq:D7-subcritical} vanishes, and so does its $D_0$-derivative
computed with \eqref{eq:D7-B}. The resultant of these two polynomials
with respect to $\varphi$ is a polynomial in $m$ whose leading term is a
nonzero constant times $(ac)^2m^{12}$ (for $\hat h=0$), resp.\
$ac\,m^{14}$ (for $\hat h=\frac49$). It vanishes identically
(Lemma~\ref{lem:A2-resultant}), so $ac=0$, hence $c=0$. With $ac=0$ the
bracket shows that $\varphi/m$ is a root of a quadratic with constant
coefficients, hence constant, and $\varphi=\hat hm$ because $w=\hat h$.
All these resultants and greatest common divisors are verified by
certificate~\cert{sec07_nondegenerate/sec07_07_low_pole_order}.

\emph{Step 2: a rescaled parameter.} Put
$\tilde\eta=\eta\,m^{-2(1-\hat h)}$ and $\lambda=1-2\pi_y>0$; since
$m^{-2(1-\hat h)}\in\Bbbk^\times$, $\tilde\eta$ may serve as Puiseux
parameter. Then
\begin{gather*}
  D\log\tilde\eta=-2(j-\hat hm)-2(1-\hat h)\,\frac{Dm-m^2}{m},\\
  y\sim k_0m^{\hat h}\tilde\eta^{-\pi_y},\qquad
  W:=\eta y^2\sim k_0^2m^2\tilde\eta^{\lambda},\qquad k_0\neq0 .
\end{gather*}
Indeed, since $\varphi=\hat hm$ and $D\log\tilde\eta$ has zero constant
term ($ac=0$), the coefficient $[\tilde\eta^{-\pi_y}]y$ has logarithmic
derivative $\hat hm$ with respect to $D_0=m^2\,d/dm$, so it equals
$k_0m^{\hat h}$. From now on we fix $\tilde\eta$, first take a
coefficient of the expansion in $\tilde\eta$, and then its degree at
$m=\infty$. We shall compute the part of degree $6$ of the coefficients
of $\tilde\eta^{2\lambda}$ in $\mathcal P/f$ and $\mathcal C_U/f^2$, and
the part of degree $4+\hat h$ of the coefficient of
$\tilde\eta^{\lambda-\pi_y}$ in $\mathcal H/f$.

\emph{Step 3: degree bounds.} We first prove the following degree
bounds.
\begin{enumerate}[label=(\roman*)]
\item $j-\hat hm$ starts at $\tilde\eta^{\lambda}$, with coefficient
  $gk_0^2m^3$, where $g=1$ for $\hat h=0$ and $g=-\frac{31}9$ for
  $\hat h=\frac49$; this follows from $T=gm$, which is the value of $T$ in
  (a) of Lemma~\ref{lem:D7-leading} at $ac=0$, $\varphi=\hat hm$. Further
  $Dm-m^2=2a\eta y-a^2\eta^2$ starts at $\tilde\eta^{\lambda+\pi_y}$.
\item For $-\pi_y<\sigma<\lambda-\pi_y$ the coefficient
  $[\tilde\eta^\sigma]y$ satisfies the linear Euler equation obtained from
  \eqref{eq:D7-bounded}: in this range the corrections of $j$ and of
  $D\log\tilde\eta$ (which start at $\tilde\eta^\lambda$) and the cubic
  terms of $\eta\mathcal H^{(1)}$ (which start at
  $\tilde\eta^{1-3\pi_y}=\tilde\eta^{\lambda-\pi_y}$) do not yet enter. The
  equation is inhomogeneous only for $\sigma=0$, where the inhomogeneous
  term divided by $m^2$ has degree at most $0$. The left-hand side
  divided by $m^2$ maps $m^d$ to $(d-\hat h)(d-\hat h+2)\,m^d$; we call
  $(d-\hat h)(d-\hat h+2)$ its indicial polynomial. It does not vanish
  for $d>\hat h$. Taking Puiseux coefficients at $m=\infty$, these
  coefficients of $y$ have degree at most $\hat h$.
\item Give $m,j_l,y_l$ the weights $1,l+1,l+1$. By the weight bound in
  the proof of Lemma~\ref{lem:D6-counting} (valid since $Fh=-hI/2$), the
  polynomials $\mathcal P^{(i)},\mathcal C_U^{(i)},\mathcal H^{(i)}$ have
  weight at most $2+2i$, $2+2i$, $3+2i$. A leading term of $y_l$ has
  degree $\hat h+l$, and of $j_l$ degree $l+1$.
\item At $\tilde\eta^{\lambda-\pi_y}$, the contributions to $\mathcal
  H/f$ from the corrections of $j-\hat hm$ and of $D\log\tilde\eta$, and
  from the cubic terms in the $y_i$ of $\eta\mathcal H^{(1)}$, have degree
  at most $4+\hat h$. For example, a cubic term of $\eta\mathcal H^{(1)}$
  reaches this power of $\tilde\eta$ only with the leading terms of its
  three factors $y_l$, so its degree is at most
  $5-3+3\hat h+2(1-\hat h)=4+\hat h$ (recall $\eta=m^{2(1-\hat h)}\tilde
  \eta$). In the terms of $\mathcal H^{(0)}$, uncorrected factors give
  degree at most $2+\hat h$, and one correction of $j-\hat hm$ or of
  $D\log\tilde\eta$ adds at most two. Hence $[\tilde\eta^{\lambda-\pi_y}]y$
  has degree at most $2+\hat h$: a leading term of larger degree would
  have to satisfy the homogeneous indicial equation of (ii).
\item At $\tilde\eta^{2\lambda}$, the terms $\eta\mathcal P^{(1)}$,
  $\eta\mathcal C_U^{(1)}$ are needed at $\tilde\eta^{\lambda-2\pi_y}$
  (as $\eta\propto\tilde\eta^{\lambda+2\pi_y}$). Their quadratic terms in
  the $y_i$ may contain the top correction of $y$ from (iv), or one of the
  corrections of $j$ and of $D\log\tilde\eta$ at $\tilde\eta^\lambda$;
  uncorrected, two factors $y_l$ give degree at most
  $4-2+2\hat h+2(1-\hat h)=4$, and one correction adds at most two. A
  term with a single factor $y_l$ needs its coefficient at index
  $\lambda-2\pi_y<\lambda-\pi_y$, where no correction is available; its
  degree is at most $4-1+\hat h+2(1-\hat h)=5-\hat h<6$. Terms without
  $y_l$ contribute only if $2\lambda=1$, uncorrected, with degree at most
  $6-2\hat h$; this is $<6$ for $\hat h=\frac49$, and for $\hat h=0$ the
  part of degree four in $m$ of the $y$-free parts of $\mathcal
  P^{(1)},\mathcal C_U^{(1)}$ vanishes at $j_i=0$; this vanishing is
  verified by
  certificate~\cert{sec07_nondegenerate/sec07_07_low_pole_order}. Of
  $\eta^2\mathcal P^{(2)}$, $\eta^2\mathcal
  C_U^{(2)}$ only the quartic terms in the $y_i$ contribute, and higher
  powers of $\eta$ do not contribute. The factor $Dm-m^2$ enters here with
  $y$ at index $\lambda-2\pi_y$, hence with degree at most $2-\hat h$,
  and does not reach the top degree. Products of $D\log\tilde\eta$ with
  corrections of $j$ need only the two terms at $\tilde\eta^\lambda$.
  Finally, by Lemma~\ref{lem:D7-constant} the coefficient of $j$ at
  $\tilde\eta^{2\lambda}$ has degree at most five.
\end{enumerate}

\emph{Step 4: the top parts.} Put $V_0=k_0^2m^2\tilde\eta^\lambda$. Write
the term of degree $2+\hat h$ of $[\tilde\eta^{\lambda-\pi_y}]y$ as
$k_0m^{\hat h}\tilde\eta^{-\pi_y}\,\delta_1V_0$ and the term of degree four
of $[\tilde\eta^{2\lambda}](j/m)$ as $\delta_2V_0^2$, with constants
$\delta_1,\delta_2$ (possibly zero). As far as the required terms are
concerned, $W=V_0+2\delta_1V_0^2$, and the computation of the top parts
may be carried out with
\[
  \frac jm=\hat h+gW+g_2W^2,\qquad \frac{Dy}{my}=\hat h+\varphi_1W,\qquad
  \frac Dm\log m=1,\qquad \frac Dm\log W=2\Bigl(1+\frac{Dy}{my}-\frac jm\Bigr),
\]
where $g_2=\delta_2-2g\delta_1$ and $\varphi_1=2\pi_yg+2\delta_1$ (the
constant term of $\frac Dm\log V_0$ is $2$). These formulas serve only to
compute the specified coefficients; the coefficients not listed need not
vanish. Concretely, in the parts of top weight of $\mathcal P/f$,
$\mathcal H/f$, $\mathcal C_U/f^2$, divided by $m^2$, $m^2y$, $m^2$, write
$j_i$ as $m^{1+i}$ and $y_i$ as $ym^i$ times normalised quantities; a
monomial with $\eta^l$ and an uncancelled factor $y^d$ then carries the
power $m^{2l-d}$, which equals $W^l(m^2/y^2)^{l-d/2}$, where $d$ is an
even integer with $0\le d\le2l$, and the top part is obtained by keeping
$d=2l$. For the term of $\mathcal H$ linear in $W$, the division by $y$
requires only the leading term and corrections of the same order,
because the equations of lower order hold. The coefficients of $W^2$ in
$\mathcal P/(fm^2)$ and $\mathcal C_U/(f^2m^2)$ and of $W$ in
$\mathcal H/(fm^2y)$ must vanish; they are
\[
  \begin{array}{c|rr}
    &\hat h=0&\hat h=\frac49\\ \hline
    \mathcal P&-3\varphi_1-\tfrac12g_2+1&-\tfrac53\varphi_1-\tfrac12g_2+\tfrac{31}{27}\\[2pt]
    \mathcal C_U&-4\varphi_1-\tfrac32g_2+10&\tfrac43\varphi_1-\tfrac32g_2+\tfrac{2014}{27}\\[2pt]
    \mathcal H&\varphi_1+2&\varphi_1+14
  \end{array}
\]
In both columns the three affine equations in $(\varphi_1,g_2)$ are
inconsistent (for $\hat h=0$ the first and third give $\varphi_1=-2$,
$g_2=14$, and then the second equals $-3$; for $\hat h=\frac49$ the
second then equals $-\frac{473}{27}$). The entries of the table,
computed from the parts of top weight with the substitutions above, and
the inconsistency are verified by
certificate~\cert{sec07_nondegenerate/sec07_07_low_pole_order}.
\end{proof}

\parhead{Bounded $y$: the value of $\hat h$}
From now on $\pi_y\le0$; we use part~(b) of
Lemma~\ref{lem:D7-leading}.

\begin{lemma}\label{lem:D7-bounded-first}
If $\pi_y\le0$, then $\hat h=0$ and $\deg_my_*<1$.
\end{lemma}

\begin{proof}
\emph{Step 1: the degree of $y_*$.} Let $w=\deg_my_*$. If $w>1$, divide
\eqref{eq:D7-bounded} by $m^2y_*$ and the part of $R$ quadratic in
$(y_*,V)$ by $m^2y_*^2$; since $R$ has degree at most two in $(y_*,V)$,
this quadratic part dominates the terms of weight four and lower. We
obtain the two indicial equations of the proof of
Lemma~\ref{lem:D7-subcritical}, Step~1, now with $w$ itself rational.
They allow only $w=\hat h\in\{0,\frac49\}$, contradicting $w>1$. If $w=1$,
the indicial equation of \eqref{eq:D7-bounded} gives $3-8\hat h^2=0$. If
$w<1$ (including $y_*=0$), the term $m^4$ dominates in $R$, so
$2\hat h(\hat h-1)(2\hat h-1)(2\hat h^2+4\hat h+3)=0$; as $\hat h$ is real
and $2\hat h^2+4\hat h+3>0$, we get $\hat h\in\{0,\frac12,1\}$.

\emph{Step 2: a degree bound in all orders.} Put $z=m^2\eta$, and denote
by $[\eta^k]g\in\Bbbk$ the coefficient of $\eta^k$ in $g$. We claim that
$[\eta^k]j$ and $[\eta^k]y$ have degree at most $1+2k$ for all
$k\in\frac1N\Z_{\ge0}$. We argue by induction on $k$, using for each
comparison the coefficientwise rules of Remark~\ref{rem:A2-double} for
two successive valuations; the two valuations are never interchanged. Give $m,j,y$ the
weight one and $\eta$ the weight $-2$; then $D$ raises weights by at
most one, and by the bounds in Step~3(iii) of the previous proof,
$\mathcal P/f$, $\mathcal C_U/f^2$, $\mathcal H/f$ have weight at most
$2,2,3$. The coefficient $[\eta^k]j$ is obtained from
$\mathcal C_U/f^2-2\mathcal P/f$ through the linear term $-\frac m2$ of
Lemma~\ref{lem:D7-constant}, and therefore satisfies the bound. Then
$[\eta^k]y$ is obtained from $\mathcal H/f$, whose part linear in the
$y_i$ maps $m^\sigma\eta^k$ to the indicial polynomial
\[
  d^2+(2-2\hat h)d+2\hat h-8\hat h^2,\qquad d=\sigma+2k(1-\hat h),
\]
times $m^{\sigma+2}\eta^k$, up to terms of lower degree in $m$; indeed
the part of top degree of $D(m^\sigma\eta^k)$ is $d\,m^{\sigma+1}\eta^k$,
because $(Dm)_0=m^2-ac$ and $(D\eta/\eta)_0=2(m-j_*)=2(1-\hat h)m$. If
$\sigma\ge1+2k$ and $k>0$, then
$d\ge1+2k(2-\hat h)>1$. For
$\hat h\in\{0,\frac12,1\}$ the number $d$ is rational, and the indicial
polynomial has no rational root larger than one; for $8\hat h^2=3$ it
factors as $(d-1)(d+3-2\hat h)$, with both roots at most one. This proves
the bound, and shows that the coefficients of degree exactly $1+2k$ are
determined successively. Their parts at non-integer $k$ vanish by
induction, since the initial terms sit at $k=0$ and the right-hand sides
contain only integer powers of $z$.

\emph{Step 3: the top series.} Keeping the parts of degree $1+2k$ we
obtain formal series $j=m\Phi(z)$, $y=m\Psi(z)$ (top parts), with
$\Phi(0)=\hat h$, $\Psi(0)=\lim y_*/m$. Writing $j_i=m^{1+i}\Phi_i$ and
$y_i=m^{1+i}\Psi_i$ at top degree, both families satisfy
\[
  \Phi_{i+1}=(i+1)\Phi_i+(4-2\Phi)\,z\partial_z\Phi_i,\qquad
  \Psi_{i+1}=(i+1)\Psi_i+(4-2\Phi)\,z\partial_z\Psi_i .
\]
Let $\widehat{\mathcal P},\widehat{\mathcal H},\widehat{\mathcal C}_U$ be the
top parts of $\mathcal P/(fm^2)$, $\mathcal H/(fm^3)$, $\mathcal
C_U/(f^2m^2)$. Order by order we solve $\widehat{\mathcal C}_U-2\widehat{\mathcal
P}=0$ for the coefficient of $\Phi$ and $\widehat{\mathcal H}=0$ for that
of $\Psi$, and test $\widehat{\mathcal P}$. For $\hat h=\frac12$ and
$\hat h=1$ (where $\Psi(0)=0$) the coefficient of order two of
$\widehat{\mathcal P}$, after the other two equations have been solved,
is $\frac{551}8$, resp.\ $280$. For $8\hat h^2=3$, put $\Psi(0)=v$; the
coefficient of order one of $\widehat{\mathcal P}$ is
$-\frac1{64}(528\hat hv^2+66\hat h-328v^2-51)$, and its resultant with
the coefficient of order two with respect to $v$ is coprime to
$8\hat h^2-3$; by Lemmas~\ref{lem:A2-resultant} and~\ref{lem:A2-gcd}(a)
the two coefficients cannot vanish together. These values and the
coprimality are verified by
certificate~\cert{sec07_nondegenerate/sec07_07_low_pole_order}. Hence
only $\hat h=0$ remains, and then $w<1$ by Step~1.
\end{proof}

\parhead{The case $\hat h=0$: the constant term of $y$ and corrections of fractional order}

\begin{lemma}\label{lem:D7-h-zero}
Suppose $\pi_y\le0$, so that $\hat h=0$. Then $E=-q$, $I=0$, and in the
expansion of $y$
\[
  y_*=\beta_0+\frac{\beta_2}{m^2}\quad(c=0),\qquad
  y_*=\beta_0\quad(c\neq0),
\]
with constants $\beta_0=-q/2$ and $\beta_2\in\{0,-a/20\}$ (and $\beta_2=0$ if
$c\neq0$). Moreover
\begin{align}
  aK^2q&=-4a\beta_0+3aKq-2aq-(48\beta_0+28Kq-60q)\,\beta_2\qquad(c=0),
  \label{eq:D7-seven}\\
  Kq&=4q\qquad(c\neq0),\nonumber
\end{align}
and, for $c\neq0$, with $M=cF^2q/a-K^2q$,
\begin{equation}\label{eq:D7-eight}
\begin{aligned}
0&=M-12\beta_0^2c-4\beta_0cKq+6\beta_0cq-4\beta_0-36\beta_2^2c+3Kq-2q,\\
0&=3M-32\beta_0^2c-12\beta_0cKq+20\beta_0cq-8\beta_0+24\beta_2^2c+10Kq-8q,\\
0&=M-8\beta_0^2c-4\beta_0cKq+8\beta_0cq+4Kq-4q,\\
0&=\beta_2\,(-24\beta_0c-9cKq+18cq-2).
\end{aligned}
\end{equation}
Finally, among the exponents $0<k<1$ of $\eta$, the expansion of $y$ has
no term if $c=0$, and only terms with $k\ge\frac12$ if $c\neq0$.
\end{lemma}

\begin{proof}
\emph{Step 1: the constant term $y_*$.} For $\hat h=0$,
\eqref{eq:D7-bounded} reads $D_0^2y_*+mD_0y_*=\frac12(E+q)(m^2-ac)+Im$.
At $m=\infty$ the indicial polynomial of the left-hand side is $d(d+2)$
(as in Step~3(ii) of the proof of Lemma~\ref{lem:D7-subcritical}), so
$y_*$ has no terms of positive degree, and comparing the coefficients of
$m^2$ gives $E=-q$. Solving the remaining equation
$D_0^2y_*+mD_0y_*=Im$,
\[
  y_*=\beta_0-\frac Im+\frac{\beta_2}{m^2}\quad(c=0),\qquad
  y_*=\beta_0+\frac{\beta_2\,m}{\sqrt{m^2-ac}}\quad(c\neq0,\ \text{where }I=0
  \text{ because }cI=0).
\]
Substitute into $R=0$ from \eqref{eq:D7-R}. If $c=0$, the coefficients of
$m^{-2}$ and $m^{-1}$ give $\beta_2(a+20\beta_2)=0$ and $I(2a+47\beta_2)=0$; as
$2a+47\beta_2\neq0$ for $\beta_2\in\{0,-a/20\}$, we get $I=0$, and the constant
term gives \eqref{eq:D7-seven}. If $c\neq0$, comparing the rational and
the radical parts gives \eqref{eq:D7-eight}; the second line minus twice
the first minus the third is $96c\beta_2^2=0$, so $\beta_2=0$. These coefficient
identities are verified by
certificate~\cert{sec07_nondegenerate/sec07_07_low_pole_order}.

\emph{Step 2: the next top series.} We repeat the induction of
Lemma~\ref{lem:D7-bounded-first}, Step~2, with the target bounds $2k-1$
for $[\eta^k]j$ and $2k$ for $[\eta^k]y$; here $j_*=0$ and $y_*$ is
bounded. Give $m,j,y$ the weights $1,-1,0$ and $\eta$ the weight $-2$;
after the substitutions \eqref{eq:D7-constant}, $\hat h=0$ and $E=-q$,
the polynomials $\mathcal P,\mathcal H,\mathcal C_U$ have weight at most
$2,4,4$. The determination of $[\eta^k]j$ is unchanged, and the
indicial polynomial of $\mathcal H/f$ is now $d(d+2)$ with $d\ge4k>0$. In
this and the next comparison, $D$ acts on the specified top part of
$m^d\mathcal X(z)$, for a formal series $\mathcal X$, as $m^{d+1}(d+4z\partial_z)\mathcal X$, because the top parts of
$Dm/m^2$ and of $(D\log z)/m$ are $1$ and $4$. Write the top parts as
$j=m^{-1}\Phi(z)$, $y=\Psi(z)$, and $\mathcal D=4z\partial_z$. After
multiplication by $z$, $z$, $z^2$ (to clear negative powers), $\mathcal
H$ gives $\mathcal D(\mathcal D+2)\Psi=0$, so $\Psi=\beta_0$; $\mathcal P$
gives $(4-\mathcal D)\Phi=0$, so $\Phi=k_1z$; and $\mathcal C_U$ gives
\[
  \Bigl[-\frac{k_1}2+\frac12\Bigl(\beta_0+\frac q2\Bigr)^2\Bigr]z
  +\frac{33}2k_1z^2=0 .
\]
Hence $k_1=0$ and $\beta_0=-q/2$. For $c\neq0$ we have $\beta_2=0$, and
subtracting the first line of \eqref{eq:D7-eight} from the third (at
$\beta_0=-q/2$, $\beta_2=0$) eliminates $M$ and gives $Kq-4q=0$. These top parts
are verified by
certificate~\cert{sec07_nondegenerate/sec07_07_low_pole_order}.

\emph{Step 3: corrections of fractional order.} Since $j=O(\eta)$, modulo $\eta$
the equation $\mathcal H/f=0$ is \eqref{eq:D7-bounded} with $D_0$
replaced by $D_0+2m\eta\partial_\eta$. Since $j\equiv\eta T$ modulo
$\eta^2$, the relation $R=0$ also holds modulo $\eta$ after the same
replacement. In the parameter $\zeta=\eta/(m^2-ac)$ this derivation is
$D_0$ at fixed $\zeta$. Hence, in the expansion of $y$ up to (but
excluding) exponent one, $\beta_0$ and $\beta_2$ are replaced by Puiseux
polynomials $\beta_0(\zeta)$, $\beta_2(\zeta)$ with constant coefficients, and
\eqref{eq:D7-seven}, \eqref{eq:D7-eight} and $\beta_2(a+20\beta_2)=0$ hold
coefficientwise modulo $\zeta$, in the respective cases. If $c=0$, then
$\beta_2$ is a simple root of $\beta_2(a+20\beta_2)$ and the coefficient
$-(4a+48\beta_2)$ of $\beta_0$ in \eqref{eq:D7-seven} is nonzero, so there are
no such corrections. If $c\neq0$, \eqref{eq:D7-eight} gives $\beta_2^2\equiv0$
modulo $\zeta$, and the third line of \eqref{eq:D7-eight}, as a function of
$\beta_0$ at $\beta_0=-q/2$, $Kq=4q$, has vanishing first derivative and nonzero
second derivative; hence $(\beta_0+q/2)^2\equiv0$ modulo $\zeta$. So any
correction has exponent at least $\frac12$.
\end{proof}

\parhead{Bounded $y$: the final contradiction}

\begin{lemma}\label{lem:D7-final}
It is impossible that $\pi_y\le0$.
\end{lemma}

\begin{proof}
\emph{Step 1.} We now write $j=m^{-3}\Phi(z)$ and
$y=-\frac q2+m^{-2}\Psi(z)$ for the top parts. For these, $\mathcal P,
\mathcal H,\mathcal C_U$ have weight at most $0,2,2$. In the induction of
Lemma~\ref{lem:D7-h-zero}, the coefficients of $y$ with $0<k<\frac12$ are
already excluded, and for the others $d\ge4k-2\ge0$, with a free
coefficient when equality holds. The term of $\Psi$ with $k=0$ is $\beta_2$.
The equation $\mathcal H$ gives $(\mathcal D-2)\mathcal D\Psi=0$, so
$\Psi=\beta_2+k_3\sqrt z$. The equation $\mathcal P$ gives
\[
  \tfrac14(6-\mathcal D)\Phi+z\Bigl\{\tfrac18a(Kq-4q)+\tfrac32q\beta_2\Bigr\}=0,
\]
so $\Phi=k_1z+k_2z^{3/2}$ with $k_1=-\frac14a(Kq-4q)-3q\beta_2$. After
multiplication by $z^2$, the part of $\mathcal C_U$ of this weight that
involves the $j_i$ is
\[
  \Phi-\tfrac12\Phi_1+z\bigl(-\tfrac12\Phi_1+\tfrac14\Phi_2+\tfrac14\Phi_3\bigr),
  \qquad \Phi_0=\Phi,\quad \Phi_{i+1}=(\mathcal D+i-3)\Phi_i ;
\]
$\mathcal C_U$ does not depend on the underived $y$, and all positive
derivatives of $m^{-2}\sqrt z$ vanish at this weight, since
$(-2+\mathcal D)\sqrt z=0$. Hence the coefficients of $z^{3/2}$ and $z^2$ in
$\mathcal C_U$ give $-\frac12k_2=0$ and $\frac32(k_1-aq)=0$. (In all these
steps the top parts were only multiplied by powers of $z$ to clear
negative powers.) Comparing the two expressions for $k_1$,
\[
  c\neq0\ \Longrightarrow\ q=Kq=0,\qquad
  c=0\ \Longrightarrow\ Kq=-12q\beta_2/a .
\]
For $c\neq0$ the linear part of the first and fourth lines of
\eqref{eq:D7-eight} at $\beta_0=\beta_2=0$ is invertible (it is
$(-4\beta_0,-2\beta_2)$), so in this case, too, there are no corrections with
$0<k<1$. The statements on $\mathcal P$ and $\mathcal C_U$ in this step
are verified by
certificate~\cert{sec07_nondegenerate/sec07_07_low_pole_order}.

\emph{Step 2.} Finally write
\[
  j=aqz\,m^{-3}+m^{-5}\Phi(z),\qquad
  y=-\frac q2+\beta_2m^{-2}+m^{-4}\Psi(z).
\]
The target weights of $\mathcal P,\mathcal H,\mathcal C_U$ are $-2,0,0$. For
$k\ge1$ we have $d\ge4k-4\ge0$, so the induction still applies. If
$c\neq0$, the two prescribed non-constant leading terms vanish ($q=0$,
$\beta_2=0$). If $c=0$, then $Dm/m^2-1$ and $(D\log z)/m-4$ are lower by at
least four weights, so when the prescribed terms are differentiated these
corrections do not reach the target weights. The top equation of
$\mathcal H$ is
\begin{gather*}
  \tfrac14(\mathcal D-4)(\mathcal D-2)\Psi
  +\tfrac18z\,\bigl(F^2q-2a^2c-4aq^2\bigr)=0\qquad(\beta_2=0),\\
  \tfrac14(\mathcal D-4)(\mathcal D-2)\Psi
  +\tfrac18z\,\bigl(F^2q-\tfrac{17}5aq^2\bigr)=0\qquad(\beta_2=-a/20).
\end{gather*}
The operator $(\mathcal D-4)(\mathcal D-2)$ multiplies $z^k$ by
$(4k-4)(4k-2)$, which vanishes at $k=1$ and $k=\frac12$. The vanishing at
$k=1$ means that the coefficient of $z$ in the equation is the constant
$\frac18(F^2q-2a^2c-4aq^2)$, resp.\ $\frac18(F^2q-\frac{17}5aq^2)$, which
therefore vanishes; this fixes the value of $F^2q$. The vanishing at
$k=\frac12$ means that the equation does not determine the coefficient
of $\sqrt z$ in $\Psi$. A term $\sqrt z$ in $\Psi$ would be a term
$m^{-3}\eta^{1/2}$ of $y$, that is, a
correction with exponent $\frac12\in(0,1)$; such corrections were
excluded in Lemma~\ref{lem:D7-h-zero} ($c=0$) and in Step~1 ($c\neq0$).
Hence $\Psi$ consists of its linear term only. The equation $\mathcal P$
gives
\[
  \tfrac14(8-\mathcal D)\Phi=l_1z,\qquad
  l_1=\begin{cases}0,&\beta_2=0,\\ \tfrac{17}{400}a^2,&\beta_2=-a/20,\end{cases}
\]
so $\Phi=l_1z+l_2z^2$. The coefficient of $z^2$ in $\mathcal C_U$ gives
$l_2=-a^2$ (if $\beta_2=0$), resp.\ $l_2=-\frac65a^2+l_1$ (if $\beta_2=-a/20$); in
both cases $l_2\neq0$. But the coefficient of $z^3$ in $\mathcal C_U$ is
$\frac{33}2l_2$, which must vanish. This contradicts $a\neq0$. The top
equations of this step are verified by
certificate~\cert{sec07_nondegenerate/sec07_07_low_pole_order}.
\end{proof}

\begin{proof}[Proof of Proposition~\ref{prop:D7-low}]
By Lemma~\ref{lem:D7-subcritical} we have $\pi_y\le0$ (or $y=0$), which is
excluded by Lemma~\ref{lem:D7-final}.
\end{proof}

\subsection{Bounded \texorpdfstring{$j$}{j} and pole order of \texorpdfstring{$y$}{y} equal to one half}\label{sec:D8}

In this subsection we exclude the remaining case, in which $j$ is
bounded and $y$ has a pole of order exactly $\frac12$. Besides the axis
polynomials we use the formulas of Section~\ref{sec:D1} on the tube,
which give the derivatives of $j$, $y$, $f$ and $m$ along the fields $F$
and $U$, and the tools of Section~\ref{sec:algebra}. The mechanism is as
follows. The constant term $w$ of $y^2/f$ at $r=0$ is first shown to be
a constant (Lemma~\ref{lem:D8-w-constant}). Next, the iterated
derivatives of $\mathcal Rm$, where $\mathcal R=U/f$, along the
transverse field $F/y$ lie in the ideal generated by $1/y$, so their
leading terms vanish; evaluated at $m=\infty$, these conditions leave
two possibilities for $w$ and for the limit of $(j)_0/m$
(Lemma~\ref{lem:D8-transverse}). Finally, the parts of top degree in $m$
of the expansions of $j$ and $y$ form formal series that must satisfy
three equations; the first two determine them, and the third fails at
order $2$ or $4$ (proof of Proposition~\ref{prop:D8-half}). We begin
with a property of the axis that is also used in Section~\ref{sec:E5};
it does not depend on Hypothesis~\ref{hyp:D5-independent}.

\begin{lemma}\label{lem:D8-c-zero}
Assume $a_0\neq0$. If $c=0$ on $\gamma$, then $Kc=0$ on $\gamma$. In
particular, $ac=0$ implies $cI=0$ and $aKc=0$.
\end{lemma}

\begin{proof}
On the tube, $e\psi=0$, $F\psi=(B\cdot u)\,G$ and $eK\psi=cF\psi-GK\psi$.
The second identity follows from $e\times u=\nabla\psi/\ell$ and the
expression \eqref{eq:D1-u} of $u$ in the frame $(e,F,K)$: since
$\operatorname{vol}(e,K,F)=1$, one gets $\ang{e\times u,F}=\mu G$, and
$\ell\mu=C=B\cdot u$. The third follows from $[e,K]=-e+cF-GK$
(see \eqref{eq:D1-brackets}). On $\gamma$ we have $G=0$, $FG=a$, $KG=0$,
$i=0$, $Fc=0$ (Lemma~\ref{lem:D1-axis-values}(a)), $C=1$ (by the
normalisation \eqref{eq:setting-normalisation}) and $K\psi=0$ (as
$\dd\psi=0$ on $\gamma$); hence on $\gamma$
\[
  F^2\psi=a,\qquad KF\psi=FK\psi=0,\qquad K^2\psi=-c ,
\]
the last from $F(eK\psi)=e(FK\psi)-aK^2\psi$, whose left-hand side is
$F(cF\psi-GK\psi)=ca$ on $\gamma$ and whose first term on the right
vanishes on $\gamma$. Now let $c=0$ on $\gamma$. Apply $K$ to the
identity $e(FK\psi)-aK^2\psi=F(cF\psi-GK\psi)$ and restrict to $\gamma$.
For basic $T$ we have $K(eT)=-cFT=0$ on $\gamma$ by
\eqref{eq:D1-table-rules}, so the left-hand side
gives $-aK^3\psi$ (using $K^2\psi=0$ on $\gamma$), and the right-hand side
gives $aKc$. Thus $-aK^3\psi=aKc$ on $\gamma$. Finally $\psi$ has an
extremum on $\gamma$ (Proposition~\ref{prop:axis}), and along an integral
curve of $K$ starting on $\gamma$ its first two derivatives $K\psi$ and
$K^2\psi$ vanish; hence the third derivative $K^3\psi$ vanishes as well.
Since $a\neq0$, $Kc=0$. Only three derivatives of $\psi$ are used. If
$ac=0$, then $c=0$ because $a\neq0$, so $cI=0$ and $aKc=0$.
\end{proof}

\begin{proposition}\label{prop:D8-half}
Under Hypothesis~\ref{hyp:D5-independent} there is no expansion with
$\pi_j\le0$ and $\pi_y=\frac12$.
\end{proposition}

The proof occupies the rest of this subsection. All leading terms are
taken in the residue field of the valuation at $r=0$, that is, as
constant terms; this is compatible with $D$ by the chain rule and
Lemma~\ref{lem:D5-derivation}(b). Put
\[
  j_*=(j)_0,\qquad \varphi=(ey/y)_0,\qquad w=(y^2/f)_0\neq0 .
\]
By Lemma~\ref{lem:D5-derivation}(b), $D$ does not increase pole orders,
and on the residue field it acts as $D_0=(m^2-ac)\,d/dm$; by
\eqref{eq:D5-derivation}, $D\log(y^2/f)=2(ey/y+m-j)$, so
$D_0w/w=2(\varphi+m-j_*)$. Primes denote $D_0$ in this subsection.

\parhead{Leading equations}

\begin{lemma}\label{lem:D8-leading}
The constant terms $\mathcal P_0$, $\mathcal H_0$, $\mathcal C_{U,0}$ of
$\mathcal P/f$, $\mathcal H/(fy)$, $\mathcal C_U/f^2$, that is, their
coefficients of order zero in the expansion in $r$, are
\begin{equation}\label{eq:D8-leading}
\begin{aligned}
0=\mathcal P_0={}&\tfrac18\bigl[-(h+2)m^2+6mj_*+2mcI-ac(h+3)+aKc-2j_*'\bigr]\\
 &+w\bigl[\tfrac12(mj_*+m\varphi)+2j_*\varphi+\tfrac14ac-\varphi'-2\varphi^2\bigr],\\
0=\mathcal H_0={}&mj_*+\tfrac14m\varphi-2j_*^2-\tfrac12j_*\varphi-\tfrac12j_*'
   +\tfrac14(\varphi'+\varphi^2)\\
 &+w\bigl[\tfrac52m^2-mj_*+\tfrac{11}2m\varphi-4j_*\varphi-ac+2\varphi'+4\varphi^2\bigr],\\
0=\mathcal C_{U,0}={}&\Gamma(m)+\bigl(\tfrac34h+\tfrac52\bigr)mj_*-\tfrac32j_*^2
   -\tfrac34cIj_*-\tfrac12j_*'\\
 &+w\bigl[-\tfrac14hm^2+6mj_*+\tfrac54mcI+(3h+\tfrac92)m\varphi-18j_*^2
   -5j_*\varphi\\
 &\qquad-ac\,h-\tfrac32ac+aKc-2j_*'-3cI\varphi-\tfrac12\varphi'-\tfrac52\varphi^2\bigr]\\
 &+w^2\bigl[\tfrac{21}2m^2+10mj_*+13m\varphi-16j_*^2+24j_*\varphi-ac
   +4j_*'-32\varphi^2\bigr],
\end{aligned}
\end{equation}
where $\Gamma$ is the polynomial of degree at most three of
\eqref{eq:D7-jstar}, independent of $j$ and $y$, with
\[
  \Gamma(m)=-\frac{hI+2Fh}{8a}\,m^3
  +\Bigl(-\frac38\mathcal K-\frac h2-1\Bigr)m^2+O(m).
\]
\end{lemma}

\begin{proof}
Substitute the expressions of Lemma~\ref{lem:D5-polynomials} for
$L,t,X,Y$ and their $D$-derivatives, write $y_i=y\cdot(y_i/y)$ with
$(y_1/y)_0=\varphi$ and $(y_2/y)_0=\varphi'+\varphi^2$, and take constant
terms; $\mathcal C_U$ is the polynomial $U\mathcal P$ computed on the tube,
not divided by $S$. None of the three expressions has a term of
negative order. The formulas \eqref{eq:D8-leading}, together with the
stated coefficients of $\Gamma$, are verified by
certificate~\cert{sec07_nondegenerate/sec07_08_half_order_transverse_pole}.
\end{proof}

\parhead{The coefficient $w$ is constant}

\begin{lemma}\label{lem:D8-w-constant}
The element $w$ is a nonzero constant. Consequently $\varphi=j_*-m$,
the function $\chi=j_*/m$ is bounded at $m=\infty$, and $2Fh+hI=0$.
\end{lemma}

\begin{proof}
By the constancy criterion of Lemma~\ref{lem:A2-constancy} it suffices
to show that $w$ has no pole on any branch over any point of the
projective $m$-line.

\emph{Finite ordinary points.} Let $m_0^2\neq ac$, and let $\tau$ be a
local parameter with $D_0=d/d\tau$ (the local time
$\tau=\int dm/(m^2-ac)$). By Lemma~\ref{lem:A2-one-variable}(b), all
quantities are Puiseux series in $\tau$ (the point may be a branch point
over the $m$-line), so the exponents $k$, $\lambda$ below may be rational.
Suppose $w$ has a pole of order $k>0$. Then $D_0w/w=-k/\tau+o(\tau^{-1})$,
so $\varphi=j_*-m-k/(2\tau)+o(\tau^{-1})$. If $j_*$ had a pole of order
larger than one, the term $-24w^2j_*^2$ (from
$-16j_*^2+24j_*\varphi-32\varphi^2$) would be the unique term of highest
order in $\mathcal C_{U,0}$. So $j_*=\lambda/\tau+o(\tau^{-1})$ with some
$\lambda$ (possibly zero). The coefficient of $w/\tau^2$ in $\mathcal
P_0$ is $(k+1)(\lambda-k/2)$, so $\lambda=k/2$ and
$\varphi=o(\tau^{-1})$. But then the coefficient of $w^2/\tau^2$ in
$\mathcal C_{U,0}$ is $-16\lambda^2-4\lambda\neq0$, a contradiction.

\emph{Simple zeros.} Let $m_0^2=ac\neq0$. Then $D_0$ vanishes at $m_0$, so
it does not increase pole orders and derivatives of positive order of
bounded elements vanish at $m_0$ (Lemma~\ref{lem:A2-one-variable}(b));
moreover $D_0w/w$ is bounded. If $w$ had a pole,
$j_*$ would be bounded (otherwise $-24w^2j_*^2$ would again be the unique
top term), so $j_*,\varphi$ are finite and $j_*',\varphi'$ vanish at $m_0$.
The coefficients of $w$, $w$, $w^2$ in the three identities of
\eqref{eq:D8-leading} must vanish at $m_0$. Dividing by $m_0^2$ and
writing $l_1=j_*(m_0)/m_0$, $l_2=\varphi(m_0)/m_0$, this gives
\begin{gather*}
  (4l_2+1)(-2l_1+2l_2-1)=0,\qquad
  -8l_1l_2-2l_1+8l_2^2+11l_2+3=0,\\
  32l_1^2-48l_1l_2-20l_1+64l_2^2-26l_2-19=0 .
\end{gather*}
Substituting $l_2=-\frac14$, resp.\ $l_1=l_2-\frac12$, into the last two
equations leaves two polynomials in one variable whose greatest common
divisor is a nonzero constant; so there is no solution.

\emph{Infinity and the double zero.} Put $\chi=j_*/m$,
$\zeta=\varphi/m+1-\chi$ and $\delta=D_0/m$; then $2\zeta=\delta\log w$.
At $m=\infty$, $\delta=(1-ac/m^2)\,m\,d/dm$; at the double zero $m=0$
(which occurs when $ac=0$, and then $cI=aKc=0$ by
Lemma~\ref{lem:D8-c-zero}), $\delta=m\,d/dm$. In both cases $\zeta$ is
bounded: writing $w\sim w_\infty m^{d}$ with $w_\infty\neq0$, we have
$\zeta\to d/2$ and $\delta\zeta\to0$. We do not yet assume that $w$ has a
pole. Put $\hat h=(h+2)/4$. Divide $\mathcal P_0$ and $\mathcal H_0$ by
$m^2$, use $j_*'/m^2=\delta\chi+(1-ac/m^2)\chi$ and the corresponding
formula for $\varphi'$, and neglect at infinity the lower terms
containing $cI/m$, $aKc/m^2$, $ac/m^2$ (they vanish at the double zero).
Then $-4\mathcal P_0/m^2$ and $-4(2\mathcal P_0+\mathcal H_0)/m^2$
become, respectively,
\begin{equation}\label{eq:D8-infinity}
\begin{aligned}
  &(4w+1)\,\delta\chi+4w\,\delta\zeta+w(8\zeta^2+8\zeta\chi-14\zeta-8\chi+6)
    +2\hat h-2\chi,\\
  &3\,\delta\chi-\zeta^2-\delta\zeta+4\hat h+w(-26\zeta-26\chi+16)
    +9\chi^2-8\chi+1 ;
\end{aligned}
\end{equation}
the neglected terms are bounded at infinity by
$O(m^{-1})+O(m^{-2})(1+|\chi|)(1+|w|)$ (an abbreviation for pole orders;
one may equally compare monomials of the original expressions).

If $\chi$ had a pole, the second line would force $w\sim\frac9{26}\chi$,
and the terms of order $w\chi$ in the first line would give
$4d+4d-8=0$, that is, $d=1$. At the double zero this contradicts $d<0$.
At infinity $d=1$, but then $-24w^2\chi^2$, of order four, is the unique
top term of $\mathcal C_{U,0}/m^2$, since $\Gamma(m)/m^2$ has order at
most one. So $\chi$ is bounded.

If $w$ had a pole, the coefficients of $w$ in the two lines of
\eqref{eq:D8-infinity} would give $\zeta+\chi\to\frac8{13}$ and
$\zeta\to1$. This excludes the double zero (where a pole means $d<0$).
At infinity it gives $d=2$ and $\chi\to-\frac5{13}$, and then the
coefficient of $w^2$ in $\mathcal C_{U,0}/m^2$ tends to
$-\frac{1161}{338}\neq0$, again a contradiction.

Hence $w$ is a nonzero constant. Then $D_0w=0$ gives $\varphi=j_*-m$, and
$\chi$ is bounded at infinity. All terms of $\mathcal C_{U,0}/m^2$ other
than $\Gamma(m)/m^2$ are then bounded at infinity, so the coefficient of
$m$ in $\Gamma(m)/m^2$ vanishes: $2Fh+hI=0$. The equations at the simple
zeros and the greatest common divisors used there, the expressions
\eqref{eq:D8-infinity} and the value $-\frac{1161}{338}$ are verified by
certificate~\cert{sec07_nondegenerate/sec07_08_half_order_transverse_pole}.
\end{proof}

\parhead{Transverse derivatives}
We now extract further constraints from transverse derivatives, that
is, derivatives along the fields $F$, $K$ and $U$, which are transverse
to $\gamma$. Since $F$ does not act on the state field $\mathbb L$ (the
germs of the axis states along $\gamma$ do not determine their
derivatives along $F$), the differential formulas are first written on
the tube, then restricted to $\gamma$, and only then are leading terms
taken at $r=0$. On the open subset of the tube where $y\neq0$ put
\[
  v=1/y,\qquad \mathcal F=vF,\qquad \mathcal R=U/f=K+(m/a)F,\qquad
  \varphi=ey/y,\qquad w=y^2/f
\]
(identities at the other points follow by clearing denominators); the
letters $\varphi$, $w$ now denote functions on the tube, whose leading
terms on $\gamma$ are the $\varphi$, $w$ above. Then $r=awv^2$,
$ev=-\varphi v$ and $v^2f=1/w$. Let $\mathcal A$ be the algebra generated
by the basic functions and all their derivatives along basic vector
fields, by $1/a$, and by $m,j,v,\varphi,w,1/w$ together with all their
$e$-derivatives. In this paragraph $D=e$ on the tube.

\begin{lemma}\label{lem:D8-algebra}
\begin{enumerate}[label=\textup{(\alph*)}]
\item The operators $\mathcal F$ and $\mathcal R$ map $\mathcal A$ into
  itself and the principal ideal $(v)\subset\mathcal A$ into itself.
\item On the tube,
  \begin{gather*}
    [e,\mathcal F]=av\,\mathcal R-(m+\varphi)\,\mathcal F,\qquad
    [e,\mathcal R]=-e+(m-G)\,\mathcal R+(2-rv)\,w\,\mathcal F,\\
    [\mathcal F,\mathcal R]=vq\,e+vi\,\mathcal R
     +\Bigl(\frac{L-p_*}{f}-\frac{\mathcal Rv}{v}\Bigr)\mathcal F .
  \end{gather*}
\item $\mathcal Rm$ lies in $\mathcal A$, and
  $\mathcal F^k(\mathcal Rm)\in(v)$ for every $k\ge1$.
\end{enumerate}
\end{lemma}

\begin{proof}
From the tube formulas \eqref{eq:D1-flatness} for $ey$, $ej$ and $p_*$,
\[
\begin{aligned}
  vt&=-\varphi-2\bigl(1+v(\tfrac q2-r)\bigr)j-rvG-\tfrac12v\,eq,\\
  v^2L&=v^2(ej+j^2)-(1+\tfrac12vq)^2+2rv,\\
  v^2p_*&=v^2(eG+G^2-2Gj)+1/w+2v^2\Delta_*-v^2L,
\end{aligned}
\]
with $v^2\Delta_*=1+v^2(j^2-q^2/4)$; all right-hand sides lie in
$\mathcal A$. The formulas \eqref{eq:D1-eLt} for $et$ and $eL$ give
$vX$ and $v^2Y$, hence $\mathcal Fj=vX$, $\mathcal Fv/v=-v^2Y$ and
$\mathcal Fw/w$ lie in $\mathcal A$; so does $Fm$, by
\eqref{eq:D1-derivatives}. The formulas \eqref{eq:D1-flatness} for $Uj$,
$Uy$ and \eqref{eq:D1-Um} for $Um$ give $\mathcal Rj$, $\mathcal Rv/v$,
$\mathcal Rw/w$ and $\mathcal Rm$ in $\mathcal A$. On basic functions both operators act by
their definitions. The commutators in (b) follow from the brackets \eqref{eq:D1-connection}
between $e$, $U$ and $F$. With them one handles
$\varphi$ and the higher $e$-derivatives; for instance
$\mathcal F\varphi=e(\mathcal Fy/y)-av\,\mathcal Ry/y+(m+\varphi)\,\mathcal
Fy/y$, which uses $\mathcal Fy/y$ and $\mathcal Ry/y$ but not $y$ itself.
This proves (a), since for $g\in\mathcal A$,
$\mathcal F(vg)=v\bigl((\mathcal Fv/v)g+\mathcal Fg\bigr)$, and similarly
for $\mathcal R$. For (c), $\mathcal Fm=vFm\in(v)$, and
$\mathcal F(\mathcal Rm)=\mathcal R(\mathcal Fm)+[\mathcal F,\mathcal R]m$
lies in $(v)$ by (a) and (b); then $\mathcal F^k(\mathcal Rm)\in(v)$ by
(a). That each of the elements of $\mathcal A$ listed in this proof is
indeed in $\mathcal A$ (after cancellation, the only denominators are
nonzero rational multiples of monomials in $a$ and $w$, so that $v$ is
never inverted), and the three commutators of (b), are verified by
certificate~\cert{sec07_nondegenerate/sec07_08_transverse_quotient}.
\end{proof}

Let $\mathfrak J\subset\mathcal A$ be the ideal generated by $v$ and by
the differences $T-T|_\gamma$, $T$ basic (in $\mathcal A$). It is stable
under $e$ (because $ev=-\varphi v$, and $eT$ is basic with value $0$ on
$\gamma$) and under $\mathcal F$ (because $\mathcal FT=vFT$), but not
under $\mathcal R$. In $\mathcal A/\mathfrak J$ we may therefore compute
with $e$ and $\mathcal F$, and basic functions may be replaced by their
values on $\gamma$; after this replacement $\mathcal R$ is no longer
applied.

\begin{lemma}\label{lem:D8-quotient}
In $\mathcal A/\mathfrak J$, writing $j_*$ for the class of $j$ and $D$
for $e$,
\begin{equation}\label{eq:D8-quotient}
\begin{aligned}
  \mathcal Rm&\equiv2m-2j_*-(8\varphi+2m)\,w, &\qquad
  \mathcal Fm&\equiv0,\\
  \mathcal Fj_*&\equiv-(D+\varphi+m)(\varphi+2j_*), &
  \mathcal F\varphi&\equiv(D+\varphi+m)(j_*/w-2\varphi-m),\\
  \mathcal Fw&\equiv2\bigl[j_*+w(2j_*-\varphi-m)\bigr], &
  [D,\mathcal F]&\equiv-(m+\varphi)\,\mathcal F .
\end{aligned}
\end{equation}
\end{lemma}

\begin{proof}
Modulo $\mathfrak J$ one has $vt\equiv-\varphi-2j_*$, $v^2L\equiv-1$,
$v^2p_*\equiv1/w+3$, $v^2Uj\equiv-j_*/w+m-2j_*$ and
$(ep_*)/f\equiv2(j_*-m)+6\varphi w$. For instance $\mathcal Fj_*=vX$
follows from $vt\equiv-\varphi-2j_*$, and $\mathcal F\log y=v^2Y\equiv
j_*/w-2\varphi-m$; to obtain $\mathcal Rm$, divide \eqref{eq:D1-Um} by
$f$ and use the congruences above. Since these congruences hold in a
quotient stable under $e$ and $\mathcal F$, the resulting formulas may
be differentiated by $e$ and $\mathcal F$. The congruences for $v^2Uj$
and $(ep_*)/f$ follow from \eqref{eq:D1-flatness}, \eqref{eq:D1-eLt}
and $e\log f=2(j-m)$: $v^2Uj\equiv-v^2Y-2j_*v^2L+2vt$, and
$(ep_*)/f\equiv2(j_*-m)+4\varphi w-wv^2eL$ with
$v^2eL\equiv v^2Y+m-j_*/w\equiv-2\varphi$. The congruences for $vt$,
$v^2L$, $v^2p_*$ and $v^2Y$ in this proof and \eqref{eq:D8-quotient} are
verified by
certificate~\cert{sec07_nondegenerate/sec07_08_transverse_quotient}.
\end{proof}

The relations \eqref{eq:D8-quotient} are recursion rules for transverse
derivatives. While they are applied repeatedly, $\varphi$ must not be
replaced by $j_*-m$, and $w$ must not be treated as transversally
constant; values are inserted only at the end. Formally:
\eqref{eq:D8-quotient} holds modulo $\mathfrak J$; once all transverse
derivatives have been moved onto the generators, we restrict to $\gamma$
and take leading terms at $r=0$. On $\gamma$ all generators are bounded
and $v\to0$, and basic functions take their values on $\gamma$, so this
map kills $\mathfrak J$; it is a ring homomorphism that turns $e$ into
$D_0$ on the residue field. No transverse derivation is assumed on the
residue field. In particular, by Lemma~\ref{lem:D8-algebra}(c), the
leading term of $\mathcal F^k(\mathcal Rm)$, computed with
\eqref{eq:D8-quotient}, vanishes for every $k\ge1$.

\begin{lemma}\label{lem:D8-transverse}
With $\chi_0=\lim_{m\to\infty}j_*/m$, one has
\begin{equation}\label{eq:D8-cases}
  (\chi_0,w)=(-1,-1)\qquad\text{or}\qquad(\chi_0,w)=(\tfrac13,-1).
\end{equation}
\end{lemma}

\begin{proof}
On the branch at $m=\infty$ fixed in Section~\ref{sec:D5} (the argument
applies to any branch) put $\chi=j_*/m$, $\vartheta=\varphi/m$ and
$\Lambda=\mathcal F/m$ (acting on the quotient; $\mathcal Fm\equiv0$).
On leading terms at infinity the derivative $\delta=D_0/m$ gives zero.
From \eqref{eq:D8-quotient}, with $D_0m=m^2-ac$,
\[
\begin{aligned}
  [\delta,\Lambda]&=-(\vartheta+2-ac/m^2)\,\Lambda,&
  \Lambda\chi&=-(\delta+\vartheta+2-ac/m^2)(\vartheta+2\chi),\\
  \Lambda\vartheta&=(\delta+\vartheta+2-ac/m^2)(\chi/w-2\vartheta-1),&
  \Lambda w&=2\bigl[\chi+w(2\chi-\vartheta-1)\bigr].
\end{aligned}
\]
By induction, all iterated $\Lambda$-derivatives of $\chi,\vartheta,w,1/w$
are bounded at infinity and have limits there. For an element $z$ of the
quotient (a polynomial in the generators) put
\[
  \mathcal T(z)=\sum_{k\ge0}\lim\bigl(\Lambda^kz\bigr)\frac{\lambda^k}{k!}
  \in\C[[\lambda]],
\]
with a formal variable $\lambda$. Then $\mathcal T$ is a ring
homomorphism and $\mathcal T(\Lambda z)=\mathcal T(z)'$, the prime
denoting $d/d\lambda$. Let $g\in\C[[\lambda]]$ be defined by $g(0)=0$ and
$g'=\mathcal T(\vartheta)+2$. We claim $\mathcal T(\delta z)=g\,\mathcal
T(z)'$. Indeed, by the commutator formula,
$\mathcal T(\delta z)'=\mathcal T(\delta\Lambda z)+(\mathcal
T(\vartheta)+2)\,\mathcal T(z)'$; hence the difference
$\Delta(z)=\mathcal T(\delta z)-g\,\mathcal T(z)'$ has constant term
$\lim\delta z=0$ and satisfies $\Delta(z)'=\Delta(\Lambda z)$, so all its
coefficients vanish by induction. Applying $\mathcal T$ to the four
formulas above and integrating (omitting $\mathcal T$), we get
\[
\begin{gathered}
  g'=\vartheta+2,\qquad \chi=\chi_0-g\,(\vartheta+2\chi),\qquad
  \vartheta=\chi_0-1+g\,(\chi/w-2\vartheta-1),\\
  w'=2\bigl[\chi+w(2\chi-\vartheta-1)\bigr],
\end{gathered}
\]
where $\lim\vartheta=\chi_0-1$ by Lemma~\ref{lem:D8-w-constant} and
$w(0)$ is the constant $w$. Now
$(\mathcal Rm)/m\equiv2-2\chi-(8\vartheta+2)w=2-2(\chi+w+4w\vartheta)$,
and $\lim\Lambda^k\bigl((\mathcal Rm)/m\bigr)=0$ for $k\ge1$. Hence the
coefficients of $\lambda,\lambda^2,\lambda^3$ in
$\mathcal T(\chi+w+4w\vartheta)$ vanish. The coefficient of $\lambda$ is
$9\chi_0^2-4\chi_0+1+(4-10\chi_0)w(0)$; it does not vanish for
$\chi_0=\frac25$, so $\chi_0\neq\frac25$ and
$w=(9\chi_0^2-4\chi_0+1)/(10\chi_0-4)$. After this substitution the
numerators of the coefficients of $\lambda^2$ and $\lambda^3$ have greatest
common divisor $(\chi_0+1)(3\chi_0-1)$, up to a nonzero constant. By
Lemma~\ref{lem:A2-gcd}(a) this gives $\chi_0\in\{-1,\frac13\}$, and the
formula for $w$ gives $w=-1$ in both cases, which is
\eqref{eq:D8-cases}. The coefficients of $\lambda,\lambda^2,\lambda^3$,
this greatest common divisor and the values of $w$ are verified by
certificate~\cert{sec07_nondegenerate/sec07_08_half_order_transverse_pole}.
\end{proof}

\parhead{Leading terms in two successive valuations and the final contradiction}
Let $\epsilon\in\PuiseuxField{\Bbbk}{r}$ satisfy $\epsilon^2=-1/f$,
with the sign for which $\epsilon y\to1$ (possible since $w=-1$); this
$\epsilon$ is not the parameter $\varepsilon$ of Section~\ref{sec:D6},
for which $\varepsilon^2=-4/f$. In the original expansion put
\[
  \chi=j/m,\qquad \tilde y=\epsilon y,\qquad z=m\epsilon,\qquad
  \delta=e/m .
\]
Then $\delta\epsilon=(1-\chi)\epsilon$ and $\delta m/m=1-ac/m^2
+(2ry-r^2)/m^2$ with $ry=-a\epsilon\tilde y$. For the fixed embedding of
coefficients,
\[
  \delta=\Bigl(1-\frac{ac}{m^2}+\frac{2ry-r^2}{m^2}\Bigr)m\partial_m
     +(1-\chi)\,\epsilon\partial_\epsilon ,
\]
where $m\partial_m$ acts on the coefficients, algebraic over $\C(m)$, and
does not increase pole orders on the fixed branch at $m=\infty$. For a
coefficient $x_0$ of order zero in $\epsilon$ we have
$\epsilon\partial_\epsilon x_0=0$; so, when $\delta\chi$ is linearised,
the new coefficient of $1-\chi$ does not contribute through this term.

We keep the undivided $e^kj$, $e^ky$ and multiply $\mathcal P,\mathcal
H,\mathcal C_U$ by $z^2/m^4$, $z^3/m^5$, $z^4/m^6$, respectively, after
substituting $f=-1/\epsilon^2$ and $r=-a\epsilon^2$. If for every
$\lambda$ the coefficients of $\epsilon^\lambda$ in $\chi$ and $\tilde y$
have pole order at most $\lambda$ at $m=\infty$, then the three products
have the same property. This rests on two weight statements, both
verified by
certificate~\cert{sec07_nondegenerate/sec07_08_half_order_transverse_pole}.
First, give $m,j,y$ the weight one,
$n=1/r$ the weight two, $r$ the weight $-2$, let $e$ raise weights by one,
and give the other parameters the weight zero; after substituting
$2Fh+hI=0$ the three polynomials have weight at most $4,5,6$, their
parts of top weight contain no free basic parameter other than $h$ and
$\mathcal K$, and $n$ occurs there only through $f$. Second, at the level
of the leading equations, give $j,m$ the weight zero, $y$ the weight one,
$n$ the weight two, and let $e$ not raise weights; the top weights are
$2,3,4$, so the three products have no negative powers of $\epsilon$.

\begin{lemma}\label{lem:D8-degree}
For every $\lambda$, the coefficients of $\epsilon^\lambda$ in $\chi$ and
in $\tilde y$ have pole order at most $\lambda$ at $m=\infty$.
\end{lemma}

\begin{proof}
Each coefficient is algebraic over $\C(m)$, and we always use the same
branch at infinity. The coefficients of order zero, $j_*/m$ and $1$,
satisfy the bound ($j_*/m$ is bounded at $m=\infty$ by
Lemma~\ref{lem:D8-w-constant}). Suppose $\epsilon^\lambda$, $\lambda>0$
rational, is the first exponent at which the bound fails, and let
$\alpha>\lambda$ be the larger of the pole orders of the two
coefficients of $\epsilon^\lambda$. We linearise at order $\lambda$: a
coefficient of order $\lambda$ multiplied by a coefficient of positive
order gives a term of order larger than $\lambda$, so the coefficients
of order $\lambda$ enter linearly, multiplied by coefficients of order
zero. Taking the part of degree $\alpha$, all terms involving only
earlier coefficients drop out, since at order $\lambda$ they have degree
at most $\lambda<\alpha$ (for instance products of coefficients of
positive orders $\lambda_1+\lambda_2=\lambda$). The operator $\delta$ acts on
$\epsilon^\lambda m^\alpha$ by multiplication with
$\rho=\alpha+\lambda(1-\chi_0)$. Hence the two leading coefficients lie in
the kernel of the following $3\times2$ matrix. Divide
\eqref{eq:D8-leading} by $m^2$, keep the leading terms at infinity, and
use
\[
  \frac{j_*}m=\chi,\quad \frac\varphi m=\chi-1+\zeta,\quad
  \frac{j_*'}{m^2}=\chi+\delta\chi,\quad
  \frac{\varphi'}{m^2}=\chi-1+\zeta+\delta\chi+\delta\zeta .
\]
At $\chi=\chi_0$, $w=-1$, $\zeta=\delta\chi=\delta\zeta=0$, vary along the
two columns
\[
  (\Delta\chi,\Delta w,\Delta\zeta,\Delta(\delta\chi),\Delta(\delta\zeta))
  =(1,0,0,\rho,0),\qquad (0,2w,\rho,0,\rho^2),
\]
the second column using $\zeta=\delta\tilde y/\tilde y$ and
$w=-\tilde y^2$. The rows obtained from \eqref{eq:D8-leading} agree with
the three products up to nonzero factors, and the expressions of order
zero vanish; $\Gamma(m)/m^2$ does not take part in the variation. Here
$\hat h=\chi_0+(4\chi_0-3)w$, from the part of order zero of $\mathcal
P_0$ at infinity. In both cases of \eqref{eq:D8-cases}, the three
$2\times2$ minors, as polynomials in $\rho$, have a nonzero constant
greatest common divisor. So the kernel is zero for every $\rho$, a
contradiction. The argument does not require $\alpha$ to be an integer.
The three minors and their greatest common divisors, and the agreement
of the rows obtained from \eqref{eq:D8-leading} with the linearisations
of the three products (in which $\delta$ acts on the variation by
multiplication with $\rho$), up to the factors $-1,-1,1$, are verified
by
certificate~\cert{sec07_nondegenerate/sec07_08_half_order_transverse_pole}.
\end{proof}

\begin{proof}[Proof of Proposition~\ref{prop:D8-half}]
By Lemma~\ref{lem:D8-degree} we may keep, in each coefficient of
$\epsilon^\lambda$, only its part of degree $\lambda$; this selects formal
Puiseux series in $z$, and $\delta$ acts on them as $(2-\chi)z\partial_z$.
In the computation of the parts of top weight,
\[
\begin{aligned}
  \Phi_0&=\chi,&\Phi_{k+1}&=(2-\chi)\,z\partial_z\Phi_k+(k+1)\Phi_k,\\
  \Psi_0&=\tilde y,&\Psi_{k+1}&=(2-\chi)\,z\partial_z\Psi_k+(k-1+\chi)\Psi_k,
\end{aligned}
\]
represent $m^{-k-1}e^kj$ and $\epsilon m^{-k}e^ky$. Substitute these into
the three polynomials of top weight. The rows of order zero are affine
in $(h,\mathcal K)$ with a Jacobian of rank two, and determine
$(h,\mathcal K)=(22,80)$, resp.\ $(6,0)$, in the two cases of
\eqref{eq:D8-cases}. The three equations contain only even explicit
powers of $z$: a monomial containing $n^l$ and $d$ factors $y_i$ has
explicit power $w_0-2l-d$, where $w_0=2,3,4$ for the three rows, and these
numbers are nonnegative and even. The first correction whose exponent is
not an even integer would have its coefficients in the kernel of the
matrix of Lemma~\ref{lem:D8-degree}, now with $\rho=\lambda(2-\chi_0)$;
so it does not occur. Write
\[
  \chi=\chi_0+\chi_2z^2+\chi_4z^4+\cdots,\qquad
  \tilde y=1+\tilde y_2z^2+\tilde y_4z^4+\cdots .
\]
Solve the first two rows order by order (their Jacobian with respect to
$(\chi_k,\tilde y_k)$ is a nonzero constant), and test the third. The
coefficients, listed after inserting the unique solution of the first two
rows, are:
\begin{center}
\begin{tabular}{rrrrr}
\toprule
$\chi_0$ & order & $\chi_k$ & $\tilde y_k$ & coefficient of the third row\\
\midrule
$\frac13$ & $2$ & $\frac{5125}{3186}$ & $-\frac{127}{236}$ & $\frac{88}{59}$\\[2pt]
$-1$ & $2$ & $\frac52$ & $-\frac54$ & $0$\\[2pt]
$-1$ & $4$ & $\frac{2975}{27}$ & $-\frac{2305}{288}$ & $\frac{18385}4$\\
\bottomrule
\end{tabular}
\end{center}
In both cases a nonzero coefficient of the third row appears, a
contradiction. The parity statement, the values $(h,\mathcal K)$, the
Jacobians and the table are verified by
certificate~\cert{sec07_nondegenerate/sec07_08_half_order_transverse_pole}.
\end{proof}

\subsection{Conclusion: transcendence degree at most one}\label{sec:D-conclusion}

\begin{theorem}\label{thm:D8-trdeg}
Assume $a_0\neq0$, and let $\mathcal I\subset\gamma$ be an open arc on
which $S=j^2+y^2$ has no zero. Then $r$ and $m$ are algebraically
dependent over $\C$, and the state field of $\mathcal I$
(Definition~\ref{def:D1-state-field}) has transcendence degree at most
one.
\end{theorem}

\begin{proof}
Suppose $r$ and $m$ were algebraically independent
(Hypothesis~\ref{hyp:D5-independent}). Then the embedding of
Section~\ref{sec:D5} into Puiseux series at $r=0$ exists by
Lemma~\ref{lem:A2-puiseux}(b), and the pair $(\pi_j,\pi_y)$ lies in one of
the regions of the table in Section~\ref{sec:D5}. If $\pi_j>0$ or
$\pi_y>\frac12$, Corollary~\ref{cor:D5-summary} leaves only $j^2\sim-f/4$
with $\pi_y\le0$, excluded by Proposition~\ref{prop:D6-resonance}. If
$\pi_j\le0$ and $\pi_y<\frac12$ (including $y=0$), we have a
contradiction by Proposition~\ref{prop:D7-low}; if $\pi_j\le0$ and
$\pi_y=\frac12$, by Proposition~\ref{prop:D8-half}. Hence $r$ and $m$ are
algebraically dependent, and $\C(r,m)$ has transcendence degree at most
one over $\C$. By Theorem~\ref{thm:D4-main} the state field is algebraic
over $\C(r,m)$, so its transcendence degree is at most one as well.
\end{proof}

\section{Nondegenerate axes II: one-dimensional state fields and
circularity}\label{sec:nondeg-curves}

This section completes the proof of Theorem~\ref{thm:A} for a
nondegenerate axis, $a_0\neq0$ (Definition~\ref{def:setting-cases};
the last four lines of node~I.2.1 and nodes~I.2.2--I.2.3 of
Table~\ref{tab:roadmap2}). Recall from
Section~\ref{sec:D1} the strain modulus $S=j^2+y^2$; on $\gamma$ it is
one half of the squared norm of the trace-free symmetric part of the
endomorphism $V\mapsto\nabla_Ve$ of the normal plane
(Lemma~\ref{lem:E1-arcs}(b)). We show that $S$ is constant on every
connected component of the open set $\{S\neq0\}\subset\gamma$
(Proposition~\ref{prop:E11-constant}). Since $S$ is continuous on the
closed curve $\gamma$, it follows that $S$ is either a positive constant
on $\gamma$ or identically zero (Lemma~\ref{lem:E11-gluing}), and in
both cases $\gamma$ is a circle (Theorems~\ref{thm:E12-circle}
and~\ref{thm:E13-circle}, combined in Theorem~\ref{thm:nondeg-circle},
which is used in Section~\ref{sec:proof}).

On a component of $\{S\neq0\}$ the axis states generate a differential
field, the state field (Definition~\ref{def:D1-state-field}), whose
transcendence degree over $\C$ is at most one by
Theorem~\ref{thm:D8-trdeg}. If it is one, we call the state field
one-dimensional; it is then an algebraic function field of one variable,
and $S$ is constant as soon as it has no pole at any point of this field
(Lemma~\ref{lem:A2-constancy}). Sections~\ref{sec:E1}--\ref{sec:E5}
carry out the corresponding local analysis at the points of a
one-dimensional state field (Definition~\ref{def:E1-points}). Such a
point is either a zero of the derivation $e$ or a finite-time point, at
which $e=d/ds$ for a local time $s$. We treat the points at which
$f=\kappa^2$ is bounded (Sections~\ref{sec:E1}--\ref{sec:E3}), the poles
of $f$ at finite-time points (Section~\ref{sec:E4}) and the poles of $f$
at zeros of the derivation in the rank-one case $c=0$
(Section~\ref{sec:E5}), and we prove that $S$ is constant in the
rank-one case (Proposition~\ref{prop:E5-constant}).
Sections~\ref{sec:E6}--\ref{sec:E13} treat the full-rank case $ac<0$,
the passage from arcs to the whole axis and the two cases $S>0$ and
$S\equiv0$. Besides Section~\ref{sec:D1} and Theorem~\ref{thm:D8-trdeg}
we use Propositions~\ref{prop:axis} and~\ref{prop:coordinates} and the
algebraic tools of Section~\ref{sec:algebra}.

\parhead{Standing assumptions}
Throughout this section $(\Omega,B,p,u,\psi,\gamma)$ is a
quasisymmetric equilibrium, normalised as in
Section~\ref{sec:setting-coordinates}, with $a_0\neq0$. Then the frame
$(e,F,K)$ of Section~\ref{sec:D1} is defined on a tube around $\gamma$,
the function $a=U^\flat([e,F])$ does not vanish there, and on $\gamma$
we have $a=a_0$ and $c=-c_0$, so that $-ac\ge0$
(Lemma~\ref{lem:D1-axis-values}(a)). Since $a$ and $c$ are basic, they
are constant on $\gamma$; hence either $c=0$ on $\gamma$ (the rank-one
case of Definition~\ref{def:setting-cases}) or $ac<0$ on $\gamma$ (the
full-rank case).

\parhead{Local notation}
The notation of Section~\ref{sec:D1} is in force. In particular $K$ is
the frame field $[e,F]/a$, not the matrix of
Definition~\ref{def:axisymmetry}; $y$ is an axis state, not the
coordinate of Proposition~\ref{prop:coordinates}; and the italic letter
$i$ is the structure function of~\eqref{eq:D1-brackets}, which vanishes
on $\gamma$. The upright letter $\iu$ denotes a square root of $-1$;
where an argument replaces it by the other square root, in order to
normalise a leading coefficient, this is said explicitly. On $\gamma$ a
prime denotes $e=d/ds$. Further letters are declared at the beginning
of the subsection, proof or step in which they are used and are local
to it.

\parhead{Results of Section~\ref{sec:D1} used below}
We use the structure equations~\eqref{eq:D1-brackets},
\eqref{eq:D1-jacobi} and~\eqref{eq:D1-u} of
Lemma~\ref{lem:D1-structure}; the values on $\gamma$ of
Lemma~\ref{lem:D1-axis-values}; the geometric
variables~\eqref{eq:D1-scalars} together with $p_*$, $I$, $A$ and the
quantities $\Delta_*$, $X=Fj$, $Y=Fy$ of~\eqref{eq:D1-S}; the brackets and
derivatives~\eqref{eq:D1-connection} and~\eqref{eq:D1-derivatives} of
Lemma~\ref{lem:D1-connection}; and the flatness
identities~\eqref{eq:D1-flatness}, \eqref{eq:D1-eLt}
and~\eqref{eq:D1-Um} of Lemma~\ref{lem:D1-flatness}. The axis
polynomials are $\mathcal P=\frac18\mathcal B_{eU}m$ and
$\mathcal H=\frac18\mathcal B_{FU}m$, built from the bracket
defects~\eqref{eq:D1-defects}, and the restrictions $\mathcal C_F$ and
$\mathcal C_U$ to $\gamma$ of $F\mathcal P$ and $U\mathcal P$, expressed
through the axis states, $e^kX$, $e^kY$ ($k\le2$) and the basic
constants~\eqref{eq:D1-constants} without substituting the solved values
of $eX,eY$ (Proposition~\ref{prop:D1-axis-equations}); all four vanish
on $\gamma$. On $\gamma$, where $G=A=i=0$, the
formulas~\eqref{eq:D1-derivatives} give
\[
  r'=-2r(j-m),\qquad m'=m^2+2ry-r^2-ac ,
\]
and the formulas~\eqref{eq:D1-on-axis} express $L,t,p_*,X,Y$ through
$r,m,j,y$ and their derivatives; we call them the \emph{substitution
formulas}.

\subsection{One-dimensional state fields and regular metric points}\label{sec:E1}

This subsection fixes the setting of
Sections~\ref{sec:E1}--\ref{sec:E11} and defines the points of a
one-dimensional state field, among them the regular metric points, at
which the entries $f,G_*,W$ of the Gram matrix of $(F,K)$ are bounded
(Definition~\ref{def:E1-points}). It proves that a regular metric
implies the boundedness of $ef$, $eG_*$, $eW$ and $S$
(Lemma~\ref{lem:E1-regular}), and that bounded $f$ implies a regular
metric at zeros of the derivation (Lemma~\ref{lem:E1-zero}); the
finite-time case is completed in Sections~\ref{sec:E2}
and~\ref{sec:E3}.

\begin{lemma}[Arcs of nonzero strain]\label{lem:E1-arcs}
Assume $a_0\neq0$.
\begin{enumerate}[label=\textup{(\alph*)}]
\item On $\gamma$ the Gram matrix of $(F,K)$ is
  \[
    \begin{pmatrix}F\cdot F&F\cdot K\\ F\cdot K&K\cdot K\end{pmatrix}
    =\begin{pmatrix}f&G_*\\ G_*&W\end{pmatrix},\qquad
    G_*=-\frac{mf}{a},\qquad W=\frac{1+G_*^2}{f},
  \]
  and $fW-G_*^2=1$. The functions $f$ and $W$ are positive on
  $\gamma$.
\item The functions $j$, $y$ and $S=j^2+y^2$ are smooth on the closed
  curve $\gamma$; on $\gamma$, $S$ is one half of the squared norm of
  the trace-free symmetric part of the endomorphism $V\mapsto\nabla_Ve$
  of the normal plane.
\item Let $I_S\subset\gamma$ be a connected component of
  $\{S\neq0\}$. Then $r,m,j,y$ are real-analytic functions of the
  arclength on $I_S$, and for every open subarc $I'\subset I_S$,
  restriction of germs is an isomorphism from the differential field
  generated by $r,m,j,y$ on $I_S$ onto the one generated on $I'$.
\end{enumerate}
\end{lemma}

\begin{proof}
(a) Since $F=e\times U$ and $U\perp e$, we have $F\cdot F=|U|^2=f$.
Since $U\perp F$ and $U=fK+nmF$, we have $0=U\cdot F=f\,K\cdot F+nm\,f$,
so $K\cdot F=-nm=-mf/a=G_*$. Then $K=(U-nmF)/f$ gives
$|K|^2=(f+n^2m^2f)/f^2=(1+G_*^2)/f=W$. Hence $fW-G_*^2=1$; equivalently,
since $e$ is a unit vector orthogonal to $F$ and $K$,
$|F\times K|^2=\vol(e,K,F)^2=1$ (Lemma~\ref{lem:D1-structure}). By
Proposition~\ref{prop:axis}(c), $f=\kappa^2>0$ on $\gamma$, hence
$W=(1+G_*^2)/f>0$.

(b) Since $\kappa>0$ on $\gamma$, the frame $(e,N,Z)$ is smooth along
$\gamma$, and so are $j$ and $y$. By Lemma~\ref{lem:D1-connection}, in
the basis $(N,Z)$ the endomorphism $V\mapsto\nabla_Ve$ has the matrix
$\mathcal M=\bigl(\begin{smallmatrix}G-j&-z\\ q-z&j\end{smallmatrix}\bigr)$.
Since $y=z-q/2$, its symmetric part is
$\bigl(\begin{smallmatrix}G-j&-y\\ -y&j\end{smallmatrix}\bigr)$, and its
trace is $G$. On $\gamma$, where $G=0$, the trace-free symmetric part is
therefore $\bigl(\begin{smallmatrix}-j&-y\\ -y&j\end{smallmatrix}\bigr)$,
whose squared norm is $2j^2+2y^2=2S$, as already observed after
\eqref{eq:D1-S}.

(c) On arcs where $S\neq0$ the axis states satisfy the analytic
autonomous system of ordinary differential equations of
Proposition~\ref{prop:D1-axis-equations}(b), so they are real-analytic
there (Lemma~\ref{lem:A2-analytic}). Restriction of germs from $I_S$ to
$I'$ is a homomorphism of differential rings which maps the generators
$r,m,j,y$ on $I_S$ to the generators on $I'$. It is injective, because
by the identity theorem a real-analytic function on the connected arc
$I_S$ that vanishes on $I'$ vanishes identically. Hence it extends to an
isomorphism of the fields of fractions, which are the two differential
fields in question.
\end{proof}

By Lemma~\ref{lem:E1-arcs}(c), an algebraic identity among the states
that holds on a subarc of $I_S$ holds on all of $I_S$, and if $S$ is
constant on a subarc, it is constant on $I_S$. This is used in
Lemma~\ref{lem:E11-gluing} to pass from the components of
$\{S\neq0\}$ to the whole axis.

\parhead{Setting of Sections~\ref{sec:E1}--\ref{sec:E11}}
Let $I_S$ be a connected component of $\{S\neq0\}$ and let $\mathbb L$
be its state field (Definition~\ref{def:D1-state-field}), with the
derivation $e=d/ds$, $s$ the arclength. As shown after that definition,
$\mathbb L$ is a differential field; it is generated as a field by the
nine axis states $r,n,m,j,y,L,t,X,Y$, and as a differential field by
$r,m,j,y$. By Theorem~\ref{thm:D8-trdeg}, $\trdeg_\C\mathbb L\le1$. If
$\trdeg_\C\mathbb L=0$, every element of $\mathbb L$ is algebraic over
$\C$, hence constant, being a continuous function on $I_S$ with values
in the finite set of roots of a nonzero polynomial; if $e$ vanishes on
$\mathbb L$, all states have derivative zero. In both cases the states,
and hence $S$, are constant on $I_S$. \emph{From now on
$\trdeg_\C\mathbb L=1$ and $e\neq0$ on $\mathbb L$}; then $\mathbb L$ is
an algebraic function field of one variable over $\C$, and we call it
\emph{one-dimensional}. We put
\[
  f=\kappa^2,\qquad G_*=-\frac{mf}{a},\qquad
  W=\frac{1+G_*^2}{f},\qquad S=j^2+y^2 ;
\]
by Lemma~\ref{lem:E1-arcs}(a), $f,G_*,W$ are the entries of the Gram
matrix of $(F,K)$. The letter $G_*$ is distinct from the divergence
$G$.

\begin{definition}[Points of the state field]\label{def:E1-points}
Let $g\in\mathbb L$ be nonconstant; then $\mathbb L$ is a finite
extension of $\C(g)$. A \emph{point} of $\mathbb L$ is a common branch
(Definition~\ref{def:A2-branch}) of all elements of $\mathbb L$: a value
$g_0\in\C\cup\{\infty\}$
together with an embedding of $\mathbb L$ into the field of Puiseux
series in $g-g_0$ (in $1/g$ if $g_0=\infty$) which is the identity on
$\C(g)$, as in Lemma~\ref{lem:A2-puiseux}(c) and the convention stated
after Lemma~\ref{lem:A2-constancy}. By Lemma~\ref{lem:A2-base-change}
the set of points does not depend on the choice of $g$. Let $\tau$ be a
local uniformising parameter of the branch, so that every element of
$\mathbb L$ is a Puiseux series in $\tau$, and write
$e=\omega(\tau)\,d/d\tau$. Following Lemma~\ref{lem:A2-one-variable}(b)
we distinguish two kinds of points.
\begin{enumerate}[label=\textup{(\roman*)}]
\item If $\ord_\tau\omega\ge1$, the point is a \emph{zero of the
  derivation}. Then $e$ does not increase pole orders and maps bounded
  elements to elements tending to $0$
  (Lemma~\ref{lem:A2-one-variable}(b)), and the logarithmic derivative
  $e\phi/\phi$ of every nonzero $\phi\in\mathbb L$ is bounded, because
  $e\phi/\phi=(\omega/\tau)\,(\tau\,\partial_\tau\phi/\phi)$ and both
  factors are bounded.
\item If $\ord_\tau\omega\le0$, the point is a \emph{finite-time
  point}. Then $s=\int_0^\tau d\tau'/\omega(\tau')$ is a Puiseux series
  in $\tau$ of positive order with $es=1$, it vanishes at the point,
  and every element of $\mathbb L$ is a Puiseux series in $s$
  (Lemma~\ref{lem:A2-one-variable}(b)); $s$ is the \emph{local time} at
  the point.
\end{enumerate}
An element is \emph{bounded} at a point if its expansion has no
negative powers; this does not mean that the real arc tends to the
point. A point is a \emph{regular metric point}, and the metric is
called \emph{regular} there, if $f$, $G_*$ and $W$ are bounded at it. A
pole of $f$ at a finite-time point is a \emph{moving pole}, and a pole
of $f$ at a zero of the derivation is a \emph{stationary pole}.
\end{definition}

The distinction between (i) and (ii) does not depend on the choice of
the parameter. Indeed, $\ord_\tau\omega\ge1$ means that
$e\tau/\tau=\omega/\tau$ is bounded. Under $\tau=\tilde\tau^k$ one has
$e\tau/\tau=k\,e\tilde\tau/\tilde\tau$; and if $\tau=\tilde\tau u$ with
a unit $u$, then $e\tau/\tau=e\tilde\tau/\tilde\tau+eu/u$, where
$eu/u=(\partial_{\tilde\tau}u/u)\,\tilde\tau\,(e\tilde\tau/\tilde\tau)$
is bounded whenever $e\tilde\tau/\tilde\tau$ is.

\begin{proposition}[Bounded curvature]\label{prop:E1-bounded}
At every point of $\mathbb L$ at which $f$ is bounded, the seven
elements
\[
  f,\quad G_*,\quad W,\quad ef,\quad eG_*,\quad eW,\quad S
\]
are bounded.
\end{proposition}

The proof is completed at the end of Section~\ref{sec:E3}. It
consists of Lemma~\ref{lem:E1-regular} (regular metric implies the
remaining four bounds) and of the statement that bounded $f$ implies
a regular metric, which is Lemma~\ref{lem:E1-zero} at zeros of the
derivation and Propositions~\ref{prop:E2-zero} and~\ref{prop:E3-nonzero}
at finite-time points.

\parhead{Regular coordinates}
Suppose that the metric is regular at a point. If $f\to0$ there, then
$fW=1+G_*^2$ gives $G_*\to\pm\iu$, and we choose the sign of $\iu$ so
that $G_*\to\iu$; if $f\not\to0$ the sign is arbitrary. Put
\begin{equation}\label{eq:E1-regular-coordinates}
\begin{gathered}
  \rho=\frac{f}{2\iu a},\qquad P=m+\iu r=\frac{\iu-G_*}{2\iu\rho},\qquad
  \chi_\pm=j\pm\iu y,\\
  X_+=\chi_+/\rho,\qquad X_-=\rho\,\chi_- .
\end{gathered}
\end{equation}
In Section~\ref{sec:E1} the letters $X_\pm$ always denote these
functions; the letters $X,Y$ are not used there for $Fj,Fy$. The
elements $\rho$ and $P$ are bounded. Indeed, $\rho$ is bounded together
with $f$; if $f$ has a nonzero limit, so has $\rho$, and
$P=(\iu-G_*)/(2\iu\rho)$ is bounded; if $f\to0$, then
$W=(1+G_*^2)/f=-(\iu-G_*)(\iu+G_*)/(2\iu a\rho)=-P(\iu+G_*)/a$ gives
$P=-aW/(\iu+G_*)$ with $\iu+G_*\to2\iu$. Thus
boundedness of $W$ at a zero of $f$ is exactly what cancels the
denominator of $P$. Since $r=a/f=1/(2\iu\rho)$, we have
$m=P-1/(2\rho)$, $2\rho j=\rho\chi_++\rho\chi_-=\rho^2X_++X_-$ and
$2\iu r\chi_+=X_+$. Hence $r'=-2r(j-m)$ gives
$\rho'=-\rho r'/r=2\rho j-2\rho m=1-2P\rho+\rho^2X_++X_-$, and
$m'=m^2+2ry-r^2-ac$ together with $P^2=m^2+2\iu mr-r^2$ gives
$P'-P^2+ac=2ry-2\iu rj=-2\iu r\chi_+=-X_+$. With $S=\chi_+\chi_-$ we
obtain
\begin{equation}\label{eq:E1-regular-ode}
  P'=P^2-ac-X_+,\qquad \rho'=1-2P\rho+\rho^2X_++X_-,\qquad S=X_+X_-,
\end{equation}
and substituting $m=P-1/(2\rho)$ and $f=2\iu a\rho$ into $G_*=-m/r$ and
$W=(1+G_*^2)/f$ gives
\begin{equation}\label{eq:E1-regular-metric}
  G_*=\iu(1-2\rho P),\qquad W=\frac{2P(1-\rho P)}{\iu a},\qquad
  f=2\iu a\rho .
\end{equation}

\begin{lemma}[Regular metric]\label{lem:E1-regular}
At a point where the metric is regular, $X_+$ and $X_-$ are bounded.
Consequently $ef$, $eG_*$, $eW$ and $S$ are bounded there.
\end{lemma}

\begin{proof}
The second statement follows from the first: if $X_\pm$ are bounded,
then $P'$ and $\rho'$ are bounded by \eqref{eq:E1-regular-ode}, so is
$S=X_+X_-$, and by \eqref{eq:E1-regular-metric} the elements $ef$,
$eG_*$, $eW$ are polynomials in $\rho,P,\rho',P'$. If the point is a
zero of the derivation, $P'$ and $\rho'$ are bounded because $P,\rho$
are (Definition~\ref{def:E1-points}(i)), and \eqref{eq:E1-regular-ode}
gives the boundedness of $X_+=P^2-ac-P'$ and then of
$X_-=\rho'-1+2P\rho-\rho^2X_+$. Assume from now on that the point is a
finite-time point, with local time $s$; all elements are Puiseux series
in $s$, and a prime denotes $d/ds$.

\emph{Local notation for this proof.} Write
\[
  \rho\sim\rho_0s^{\alpha},\qquad X_+\sim A_+s^{k},\qquad
  X_-\sim A_-s^{l},\qquad T=k+l,
\]
with nonzero leading coefficients; the identically zero function has
order $+\infty$, and in that case only the terms not containing it or
its derivatives are kept. Since $P,\rho$ are bounded, $\alpha\ge0$, and
the derivative of a bounded Puiseux series has order $>-1$; hence
$X_+=P^2-ac-P'$ and $X_-=\rho'-1+2P\rho-\rho^2X_+$ give $k>-1$ and then
$l>-1$. If $\alpha>0$, the second identity of \eqref{eq:E1-regular-ode}
determines $l$ and $A_-$, as follows by comparing the orders of $\rho'$,
$-1$, $2P\rho$ and $\rho^2X_+$:
\begin{equation}\label{eq:E1-table}
\begin{array}{c|c|c}
  &l&A_-\\ \hline
  0<\alpha<1&\alpha-1&\rho_0\alpha\\
  \alpha=1,\ \rho_0\neq1&0&\rho_0-1\\
  \alpha=1,\ \rho_0=1&>0&\\
  \alpha>1&0&-1
\end{array}
\end{equation}

\emph{Leading terms.} We compare leading terms of $\mathcal P$ and
$\mathcal H$, written as polynomials in $\rho^{\pm1}$, $P$ and the
derivatives $X_\pm^{(d)}$ by means of \eqref{eq:E1-regular-coordinates},
\eqref{eq:E1-regular-ode}, the substitution
formulas~\eqref{eq:D1-on-axis} and~\eqref{eq:D1-flatness}. A monomial
$\rho^{\beta_0}P^{\beta_1}\prod_d(X_+^{(d)})^{\beta_{+,d}}
(X_-^{(d)})^{\beta_{-,d}}$ has order at least
$\alpha\beta_0+k\sum_d\beta_{+,d}+l\sum_d\beta_{-,d}
-\sum_dd(\beta_{+,d}+\beta_{-,d})$; the exponent $\beta_1$ of $P$ does
not count, since $P$ is bounded, and $P$ is kept as a symbol, possibly
zero. On each of the regions of parameters
considered below the order bound is an affine function of
$(\alpha,k,l)$; an affine function which is nonnegative at the vertices
of a segment, rectangle or triangle and has nonnegative slopes along the
unbounded directions of the region is nonnegative on the region, and if
it vanishes at a relative interior point it vanishes identically. The
terms of least order on the region are therefore those of least order
at all vertices and along all directions simultaneously. In these terms
we substitute $X_+^{(d)}\mapsto A_+k^{\underline d}s^{k-d}$ and
$X_-^{(d)}\mapsto A_-l^{\underline d}s^{l-d}$, with falling factorials.
Each coefficient quoted below is the coefficient of the least possible
power on the region, and the vanishing of this coefficient is a
necessary condition even when it is zero for a particular value of the
parameters. The expressions of $\mathcal P$ and $\mathcal H$ in these
variables, the order bounds at all vertices and along all directions,
and all coefficients quoted in Steps~1--3 are verified in exact
rational arithmetic by
certificate~\cert{sec08_stationary/sec08_01_regular_metric_points}
(Appendix~\ref{app:verification}).

\emph{Step 1: $\alpha=0$.} Here $\rho$ is a unit. We first show $T\ge0$.
Suppose $T<0$; since $k,l>-1$, then $-1<k,l<1$, and the leading
coefficients are
\[
  [s^{T-2}]\mathcal P=-\tfrac12A_+A_-T(T-1),\qquad
  [s^{T-3}]\mathcal H=-\tfrac{\iu}2A_+A_-(k-l)(T-1)(T-2).
\]
The first is nonzero, a contradiction. We strengthen this to the
boundedness of $X_+$ and $X_-$ separately. Suppose $k<0$. If $l<1$, the
two coefficients above give $T(T-1)=0$ and $(k-l)(T-1)(T-2)=0$; since
$T=k+l<1$, this forces $T=0$ and $k=l$, hence $k=0$, a contradiction.
If $l=1$, the coefficients of $s^{k-1}$ in $\mathcal P$ and of
$s^{k-2}$ in $\mathcal H$ are
\[
  -\tfrac14A_+k\bigl(\iu\rho_0^2a+2A_-(k+1)\bigr),\qquad
  -\tfrac{\iu}4A_+k(k-1)\bigl(\iu\rho_0^2a+2A_-(k-1)\bigr).
\]
Since $A_+k(k-1)\neq0$, if both vanished, so would both brackets, and
their difference $4A_-$; this is impossible. If $l>1$, the first
coefficient reduces to
\[
  -\tfrac{\iu}4A_+k\rho_0^2a,
\]
which is nonzero because $a\rho_0\neq0$. Hence $X_+$ is bounded.
Changing the sign of $\iu$ replaces $\rho$ by $-\rho$ and $X_+$ by
$-X_-/\rho^2$; since $\rho$ is a unit, $X_-$ is bounded as well.

\emph{Step 2: $0<\alpha<1$.} We show that such points do not exist. If
$k<1$, then $[s^{k+\alpha-3}]\mathcal P=-\tfrac12\rho_0A_+\alpha(k-2)
(k+\alpha-1)$, so $k=1-\alpha$ (as $k-2\neq0$ and $\alpha\neq0$), and
then $[s^{-3}]\mathcal H=2\iu\rho_0A_+\alpha(\alpha-1)\neq0$. If $k>1$,
then
$[s^{\alpha-2}]\mathcal P=\tfrac{\iu}4\rho_0a\alpha\neq0$. If $k=1$, the
coefficient of the same power is $\tfrac14\rho_0\alpha(2A_+\alpha+\iu
a)$, so $A_+=-\iu a/(2\alpha)$, and then
\[
  [s^{\alpha-3}]\mathcal H=-\tfrac12\rho_0a(\alpha-1)(\alpha-2)\neq0 .
\]

\emph{Step 3: $\alpha\ge1$.} Suppose $T<0$. By \eqref{eq:E1-table},
$l\ge0$, so $-1<k<-l\le0$. If $\alpha>1$, then
$[s^{k-1-\alpha}]\mathcal P=3A_+k/(4\rho_0)\neq0$. If $\alpha=1$ and
$\rho_0\neq1$, the coefficients of $s^{k-2}$ in $\mathcal P$ and of
$s^{k-3}$ in $\mathcal H$ are
\[
  -\frac{A_+k(\rho_0-1)(2\rho_0k-4\rho_0+3)}{4\rho_0},\qquad
  -\frac{\iu A_+k(\rho_0-1)(\rho_0k+\rho_0-3)(2\rho_0k-4\rho_0-3)}
  {4\rho_0^2};
\]
if both vanish, then $2\rho_0k=4\rho_0-3$, so $2\rho_0k-4\rho_0-3=-6$
and $\rho_0k+\rho_0-3=0$, whence $\rho_0=3/2$ and $k=1$, a
contradiction. If $\alpha=\rho_0=1$, then $l>0$ by \eqref{eq:E1-table},
so $0<l<-k$, and $[s^{T-2}]\mathcal P=-\tfrac14A_+A_-(2T^2-2T+k)$ gives
$k=2T-2T^2$; substituting into $\mathcal H$,
\[
  [s^{T-3}]\mathcal H=\iu A_+A_-T(T-1)(4T^2-9T+8)\neq0,
\]
since $T<0$ and $4T^2-9T+8$ has no real root.

Steps~1--3 show that $T\ge0$, that is, $S=X_+X_-$ is bounded. It
remains to prove that $X_+$ and $X_-$ are bounded separately. For
$\alpha=0$ this is Step~1, and $0<\alpha<1$ does not occur. If
$\alpha>1$, or $\alpha=1$ and $\rho_0\neq1$, then $X_-$ has a nonzero
finite limit by \eqref{eq:E1-table}, and $X_+=S/X_-$ is bounded. There
remains the case $\alpha=\rho_0=1$, in which $l>0$ by
\eqref{eq:E1-table}, so that $X_-$ is bounded; we must exclude that
$X_+$ is unbounded, that is,
\[
  \alpha=\rho_0=1,\qquad -1<k<0,\qquad l>0 .
\]
If $X_-\equiv0$ we argue as for $l>3$, dropping all terms containing
$X_-$ and its derivatives. We now use in addition the compatibility
expressions $e\mathcal P$ and $\mathcal C_U$. Put
\[
\begin{aligned}
  P_b&=-\tfrac14A_+A_-(2T^2-2T+k),\\
  H_b&=-\tfrac{\iu}4A_+A_-\bigl(2k^3+2k^2l-11k^2-2kl^2-3kl+14k
        -2l^3+6l^2-4l\bigr).
\end{aligned}
\]
The order bounds are as before, with $\alpha=1$; on each of the
following ranges of $l$ the affine bounds are checked at the vertices of
the rectangle in the $(k,l)$-plane and along the unbounded direction,
and in the extremal terms we substitute $\rho_0=1$ and the falling
factorials. These order bounds and the coefficients below are verified
in exact rational arithmetic by
certificate~\cert{sec08_stationary/sec08_01_gram_derivatives}.

\emph{Case $0<l<2$.} Here $[s^{T-2}]\mathcal P=P_b$ and
$[s^{T-3}]\mathcal H=H_b$. The first gives $k=2T-2T^2$, and then the
second reads $\iu A_+A_-T(T-1)(4T^2-9T+8)=0$; since $4T^2-9T+8$ has no
real root, $T\in\{0,1\}$, and both values give $k=0$, a contradiction.

\emph{Case $l=2$.} Put $b_I=q^2-4\iu I$. Then
\[
  [s^{k}]\mathcal P=\tfrac1{16}A_+\bigl(b_I-4A_-(2k^2+7k+4)\bigr),\qquad
  [s^{k-1}]\mathcal H-3\iu k\,[s^{k}]\mathcal P
    =\iu A_+A_-k(k^2+7k+3).
\]
The second forces $k^2+7k+3=0$. One root, $(-7+\sqrt{37})/2\approx
-0.459$, lies in $(-1,0)$, but it is irrational, whereas the exponents
of a Puiseux series are rational. This is a contradiction.

\emph{Case $l>2$.} Now $[s^k]\mathcal P=A_+b_I/16$, so $b_I=0$; since
$q$ and $I$ are real, $q=I=0$. If $2<l<3$, then
\[
  [s^{T-3}]\,e\mathcal P=(T-2)P_b,\qquad [s^{T-3}]\mathcal H=H_b .
\]
If $T\neq2$, then $P_b=H_b=0$, which was excluded in the case $0<l<2$
(the computation there does not use the range of $l$); if $T=2$, then
$H_b=\tfrac{\iu}2A_+A_-k(k-2)\neq0$. Finally let $l\ge3$, and put
$A_3=A_-$ if $l=3$ and $A_3=0$ otherwise. Divide $[s^k]e\mathcal P$,
$[s^k]\mathcal H$ and $[s^{k-1}]\mathcal C_U$ by $-A_+/8$, $-\iu A_+/8$
and $A_+k/8$ respectively. The result is the product of the matrix
\[
  \begin{pmatrix}
  4k^3+26k^2+46k+24&2k+4&2k^2+13k+15\\
  4k^3-10k^2-26k-24&6k+4&2k^2+11k+13\\
  4k^3-10k^2+22k+48&-2k-8&2k^2-13k-23
  \end{pmatrix}
\]
with the column $(A_3,\iu ah,\iu a)^\T$. Its determinant is
$16(k+3)(2k+3)(4k^3-18k^2-27k+4)$. For $-1<k<0$,
\[
  (4k^3-18k^2-27k+4)-(4-5k)=2k(2k-11)(k+1)>0,
\]
so the cubic factor is positive and the determinant is nonzero. Hence
the column vanishes, contradicting $a\neq0$.
\end{proof}

\begin{lemma}[Zeros of the derivation]\label{lem:E1-zero}
At a zero of the derivation at which $f$ is bounded, the metric is
regular.
\end{lemma}

\begin{proof}
We use the explicit form \eqref{eq:D5-P} of $\mathcal P$; in that
formula $W$ denotes $jy'-yj'$ (as in the proof of
Lemma~\ref{lem:D5-sigma}), not the Gram entry. To include the case
$f\to0$ we express the states through the Gram variables, using
$G_*=-mf/a$, $e\log\kappa=j-m$ and $m'=m^2+2ry-r^2-ac$:
\begin{equation}\label{eq:E1-gram-substitution}
  m=-\frac{aG_*}{f},\qquad j=m+\frac{ef}{2f},\qquad
  y=\frac{em-m^2+r^2+ac}{2r},\qquad r=\frac af .
\end{equation}
At a zero of the derivation $e$ does not increase pole orders and
logarithmic derivatives are bounded (Definition~\ref{def:E1-points}(i)).

Suppose $G_*$ is unbounded. Then $m/r=-G_*$ is unbounded; since $f$ is
bounded, $r=a/f$ is bounded away from $0$, so $m$ is unbounded. Hence
$j\sim m$ (as $ef/f$ is bounded) and $y\sim-m^2/(2r)$ (as $em=O(m)$
and $|m/r|\to\infty$). Let $k_m>0$ and $k_r\ge0$ be the pole
orders of $m$ and $r$; then $k_m>k_r$, $j$ has pole order $k_m$,
and $y$ has pole order $2k_m-k_r>k_m$. The two terms
$\frac12mjS$ and $\frac32ryS$ of \eqref{eq:D5-P} have pole order
$6k_m-2k_r$, and their sum is
\[
  \tfrac12mjy^2+\tfrac32ry^3+\dotsb\sim-\tfrac14m^2y^2 .
\]
Each of the remaining terms of \eqref{eq:D5-P} has pole order at most
$\max(5k_m-2k_r,\,4k_m)$, which is smaller: this follows term by
term from the pole orders just listed, from the boundedness of $f$,
and from the fact that $e$ does not increase pole orders, so that
$S'$, $S''$, $j'$ and $W=jy'-yj'$ have at most the pole orders of $S$,
$S$, $j$ and $jy$. This contradicts $\mathcal P=0$, so $G_*$ is
bounded.

If $f$ has a nonzero finite limit, then $W=(1+G_*^2)/f$ is bounded.
Suppose $f\to0$, so that $r$ has a pole, and let $\lambda=\lim m/r$,
which is finite. By \eqref{eq:E1-gram-substitution},
$j/r\to\lambda$ and $y/r\to(1-\lambda^2)/2$, since $ef/f$ and $em/m$ are
bounded; thus $j,y,m=O(r)$. Divide \eqref{eq:D5-P} by $r^4$ and let the
point be approached. Since $f=a/r$ and $e$ does not increase pole
orders, all terms of \eqref{eq:D5-P} are $O(r^3)$ except
$(\tfrac12mj+\tfrac32ry-r^2)S$. Now $S/r^2\to\lambda^2+(1-\lambda^2)^2/4
=(1+\lambda^2)^2/4$ and
$(\tfrac12mj+\tfrac32ry-r^2)/r^2\to\frac12\lambda^2
+\frac34(1-\lambda^2)-1=-(1+\lambda^2)/4$, so $\mathcal P=0$ gives
$-(1+\lambda^2)^3/16=0$. Choose the sign of $\iu$ so that
$\lambda=-\iu$, that is, $G_*\to\iu$, and use the regular
coordinates~\eqref{eq:E1-regular-coordinates}. Then $P=m+\iu r=o(r)$
and $P\rho=P/(2\iu r)\to0$. Suppose $P$ is unbounded. Then
$X_+=P^2-ac-eP\sim P^2$, because $eP=O(P)$, and
$X_-=e\rho-1+2P\rho-\rho^2X_+\to-1$, because $e\rho\to0$, $P\rho\to0$
and $\rho^2X_+\sim(\rho P)^2\to0$. In these variables
\[
  \mathcal P=\frac{PX_+(X_-^2+2X_-)}{4\rho}+O\Bigl(\frac{P^2}{\rho}\Bigr)
  +O(P^4)\sim-\frac{P^3}{4\rho},
\]
since $X_-^2+2X_-\to-1$ and $P^4=o(P^3/\rho)$; this is a contradiction.
The expression of $\mathcal P$ in the variables $\rho,P,X_\pm$ and the
bound for its remaining terms, which uses only $e^kX_+=O(P^2)$ and
$e^kX_-=O(1)$, are verified by
certificate~\cert{sec08_stationary/sec08_01_regular_metric_points}.
Hence $P$ is bounded, so
$1+(m/r)^2=(P/r)(m/r-\iu)=O(1/r)$ and $W=(1+(m/r)^2)\,r/a$ is
bounded.
\end{proof}

\subsection{Zeros of the curvature at finite-time points}\label{sec:E2}

\begin{proposition}\label{prop:E2-zero}
In the setting of Section~\ref{sec:E1}, let a finite-time point of
$\mathbb L$ be given at which $f$ has a zero. Then all entries of the
Gram matrix
\[
  \begin{pmatrix}F\cdot F&F\cdot K\\ F\cdot K&K\cdot K\end{pmatrix}
  =\begin{pmatrix}an&G_*\\ G_*&(1+G_*^2)/(an)\end{pmatrix},\qquad
  n=\frac fa,\quad G_*=-mn,
\]
are bounded at this point; that is, the metric is regular there.
\end{proposition}

At such a point $r=1/n$ itself has a pole. The proposition excludes
\emph{genuine poles}, that is, poles of an entry of the Gram matrix
($G_*$ or $(1+G_*^2)/(an)$), as opposed to the pole of $r=1/n$. The
algebraic identities used below hold in the complex function field
$\mathbb L$.

\parhead{Local notation for Section~\ref{sec:E2}}
By Definition~\ref{def:E1-points}(ii) we may take a local time $s$ with
$e=d/ds$ and $s=0$ at the point; explicitly, if $e=\omega(\tau)\,d/d\tau$
with $\ord_\tau\omega=-k_0\le0$, then $ds=d\tau/\omega(\tau)$ gives
$s=\tau^{k_0+1}$ times an invertible power series, and extracting a
$(k_0+1)$-th root of this unit changes the parameter as required. All
states are Puiseux series in $s$, convergent or formal; only the
equations below and the fact that the basic constants are constant,
with $q,I$ real, are used. A prime denotes $d/ds$, a dot denotes
$s\,d/ds$, $\ord$ is measured in powers of $s$, and $\ord0=+\infty$.
We write $\mathbf R=(\mathcal P,\mathcal H,\mathcal C_F,\mathcal C_U)$;
these are polynomials in $r,n,m,j,y,L,t,X,Y,X',Y',X'',Y''$ and basic
constants. We use only $r'=-2r(j-m)$, $m'=m^2+2ry-r^2-ac$, $\mathbf R=0$
and the substitution formulas~\eqref{eq:D1-on-axis}; no division by
$j^2+y^2$ occurs. For a family of variables indexed by the order of
differentiation, such as $(\Psi_\nu)_{\nu\ge0}$ below, we speak of the
\emph{column} of these variables.

Certificate~\cert{sec08_stationary/sec08_02_curvature_zeros}
(Appendix~\ref{app:verification}) verifies the leading coefficients,
divisibilities, resultants and ranks quoted in this proof. It also
verifies that the substitution~\eqref{eq:E2-jy} of Step~1 and the change
to the variables $\rho,P,Q,\chi_\pm$ of Step~2 are compatible
with the equations for $e$ applied to the nine axis states
$r,n,m,j,y,L,t,X,Y$ on $\gamma$, namely $r'$, $n'=-n^2r'$, $m'$ and the
substitution formulas~\eqref{eq:D1-on-axis}, with $X',Y'$ kept as
variables.

\begin{proof}[Proof of Proposition~\ref{prop:E2-zero}]
\emph{Step 1: four classes of initial pole orders.} Suppose the Gram
matrix has a genuine pole, and write $n\sim\iu Rs^{\alpha}$ with
$\alpha>0$ and $R\neq0$. The two equations for $r=1/n$ and $m=-G_*/n$
give
\begin{equation}\label{eq:E2-jy}
  j=\frac{n'/2-G_*}{n},\qquad
  2y=\frac{G_*n'-G_*^2+1}{n}-G_*'+acn .
\end{equation}
Put $P=m+\iu r$, $Q=m-\iu r$ and $\chi_\pm=j\pm\iu y$. Changing the sign
of $\iu$ interchanges $P$ with $Q$ and $\chi_+$ with $\chi_-$; we make
this change when convenient.

\emph{Computation of leading terms.} We use $n,n',\dots,n^{(6)}$ and
$G_*,G_*',\dots,G_*^{(6)}$ as variables, allowing $n^{-1}$. If
$G_*\to\iu$ we replace $G_*$ by $\iu+\tilde G$, otherwise we put
$\tilde G=G_*$, and we write $\tilde G\sim\iu gs^{\omega}$ with
$g\neq0$, except that in Case~(2) below the value $g=0$ encodes
$G_*=o(1)$. To each monomial we attach $(\beta_n,\beta_G,\beta_\partial)$,
where $\beta_n$ and $\beta_G$ are its total degrees in the two families
of variables ($n^{-1}$ counting $-1$) and $\beta_\partial$ is the total
order of the derivatives; its order is at least
$\beta_n\alpha+\beta_G\omega-\beta_\partial$. Among the monomials of
least order we replace a $k$-th derivative by the leading coefficient
times the falling factorial $\alpha^{\underline k}$ or
$\omega^{\underline k}$; this gives the coefficient of the least
possible power, which must vanish even when a falling factorial is
zero. On every open interval or open sector in the
$(\alpha,\omega)$-plane the order bound is affine in $(\alpha,\omega)$,
so the monomials of least order on the whole relative interior are
those that have least order at all vertices and along all unbounded
rays simultaneously, provided that this set is nonempty; the
certificate verifies that it is nonempty in each case and computes the
coefficients.

\emph{The case distinction.} A genuine pole means that $G_*$ or
$(1+G_*^2)/(an)$ has a pole. Accordingly we distinguish three cases:
(1)~$G_*$ has a pole ($\omega<0$); (2)~$G_*\to\iu g$ with $g^2\neq1$,
including $g=0$, which stands for $G_*=o(1)$ (then $\omega=0$);
(3)~$G_*\to\pm\iu$, and after changing the sign of $\iu$, $G_*\to\iu$.
In case~(3), $1+G_*^2\sim-2gs^{\omega}$, so a genuine pole means
$0<\omega<\alpha$; if $G_*\equiv\iu$ then $W\equiv0$ has no pole. The
three cases are exhaustive.

\emph{Case 1: $\omega<0$.} If $\alpha-\omega<1$ or $\alpha-\omega>1$,
the leading coefficient of $\mathcal P$ is
\[
  -\tfrac14g^2(\alpha-\omega)^2(\omega-1)(\alpha-2\omega+3),\qquad
  \text{resp.}\qquad \frac{g^6}{16R^4},
\]
and both are nonzero, since $\omega<0<\alpha$. On the line $\alpha-\omega=1$, which forces
$\alpha<1$, the leading coefficients of $\mathcal P$ and $\mathcal H$
are $g^2(g-R)^2E_0/(16R^4)$ and $\iu g^3(g-R)^3E_1/(16R^5)$, with
\[
\begin{aligned}
  E_0&=4R^2\alpha^2-28R^2\alpha+40R^2+11Rg\alpha-23Rg+g^2,\\
  E_1&=4R^2\alpha^2-28R^2\alpha+40R^2-2Rg\alpha+8Rg+g^2 .
\end{aligned}
\]
If $g\neq R$, then $E_0=E_1=0$, and $E_0-E_1=Rg(13\alpha-31)$ gives
$\alpha=31/13>1$, a contradiction. Hence $g=R$.

\emph{Case 2: $G_*\to\iu g$, $g^2\neq1$.} If $\alpha<1$ or $\alpha>1$,
the leading coefficient of $\mathcal P$ is
$\tfrac14\alpha^2(g^2-1)(\alpha+3)$, resp.\ $(g^2-1)^3/(16R^4)$, which
is nonzero. If $\alpha=1$, the leading coefficients of the four
components of $\mathbf R$, multiplied by $R^4,R^5,R^6,R^6$, all contain
the factor $(g^2-1)\bigl((g-R)^2-1\bigr)$. After removing it, the first
quotient has a constant leading coefficient in $g$, and the resultants
with respect to $g$ of the first quotient with each of the other three
have greatest common divisor $R^6$ times a nonzero constant. (The first
two resultants share the factor $80R^2-841$; it is excluded only by the
resultant involving $\mathcal C_U$.) If the four quotients had a common
root $g$ at the given value of $R$, each of the three resultants would
vanish at this $R$ (Lemma~\ref{lem:A2-resultant}), and so would their
greatest common divisor, which is a polynomial combination of them
(Lemma~\ref{lem:A2-gcd}(a)); this is impossible since $R\neq0$.
Therefore $(g-R)^2=1$.

\emph{Case 3: $G_*\to\iu$, $0<\omega<\alpha$.} For $\alpha<1$ the
leading coefficient of $\mathcal P$ is
$-\tfrac14g\alpha(\alpha-\omega)(\omega-2)(\alpha-\omega+3)\neq0$. For
$\alpha>1$ and $\omega<\alpha-1$, resp.\ $\omega>\alpha-1$, it is
$g^3/(2R^4)$, resp.\ $3g(\alpha-\omega)(\alpha-\omega+1)/(2R^2)$, both
nonzero. For $\omega=\alpha-1>0$ it is $g(g-6R)(g-R)/(2R^4)$, so
$g\in\{R,6R\}$. For $\alpha=1$, with
$\Pi=-\tfrac14g(R-2)(\omega-2)(\omega-1)$, the leading coefficients of
$\mathcal P$ and $\mathcal H$ are
\[
  \frac{\Pi\,(R\omega-4R+3)}{R^2},\qquad
  \frac{\iu\,\Pi\,(R\omega-4R-3)(R\omega-R-6)}{R^3}.
\]
If $\Pi\neq0$, the first gives $R\omega=4R-3$; then
$R\omega-4R-3=-6$, so the second forces $R\omega=R+6$, whence $R=3$ and
$\omega=3$, contradicting $0<\omega<1$. Since $g\neq0$ and
$0<\omega<1$, $\Pi=0$ forces $R=2$.

\emph{Conclusion of Step~1.} Since $P=(\iu-G_*)/n$ and
$Q=(-\iu-G_*)/n$, we obtain, after a possible change of the sign of
$\iu$, the four classes of Table~\ref{tab:E2-classes}. In Case~1 both
$P$ and $Q$ start with $-1/s$, and $P-Q=2\iu/n$ has order $-\alpha$
with $0<\alpha<1$: class~B. In Case~2 the leading coefficients of $sP$
and $sQ$ are $(1-g)/R$ and $(-1-g)/R$; since $g=R\pm1$, one of them is
$-1$, and the other, $k_A$, is neither $0$ (which would mean $g^2=1$)
nor $-1$, because the two coefficients differ by $2/R\neq0$: class~A.
In Case~3 with $\alpha>1$ and $\omega=\alpha-1$,
$P\sim-(g/R)/s$ and $Q\sim-2s^{-\alpha}/R$: class~C, which splits into
the subclasses C$_1$ ($g=R$) and C$_6$ ($g=6R$). In Case~3 with
$\alpha=1$, $Q\sim-1/s$ while $P$ has a pole of order $1-\omega\in(0,1)$;
after changing the sign of $\iu$ the weaker pole is in $Q$: class~D,
with $\delta=\omega$.

\begin{table}[ht]
\centering
\small
\begin{tabular}{@{}cccl@{}}
\toprule
Class & $P$ & $Q$ & Remark\\
\midrule
A & $\sim-1/s$ & $\sim k_A/s$ & $k_A\neq0,-1$\\
B & $\sim-1/s$ & $\sim-1/s$ & $\ord(P-Q)=-\alpha$, $0<\alpha<1$\\
C$_1$, C$_6$ & $\sim-1/s$, $\sim-6/s$ & pole of order $\alpha>1$ & \\
D & $\sim-1/s$ & pole of order $1-\delta$ & $0<\delta<1$\\
\bottomrule
\end{tabular}
\caption{Initial pole orders at a finite-time zero of $f$
(Section~\ref{sec:E2}).}
\label{tab:E2-classes}
\end{table}

\emph{Step 2: two systems of polynomials.} Put $\rho=(P-Q)^{-1}$; since
$P-Q=2\iu r$, it agrees with $\rho=f/(2\iu a)$ in
\eqref{eq:E1-regular-coordinates}. Differentiating $P=m+\iu r$,
$Q=m-\iu r$ and $\rho=1/(2\iu r)$ by means of $r'=-2r(j-m)$ and
$m'=m^2+2ry-r^2-ac$ gives
\[
  P'=P^2-(P-Q)\chi_+-ac,\qquad Q'=Q^2+(P-Q)\chi_--ac,\qquad
  \rho'=-\rho(P+Q-\chi_+-\chi_-),
\]
so, by the substitution formulas, $\mathbf R$ is a polynomial in
$\rho,P,Q,\chi_\pm$, the derivatives of $\chi_\pm$ up to order four, and
basic constants. Put
\[
  w=\frac\rho s,\qquad \varphi=1+sP,\qquad
  \Psi=\varphi^2-\varphi-\dot\varphi-acs^2,\qquad d=\frac{\dot w}{w}.
\]
Then $sQ=sP-s/\rho$, $s\chi_+=s\rho(P^2-P'-ac)$ with
$s^2P'=\dot\varphi-\varphi+1$, and $s(\chi_++\chi_-)=s(P+Q)+s\rho'/\rho$
with $s\rho'/\rho=d+1$; hence
\[
  sP=\varphi-1,\qquad sQ=\varphi-1-w^{-1},\qquad s\chi_+=w\Psi,\qquad
  s\chi_-=d-1+2\varphi-w^{-1}-w\Psi .
\]
We write $\Psi_\nu=(sD)^\nu\Psi$ and $d_\nu=(sD)^\nu d$, where $D=d/ds$; the
expression $s^{l+1}D^l\chi_+$ is obtained from $s\chi_+$ by successively
applying $sD-k$, $k=1,\dots,l$, and similarly for $\chi_-$.

For the classes A, B, C we use the first system. Let
\[
  (\mathcal V_0,\mathcal V_1,\mathcal V_2,\mathcal V_3)
  =\bigl(ws^4\mathcal P,\;-\iu w^2s^5\mathcal H,\;
         -\iu w^3s^6\mathcal C_F,\;w^3s^6\mathcal C_U\bigr);
\]
after the simplification $ww^{-1}=1$ no negative powers of $w$ remain.
For a polynomial $T$ let $\mathfrak L_2T$ be obtained by performing,
for $\nu=2,1,0$ in turn,
\[
  T\;\longleftarrow\;T-\frac43\,
  \frac{\partial(T|_{w=0})}{\partial\Psi_{\nu+1}}\,(sD)^\nu\mathcal V_0 ;
\]
each step removes the corresponding derivative at $w=0$. Define
$\mathfrak L_1T$ in the same way, with $\nu=1,0$. Put
\[
  \Xi_\iota=\frac1w\,\mathfrak L_1\Bigl(\frac{\mathcal V_\iota
  -c_\iota\mathcal V_0}{w}\Bigr),\quad (c_1,c_2,c_3)=(3,3,15),\qquad
  T_\iota=\mathfrak L_2\Xi_\iota\qquad(\iota=1,2,3).
\]
All divisions are exact divisions of polynomials. The four expressions
finally used are
\begin{equation}\label{eq:E2-first-system}
  \mathcal E=\Bigl(\mathcal V_0,\;T_1,\;\frac{T_2-T_1}{w},\;
  \frac{T_3-5T_1}{w}\Bigr)=0 .
\end{equation}
These divisibilities, the eliminations of derivatives and the
remaining algebraic transformations are verified by the certificate.
Since $\mathcal V_0,\dots,\mathcal V_3$ vanish, so do $\Xi_1,\Xi_2,\Xi_3$
and the components of \eqref{eq:E2-first-system}. In the subclass
C$_6$ we have $w\to0$, $\varphi\to-5$, $\Psi\to30$, $d\to\alpha-1$, and
all dot derivatives of positive order of $\Psi$ and $d$ tend to $0$;
then $(\mathcal V_0,\Xi_1,\Xi_2,\Xi_3)\to(0,15660,15660,78300)$, which
contradicts $\Xi_1=0$. This excludes C$_6$.

For class D we use the second system. Put
\[
  \tilde Q=sQ,\qquad R_*=\dot{\tilde Q}-\tilde Q-\tilde Q^2+acs^2 .
\]
Then
\[
  w=(\varphi-1-\tilde Q)^{-1},\qquad d=-\varphi-\tilde Q+w(\Psi+R_*),
  \qquad s\chi_+=w\Psi,\qquad s\chi_-=wR_* .
\]
After the same substitution we use
\begin{equation}\label{eq:E2-second-system}
  \mathcal D=\bigl(s^4\mathcal P,\;-\iu s^5\mathcal H,\;
  -\iu s^6\mathcal C_F,\;s^6\mathcal C_U\bigr)=0,
\end{equation}
whose components are polynomials in $s,w,\tilde Q,\varphi$, the
$\Psi_\nu$, the $(sD)^\nu R_*$ and constants.

\emph{Step 3: exclusion of the classes A, B, C.} Apart from C$_6$, we
have $sP\to-1$, hence $\varphi\to0$, and therefore $\Psi\to0$. Write
$w\sim c_ws^{k}$ with $c_w\neq0$; since $w=1/(s(P-Q))$, the table
gives the following. In class A, $s(P-Q)\to-1-k_A$, so $k=0$ and
$c_w=(-1-k_A)^{-1}$, which is different from $-1$ because $k_A\neq0$;
in class B, $P-Q$ has order $-\alpha$, so $k=\alpha-1\in(-1,0)$; in
class C$_1$, $P-Q\sim2s^{-\alpha}/R$, so $k=\alpha-1>0$. In all cases
$d\to k$ and $d_\nu\to0$ for $\nu>0$. Let $\lambda=\ord\Psi>0$.

Consider first class B. Number the components of
\eqref{eq:E2-first-system} by $\iota=0,1,2,3$ in the order listed; thus
the first component, with $\iota=0$, is $\mathcal V_0$, and for
$\iota\ge1$ the component with index $\iota$ contains $T_\iota$. Put
$(\hat\beta_0,\hat\beta_1,\hat\beta_2,\hat\beta_3)=(2,2,1,1)$. Every term has the
form $s^lw^{\beta_w}\varphi^{\beta_\varphi}$ times a form of degree
$\varsigma$ in the $\Psi_\nu$ and a polynomial in the $d_\nu$. The
certificate verifies the degree ranges
\[
  \varsigma\ge1\;\Longrightarrow\;\beta_w-\hat\beta_\iota\le l+\varsigma-1,\qquad
  \varsigma=0\;\Longrightarrow\;l\ge2,\quad \beta_w-\hat\beta_\iota\le l-3,
\]
and, for the first component, $\beta_w\le3$, with $\varsigma\ge2$ when
$\beta_w=3$. In the first component, the terms with $\varsigma=0$ have
order at least $l+(l-1)k\ge2+k>1$; those with $\varsigma\ge1$ have
order at least $2k+\lambda$ if $\beta_w\le2$, and at least
$3k+2\lambda$ if $\beta_w=3$. If $\lambda<-k$, the leading term comes
from the terms of type $w^3\Psi^2$ of the first component; substituting
$\Psi_\nu\sim\lambda^\nu\Psi$, their coefficient is
$\tfrac14(2\lambda+k-1)(4\lambda+4k-5)$, which is nonzero because
$2\lambda+k-1<-k-1<0$ and $4\lambda+4k-5<-5$. If $\lambda=-k$, the terms
of type $w^2\Psi$ have the same order and contribute with coefficient
$-\tfrac14(\lambda-1)(k-1)(2\lambda+2k-5)$. At $\lambda=-k$ the two
coefficients are $\frac54(k+1)$ and $-\frac54(k+1)(k-1)$; with
$\hat\Psi=[s^\lambda]\Psi$, the leading coefficient of the sum is
$\frac54(k+1)\,c_w^2\hat\Psi\bigl(c_w\hat\Psi-(k-1)\bigr)$, hence
$w\Psi\to c_w\hat\Psi=k-1$. In that case $\lambda<1$, and
$\Psi=\varphi^2-\varphi-\dot\varphi-acs^2$ gives
$\Psi\sim-(1+\lambda)\varphi$, hence $w\varphi\to1$. Then
$1+sQ=\varphi-1/w=(w\varphi-1)/w=o(s^{-k})$. After interchanging $P$
and $Q$ (by changing the sign of $\iu$), which replaces $w$ by $-w$,
the new $\varphi=1+sQ$ has order larger than $-k$, and so has the new
$\Psi$; that is, $\lambda>-k$. In class B we use this normalisation
from now on.

We now treat the three classes together. In class B divide the
components of \eqref{eq:E2-first-system} by $w^{\hat\beta_\iota}$; in classes A
and C keep them. In all extractions below put $\varphi=0$, $d=k$,
$d_\nu=0$ for $\nu>0$; in class A put $w=c_w$, in class C take the part of
degree $0$ in $w$, and in class B take the powers of $w$ listed in the
last column (in the divided expressions).
\begin{center}
\small
\begin{tabular}{@{}lll@{}}
\toprule
Vector & Extracted part & Power of $w$ (class B)\\
\midrule
$\mathbf v(\lambda)$ & coefficient of $s^0$, linear in the $\Psi_\nu$,
  with $\Psi_\nu=\lambda^\nu$ & $w^0$\\
$\mathbf v_2$ & coefficient of $s^2$, free of the $\Psi_\nu$, divided by
  $q^2+4\iu I$ & $w^{-1}$\\
$\mathbf v_3$ & coefficient of $s^3$, free of the $\Psi_\nu$, at $I=q=0$,
  divided by $\iu a$ & $w^0$\\
\bottomrule
\end{tabular}
\end{center}
``Divided by'' means that the coefficient polynomials contain this
factor; the definition of $\mathbf v_2$ does not require
$q^2+4\iu I\neq0$. Let $\eta=2-k$ in class B and $\eta=2$ in classes A
and C.

The degree ranges show the following. If $\lambda\le\eta$, all terms
containing some $\Psi_\nu$ have order at least $\lambda$, and their
contribution at order $\lambda$ is the leading coefficient of $\Psi$
times $\mathbf v(\lambda)$; in class B the terms nonlinear in the
$\Psi_\nu$ have order at least
$\lambda+l(1+k)+(\varsigma-1)(\lambda+k)>\lambda$ when $\varsigma\ge2$,
and in classes A and C it suffices that $\beta_w\ge0$. The terms free of
the $\Psi_\nu$ have order at least $\eta$, and their contribution at order
$\eta$ is $(q^2+4\iu I)\mathbf v_2$, multiplied by $c_w^{-1}$ in
class~B.
If $I=q=0$, all terms of degree $2$ in $s$ free of the $\Psi_\nu$ vanish,
the least possible order of the terms free of the $\Psi_\nu$ becomes $3$,
and their contribution at order $3$ is $\iu a\,\mathbf v_3$.

For two columns $\mathbf x,\mathbf y$ let $\mathrm{Min}(\mathbf x,
\mathbf y)$ be the list of all $2\times2$ minors of the matrix
$(\mathbf x,\mathbf y)$. For a list $\mathbf l$ of polynomials let
$\mathrm{rg}_x(\mathbf l)$ be the greatest common divisor of the
resultants with respect to $x$ of the first nonzero entry with each of
the other nonzero entries; nonzero constant factors are ignored. Put
$D_3(k)=4k^3-42k^2+93k-46$. The certificate gives the following
values.
\begin{center}
\small
\begin{tabular}{@{}cccc@{}}
\toprule
Class & $\mathrm{rg}_\lambda(\mathbf v)$ &
$\gcd\mathrm{Min}(\mathbf v_2,\mathbf v(\eta))$ &
$\mathrm{rg}_h\bigl(\mathrm{Min}(\mathbf v_3,\mathbf v(3))\bigr)$\\
\midrule
A & $(c_w+1)^6$ & $(c_w+1)^2$ & $(c_w+1)^4$\\
B & $(k-2)(k-1)^6$ & $(k-2)(k-1)^2$ & $k(k-1)^3D_3(k)$\\
C & $1$ & $1$ & $1$\\
\bottomrule
\end{tabular}
\end{center}
In class C the first entry holds because the second component of
$\mathbf v$ is the constant $46/3$. No entry of the table vanishes:
$c_w\neq-1$ in class A, and in class B $-1<k<0$, so $k\notin\{0,1,2\}$
and $D_3(k)<0$, all four terms of $D_3(k)$ being negative. In terms of
linear algebra, the first column shows that $\mathbf v(\lambda)\neq0$
for every $\lambda$, the second that $\mathbf v_2$ and $\mathbf v(\eta)$
are linearly independent, and the third that $\mathbf v_3$ and
$\mathbf v(3)$ are linearly independent; in the third column the basic
constant $h$ is eliminated first, so that this conclusion holds for every value of $h$.
Indeed, if $\mathbf v(\lambda)=0$ for some $\lambda$, the entries of
$\mathbf v$ have the common root $\lambda$, so the resultants defining
$\mathrm{rg}_\lambda(\mathbf v)$ vanish (Lemma~\ref{lem:A2-resultant})
and so does their greatest common divisor
(Lemma~\ref{lem:A2-gcd}(a)); if two columns are linearly dependent, all
their $2\times2$ minors vanish, hence so does the greatest common
divisor of the minors, and, for the third column, the minors have a
common root $h$, so the same argument applies to the resultants with
respect to $h$.

The first column excludes $\lambda<\eta$. At order $\eta$ the second
column forces the contribution of $\Psi$ to vanish and
$(q^2+4\iu I)\mathbf v_2=0$, hence $q^2+4\iu I=0$, and $q=I=0$ because
$q,I$ are real. The first column then excludes $\lambda<3$, and at
order $3$ the third column contradicts $a\neq0$. This includes the case
$\Psi\equiv0$, in which there is no contribution in the direction
$\mathbf v$. The classes A, B and C are excluded.

\emph{Step 4: class D leaves one resonant value.} Now
$\tilde Q\sim c_Qs^{\delta}$, $R_*\sim(\delta-1)c_Qs^{\delta}$,
$0<\delta<1$, $c_Q\neq0$, and $w\to-1$; again
$\lambda=\ord\Psi>0$. Classify the terms of \eqref{eq:E2-second-system}
by their explicit degree $l$ in $s$. The certificate verifies the
following support properties.
\begin{itemize}
\item if $l<2$, every term contains a variable of the column $(\Psi_\nu)$
  and a variable of the column $((sD)^\nu R_*)$;
\item if $l=2$, every term contains a variable of at least one of these
  columns, and if $q=I=0$, every term contains a variable of the
  column $(\Psi_\nu)$;
\item if $l=3$, every term contains $\tilde Q$ or a variable of one of
  the two columns.
\end{itemize}
Let $\mathbf v(\lambda,\delta)$ be obtained from the part with $l=0$
by putting $\varphi=\tilde Q=0$, $w=-1$, keeping the part of degree one
in each column and substituting $\Psi_\nu=\lambda^\nu$,
$(sD)^\nu R_*=\delta^\nu$. Let $\mathbf v_2(\delta)$ and
$\mathbf v_3(\delta)$ be obtained from the parts with $l=2$ and $l=3$,
respectively, by putting $\varphi=0$, $w=-1$, $\Psi_\nu=0$,
keeping the part of degree one in $(\tilde Q,(sD)^\nu R_*)$ and
substituting $\tilde Q=1$, $(sD)^\nu R_*=(\delta-1)\delta^\nu$; for
$\mathbf v_2$ the factor $q^2+4\iu I$ is removed, and for $\mathbf v_3$
we first put $I=q=0$ and then remove $\iu a$.

By the degree ranges, if $\lambda\le2$, the bilinear contribution at the
least order $\lambda+\delta$ is $\mathbf v(\lambda,\delta)$ times
$(\delta-1)c_Q$ times the leading coefficient of $\Psi$, and the
contribution independent of $\Psi$ at order $2+\delta$ is
$c_Q(q^2+4\iu I)\mathbf v_2$. When $I=q=0$ one compares the orders
$\lambda+\delta$ and $3+\delta$ in the same way; the terms with $l\ge4$
are then of strictly higher order. The certificate verifies
\[
\begin{aligned}
  \mathrm{rg}_\lambda(\mathbf v)&=(\delta-2)^2,\\
  \gcd\mathrm{Min}\bigl(\mathbf v_2,\mathbf v(2,\delta)\bigr)
     &=(\delta-2)(\delta-1),\\
  \mathrm{rg}_h\bigl(\mathrm{Min}(\mathbf v_3,\mathbf v(3,\delta))\bigr)
     &=(\delta-2)(\delta-1)(\delta+1)(2\delta-1)D_3(\delta).
\end{aligned}
\]
As in Step~3, the first two lines give $q=I=0$ and $\lambda\ge3$, and
the third line shows that at order $3+\delta$ the two contributions can
cancel only if $(\delta-2)(\delta-1)(\delta+1)(2\delta-1)D_3(\delta)=0$.
Since $0<\delta<1$, $\delta$ is rational and $D_3$ has no rational root,
this gives $\delta=1/2$. Indeed, a rational root of $D_3$ in lowest
terms has denominator dividing the leading coefficient $4$, hence
reduces to a root modulo $7$; but $D_3\equiv4t^3+2t+3$ modulo $7$ takes
the values $3,2,4,5,1,2,4$ at $t=0,\dots,6$. Write the coefficient of
$s^3$ in $\Psi$ as $\iu a\,c_\Psi$. The vanishing of the contribution at
order $3+\delta$ is the equation
$\mathbf v_3+c_\Psi(\delta-1)\mathbf v(3,\delta)=0$, which has the
unique solution $h=0$, $c_\Psi=1/21$; that is, $\Psi\sim\iu as^3/21$.

It remains to exclude Puiseux corrections whose exponents have
denominators not dividing $2$. Suppose the first such correction of
$\tilde Q$ is at $s^{\lambda_1}$, $\lambda_1>1/2$. The correction of
$\Psi$ entering \eqref{eq:E2-second-system} at the same order is at
$s^{\lambda_1+5/2}$, and the corresponding order in
\eqref{eq:E2-second-system} is $\lambda_1+3$. Up to nonzero constants,
the two columns of coefficients at this order are
\[
  \mathbf v(\lambda_1+5/2,1/2),\qquad
  \mathbf v_3(\lambda_1)\big|_{h=0}+\tfrac1{21}(\lambda_1-1)\,
  \mathbf v(3,\lambda_1).
\]
Indeed, by the product rule the bilinear terms of low order take the
correction in one column, and the linear terms with $l=3$ take the
corrections of $\tilde Q$ and $R_*$. The change of $w$ is of at least
the same order as the changes of $\tilde Q$ and $\varphi$, and inserted
into the existing terms of order $7/2$ it produces higher orders; the
coefficient of $s^\beta$, $\beta>0$, in
$\dot\varphi=\varphi^2-\varphi-\Psi-acs^2$ gives
$(\beta+1)[s^\beta]\varphi=[s^\beta](\varphi^2-\Psi-acs^2)$, so
$\varphi$ is determined order by order and has no earlier correction.
The greatest common divisor of all
$2\times2$ minors of the two columns is $2\lambda_1-1$ times a nonzero
constant. Products of corrections of lower, half-integral order cannot
contribute at the first order that is not a half-integer, so the full
column rank forces the coefficients there to vanish. Since Puiseux
exponents are discrete, $\tilde Q$ and $\Psi$ contain only half-integral
powers of~$s$.

\emph{Step 5: exclusion of the resonant branch.} Put
$\tilde s=c_Qs^{1/2}$, so that $sD=\frac12\tilde s\,d/d\tilde s$, and
replace each basic constant $\beta$ by $\beta^\circ=\beta/c_Q^{2d_\beta}$,
with the weights
\begin{center}
\small
\begin{tabular}{@{}c|rrrrrrrrrrr@{}}
$\beta$ & $a$ & $c$ & $Kq$ & $Kc$ & $F^2q$ & $FI$ & $Fh$ & $Kh$ & $FKq$ &
$K^2q$ & $K^2c$\\ \hline
$d_\beta$ & $3$ & $-1$ & $1$ & $-1$ & $5$ & $4$ & $2$ & $0$ & $3$ & $1$
& $-1$
\end{tabular}
\end{center}
In every monomial of \eqref{eq:E2-second-system} the total weight of the
basic constants equals the explicit degree in $s$, as the certificate
verifies; hence this replacement removes $c_Q$ from the equations
written in $\tilde s$. Introduce indeterminates
$\mathfrak a\neq0,\mathfrak b,\mathfrak c,\mathfrak l,\mathfrak t,
\mathfrak m,\mathfrak h,\mathfrak n,\mathfrak r,\mathfrak y,\mathfrak z$
by the purely algebraic substitution
\begin{gather*}
  a^\circ=-\iu\mathfrak a,\quad c^\circ=\iu\mathfrak b/\mathfrak a,\quad
  (Kq)^\circ=\iu\mathfrak l,\quad (Kc)^\circ=\iu\mathfrak c/\mathfrak a,\quad
  (F^2q)^\circ=-\iu\mathfrak a\mathfrak t,\quad
  (FI)^\circ=\mathfrak a\mathfrak m,\\
  (Fh)^\circ=\iu\mathfrak h,\quad (Kh)^\circ=\mathfrak n/\mathfrak a,\quad
  (FKq)^\circ=\mathfrak r,\quad (K^2q)^\circ=\iu\mathfrak y/\mathfrak a,\quad
  (K^2c)^\circ=\iu\mathfrak z/\mathfrak a^2,
\end{gather*}
and put $\Psi=\mathfrak aV$. After division by $\mathfrak a$ the
components of \eqref{eq:E2-second-system} are polynomials with
rational coefficients; these divisions are verified by the certificate.
By Step~4,
\[
  \tilde Q=\tilde s+O(\tilde s^2),\qquad
  V=\tfrac1{21}\tilde s^6+O(\tilde s^7),
\]
and $\tilde Q$, $V$ are power series in $\tilde s$; we write
$[\tilde s^j]$ for the coefficient of $\tilde s^j$. In $\tilde s$-series
an explicit degree $l$ in $s$ contributes $2l$, and $\tilde Q$, $R_*$,
$V$, $\varphi$ have orders at least $1,1,6,4$. The support properties of
Step~4 imply that the unknown $[\tilde s^j]\tilde Q$ first occurs at
order $\tilde s^{j+6}$ and the unknown $[\tilde s^j]V$ at order
$\tilde s^{j+1}$: for $l<2$ there is a factor from the other column; for
$l=2$ and $q=I=0$ there is always a factor from the column of $V$; and
for $l\ge3$ the explicit power alone contributes at least six. The
unknown coefficients of $w$ and $\varphi$ cannot contribute earlier
either. Hence at order $\tilde s^{k}$ one solves for the two unknowns
$[\tilde s^{k-6}]\tilde Q$ and $[\tilde s^{k-1}]V$, the auxiliary series
being determined order by order by
\[
  \bigl(1+\tfrac j2\bigr)[\tilde s^j]\varphi
    =[\tilde s^j]\bigl(\varphi^2-\mathfrak aV-\mathfrak b\tilde s^4\bigr),
  \qquad R_*=\dot{\tilde Q}-\tilde Q-\tilde Q^2+\mathfrak b\tilde s^4,
  \qquad w=-1+(\varphi-\tilde Q)w ;
\]
here $acs^2=\mathfrak b\tilde s^4$, and the first relation is the
coefficient of $\tilde s^j$ in
$\dot\varphi=\varphi^2-\varphi-\Psi-acs^2$, the third is
$w=(\varphi-1-\tilde Q)^{-1}$. For $k=8,\dots,23$ the first two
components of \eqref{eq:E2-second-system} at order $\tilde s^k$ form a
$2\times2$ linear system with constant coefficients and nonzero
determinant; the certificate verifies at each step that the
coefficients are constants, that the determinant is nonzero, and that
the first three components vanish after back-substitution. The fourth
component allows the successive linear elimination of
\begin{center}
\small
\begin{tabular}{@{}c|rrrrrrr@{}}
order $k$ & $9$ & $10$ & $11$ & $12$ & $13$ & $14$ & $16$\\ \hline
eliminated & $\mathfrak m$ & $\mathfrak t$ & $\mathfrak h$ &
$\mathfrak n$ & $\mathfrak r$ & $\mathfrak y$ & $\mathfrak z$
\end{tabular}
\end{center}
and the certificate verifies that each coefficient used is a nonzero
rational number. At order $8$ the fourth component vanishes
identically. The eight polynomials remaining at the orders
$15,17,18,19,20,21,22,23$ involve only
$\mathfrak a,\mathfrak b,\mathfrak c,\mathfrak l$.

Finally put $\mathfrak b=\mathfrak b_1+\mathfrak c/5$ and
$\mathfrak l=\mathfrak l_1-2888/1617$. The eight polynomials have no
constant term. With the weights $(3,2,2,1)$ for
$(\mathfrak a,\mathfrak b_1,\mathfrak c,\mathfrak l_1)$ their weighted
degrees are $5,6,7,7,8,9,9,10$. For each of them take all its multiples
by monomials of total weighted degree at most $14$. Taking as columns
the $395$ monomials of positive weight at most $14$, we obtain a matrix
$M_*$ with $406$ rows. Let $M_*^\sharp$ be the submatrix formed by the
$147$ columns of weight $13$ and $14$; after deleting zero rows it has
$222$ rows. The certificate verifies these dimensions and the ranks
\[
  \operatorname{rank}_{\mathbb F_p}M_*=373\quad(p=1000000007),\qquad
  \operatorname{rank}_{\Q}M_*^\sharp=125 .
\]
The denominators of the entries of $M_*$ are not divisible by $p$, so
by Lemma~\ref{lem:A2-rank} the rank over $\mathbb F_p$ is a lower bound
for the rank over $\Q$. The second rank is the exact rank of the integer
matrix obtained by clearing denominators. Hence the row space of $M_*$
over $\Q$ has dimension at least $373$, its projection to the
high-weight columns has dimension at most $125$, and the subspace of
rows supported on the low-weight columns has dimension at least
$373-125=248$, which is the number $395-147$ of low-weight columns.
Every unit vector of a low-weight column therefore lies in the row
space; in particular $\mathfrak a$ is a $\Q$-linear combination of
monomial multiples of the eight polynomials, which vanish. Thus
$\mathfrak a=0$, contradicting $a\neq0$. The resonant branch is
excluded, and the proposition is proved.
\end{proof}

\subsection{Nonzero curvature at finite-time points}\label{sec:E3}

In this subsection the identities used are the axis equations together
with transverse compatibility conditions of the open tube, such as
$K\mathcal H=0$, regarded as identities in the function field generated
by an analytic arc. The local argument applies at every point of
$\mathbb L$ that is not a zero of the derivation, where $e$ may have a
pole; it only requires the states to have Puiseux expansions in a local
time $s$ with $e=d/ds$. A prime denotes $d/ds$.

\begin{proposition}\label{prop:E3-nonzero}
In the setting of Section~\ref{sec:E1}, let a finite-time point be given
at which $f\to f_0\neq0$. Then $m$ is bounded there. In particular
$G_*=-mf/a$ and $W=(1+G_*^2)/f$ have no pole, and the metric is
regular.
\end{proposition}

\begin{proof}
The leading coefficients, top-weight parts and linearisations quoted
in this proof, including the values $240$ and $6930/19$ in Steps~3
and~4, are verified in exact arithmetic by
certificate~\cert{sec08_stationary/sec08_03_nonzero_curvature}.

\emph{Step 1: leading terms.} Suppose $m$ has a pole. Write
$n=f/a\to\iu R$ with $R\neq0$ and $G_*=-mn\sim\iu gs^{\omega}$ with
$\omega<0$, and substitute \eqref{eq:E2-jy} into $\mathcal P$ and
$\mathcal H$. If
$\omega<-1$, resp.\ $-1<\omega<0$, the leading coefficient of
$\mathcal P$ is $g^6/(16R^4)$, resp.\
$\frac14g^2\omega^2(\omega-1)(2\omega-3)$, which is nonzero. If
$\omega=-1$, the leading coefficients of $\mathcal P$ and $\mathcal H$
are
\[
  \frac{g^2(g-R)^2(40R^2-23Rg+g^2)}{16R^4},\qquad
  \frac{\iu g^3(g-R)^3(40R^2+8Rg+g^2)}{16R^5};
\]
the two quadratic factors differ by $31Rg\neq0$, so they cannot both
vanish, and $g=R$. Then $m=-G_*/n\sim-(g/R)s^{-1}=-s^{-1}$, and
\eqref{eq:E2-jy} gives $j\sim-G_*/n\sim-s^{-1}$; in the expression for
$2y$ the terms $-G_*^2/n\sim-\iu g^2/(Rs^2)$ and $-G_*'\sim\iu g/s^2$
cancel because $g=R$, and the other terms are $o(s^{-2})$, so
$y=o(s^{-2})$. If $y\sim Vs^{-d}$ with
$1<d<2$, then $[s^{-2d-2}]\mathcal P=-\frac12V^2(d-1)(4d+1)\neq0$.
Hence $y=O(s^{-1})$, and we put $V=\lim sy$, possibly zero. Since
$[s^{-5}]\mathcal H=9V(V^2+1)$, after changing the sign of $\iu$ only
$V=0$ and $V=\iu$ remain.

\emph{Step 2: transverse derivatives and weight bounds.} The proof uses
the identity $K\mathcal H=0$. It is a consequence of the flatness of the
Euclidean connection on the open tube and of the commutation relations;
the derivative is taken on the open tube and only afterwards restricted
to the axis. Here $K=[e,F]/a$, and the basic coefficients and all their
$e,F,K$ derivatives are basic, hence constant on the axis. No transverse
derivation of the axis function field is needed. The required pole
terms can be computed from the axis polynomial $\mathcal H$ alone, as
follows.

On the open tube give $m,j,y$ weight $1$, and $f,n,r$, their inverses
and the basic functions weight $0$. The derivation $e$ raises the weight
by at most $1$, and \eqref{eq:D1-connection}--\eqref{eq:D1-Um} give
the following upper bounds:
\begin{center}
\small
\begin{tabular}{@{}c|cccccc@{}}
 & $L,t,p_*$ & $X,Y$ & $Fr,Fm$ & $Ur,Um$ & $Uj,Uy$ &
 $FL,Ft,UL,Ut$\\ \hline
weight $\le$ & $2$ & $3$ & $2,2$ & $2,3$ & $3$ & $4$
\end{tabular}
\end{center}
For instance, $Fr=r(I-2t)$ and $Fm=m(I+i)+r(L-p_*)-ah$ have weight at
most $2$, and so has $Ur=-ah-e^2q-q\,eG+mI-2rp_*$. On basic functions
$U=fK+nmF$ raises the weight by at most $1$, while $F$ maps basic
functions to basic functions. The last column is obtained from
$[e,F]$ and $[e,U]$ applied to $j$ and $y$; for example
\[
\begin{gathered}
  FL=eX-r\,Uj+mX+F(j^2-z^2+2ry),\\
  UL=e(Uj)+f\,ej-(2j-m-G)\,Uj-(2y-r)X+U(j^2-z^2+2ry),
\end{gathered}
\]
with $z=y+q/2$, $Fq$ basic and $Uq$ of weight at most $1$; all terms
have weight at most $4$, and $ey=-t-2(z-r)j-rG-\frac12eq$ gives the
same bound for $Ft$ and $Ut$. In \eqref{eq:D1-Um}, after substituting
\eqref{eq:D1-flatness} and \eqref{eq:D1-eLt}, the variables $X,Y$
cancel (Lemma~\ref{lem:D1-flatness}), so $Um$ contains neither $X$ nor
$Y$ and $F(Um)$ has weight at most $5$. Hence, by the
definition~\eqref{eq:D1-defects} of $8\mathcal H=\mathcal B_{FU}m
=F(Um)-U(Fm)-fq\,em-(2t+i)\,Um-(L-p_*)\,Fm$, $\mathcal H$ has weight at
most $5$ on the open tube, and this bound is not raised when
$L,t,X,Y,em,ef$ and the needed derivatives are eliminated by the
open-tube formulas.

Consequently the difference between the open-tube expression and the
polynomial written with the axis formulas only is a sum of terms each
containing a basic factor that vanishes on the axis, of weight at most
$5$: one first eliminates identities valid on the tube, such as $rn=1$,
and then replaces the basic coefficients one by one by their values on
the axis. If $K$ is applied to such a term and the result is restricted
to the axis, only the part in which $K$ falls on the vanishing factor
survives, and it still has weight at most $5$. Concretely, give
$e^kj,e^ky$ the weight $k+1$; eliminating $em,er$ on the tube by
\eqref{eq:D1-derivatives} produces, compared with the axis formulas, only the
additional terms $m(A-G)$ and $rA$, and for the derivatives of $P,Q$
of Section~\ref{sec:E2} only $m(A-G)\pm\iu rA$; further $e$-derivatives
of a basic factor vanishing on the axis are again of this kind. Since
$m,j,y=O(s^{-1})$ on the axis, the discarded terms do not affect the
pole terms of order $s^{-6}$ or higher in $K\mathcal H$, and computing
these terms with the axis elimination formulas introduces no unknown
quantities.

By a \emph{transverse variation} of a function we mean its derivative
along a vector field transverse to $\gamma$ (here $F$, $K$ or $U$; in
Sections~\ref{sec:E5}--\ref{sec:E10} also multiples of $F$ and $U$ by
functions, such as $f^{-1/2}F$ and $U/f$), computed on the open tube and
then restricted to $\gamma$. The transverse variations needed
are obtained from the following axis identities, which follow from
$U=fK+nmF$ \eqref{eq:D1-scalars}, from \eqref{eq:D1-derivatives}, from
Lemma~\ref{lem:D1-flatness} and from the values on $\gamma$ in
Lemma~\ref{lem:D1-axis-values}:
\begin{equation}\label{eq:E3-variations}
\begin{aligned}
  Uj&=-Y-2jL+2yt, & Uy&=X-2yL-2jt+f\bigl(q-\tfrac12Kq\bigr)-a,\\
  Fm&=mI+r(L-p_*)-ah, & Um&=-(f+4\Delta_*)'-2m\Delta_*-Fr,\\
  Fr&=r(I-2t), & \frac{Kf}f&=\frac{2p_*}f-\frac{2mt}a,\qquad
  K=\frac1fU-\frac maF .
\end{aligned}
\end{equation}
For instance, the formula for $Uy$ is the last line of
\eqref{eq:D1-flatness} with $G=i=0$, $FG=a$ and $Uq=f\,Kq+nm\,Fq=f\,Kq$ on
$\gamma$, and the formula for $Kf/f$ follows from $K=U/f-(m/a)F$,
$Uf=2fp_*$ and $Ff=2ft$. Here $Fj=X$ and $Fy=Y$ are computed by the
substitution formulas~\eqref{eq:D1-on-axis}. For $e^kj$, $e^ky$ and
their linear combinations we use the brackets~\eqref{eq:D1-brackets} in
the form
\begin{equation}\label{eq:E3-commutators}
  [F,e]=-aK,\qquad [K,e]=e-cF+GK .
\end{equation}
These formulas reduce transverse first derivatives, order by order, to
axis states and their $e$-derivatives. Hence the transverse
compatibility conditions, which vanish on the original analytic arc,
become identities in the axis function field after these
substitutions, and they still vanish on the Puiseux expansions under
consideration.

\emph{Step 3: $V=0$.} Then
\[
  L\sim2s^{-2},\qquad t=o(s^{-2}),\qquad X=o(s^{-3}),\qquad
  Y\sim-6s^{-3},
\]
and \eqref{eq:E3-variations} gives
\[
  Ky\sim-\frac6{as^4},\qquad Kj=o(s^{-4}),\qquad Km=O(s^{-3}),\qquad
  Kf=o(s^{-3}).
\]
For $T=j,y$, \eqref{eq:E3-commutators} gives
\[
  Fe^kT=O(s^{-3-k}),\qquad Ke^kT=e^k(KT)+o(s^{-4-k}),
\]
by simultaneous induction on $k$, since commuting $K$ with $e$ produces
$Fe^{k-1}T$, which is only $O(s^{-2-k})$. In particular
$Ke^ky=e^k(Ky)+o(s^{-4-k})\sim-\frac6a(-4)^{\underline k}s^{-4-k}$, with
the falling factorial $(-4)^{\underline k}$, while the variations of
$m$, $j$, $f$ and their derivatives are of lower order. Therefore
$[s^{-8}]K\mathcal H$ comes only from the variation of the weight-$5$
part $\mathcal H_5$ of $\mathcal H$ in the derivatives $e^ky$. Linearise
$\mathcal H_5$ in the variables $e^ky$ ($k\ge0$) at the leading values
$j=-1/s$, $y=0$, $m=-1/s$ (with the corresponding derivatives), in the
direction $e^ky\mapsto(-4)^{\underline k}s^{-4-k}$; the result is
$240\,s^{-8}$. Multiplying by the leading coefficient $-6/a$ of $Ky$
gives
\[
  [s^{-8}]K\mathcal H=-\frac{1440}a\neq0 ,
\]
a contradiction.

\emph{Step 4: $V=\iu$.} Put
\[
\begin{gathered}
  P=m+\iu r,\qquad Q=m-\iu r,\qquad \chi_\pm=j\pm\iu y,\qquad
  b_I=q^2-4\iu I,\\
  \rho=(P-Q)^{-1}=\frac f{2\iu a},\qquad \rho_0=\lim\rho,\qquad
  w_0=\iu a\rho_0=\frac{f_0}2 .
\end{gathered}
\]
Since $r$ is bounded, $m\sim-1/s$, $j\sim-1/s$ and $\iu y\sim\iu V/s
=-1/s$, we have $P\sim-1/s$, $\chi_+\sim-2/s$, $\chi_-=o(s^{-1})$; and
$\rho_0\neq0$ because $f_0\neq0$. We use the complex polynomials of
Section~\ref{sec:E2}, Step~2, eliminate $Q=P-1/\rho$, and give $P$ and
$\chi_+$ weight $1$ and $\rho$ weight $0$. If $\chi_-\sim Es^{\lambda}$
with $-1<\lambda<1$, give $\chi_-$ the weight $-\lambda$; on this
interval of weights the terms of top weight are those of top weight at
both endpoints, and the certificate verifies that this set is nonempty.
Then $[s^{\lambda-3}]\mathcal P=\frac12E(\lambda+1)(2\lambda-3)\neq0$.
Hence
$\chi_-=Es+o(s)$, where $E=0$ is allowed. Giving $\chi_-$ the weight
$-1$, the expressions $\mathcal P,\mathcal H,\mathcal C_U$ have weights
at most $2,3,4$. Their terms of top weight give, after removing nonzero
numerical factors,
\[
  b_I+(2h-4)w_0+8E=0,\qquad 5b_I-10w_0-128E=0,\qquad
  29b_I-(6h+28)w_0-980E=0,
\]
whose unique solution is
\begin{equation}\label{eq:E3-solution}
  b_I=\frac{370}{57}w_0,\qquad E=\frac{10}{57}w_0,\qquad
  h=-\frac{37}{19}.
\end{equation}
The substitution formulas give
\[
  L\sim3s^{-2},\qquad t\sim3\iu s^{-2},\qquad X\sim-9\iu s^{-3},\qquad
  Y\sim-9s^{-3}.
\]
The first term of $F\chi_-$ that does not cancel must be computed
separately. Combining the axis equations gives
\[
\begin{aligned}
  L+\iu t&=\chi_-'+\chi_-^2-(\iu q-P+Q)\chi_--\tfrac14q^2,\\
  Y+\iu X&=(L+\iu t)'+(2P-Q)(L+\iu t)-(P-Q)\bigl(2\chi_+\chi_--\tfrac12q^2
  \bigr)+fj+\iu QI-\iu a(h+2),
\end{aligned}
\]
hence $F\chi_-=X-\iu Y=-\iu(Y+\iu X)=\iu\bigl(E-\frac14b_I+2w_0\bigr)
s^{-1}+o(s^{-1})$. By \eqref{eq:E3-variations},
\[
  U\chi_-=-(Y+\iu X)-2\chi_-(L-\iu t)-\iu\bigl(f(q-\tfrac12Kq)-a\bigr)
  =O(s^{-1}).
\]
Consequently
\begin{equation}\label{eq:E3-Kvariations}
  K\chi_+\sim-\frac{18\iu}{as^4},\qquad
  K\chi_-\sim\frac{\iu(E-\frac14b_I+2w_0)}{as^2},\qquad
  K\rho\sim\frac{6\iu\rho_0}{as^3},\qquad KP=O(s^{-3}).
\end{equation}
The last bound uses the formulas for $Fr,Fm,Um$ and
$Kr=-r\,Kf/f+r\,Ka/a$. Thus $K$ raises the weight of
$\chi_+,\chi_-,\rho$ by at most $3$ and that of $P$ by at most $2$.

For $T=\chi_+$, resp.\ $T=\chi_-$, put $\beta_T=1$, resp.\
$\beta_T=-1$. Then \eqref{eq:E3-commutators} and
$FT=O(s^{-\beta_T-2})$ give
\[
  Fe^kT=O(s^{-\beta_T-2-k}),\qquad
  Ke^kT=e^k(KT)+o(s^{-\beta_T-3-k}),
\]
by the same induction, since the pole order of $Fe^{k-1}T$ is two less
than the top order sought in the second relation. Therefore the pole
term of order $6$ of $K\mathcal H$ comes only from the variation of the
weight-$3$ part of $\mathcal H$ along \eqref{eq:E3-Kvariations}. Let
$\alpha_+,\alpha_-,\alpha_\rho$ be the leading coefficients of
$K\chi_+,K\chi_-,K\rho$, and let the variations of the columns of
derivatives of $\chi_+$ and $\chi_-$ be $\alpha_+(-4)^{\underline k}$
and $\alpha_-(-2)^{\underline k}$. Then
\[
  [s^{-6}]K\mathcal H=-\frac{\iu}{16}\bigl(-48w_0\alpha_+-2316E\alpha_+
  +21b_I\alpha_++40\iu a\alpha_\rho-232\alpha_-\bigr)
  =\frac{6930\,w_0}{19\,a}\neq0,
\]
where the last equality uses \eqref{eq:E3-solution},
\eqref{eq:E3-Kvariations} and $\alpha_\rho=6\iu\rho_0/a=6w_0/a^2$. This
contradiction proves the proposition.
\end{proof}

\begin{proof}[Proof of Proposition~\ref{prop:E1-bounded}]
Let a point be given at which $f$ is bounded. If it is a zero of the
derivation, the metric is regular by Lemma~\ref{lem:E1-zero}. If it is a
finite-time point, the metric is regular by
Proposition~\ref{prop:E2-zero} when $f\to0$, and by
Proposition~\ref{prop:E3-nonzero} when $f$ has a nonzero limit. Thus
$f,G_*,W$ are bounded, and Lemma~\ref{lem:E1-regular} gives the
boundedness of $ef,eG_*,eW$ and $S$.
\end{proof}

By Proposition~\ref{prop:E1-bounded}, it remains to examine the poles of
$f$: the moving poles in Section~\ref{sec:E4}, and the stationary poles
in Section~\ref{sec:E5} for the rank-one case and in
Sections~\ref{sec:E6}--\ref{sec:E10} for the full-rank case.

\subsection{Poles of the curvature at finite time}\label{sec:E4}

\begin{proposition}[Moving poles]\label{prop:E4-moving-pole}
In the setting of Section~\ref{sec:E1}, let a moving pole of $\mathbb L$
(Definition~\ref{def:E1-points}) be given, and let $s$ be the local time
at it, so that $es=1$ and $s=0$ at the point. Then the expansions of
$f$, $m$ and $y$ in $s$ contain only integral powers of $s$, that is,
they are Laurent series in $s$, and
\begin{equation}\label{eq:E4-normal-form}
\begin{gathered}
  f=-4s^{-2}+O(1),\qquad m=m_0-m_0^2s+O(s^2),\qquad 2m_0^2=ac,
  \qquad y=O(1),\\
  \res_{s=0}\Bigl(\frac{mf}a\,ds\Bigr)=2c .
\end{gathered}
\end{equation}
If $ac<0$, then moreover $I=0$ and $Kc=\frac12(9+3h)c$. If $c=0$,
then $Kc=0$.
\end{proposition}

By Lemma~\ref{lem:A2-branches}(a), these Laurent series converge on a
punctured disc around $s=0$.

\parhead{Local notation for Section~\ref{sec:E4}}
We write $d_0=e\log\sqrt f=e\log\kappa$, which equals $j-m$ by
\eqref{eq:D1-connection}, so that $j=d_0+m$. The pole of $f$ is
written $f\sim Es^{-2\zeta}$ with $E\neq0$ and $\zeta>0$, so that
$d_0\sim-\zeta/s$; the letters $E,\zeta,V,d$ and the coefficients
introduced below are local to this subsection.

\parhead{Computing transverse variations}
We use $d_0,m,y,f$ and $e^kd_0,e^ky$ as variables and eliminate $em$
and $ef$. On the open tube,
\begin{equation}\label{eq:E4-tube}
\begin{aligned}
  em&=(A-G)m+m^2+2ry-r^2-ac,\qquad ef=2d_0f,\\
  L&=ej+j^2-z^2+2ry,\qquad t=-ez-2(z-r)j-rG,\\
  p_*&=eG+G^2-2Gj+f+2\bigl(j^2+y^2-\tfrac14q^2\bigr)-L,\\
  Fm&=m(I+i)+r(L-p_*)-ah,\qquad Ff=2ft,\\
  X&=Fj=et+Fm-rp_*+mt,\\
  Y&=Fy=eL-\tfrac12Fq+rI-3rt-ri+mL+fj,\\
  \frac{Kf}f&=\frac{2p_*}f-\frac{2mt}a,\qquad
  Km=\frac{Um}f-\frac{m\,Fm}a,\qquad Ky=\frac{Uy}f-\frac{mY}a,
\end{aligned}
\end{equation}
and $Uj,Uy,Um$ are eliminated by \eqref{eq:D1-flatness} and
\eqref{eq:D1-Um}. These formulas are taken from \eqref{eq:D1-derivatives},
\eqref{eq:D1-flatness} and \eqref{eq:D1-eLt}, with $ef=2f\,e\log\kappa$,
$Ff=2ft$ and $K=U/f-(m/a)F$; for instance $X=et+Fm-rp_*+mt$ is the
second identity of \eqref{eq:D1-eLt} combined with the formula for
$Fm$. Any finite sequence of $F$- and $K$-variations is first commuted
by means of
\begin{equation}\label{eq:E4-commutators}
  [F,e]=-aK,\qquad [K,e]=e-cF+GK,
\end{equation}
which is \eqref{eq:E3-commutators}, and then restricted to the axis;
the result is a rational expression in
these axis functions and the basic constants, whose denominators are
products of powers of $a$ and $f$. This computation is valid at every
point of the real arc $I_S$, so the resulting identities between axis
states hold in $\mathbb L$ and hence at every point of $\mathbb L$ (see
the standing assumptions of Section~\ref{sec:nondeg-reduction}); in
particular these variations may be applied to
$\mathcal P=\mathcal H=0$.

\parhead{Weights}
Put $\operatorname{wt}(e)=1$, $\operatorname{wt}(f)=2\zeta$,
$\operatorname{wt}(r)=-2\zeta$, give the basic functions weight $0$,
$m$ and $d_0$ weight $1$, and $y$ weight $d=\max(1,\zeta)$. A weight is
an admissible upper bound for a pole order. By \eqref{eq:E4-tube} and
\eqref{eq:D1-derivatives}--\eqref{eq:D1-Um}, termwise inspection gives the
following upper bounds, where $\mathcal P,\mathcal H$ are the open-tube
identities:
\begin{center}
\small
\begin{tabular}{@{}c|cccccccccc@{}}
 & $L,p_*$ & $t$ & $X$ & $Y$ & $Fm$ & $Uj$ & $Uy$ & $Um$ &
 $\mathcal P$ & $\mathcal H$\\ \hline
$\zeta\ge1$ & $2\zeta$ & $\zeta+1$ & $\zeta+2$ & $2\zeta+1$ & $1$ &
 $2\zeta+1$ & $3\zeta$ & $2\zeta+1$ & $2\zeta+2$ & $3\zeta+2$\\
$0<\zeta\le1$ & $2$ & $2$ & $3$ & $3$ & $\max(1,2-2\zeta)$ & $3$ & $3$
 & $3$ & $4$ & $5$
\end{tabular}
\end{center}
To check the entry for $\mathcal H$, eliminate $ep_*$ in $Um$ by
\eqref{eq:E4-tube}, so that $Y$ cancels, then compute $FL,Ft$ from
$[e,F](j,y)$ and $UL,Ut$ from $[e,U](j,y)$. For $\zeta\ge1$ the weights
of $FL,Ft,UL,Ut$ are at most $3\zeta+1$, $2\zeta+2$, $4\zeta$,
$3\zeta+1$; for $\zeta\le1$ they are all at most $4$. Here $U$ acts on
basic functions as $U=f(K+mF/a)$. Hence, for a term containing a basic
factor that vanishes on the axis, if the variation falls on that
factor, the weight is at most the bound in the last two columns.
Whenever below the target order of a variation exceeds this bound, the
variation of top order may be computed directly from the nonzero terms
of the axis polynomials $\mathcal P,\mathcal H$. For repeated
variations one counts with the Leibniz rule; if the first variation
falls on a basic factor, the corresponding increase of order is lost.

For $\zeta\ge1$, an $F$-variation raises the weight by at most
$\zeta+1$, a $K$-variation by at most $\zeta+2$, while $Km$ has weight
at most $2$. For $e^kd_0$ and $e^ky$ this follows by induction from
\eqref{eq:E4-commutators}, since commuting with $[K,e]$ strictly lowers
the weight; commuting with $[F,e]$ may preserve it, and these terms are
kept. In particular, for $\zeta=1$ the $K$-variation of top order
commutes with $e$, and the top-order $K$-variations of basic functions
and of $m$ vanish. The homogeneous part of weight $5$ of $\mathcal H$
does not involve basic functions; this can also be seen from the
formula~\eqref{eq:D1-defects} for $8\mathcal H=\mathcal B_{FU}m$: the
top terms of $F(Um)$ involve only $f,m,d_0,y$ and their
$e$-derivatives, $U(Fm)$, $fq\,em$ and $(L-p_*)Fm$ have weight less than
$5$, and of $(2t+i)Um$ only $2t\,Um$ contributes.

\begin{proof}[Proof of Proposition~\ref{prop:E4-moving-pole}]
The coefficients quoted in this proof are verified by
certificate~\cert{sec08_stationary/sec08_04_curvature_poles}; the facts
verified are listed after the proof.

\emph{Step 1: the pole order of $y$.} We first exclude $y\sim Vs^{-d}$
with $d>\max(1,\zeta)$. On the axis $em=m^2+\mathcal F_R$ with
$\mathcal F_R=2ry-r^2-ac$, where $r=a/f\sim(a/E)s^{2\zeta}$, so that
$2ry\sim(2aV/E)s^{2\zeta-d}$. Write $\bar m=\lim sm$ when this limit
exists.

\emph{Case 1: $d<2\zeta+2$.} Then $\mathcal F_R=o(s^{-2})$. A pole of
$m$ of order larger than $1$ cannot be balanced in
$em=m^2+\mathcal F_R$, since $m^2$ would have a larger pole order than
$em$ and $\mathcal F_R$; a pole of order exactly $1$ gives
$-\bar m=\bar m^2$; otherwise $sm\to0$. Hence
$\bar m\in\{0,-1\}$. Take the coefficients of the orders $2d+2$ and
$3d+2$ of $\mathcal P$ and $\mathcal H$. If $\bar m=0$, the coefficient
in $\mathcal P$ is $dV^2(2\zeta-2d-1)$, which is nonzero because
$d>\zeta$. If $\bar m=-1$, the two coefficients are
\[
  \tfrac12V^2(4d+1)(\zeta-d+1),\qquad
  -\tfrac12V^3(8\zeta d+2\zeta-8d^2-7d-3);
\]
the first forces $d=\zeta+1$, and then the second equals
$\frac12V^3(13\zeta+18)\neq0$.

\emph{Case 2: $d=2\zeta+2$.} Then $\mathcal F_R\sim(2aV/E)s^{-2}$; a
pole of $m$ of order other than $1$ cannot balance
$em=m^2+\mathcal F_R$, so $sm\to\bar m$ with
$\bar m(\bar m+1)=-2aV/E\neq0$. Substituting into the same two orders
and removing nonzero factors gives
\[
  16\zeta^2+22\zeta\bar m+56\zeta+\bar m^2+23\bar m+40=0,\qquad
  16\zeta^2-4\zeta\bar m+56\zeta+\bar m^2-8\bar m+40=0 ;
\]
the difference is $(26\zeta+31)\bar m=0$, contradicting $\bar m\neq0$.

\emph{Case 3: $d>2\zeta+2$.} Then the term $\mathcal F_R$ dominates
$s^{-2}$, and only $m\sim m_cs^{-(d-2\zeta)/2}$ with $m_c^2=-2aV/E$ is
possible. Then the coefficient of order $3d-2\zeta$ of $\mathcal P$ is
$aV^3/(2E)\neq0$.

Hence $y=O(s^{-\max(1,\zeta)})$; we put $d=\max(1,\zeta)$ and
$V=\lim s^dy$, possibly zero. Then
$2ry=o(s^{-2})$, and the argument of the first case shows again
$\bar m\in\{0,-1\}$. If $\bar m=0$ and $\zeta\ge1$, then $\mathcal F_R$
is bounded, and a pole of $m$ of order less than one cannot be balanced
in $em=m^2+\mathcal F_R$; so $m$ is bounded ($m\equiv0$ is included).

\emph{Step 2: $\zeta>1$.} If $\bar m=0$, the coefficients of the orders
$2\zeta+2$ and $3\zeta+2$ of $\mathcal P$ and $\mathcal H$ are
\[
  -\tfrac14\zeta(E+4V^2),\qquad -\tfrac14\zeta V(9E\zeta+E-8V^2);
\]
if the first vanishes, then $V\neq0$ and the second equals
$\frac14\zeta V^3(36\zeta+12)\neq0$. If $\bar m=-1$, they give
\begin{equation}\label{eq:E4-big-zeta}
  (4\zeta+2-h)E+(16\zeta+4)V^2=0,\qquad
  V\bigl((9\zeta^2+14\zeta+6)E-(10\zeta+6)V^2\bigr)=0 .
\end{equation}
By \eqref{eq:E4-tube}, the coefficients of $aKf/f$ and $aKy$ of the
orders $\zeta+2$ and $2\zeta+2$ are $2(3\zeta+2)V$ and
$(2\zeta+1)V^2-(\zeta+1)E$. The coefficient of order $4\zeta+4$ of
$aK\mathcal H$ is $\frac12E^2(4\zeta^3+9\zeta^2+6\zeta+1)\neq0$ if
$V=0$; if $V\neq0$, eliminating $E$ by the second equation of
\eqref{eq:E4-big-zeta}, it is
\[
  -\frac{3V^4(\zeta+2)(3\zeta+2)(320\zeta^4+1076\zeta^3+1367\zeta^2
  +780\zeta+168)}{2(9\zeta^2+14\zeta+6)^2}\neq0 .
\]
Both cases are impossible.

\emph{Step 3: $0<\zeta<1$.} Here $d=1$. The coefficient of order $4$ of
$\mathcal P$ is $(2\zeta-3)(\zeta^2+V^2)$ if $\bar m=0$ and
$\frac52\zeta\bigl((\zeta+1)^2+V^2\bigr)$ if $\bar m=-1$, so in both
cases $V^2=-(\zeta-\bar m)^2$. Since $j=d_0+m\sim-(\zeta-\bar m)/s$ and
$y\sim V/s$, it follows that $y\sim\pm\iu j$. Choosing the
sign of $\iu$ we may assume that
\[
  \hat\chi=y-\iu j=o(s^{-1}),\qquad\text{and we put}\qquad
  \delta=2-2\zeta ;
\]
$\iu$ is fixed in this way until the end of Step~3. (In terms of
Section~\ref{sec:E1}, $\hat\chi=-\iu\chi_+$.) Substitute $y=\hat\chi+\iu
j$ into the axis polynomials $\mathcal P,\mathcal H$, and
$e^ky=e^k\hat\chi+\iu e^kj$. If the leading term of $s\hat\chi$ is
$\iu R_\chi s^{\lambda}$ with $\lambda>0$, then in $s^4\mathcal P$ and
$s^5\mathcal H$ all terms containing $\hat\chi$ are $O(s^{\lambda})$, and
only the terms linear in $\hat\chi$ attain this order; the terms free of
$\hat\chi$ are $O(s^{\delta})$, and only the terms linear in $f$ attain
this order. The coefficient of $R_\chi s^{\lambda}$ in $s^4\mathcal P$
is
\[
  -\zeta(\lambda-2)(2\zeta+\lambda-3)\quad(\bar m=0),\qquad
  -\tfrac12(\zeta+1)(2\zeta+\lambda)(2\lambda-5)\quad(\bar m=-1),
\]
which is nonzero for $0<\lambda<\delta$. Hence
$\hat\chi=\iu d_*Es^{\delta-1}+o(s^{\delta-1})$, where $d_*=0$ is
allowed. Take the coefficients of $s^{\delta}$ in $s^4\mathcal P$ and
$s^5\mathcal H$ and divide by $E$. For $\bar m=0$ this gives
\[
  -2\zeta^2d_*-\tfrac14\zeta=0,\qquad
  4\iu\zeta(4\zeta^3-4\zeta-1)d_*+\tfrac{\iu}2\zeta(4\zeta^2+2\zeta-1)=0,
\]
two linear equations for $d_*$ which are inconsistent, the determinant
of their coefficients (including the constant terms) being
$-\iu\zeta^2(\zeta+1)(2\zeta+1)\neq0$. For $\bar m=-1$ they give
\[
  d_*=-\frac{8\zeta^2+16\zeta+5}{32(\zeta+1)(2\zeta^2+\zeta-4)},\qquad
  h=-\frac{40\zeta^2+92\zeta+37}{4(2\zeta^2+\zeta-4)},
\]
the determinant of the two equations with respect to $(d_*,h)$ being
$\iu(\zeta+1)^2(2\zeta^2+\zeta-4)\neq0$.

In the case $\bar m=-1$ we take the $aK$-variation of $\mathcal H$; in
order to retain the information left after the cancellation of the top
terms it is convenient to vary $\hat\chi$ directly. On the axis
\[
\begin{aligned}
  L-\iu t&=\iu e\hat\chi-\bigl(\hat\chi+\tfrac12q\bigr)^2+2r\hat\chi,\\
  F\hat\chi&=(e+m)(L-\iu t)+fj+rI-3\iu r(L-\iu t)+2\iu r(f+2\Delta_*)
    -\iu mI+\iu ah,\\
  U\hat\chi&=\iu F\hat\chi-2\hat\chi(L+\iu t)+f\bigl(q-\tfrac12Kq\bigr)
    -a,
\end{aligned}
\]
obtained by combining \eqref{eq:E4-tube} with \eqref{eq:D1-flatness}.
Since $\Delta_*=O(s^{-2\zeta})$, this gives
\[
\begin{aligned}
  \frac{aKf}f&\sim c_fs^{-3},\qquad c_f=-2\iu(\zeta+1)(2\zeta+3),\\
  aK\hat\chi&=\Xi Es^{\delta-4}+o(s^{\delta-4}),\qquad
  \Xi=-(\zeta+1)-d_*(\delta-1)(\delta-3),\\
  aKm&=o(s^{-4}).
\end{aligned}
\]
Here $F\hat\chi=O(s^{\delta-3})$ and $Fd_0=O(s^{-3})$, so by
\eqref{eq:E4-commutators} the top-order part of $aK$ acting on
$e^k\hat\chi$ and $e^kd_0$ may be commuted to the right of $e^k$. If $aK$
falls on a basic function, the order is at most $5$ by the bound for
$\mathcal H$ in the table above, which is less than the target order
$8-\delta$. Hence the coefficient of order $8-\delta$ of $aK\mathcal H$
is obtained by linearising the two kinds of terms retained above, the
terms linear in $\hat\chi$ and the terms linear in $f$: substitute to
first order in $\varepsilon$
\[
  f=Es^{-2\zeta}(1+\varepsilon c_fs^{-3}),\quad
  d_0=-\frac\zeta s-\frac32\varepsilon c_fs^{-4},\quad
  m=-\frac1s,\quad
  \hat\chi=\iu d_*Es^{\delta-1}+\varepsilon\Xi Es^{\delta-4},
\]
with the corresponding derivatives for the terms $e^k$. Taking the
coefficient of $\varepsilon$, dividing by $E$ and substituting $d_*$
gives
\[
  \frac{9(2\zeta+3)(2\zeta+5)(4\zeta+7)(8\zeta^2+28\zeta+11)}
  {32(2\zeta^2+\zeta-4)}\neq0 .
\]
Hence $0<\zeta<1$ is impossible.

\emph{Step 4: $\zeta=1$ and $\bar m=-1$; three successive top-order
variations.} The coefficients of order $4$ of $\mathcal P$ and of order
$5$ of $\mathcal H$ give
\begin{equation}\label{eq:E4-leading-one}
  (6-h)E+20V^2+80=0,\qquad V(-29E+16V^2+64)=0 .
\end{equation}
At top order, $aK$ commutes with $e$ and has weight $3$. A formal
variable $w$ records the coefficients of all powers $(aK)^n$:
\[
  \Phi_f(w)=\sum_{n\ge0}\frac{w^n}{n!}\,[s^{-2-3n}](aK)^nf,\qquad
  \Phi_y(w)=\sum_{n\ge0}\frac{w^n}{n!}\,[s^{-1-3n}](aK)^ny ;
\]
only $n\le3$ is needed, and no convergence question arises. From the
action of $e$ on powers of $s$ we put
\[
  \Delta=-1-\frac{3w\Phi_f'}{2\Phi_f},\qquad \Gamma=\Delta-1,\qquad
  T_y=(1-2\Gamma)\Phi_y+3w\Phi_y',\qquad
  \Phi_L=-\Gamma-3w\Gamma'+\Gamma^2-\Phi_y^2 ,
\]
the generating functions of the leading coefficients of
$(aK)^nd_0$, $(aK)^nj$, $(aK)^nt$, $(aK)^nL$; here a prime denotes
$d/dw$. Then \eqref{eq:E4-tube} gives
\begin{equation}\label{eq:E4-generating}
  \Phi_f'=2\Phi_fT_y,\qquad
  \Phi_y'=-3\Phi_L-3w\Phi_L'+\Phi_f\Gamma,\qquad
  \Phi_f(0)=E,\quad \Phi_y(0)=V,
\end{equation}
which determines the coefficients uniquely, order by order. In the top
homogeneous parts of $s^4\mathcal P$ and $s^5\mathcal H$ replace
$f,m,d_0,y$ by $\Phi_f,-1,\Delta,\Phi_y$, and replace $e^kd_0$ by
$[w^n]\Delta$ times $(-1)^k(1+3n)\cdots(k+3n)$, and similarly $e^ky$;
this gives the top coefficients of $(aK)^n\mathcal P$ and
$(aK)^n\mathcal H$ divided by $n!$. For $\mathcal H$ and $n=1,2,3$ they
are
\[
\begin{aligned}
  &\tfrac12\bigl(20E^2-670EV^2-2152E+165V^4-4587V^2-20988\bigr),\\
  &\tfrac V8\bigl(11731E^2-72896EV^2-95240E+10368V^4-1197792V^2
    -4957056\bigr),\\
  &-\tfrac16\bigl(8144E^3-445013E^2V^2-775264E^2+1181126EV^4
    -12297646EV^2-51044400E\\
  &\qquad\quad-110322V^6+31704534V^4+30916728V^2-390666240\bigr).
\end{aligned}
\]
If $V\neq0$, the second equation of \eqref{eq:E4-leading-one} and the
first expression give $E=-57904/3711$, $V^2=-119795/3711$ (the only other
common solution, $E=0$, $V^2=-4$, is excluded by $E\neq0$), and then the
second expression is nonzero. If $V=0$, the first expression gives
$E\in\{-9,583/5\}$, and the third expression vanishes only at $E=-9$;
the first equation of \eqref{eq:E4-leading-one} then gives $h=-26/9$.
Hence only
\begin{equation}\label{eq:E4-candidate}
  V=0,\qquad E=-9,\qquad h=-\frac{26}9
\end{equation}
remains.

\emph{Step 5: the case \eqref{eq:E4-candidate}; next-order
conditions.} In the top homogeneous parts of $s^4\mathcal P$ and
$s^5\mathcal H$ we make the first-order change
\[
  s^2f=-9+\varepsilon\hat fs^{\lambda},\qquad
  sm=-1+\varepsilon\hat ms^{\lambda},\qquad
  sy=\varepsilon\hat ys^{\lambda},\qquad d_0=\frac{ef}{2f},
\]
and denote by $\mathcal P_\lambda$ and $\mathcal H_\lambda$ the
coefficients of $\varepsilon s^\lambda$ in $s^4\mathcal P$ and
$s^5\mathcal H$. They are the linear forms
\begin{equation}\label{eq:E4-indicial}
\begin{aligned}
  \mathcal P_\lambda&=-\tfrac1{72}\bigl((\lambda+2)(8\lambda^2-11\lambda-40)
    \hat f+378\hat m\bigr),\\
  \mathcal H_\lambda&=-\tfrac14(\lambda-5)(8\lambda^2-59\lambda+65)\hat y ;
\end{aligned}
\end{equation}
for a given value of $\lambda$, for instance $\lambda=0,-1,-3,-5$, we
write $\mathcal H_0,\mathcal H_{-1},\mathcal H_{-3},\mathcal H_{-5}$, and
similarly for $\mathcal P$. Here the \emph{relative order} (or relative
exponent) of a change of $f$, $m$ or $y$ is the exponent of the
corresponding change of $s^2f$, $sm$, $sy$, and its \emph{relative pole
order} is minus this exponent; a term of relative order $k$ of
$\mathcal P$, resp.\ $\mathcal H$, is its coefficient of $s^{-4+k}$,
resp.\ $s^{-5+k}$. The forms \eqref{eq:E4-indicial} may be used
whenever the change comes from $K$, $\lambda<0$, the
relative pole orders of all changes of the states are at most
$-\lambda$, and the commutator terms produced by
\eqref{eq:E4-commutators} lie below the order considered. For $K^2$ one
must in addition check the order of the products of two first-order
changes. For $K$ acting on $d_0$ we use
$Kd_0=\frac12e(Kf/f)+[K,e]\log\sqrt f$.

\emph{Commutation estimates.} At two places below $K^2\mathcal H$ is
used after the main terms have become small; we give the common
estimates. Let $[v]$ denote an upper bound for the pole order of $v$,
so that $[v]\le k'$ means $v=O(s^{-k'})$, at the point under
consideration. Let $\delta_0\in\{1,2\}$ and $\delta_1=2\delta_0+1$.
Give $d_0,y,f,r,m$ the weights $1,1,2,-2,1$, and assume that $K$ raises
them by at most $\delta_0$; by \eqref{eq:E4-tube} and
\eqref{eq:E4-commutators}, $F$ raises them by at most $2$. Then
\[
  [Ke^kv]\le1+k+\delta_0,\qquad [Fe^kv]\le3+k\qquad(v=d_0,y),
\]
since by induction the terms from $[K,e]$ contribute at most $k+2$ and
those from $[F,e]$ at most $k+\delta_0$. (When $\delta_0=1$ and the
limit coefficient of $\mathcal P$ is computed, a sharper upper bound
for the pole orders of $F$-derivatives is used below.) Assume further
$[K^2v]\le1+\delta_1$. Then
\[
  [F^2e^kv]\le5+k,\qquad [KFe^kv],\ [FKe^kv]\le3+k+\delta_0,\qquad
  K^2e^kv=e^kK^2v+O(s^{-k-\delta_1}).
\]
For $k=0$, $Fd_0=et-rp_*+mt$ and $Fy=Y$ are open-tube expressions of
weight at most $3$, and the bounds for single variations give those for
$F^2v$ and $KFv$; $FKv$ is then obtained from
\eqref{eq:D1-brackets}. For the induction let $v_{k-1}=e^{k-1}v$ and
use
\[
\begin{aligned}
  F^2ev_{k-1}&=eF^2v_{k-1}-aKFv_{k-1}-(Fa)Kv_{k-1}-aFKv_{k-1},\\
  KFev_{k-1}&=eKFv_{k-1}+[K,e]Fv_{k-1}-(Ka)Kv_{k-1}-aK^2v_{k-1},\\
  K^2ev_{k-1}&=eK^2v_{k-1}+[K,e]Kv_{k-1}+Kev_{k-1}-(Kc)Fv_{k-1}
    -cKFv_{k-1}\\
  &\qquad+(KG)Kv_{k-1}+GK^2v_{k-1},
\end{aligned}
\]
and obtain $FKev_{k-1}$ from $KFev_{k-1}$ and $[F,K]$. With the bounds
of the previous level and $G=KG=0$ on the axis, the commutator terms in
the last line have order at most $k+2+\delta_0\le k+\delta_1$, which
proves the claim. Consequently, if $K^2f/f$ and $K^2m$ have relative
pole order less than $\delta_1$ and $K^2y$ has relative pole order at
most $\delta_1$, then at order $5+\delta_1$ of $K^2\mathcal H$ only the
$\hat y$-term of \eqref{eq:E4-indicial} is needed. Here $K^2d_0$ also
has relative pole order less than $\delta_1$, because
\[
  K^2d_0=\tfrac12e\Bigl\{\frac{K^2f}f-\Bigl(\frac{Kf}f\Bigr)^2\Bigr\}
  +\tfrac12[K,e]\frac{Kf}f+K\Bigl\{d_0-ct+\tfrac12G\frac{Kf}f\Bigr\},
\]
where $F(Kf/f)$ on the right is estimated by $[F,K]$ and $Kt$, with
$[Kt]\le2+\delta_0$. The product of two first-order changes raises the
order by at most $2\delta_0<\delta_1$. In these estimates $K^2f/f$ means
$(K^2f)/f$, and similarly for other quotients.

\emph{The axis expansions are Laurent series.} If the first non-integral
relative exponent of the axis functions is $\lambda>0$, the equation for
$em$ gives $(\lambda+1)\hat m=0$ at that order, and since the two
quadratic factors in \eqref{eq:E4-indicial} have discriminant $1401$,
which is not a square, their roots are irrational, so $\hat f=\hat y=0$
as well; a contradiction. Hence the expansions are Laurent series, and
\begin{equation}\label{eq:E4-laurent}
  f=-9s^{-2}+f_1s^{-1}+f_2+O(s),\qquad
  m=-s^{-1}-\tfrac13acs+O(s^2),\qquad
  z=z_0+z_1s+z_2s^2+O(s^3),
\end{equation}
where $z_0$ is also the constant term of the torsion $z-r$. Comparing
the coefficients of $s$ in the equation for $em$ shows that the
coefficient of $s^2$ in $m$ vanishes as well.

By \eqref{eq:E4-tube},
\[
\begin{gathered}
  Y=-\frac{35f_1}{18s^2}+O(s^{-1}),\qquad
  Ky=-\frac{35f_1}{18as^3}+O(s^{-2}),\\
  \frac{Kf}f=g_Ks^{-2}+O(s^{-1}),\qquad Km=O(s^{-2}),
\end{gathered}
\]
with $g_K=8z_0/a$. At $\lambda=-2$ in $K\mathcal H$, \eqref{eq:E4-indicial}
gives $f_1=0$; the commutator terms are of strictly lower order, since
$Fy=O(s^{-2})$ and $Fd_0=O(s^{-2})$. Then $Ky=O(s^{-2})$. The
coefficient of order $3$ of $Kj$ is $-g_K$, that of order $4$ of $KL$ is
$7g_K$, and that of order $5$ of $KY$ is $-8g_K$, the last being the sum
of the contributions $-28g_K$, $-7g_K$, $27g_K$ of $K(eL)$, $K(mL)$,
$K(fj)$. From $Ky=Uy/f-mY/a$, the coefficient of order $6$ of $K^2y$ is
$-8g_K/a$. The other quantities satisfy
\[
  K^2f/f=O(s^{-4}),\qquad K^2m=O(s^{-4}) ;
\]
here $\delta_0=2$. Indeed, $z$ is bounded and $Kz=O(s^{-2})$, and
commuting in $t=-ez-2(z-r)j-rG$ gives $Kt=O(s^{-3})$; moreover
$K(p_*/f)=O(s^{-2})$ and $K(mt)=O(s^{-4})$, which gives the bound for
$(K^2f)/f$. The orders of $K(Um/f)$, $K(m\,Fm/a)$ and $K(Uy/f)$ are at
most $3$, $4$ and $3$, which accounts for the corresponding terms of
$K^2m$ and $K^2y$. Hence at $\lambda=-5$ of $K^2\mathcal H$ only the
linear contribution of $K^2y$ and its derivatives occurs; products of
two first-order changes have relative pole order at most $4$, and so
have the commutator terms from \eqref{eq:E4-commutators}. Since the
coefficient of $\hat y$ in $\mathcal H_{-5}$ is nonzero, we get
$g_K=z_0=0$.

Next, \eqref{eq:E4-tube} gives
\[
\begin{gathered}
  \frac{p_*}f=\frac79+O(s^2),\qquad
  t=3z_1+\bigl(2z_2+\tfrac49a\bigr)s+O(s^2),\qquad
  Y=-\frac{4f_2}{3s}+O(1),\\
  Ky=-\frac{4f_2}{3as^2}+O(s^{-1}),\qquad
  \frac{Kf}f=\frac{6z_1}{as}+O(1),\qquad
  Km=-\frac I{as^2}-\frac1s+O(1);
\end{gathered}
\]
for the last formula note that the coefficient of $s^{-1}$ in $Um/f$ is
$-22/9$ and that $Fm=-I/s+\frac{13}9a+O(s)$. At $\lambda=-1$ in
$K\mathcal H$ and $K\mathcal P$ we need a better bound for $F$ than the
general one. Here $Fd_0=et-rp_*+mt=O(s^{-1})$ and $Fy=Y=O(s^{-1})$; for
$v=d_0,y$, the bound $[Ke^kv]\le2+k$ and $[F,e]=-aK$ give by induction
$[Fe^kv]\le1+k$. So $Ke^kv-e^kKv$ has pole order at most $1+k$ and
does not affect the order $2+k$; in $Kd_0$ the term $d_0-ct$ also has
order at most $1$. Hence in \eqref{eq:E4-indicial} we may take
\[
  \hat y=-\frac{4f_2}{3a},\qquad \hat f=-\frac{54z_1}a,\qquad
  \hat m=-\frac Ia ,
\]
and the two rows give $f_2=0$ and $z_1=I/3$.

Now $Y=O(1)$. Take the variation of $\mathcal H$ along
$Q_0=K+(I/a)e$. It changes $f$ and $m$ by bounded relative amounts and
$y$ by $O(s^{-1})$; indeed $Q_0d_0=\frac12e(Q_0f/f)+d_0-ct=O(s^{-1})$.
From $[Q_0,e]=e-cF$ on the axis and the bound for $F$ just proved,
$[Q_0e^kd_0]\le1+k$, and $Q_0e^ky-e^kQ_0y$ has pole order at most $k$,
since $e^ky$ is bounded. The weight-$5$ part of $\mathcal H$ vanishes
identically when $y$ and all $e^ky$ are set to zero, and it does not
involve basic functions; so its variation at order $5$ can only come
from the change of $y$. The commutator terms on derivatives of $y$ are
of lower order, because $Fy=O(1)$ and $Ky=O(s^{-1})$. Since the
coefficient of $\hat y$ in $\mathcal H_0$ is nonzero, $Ky=O(1)$. As
$X=O(s^{-1})$, $y=O(1)$ and $t=O(1)$, \eqref{eq:D1-flatness} gives
$Uy/f=O(1)$, and then \eqref{eq:E4-tube} gives $Y=O(s)$.

For the remaining top order let $Q_1=K+(I/a+s)e$: we take
three-dimensional directional derivatives, restrict them to the axis,
and then form linear combinations with local series as coefficients,
$I/a$ being the constant on the axis. Only $es=1$ is used; no
transverse derivative of $s$ occurs. On the axis $[Q_1,e]=-cF$, and the
formulas above together with $f_1=f_2=0$ give
\[
  Q_1m=O(1),\qquad Q_1y=O(1),\qquad
  \frac{Q_1f}f=\Gamma_1+O(s),\qquad
  \Gamma_1=2\Bigl(\frac29+\frac{2z_2}a\Bigr).
\]
Hence $Q_1j=O(1)$ and $Q_1L=O(s^{-1})$; here $Fj=O(s^{-1})$ and
$FL=O(s^{-2})$, as follows from \eqref{eq:E4-tube} and
\eqref{eq:E4-commutators}. So the term of order $3$ of $Q_1Y$ comes
only from $Q_1(fj)$, and
\[
  KY=\frac{18\Gamma_1}{s^3}+O(s^{-2}),\qquad
  K^2y=\frac{18\Gamma_1}{as^4}+O(s^{-3}).
\]
Now $Kz=O(1)$, $z=O(s)$ and $Fz=O(s)$, so the formula for $t$ and
\eqref{eq:E4-commutators} give $Kt=O(s^{-1})$; together with
$K(p_*/f)=O(s^{-1})$ and $Km=O(s^{-2})$ this yields
$K^2f/f=O(s^{-2})$ and $K^2m=O(s^{-3})$. With the commutation estimates
for $\delta_0=1$, at $\lambda=-3$ of $K^2\mathcal H$ the products of two
first-order changes have relative pole order at most $2$. Since the
coefficient of $\hat y$ in $\mathcal H_{-3}$ is nonzero, $\Gamma_1=0$,
that is,
\begin{equation}\label{eq:E4-z2}
  z_2=-\frac a9 .
\end{equation}

Finally we expand the axis compatibility expressions directly. With
$f_1=f_2=z_0=0$ and $z_1=I/3$, the terms of relative order one of
$\mathcal P$ and $\mathcal H$ give $cI=0$ and $FI=a(Kq-2q)$, and the
term of relative order two of $\mathcal P$ gives $c+3Kc=0$. The
coefficient of $s^{-6}$ of $\mathcal C_U$ is
\[
  \frac3{8a}\bigl(81c\,FI-81a\,Kh-81ac\,Kq+81acq-32a\bigr),
\]
so $Kh=-cq-\frac{32}{81}$. The term of relative order three of
$\mathcal H$ gives
\[
  1440z_2-27acq+54ac\,Kq+81a\,Kh+208a-54c\,FI=0 .
\]
Substituting the preceding relations yields $z_2=-11a/90$, contradicting
\eqref{eq:E4-z2}. Hence \eqref{eq:E4-candidate} is impossible.

\emph{Step 6: $\zeta=1$ and $\bar m=0$.} The coefficients of order $4$
of $\mathcal P$ and of order $5$ of $\mathcal H$ give
\[
  E+4V^2+4=0,\qquad V(-5E+4V^2+4)=0 ;
\]
if $V\neq0$, subtracting gives $6E=0$, which is impossible, so $V=0$
and $E=-4$. For the changes of $s^2f$, $sm$, $sy$ by
$\varepsilon\hat fs^\lambda$, $\varepsilon\hat ms^\lambda$,
$\varepsilon\hat ys^\lambda$ at $s^2f\to-4$, $sm\to0$, $sy\to0$, the two
linear coefficients analogous to \eqref{eq:E4-indicial} are
\[
  \mathcal P_\lambda=-\tfrac18\hat f(\lambda-2)(\lambda-1)(\lambda+1),
  \qquad
  \mathcal H_\lambda=-\hat y(\lambda-4)(\lambda-3)(\lambda-1),
\]
and the equation for $em$ gives $(\lambda-1)\hat m=0$ at the first
non-integral relative exponent. Since all roots of these three
relations are integers, they exclude all non-integral exponents. Write
\[
  f=-4s^{-2}+f_1s^{-1}+f_2+O(s),\qquad m=m_0+m_1s+O(s^2),\qquad
  z=z_0+O(s),
\]
where $m_1=m_0^2-ac$ by the equation for $em$. Then \eqref{eq:E4-tube}
gives
\[
  Y=-\frac{3f_1}{4s^2}+O(s^{-1}),\qquad \frac{Ff}f=\frac{4z_0}s+O(1),
  \qquad Fm=O(1),
\]
and also $Kf/f=O(s^{-1})$ and $Ky=O(s^{-2})$, so the commutator terms
of $F$ with $e$ lie below the order taken at relative order
$\lambda=-1$. From $F\mathcal H=0$ and $\mathcal H_{-1}$ we get
$f_1=0$. Next,
\[
  Y=-\frac{2(m_0^2+m_1)}s+O(1),\qquad Ky=O(s^{-1});
\]
here $L=2s^{-2}-2m_0s^{-1}+O(1)$, the derivative $eL$ has no term in
$s^{-1}$, and the coefficients of $s^{-1}$ in $mL$ and $fj$ are
$2m_1-2m_0^2$ and $-4m_1$.

Take the variation along $Q_2=F+2z_0e$, where $z_0$ is used as a
constant coefficient, annihilated by $e$. It changes $f$ and $m$ by
bounded relative amounts. From $[Q_2,e]=-aK$ we get
$Q_2d_0=\frac12e(Q_2f/f)-aKf/(2f)=O(s^{-1})$. Starting from
$Fd_0,Kd_0=O(s^{-2})$ and $Fy,Ky=O(s^{-1})$, simultaneous induction
along \eqref{eq:E4-commutators} gives
\[
  [Fe^kd_0],\ [Ke^kd_0]\le k+2,\qquad [Fe^ky],\ [Ke^ky]\le k+1 .
\]
Hence $[Q_2e^kd_0]\le k+1$, and $Q_2e^ky-e^kQ_2y$ has pole order at
most $k$. As in the computation at $\lambda=0$ in Step~5, the weight-$5$
part can only change linearly in $y$. Since the coefficient of $\hat y$
in $\mathcal H_0=12\hat y$ is nonzero, $m_0^2+m_1=0$, that is,
$2m_0^2=ac$, because $m_1=m_0^2-ac$. Then $m_1=-m_0^2$, which proves
\eqref{eq:E4-normal-form}; the residue is the coefficient of $s^{-1}$
in $mf/a=(m_0-m_0^2s+O(s^2))(-4s^{-2}+O(1))/a$, that is,
$\res_{s=0}(mf/a)=4m_0^2/a=2c$. Finally, the term of relative order two
of $s^4\mathcal P$ gives
\[
  8m_0^2h+48m_0^2-16m_0cI+8ach+12ac-8a\,Kc=0 ,
\]
that is, $12ach+36ac-16m_0cI-8aKc=0$ after substituting $2m_0^2=ac$.
If $ac<0$, then $m_0$ is a nonzero purely imaginary number while all
other quantities are real; the imaginary part gives $cI=0$, hence
$I=0$, and the real part gives $Kc=\frac12(9+3h)c$. If $c=0$, then
$m_0=0$ and $Kc=0$.
\end{proof}

\parhead{Facts verified by the certificate}
Certificate~\cert{sec08_stationary/sec08_04_curvature_poles} verifies,
in exact rational arithmetic, the following facts used in the proof
above. (i) In each region of parameters of Steps~1 and~2, an upper bound
for the pole order of every monomial of $\mathcal P$ and $\mathcal H$,
and the coefficients of the terms that attain it; since the order
differences are affine in the parameters, it suffices to check the
vertices of the closure and the directions of its unbounded edges and
to keep the terms that attain equality at all of them (for example, the
region $1<d$, $\zeta<d<2\zeta+2$ has the vertices $(0,1),(0,2),(1,1)$
and the directions $(1,1),(1,2)$ in the $(\zeta,d)$-plane, and the line
$d=2\zeta+2$ is treated separately); together with the $K$-variation of
Step~2, in which the change $f\mapsto f(1+\varepsilon c_Ks^{-\zeta-2})$,
$c_K=2(3\zeta+2)V$, induces the change
$\frac12\varepsilon(-\zeta-2)c_Ks^{-\zeta-3}$ of $d_0$. (ii) The degree
and order bounds of Step~3, the three identities on the axis displayed
there, and the final $K$-variation. (iii) The recursion
\eqref{eq:E4-generating} up to third order and the three expressions of
Step~4. (iv) The linear coefficients \eqref{eq:E4-indicial} and those of
Step~6. (v) The truncated Laurent expansions of Steps~5 and~6 and the
coefficients derived from them.

\subsection{Stationary poles in the rank-one case}\label{sec:E5}

In this subsection $c=0$ on $\gamma$. We show that $m^2f$ is bounded
at every stationary pole (Lemma~\ref{lem:E5-stationary}); this implies
that $W=(1+G_*^2)/f$ is constant and then that $S$ is constant
(Proposition~\ref{prop:E5-constant}). Only the open-tube formulas of
the frame $(e,F,K)$ are used. The basic function $c$ vanishes on the
axis but is not assumed to vanish on the tube; by
Lemma~\ref{lem:D8-c-zero}, $Kc$ vanishes on the axis as well. As in
Section~\ref{sec:D1}, $U=\nabla_ee$, $f=\kappa^2$, $r=a/f$ and
$G=\divg e$.

\begin{lemma}\label{lem:E5-stationary}
Assume $a_0\neq0$ and $c=0$ on $\gamma$, and let $\mathbb L$ be as in
Section~\ref{sec:E1}. At a point of $\mathbb L$ at which the derivation
$e$ has a zero and $f$ has a pole, that is, at a stationary pole,
$m^2f$ is bounded.
\end{lemma}

The proof occupies Steps~1--6; the cases are distinguished by the
exponent $D$ introduced in Step~1 and by the behaviour of $y/\kappa$.

\begin{proof}
The leading coefficients and polynomial identities quoted in this proof
are verified by
certificates~\cert{sec08_stationary/sec08_05_open_tube_expansions}
and~\cert{sec08_stationary/sec08_05_rank_one_stationary_poles}; the
facts verified are listed after the proof.

\emph{Step 1: normalisation of the orders.} Let $\tau$ be a
uniformising parameter, $e\tau\sim\lambda_e\tau^{1+k}$ with $k\ge0$ and
$\lambda_e\neq0$, and let $n_f>0$ be the pole order of $f$. On the axis,
by \eqref{eq:D1-connection} and \eqref{eq:D1-derivatives} with $c=0$,
\begin{equation}\label{eq:E5-axis}
  j=m+\tfrac12e\log f,\qquad em=m^2+2ry-r^2 .
\end{equation}
Recall that $e$ does not increase pole orders, maps bounded elements to
elements tending to $0$, and has bounded logarithmic derivatives
(Definition~\ref{def:E1-points}(i)); moreover $r=a/f\to0$. We first
show $m\to0$. If $m$ has a pole, then $j\sim m$ and
$y=(em-m^2+r^2)/(2r)\sim-m^2/(2r)$, and, as in the proof of
Lemma~\ref{lem:E1-zero}, the top term of $\mathcal P$ is
$\frac32ry^3+\frac12mjy^2\sim-\frac14m^2y^2\neq0$. If $m\to m_0\neq0$,
then $2ry=em-m^2+r^2\to-m_0^2$; hence $y$ has a pole, $ey/y\to g_0$ for
some $g_0$, $j=m+\frac12e\log f\to j_0=m_0+g_0/2$ because
$e\log f=-e\log r=e\log y-e\log(ry)$ and $e\log(ry)\to0$, and
$e^2y/y=e(ey/y)+(ey/y)^2\to g_0^2$. The limits of $\mathcal P/y^2$ and
$\mathcal H/y^3$ give
\[
  \tfrac32\bigl(-\tfrac12m_0^2\bigr)+\tfrac12m_0j_0+\tfrac12m_0g_0
  +2j_0g_0-2g_0^2=0,\qquad
  -m_0^2+\tfrac52m_0^2-m_0j_0+\tfrac{11}2m_0g_0-4j_0g_0+4g_0^2=0 .
\]
The second plus twice the first gives $\frac{13}2m_0g_0=0$, so $g_0=0$,
$j_0=m_0$, and the first becomes $-\frac14m_0^2=0$, a contradiction.

Suppose now, for contradiction, that $m^2f$ has a pole. Then
$m\not\equiv0$, so $m$ has a zero of some finite order $n_m>0$, and
$m^2f$ has a pole if and only if $n_f>2n_m$. If $k=0$, then
$e\log f\to-n_f\lambda_e$ and $j\to j_0=-n_f\lambda_e/2$; moreover
$2ry=em-m^2+r^2\sim em\sim n_m\lambda_em$, so $y$ has a pole of order
$n_f-n_m$ and $ey/y\to g_0=-(n_f-n_m)\lambda_e$; the limit of
$\mathcal P/y^2$ gives
$2g_0(j_0-g_0)=0$, and since $g_0\neq0$ and
$j_0-g_0=(n_f/2-n_m)\lambda_e$, this means $n_f=2n_m$, a contradiction.
Hence $k>0$.

Let $\eta$ be a nonzero constant multiple of $\tau^{\min(n_m,k)}$,
chosen so that $e\eta=(\delta+o(1))\eta^2$ with $\delta\in\{0,1\}$: if
$\min(n_m,k)=k$ one can normalise to $\delta=1$, and if $n_m<k$ then
$\delta=0$. Put
\begin{equation}\label{eq:E5-normalisation}
\begin{gathered}
  D=\frac{n_f}{\min(n_m,k)},\qquad f\sim f_0\eta^{-D},\qquad
  m=(m_1+o(1))\eta,\\
  j=(j_1+o(1))\eta,\qquad j_1=m_1-\tfrac12D\delta ;
\end{gathered}
\end{equation}
the last identity follows from $j=m+\frac12e\log f$ and
$e\log f=-D\,e\eta/\eta+o(\eta)=-(D\delta+o(1))\eta$. Then $D>2$, since
$\min(n_m,k)\le n_m<n_f/2$, and $m_1$ and $\delta$ are not both zero:
if $\delta=0$ then $\min(n_m,k)=n_m$ and $m_1\neq0$. For every rational
power $\eta^{\kappa'}$ the derivation $e$ raises the exponent by at
least one, with leading factor $\delta\kappa'$, since
$e\eta^{\kappa'}=\kappa'\eta^{\kappa'-1}e\eta$ and
$e\tau^\beta\sim\beta\lambda_e\tau^{\beta+k}$ with $k\ge\min(n_m,k)$. By
\eqref{eq:E5-axis},
$2ry=em-m^2+r^2$ with $em=(\delta m_1+o(1))\eta^2$,
$m^2=(m_1^2+o(1))\eta^2$ and $r^2=O(\eta^{2D})$; hence
\begin{equation}\label{eq:E5-ry}
  y=O(\eta^{2-D}),\qquad \lim\frac{ry}{\eta^2}=\tfrac12(\delta m_1-m_1^2).
\end{equation}

\emph{Transverse derivatives.} Whenever transverse derivatives are used
below, we first differentiate on the open tube, then restrict to the
real arc of the axis, and finally take coefficients at the above
valuation. This is legitimate for the following reason. By
\eqref{eq:D1-derivatives}--\eqref{eq:D1-Um}, the quantities $L,t,p_*$,
$X=Fj$, $Y=Fy$ and the $F$- and $U$-derivatives of $m,j,y,f$ are
expressed through $m,j,y,f,1/f$, their $e$-derivatives and basic
functions. For higher derivatives, the commutators $[e,F]=rU-mF$,
$[e,U]$ and $[F,U]$ of \eqref{eq:D1-connection} move $e$ to the left,
so that it acts last. Hence every transverse Taylor
coefficient is, term by term, a meromorphic function on the same curve,
after adjoining fractional powers of $\kappa$ and $\eta$ if necessary
(compare the standing assumptions of
Section~\ref{sec:nondeg-reduction}).

\emph{Step 2: $2<D\le4$; scaling of the transverse coordinates.} In
Steps~2--4,
when formulas of Section~\ref{sec:D1} are quoted, $z$ is written as
$y+q/2$, and $\zeta$ denotes the scaled transverse coordinate introduced
below. We use the basic coordinates $x=H-H|_\gamma$ (as in
Proposition~\ref{prop:coordinates}) and $G$, together with the time $s$
of the flow of $u$, so that $u=\partial_s$; this is possible because
$x$ and $G$ are basic, because on the axis $Kx=1$, $Fx=0$, $FG=a\neq0$
and $KG=0$, so that $dx$ and $dG$ are independent there, and because
$e=u$ on the axis. Let
\[
  \Phi=\int_{\psi|_\gamma}^{\psi}\frac{d\psi}{C(\psi)},\qquad
  \ell^2=1+2x-2\bigl(p(\Phi)-p(0)\bigr),
\]
where $p$ is regarded as a function of $\Phi$; the one-sided smoothness
of these functions at the axis follows from $a_0\neq0$
(Lemma~\ref{lem:D1-axis-values}(b)). Then $F\Phi=G$, because
$F\psi=CG$ by $B\times u=\nabla\psi$ and \eqref{eq:D1-u} (see the proof
of Lemma~\ref{lem:D8-c-zero}); moreover $Fx=0$, $Kx=\ell^2$ and
$ex=-\ell^2G$, because $\nabla H=\ell^2U+\frac12e(\ell^2)\,e$ and
$e\log\ell=-G$; and by \eqref{eq:D1-jacobi} and \eqref{eq:D1-u}
\[
  FG=a-G\,eq,\qquad KG=-\frac{(eG)(eq)}a,\qquad eq=O(G),
\]
the last because $eq=-2Fp/\ell^2$ and $Fp=O(F\psi)=O(G)$.

Basic functions are independent of $s$ (Proposition~\ref{prop:coordinates}),
hence functions of $(x,G)$; we call the disc $\{s=\mathrm{const}\}$ with
the coordinates $(x,G)$ the \emph{basic disc}. A basic vector field $V$
acts on basic functions as $(Vx)\partial_x+(VG)\partial_G$, which we
call its \emph{basic projection}; for $e$ it is
$-\ell^2G\partial_x+(eG)\partial_G$, which vanishes at the origin
because $G=eG=0$ on $\gamma$. On the basic disc
\begin{equation}\label{eq:E5-disc}
  \Phi_G=\frac G{FG},\qquad eG=\ell^2(FG)\,\Phi_x ;
\end{equation}
the first identity is $F\Phi=(Fx)\Phi_x+(FG)\Phi_G=G$, and the second
follows from $0=e\Phi=-\ell^2G\,\Phi_x+(eG)\Phi_G$, first where
$G\neq0$ and then by continuity.

We use the formal Taylor coefficients in $(x,G)$. Since $u$ commutes
with $e,F,K$, the functions $es,Fs,Ks$ are basic. The matrix expressing
$(e,F,K)$ in terms of $(\partial_s,\partial_x,\partial_G)$ has basic
entries and is invertible on the axis, so its inverse and all
coordinate derivatives of its entries are basic. Together with the
remark on transverse derivatives in Step~1, this shows that all Taylor
coefficients needed have legitimate Puiseux expansions after
restriction to the axis. The equations on the tube are substituted
term by term; convergence of the transverse Taylor series is not
needed.

We show that $\Phi(x,0)$ vanishes as a formal series and that, after
the substitution $G=\eta\zeta$, every Taylor coefficient in $(x,\zeta)$
of the four quantities
\begin{equation}\label{eq:E5-scaled}
  \eta^Df,\qquad \frac m\eta,\qquad \frac j\eta,\qquad \eta^{D-2}y
\end{equation}
is bounded in $\eta$. Here the coefficients of the transverse Taylor
series in $(x,\zeta)$ are functions on $\gamma$, expanded at the
stationary pole in rational powers of $\eta$ (Step~1); after the
substitution $G=\eta\zeta$, $\partial_s$ acts on these coefficients as
the axis derivation $e$.

Suppose $\Phi(x,0)$ has a leading term, of degree $n_\Phi+2$. On the
axis $K\psi=0$ and $K^2\psi=-c=0$ (see the proof of
Lemma~\ref{lem:D8-c-zero}), and $\psi$ has an extremum, so the third
derivative vanishes as well and $n_\Phi\ge2$. By \eqref{eq:E5-disc},
$\Phi=\Phi(x,0)+G^2/(2FG|_{G=0})+O(G^3)$, so
$eG=O(G^2)+O(x^{n_\Phi+1})$, and then $KG=-(eG)(eq)/a
=O(G^3)+O(Gx^{n_\Phi+1})$. Since the basic projection of $e$ is
$-\ell^2G\partial_x+(eG)\partial_G$, we have
$(eKG)(x,0)=(eG)(x,0)\,(\partial_GKG)(x,0)=O(x^{2n_\Phi+2})$. Restrict
$[e,K]G=-eG+cFG-G\,KG$ to $G=0$: there $K$ acts on basic functions as
$\ell^2\partial_x$, so
$(KeG)(x,0)=\ell^2\partial_x\bigl(\ell^2(FG)\Phi_x\bigr)(x,0)
=\ell^4a\,\partial_x^2\Phi(x,0)+O(x^{n_\Phi+1})$, and we obtain
\begin{equation}\label{eq:E5-ac}
  (ac)(x,0)=-\ell^2(x,0)^2\,a(x,0)\,\partial_x^2\Phi(x,0)
  +O(x^{n_\Phi+1}).
\end{equation}
Consider only the terms of total degree at most $n_\Phi$ in
$(x,\zeta)$. Since the basic projection of $e$ vanishes at the origin,
$e$ does not lower the total degree. The estimate for $eG$ shows that in this
truncation $e$ raises the order in $\eta$ by at least one: $\partial_s$
acts both on the original coefficients and on $\zeta=G/\eta$, the
latter giving $-\zeta(e\eta)/\eta$, and $eG$ carries an additional
factor $\eta^{-1}$ in front of $\partial_\zeta$; all these contributions
have order at least one.

We prove the boundedness of \eqref{eq:E5-scaled} by induction on the
transverse degree, starting from degree zero. Suppose it is known up
to total degree $k'<n_\Phi$. Then \eqref{eq:D1-flatness} and
\eqref{eq:D1-eLt} give, in this truncation, the following lower bounds
for the orders in $\eta$:
\begin{center}
\small
\begin{tabular}{@{}c|cccccc@{}}
 & $L$ & $t$ & $p_*$ & $X$ & $Y$ & $Fm$\\ \hline
order $\ge$ & $4-2D$ & $3-D$ & $-D$ & $0$ & $1-D$ & $0$
\end{tabular}
\end{center}
for instance, $L=ej+j^2-(y+q/2)^2+2ry$, and in $X$ the term $et$ has
order at least $4-D\ge0$. Then \eqref{eq:D1-derivatives}--\eqref{eq:D1-Um}
give
\begin{center}
\small
\begin{tabular}{@{}c|cccc@{}}
 & $f$ & $m$ & $j$ & $y$\\ \hline
$\eta F$ & $-D$ & $1$ & $1$ & $2-D$\\
$\mathcal R=U/f$ & $-D$ & $1$ & $1$ & $2-D$
\end{tabular}
\end{center}
The coefficients of these two operators in $(x,\zeta)$ are also bounded
up to degree $k'$: indeed $\mathcal R=K+(m/a)F$, so
$\mathcal RG=m-(eG+mG)(eq)/a$, and the additional terms in $\partial_s$
coming from $\zeta=G/\eta$ are bounded as well. At the centre, the
projections of the two operators to $(x,\zeta)$ have the rows $(0,a)$
and $(1,m/\eta)$, an invertible matrix with bounded inverse. For each
scaled quantity $\tilde Q$ of \eqref{eq:E5-scaled}, the terms of degree
$k'$ of $\eta F\tilde Q$ and $\mathcal R\tilde Q$ are bounded by the
tables and the product rule; the $s$-derivatives only involve the known
coefficients of degree at most $k'$, also where terms of positive
degree of the matrix multiply partial derivatives. Inverting the
constant matrix, we obtain the terms of degree $k'$ of
$\partial_x\tilde Q$ and $\partial_\zeta\tilde Q$, hence bounded
coefficients of degree $k'+1$ in \eqref{eq:E5-scaled}. This completes
the induction.

Now consider the tube equation $em=(e\log|a|-G)m+m^2+2ry-r^2-ac$. In
the truncation, $e\log|a|=O(\eta)$, so all terms except $ac$ are
$O(\eta^2)$; but by \eqref{eq:E5-ac} the coefficient of
$x^{n_\Phi}\zeta^0$ of $ac$ is a nonzero constant, namely
$-(n_\Phi+2)(n_\Phi+1)a_0$ times the leading coefficient of
$\Phi(x,0)$. This contradiction shows that $\Phi(x,0)$ vanishes
formally, and then the induction above applies to every total degree.

\emph{The leading equations.} From now on we take, in every coefficient
of the formal series in $(x,\zeta)$, the term of order $\eta^0$. Let
$F_0,M_0,J_0,Y_0$ be the four formal series in $(x,\zeta)$ so obtained
from \eqref{eq:E5-scaled}, in this order; $F_0$ is invertible. Along
$G=0$ we have $\Phi=0$ and hence $\ell^2=1+2x$; we put
\[
  \bar\ell=\ell(x,0)=\sqrt{1+2x},\qquad \bar a=a(x,0),\qquad
  \bar h=h(x,0),\qquad \bar\partial_x=\bar\ell^2\partial_x,\qquad
  \bar d=\delta\bar\ell .
\]
From \eqref{eq:E5-disc}, $\Phi(x,0)=0$ and the formula
$Ka=-ah-e^2q-q\,eG$ of \eqref{eq:D1-jacobi} we obtain, term by term,
\begin{equation}\label{eq:E5-expansions}
\begin{gathered}
  \bar h=-\frac{\bar\partial_x\bar a}{\bar a},\qquad
  eG=\tfrac12\bar hG^2+O(G^3),\\
  e\log|a|-G=(\bar h-1)G+O(G^2),\qquad
  ac=\tfrac12(\bar h-\bar\partial_x\bar h)G^2+O(G^3).
\end{gathered}
\end{equation}
Indeed, at $G=0$ we have $eG=e^2q=0$ and $K=\bar\partial_x$ on basic
functions, so the formula for $Ka$ gives the first identity;
$\Phi=G^2/(2\bar a)+O(G^3)$ by the first identity of \eqref{eq:E5-disc},
and the second identity of \eqref{eq:E5-disc} then gives
$eG=\bar\ell^2\bar a\,\partial_x\bigl(G^2/(2\bar a)\bigr)+O(G^3)
=\frac12\bar hG^2+O(G^3)$; the third follows from $ex=-\ell^2G$, which
gives $e\log|a|=-\bar\ell^2(\partial_x\log|\bar a|)G+O(G^2)
=\bar hG+O(G^2)$; and the last follows from $[e,K]G=-eG+cFG-G\,KG$
together with $KG=O(G^3)$ and $K(eG)=\frac12(\bar\partial_x\bar h)G^2
+O(G^3)$. On $G=0$ we have $\Phi=0$, hence $C=1$, $\ell=\bar\ell$ and
$eG=0$, so \eqref{eq:D1-u} gives $u=\mu e$ with
$\mu=C/\ell=1/\bar\ell$; since $us=1$, the function $es$ equals
$\bar\ell$ on $G=0$.

Acting on $\eta^{\kappa'}$ times a leading coefficient, the operators
$e$ (after removing $\eta^{\kappa'+1}$), $\mathcal R$ and $\eta F$
(after removing $\eta^{\kappa'}$) have the leading parts
\[
  \mathcal E_{\kappa'}=-\zeta\bar\partial_x+\bigl(\tfrac12\bar h\zeta^2
  -\bar d\zeta\bigr)\partial_\zeta+\kappa'\bar d,\qquad
  \mathcal B=\bar\partial_x+M_0\partial_\zeta,\qquad \bar a\,\partial_\zeta ;
\]
note that $\mathcal E_{\kappa'}=-\zeta\mathcal B+Q_\zeta\partial_\zeta
+\kappa'\bar d$ with $Q_\zeta=\zeta(M_0+\frac12\bar h\zeta-\bar d)$. Until
the end of Step~4 let $\varpi_0=0$ if $D<4$ and $\varpi_0=Y_0^2/F_0$ if
$D=4$; since $y^2/f=\eta^{4-D}\bigl(Y_0^2/F_0+o(1)\bigr)$ by
\eqref{eq:E5-scaled}, $\varpi_0$ is the term of order $\eta^0$ of
$y^2/f$. The leading parts of
\eqref{eq:D1-derivatives}--\eqref{eq:D1-Um} are
\begin{equation}\label{eq:E5-leading}
\begin{gathered}
  \mathcal E_{-D}F_0=2(J_0-M_0)F_0,\qquad
  \mathcal E_1M_0=M_0^2+(\bar h-1)\zeta M_0+\frac{2\bar aY_0}{F_0}
    -\tfrac12(\bar h-\bar\partial_x\bar h)\zeta^2,\\
  \mathcal BF_0=2(1+3\varpi_0)F_0,\qquad \mathcal BY_0=2\varpi_0Y_0,\qquad
  \partial_\zeta M_0=-\bar h-1-4\varpi_0,\\
  \mathcal BM_0=2M_0-2J_0-\zeta-(2M_0+4\zeta)\varpi_0
    -8\cdot\mathbf 1_{D=4}\frac{Y_0\,\mathcal E_{2-D}Y_0}{F_0},\\
  \frac{\bar a\,\partial_\zeta F_0}{2F_0}
    =-\mathbf 1_{D=4}\bigl(\mathcal E_{2-D}Y_0+2J_0Y_0\bigr),\\
  \bar a\,\partial_\zeta Y_0=F_0\Bigl[J_0-\mathbf 1_{D=4}\,
    \frac{M_0Y_0^2+2Y_0\,\mathcal E_{2-D}Y_0}{F_0}\Bigr].
\end{gathered}
\end{equation}
To check these term by term: by \eqref{eq:D1-flatness},
$L/f\to-\varpi_0$ and $p_*/f\to1+3\varpi_0$; solving \eqref{eq:D1-eLt} for
$Y/(f\eta)$ gives the last line, and $t=F\log\kappa$ gives the line
before it. The formula for $Uy$ in \eqref{eq:D1-flatness} gives
$\mathcal BY_0$, and \eqref{eq:D1-Um} gives $\mathcal BM_0$ through
\[
  \mathcal Rm=2m-2j-G-(2m+4G)\frac{y^2}f-8\frac{y\,ey}f+o(\eta),
\]
in unscaled quantities. These limits hold in every transverse degree.

\emph{Step 3: $2<D<4$.} Here $\varpi_0=0$. By \eqref{eq:E5-leading},
$\partial_\zeta F_0=0$ and $\mathcal BF_0=\bar\partial_xF_0=2F_0$, that is,
$\partial_x\log F_0=2/(1+2x)$; hence $F_0=f_0\bar\ell^2$. Since
$\partial_\zeta M_0=-\bar h-1$, we may write
\[
  M_0=\bar\ell\,\varphi-(\bar h+1)\zeta,\qquad
  J_0=M_0-\zeta-\tfrac12D\bar d,
\]
with a series $\varphi=\varphi(x)$; the second formula is the first
equation of \eqref{eq:E5-leading}, because
$\mathcal E_{-D}F_0=-2\zeta F_0-D\bar dF_0$. The equation for
$\mathcal BM_0$ reads $\mathcal BM_0=2M_0-2J_0-\zeta=\zeta+D\bar d$.
Substituting the expression for $M_0$, using $\bar\partial_x\bar\ell=\bar\ell$,
and comparing the coefficients of $\zeta^0$ and $\zeta^1$ gives
\[
  \bar\partial_x\varphi=\bar h\varphi+D\delta,\qquad
  \bar\partial_x\bar h=\bar h(\bar h+2).
\]
At $\zeta=0$ the left-hand side of the equation for $\mathcal E_1M_0$ is
$\bar dM_0(x,0)=\delta\bar\ell^2\varphi$, so this equation gives
$Y_0(x,0)=\bar\ell^2F_0(\delta\varphi-\varphi^2)/(2\bar a)
=f_0\bar\ell^4(\delta\varphi-\varphi^2)/(2\bar a)$. At $\zeta=0$ the
equation $\mathcal BY_0=0$ reads
$\bar\partial_x\bigl(Y_0(x,0)\bigr)=-M_0(x,0)\,(\partial_\zeta Y_0)(x,0)
=-\bar\ell\varphi\,F_0J_0(x,0)/\bar a$, by
$\bar a\,\partial_\zeta Y_0=F_0J_0$. Computing the left-hand side with
$\bar\partial_x\bar\ell^4=4\bar\ell^4$, $\bar\partial_x(1/\bar a)=\bar h/\bar a$
and $\bar\partial_x\varphi=\bar h\varphi+D\delta$, using
$J_0(x,0)=\bar\ell(\varphi-\frac12D\delta)$, and dividing by
$f_0\bar\ell^4/(2\bar a)$, we obtain
\begin{equation}\label{eq:E5-small-D}
  -(3\bar h+2)\varphi^2+(2\bar h+4-3D)\delta\varphi+D\delta^2=0 .
\end{equation}
If $\delta=0$, then $\varphi(0)\neq0$, so $\bar h=-2/3$, which violates
$\bar\partial_x\bar h=\bar h(\bar h+2)$. If $\delta=1$ and $\bar h$ is not
constant, \eqref{eq:E5-small-D} makes $\varphi$ algebraic over
$\C(\bar h)$, but
\[
  \frac{d}{d\bar h}\,\frac{\varphi}{\bar h+2}
  =\frac{D}{\bar h(\bar h+2)^2}
\]
has a nonzero simple pole at $\bar h=0$, which is impossible for the
derivative of an algebraic function (expand in fractional powers at
$\bar h=0$). If $\bar h$ is constant, then $\bar h\in\{0,-2\}$, and
\eqref{eq:E5-small-D} makes $\varphi$ constant, so $\bar h=-2$ and
$\varphi=D/2$; then \eqref{eq:E5-small-D} gives $D(2-D)/2=0$, so
$D\in\{0,2\}$, a contradiction.

\emph{Step 4: $D=4$.} We keep the scaled notation, put
$V=\bar aY_0/F_0$, and denote restrictions to $\zeta=0$ by a bar, as for
$\bar a,\bar h$. Let $P_*=(\mathcal E_{-2}Y_0)/Y_0$, used only when
$Y_0\not\equiv0$. At $\zeta=0$, \eqref{eq:E5-leading} gives
\[
  \bar J_0=\bar M_0-2\bar d,\qquad
  \bar V=\tfrac12\bar M_0(\bar d-\bar M_0),\qquad
  \bar\partial_x\bar M_0=(\bar h+1+2\bar \varpi_0)\bar M_0+4\bar d(1+4\bar \varpi_0),
\]
and moreover
\begin{equation}\label{eq:E5-V}
  \mathcal BV=-(\bar h+2+4\varpi_0)V,\qquad
  \partial_\zeta V=J_0+(4J_0-M_0)\varpi_0 .
\end{equation}
$\bar M_0\not\equiv0$: otherwise $\bar V=0$, hence $\bar \varpi_0=0$, and the
formula for $\bar\partial_x\bar M_0$ gives $\bar d=0$, which contradicts
\eqref{eq:E5-normalisation} ($m_1$ and $\delta$ are not both zero).
Also $\bar V\not\equiv0$: otherwise $\bar M_0=\bar d$ and $\bar \varpi_0=0$,
and \eqref{eq:E5-V} gives $\bar\partial_x\bar V=-\bar M_0\bar J_0
=\bar M_0^2\not\equiv0$, a contradiction. Hence $P_*$ may be used in
$\C((x))[[\zeta]]$. Put
\[
  d=\frac{\bar d}{\bar M_0},\qquad w=\bar \varpi_0\neq0,\qquad d\neq1,\qquad
  \mathcal V=(d-1)\bar\partial_x .
\]
Computing $\bar\partial_x\bar V$ from \eqref{eq:E5-V} and comparing with the
derivative of $\bar V=\frac12\bar M_0(\bar d-\bar M_0)$, after division
by $\bar M_0^2/2$, gives
\begin{equation}\label{eq:E5-Pi}
  \Pi:=16d^2w+4d^2+2d\bar h-42dw-8d-3\bar h-2w-2=0 .
\end{equation}
The three derivatives needed are
\begin{equation}\label{eq:E5-derivatives}
\begin{aligned}
  \mathcal Vd&=-d(d-1)\{\bar h+2w+4d(1+4w)\},\\
  \mathcal Vw&=2w(1+w)(3d-1),\\
  \mathcal V\bar h&=(d-1)(\bar h^2+2\bar h+6\bar hw)+(64d^2-8)w^2
    +(136d^2-84d+4)w .
\end{aligned}
\end{equation}
The first two follow from the formula for $\bar\partial_x\bar M_0$ and from
\[
  \mathcal B\varpi_0=-2\varpi_0(1+\varpi_0),\qquad
  \partial_\zeta \varpi_0=\frac{2\varpi_0\{J_0+(2J_0-M_0-P_*)\varpi_0\}}V,\qquad
  \bar P_*=-2\bar d .
\]
For the third, take the coefficient of $\zeta^2$ in the equation for
$\mathcal E_1M_0$: multiply by $2(d-1)$ the coefficient of $\zeta^2$ of
\[
  -\zeta\mathcal BM_0-Q_\zeta(\bar h+1+4\varpi_0)+\bar dM_0-M_0^2
  -(\bar h-1)\zeta M_0-2V+\tfrac12(\bar h-\bar\partial_x\bar h)\zeta^2 .
\]
The first $\zeta$-derivatives of $J_0$ and $P_*$ are read off from
\[
\begin{aligned}
  J_0&=M_0-\zeta(1+3\varpi_0)-Q_\zeta\frac{\varpi_0}V(P_*+2J_0)-2\bar d,\\
  P_*&=-2\varpi_0\zeta+\frac{Q_\zeta}V\{J_0-(M_0+2P_*)\varpi_0\}-2\bar d,
\end{aligned}
\]
which follow from \eqref{eq:E5-leading}, and $\partial_\zeta^2M_0$,
$\partial_\zeta^2V$ by differentiating $\partial_\zeta M_0$ and
\eqref{eq:E5-V} once more. In computing this coefficient one may divide
$\zeta,M_0,J_0,P_*,\bar d$ by $\bar M_0$ and $V$ by $\bar M_0^2$, since
every term has weight two once $\mathcal BM_0$ has been substituted
from \eqref{eq:E5-leading}. The result is exactly the right-hand side
of the third line of \eqref{eq:E5-derivatives} minus
$\mathcal V\bar h$.

Let $\mathcal V$ act on polynomials in $(d,w,\bar h)$ through
\eqref{eq:E5-derivatives}, and put
\[
  \Pi_1=\Res_{\bar h}(\Pi,\mathcal V\Pi),\qquad
  \Pi_2=\Res_{\bar h}(\Pi,\mathcal V^2\Pi).
\]
Their degrees in $w$ are $2$ and $3$, and at $d=0$ they equal
\[
  12(13w^2-16w-2),\qquad -24(169w^3-69w^2-78w-2).
\]
The resultant of these two polynomials is $2263853629440\neq0$, so
$\Res_w(\Pi_1,\Pi_2)$ is a nonzero polynomial in $d$ that
does not vanish at $d=0$. Since \eqref{eq:E5-Pi} holds identically, so
do $\mathcal V\Pi=0$ and $\mathcal V^2\Pi=0$; hence $\Pi_1=\Pi_2=0$ and
$d$ is a root of $\Res_w(\Pi_1,\Pi_2)$
(Lemma~\ref{lem:A2-resultant}). Thus $d$ is a nonzero constant. The
first line of \eqref{eq:E5-derivatives} then gives
$\bar h=-2w-4d(1+4w)$, and substituting into \eqref{eq:E5-Pi} gives
$(8d^2-d-2)w+2d^2-2d+1=0$. The two coefficients have no common root,
so $w$ and $\bar h$ are constant as well. Hence, by the second line of
\eqref{eq:E5-derivatives}, $w=-1$ or $d=1/3$. If $w=-1$,
\eqref{eq:E5-Pi} and the third line of \eqref{eq:E5-derivatives}
require $6d^2+d-3=0$ and $(d-1)(3d-1)(6d-1)=0$; if $d=1/3$, they
require $13w-5=0$ and $(w+1)(25w-2)=0$. Both are contradictory.

\emph{Step 5: $D>4$ and $y/\kappa$ bounded.} We return to the unscaled
$m,j,y$. Since $y=O(\kappa)=O(\eta^{-D/2})$, we have
$ry=O(\eta^{D/2})=o(\eta^2)$, and \eqref{eq:E5-ry} gives
$m_1^2=\delta m_1$; hence $\delta=1$ and $m_1\in\{0,1\}$. Put
\[
  \epsilon=\frac1\kappa,\qquad v=\epsilon y,\qquad p_v=ev,\qquad
  \Lambda=\epsilon F,\qquad \mathcal R=\frac Uf=K+\frac maF ,
\]
and let $\mathcal A$ be the algebra generated by the basic functions,
all their basic derivatives and $1/a$, together with $\epsilon$, $j$,
$m$, $v$ and all their $e$-derivatives. The three operators
$e,\Lambda,\mathcal R$ map $\mathcal A$ into itself and preserve the
ideal $(\epsilon)=\epsilon\mathcal A$. Indeed, $L/f$, $t/\kappa$ and
$p_*/f$ are given by \eqref{eq:D1-flatness}, then $X/\kappa$ and $Y/f$
by \eqref{eq:D1-eLt}, which gives the action of $\Lambda$ on the
generators; the action of $\mathcal R$ is obtained from
\eqref{eq:D1-flatness} and \eqref{eq:D1-Um}; for higher $e$-derivatives
one uses the commutators below. Modulo $(\epsilon)$, with
$\varphi_1=p_v+(j-m)v$,
\begin{equation}\label{eq:E5-quotient-rules}
\begin{gathered}
  [e,\Lambda]=-j\Lambda,\qquad
  [e,\mathcal R]=-e+(m-G)\mathcal R+2v\Lambda,\\
  \Lambda v=j(1+v^2)-v\,p_v,\qquad
  \Lambda j=-(e+j)(\varphi_1+2vj),\\
  \mathcal Rv=-v(1+v^2),\qquad
  \mathcal Rj=-j+(m-G-2j)v^2,\\
  \mathcal Rm=2m-2j-G-(8j-6m+4G)v^2-8v\,p_v .
\end{gathered}
\end{equation}
For example $L/f=-v^2$, $t/\kappa=-\varphi_1-2vj$, $p_*/f=1+3v^2$ and
$Y/f=j-2v\varphi_1-mv^2$ modulo $(\epsilon)$; all terms beyond these
leading terms contain $\epsilon$. The exact commutators are
\[
\begin{aligned}
  [e,\Lambda]&=-j\Lambda+a\epsilon\mathcal R,\\
  [e,\mathcal R]&=-e+(m-G)\mathcal R+(2v-r\epsilon)\Lambda,\\
  [\Lambda,\mathcal R]&=\epsilon qe+\epsilon i\mathcal R
    +\frac Lf\,\Lambda ;
\end{aligned}
\]
they follow from the brackets $[e,F]=rU-mF$, $[e,U]$ and $[F,U]$ of
\eqref{eq:D1-connection}, together with $e\epsilon=(m-j)\epsilon$,
$\Lambda\epsilon=-\epsilon^2t$, $\mathcal R\epsilon=-\epsilon p_*/f$,
$Ff=2ft$, $ef=2(j-m)f$ and $rf=a$. On basic functions $\Lambda$ and
$\mathcal R$ act as $\epsilon F$ and $K+(m/a)F$. Since $r=a\epsilon^2$,
this verification does not use $c=0$, so \eqref{eq:E5-quotient-rules}
and its consequences in the quotient also hold when $ac<0$. Basic
functions must not be replaced by their values on the axis before
$\mathcal R$ is applied; for example, $\mathcal RG$ equals $m$ on the
axis. Moreover $\Lambda m\equiv0$, because $\Lambda m=\epsilon\,Fm$ and
$Fm\in\mathcal A$, and $[\Lambda,\mathcal R]\equiv(L/f)\Lambda$; hence
$\Lambda\mathcal Rm=\mathcal R\Lambda m+[\Lambda,\mathcal R]m\equiv0$
and, applying $\Lambda$ once more, $\Lambda^2\mathcal Rm\equiv0$ modulo
$(\epsilon)$.

The two remainders have different orders. After restriction to the
axis all generators of $\mathcal A$ are bounded and
$\epsilon=O(\eta^{D/2})$. By \eqref{eq:E5-quotient-rules} and the exact
commutators, $\Lambda Z=O(\eta)$ for every $Z\in\mathcal A$: the
$\Lambda$-derivatives of basic functions contain the factor $\epsilon$,
the leading terms of $\Lambda v$ and $\Lambda j$ have orders at least
one and two, and $e$-derivatives are handled by commuting with
\eqref{eq:E5-quotient-rules}. Moreover
$\Lambda\epsilon=-\epsilon\,t/\kappa=O(\epsilon\eta)$, since
$t/\kappa=-p_v-(3j-m)v+O(\epsilon)$. Hence
$\Lambda(\epsilon Z)=O(\eta^{D/2+1})$, and in particular
\[
  \Lambda\mathcal Rm=o(\eta^2),\qquad \Lambda^2\mathcal Rm=o(\eta^3).
\]
Indeed, when $\Lambda$ is applied once to the expression of
$\mathcal Rm$ in \eqref{eq:E5-quotient-rules}, the terms discarded all
contain $\epsilon$; applying $\Lambda$ again, the first remainder is
already $o(\eta^3)$, and applying \eqref{eq:E5-quotient-rules} to the
retained part produces new remainders that are $o(\eta^3)$ as well.
Precisely, give $m,j,G$ and the derivation $e$ weight one and $v$ weight
zero; the retained part of $\Lambda\mathcal Rm$ is homogeneous of weight
two. The errors $O(\epsilon)$ in the action on $m,j,G,v,p_v$ are
multiplied by factors of weight at least one. On the elements
$ep_v,ej,em$ of weight two, the exact formula
$\Lambda(eZ)=(e+j)\Lambda Z-a\epsilon\mathcal RZ$, which is the first
exact commutator, shows that the error is $o(\eta^3)$, since
$\mathcal Rp_v,\mathcal Rj,\mathcal Rm=O(\eta)$ and $e$ raises the order
of an error on the axis by at least one. Therefore the coefficient of
weight two of the retained part of $\Lambda\mathcal Rm$ and the
coefficient of weight three of the retained part of
$\Lambda^2\mathcal Rm$ must vanish.

Let $v_0=\lim v$ and $w_v=v_0^2$. Differentiate polynomially twice by
means of \eqref{eq:E5-quotient-rules} and substitute
\[
  [e^lm]_{l+1}=l!\,m_1,\quad [e^lj]_{l+1}=l!\,\bigl(m_1-\tfrac D2\bigr),
  \quad [e^lG]_{l+1}=0,\quad [v]_0=v_0,\quad [e^lv]_l=0\ (l>0),
\]
where the subscripts denote degrees in $\eta$; these values follow from
\eqref{eq:E5-normalisation} with $\delta=1$, from
$e\eta^{\kappa'}=(\kappa'+o(1))\eta^{\kappa'+1}$ and from $G=0$ on
$\gamma$. The coefficient of weight two of $\Lambda\mathcal Rm$ is
$v_0\Pi_A(w_v)$, and the coefficient of weight three of
$\Lambda^2\mathcal Rm$ is $\Pi_B(w_v)$, where $\Pi_A$ and $\Pi_B$ are
polynomials with
\begin{center}
\small
\begin{tabular}{@{}c|c|l@{}}
$m_1$ & $\Pi_B(0)$ & $\Res_{w_v}(\Pi_A,\Pi_B)$\\ \hline
$0$ & $D(2D^2+D-2)$ & $72D^3(D-2)(8D^2-7D+2)$\\
$1$ & $(D-2)^2(2D-1)$ &
$3(D-4)(3D-4)(80D^4-538D^3+1367D^2-1560D+672)$
\end{tabular}
\end{center}
These are computed with the recursion
$\Lambda(e^{l+1}Z)\equiv(e+j)\Lambda(e^lZ)$, keeping the weights above.
The quartic factor equals
$80(D-4)^4+742(D-4)^3+2591(D-4)^2+4032(D-4)+2352$, and $8D^2-7D+2$ has
negative discriminant. Hence for $D>4$ all entries of the table are
nonzero, so neither $v_0=0$ (since $\Pi_B(0)\neq0$) nor $v_0\neq0$ is
possible: in the latter case $\Pi_A(w_v)=\Pi_B(w_v)=0$, and the
resultant would vanish by Lemma~\ref{lem:A2-resultant}.

\emph{Step 6: $D>4$ and $y/\kappa$ has a pole.} Write
$y\sim y_0\eta^{-k_y}$; since $y/\kappa$ has a pole and
$y=O(\eta^{2-D})$ by \eqref{eq:E5-ry}, we have $D/2<k_y\le D-2$. Put
\[
  g=\frac{ey}y=(g_1+o(1))\eta,\quad g_1=-k_y\delta,\qquad
  R_*=\lim\frac{ry}{\eta^2}=\tfrac12(\delta m_1-m_1^2).
\]
Dividing $\mathcal P$ by $y^2\eta^2$ and $\mathcal H$ by $y^3\eta^2$ and
taking the leading terms gives
\[
\begin{aligned}
  0&=\tfrac32R_*+\tfrac12m_1j_1+\tfrac12m_1g_1+2j_1g_1-\delta g_1
    -2g_1^2,\\
  0&=2R_*+\tfrac52m_1^2-m_1j_1+\tfrac{11}2m_1g_1-4j_1g_1+4g_1^2
    +2\delta g_1 .
\end{aligned}
\]
The second plus twice the first is $5R_*+\frac52m_1^2+\frac{13}2m_1g_1$,
which equals $\frac12\delta m_1(5-13k_y)$ by the values of $R_*$ and
$g_1$; so $\delta m_1(5-13k_y)=0$. If $\delta=0$, then $m_1\neq0$,
$g_1=0$ and $j_1=m_1$, and the first equation gives
$-\frac14m_1^2=0$, which is impossible. Hence $\delta=1$, and $m_1=0$
because $k_y>2$; so $R_*=0$. This excludes $k_y=D-2$, for which
$ry/\eta^2\to ay_0/f_0\neq0$. With $\delta=1$, $m_1=0$, $R_*=0$,
$g_1=-k_y$ and $j_1=-D/2$, the first equation becomes
$k_y(D+1-2k_y)=0$; since $k_y<D-2=2k_y-3$, we obtain
\begin{equation}\label{eq:E5-pole-y}
  D=2k_y-1,\qquad k_y>3,\qquad j_1=\tfrac12-k_y .
\end{equation}

We use one more transverse compatibility condition. Put
\[
  T=\frac1y,\qquad \phi=\frac f{y^2},\qquad \mathcal F=\frac Fy,
  \qquad \mathcal U=\frac U{y^2} ;
\]
basic functions must never be replaced by their axis values first. By
\eqref{eq:E5-pole-y}, $T=O(\eta^{k_y})$, $\phi$ has order exactly one,
and $T/\phi=O(\eta^{k_y-1})=o(\eta^2)$. To control remainders, let
$\mathfrak C$ be the algebra generated by the basic functions (including
$1/a$), $T$, $\phi$, $T/\phi$, $m$, $j$, $g$ and their $e$-derivatives;
note $r=aT(T/\phi)$. We write $O_{\mathfrak C}(T)$ for an element of
$T\mathfrak C$, and similarly $O_{\mathfrak C}(T/\phi)$. The following
expansions show directly that $\mathcal F$ and $\mathcal U$ preserve
$\mathfrak C$:
\begin{equation}\label{eq:E5-AB}
\begin{aligned}
  \mathcal Fm&=O_{\mathfrak C}(T/\phi), &
  \mathcal Um&=\mathcal T_1+\phi(2m-2j-G)+O_{\mathfrak C}(T),\\
  \mathcal F\log y&=-2g-m+\phi j+O_{\mathfrak C}(T), &
  \mathcal U\log y&=2+O_{\mathfrak C}(T),\\
  \mathcal F\log f&=-2g-4j+O_{\mathfrak C}(T), &
  \mathcal U\log f&=6+2\phi+O_{\mathfrak C}(T),\\
  \mathcal Fj&=-(e+g+m)(g+2j)+O_{\mathfrak C}(T/\phi), &
  \mathcal Uj&=m-G-2j-\phi j+O_{\mathfrak C}(T),
\end{aligned}
\end{equation}
where $\mathcal T_1=-8g-2m-4G$; here a logarithmic derivative simply
means the derivative divided by the function. Specifically,
\eqref{eq:D1-flatness} gives
\[
  \frac L{y^2}=-1+O_{\mathfrak C}(T),\qquad
  \frac ty=-g-2j+O_{\mathfrak C}(T),\qquad
  \frac{p_*}{y^2}=3+\phi+O_{\mathfrak C}(T),
\]
and solving \eqref{eq:D1-eLt} for $X,Y$ and substituting into
\eqref{eq:D1-flatness} and \eqref{eq:D1-Um} gives \eqref{eq:E5-AB}.
For $g$ and for higher derivatives we use
\begin{equation}\label{eq:E5-AB-commutators}
\begin{aligned}
  [e,\mathcal F]&=\frac{aT}\phi\,\mathcal U-(g+m)\mathcal F,\\
  [e,\mathcal U]&=-\phi e+(2j-m-G-2g)\mathcal U+(2-rT)\mathcal F,\\
  [\mathcal F,\mathcal U]&=T\phi qe+(Ti+\mathcal F\log\phi)\mathcal U
    +\Bigl\{\frac{L-p_*}{y^2}+\mathcal U\log y\Bigr\}\mathcal F,
\end{aligned}
\end{equation}
where $i=eq+Gq$; these follow from the brackets of
\eqref{eq:D1-connection} and $eT=-gT$, and the last identity also
follows from $[F,U/f]=qe+i\,U/f+(L-p_*)F/f$. On basic functions
$\mathcal U=\phi(K+(m/a)F)$ and $\mathcal F=TF$, so the coefficients
stay in $\mathfrak C$. This proves that $\mathcal F$ and $\mathcal U$
preserve $\mathfrak C$, and the logarithmic derivatives in
\eqref{eq:E5-AB} show that they also preserve the ideals $T\mathfrak C$
and $(T/\phi)\mathfrak C$.

To check the final leading term we keep in \eqref{eq:E5-AB} and
\eqref{eq:E5-AB-commutators} only the orders needed. Put
\[
  \Gamma_1=4m+2G-4j+8g,\qquad A_1=-2eg-em-(g+m)(2g+m),\qquad
  Q_1=-2g-2m+4j .
\]
Applying \eqref{eq:E5-AB-commutators} to $\log y$ gives
\begin{equation}\label{eq:E5-g}
\begin{aligned}
  \mathcal Ug&=\Gamma_1+\phi(g-2j)+O_{\mathfrak C}(T),\\
  \mathcal Fg&=A_1+(e+g+m)(\phi j)+O_{\mathfrak C}(T/\phi),\\
  -\mathcal F\log\phi&=Q_1+2\phi j+O_{\mathfrak C}(T).
\end{aligned}
\end{equation}
The last identity of \eqref{eq:E5-AB-commutators}, applied to $m$ and
rearranged, gives
\begin{equation}\label{eq:E5-final}
  0=-8A_1+Q_1\mathcal T_1+\mathcal E_r ,
\end{equation}
where $\mathcal E_r$ and $\mathcal U\mathcal E_r$ are $o(\eta^2)$ after
restriction to the axis. We list the errors, in order not to apply
estimates valid on the axis to transverse derivatives:
\begin{itemize}
\item the elements of $T\mathfrak C$ and $(T/\phi)\mathfrak C$ and their
  $\mathcal U$-derivatives are $o(\eta^2)$; in particular
  $\mathcal Fm$, $\mathcal FG$ and their $\mathcal U$-derivatives may be
  discarded;
\item $m,j,g,G$ and their first $\mathcal U$-derivatives are $O(\eta)$
  on the axis, by \eqref{eq:E5-AB}, \eqref{eq:E5-g} and
  $\mathcal UG=\phi m$ on the axis; their first $e$-derivatives, and
  $\mathcal U$ applied to these, are $O(\eta^2)$: commuting with
  $[e,\mathcal U]$, the $\mathcal F$-terms of \eqref{eq:E5-AB} and
  \eqref{eq:E5-g} are $O(\eta^2)$, and $e$ raises the order on the axis
  by at least one; moreover $\mathcal U\phi=O(\eta)$ and
  $e\phi=2(j-m-g)\phi$;
\item the remaining quantities not among the main terms of
  \eqref{eq:E5-final} contain an explicit factor $\phi$ and, in
  addition, two factors of the first kind or one of the second kind,
  for instance $\mathcal F(\phi j)=\phi(\mathcal Fj+j\mathcal F\log\phi)$
  and $(e+g+m)(\phi j)$; by the two previous points they and their first
  $\mathcal U$-derivatives are $o(\eta^2)$.
\end{itemize}
Now apply $\mathcal U$ to \eqref{eq:E5-final} and take the coefficient
of $\eta^2$, using the product rule and the following table of
$\mathcal U$-derivatives, in which each entry is taken at its first or
second order:
\begin{center}
\small
\begin{tabular}{@{}c|cccccc@{}}
 & $m$ & $j$ & $g$ & $G$ & $em$ & $eg$\\ \hline
$\mathcal U(\cdot)$ & $\mathcal T_1$ & $m-G-2j$ & $\Gamma_1$ & $0$ & $0$ &
$4em-4ej+8eg-(2j-m-G-2g)\Gamma_1-2A_1$
\end{tabular}
\end{center}
The zero in the column of $em$ requires the tube formula: $m=o(\eta)$,
and $Kc=Fc=0$ on the axis (Lemmas~\ref{lem:D8-c-zero}
and~\ref{lem:D1-axis-values}); applying $\mathcal U$ to
$em=(e\log|a|-G)m+m^2+2ry-r^2-ac$, the right-hand side is $o(\eta^2)$
on the axis, since $ry=aT/\phi$. The last column follows from
\eqref{eq:E5-AB-commutators}, \eqref{eq:E5-g} and $eG=0$. Substituting
\[
  [m]_1=[G]_1=[em]_2=0,\qquad [j]_1=[ej]_2=\tfrac12-k_y,\qquad
  [g]_1=[eg]_2=-k_y
\]
gives
\[
  0=\bigl[\mathcal U(-8A_1+Q_1\mathcal T_1)\bigr]_2=-32(k_y-1)(k_y+1),
\]
which contradicts $k_y>3$. All cases are excluded, and the lemma is
proved.
\end{proof}

\parhead{Facts verified by the certificates}
Certificate~\cert{sec08_stationary/sec08_05_open_tube_expansions}
verifies the following facts used in the proof above. (i) The leading
parts \eqref{eq:E5-leading}: after $f,y,ey$ are replaced by
$\eta^{-D}F_0$, $\eta^{2-D}Y_0$, $\eta^{3-D}\mathcal E_{2-D}Y_0$, every
monomial of the scaled equations is a power of $\eta$ times a power of
$\eta^D$ whose order, which is affine in $D$, is nonnegative at $D=2$
and at $D=4$; the terms of order zero at both ends give the leading
terms for $2<D<4$, and those of order zero at $D=4$ give the leading
terms for $D=4$. (ii) The rules \eqref{eq:E5-quotient-rules} and the
exact commutators: after removal of the stated leading terms the
remainders lie in $\epsilon\mathcal A$, that is, they contain no
negative powers of $\epsilon$; the same holds for the consequences of
these rules used in Sections~\ref{sec:E6} and~\ref{sec:E8}. (iii) The
expansions \eqref{eq:E5-AB}--\eqref{eq:E5-g}: after removal of the
factor $T$ or $T/\phi$, the remaining terms are polynomials in
$T,\phi,T/\phi$ with coefficients in the algebra generated by the
basic functions, $m$, $j$, $g$ and their $e$-derivatives; the basic
functions are kept as functions on the tube.

Certificate~\cert{sec08_stationary/sec08_05_rank_one_stationary_poles}
verifies the leading terms of $\mathcal P$ and $\mathcal H$ used in
Steps~1 and~6. They are obtained by assigning affine weights to
$r,m,j,y$ and $e$ ($n$ having the weight opposite to that of $r$),
checking the lower bounds for the orders at all vertices and along all
unbounded rays of the regions of weights, and keeping the terms that
attain equality; in Step~6 the region $D>4$, $D/2<k_y\le D-2$ is given
by the vertex $(4,2)$ and the rays $(1,1)$, $(2,1)$ in the
$(D,k_y)$-plane, and the boundary $k_y=D-2$ needs only the first ray.
The same certificate verifies \eqref{eq:E5-Pi},
\eqref{eq:E5-derivatives}, the resultants of Step~4, the two transverse
differentiations of Step~5 together with the table of $\Pi_B(0)$ and
$\Res_{w_v}(\Pi_A,\Pi_B)$, the final comparison of Step~6, and the
leading terms used in the proof of Proposition~\ref{prop:E5-constant}
below.

\begin{proposition}[Rank one]\label{prop:E5-constant}
Assume $a_0\neq0$ and $c=0$ on $\gamma$, and let $I_S$ and $\mathbb L$
be as in Section~\ref{sec:E1}. Then $W=(1+G_*^2)/f$ is a positive
constant, $f$ has no moving poles, and $S$ is constant on $I_S$.
Moreover, with $\lambda=m/r$ and $A_W=aW$,
\begin{equation}\label{eq:E5-W-param}
  r=\frac{A_W}{1+\lambda^2},\quad f=\frac{1+\lambda^2}W,\quad
  j=\frac{\lambda(A_W+e\lambda)}{1+\lambda^2},\quad
  y=\frac{(1-\lambda^2)(A_W+e\lambda)}{2(1+\lambda^2)},\quad
  S=\frac{(A_W+e\lambda)^2}4 .
\end{equation}
\end{proposition}

\begin{proof}
At a moving pole, \eqref{eq:E4-normal-form} with $c=0$ gives $m_0=0$,
so $m=O(s^2)$; then $em=m^2+2ry-r^2$ with $r=O(s^2)$ and $y=O(1)$ gives
$em=O(s^2)$, hence $m=O(s^3)$. Hence $G_*=-mf/a=O(s)$ and
$W=(1+G_*^2)/f\to0$. At the points where $f$ is bounded, $W$ is bounded
by Proposition~\ref{prop:E1-bounded}; at a stationary pole,
$W=1/f+m^2f/a^2$ is bounded by Lemma~\ref{lem:E5-stationary}. Thus $W$
has no pole at any point of $\mathbb L$, and by
Lemma~\ref{lem:A2-constancy} it is constant; it is positive on the real
arc by Lemma~\ref{lem:E1-arcs}(a). This excludes moving poles, at which
$W\to0$.

Since $G_*=-m/r=-\lambda$, we have $f=(1+\lambda^2)/W$ and
$r=a/f=A_W/(1+\lambda^2)$, so that $m=\lambda r$. The formula for $j$ in
\eqref{eq:E5-W-param} follows from $j=m+\frac12ef/f$ with
$ef/f=2\lambda\,e\lambda/(1+\lambda^2)$. The formula for $y$ follows
from $2ry=em-m^2+r^2$, where $em=r\,e\lambda+\lambda\,er$,
$er=-r\,ef/f$, so that $em=r(1-\lambda^2)e\lambda/(1+\lambda^2)$, and
$r^2-m^2=r^2(1-\lambda^2)$; no division by $\lambda$ occurs. Then
$S=j^2+y^2=(A_W+e\lambda)^2\bigl(\lambda^2+\frac14(1-\lambda^2)^2\bigr)
/(1+\lambda^2)^2=(A_W+e\lambda)^2/4$. If $\lambda$ is bounded at a
point, so is $f$, and $S$ is bounded there by
Proposition~\ref{prop:E1-bounded}. Every pole of $\lambda$ is a pole of
$f$, hence, as there are no moving poles, a zero of the derivation. At
such a point $S$ is bounded if $e\lambda$ is. Suppose that $e\lambda$
has a pole, and write $e\lambda\sim c_\lambda\lambda^{\kappa'}$ with
$c_\lambda\neq0$; we use $\lambda$ as a local parameter at infinity,
allowing fractional powers. Here $\kappa'>0$ because $e\lambda$ has a
pole, and $\kappa'\le1$ because at a zero of the derivation $e$ does not
increase pole orders (Definition~\ref{def:E1-points}(i)); thus $e$
raises the degree in $\lambda$ by at most $\kappa'-1$. If $0<\kappa'<1$,
then \eqref{eq:E5-W-param} gives $j\sim c_\lambda\lambda^{\kappa'-1}$,
$y\sim-\frac12c_\lambda\lambda^{\kappa'}$ and $m=O(\lambda^{-1})$, and
the unique top term of $\mathcal P$ in \eqref{eq:D5-P} is
\[
  -\tfrac14f\,(ej)\sim-\frac{(\kappa'-1)c_\lambda^2\lambda^{2\kappa'}}
  {4W},
\]
a contradiction. Here the term $\frac18fa\bigl(Kc-c(h+3)\bigr)$ of
\eqref{eq:D5-P}, which would otherwise dominate, vanishes because $c=0$
and $Kc=0$ on the axis (Lemma~\ref{lem:D8-c-zero}). If $\kappa'=1$, then
$j\to c_\lambda$, $ey/y\to c_\lambda$, $e^2y/y\to c_\lambda^2$ and
$m\to0$, while $\mathcal H/(fy)\to-\frac94c_\lambda^2\neq0$. Indeed,
$f=(1+\lambda^2)/W$ has a pole of order two in $1/\lambda$, $r=a/f\to0$,
and $y\sim-\frac12c_\lambda\lambda$, so that
$y^2/f\to w=\frac14Wc_\lambda^2\neq0$; the elements $j$, $m$, $e^kj$ and
$e^ky/y$ are bounded, and $ej\to0$, $e(ey/y)\to0$, because at a zero of
the derivation $e$ maps bounded elements to elements that vanish at the
point. These are the orders of Section~\ref{sec:D8}, where $j$ is
bounded and $y$ has half the pole order of $f$. Hence the computation
in the proof of Lemma~\ref{lem:D8-leading}, with the value at the point
in place of the constant term in $r$, shows that the limit of
$\mathcal H/(fy)$ is the expression for $\mathcal H_0$
in~\eqref{eq:D8-leading} at $m=0$, $j_*=\varphi=c_\lambda$,
$j_*'=\varphi'=0$ and $ac=0$. There the
coefficient of $w$ vanishes, and the remaining terms give
$-2c_\lambda^2-\frac12c_\lambda^2+\frac14c_\lambda^2=-\frac94c_\lambda^2$.
Both cases are impossible. Hence $S$ is bounded at every point of
$\mathbb L$, and by Lemma~\ref{lem:A2-constancy} it is constant.
\end{proof}


\subsection{Stationary poles in the full-rank case: classification}\label{sec:E6}

Sections~\ref{sec:E6}--\ref{sec:E11} prove that in the full-rank case
$ac<0$ the strain modulus $S=j^2+y^2$ is constant on every connected
component of $\{S\neq0\}\subset\gamma$. Together with
Proposition~\ref{prop:E5-constant} for the rank-one case $c=0$ and a
gluing argument along the closed axis (Lemma~\ref{lem:E11-gluing}), this
shows that $S$ is either a positive constant on $\gamma$ or identically
zero. Sections~\ref{sec:E12} and~\ref{sec:E13} show that $\gamma$ is a
round circle in both cases (Theorem~\ref{thm:nondeg-circle}).

The proof of constancy has a local and a global part. Locally, at a
stationary pole of $f$, we work in the algebra $\mathcal A$ generated
over the basic functions by $\epsilon=f^{-1/2}$, $m$, $j$, $v=\epsilon y$
and their $e$-derivatives. The transverse operators $\Lambda=\epsilon F$
and $\mathcal R=U/f$ preserve $\mathcal A$, and the identities
$\Lambda\mathcal R^km\in\epsilon\mathcal A$ hold exactly on the tube.
Evaluated at the pole by means of the transverse variation along
$\Lambda$, which assigns to $u\in\mathcal A$ the value of $\Lambda u$ at
the pole, these identities force $j\to0$ or $j\to m_*/3$, where
$m_*=\lim m$ (Section~\ref{sec:E7}). In the first case we evaluate them
by means of the second transverse variation, which assigns to
$u\in\mathcal A$ the value of $\epsilon F^2u$ at the pole; they then
determine $h$, $I$ and $Kc/c$ as functions of one real number
$w=\lim y^2/f$, which is the same at all such poles, and they express
$Fh$, $Kh$ and $K^2c$ through $w$ and the other basic constants
(Section~\ref{sec:E8}). The second transverse variation is also used to
exclude the second case (Section~\ref{sec:E9}). Comparing the basic
constants obtained at poles of different kinds shows that different kinds of poles do not coexist.
Globally, suitable combinations of $f$, $mf$, $m^2f+a^2/f$ and their
$e$-derivatives have no pole at any point of the state field and are
therefore constant (Lemma~\ref{lem:A2-constancy}). This determines the
Gram entries $f$, $G_*$, $W$ as explicit functions on an algebraic
curve, and the relation $\mathcal P=0$ then fails: by a resultant
computation in Section~\ref{sec:E9}, and because a positive definite
quadratic form would have to vanish in Section~\ref{sec:E10}. In the
remaining configuration, in which all poles of $f$ are moving poles, the
condition $y=y_0+O(s^2)$ at moving poles contradicts the explicit form
of a rational function on that curve (Section~\ref{sec:E11}).

In this subsection we show that at a stationary pole of $f$ in the
full-rank case the functions $m$ and $j$ stay bounded
(Lemma~\ref{lem:E6-bounded}), and that either $y$ is bounded and
$j\to0$ (Lemma~\ref{lem:E6-vzero}) or $y$ grows exactly like
$\kappa=1/\epsilon$ (Lemma~\ref{lem:E6-unbounded}). We then show that
stationary poles with bounded $y$ do not coexist with moving poles, and
we derive the expansion of the axis states at moving poles that is used
in Sections~\ref{sec:E9}--\ref{sec:E11} (Proposition~\ref{prop:E6-coexist}).
The proofs use the frame
equations of Section~\ref{sec:D1}, the results of
Sections~\ref{sec:E1}--\ref{sec:E5} collected in
\textup{(\ref{rem:E6-regular})}--\textup{(\ref{rem:E6-algebra})} below,
and the leading parts of the axis polynomials computed in
Lemma~\ref{lem:D8-leading}. The results are used in
Sections~\ref{sec:E7}--\ref{sec:E12}.

\parhead{Standing assumptions}
Up to Proposition~\ref{prop:E11-no-moving} we keep the setting fixed in
Section~\ref{sec:E1}: $a_0\neq0$; $I_S\subset\gamma$ is a connected
component of $\{S\neq0\}$; $\mathbb L$ is the state field of $I_S$
(Definition~\ref{def:D1-state-field}), of transcendence degree one, with
the nonzero derivation $e$; and points of $\mathbb L$ are understood as
in Definition~\ref{def:E1-points}. Recall from that definition that a
pole of $f$ is a \emph{moving pole} if it is a finite-time point, and a
\emph{stationary pole} if it is a zero of the derivation. At a zero of
$e$ the derivation does not increase pole orders, $e$ maps bounded
elements to elements that vanish at the point, and if an element $g$ has
order $l$ in the local parameter $\tau$, then $eg/g\to l\lim(e\tau/\tau)$;
in particular every logarithmic derivative has a finite limit. In
Sections~\ref{sec:E6}--\ref{sec:E10} we assume moreover $ac<0$, the
full-rank case of Definition~\ref{def:setting-cases}; the rank-one case
$c=0$ is settled by Proposition~\ref{prop:E5-constant}. The \emph{real
arc} is the arc $I_S$ itself, on which the axis states are real-valued
functions of the arclength, as opposed to the points of $\mathbb L$,
which are complex branches.

\parhead{Local notation}
The notation of Sections~\ref{sec:nondeg-reduction} and~\ref{sec:E1} is
in force: $f=\kappa^2$, $r=a/f$, $n=1/r$, $U=fK+nmF$, $z=y+q/2$, the
functions $m,j,y,L,t$, $p_*=U\log\kappa$, $X=Fj$, $Y=Fy$ and
$\Delta_*=S-q^2/4$, the divergence $G=\divg e$, the structure functions
$a,c,h,i,q$ of the frame, and $I=Fa/a$, $A=ea/a$ (Section~\ref{sec:D1}).
The letter $K$ denotes the frame field $[e,F]/a$; the matrix $K$ of
Definition~\ref{def:axisymmetry} does not occur in
Sections~\ref{sec:nondeg-reduction} and~\ref{sec:nondeg-curves}. As in
Proposition~\ref{prop:D1-axis-equations}, $\mathcal P=\frac18\mathcal
B_{eU}m$ and $\mathcal H=\frac18\mathcal B_{FU}m$ are the bracket
defects~\eqref{eq:D1-defects} applied to $m$ and restricted to $\gamma$,
and $\mathcal C_U$ is the restriction to $\gamma$ of $U\mathcal P$,
where $U$ is applied to $\mathcal P$ on the open tube; all three vanish
on $\gamma$. Derivatives of basic functions along the frame fields
$e,F,K$ are basic (Lemma~\ref{lem:setting-basic}); thus $Kc$, $K^2c$,
$Kh$, $Fh$, $FI$ and $Kq$ are basic, and on $\gamma$ all basic functions
are constants. On $\gamma$, $e$ annihilates basic functions, and $G=A=0$,
$FG=a$, $KG=0$, $Fq=0$ and $i=0$ (Lemma~\ref{lem:D1-axis-values}). The
imaginary unit is written $\iu$, to distinguish it from the structure
function $i$. We put
\[
  \epsilon=f^{-1/2}=1/\kappa,\qquad v=\epsilon y,\qquad p_v=ev,\qquad
  \mathcal R=U/f=K+\frac maF,\qquad \Lambda=\epsilon F,
\]
the sign of $\epsilon$ being chosen on each branch. Transverse
derivatives (along $F$, $K$, $U$, $\mathcal R$, $\Lambda$) are always
computed on the open tube, then restricted to $\gamma$, and then
evaluated at the point (Remark~\ref{rem:A2-restriction}). For a function
$u$ on the tube, $\atpt u$ denotes the value at the point under
consideration of the restriction of $u$ to $\gamma$, when it exists;
thus $m_*=\atpt m$ and $j_*=\atpt j$. In
Sections~\ref{sec:E6}--\ref{sec:E9} the letters $u,u'$ always denote such
functions, mostly elements of the algebra $\mathcal A$
of~\textup{(\ref{rem:E6-algebra})}; the quasisymmetry $u$ occurs only in
Section~\ref{sec:E13}. On $\gamma$, by~\eqref{eq:D1-connection}
and~\eqref{eq:D1-derivatives} with $A=G=0$,
\begin{equation}\label{eq:E6-axis}
  e\log\epsilon=m-j,\qquad em=m^2+2ry-r^2-ac .
\end{equation}

\parhead{Facts used from Sections~\ref{sec:E1}--\ref{sec:E5}}
\begin{enumerate}[label=\textup{(F\arabic*)},ref=F\arabic*]
\item\label{rem:E6-regular} Put $G_*=-mf/a$ and $W=(1+G_*^2)/f$; then $f$,
  $G_*$, $W$ are the Gram entries $F\cdot F$, $F\cdot K$, $K\cdot K$,
  and $fW-G_*^2=1$ (Lemma~\ref{lem:E1-arcs}). At every point at which
  $f$ is bounded, the functions $f,G_*,W,ef,eG_*,eW$ and $S$ are bounded
  (Proposition~\ref{prop:E1-bounded}).
\item\label{rem:E6-moving} At a moving pole, with local time $s$, $es=1$,
  the expansions of $f$, $m$ and $y$ in $s$ contain only integral powers
  of $s$; they are convergent Laurent series in $s$, and
  \[
    f=-4s^{-2}+O(1),\qquad m=m_0-m_0^2s+O(s^2),\qquad
    2m_0^2=ac,\qquad y=O(1);
  \]
  if $ac<0$, also $I=0$ and $Kc=\tfrac12(9+3h)c$
  (Proposition~\ref{prop:E4-moving-pole}).
\item\label{rem:E6-algebra} Let $\mathcal A$ be the algebra generated by
  the basic functions, all their derivatives along $e,F,K$ and $1/a$,
  together with $\epsilon,m,j,v$ and all their $e$-derivatives. Then
  $e$, $\mathcal R$ and $\Lambda$ map $\mathcal A$ into itself and
  preserve the ideal $(\epsilon)=\epsilon\mathcal A$; the exact
  commutators are
  \begin{equation}\label{eq:E6-commutators}
    [e,\Lambda]=-j\Lambda+a\epsilon\mathcal R,\qquad
    [e,\mathcal R]=-e+(m-G)\mathcal R+(2v-r\epsilon)\Lambda,\qquad
    [\Lambda,\mathcal R]=\epsilon qe+\epsilon i\mathcal R+\frac Lf\Lambda ,
  \end{equation}
  with $\Lambda\epsilon=-\epsilon^2t$ and $\mathcal R\epsilon=-\epsilon
  p_*/f$; on basic functions $\Lambda$ and $\mathcal R$ act as
  $\epsilon F$ and $K+(m/a)F$. Modulo $(\epsilon)$ one has
  $\Lambda m\equiv0$, $\Lambda g\equiv0$ for basic $g$, and
  \begin{equation}\label{eq:E6-algebra}
  \begin{gathered}
    \Lambda v\equiv j(1+v^2)-vp_v,\qquad
    \Lambda j\equiv(e+j)\bigl((m-3j)v-p_v\bigr),\\
    \mathcal Rv\equiv-v(1+v^2),\qquad
    \mathcal Rj\equiv-j+(m-G-2j)v^2,\\
    \mathcal Rp_v\equiv-v^2p_v+(m-G-2j)v(1+v^2),\\
    \mathcal Rm\equiv2m-2j-G-(8j-6m+4G)v^2-8vp_v,\qquad
    em\equiv(A-G)m+m^2-ac .
  \end{gathered}
  \end{equation}
  This is proved in Section~\ref{sec:E5} (see~\eqref{eq:E5-quotient-rules}
  and the exact commutators that follow it) without using $c=0$; the
  formula for $\mathcal Rp_v$ follows from
  $\mathcal R(ev)=e(\mathcal Rv)-[e,\mathcal R]v$, and the formula for
  $em$ from~\eqref{eq:D1-derivatives} and
  $2ry-r^2=2a\epsilon v-a^2\epsilon^4$.
\end{enumerate}
The commutators~\eqref{eq:E6-commutators} and the
congruences~\eqref{eq:E6-algebra} are verified by
certificate~\cert{sec08_stationary/sec08_05_open_tube_expansions}.

By~\eqref{eq:E6-commutators}, $[\Lambda,\mathcal R]\equiv(L/f)\Lambda$
modulo $(\epsilon)$ on $\mathcal A$, where $L/f=\epsilon^2L$ lies in
$\mathcal A$ because $L=ej+j^2-z^2+2ry$ by~\eqref{eq:D1-flatness}, with
$\epsilon z=v+\frac12\epsilon q$ and $\epsilon^2 ry=a\epsilon^3v$. Since
$\Lambda m\in(\epsilon)$,
induction on $k$ gives
\begin{equation}\label{eq:E6-LRm}
  \Lambda\mathcal R^km\in(\epsilon)\qquad(k\ge0).
\end{equation}
Indeed, if $\Lambda\mathcal R^km\in(\epsilon)$, then
$\Lambda\mathcal R^{k+1}m=\mathcal R(\Lambda\mathcal R^km)
+[\Lambda,\mathcal R]\mathcal R^km\equiv(L/f)\,\Lambda\mathcal R^km
\equiv0$, because $\mathcal R$ preserves $(\epsilon)$. This is an exact
identity between functions on the tube.

\begin{lemma}\label{lem:E6-bounded}
At a stationary pole, $m$, $j$, $ry$ and $e\log\kappa$ have finite
limits $m_*$, $j_*$, $\atpt{ry}$ and $k_*$, and
\[
  j_*=m_*+k_*,\qquad \atpt{ry}=\tfrac12(ac-m_*^2).
\]
\end{lemma}

\begin{proof}
Suppose $m$ has a pole. Normalise the pole order of $f$ to $1$ and let
$\pi_m>0$ be that of $m$. Since $e\log\epsilon=m-j$ is bounded (a
logarithmic derivative at a zero of $e$), $j\sim m$. Since $e$ does not
increase pole orders, $em=m^2+2ry-r^2-ac$ has pole order at most
$\pi_m$, while $r\to0$; hence $2ry=-m^2+O(m)$, that is,
$ry\sim-m^2/2$. Consequently $j$ and its $e$-derivatives have pole order
at most $\pi_m$, and $y=(ry)/r$ and its $e$-derivatives have pole order
at most $1+2\pi_m$. In $\mathcal P$, written out in~\eqref{eq:D5-P},
exactly the two monomials $\tfrac12mjy^2$ and $\tfrac32ry^3$ reach the
order $2+6\pi_m$, as in the proof of Lemma~\ref{lem:E1-zero}; this is
verified by
certificate~\cert{sec08_stationary/sec08_06_stationary_pole_orders}.
Hence
\[
  \mathcal P\sim\tfrac12\bigl(mjy^2+3ry^3\bigr)
  \sim\tfrac12\bigl(m^2-\tfrac32m^2\bigr)y^2=-\tfrac14m^2y^2\neq0,
\]
which contradicts $\mathcal P=0$. So $m\to m_*$. Then $e\log\kappa=j-m$
is bounded, as a logarithmic derivative at a zero of $e$, so
$j\to j_*=m_*+k_*$; and $em\to0$, $r\to0$ give
$2\atpt{ry}=ac-m_*^2$.
\end{proof}

\begin{lemma}\label{lem:E6-vzero}
At a stationary pole at which $v=\epsilon y\to0$, one has $m_*^2=ac$ and
$j_*=0$. In particular this holds at every stationary pole at which $y$
is bounded.
\end{lemma}

\begin{proof}
Since $ry=a\epsilon v\to0$, Lemma~\ref{lem:E6-bounded} gives
$m_*^2=ac\neq0$. All generators of $\mathcal A$ are bounded at the pole
($m$ and $j$ by Lemma~\ref{lem:E6-bounded}, $v$ by assumption), so every
element of $\mathcal A$ is bounded there, and its $e$-derivative tends
to zero. By~\eqref{eq:E6-LRm}, $\Lambda^2\mathcal Rm\in(\epsilon)$. We
compute $\Lambda^2\mathcal Rm$ modulo $(\epsilon)$ by applying $\Lambda$
twice to the formula for $\mathcal Rm$ in~\eqref{eq:E6-algebra}, with
the values of $\Lambda$ on the generators given there and
$[e,\Lambda]\equiv-j\Lambda$ for their $e$-derivatives, and only
afterwards reduce modulo the ideal $\mathfrak v$ of $\mathcal A/(\epsilon)$
generated by $v$ and all $e^kv$. (The ideal $\mathfrak v$ is not stable under $\Lambda$, since
$\Lambda v\equiv j(1+v^2)-vp_v$; it is stable under $e$ and, by
\eqref{eq:E6-algebra} and $\mathcal R(eu)=e(\mathcal Ru)-[e,\mathcal R]u$,
under $\mathcal R$.) The result is
\begin{equation}\label{eq:E6-L2}
  \tfrac12\Lambda^2\mathcal Rm\equiv
  e^2j+(2j-m)\,ej-j\,em+4j^2(m-G-2j)
  \pmod{(\epsilon)+\mathfrak v};
\end{equation}
for instance $\Lambda^2j\equiv-(e+2j)\bigl(ej+(4j-m)j\bigr)$. This
formula is verified by
certificate~\cert{sec08_stationary/sec08_05_open_tube_expansions}. At the
pole, $v$ and all $e^kv$ tend to zero, the $e$-derivatives of $j$ and
$m$ tend to zero and $G\to0$. Since the left side of~\eqref{eq:E6-L2}
lies in $(\epsilon)$, the right side tends to zero:
\[
  4j_*^2(m_*-2j_*)=0 .
\]

Suppose $m_*=2j_*\neq0$, and let $\Phi$ be the right side
of~\eqref{eq:E6-L2}. Then $\Phi$ lies in $(\epsilon)+\mathfrak v$, and
since $\mathcal R$ preserves $(\epsilon)$ and $\mathfrak v$,
$\mathcal R\Phi\to0$ at the pole. Modulo $(\epsilon)+\mathfrak v$ we
have $\mathcal Rj\equiv-j$, $\mathcal Rm\equiv2m-2j-G$ and, by
$[e,\mathcal R]$ in~\eqref{eq:E6-commutators},
$\mathcal R(eu)\equiv e(\mathcal Ru)+eu-(m-G)\mathcal Ru$; moreover
$\mathcal RG=KG+(m/a)FG=m$ on $\gamma$. Hence, at the pole,
\[
  \begin{gathered}
  \atpt{\mathcal Rj}=-j_*,\qquad \atpt{\mathcal Rm}=2m_*-2j_*,\qquad
  \atpt{\mathcal RG}=m_*,\\
  \atpt{\mathcal R(ej)}=m_*j_*,\qquad
  \atpt{\mathcal R(e^2j)}=-m_*^2j_*,\qquad
  \atpt{\mathcal R(em)}=2j_*m_*-2m_*^2 .
  \end{gathered}
\]
Applying $\mathcal R$ to $\Phi$ term by term and using that $ej$ and
$em$ vanish at the point, we obtain
\[
  \atpt{\mathcal R\Phi}=-m_*^2j_*+(2j_*-m_*)m_*j_*-j_*(2j_*m_*-2m_*^2)
  -8j_*^2(m_*-2j_*)+4j_*^2m_*=4j_*^2(4j_*-m_*),
\]
where the last two terms come from $\mathcal R$ applied to
$4j^2(m-G-2j)$, with $\atpt{\mathcal Rm-\mathcal RG-2\mathcal Rj}=m_*$.
For $m_*=2j_*$ this equals $8j_*^3=4m_*j_*^2\neq0$, a contradiction; the
value $8j_*^3$ is also verified by
certificate~\cert{sec08_stationary/sec08_05_open_tube_expansions}. Hence
$j_*=0$. If $y$ is bounded, then $v=\epsilon y\to0$.
\end{proof}

We next recall the leading parts of the axis polynomials from
Section~\ref{sec:D8}. Let $\varphi=ey/y$ and $w_y=y^2/f$, and write
$\mathcal P/f$, $\mathcal H/(fy)$ and $\mathcal C_U/f^2$ in terms of
$m,j,\varphi,w_y$, their $e$-derivatives (denoted by a prime), the basic
functions and $\epsilon$. Their parts without explicit powers of
$\epsilon$ are
\begin{equation}\label{eq:E6-leading}
\begin{aligned}
  \mathcal P_0={}&\tfrac18\bigl[-(h+2)m^2+6mj+2mcI-ac(h+3)+aKc-2j'\bigr]\\
  &+w_y\bigl[\tfrac12(mj+m\varphi)+2j\varphi+\tfrac14ac-\varphi'-2\varphi^2\bigr],\\
  \mathcal H_0={}&mj+\tfrac14m\varphi-2j^2-\tfrac12j\varphi-\tfrac12j'
     +\tfrac14(\varphi'+\varphi^2)\\
  &+w_y\bigl[\tfrac52m^2-mj+\tfrac{11}2m\varphi-4j\varphi-ac+2\varphi'+4\varphi^2\bigr],
\end{aligned}
\end{equation}
and a polynomial $\mathcal C_{U,0}$ of degree two in $w_y$ whose
coefficient of $w_y^2$ is
$\tfrac{21}2m^2+10mj+13m\varphi-16j^2+24j\varphi-ac+4j'-32\varphi^2$.
These are the expressions $\mathcal P_0$, $\mathcal H_0$,
$\mathcal C_{U,0}$ of Lemma~\ref{lem:D8-leading} (see~\eqref{eq:D8-leading}),
with $j_*$, $\varphi$, $w$ there replaced by $j$, $\varphi$, $w_y$.

\begin{lemma}\label{lem:E6-unbounded}
At a stationary pole at which $y$ is unbounded, $m_*^2=ac$ and $v$ has
a finite nonzero limit $V$.
\end{lemma}

\begin{proof}
\emph{Step 1: $\atpt{ry}=0$.} Suppose $\atpt{ry}\neq0$. Then $y$ has
the pole order of $f$, $e\log y=e\log(ry)-e\log r\to2k_*$, and hence
$e^ky/y\to(2k_*)^k$. Dividing $\mathcal P$, $\mathcal H$, $\mathcal C_U$
by $y^2,y^3,y^4$, multiplying by $4,2,2$ and passing to the limit gives
\[
  \begin{gathered}
  4ac-16k_*^2+22k_*m_*-m_*^2=0,\qquad
  16k_*^2+4k_*m_*+m_*^2=0,\\
  -2ac-192k_*^2+104k_*m_*+9m_*^2=0 ;
  \end{gathered}
\]
these limits are verified by
certificate~\cert{sec08_stationary/sec08_06_stationary_pole_orders}. If
$m_*=0$, the second equation gives $k_*=0$ and the first $ac=0$, which is
false. Otherwise, adding twice the third equation to the first gives
$-400k_*^2+230k_*m_*+17m_*^2=0$, and adding $25$ times the second
equation to this gives $6m_*(55k_*+7m_*)=0$. Hence $55k_*+7m_*=0$, and
then the left side of the second equation equals $2269m_*^2/3025\neq0$.
Hence $\atpt{ry}=0$, and $m_*^2=ac$ by Lemma~\ref{lem:E6-bounded}.

\emph{Step 2: the growth exponent.} Write $y\sim V_0\epsilon^{-\eta}$
with $V_0\neq0$ and $\eta\in\Q$. Since $y$ is unbounded and
$ry=a\epsilon^2y\to0$, we have $0<\eta<2$, and
$e^ky/y\to(\eta k_*)^k$ because $e\log\epsilon\to m_*-j_*=-k_*$. The
order of each monomial of $\mathcal P$, $\mathcal H$, $\mathcal C_U$
(its pole order, measured in powers of $\epsilon^{-1}$) is an affine
function of $\eta$. At $\eta=1$ it is at most $2\eta$, $3\eta$, $4\eta$
respectively, because $\mathcal P/f$, $\mathcal H/(fy)$ and
$\mathcal C_U/f^2$ have no term of negative order
(Lemma~\ref{lem:D8-leading}); at $\eta=2$ the same bounds hold, as the
computation in Step~1 shows. These order bounds are verified by
certificate~\cert{sec08_stationary/sec08_06_stationary_pole_orders}.
Hence, for $1<\eta<2$, only the monomials that attain these bounds at
both $\eta=1$ and $\eta=2$ contribute to the leading terms of
$\mathcal P/y^2$, $\mathcal H/y^3$ and $\mathcal C_U/y^4$.

\emph{Case $1<\eta<2$.} The leading terms of $\mathcal P/y^2$,
$\mathcal H/y^3$ and $\mathcal C_U/y^4$ are then the coefficients of
$w_y$, $w_y$ and $w_y^2$ in $\mathcal P_0$, $\mathcal H_0$ and
$\mathcal C_{U,0}$, with $j'=\varphi'=0$. With $\lambda_1=j_*/m_*$ and
$\lambda_2=\eta k_*/m_*$ they give
\[
  \begin{gathered}
  (4\lambda_2+1)(2\lambda_2-2\lambda_1-1)=0,\qquad
  8\lambda_2^2+11\lambda_2+3-8\lambda_1\lambda_2-2\lambda_1=0,\\
  32\lambda_1^2-48\lambda_1\lambda_2-20\lambda_1+64\lambda_2^2
  -26\lambda_2-19=0 ;
  \end{gathered}
\]
these three equations are verified by
certificate~\cert{sec08_stationary/sec08_06_stationary_pole_orders}. If
$\lambda_2=-\frac14$, the second equation reduces to $\frac34=0$. If
$\lambda_1=\lambda_2-\frac12$, it reduces to $13\lambda_2+4=0$, so
$\lambda_2=-\frac4{13}$, $\lambda_1=-\frac{21}{26}$, and the third
equation fails. So there is no solution.

\emph{Case $0<\eta<1$.} Then $v\to0$, so $j_*=0$ and $k_*=-m_*$ by
Lemma~\ref{lem:E6-vzero}. The polynomial $\mathcal H$ is at most linear
in $n=f/a$, and its monomials containing $n$ are at most linear in $y$
and its $e$-derivatives. Indeed, the exponents of $r=1/n$ in
$\mathcal H$ lie in $[-1,3]$ (Lemma~\ref{lem:D5-polynomials}), so the
monomials containing $n$ are those of $f\mathcal H_f$, where
$\mathcal H_f$ is the coefficient of $f$ introduced in the proof of
Proposition~\ref{prop:D5-direct}; the facts on $\mathcal H_f$ used below
are properties of the polynomial $\mathcal H$ and do not depend on
Hypothesis~\ref{hyp:D5-independent}. With the weights used there
($e^iy$ and $e^ij$ have weight $i+1$, $m$ and the constants have weight
$0$), $\mathcal H_f$ has weight at most $3$. A monomial of weight
at most one contains at most one factor $e^iy$; the part of weight $2$
of $\mathcal H_f$ has degree at most one in $y$, and $y^2$ is the only
monomial of weight $2$ with two such factors; and the part of weight $3$
is linear in $y,ey,e^2y$ by~\eqref{eq:D5-H-parts}. These properties of
$\mathcal H_f$ are verified by
certificate~\cert{sec07_nondegenerate/sec07_05_high_pole_order}. Since $j$, $m$ and
their $e$-derivatives are bounded at the pole and $e^iy$ has order at
most $\eta$, a monomial of $\mathcal H$ containing $n$ has order at most
$2+\eta$. A
monomial of $\mathcal H$ not containing $n$, of degree $d$ in $y$ and its
$e$-derivatives and of degree $\rho\ge0$ in $r$, has order
$d\eta-2\rho\le\eta(d-2\rho)\le3\eta$, because its order $d-2\rho$ at
$\eta=1$ is at most $3$ (Step~2); and $3\eta<2+\eta$. Hence
$\mathcal H/(fy)$ tends to the part of $\mathcal H_0$ free of $w_y$,
evaluated at $j=j'=\varphi'=0$ and $\varphi=\eta k_*$:
\[
  \frac{\mathcal H}{fy}\longrightarrow
  \tfrac14\eta k_*(\eta k_*+m_*)=\tfrac14m_*^2\eta(\eta-1)\neq0,
\]
a contradiction. The degree of $\mathcal H$ in $n$ and this limit are
verified by
certificate~\cert{sec08_stationary/sec08_06_stationary_pole_orders}.

Hence $\eta=1$, that is, $v\to V\neq0$.
\end{proof}

\begin{proposition}\label{prop:E6-coexist}
Let $ac<0$.
\begin{enumerate}[label=\textup{(\alph*)}]
\item At a stationary pole at which $y$ is bounded,
  \[
    I=Fh=0,\qquad Kc=(2h+5)c,\qquad
    aKh=ac(q-Kq)+ah^2+2ah+cFI .
  \]
\item At a moving pole, with the notation of \textup{(\ref{rem:E6-moving})},
  $Fh=0$; the expansion of $y$ is $y=y_0+O(s^2)$; and
  \begin{equation}\label{eq:E6-moving-y}
    ac(q-Kq+2y_0)+a(2h^2+11h-2Kh+14)+cFI=0 .
  \end{equation}
  In particular $y_0$ is the same at all moving poles. Moreover, with
  $I=Fh=0$, the coefficient of $s^{-4}$ in $\mathcal C_U$ is
  \begin{equation}\label{eq:E6-moving-UP}
    [s^{-4}]\,\mathcal C_U=5ac^2(q-Kq)+ac(2h^2-2h-5Kh-25)
      -(4h+3)aKc+2aK^2c+3c^2FI .
  \end{equation}
\item Stationary poles at which $y$ is bounded and moving poles do not
  coexist.
\end{enumerate}
\end{proposition}

\begin{proof}
(a) Let $m_*$ be the limit of $m$; by Lemma~\ref{lem:E6-vzero},
$m_*^2=ac$ and $j\to0$. By Lemma~\ref{lem:D5-polynomials}, $\mathcal P$,
$\mathcal H$ and $\mathcal C_U$ are polynomials of degree at most
$1,1,2$ in $n=f/a$, with coefficients that are polynomials in $r$, $m$,
$j$, $y$, their $e$-derivatives and basic constants. Since $j,y,m$ are
bounded and $e$ does not increase pole orders, these coefficients are
bounded, and the coefficients of the highest powers of $f$ give
necessary conditions. Their values at the point are obtained by putting
$j=0$, $e^kj=e^ky=0$ for $k\ge1$, and $m^2=ac$; for $\mathcal P$ and
$\mathcal H$ they read
\[
\begin{aligned}
  &2m_*cI-a(2h+5)c+aKc=0,\\
  &2m_*(hI+Fh)-ac(q-Kq)-ah^2-2ah+aKh-cFI=0 .
\end{aligned}
\]
Since $m_*$ is purely imaginary and nonzero ($m_*^2=ac<0$) while the
basic constants are real and $c\neq0$, the imaginary parts give $I=0$
and then $Fh=0$, and the real parts give the other two assertions.

(b) By \textup{(\ref{rem:E6-moving})}, $f$, $m$ and $y$ are Laurent
series in $s$, and $I=0$. Write
\[
\begin{aligned}
  s^2f&=-4+f_0s^2+f_1s^3+O(s^4),\\
  m&=m_0-m_0^2s-m_0^3s^2+O(s^3),\qquad 2m_0^2=ac,\\
  sj&=-1+m_0 s-(m_0^2+\tfrac14f_0)s^2
      -(m_0^3+\tfrac38f_1)s^3+O(s^4),\\
  y&=y_0+y_1s+y_2s^2+O(s^3);
\end{aligned}
\]
here $m$ is determined by the equation for $em$ in~\eqref{eq:E6-axis},
and $j$ by $j=m+ef/(2f)$. Substituting into $\mathcal C_U$ gives, for
$I=0$,
\[
  [s^{-4}]\,\mathcal C_U=\text{right side of \eqref{eq:E6-moving-UP}}
  -14cm_0 Fh .
\]
All letters except $m_0$ are real, and $m_0$ is purely imaginary and
nonzero; so $Fh=0$, and \eqref{eq:E6-moving-UP} follows. With $I=Fh=0$,
the coefficients of $s^{-5}$ and $s^{-4}$ in $\mathcal H$ vanish
identically, and those of $s^{-3}$ and $s^{-2}$ are $-2y_1$ and, after
substituting $y_1=0$, one quarter of the left side
of~\eqref{eq:E6-moving-y}. Both vanish. By~\eqref{eq:E6-moving-y}, $y_0$
is determined by basic constants.

(c) Suppose both kinds of poles occur. By (a) and
\textup{(\ref{rem:E6-moving})}, $2h+5=\frac12(9+3h)$, so $h=-1$ and
$Kc=3c$; the second relation of (a) becomes $aKh=-a+ac(q-Kq)+cFI$. The
leading coefficient of $\mathcal C_U/f^2$ at the stationary pole, with
$I=Fh=0$ and $h=-1$, multiplied by $8$, gives
\[
  4ac^2(q-Kq)-4acKh-9ac+aKc+aK^2c+3c^2FI=0 .
\]
Inserting $-4acKh=-4c\,(aKh)=4ac-4ac^2(q-Kq)-4c^2FI$ and $aKc=3ac$, we
obtain $aK^2c=2ac+c^2FI$. Substituting $h=-1$, $Kc=3c$, the value of
$aKh$ and this value of $aK^2c$ into~\eqref{eq:E6-moving-UP} gives
\[
  [s^{-4}]\,\mathcal C_U=5ac^2(q-Kq)-21ac-5c\,(aKh)+3ac+2\,(aK^2c)+3c^2FI
  =-9ac\neq0
\]
at the moving pole, a contradiction.
\end{proof}

The coefficients used in this proof depend only on the terms of the
expansions displayed in (b). Indeed, in $s^4\mathcal P$, $s^5\mathcal H$
and $s^6\mathcal C_U$ every monomial has nonnegative degree in $s$, every
monomial containing $m$ has degree at least $1$ and every monomial
containing $r$ has degree at least $3$, so the omitted higher
coefficients of $m$ and $r$ do not enter the coefficients used, and the
expansions of $f$, $j$ and $y$ are long enough for every monomial. These
degree statements and the coefficients in (a), (b) and (c) are verified
by certificate~\cert{sec08_stationary/sec08_06_stationary_moving_coefficients}.

\subsection{Unbounded $y$ at a stationary pole: two possible limits of $j$}\label{sec:E7}

Throughout this subsection and the next two we consider a stationary
pole, in the full-rank case $ac<0$, at which $y$ is unbounded. We show
that the limit $j_*$ of $j$ is either $0$ or $m_*/3$
(Lemma~\ref{lem:E7-two-cases}), and that in the first case $m$, $j$ and
$v$ are power series in $\epsilon$ (Lemma~\ref{lem:E7-integer}). We use
Lemma~\ref{lem:E6-unbounded} and the algebra $\mathcal A$
of~\textup{(\ref{rem:E6-algebra})}. The case $j_*=0$ is analysed in
Section~\ref{sec:E8}, and the case $j_*=m_*/3$ is excluded in
Section~\ref{sec:E9}.

\parhead{Local notation}
By Lemma~\ref{lem:E6-unbounded},
\[
  m_*^2=ac,\qquad V=\lim\epsilon y\neq0,\qquad j_*=\lim j,\qquad
  w=V^2,\qquad \varrho=j_*/m_* .
\]
The letters $\delta$, $\Upsilon_k$, $k$, $\lambda$, $\eta_1$, $\eta_2$,
$\eta_1'$, $\eta_2'$, $\zeta$, $j_2$, $w_2$ introduced below are local to
this subsection. Since $m$, $j$ and $v$ are bounded at the pole
(Lemmas~\ref{lem:E6-bounded} and~\ref{lem:E6-unbounded}), every element
of $\mathcal A$, restricted to $\gamma$, is bounded there: basic
functions restrict to constants, $\epsilon\to0$, and $e$ does not
increase pole orders. In particular the $e$-derivative of every element
of $\mathcal A$ vanishes at the point.

\parhead{The transverse variation}
For $u\in\mathcal A$ we call $\delta u=\atpt{\Lambda u}$ the
\emph{transverse variation} of $u$ at the point: the derivative of $u$
along the transverse field $\Lambda=\epsilon F$, computed on the tube,
restricted to $\gamma$ and evaluated at the point. Since $\Lambda$ is a
derivation, $\delta(uu')=\atpt u\,\delta u'+\atpt{u'}\,\delta u$. The
variation $\delta$ annihilates the ideal $(\epsilon)$, because
$\Lambda(\epsilon u)=-\epsilon(\epsilon t)u+\epsilon\Lambda u$ with
$\epsilon t\in\mathcal A$ (by~\eqref{eq:D1-flatness}, since
$\epsilon\,ey=p_v-(m-j)v$); it annihilates basic
functions and $m$, because $\Lambda g$ and $\Lambda m$ lie in
$(\epsilon)$; and $\delta(\mathcal R^km)=0$ for all $k$
by~\eqref{eq:E6-LRm}.

\parhead{Values of $\mathcal R^km$}
We compute $\mathcal Rm$, $\mathcal R^2m$, $\mathcal R^3m$ modulo
$(\epsilon)$ from~\eqref{eq:E6-algebra}: $\mathcal Rm$ is given there,
and $\mathcal R^2m$, $\mathcal R^3m$ are obtained by applying the
derivation $\mathcal R$ to it, with the formulas for $\mathcal Rj$,
$\mathcal Rv$ and $\mathcal Rp_v$ in~\eqref{eq:E6-algebra} and the rule
$\mathcal RG=m$ justified below. In the normalised variables
\[
  (\hat m,\hat\jmath,\hat g,\hat w,\hat z)
  =\Bigl(\frac m{m_*},\frac j{m_*},\frac G{m_*},v^2,\frac{vp_v}{m_*}\Bigr)
\]
we have $\mathcal Rm/m_*=2\hat m-2\hat\jmath-\hat g
-(8\hat\jmath-6\hat m+4\hat g)\hat w-8\hat z$, and the rules read
\[
\begin{gathered}
  \mathcal R\hat m=\mathcal Rm/m_*,\qquad
  \mathcal R\hat\jmath=-\hat\jmath+(\hat m-\hat g-2\hat\jmath)\hat w,\qquad
  \mathcal R\hat g=\hat m,\\
  \mathcal R\hat w=-2\hat w(1+\hat w),\qquad
  \mathcal R\hat z=-(1+2\hat w)\hat z+(\hat m-\hat g-2\hat\jmath)\hat w(1+\hat w).
\end{gathered}
\]
Thus $\mathcal Rm/m_*$, $\mathcal R^2m/m_*$ and $\mathcal R^3m/m_*$ are
polynomials in $(\hat m,\hat\jmath,\hat g,\hat w,\hat z)$.

The rule $\mathcal RG=m$ is justified as follows. On the tube,
by~\eqref{eq:D1-jacobi} and~\eqref{eq:D1-u},
$\mathcal RG-m=KG+(m/a)FG-m=-(eG+mG)(eq)/a$. This is a product of two
factors that vanish on $\gamma$, so $\mathcal RG-m$ and its first
$\mathcal R$-derivative vanish on $\gamma$. Both are also annihilated by
$\Lambda$ modulo $(\epsilon)$: since $\Lambda G=\epsilon\,FG\in(\epsilon)$,
the induction that gives~\eqref{eq:E6-LRm} also gives
$\Lambda\mathcal R^kG\in(\epsilon)$. Replacing $\mathcal RG$ by $m$ and
$\mathcal R^2G$ by $\mathcal Rm$ in $\mathcal R^2m$ and $\mathcal R^3m$
therefore changes these functions by terms each containing a factor
$\mathcal RG-m$ or $\mathcal R(\mathcal RG-m)$; such terms vanish at the
point, and so do their transverse variations. The rule may not be used
for $\mathcal R^4m$, where a factor $\mathcal R^2(\mathcal RG-m)$ would
occur, which need not vanish on $\gamma$.

\begin{lemma}\label{lem:E7-two-cases}
Either $j_*=0$, or $j_*=m_*/3$ and $w=-1$. In both cases
$e\log\epsilon\to m_*-j_*\neq0$, so that $e$ has a simple zero.
\end{lemma}

\begin{proof}
Since the $e$-derivative of every element of $\mathcal A$ vanishes at the
point, \eqref{eq:E6-commutators} and~\eqref{eq:E6-algebra} give
\[
  \delta(eu)=j_*\,\delta u,\qquad \delta v=j_*(1+w),\qquad
  \delta j=j_*(m_*-3j_*)V ;
\]
for the first we use $\Lambda(eu)=e(\Lambda u)+j\Lambda u-a\epsilon\mathcal Ru$.
Moreover $\delta(\mathcal R^km)=0$ for $k=1,2,3$. Suppose $j_*\neq0$. In
the variables $(\hat m,\hat\jmath,\hat g,\hat w,\hat z)$ we have
$\delta\hat m=\delta\hat g=0$, $\delta\hat\jmath=j_*V(1-3\varrho)$,
$\delta\hat w=2V\delta v=2j_*V(1+w)$ and
$\delta\hat z=V\delta p_v/m_*=j_*V\varrho(1+w)$, since $\atpt{p_v}=0$ and
$\delta p_v=j_*\delta v$. Hence $\delta(\mathcal R^km)$ is $j_*m_*V$ times
the derivative of the polynomial $\mathcal R^km/m_*$ at
$(\hat m,\hat\jmath,\hat g,\hat w,\hat z)=(1,\varrho,0,w,0)$ in the
direction $(0,1-3\varrho,0,2(1+w),\varrho(1+w))$. For $k=1$ this
derivative is
\[
  -2(1+4w)(1-3\varrho)+(12-16\varrho)(1+w)-8\varrho(1+w)
  =2(2w-9\varrho+5).
\]
Thus $\delta(\mathcal Rm)=0$ gives $w=(9\varrho-5)/2$, and substituting
this into the derivatives for $k=2$ and $k=3$ gives
\[
  -12(\varrho-1)(3\varrho-1)(18\varrho-7)=0,\qquad
  72(3\varrho-1)^2(9\varrho^2-16\varrho+5)=0 .
\]
These three derivatives are verified by
certificate~\cert{sec08_stationary/sec08_07_candidate_leading_terms}. The
only common root of the two polynomials is $\varrho=\frac13$, and then
$w=-1$.

In both cases $e\log\epsilon\to m_*-j_*\neq0$. If $l>0$ is the order of
$\epsilon$ in a local parameter $\tau$ at the point, the rule for
logarithmic derivatives in the standing assumptions of
Section~\ref{sec:E6} gives $\lim e\tau/\tau=(m_*-j_*)/l\neq0$; thus $e$
has a simple zero.
\end{proof}

\parhead{A recursion for $e\mathcal R^km$}
For $k\ge1$,
\begin{equation}\label{eq:E7-recursion}
  e\mathcal R^km\equiv\bigl(A-(k+1)G+(k+2)m\bigr)\mathcal R^km
  +\Upsilon_k\pmod{(\epsilon)},
\end{equation}
where $\Upsilon_k$ is a polynomial in basic functions (including their
derivatives along $e,F,K$ and $1/a$) and in the $\mathcal R^lm$,
$0\le l<k$. Indeed, by $[e,\mathcal R]$ in~\eqref{eq:E6-commutators}
and by~\eqref{eq:E6-LRm},
\[
  e\mathcal R^km\equiv\mathcal R(e\mathcal R^{k-1}m)-e\mathcal R^{k-1}m
  +(m-G)\mathcal R^km \pmod{(\epsilon)} .
\]
For $k=1$ we insert $em\equiv(A-G)m+m^2-ac$: the coefficient of
$\mathcal Rm$ is $(A-G)+2m+(m-G)=A-2G+3m$, and the remaining terms
$(\mathcal RA-\mathcal RG)m-\mathcal R(ac)-em$ involve only basic
functions and $m$. If~\eqref{eq:E7-recursion} holds for $k-1$, inserting
it into the right side gives the coefficient $(A-kG+(k+1)m)+(m-G)$ of
$\mathcal R^km$, and all other terms involve only basic functions and
the $\mathcal R^lm$ with $l<k$. Applying $\mathcal R$ to a basic function
gives $K+(m/a)F$ of it, so no other unknowns appear.

\parhead{The first non-integral power}
On the branch, $m$, $j$ and $v$ are Puiseux series in $\epsilon$.
Suppose that $k>0$ is the smallest non-integral exponent occurring in
$m$, $j$ or $v$, and put $\lambda=k(1-j_*/m_*)$. Then no element of
$\mathcal A$ has a non-integral exponent smaller than $k$, and elements
of $(\epsilon)$ have no term of degree $k$. Write $[\epsilon^k]$ for the
coefficient of $\epsilon^k$. Since $e=(m-j)\epsilon\partial_\epsilon$
by~\eqref{eq:E6-axis}, $[\epsilon^k](eu)=\lambda m_*[\epsilon^k]u$ for
every $u\in\mathcal A$: in the product of $m-j$ with
$\epsilon\partial_\epsilon u$, the term of degree $k$ of $m-j$ meets only
the constant term of $\epsilon\partial_\epsilon u$, which is zero.
Similarly $[\epsilon^k](uu')=\atpt u[\epsilon^k]u'+\atpt{u'}[\epsilon^k]u$.
On $\gamma$, where $A=G=0$ and basic functions are constant, the formula
for $em$ in~\eqref{eq:E6-algebra} gives
$\lambda m_*[\epsilon^k]m=2m_*[\epsilon^k]m$, and~\eqref{eq:E7-recursion}
gives
\[
  \lambda m_*[\epsilon^k]\mathcal R^lm=(l+2)m_*[\epsilon^k]\mathcal R^lm
  +(l+2)\atpt{\mathcal R^lm}[\epsilon^k]m+[\epsilon^k]\Upsilon_l ,
\]
where $[\epsilon^k]\Upsilon_l$ is a linear combination of the
$[\epsilon^k]\mathcal R^{l'}m$ with $l'<l$. By induction on $l$ we
obtain
\begin{equation}\label{eq:E7-nonintegral}
  \text{if }\lambda\notin\{2,3,4,\dots\},\text{ then }
  [\epsilon^k]\,\mathcal R^lm=0\quad\text{for all }l\ge0 .
\end{equation}

\begin{lemma}\label{lem:E7-integer}
If $j_*=0$, then $m$, $j$ and $v$ are power series in $\epsilon$.
\end{lemma}

\begin{proof}
Here $\lambda=k$ is not an integer, so~\eqref{eq:E7-nonintegral}
applies. Put
\[
  [\epsilon^k](\hat\jmath,\hat w,\hat z)=(\eta_1,\eta_2,\tfrac12k\eta_2);
\]
the last entry holds because $\hat z=e\hat w/(2m_*)$. Since
$[\epsilon^k]m=0$, $V\neq0$ and $[\epsilon^k]v^2=2V[\epsilon^k]v$, the
definition of $k$ gives $(\eta_1,\eta_2)\neq(0,0)$.

\emph{Step 1.} For $l=1,2,3$, the coefficient of $\epsilon^k$ of the
polynomial $\mathcal R^lm/m_*$ in $(\hat m,\hat\jmath,\hat g,\hat w,\hat z)$
is its derivative at $(1,0,0,w,0)$ in the direction
$(0,\eta_1,0,\eta_2,\frac12k\eta_2)$, since $[\epsilon^k]\hat m=
[\epsilon^k]\hat g=0$; by~\eqref{eq:E7-nonintegral} it vanishes. This
gives three homogeneous linear equations for $(\eta_1,\eta_2)$. The
determinant of the first two is $16(w+1)(8kw-8w+1)$. If $w\neq-1$, then
$w=1/(8-8k)$, and the determinant of the last two becomes
$k(8k-9)^2/\bigl(2(k-1)^3\bigr)$, whose only positive root $k=\frac98$
gives $w=-1$; a contradiction. These determinants are verified by
certificate~\cert{sec08_stationary/sec08_07_candidate_leading_terms}.

\emph{Step 2.} Let $w=-1$. The first equation reads
$6\eta_1+(6-4k)\eta_2=0$, so $\eta_2\neq0$ and
$\eta_1=\frac13(2k-3)\eta_2$. Put
$(\eta_1',\eta_2')=(m_*V)^{-1}[\epsilon^k]\Lambda(\hat\jmath,\hat w)$.
We compute these coefficients from~\eqref{eq:E6-algebra}, using $j_*=0$,
$[\epsilon^k]v=\eta_2/(2V)$ and $[\epsilon^k]p_v=km_*[\epsilon^k]v$. In
$\Lambda j\equiv(e+j)\bigl((m-3j)v-p_v\bigr)$ the second factor has the
value $m_*V$ at the point, and its coefficient of $\epsilon^k$ is
$(1-k)m_*\eta_2/(2V)-3m_*V\eta_1$; hence
\[
  [\epsilon^k]\Lambda j=km_*\Bigl(\frac{(1-k)m_*\eta_2}{2V}-3m_*V\eta_1\Bigr)
  +m_*V\cdot m_*\eta_1 .
\]
For
$\Lambda\hat w=2v\Lambda v\equiv2vj(1+v^2)-2v^2p_v$ we have
$[\epsilon^k]\Lambda\hat w=2V(1+w)m_*\eta_1-wkm_*\eta_2/V$. With $w=V^2$
this gives
\[
  \eta_1'=(1-3k)\eta_1+\frac{k(1-k)}{2w}\eta_2,\qquad
  \eta_2'=2(1+w)\eta_1-k\eta_2,
\]
that is, $\eta_1'=(1-3k)\eta_1-\tfrac12k(1-k)\eta_2$ and
$\eta_2'=-k\eta_2$ for $w=-1$. Since $\Lambda\hat w=2v\Lambda v$ tends
to zero at the point and $[e,\Lambda]\equiv-j\Lambda$, we have
$\Lambda\hat z\equiv(e+j)\Lambda\hat w/(2m_*)$, hence
$[\epsilon^k]\Lambda\hat z=\tfrac12km_*V\eta_2'$. Moreover
$\Lambda\hat m\equiv\Lambda\hat g\equiv0$, and $\Lambda\hat\jmath$,
$\Lambda\hat w$, $\Lambda\hat z$ tend to zero at the point. As
$\Lambda\mathcal Rm\in(\epsilon)$, its coefficient of $\epsilon^k$
vanishes; by the chain rule this coefficient is the linear form of the
first equation of Step~1 applied to $m_*V(\eta_1',\eta_2',\frac12k\eta_2')$,
whence $6\eta_1'+(6-4k)\eta_2'=0$. Substituting
$\eta_1=\frac13(2k-3)\eta_2$ gives $-(k-2)(5k-3)\eta_2=0$; this
elimination is verified by
certificate~\cert{sec08_stationary/sec08_07_candidate_leading_terms}.
Since $k$ is not an integer, $k=\frac35$.

\emph{Step 3: $k=\frac35$ is impossible.} Now $\eta_1=-\frac35\eta_2\neq0$.
Put $\zeta=\eta_1\epsilon^{3/5}$ and keep only the degrees $0$,
$\frac35$ and $\frac65$ in $\epsilon$. Terms of integer degree at least
one, in particular all terms containing explicit powers of $\epsilon$,
do not affect these degrees, since no power $\epsilon^{1/5}$ occurs;
terms of degree strictly between $\frac35$ and $\frac65$ cannot
contribute to degree $\frac65$ through products, because every
nonconstant term has degree at least $\frac35$. The coefficients of
$\epsilon^{3/5}$ of all $\mathcal R^lm$ vanish
by~\eqref{eq:E7-nonintegral}, and so do those of $\epsilon^{6/5}$: the
argument proving~\eqref{eq:E7-nonintegral} applies in degree $\frac65$,
because $\frac65\notin\{2,3,\dots\}$ and the additional products of two
terms of degree $\frac35$ that occur there all contain a coefficient
$[\epsilon^{3/5}]\mathcal R^{l'}m$, which vanishes. It therefore
suffices to take
\[
  m=m_*,\qquad \hat\jmath=\zeta+j_2\zeta^2,\qquad
  \hat w=-1-\tfrac53\zeta+w_2\zeta^2,\qquad
  \hat z=\tfrac3{10}\zeta(1-\hat\jmath)\partial_\zeta\hat w,
\]
the last formula being $\hat z=e\hat w/(2m_*)$ with
$e=m_*(1-\hat\jmath)\tfrac35\zeta\partial_\zeta$. Then
\[
  [\zeta^2]\frac{\mathcal Rm}{m_*}=\tfrac2{15}(45j_2+9w_2+70),\qquad
  [\zeta^2]\frac{\mathcal R^2m}{m_*}=-\tfrac2{45}(405j_2+81w_2+430),
\]
as verified by
certificate~\cert{sec08_stationary/sec08_07_candidate_leading_terms}.
Three times the first plus the second equals $\frac{80}9$, while both
must vanish. Hence no non-integral exponent occurs, and since $m$, $j$,
$v$ are bounded, they are power series in $\epsilon$.
\end{proof}

\subsection{The case $j\to0$: the second transverse variation}\label{sec:E8}

On the branch $j_*=0$ of Lemma~\ref{lem:E7-two-cases} we determine the
first-order coefficients of $m$, $j$, $v$ in $\epsilon$ and the basic
constants $h$, $I$, $Kc/c$, $Fh$, $Kh$, $K^2c$ in terms of the real
number $w=V^2$ and the remaining basic constants
(Proposition~\ref{prop:E8-constants}). On this branch the transverse
variation of Section~\ref{sec:E7} vanishes on all of $\mathcal A$,
since $\delta m=\delta G=\delta j=\delta v=0$ and
$\delta(eu)=j_*\delta u=0$. Its role is taken over by the second
transverse variation $u\mapsto\atpt{\epsilon F^2u}$
(Lemma~\ref{lem:E8-variation}). We use Lemmas~\ref{lem:E7-two-cases}
and~\ref{lem:E7-integer}, the frame equations of Section~\ref{sec:D1}
and~\textup{(\ref{rem:E6-algebra})}; the results are used in
Sections~\ref{sec:E9} and~\ref{sec:E10}.

\parhead{Normalisation and local notation}
By Remarks~\ref{rem:setting-scaling} and~\ref{rem:D1-scaling} we may and
do assume $a=-1$ on $\gamma$; still $ac<0$. In this subsection $d$
denotes a complex number attached to the pole
(see~\eqref{eq:E8-expansion}), $T_1=\epsilon t$, $\phi_m=\atpt{Fm}$,
$\phi_j=\atpt{Fj}$, and $\delta$ denotes the second transverse variation
of Lemma~\ref{lem:E8-variation}. For a function $g$ on $\gamma$ expanded
in powers of $\epsilon$ at the point, $[\epsilon]\,g$ is its coefficient
of $\epsilon$ and $[\epsilon^0]\,g$ its constant term.

\begin{proposition}\label{prop:E8-constants}
Consider a stationary pole at which $\epsilon\to0$ and
\begin{equation}\label{eq:E8-expansion}
  \begin{gathered}
  m=m_*+\frac{2V}{m_*}\epsilon+o(\epsilon),\qquad
  j=\frac{2dV}{m_*}\epsilon+o(\epsilon),\qquad
  v=V+\frac{2dw}{m_*^2}\epsilon+o(\epsilon),\\
  m_*^2=ac,\qquad w=V^2\neq0,
  \end{gathered}
\end{equation}
where $d,V\in\C$; $I=0$ is not assumed. Then
\begin{equation}\label{eq:E8-result}
  \begin{gathered}
  \phi_j=aw,\qquad (4w-2)d=w-1,\qquad w\in\R\setminus\{0,\tfrac12\},\\
  I=0,\qquad h=-\frac{18w^2-4w-2}{2w-1},\qquad \frac{Kc}c=-\frac1{2w-1},
  \end{gathered}
\end{equation}
and $w$ is the same at all stationary poles
satisfying~\eqref{eq:E8-expansion}. Moreover $Fh=0$, and
\begin{equation}\label{eq:E8-K}
\begin{aligned}
  Kh&=acFI-ac(q-Kq)+h^2+2h+136w^2+22hw+48w,\\
  K^2c&=3(ac)^2FI-4acKh-140acw^2-54acwh-46acw\\
  &\quad-4(ac)^2(q-Kq)-ac(3h^2+15h+18).
\end{aligned}
\end{equation}
\end{proposition}

\begin{remark}\label{rem:E8-expansion}
If $m,j,v$ are power series in $\epsilon$ with limits $m_*,0,V$, where
$m_*^2=ac$ and $V\neq0$, then~\eqref{eq:E8-expansion} holds. Indeed,
with $a=-1$ the identities~\eqref{eq:E6-axis} read
$e\epsilon=(m-j)\epsilon$ and $em=m^2-ac-2\epsilon v-\epsilon^4$. Write
$m=m_*+m_1\epsilon+m_2\epsilon^2+O(\epsilon^3)$,
$j=j_1\epsilon+O(\epsilon^2)$ and $v=V+v_1\epsilon+O(\epsilon^2)$. Since
$e=(m-j)\epsilon\partial_\epsilon$, the left side of the second identity
is $m_*m_1\epsilon+\bigl((m_1-j_1)m_1+2m_*m_2\bigr)\epsilon^2
+O(\epsilon^3)$, and the right side is
$(2m_*m_1-2V)\epsilon+(m_1^2+2m_*m_2-2v_1)\epsilon^2+O(\epsilon^3)$.
The coefficients of $\epsilon$ give $m_1=2V/m_*$, and those of
$\epsilon^2$ give $j_1m_1=2v_1$; the coefficient $m_2$ cancels. With
$d=j_1/m_1$ this is~\eqref{eq:E8-expansion}. By
Lemma~\ref{lem:E7-integer}, the hypothesis holds on the branch $j_*=0$.
\end{remark}

\parhead{First transverse derivatives}
We use the algebra $\mathcal A$ of~\textup{(\ref{rem:E6-algebra})}; in
this subsection $O(\epsilon^k)$ denotes an element of
$\epsilon^k\mathcal A$. The operators on the generators are obtained as
follows: $\epsilon^2L$, $\epsilon^2p_*$ and $\epsilon t$ from the
identities~\eqref{eq:D1-flatness} for $ej$, $ey$ and $p_*$ on the tube;
then $\epsilon X$ and $\epsilon^2Y$ from~\eqref{eq:D1-eLt}; and higher
$e$-derivatives by the commutators~\eqref{eq:E6-commutators}. This gives
\begin{equation}\label{eq:E8-open}
\begin{aligned}
  \epsilon^2L&=-v^2-\epsilon qv+O(\epsilon^2),\qquad
  \epsilon^2p_*=1+3v^2+O(\epsilon),\\
  T_1&=(m-3j)v-p_v-\epsilon(qj+\tfrac12eq)+O(\epsilon^3),\\
  \Lambda v&=j(1+v^2)-vp_v-\epsilon(qp_v+\tfrac12v\,eq)+O(\epsilon^2),\\
  \Lambda j&=(e+j)T_1+\epsilon(Fm-a\epsilon^2p_*),\qquad F\epsilon=-T_1 ;
\end{aligned}
\end{equation}
for example $\Lambda v=\epsilon^2Y-vT_1$ with
$\epsilon^2Y=e(\epsilon^2L)+(2j-m)\epsilon^2L+j+O(\epsilon^2)$. The
congruences~\eqref{eq:E6-algebra} are the reductions of these formulas
modulo $(\epsilon)$. The formulas of~\eqref{eq:E8-open} for
$\epsilon^2L$, $\epsilon^2p_*$, $T_1$, $\Lambda v$ and $\Lambda j$,
including the exact form of $\Lambda j$, are verified by
certificate~\cert{sec08_stationary/sec08_05_open_tube_expansions}; the
identity $F\epsilon=-T_1$ follows from $Ff=2ft$ and $\epsilon^2f=1$. From
$Fm=m(I+i)+a\epsilon^2(L-p_*)-ah$ (see~\eqref{eq:D1-derivatives}) we
have $Fm\in\mathcal A$, and since $\epsilon^2L\to-w$ and
$\epsilon^2p_*\to1+3w$ at the point,
\[
  \phi_m=\atpt{Fm}=m_*I-a(1+h+4w),\qquad \phi_*:=\phi_m-a(1+3w).
\]
By~\eqref{eq:E8-expansion} and~\eqref{eq:E8-open}, $\Lambda j$ and
$\Lambda v$ are $O(\epsilon)$ on the branch, so $Fj=\Lambda j/\epsilon$
and $Fv=\Lambda v/\epsilon$ are bounded at the point, and
\begin{equation}\label{eq:E8-T1}
  T_1=m_*V+\frac{2(1-3d)w}{m_*}\epsilon+o(\epsilon),\qquad
  \phi_j=2w(1-2d)+\phi_* ;
\end{equation}
the second relation is the coefficient of $\epsilon$ in the line for
$\Lambda j$. Consequently $Fu$ is bounded at the point for every
$u\in\mathcal A$. Indeed, $F$ maps basic functions to basic functions,
$F\epsilon=-T_1$ and $Fm$ lie in $\mathcal A$, and $Fj$, $Fv$ are as
above; for $e$-derivatives of generators we use repeatedly
$F(eu)=e(Fu)-a\mathcal Ru+mFu$, which follows from $[e,F]=rU-mF$
in~\eqref{eq:D1-connection}. By induction, the restriction of every
$Fu$ to $\gamma$ lies in $\mathbb L(\epsilon)$, on which $e$, extended as
in Lemma~\ref{lem:A2-derivation}, does not increase pole orders at a
zero; so it maps bounded elements to bounded elements. Only the
boundedness of $Fj$ and $Fv$ at the point is used; they need not lie in
$\mathcal A$.

\begin{lemma}[Second transverse variation]\label{lem:E8-variation}
Consider a stationary pole at which $j\to j_*$ and $Fu$ is bounded for
every $u\in\mathcal A$. For $u\in\mathcal A$ the value
$\delta u=\atpt{\epsilon F^2u}$ exists; we call it the \emph{second
transverse variation} of $u$ at the point. It is a derivation at the
point, $\delta(uu')=\atpt u\,\delta u'+\atpt{u'}\,\delta u$; it
annihilates basic functions, $\epsilon$, $m$ and the ideal $(\epsilon)$;
and
\[
  \delta(\mathcal Rm)=\delta(\mathcal R^2m)=0,\qquad
  \delta(eu)=(m_*+j_*)\,\delta u .
\]
\end{lemma}

\begin{proof}
Existence follows from $\epsilon F^2u=F(\Lambda u)-(F\epsilon)Fu$, since
$\Lambda u\in\mathcal A$. The product rule holds because
$\epsilon\,Fu\,Fu'$ tends to zero. Basic functions $g$ have $Fg$ basic;
and $F\epsilon=-T_1$, $Fm\in\mathcal A$; so $\epsilon F^2$ of these is
$\epsilon$ times a bounded element, and $\delta$ annihilates them and
hence $(\epsilon)$. From~\eqref{eq:E6-commutators},
$\Lambda=\epsilon F$ and $\mathcal R\epsilon=-\epsilon p_*/f$,
\begin{equation}\label{eq:E8-FR}
  [F,\mathcal R]=qe+i\mathcal R+\epsilon^2(L-p_*)F ,
\end{equation}
so induction from $Fm\in\mathcal A$ gives $F\mathcal R^km\in\mathcal A$,
and $\delta(\mathcal R^km)=0$. Finally, applying $F$ to
$F(eu)=e(Fu)-a\mathcal Ru+mFu$ gives
\[
  F^2(eu)=e(F^2u)+2mF^2u-a\mathcal R(Fu)-aF(\mathcal Ru)-(Fa)\mathcal Ru
  +(Fm)Fu ,
\]
where $\mathcal R(Fu)=F(\mathcal Ru)-[F,\mathcal R]u$ is bounded
by~\eqref{eq:E8-FR}. All terms except the first two are bounded.
Moreover $\epsilon e(F^2u)=e(\epsilon F^2u)-(m-j)\epsilon F^2u$, and
$\atpt{e(\epsilon F^2u)}=0$ because $\epsilon F^2u$ is bounded. Hence
$\delta(eu)=(2m_*-m_*+j_*)\delta u$.
\end{proof}

\begin{proof}[Proof of Proposition~\ref{prop:E8-constants}]
Here $j_*=0$, so $\delta(eu)=m_*\delta u$ by
Lemma~\ref{lem:E8-variation}.

\emph{Step 1: $\phi_j=aw$.} Apply $\delta$ to the formula for
$\mathcal Rm$ in~\eqref{eq:E6-algebra} at $(m,j,G,v,p_v)=(m_*,0,0,V,0)$,
with $\delta p_v=m_*\delta v$; for $\mathcal R^2m$ use in addition
$\atpt{\mathcal RG}=m_*$ and $\delta(\mathcal RG)=0$, which follow from
$\mathcal RG=KG+(m/a)FG$ with $FG=a$, $KG=0$ on $\gamma$. This gives
\begin{equation}\label{eq:E8-matrix}
  \begin{pmatrix}\delta(\mathcal Rm)\\ \delta(\mathcal R^2m)\end{pmatrix}
  =\begin{pmatrix}-2(4w+1)&4m_*V\\ 2(8w-1)&-12m_*V\end{pmatrix}
  \begin{pmatrix}\delta j\\ \delta v\end{pmatrix}
  =\begin{pmatrix}0\\0\end{pmatrix}.
\end{equation}
We compute $\delta v$ and $\delta j$ directly. First,
$\atpt{Fp_v}=\atpt{e(Fv)-a\mathcal Rv+mFv}=aV(1+w)+m_*\atpt{Fv}$, since
$\atpt{\mathcal Rv}=-V(1+w)$. Applying $F$ to the line for $\Lambda v$
in~\eqref{eq:E8-open}, subtracting $(F\epsilon)Fv=-T_1Fv$ and evaluating
with $j_*=\atpt{p_v}=\atpt{eq}=0$ and $\atpt{T_1}=m_*V$, we get
\[
  \delta v=(1+w)\phi_j-V\atpt{Fp_v}+m_*V\atpt{Fv}=(1+w)(\phi_j-aw).
\]
In the same way, applying $F$ and $\mathcal R$ to the line for $T_1$
in~\eqref{eq:E8-open} and using~\eqref{eq:E6-algebra}, with
$\atpt{\mathcal Rm}=(2+6w)m_*$, $\atpt{\mathcal Rj}=m_*w$ and
$\atpt{\mathcal Rp_v}=m_*V(1+w)$, gives
\[
  \atpt{FT_1}=V(\phi_m-3\phi_j)+m_*\atpt{Fv}-\atpt{Fp_v}
  =V\bigl(\phi_m-3\phi_j-a(1+w)\bigr),\qquad
  \atpt{\mathcal RT_1}=m_*Vw ;
\]
in the first, $\epsilon(qj+\frac12eq)$ does not contribute, since
$\atpt j=\atpt{eq}=0$. Applying $F$ to the line for $\Lambda j$ and
using $\atpt{e(FT_1)}=0$,
\[
  \delta j=\atpt{F(\Lambda j)-(F\epsilon)Fj}
  =m_*V\bigl(\phi_m-3\phi_j-a(1+w)-aw+2\phi_j-\phi_*\bigr)
  =m_*V(aw-\phi_j).
\]
Substituting into~\eqref{eq:E8-matrix},
$7\delta(\mathcal Rm)+3\delta(\mathcal R^2m)=12m_*V(\phi_j-aw)=0$. Since
$m_*V\neq0$, $\phi_j=aw$, even when $w=-1$ and the matrix
in~\eqref{eq:E8-matrix} is singular. The matrix~\eqref{eq:E8-matrix}, the
value $\atpt{\mathcal RT_1}=m_*Vw$ and the identity
$7\delta(\mathcal Rm)+3\delta(\mathcal R^2m)=12m_*V(\phi_j-aw)$ for the
values of $\delta v$ and $\delta j$ just derived are verified by
certificate~\cert{sec08_stationary/sec08_08_second_transverse_variation}.

\emph{Step 2: the first coefficients of $\mathcal P$.}
By~\eqref{eq:D1-defects} with $U=f\mathcal R$ and $ef=2(j-m)f$,
\[
  \frac{8\mathcal P}f=e(\mathcal Rm)+(G-m)\mathcal Rm-\mathcal R(em)+em
  -(2\epsilon v-\epsilon^2r)Fm .
\]
In $\mathcal R(em)$ we use $em=(A-G)m+m^2-ac+2a\epsilon v-a^2\epsilon^4$
on the tube before restricting. On $\gamma$, by Lemmas~\ref{lem:D1-axis-values}
and~\ref{lem:D1-table},
\[
  \mathcal RA=-cI+mh,\quad \mathcal RG=m,\quad
  \mathcal Ra=-ah+mI,\quad \mathcal Rc=Kc,\quad
  \mathcal R\epsilon=-\epsilon^3p_* ;
\]
since $\epsilon^2p_*\to1+3w$, the function $\mathcal R\epsilon$ is of
order $\epsilon$. Hence, at the point,
\[
  \frac{8\mathcal P}f=e(\mathcal Rm)-3m\,\mathcal Rm+em-(h-1)m^2+2mcI-ach
  +aKc-2\epsilon V(2\phi_m-a)+o(\epsilon);
\]
the term $-2\epsilon V(2\phi_m-a)$ collects
$-2(\mathcal Ra)\epsilon v-2a(\mathcal R\epsilon)v-2a\epsilon\,\mathcal Rv
-2\epsilon v\,Fm$, evaluated with $\atpt{\mathcal Rv}=-V(1+w)$. On
$\gamma$ the formula for $\mathcal Rm$ in~\eqref{eq:E6-algebra} holds up
to $O(\epsilon^2)$, as one sees by dividing the identity
$Um=-e(f+4\Delta_*)-2m\Delta_*-Fr$ on $\gamma$
(Lemma~\ref{lem:D1-flatness}) by $f$. Inserting~\eqref{eq:E8-expansion}
gives
\[
  \mathcal Rm=(2+6w)m_*+\frac{4V}{m_*}\bigl\{1+3w-d(1+2w)\bigr\}\epsilon
  +o(\epsilon).
\]
With $a=-1$ and $c=-m_*^2$, the constant term and the coefficient of
$\epsilon$ of $8\mathcal P/f$ give
\[
  \frac{Kc}c=2(h+m_*I)+18w+5,\qquad
  0=2(h+m_*I)+19w+5-2d(1+2w).
\]
By~\eqref{eq:E8-T1} with $\phi_j=aw$ and $\phi_*=m_*I+2+h+7w$, also
$h+m_*I=(4d-10)w-2$. Substituting this into the second relation gives
$(4w-2)d=w-1$, without division by $1+2w$. Hence
\[
  (4w-2)d=w-1,\qquad h+m_*I=-\frac{18w^2-4w-2}{2w-1},\qquad
  \frac{Kc}c=-\frac1{2w-1}.
\]
The expansion of $\mathcal Rm$, the two relations obtained from the
displayed expression for $8\mathcal P/f$, the relation
$h+m_*I=(4d-10)w-2$ and, for $d=(w-1)/(4w-2)$, the second and third of
these three formulas are verified by
certificate~\cert{sec08_stationary/sec08_08_second_transverse_variation}.
The first formula excludes $w=\frac12$. The left side of the last one is
a real basic constant, the same at every point; hence $w$ is real and
the same at all poles satisfying~\eqref{eq:E8-expansion}. Since $h,I$
are real and $m_*$ is purely imaginary and nonzero, $I=0$. This
proves~\eqref{eq:E8-result}.

\emph{Step 3: comparison constants.} Put
$\mathcal D=-4dw-2d+19w+2h+5$, which vanishes by Step~2. Restricted to
$\gamma$ and expanded at the point, $e^kj$ and $\epsilon e^ky$ satisfy,
for $k\ge1$,
\[
  e^kj=j_1m_*^k\epsilon+O(\epsilon^2),\qquad
  \epsilon e^ky=V(-m_*)^k+(j_1-m_1)V(-m_*)^{k-1}\epsilon+O(\epsilon^2),
\]
with $m_1=2V/m_*$ and $j_1=2dV/m_*$; this follows from
$e=(m-j)\epsilon\partial_\epsilon$ and~\eqref{eq:E8-expansion} by
induction on $k$. Substituting these expansions,
\eqref{eq:E8-expansion} and~\eqref{eq:E8-result} into the polynomials
$\mathcal P$, $\mathcal H$, $\mathcal C_U$ of
Lemma~\ref{lem:D5-polynomials}, one finds that $\epsilon^2\mathcal P$,
$\epsilon^3\mathcal H$ and $\epsilon^4\mathcal C_U$ contain no negative
powers of $\epsilon$, and
\[
\begin{aligned}
  -8[\epsilon](\epsilon^3\mathcal H)-8w\mathcal D={}&Kh-acFI-2m_*Fh+ac(q-Kq)-h^2-2h\\
     &-136w^2-22hw-48w,\\
  -8[\epsilon^0](\epsilon^4\mathcal C_U)={}&-3(ac)^2FI-8m_*^3Fh+K^2c+4acKh+140acw^2\\
     &+54acwh+46acw+4(ac)^2(q-Kq)+ac(3h^2+15h+18).
\end{aligned}
\]
These two expansions are verified by
certificate~\cert{sec08_stationary/sec08_08_second_transverse_variation}.
Since both coefficients on the left vanish, the imaginary part of the
first line gives $Fh=0$, and then the two lines give~\eqref{eq:E8-K}.
Here $a=-1$ is the value on $\gamma$; in the derivatives on the tube,
$a$ is a function.
\end{proof}

\subsection{Exclusion of the one-third stationary pole}\label{sec:E9}

In this subsection we exclude the second case of
Lemma~\ref{lem:E7-two-cases}. A \emph{one-third stationary pole} is a
stationary pole, in the full-rank case $ac<0$, at which $m\to m_*$ with
$m_*^2=ac$, $j\to m_*/3$ and $y^2/f\to-1$; by
Lemmas~\ref{lem:E6-unbounded} and~\ref{lem:E7-two-cases}, these are
exactly the stationary poles at which $y$ is unbounded and
$j_*\neq0$. Proposition~\ref{prop:E9-third} shows that there is none. The
proof uses Sections~\ref{sec:E6}--\ref{sec:E8} and the facts
\textup{(\ref{rem:E6-regular})}, \textup{(\ref{rem:E6-moving})}; the
result is used in Section~\ref{sec:E10}.

\parhead{Local notation}
In this subsection $\delta$ is the second transverse variation of
Lemma~\ref{lem:E8-variation}, and $T_1$, $\phi_m$, $\phi_j$ are as in
Section~\ref{sec:E8}. All other letters introduced in the proof below
($\eta_1,\eta_2$, $\zeta$, $\tilde m$, $\tilde k$, $\tilde v$, $k_1$,
$v_1$, $m_2$, the normalised constants $\tilde I,\tilde q,\tilde q_K,
\tilde c_1,\tilde c_2$, and $g$, $\mathcal T$, $\mathcal T_0$, $\varpi$,
$D$, $\chi$, $\alpha$, $\mathfrak f$, $\mathfrak g$, $\mathfrak b$,
$\mathfrak n$, $\mathfrak p$, $\mathfrak m$, $\mathfrak j$, $\mathfrak y$,
$\mathfrak c_i$, $\mathfrak r_i$) are local to this subsection. For a
polynomial in one variable, a prime denotes the derivative with respect
to that variable.

\begin{proposition}\label{prop:E9-third}
Let $ac<0$. There is no stationary pole at which $m\to m_*$, $j\to
m_*/3$ and $y^2/f\to-1$, where $m_*^2=ac$.
\end{proposition}

\begin{proof}
Suppose such a pole exists. By Remarks~\ref{rem:setting-scaling}
and~\ref{rem:D1-scaling} with the positive factor $\rho=\sqrt{-ac}$ we
may assume $ac=-1$; then $a$ is a nonzero real number and $c=-1/a$. We
take $\iu=m_*$ as the imaginary unit, and choose the sign of $\epsilon$
($\epsilon^2=1/f$) so that $v=\epsilon y\to V=\iu$. Both are choices
within the branch: changing the signs of $\epsilon$ and $v$ together
does not change the equations, and $m_*$ may have opposite signs at
different poles.

\emph{Step 1: integral exponents and first transverse derivatives.}
We first show that $m,j,v$ contain no non-integral power of $\epsilon$
below $\epsilon^3$. Let $k<3$ be the smallest non-integral exponent.
Then the number $\lambda=k(1-j_*/m_*)$ of Section~\ref{sec:E7} equals
$\frac23k<2$, so by~\eqref{eq:E7-nonintegral} all
$[\epsilon^k]\mathcal R^lm$ vanish. Let $\eta_1,\eta_2$ be the
coefficients of $\epsilon^k$ in $j/m_*$ and $v^2$; that of $vp_v/m_*$ is
$\frac12\lambda\eta_2$. As in Step~1 of the proof of
Lemma~\ref{lem:E7-integer}, linearising $\mathcal Rm/m_*$ and
$\mathcal R^2m/m_*$ at $j=m_*/3$, $v^2=-1$, $p_v=0$ gives
\[
  \begin{pmatrix}6&-4\lambda+\frac{10}3\\ -18&12\lambda-\frac{38}3\end{pmatrix}
  \begin{pmatrix}\eta_1\\ \eta_2\end{pmatrix}=0 .
\]
The determinant is $-16$, as verified by
certificate~\cert{sec08_stationary/sec08_09_one_third_pole}; so
$\eta_1=\eta_2=0$, and as $V\neq0$, the coefficient of $\epsilon^k$ in
$v$ vanishes too, a contradiction.

Hence $m,j,v$ equal their limits plus $O(\epsilon)$. We use the algebra
$\mathcal A$, the notation $\atpt\cdot$ and $\phi_m=\atpt{Fm}$,
$\phi_j=\atpt{Fj}$ of Section~\ref{sec:E8}, and show
\begin{equation}\label{eq:E9-FmFj}
  3\phi_j=\phi_m .
\end{equation}
The formulas~\eqref{eq:E8-open} hold. At the point $T_1=\epsilon t$
vanishes, and $Fj$, $Fv$ are bounded. If $v=V+\hat v_1\epsilon+O(\epsilon^2)$,
then the line for $\Lambda v$ in~\eqref{eq:E8-open} gives
$\atpt{Fv}=V(3j_*-m_*)\hat v_1=0$. As in Section~\ref{sec:E8}, $Fu$ is
bounded for all $u\in\mathcal A$, and by Lemma~\ref{lem:E8-variation}
the second transverse variation $\delta$ satisfies
$\delta m=\delta(\mathcal Rm)=0$ and $\delta(eu)=(m_*+j_*)\delta u$.
From~\eqref{eq:E6-algebra},
\[
  \atpt{\mathcal Rv}=\atpt{\mathcal Rp_v}=0,\qquad
  \atpt{\mathcal Rj}=-\tfrac23m_*,\qquad \atpt{\mathcal Rm}=-2m_* .
\]
Hence $\atpt{Fp_v}=\atpt{e(Fv)-a\mathcal Rv+mFv}=0$,
$\atpt{\mathcal RT_1}=0$ and $\atpt{FT_1}=V(\phi_m-3\phi_j)$. Next,
$\delta v=\atpt{F(\Lambda v)}=0$, so $\delta p_v=0$. Varying the formula
for $\mathcal Rm$ gives $0=\delta(\mathcal Rm)=-2\delta j-8\atpt{v^2}\delta
j=6\,\delta j$, while
$\delta j=\atpt{F(\Lambda j)}=(m_*+j_*)V(\phi_m-3\phi_j)$. Since
$m_*+j_*=\frac43m_*\neq0$, this proves~\eqref{eq:E9-FmFj}.

\emph{Step 2: constant and linear terms.}
Put
\[
  \zeta=\iu\epsilon,\qquad m=\iu\tilde m,\qquad j=\iu(\tilde m+\tilde k),
  \qquad y=-\tilde v/\zeta,\qquad e=-\iu\tilde k\,\zeta\partial_\zeta ;
\]
the last formula is $e=(m-j)\epsilon\partial_\epsilon$. The equation
$em=m^2+1+2a\epsilon v-a^2\epsilon^4$ becomes
$\tilde k\zeta\partial_\zeta\tilde m=1-\tilde m^2+2a\zeta\tilde v-a^2\zeta^4$.
Since $\tilde m\to1$, $\tilde k\to-\frac23$ and $\tilde v\to1$, we write
$\tilde k$ and $\tilde v$ as below, and comparing the coefficients of
$\zeta$ and $\zeta^2$ in this equation gives the expansion of $\tilde m$:
\begin{equation}\label{eq:E9-expansion}
\begin{aligned}
  \tilde k&=-\tfrac23+ak_1\zeta+O(\zeta^2),&
  \tilde v&=1+av_1\zeta+O(\zeta^2),\\
  \tilde m&=1+\tfrac32a\zeta+a^2m_2\zeta^2+O(\zeta^3),&
  m_2&=3v_1-\tfrac94k_1-\tfrac{27}8,
\end{aligned}
\end{equation}
with $k_1,v_1\in\C$ for the moment. We use the normalised constants
\[
  \tilde I=\frac{FI}{a^2},\qquad \tilde q=\frac qa,\qquad
  \tilde q_K=\frac{Kq}a,\qquad \tilde c_1=aKc,\qquad \tilde c_2=aK^2c,
\]
and for a series $g=g_0+ag_1\zeta+O(\zeta^2)$ we write $[g]_0=g_0$ and
$[g]_1=g_1$. We expand $\zeta^2\mathcal P$, $\zeta^3\mathcal H$ and
$\zeta^4\mathcal C_U$, all of whose monomials have nonnegative degree in
$\zeta$, differentiating by the rule
\[
  e\bigl[\zeta^n(g_0+a\zeta g_1+O(\zeta^2))\bigr]
  =\iu\zeta^n\bigl[\tfrac23ng_0+a\zeta\{\tfrac23(n+1)g_1-k_1ng_0\}
  +O(\zeta^2)\bigr].
\]
First, $8[\zeta^2\mathcal P]_0=-\tilde c_1+2\iu I/a-2h+7=0$, so $I=0$ and
$\tilde c_1=7-2h$. Then
\[
  8[\zeta^4\mathcal C_U]_0=8\iu Fh/a+3\tilde I+\tilde c_2+4Kh-4\tilde q_K
  +4\tilde q+3h^2-21h+46=0,
\]
so $Fh=0$ and the real part vanishes. By~\eqref{eq:E9-FmFj},
$\phi_m=a(3-h)$ and $\atpt{\epsilon^2p_*}=-2$, the identity
$Fj=et+Fm-rp_*+mt$ (from the equation for $et$ in~\eqref{eq:D1-eLt}) and
the boundedness of $t=T_1/\epsilon$ give
\[
  \atpt t=\iu a\bigl(4-\tfrac23h\bigr).
\]
On the other hand, the constant term of $t=-ey-2(y+q/2-r)j$, together
with $[\zeta^2\mathcal P]_1=0$, gives
\[
  \tfrac23v_1+3k_1+3-\tfrac13\tilde q=4-\tfrac23h,\qquad
  72[\zeta^2\mathcal P]_1=-126k_1-63h+28v_1+144=0,
\]
so $k_1=\frac{31}{42}-\frac{13}{36}h+\frac1{18}\tilde q$ and
$v_1=-\frac{51}{28}+\frac58h+\frac14\tilde q$. Substituting these into
$[\zeta^3\mathcal H]_1=0$ and $[\zeta^4\mathcal C_U]_1=0$,
\[
  8[\zeta^3\mathcal H]_1=h^2-8h+12-\tilde q+\tilde q_K-\tilde I-Kh=0,\qquad
  126[\zeta^4\mathcal C_U]_1=5(35\tilde q+62h-49\tilde q_K-318)=0 .
\]
Altogether,
\begin{equation}\label{eq:E9-constants}
\begin{gathered}
  I=Fh=0,\qquad \tilde c_1=7-2h,\qquad
  \tilde q=\tfrac1{35}(318-62h+49\tilde q_K),\\
  Kh=h^2-8h+12-\tilde q+\tilde q_K-\tilde I,\qquad
  \tilde c_2=-3h^2+21h-4\tilde q+4\tilde q_K-3\tilde I-4Kh-46 .
\end{gathered}
\end{equation}
The coefficients $[\cdot]_0$ and $[\cdot]_1$ above, computed from the
polynomials $\mathcal P$, $\mathcal H$, $\mathcal C_U$ of
Lemma~\ref{lem:D5-polynomials}, and the solution for $k_1$, $v_1$ are
verified by certificate~\cert{sec08_stationary/sec08_09_one_third_pole}.

\emph{Step 3: all poles of $f$ are of this kind.}
Note $Kc/c=\tilde c_1/(ac)=2h-7$. If there is a moving pole, then
\textup{(\ref{rem:E6-moving})} gives $Kc/c=\frac12(9+3h)$, hence
$h=23$. By~\eqref{eq:E6-moving-UP}, the coefficient of $s^{-4}$ of
$\mathcal C_U$ at that pole, for $I=Fh=0$ and $ac=-1$, is
\[
  5(\tilde q-\tilde q_K)-2h^2+2h+5Kh+25-(4h+3)\tilde c_1+2\tilde c_2+3\tilde I ,
\]
which by~\eqref{eq:E9-constants} equals $-3h^2+46h-124$, that is $-653$
for $h=23$; a contradiction.

If $f$ has a stationary pole with bounded $y$, then
Proposition~\ref{prop:E6-coexist}(a) gives $Kc/c=2h+5\neq2h-7$. If $f$
has a stationary pole with unbounded $y$ and $j\to0$, let
$w=\lim y^2/f\neq0$. By Lemma~\ref{lem:E7-integer},
Remark~\ref{rem:E8-expansion} and Proposition~\ref{prop:E8-constants},
converted to the present units,
\[
  \begin{gathered}
  \frac{Kc}c=2h+5+18w,\qquad h=-\frac{18w^2-4w-2}{2w-1},\\
  Kh=-\tilde I-\tilde q+\tilde q_K+h^2+2h+136w^2+22hw+48w ;
  \end{gathered}
\]
the first relation is Step~2 of the proof of
Proposition~\ref{prop:E8-constants} with $I=0$, equivalently
$Kc/c=-1/(2w-1)$ by the formula for $h$. The first two relations and
$Kc/c=2h-7$ give $w=-\frac23$, $h=\frac{26}7$, and then the right side of
the third relation is smaller by $\frac89$ than the value of $Kh$
in~\eqref{eq:E9-constants}; a contradiction. The conversion is the
scaling of Remarks~\ref{rem:setting-scaling} and~\ref{rem:D1-scaling}
with $\rho^3=-a$. It gives $a'=-1$ and $a'c'=-1/\rho^2$. Since
$e'=e/\rho$, $F'=F/\rho^2$ and $K'=K$, the bracket $[F,K]=qe+hF+iK$
of~\eqref{eq:D1-brackets} gives $q'=q/\rho$ and $h'=h$, and $I=Fa/a$
gives $I'=I/\rho^2$; hence $(Kq)'=Kq/\rho$ and $(FI)'=FI/\rho^4$.
Moreover $y'=y/\rho$ and $f'=f/\rho^2$. So the scaling leaves $w$, $h$, $Kh$ and $Kc/c$ unchanged,
and it turns $\tilde q$, $\tilde q_K$, $\tilde I$ into $a'c'\,q'$,
$a'c'\,(Kq)'$ and $-a'c'\,(FI)'$. The value $-3h^2+46h-124$, the value
$h=\frac{26}7$ at $w=-\frac23$ and the difference $\frac89$ are verified by
certificate~\cert{sec08_stationary/sec08_09_one_third_pole}.

Hence every pole of $f$ is a pole of the kind considered in this
subsection, and at each of them $\iu$ and $\epsilon$ are chosen as
above. By Step~2, $k_1$, $v_1$ and $m_2$ are real numbers, the same at
all poles.

\emph{Step 4: a quadratic relation for the metric.}
Define the real meromorphic functions $g=mf$,
$\mathcal T=(m^2+1)f+a^2/f$ and $\varpi=(\mathcal T-\mathcal T_0)/(3a)$,
where $\mathcal T_0=a^2(\frac94+2m_2)$ is a real constant. Then
$g^2=f(\mathcal T-f)-a^2$. At points where $f$ is finite, $f,g,\mathcal
T$ and their $e$-derivatives are finite, by
\textup{(\ref{rem:E6-regular})}, since $g=-aG_*$ and $\mathcal T=a^2W+f$.
At every pole of $f$, \eqref{eq:E9-expansion} and $f=-1/\zeta^2$ give
\[
  \mathcal T=\frac{3a}\zeta+\mathcal T_0+O(\zeta),\qquad
  \varpi=\frac1\zeta+O(\zeta).
\]
Hence $f+\varpi^2$ has no poles and is constant by
Lemma~\ref{lem:A2-constancy}. In the same way the functions
\begin{equation}\label{eq:E9-constant-pair}
  eg-\tfrac43f-a(2k_1-1)\varpi,\qquad
  ef+\tfrac43g-(k_1+1)\,e\mathcal T
\end{equation}
have no poles and are constant: at a pole of $f$,
\[
\begin{gathered}
  eg=\frac{\tilde k(2\tilde m-\zeta\partial_\zeta\tilde m)}{\zeta^2}
  =-\frac4{3\zeta^2}+\frac{a(2k_1-1)}\zeta+O(1),\qquad
  ef=-\frac{2\iu\tilde k}{\zeta^2}=\frac{4\iu}{3\zeta^2}-\frac{2\iu ak_1}\zeta+O(1),\\
  g=-\frac{\iu\tilde m}{\zeta^2}=-\frac\iu{\zeta^2}-\frac{3\iu a}{2\zeta}+O(1),\qquad
  e\mathcal T=-\frac{2\iu a}\zeta+O(1),
\end{gathered}
\]
and the poles cancel in both combinations.

Thus $f=c_f-\varpi^2$ for a real constant $c_f$, $\mathcal T=\mathcal
T_0+3a\varpi$, and $g^2=f(\mathcal T-f)-a^2$ is a real polynomial of
degree four in $\varpi$ with leading coefficient $-1$. It is positive at
some point of the real arc, since $g$ is real there and, having poles,
is not identically zero. It is not a square in $\C(\varpi)$: a square
root would be a polynomial whose complex conjugate is $\pm$ itself, so
that its square would not change sign on the real line, whereas $g^2$
is positive at some real value of $\varpi$ and negative for large real
$\varpi$. By the first function in~\eqref{eq:E9-constant-pair},
$eg\in\C(\varpi)$, and $e(g^2)=2g\,eg$ gives
$e\varpi/g=2\,eg/(g^2)'\in\C(\varpi)$. Since $ef=f'(\varpi)\,e\varpi$ and
$e\mathcal T=3a\,e\varpi$, the second constant
in~\eqref{eq:E9-constant-pair} is $g$ times a rational function of
$\varpi$. If it were nonzero, $g$ would lie in $\C(\varpi)$ and $g^2$
would be a square there. So it is zero.

Put $D=-\frac32(k_1+1)$, $\chi=\varpi/a-D$, and define polynomials
$\mathfrak f,\mathfrak g$ by $\mathfrak f(\chi)=f/a^2$ and
$\mathfrak g(\chi)=(\mathcal T-f)/a^2$. With $\mathfrak b=\mathfrak f(0)$
the preceding results give
\[
  \mathfrak f=\mathfrak b-2D\chi-\chi^2,\qquad
  \mathfrak g=\mathfrak g(0)+(3+2D)\chi+\chi^2,\qquad
  g=\tfrac32a^2\chi\,e\chi,\qquad
  eg=\frac{a^2}{3\chi}(\mathfrak f\mathfrak g)' .
\]
Indeed, the first two follow from $f=c_f-a^2(\chi+D)^2$ and
$\mathcal T=\mathcal T_0+3a^2(\chi+D)$; the vanishing of the second
function in~\eqref{eq:E9-constant-pair} gives
$\frac43g=-ef+(k_1+1)e\mathcal T=a^2\bigl(2D+2\chi+3(k_1+1)\bigr)e\chi
=2a^2\chi\,e\chi$; and $e(g^2)=a^4(\mathfrak f\mathfrak g)'e\chi=2g\,eg$
gives the last formula. Take any branch on which $\chi=0$; it exists by
Lemma~\ref{lem:A2-base-change}. There $f$ is finite, so $e\chi$ and $eg$
are finite; hence $g=0$ and $(\mathfrak f\mathfrak g)'(0)=0$. Since
$g^2=a^4\mathfrak f\mathfrak g-a^2$, this means
\[
  \mathfrak b\,\mathfrak g(0)=a^{-2},\qquad
  2D\,\mathfrak g(0)=(3+2D)\mathfrak b .
\]
In particular $D\neq0$. Put $\alpha=(3+2D)/(2D)$; then
$\mathfrak g(0)=\alpha\mathfrak b$ and $a^{-2}=\alpha\mathfrak b^2$.
Since $\mathcal T/a^2=\mathfrak f+\mathfrak g=3\chi+(1+\alpha)\mathfrak b$,
we have $\mathcal T_0/a^2=(1+\alpha)\mathfrak b-3D=\frac94+2m_2$, and
with~\eqref{eq:E9-expansion} we obtain
\[
  k_1=-1-\tfrac23D,\qquad v_1=\tfrac16(1+\alpha)\mathfrak b-D .
\]
The linear relations of Step~2 then become
\begin{equation}\label{eq:E9-linear}
  h=-2k_1+\tfrac49v_1+\tfrac{16}7,\qquad
  \tilde q=2v_1+9k_1+2h-3,\qquad
  \tilde q_K=\tfrac1{49}(35\tilde q+62h-318).
\end{equation}

\emph{Step 5: three coefficients of a quadratic polynomial.}
Put
\[
\begin{aligned}
  \mathfrak n&=-\chi^2-(3+4D)\chi+(1-\alpha)\mathfrak b-2D(3+2D),&
  \mathfrak p&=\tfrac49\mathfrak n,\\
  \mathfrak m&=\frac{3\chi}{2\mathfrak f},&
  \mathfrak j&=\frac{\chi-2D}{2\mathfrak f},\\
  \mathfrak y&=\tfrac12\bigl\{\tfrac13(2\mathfrak n+\chi\mathfrak n')
     -\mathfrak f+\mathfrak g-2\mathfrak m\mathfrak j\mathfrak f\mathfrak p\bigr\}.
\end{aligned}
\]
Expanding $\mathfrak f\mathfrak g$ with $\mathfrak g(0)=\alpha\mathfrak b$
and $a^{-2}=\alpha\mathfrak b^2$ gives
$\mathfrak f\mathfrak g=\chi^2\mathfrak n+a^{-2}$, and therefore
\[
  (e\chi)^2=\mathfrak p,\qquad m=\mathfrak m\,e\chi,\qquad
  j=\mathfrak j\,e\chi,\qquad y=a\,\mathfrak y ;
\]
the first two follow from $g=\frac32a^2\chi\,e\chi$,
$g^2=a^4\mathfrak f\mathfrak g-a^2=a^4\chi^2\mathfrak n$ and $m=g/f$, and
the last two from $ef=2(j-m)f$ and $eg=f-(\mathcal T-f)+2ay+2mjf$. We substitute these formulas, together
with~\eqref{eq:E9-constants} and~\eqref{eq:E9-linear}, into $\mathcal P$,
using $r=1/(a\mathfrak f)$, $e^2\chi=\frac12\mathfrak p'$,
$a^{-2}=\alpha\mathfrak b^2$, and $(e\chi)^2=\mathfrak p$ in products.
The result is
\[
  \mathfrak c_0+\mathfrak c_1\chi+\mathfrak c_2\chi^2
  =12002256\,D^3\mathfrak f\,\mathcal P/a^2 ;
\]
all denominators cancel, the degree in $\chi$ is two, and this identity
defines polynomials $\mathfrak c_0,\mathfrak c_1,\mathfrak c_2$ in
$(\mathfrak b,D)$, of degrees $3,2,2$ in $\mathfrak b$. Their resultants
\[
  \mathfrak r_0=\Res_{\mathfrak b}(\mathfrak c_2,\mathfrak c_0),\qquad
  \mathfrak r_1=\Res_{\mathfrak b}(\mathfrak c_2,\mathfrak c_1)
\]
have degrees $21$ and $16$ in $D$, and their monic greatest common
divisor is $D^8$. The identity $\mathfrak f\mathfrak g=\chi^2\mathfrak
n+a^{-2}$, the polynomials $\mathfrak c_i$ with their degrees, and the
degrees and the greatest common divisor of $\mathfrak r_0,\mathfrak r_1$
are verified by certificate~\cert{sec08_stationary/sec08_09_one_third_pole}.
Since $\chi$ is not constant (it has poles at the poles of $f$),
$\mathcal P=0$ forces
$\mathfrak c_0=\mathfrak c_1=\mathfrak c_2=0$; by
Lemmas~\ref{lem:A2-resultant} and~\ref{lem:A2-gcd},
$\mathfrak r_0(D)=\mathfrak r_1(D)=0$ and then $D^8=0$, contradicting
$D\neq0$.
\end{proof}

\subsection{Boundedness of $y$ at stationary poles}\label{sec:E10}

We show that $y$ is bounded at every stationary pole in the full-rank
case $ac<0$ (Proposition~\ref{prop:E10-bounded}). Together with
Lemma~\ref{lem:E6-vzero}, every stationary pole then has $j\to0$ and
bounded $y$, hence bounded $S$. The proof uses
Sections~\ref{sec:E6}--\ref{sec:E9} and the facts
\textup{(\ref{rem:E6-regular})}, \textup{(\ref{rem:E6-moving})}; the
result is used in Sections~\ref{sec:E11} and~\ref{sec:E12}.

\parhead{Local notation}
The letters introduced in the proof of Proposition~\ref{prop:E10-bounded}
are local to this subsection; in particular $\delta$ denotes there the
number $a^2$, not a transverse variation, and $d$ is the number of
Section~\ref{sec:E8}. For a polynomial in one variable, a prime denotes
the derivative with respect to that variable.

\begin{proposition}\label{prop:E10-bounded}
Let $ac<0$. At every stationary pole of $f$ the function $y$ is bounded.
\end{proposition}

\begin{proof}
By Remarks~\ref{rem:setting-scaling} and~\ref{rem:D1-scaling} we may
assume $a=-1$ on $\gamma$. Suppose that at some stationary pole $y$ is
unbounded; we call such a pole \emph{exceptional}.

\emph{Step 1: expansions and constants.} By
Lemmas~\ref{lem:E6-unbounded} and~\ref{lem:E7-two-cases} and
Proposition~\ref{prop:E9-third}, every exceptional pole has $j\to0$; by
Lemma~\ref{lem:E7-integer}, Remark~\ref{rem:E8-expansion} and
Proposition~\ref{prop:E8-constants} it has the following expansion. Let
$\epsilon^2=1/f$, $V=\lim\epsilon y$, $w=V^2$ and $\tilde z=\epsilon/V$.
Then
\begin{equation}\label{eq:E10-expansion}
\begin{gathered}
  w\in\R\setminus\{0,\tfrac12\},\qquad d=\frac{w-1}{4w-2},\qquad
  m_*^2=ac,\qquad e\tilde z=(m-j)\tilde z,\qquad f=\frac1{w\tilde z^2},\\
  m=m_*+\frac{2w\tilde z}{m_*}+O(\tilde z^2),\qquad
  j=\frac{2wd\tilde z}{m_*}+O(\tilde z^2),\qquad
  \tilde zy=1+\frac{2wd\tilde z}{ac}+O(\tilde z^2),
\end{gathered}
\end{equation}
where the three remainders are power series in $\tilde z$. The numbers
$w$ and $d$ are the same at all exceptional poles, while $m_*$ may have
either sign. The basic constants satisfy
\begin{equation}\label{eq:E10-constants}
\begin{aligned}
  h&=-\frac{18w^2-4w-2}{2w-1},\qquad I=Fh=0,\qquad Kc=(2h+5+18w)c,\\
  Kh&=acFI-ac(q-Kq)+h^2+2h+136w^2+22hw+48w,\\
  K^2c&=3(ac)^2FI-4acKh-140acw^2-54acwh-46acw-4(ac)^2(q-Kq)\\
  &\quad-ac(3h^2+15h+18);
\end{aligned}
\end{equation}
the formula for $Kc$ is Step~2 of the proof of
Proposition~\ref{prop:E8-constants} with $I=0$. The argument below uses
only~\eqref{eq:E10-expansion} and~\eqref{eq:E10-constants} and applies to
every admissible value of $w$.

\emph{All poles of $f$ are exceptional.} If $f$ has a stationary pole
with bounded $y$, Proposition~\ref{prop:E6-coexist}(a) gives
$Kc=(2h+5)c$, contradicting $w\neq0$. If $f$ has a moving pole,
\textup{(\ref{rem:E6-moving})} gives $Kc=\frac12(9+3h)c$, hence
$h=-1-36w$; together with~\eqref{eq:E10-constants} this gives
$54w^2-30w+1=0$. At that moving pole, by~\eqref{eq:E6-moving-UP} with
$a=-1$ and $I=Fh=0$, the coefficient of $s^{-4}$ of $\mathcal C_U$ is
\[
  -5(ac)^2(q-Kq)+2ach^2-2ach-5acKh-25ac+(4h+3)Kc-2K^2c+3(ac)^2FI .
\]
Substituting the last two lines of~\eqref{eq:E10-constants}, $h=-1-36w$
and $Kc=\frac12(9+3h)c$, this equals $ac(904w^2+8w-9)$. The two quadratic
polynomials $54w^2-30w+1$ and $904w^2+8w-9$ have no common root, a
contradiction. The relation $54w^2-30w+1=0$, the value
$ac(904w^2+8w-9)$ and the coprimality of the two quadratics are
verified by
certificate~\cert{sec08_stationary/sec08_10_bounded_transverse_component}.

\emph{Step 2: three constants.} Put
\[
  g=mf,\qquad \mathcal T=(m^2-ac)f+1/f=W-acf,\qquad g^2=f(acf+\mathcal T)-1 .
\]
At an exceptional pole $\mathcal T=4/\tilde z+O(1)$. From
\[
  ef+2g=2jf,\qquad eg=-2acf-\mathcal T-2y+2mjf
\]
and~\eqref{eq:E10-expansion}, the three functions
\begin{equation}\label{eq:E10-three}
  S-wf-\frac{wd}{ac}\mathcal T=\lambda_S,\qquad
  eg+2acf-(d-\tfrac32)\mathcal T=\lambda_g,\qquad
  e\Bigl(f+\frac d{ac}\mathcal T\Bigr)+2g=\lambda_f
\end{equation}
have no poles at exceptional poles. Indeed, in the first function
$S=1/\tilde z^2+4wd/(ac\,\tilde z)+O(1)$ and $wf=1/\tilde z^2$; in the
second, which equals $-2y+2mjf-(d-\frac12)\mathcal T$, we have
$-2y=-2/\tilde z+O(1)$ and $2mjf=4d/\tilde z+O(1)$; in the third,
$ef+2g=2jf=4d/(m_*\tilde z)+O(1)$ and
$e\mathcal T=-4m_*/\tilde z+O(1)$. In each case the poles cancel. At
all other points the three functions are bounded
by~\textup{(\ref{rem:E6-regular})}. By Lemma~\ref{lem:A2-constancy} they
are constants $\lambda_S,\lambda_g,\lambda_f$.

We show that in $\mathcal T=4/\tilde z+\mathcal T_0+O(\tilde z)$ the
constant $\mathcal T_0$ is the same at all exceptional poles. At an
exceptional pole write
\[
  m=m_*+m_1\tilde z+m_2\tilde z^2+O(\tilde z^3),\qquad
  j=j_1\tilde z+j_2\tilde z^2+O(\tilde z^3),\qquad
  \tilde zy=1+y_1\tilde z+y_2\tilde z^2+O(\tilde z^3),
\]
where $m_1=2w/m_*$, $j_1=2wd/m_*$ and $y_1=2wd/(ac)$
by~\eqref{eq:E10-expansion}. Take two exceptional poles. If the two
values of $m_*$ have opposite signs, first replace $(m,j,e)$ by
$(-m,-j,-e)$ at the second pole; then the values of $m_*$, $m_1$, $j_1$,
$y_1$ agree, and $\mathcal P$, $\mathcal H$ and the first two functions
in~\eqref{eq:E10-three} are unchanged (this parity of $\mathcal P$ and
$\mathcal H$ follows from $I=Fh=0$ and is verified by
certificate~\cert{sec08_stationary/sec08_10_bounded_transverse_component};
the third function changes sign and is not used here). Let
$\Delta_m,\Delta_j,\Delta_y$ be the differences of $m_2$, $j_2$, $y_2$
between the two poles. Since $\mathcal T=(m^2-ac)f+1/f$ and
$f=1/(w\tilde z^2)$, we have $\mathcal T_0=(m_1^2+2m_*m_2)/w$, and the
difference of the two values of $\mathcal T_0$ is $2m_*\Delta_m/w$. The
constant terms of the first two functions in~\eqref{eq:E10-three} are
\[
  y_1^2+2y_2-\frac{wd}{ac}\mathcal T_0,\qquad
  -2y_1+\frac2w(m_*j_2+m_1j_1)-\bigl(d-\tfrac12\bigr)\mathcal T_0 ,
\]
where for the second we used $eg+2acf=-\mathcal T-2y+2mjf$. Both are the
same at the two poles, and $ac=m_*^2$; hence
\[
  \Delta_y=d\Delta_m/m_*,\qquad \Delta_j=(d-\tfrac12)\Delta_m .
\]
Now use the leading parts $\mathcal P_0,\mathcal H_0$
of~\eqref{eq:E6-leading}. The two expansions agree in their constant and
linear terms. The parts of $\mathcal P/f$ and $\mathcal H/(fy)$ that
contain explicit powers of $\epsilon=V\tilde z$ have coefficients of
$\tilde z^2$ that depend only on the coefficients of degree at most one
of $m$, $j$, $\tilde zy$; so the difference of the coefficients of
$\tilde z^2$ in $\mathcal P/f$ and $\mathcal H/(fy)$ comes only from the
linearisation of $\mathcal P_0,\mathcal H_0$. At the base point
$\varphi=ey/y$, $j$ and $w_y=y^2/f$ take the values $-m_*$, $0$, $w$,
and the differences of their coefficients of $\tilde z^2$ are
\[
  \Delta\varphi=\Delta_j-\Delta_m+2m_*\Delta_y,\qquad \Delta j=\Delta_j,\qquad
  \Delta w_y=2w\Delta_y ;
\]
those of $j'$ and $\varphi'$ are $2m_*$ times these. Substituting
into~\eqref{eq:E6-leading} gives
\[
  0=-m_*\Delta_m\frac{w(14w-5)}{8(2w-1)},\qquad
  0=-m_*\Delta_m\frac{38w^2+5w-2}{8(2w-1)} ;
\]
these two equations, given the relations for $\Delta_y$ and $\Delta_j$
obtained above, and the coprimality of $w(14w-5)$ and $38w^2+5w-2$ are
verified by
certificate~\cert{sec08_stationary/sec08_10_bounded_transverse_component}.
Since $w\neq0$ and $14w-5$, $38w^2+5w-2$ have no common root,
$\Delta_m=0$. Hence $\mathcal T_0$ is common to all exceptional poles,
and $(\mathcal T-\mathcal T_0)^2-16wf$ is bounded at every point; it is
a constant. Along the real arc $\mathcal T$ is real and not constant,
so comparing imaginary parts shows that $\mathcal T_0$ and this constant
are real.

Moreover $\lambda_f=0$. Indeed, $f$ is a quadratic polynomial in
$\mathcal T$, and $g^2=f(acf+\mathcal T)-1$ is a real polynomial of
degree four in $\mathcal T$ with negative leading coefficient, positive
somewhere on the real line, because $g$ is real on the real arc and,
having poles, is not identically zero. It is not a square in
$\C(\mathcal T)$: a square root would be a polynomial, real or purely
imaginary since its conjugate is $\pm$ itself, and its square would not
change sign on the real line, whereas $g^2$ is positive somewhere and
negative for large real arguments. By the second function
in~\eqref{eq:E10-three}, $eg\in\C(\mathcal T)$, and $e(g^2)=2g\,eg$ shows
that $e\mathcal T/g$ is a rational function of $\mathcal T$. Hence the
left side of the third relation in~\eqref{eq:E10-three} is $g$ times a
rational function of $\mathcal T$. If it were a nonzero constant, $g$
would lie in $\C(\mathcal T)$ and $g^2$ would be a square there; so it
is zero.

\emph{Step 3: the normalised metric curve.} Let $k=\sqrt{-ac}$. Divide
$e,f,g,\mathcal T,\mathcal T_0,a,c,q,Kq,m,j,y$ by
$k,k^2,k^3,k^4,k^4,k^3,k^{-1},k,k,k,k,k$ respectively and keep the
letters; a dot denotes the new $e$. This is again a scaling as in
Remarks~\ref{rem:setting-scaling} and~\ref{rem:D1-scaling}, now with the
positive factor $k$, so that $ac=-1$, while $a$ need no longer equal
$-1$; still $I=0$, and $h$ and $Kc/c$ are unchanged. Put
\[
  \delta=a^2>0,\qquad D=\delta w,\qquad
  \varpi=\tfrac14(\mathcal T-\mathcal T_0),\qquad W_0=\mathcal T-f ;
\]
here $D$ is a real number and $\varpi$ a function. Then
$\mathcal T=(m^2+1)f+\delta/f$ and $W_0=\delta W$, with $W$ recomputed in
the new variables, so that first derivatives are still bounded where $f$
is finite. By Step~2 there is a real constant $\lambda_0$ with
\begin{equation}\label{eq:E10-curve}
  f=\frac{\varpi^2}D+\lambda_0,\qquad g^2=\Pi(\varpi):=fW_0-\delta,\qquad
  \frac{\dot\varpi}g=-\frac D{\varpi-2dD},\qquad
  \dot g=\frac{\Pi'(\varpi)\dot\varpi}{2g};
\end{equation}
the third relation is $\dot f-d\dot{\mathcal T}+2g=0$, that is,
$\lambda_f=0$ in the new units, with $\dot f=(2\varpi/D)\dot\varpi$ and
$\dot{\mathcal T}=4\dot\varpi$.

By Lemma~\ref{lem:A2-base-change} there is a branch on which
$\varpi=2dD$. There $f$ is finite, so $\dot\varpi$ and $\dot g$ are
finite, and~\eqref{eq:E10-curve} gives $g=0$ and $\Pi'(2dD)=0$. With
$f_\star,W_\star$ the values of $f,W_0$ at this point, and since
$\Pi'(2dD)=4\bigl(dW_\star+(1-d)f_\star\bigr)$,
\[
  f_\star W_\star=\delta,\qquad dW_\star+(1-d)f_\star=0 .
\]
Both numbers $f_\star,W_\star$ are real, nonzero and of the same sign,
so the two coefficients $d$ and $1-d$ must have opposite signs: $d<0$ or
$d>1$. Since $w=(2d-1)/(4d-1)$, this gives $w>0$. Put
\[
  \chi=\frac{\varpi-2dD}D,\qquad \mathfrak b=\frac{f_\star}D,\qquad
  \eta=\frac Da=aw,\qquad \eta^2=\frac d{(d-1)\mathfrak b^2},
\]
the last relation being $f_\star^2=d\delta/(d-1)$. Define the
polynomials
\[
\begin{aligned}
  \mathfrak f(\chi)&=\chi^2+4d\chi+\mathfrak b,\qquad
  \mathfrak g(\chi)=-\chi^2+4(1-d)\chi+(1-1/d)\mathfrak b,\\
  \mathfrak p(\chi)&=-\chi^2+4(1-2d)\chi+16d(1-d)-\mathfrak b/d .
\end{aligned}
\]
Then $f=D\mathfrak f$, $W_0=D\mathfrak g$ and
$\mathfrak f\mathfrak g=\chi^2\mathfrak p+1/\eta^2$, and~\eqref{eq:E10-curve}
gives
\begin{equation}\label{eq:E10-param}
  g=-D\chi\dot\chi,\quad \dot\chi^2=\mathfrak p(\chi),\quad
  m=-\frac{\chi\dot\chi}{\mathfrak f},\quad
  j=\frac{2d\dot\chi}{\mathfrak f},\quad
  y=\eta\Bigl[-\chi+\frac{2\mathfrak b(d-1)(\chi+4d)}{\mathfrak f}\Bigr];
\end{equation}
the first two follow from the third relation in~\eqref{eq:E10-curve} and
$g^2=D^2\mathfrak f\mathfrak g-\delta=D^2\chi^2\mathfrak p$, the formula
for $m$ from $m=g/f$, and the last two from $\dot f+2g=2jf$ and
$\dot g=-\mathcal T+2f+2ay+2mjf$. If $d>1$, put $\tilde\chi=\chi+4d$;
then $d\,\mathfrak p=(1-d)\tilde\chi^2-\mathfrak f$. On the real arc
$\mathfrak f=f/D>0$ and $\mathfrak p=\dot\chi^2\ge0$, which is
impossible. Hence $d<0$.

\emph{Step 4: a positive definite quadratic form.} It remains to use
$\mathcal P=0$. Put
\[
  \varrho=1-2d>1,\qquad Q_1=q/\eta,\qquad Q_2=Kq/\eta .
\]
Substitute~\eqref{eq:E10-param} into $\mathcal P$, using
$r=1/(\eta\mathfrak f)$, $n=\eta\mathfrak f$, $a=\eta/w$, $c=-w/\eta$,
the values of $h$, $I$, $Kc/c$ from~\eqref{eq:E10-constants}, and
$\ddot\chi=\frac12\mathfrak p'(\chi)$ to remove second derivatives. In
every term of the result the total exponents of $\dot\chi$ and of $\eta$
are even, so that $\dot\chi^2=\mathfrak p(\chi)$ and
$\eta^2=d/((d-1)\mathfrak b^2)$ eliminate them, and one obtains an
identity of rational functions whose only denominators are powers of
$d$, $d-1$, $2d-1$, $4d-1$, $\mathfrak b$ and $\mathfrak f$, all nonzero.
Namely,
\begin{equation}\label{eq:E10-form}
  16(d-1)(2d-1)\mathfrak b^2\mathfrak f\,\mathcal P
  =\mathfrak c_0+\mathfrak c_1\chi+\mathfrak c_2\chi^2 ,
\end{equation}
with $\mathfrak c_0,\mathfrak c_1,\mathfrak c_2$ independent of $\chi$.
In the combination
\[
  -\mathfrak c_0-2d\mathfrak c_1+(\mathfrak b+8d^2)\mathfrak c_2
  =(Q_1,\mathfrak b,1)\,\mathcal M\,(Q_1,\mathfrak b,1)^{\T}
\]
the constant $Q_2$ cancels, where
\[
  \mathcal M=\begin{pmatrix}
  \varrho(\varrho-1)^2(3\varrho+2)&-2\varrho(\varrho-1)(2\varrho+1)&4\varrho(\varrho-1)^3\\
  -2\varrho(\varrho-1)(2\varrho+1)&4\varrho(\varrho+1)(2\varrho-1)&-(\varrho-1)^3(4\varrho+5)\\
  4\varrho(\varrho-1)^3&-(\varrho-1)^3(4\varrho+5)&8(\varrho-1)^4(6\varrho^2+\varrho-3)
  \end{pmatrix}.
\]
The first leading principal minor is positive. With
$\varrho_1=\varrho-1=-2d>0$, the second and third are
\[
  4\varrho^2\varrho_1^2(6\varrho_1^3+21\varrho_1^2+19\varrho_1+1),\qquad
  \varrho\,\varrho_1^7(1152\varrho_1^5+7632\varrho_1^4+19384\varrho_1^3
  +23365\varrho_1^2+13243\varrho_1+2832),
\]
both positive. The identities
$\mathfrak f\mathfrak g=\chi^2\mathfrak p+1/\eta^2$ and
$d\,\mathfrak p=(1-d)\tilde\chi^2-\mathfrak f$, the fact that $m$, $j$,
$y$ in~\eqref{eq:E10-param} satisfy $\dot f=2(j-m)f$ and the equation
for $em$, the substitution giving~\eqref{eq:E10-form}, the combination,
the matrix $\mathcal M$ and its leading minors are verified by
certificate~\cert{sec08_stationary/sec08_10_bounded_transverse_component}.
Hence $\mathcal M$ is positive definite and the combination is
positive. But the left side of~\eqref{eq:E10-form} vanishes identically
and $\chi$ is not constant, so $\mathfrak c_0=\mathfrak c_1=\mathfrak
c_2=0$; a contradiction. Thus there is no exceptional pole.
\end{proof}

\subsection{Configurations with only moving poles; constancy of the strain modulus}\label{sec:E11}

We first collect the results of Sections~\ref{sec:E6}--\ref{sec:E10} for
the full-rank case. Then we exclude the remaining configuration, in which
$f$ has poles and all of them are moving poles
(Proposition~\ref{prop:E11-no-moving}), and conclude that $S$ is
constant on every connected component of $\{S\neq0\}$
(Proposition~\ref{prop:E11-constant}). Finally we pass from these
components to the closed axis (Lemma~\ref{lem:E11-gluing}): $S$ is either
a positive constant on $\gamma$ or identically zero. This reduces the
case $a_0\neq0$ to Sections~\ref{sec:E12} and~\ref{sec:E13}. In
Table~\ref{tab:roadmap2} the present subsection is the last line of
node~I.2.1; together with Sections~\ref{sec:D2}--\ref{sec:E10} it
completes that node. Besides
Sections~\ref{sec:E1}--\ref{sec:E10} we use the bound on the
transcendence degree in Theorem~\ref{thm:D8-trdeg}.

\parhead{Local notation}
In the proof of Proposition~\ref{prop:E11-no-moving} the letters $k$, $D$,
$d$, $\hat f$, $\hat g$, $\hat h$, $\chi$, $\hat s$, $\omega_0$, $f_0$,
$\lambda$, $\lambda_1$, $\mathfrak P$, $V_\chi$, $\mathfrak A$,
$\mathfrak B$, $\mathfrak Q$, $\mathfrak A_2$ and $b_\chi$ are local; there
$d=D^2$, which differs from the number $d$ of Sections~\ref{sec:E8}
and~\ref{sec:E10}. A dot denotes $e/k$, and $\mathfrak P'=\dd\mathfrak
P/\dd\chi$.

\parhead{The situation for $ac<0$}
At points where $f$ is bounded, $S$ is bounded
by~\textup{(\ref{rem:E6-regular})}. At every stationary pole, $y$ is
bounded by Proposition~\ref{prop:E10-bounded} (whose proof uses
Lemmas~\ref{lem:E6-unbounded}, \ref{lem:E7-two-cases} and
Proposition~\ref{prop:E9-third}), and then $j\to0$ by
Lemma~\ref{lem:E6-vzero}; so $S$ is bounded there. Such poles do not
coexist with moving poles (Proposition~\ref{prop:E6-coexist}(c)). If $f$
has no moving poles, $S$ is therefore bounded at every point of
$\mathbb L$ and is constant by Lemma~\ref{lem:A2-constancy}. Otherwise
$f$ has moving poles, and all poles of $f$ are moving poles.

\begin{proposition}\label{prop:E11-no-moving}
Let $ac<0$. It is impossible that $f$ has moving poles and that every
pole of $f$ is a moving pole.
\end{proposition}

\begin{proof}
\emph{Step 1: the quartic.} Suppose the contrary. At every pole of $f$,
\textup{(\ref{rem:E6-moving})} gives $f=-4s^{-2}+O(1)$ and
$m=m_0-m_0^2s+O(s^2)$ with $2m_0^2=ac$ and $es=1$; by
Proposition~\ref{prop:E6-coexist}(b), $y$ has the same constant term
$y_0$ at all poles and no linear term:
\begin{equation}\label{eq:E11-moving-y}
  y=y_0+O(s^2).
\end{equation}
Let $k=\sqrt{-ac/2}>0$ and put
\[
  \hat f=\frac f{k^2},\quad D=\frac a{k^3},\quad \hat g=\frac{mf}{k^3},\quad
  \hat h=\frac{m^2f+a^2/f}{k^4},\quad \chi=\tfrac14(\hat h+\hat f)-1,\quad
  d=D^2>0 .
\]
Then $\hat f\hat h=\hat g^2+d$, and these functions are bounded at all
points that are not poles of $f$, by~\textup{(\ref{rem:E6-regular})}. At
a pole put $\hat s=ks$ and $\omega_0=m_0/k=\pm\iu$. From the equation
for $em$ in~\eqref{eq:E6-axis}, $j=m+ef/(2f)$ and the expansions above,
\[
  \hat f=-\frac4{\hat s^2}+f_0+O(\hat s),\qquad
  \frac mk=\omega_0+\hat s+\omega_0\hat s^2+O(\hat s^3),\qquad
  \frac jk=-\frac1{\hat s}+\omega_0+O(\hat s),
\]
hence
\[
  \hat h=\frac4{\hat s^2}-\frac{8\omega_0}{\hat s}+4-f_0+O(\hat s),\qquad
  \chi=-\frac{2\omega_0}{\hat s}+O(\hat s).
\]
Since $\chi$ has no constant term, $\chi^2=-4/\hat s^2+O(1)$, and
$S/k^2=(j/k)^2+(y/k)^2=1/\hat s^2-2\omega_0/\hat s+O(1)$. So
$\chi^2-\hat f$ and $S/k^2-\hat h/4$ are bounded at all points and are
constants:
\begin{equation}\label{eq:E11-quartic}
  \hat f=\chi^2-\lambda,\qquad \hat h=4(\chi+1)-\hat f,\qquad
  \hat g^2=\mathfrak P(\chi):=\hat f\hat h-d,\qquad
  \frac S{k^2}=\lambda_1+\frac{\hat h}4,
\end{equation}
with real constants $\lambda,\lambda_1$; $\mathfrak P$ is a real
polynomial of degree four with leading coefficient $-1$. Since moving
poles exist, $\chi$ and $\hat g$ have poles; as $\hat g$ is real on the
real arc and not identically zero, $\mathfrak P$ is positive at some
real number.

\emph{Step 2: a rational function.} Put $V_\chi=\dot\chi/\hat g$. From
$e\log\sqrt f=j-m$ and the equation for $em$ we obtain
\begin{equation}\label{eq:E11-jy}
  \frac jk=\hat g\,\frac{1+\chi V_\chi}{\hat f},\qquad
  \frac yk=\frac{\mathfrak A V_\chi+\mathfrak B}{2D\hat f},\qquad
  \mathfrak A=\tfrac12\hat f\mathfrak P'-2\chi\mathfrak P,\qquad
  \mathfrak B=-\mathfrak P-2\hat f^2+d .
\end{equation}
Indeed, $j/k=m/k+\dot{\hat f}/(2\hat f)$ with $m/k=\hat g/\hat f$ and
$\dot{\hat f}=2\chi\dot\chi$; and with $r=Dk/\hat f$ and $ac=-2k^2$ the
equation for $em$ becomes
$2D\hat f\,y/k=\dot{\hat g}\hat f-\hat g\dot{\hat f}-\hat g^2+d-2\hat f^2$,
where $\dot{\hat g}=\frac12\mathfrak P'V_\chi$ (differentiate
$\hat g^2=\mathfrak P(\chi)$). Since
$(j/k)^2+(y/k)^2=S/k^2=\lambda_1+\hat h/4$, the function $V_\chi$ is a
root of the quadratic polynomial
\[
  \mathfrak Q(T)=\frac{4d\mathfrak P(1+\chi T)^2+(\mathfrak AT+\mathfrak B)^2
  -4d\hat f^2(\lambda_1+\hat h/4)}{4\hat f^2},
\]
which is $d$ times the relation just written, with $V_\chi$ replaced by
the indeterminate $T$. Expanding, the coefficients of $\mathfrak Q$ are
polynomials in $\chi$, and that of $T^2$ is
$\mathfrak A_2=(\chi^2+2\chi+\lambda)^2+d\chi(2-\chi)$.

In fact $V_\chi\in\C(\chi)$. Otherwise $\mathfrak Q$ is irreducible over
$\C(\chi)$. Each of its two roots in the Puiseux field at $\chi=\infty$
defines an embedding of $\C(\chi,V_\chi)$, which extends to $\mathbb L$
because the Puiseux field is algebraically closed
(Lemma~\ref{lem:A2-puiseux}) and $\mathbb L$ is algebraic over
$\C(\chi)$ (Lemma~\ref{lem:A2-base-change}); this is the argument of the
proof of Lemma~\ref{lem:A2-constancy}. The points above $\chi=\infty$ are
poles of $f$, hence moving poles. For both roots,
\eqref{eq:E11-moving-y} and $s\asymp\chi^{-1}$ give
$y/k=y_0/k+O(\chi^{-2})$. Since $\mathfrak A$ has leading term
$-2\chi^4$ and $\hat f\sim\chi^2$, \eqref{eq:E11-jy} shows that the two
roots differ by $O(\chi^{-4})$. The discriminant of $\mathfrak Q$
equals $\mathfrak A_2^2$ times the square of this difference, so it is a
polynomial bounded at infinity, hence constant; then $\mathfrak Q$
splits over $\C(\chi)$, a contradiction.

By~\eqref{eq:E11-jy}, $y$ bounded at $\chi=\infty$, and
$\mathfrak A=-2\chi^4-4\chi^3+O(\chi)$,
$\mathfrak B=-\chi^4-4\chi^3+O(\chi^2)$, we get
\[
  V_\chi=-\frac{\mathfrak B}{\mathfrak A}+O(\chi^{-2})
  =-\tfrac12-\chi^{-1}+O(\chi^{-2}),
\]
so the rational function $V_\chi$ is not constant and has finite poles.
Above every finite value of $\chi$, $f$ is bounded; since
$\hat g=-aG_*/k^3$ and $\hat h=a^2W/k^4$,
\textup{(\ref{rem:E6-regular})} shows that $\dot{\hat f},\dot{\hat
g},\dot{\hat h},\dot\chi$ are bounded there, also where $f=0$. Hence the
poles of $V_\chi=\dot\chi/\hat g$ lie at zeros of $\mathfrak P=\hat g^2$,
and $\dot{\hat g}=\frac12\mathfrak P'V_\chi$ forces such a zero to be
multiple. A real quartic with negative leading coefficient that is
positive somewhere on the real line has neither a fourfold root nor two
distinct multiple roots (these would be two real double roots or a
complex conjugate pair of double roots). At a double or triple root, the
boundedness of $\dot\chi=\hat gV_\chi$ shows that the rational function
$V_\chi$ has at most a simple pole. Hence $V_\chi$ has exactly one
finite pole, which is simple and located at the unique multiple root
$b_\chi$ of $\mathfrak P$; together with the behaviour at infinity,
\[
  V_\chi=-\tfrac12-\frac1{\chi-b_\chi}.
\]
Substituting into~\eqref{eq:E11-jy},
\[
  D\,\frac yk=\lambda+b_\chi+\frac{b_\chi^2+2b_\chi+\lambda-d/2}\chi
  +O(\chi^{-2}),
\]
so~\eqref{eq:E11-moving-y} forces $b_\chi^2+2b_\chi+\lambda-d/2=0$.
Moreover $\mathfrak P(b_\chi)=\mathfrak P'(b_\chi)=0$. Since
$\mathfrak P'(b_\chi)=4\bigl((b_\chi-1)\lambda-b_\chi(b_\chi^2-3b_\chi-2)\bigr)$,
we have $b_\chi\neq1$, and the two equations give
\[
  \lambda=\frac{b_\chi(b_\chi^2-3b_\chi-2)}{b_\chi-1},\qquad
  d=\frac{4b_\chi(b_\chi-2)(b_\chi+1)^2}{(b_\chi-1)^2}.
\]
Therefore $b_\chi^2+2b_\chi+\lambda-d/2
=-4b_\chi(b_\chi+1)(b_\chi-2)/(b_\chi-1)^2$, which is nonzero because
$d\neq0$. This contradiction proves the proposition. The coefficients of
$\mathfrak Q$ (in particular $\mathfrak A_2$), the expansions of
$\mathfrak A$ and $\mathfrak B$ at infinity, the expansion of $D\,y/k$
and the solution of the conditions at the multiple root are verified by
certificate~\cert{sec08_stationary/sec08_11_no_moving_poles}.
\end{proof}

\begin{proposition}\label{prop:E11-constant}
Let $a_0\neq0$, and let $I_S\subset\gamma$ be a connected component of
$\{S\neq0\}$. Then $S$ is constant on $I_S$.
\end{proposition}

\begin{proof}
By Theorem~\ref{thm:D8-trdeg}, the state field $\mathbb L$ of $I_S$ has
transcendence degree at most one. If it is zero, every element of
$\mathbb L$ is algebraic over $\C$ and hence constant; if $e$ is the zero
derivation on $\mathbb L$, every element is constant as well. Otherwise
we are in the setting of Section~\ref{sec:E6}. By
Lemma~\ref{lem:D1-axis-values}(a), $-ac\ge0$ on $\gamma$, so either
$c=0$ on $\gamma$ or $ac<0$ (Definition~\ref{def:setting-cases}). If
$c=0$, $S$ is constant by Proposition~\ref{prop:E5-constant}. If $ac<0$,
$S$ is constant by the paragraph preceding
Proposition~\ref{prop:E11-no-moving} together with that proposition. In
each case $S$ is a constant element of $\mathbb L$, hence constant on the
whole of $I_S$ (Lemma~\ref{lem:E1-arcs}(c)).
\end{proof}

The following lemma passes from arcs to the closed axis. It is the only
place in the treatment of $a_0\neq0$ where configurations in which $S$
vanishes on part of $\gamma$ are excluded.

\begin{lemma}[Gluing along the axis]\label{lem:E11-gluing}
Let $a_0\neq0$. Then $f>0$ at every point of $\gamma$, $S$ is a smooth
function on the whole closed curve $\gamma$, and either $S$ is a
positive constant on $\gamma$ or $S\equiv0$ on $\gamma$.
\end{lemma}

\begin{proof}
\emph{Step 1: $f>0$ and smoothness of $S$.} By
Proposition~\ref{prop:axis}(c) and Lemma~\ref{lem:E1-arcs}(a),(b),
$f>0$ on $\gamma$ and $S=j^2+y^2$ is a smooth function on the closed
curve $\gamma$.

\emph{Step 2: constancy on components.} Since $S\ge0$, the open set
$\{S>0\}\subset\gamma$ equals $\{S\neq0\}$. Let $I_S$ be one of its
connected components. By Proposition~\ref{prop:E11-constant}, $S$ is
constant on $I_S$, say $S\equiv S_0>0$.

\emph{Step 3: the component is all of $\gamma$.} Let a point of $\gamma$
lie in the closure of $I_S$. By Step~1, $S$ is continuous on $\gamma$, so
$S=S_0>0$ at this point, and the point lies in some component of
$\{S>0\}$; this component is open in $\gamma$ and meets $I_S$, hence
equals $I_S$. So $I_S$ is open and closed in the connected curve
$\gamma$, and $I_S=\gamma$. Thus, if $S>0$ somewhere on $\gamma$, then
$S$ is a positive constant on $\gamma$; otherwise $S\equiv0$, since
$S\ge0$.
\end{proof}

\begin{remark}
A priori the zero set of $S$ on $\gamma$ is an arbitrary closed subset of
$\gamma$. Step~3 shows that it is empty or all of $\gamma$, using only
the constancy of $S$ on each component of $\{S>0\}$; no information on
the structure of the zero set is needed.
\end{remark}

\subsection{Positive constant strain modulus}\label{sec:E12}

By Lemma~\ref{lem:E11-gluing}, for $a_0\neq0$ either $S$ is a positive
constant on $\gamma$ or $S\equiv0$ on $\gamma$. In this subsection we
treat the first case and prove that $\gamma$ is a round circle
(Theorem~\ref{thm:E12-circle}; node~I.2.2 of Table~\ref{tab:roadmap2}).
We first show that $f$ is constant (Lemma~\ref{lem:E12-f-constant}),
using Proposition~\ref{prop:E5-constant} and the classification of the
points of the state field in Sections~\ref{sec:E1}--\ref{sec:E10}, and
then that constant $f$ forces constant torsion
(Lemma~\ref{lem:E12-torsion}). The case $S\equiv0$ is treated in
Section~\ref{sec:E13}; both cases are combined in
Theorem~\ref{thm:nondeg-circle}.

\parhead{Local notation}
The letters $\varpi$, $\mathcal T$, $\delta_0$ in the proof of
Lemma~\ref{lem:E12-f-constant} and $\Pi_0$, $\Pi_1$ in the proof of
Lemma~\ref{lem:E12-torsion} are local to this subsection.

\begin{theorem}\label{thm:E12-circle}
Let $a_0\neq0$ and suppose that $S=j^2+y^2$ is a positive constant on
$\gamma$. Then $\gamma$ is a round circle.
\end{theorem}

Since $S>0$ everywhere on $\gamma$, the analytic autonomous system of
Proposition~\ref{prop:D1-axis-equations}(b) holds on the whole closed
axis, so the axis data are real-analytic on $\gamma$ and generate a
differential field of transcendence degree at most one
(Theorem~\ref{thm:D8-trdeg}). If the transcendence degree is zero, $f$
is constant.

\begin{lemma}\label{lem:E12-f-constant}
Under the assumptions of Theorem~\ref{thm:E12-circle}, $f$ is constant
on $\gamma$.
\end{lemma}

\begin{proof}
We may assume that the transcendence degree is one and that $e$ is a
nonzero derivation, so that the setting of Section~\ref{sec:E6} applies
to the state field of any open arc of $\gamma$.

\emph{The case $c=0$.} By Proposition~\ref{prop:E5-constant}, $W$ is
constant, and by~\eqref{eq:E5-W-param}, in which $t_0=m/r$ is denoted
$\lambda$ and $A_W=aW$, the function $t_0$ satisfies
\[
  f=\frac{1+t_0^2}W,\qquad (aW+et_0)^2=4S .
\]
Since $S$ is constant, $et_0$ is constant on the connected curve
$\gamma$. As $t_0=mf/a$ is a smooth function on the closed curve
$\gamma$, the integral of $et_0$ over a period vanishes, so $et_0=0$.
Hence $t_0$ and $f$ are constant.

\emph{The case $ac<0$.} Suppose $f$ is not constant. We use three facts.
\begin{enumerate}[label=\textup{(\roman*)}]
\item At points where $f$ is finite and nonzero, $m,j,y$ are finite
  (by \textup{(\ref{rem:E6-regular})}: $m=-aG_*/f$, $j=m+ef/(2f)$ and
  $2ry=em-m^2+r^2+ac$).
\item At points where $f\to0$, with a suitable choice of $\iu$, the
  functions $m+\iu r$, $(j+\iu y)/\rho_f$ and $(j-\iu y)\rho_f$ are
  bounded, where $\rho_f=f/(2\iu a)$. Indeed, the metric is regular there
  by Proposition~\ref{prop:E1-bounded}, and these functions are $P$,
  $X_+$ and $X_-$ of~\eqref{eq:E1-regular-coordinates}, with $\rho=\rho_f$;
  $P$ is bounded at such points (see the paragraph following that
  display) and $X_\pm$ are bounded by Lemma~\ref{lem:E1-regular}. Hence
  $m,j,y=O(r)$, and
  \[
    rj-my=r(j+\iu y)-(m+\iu r)y=O(r),\qquad
    ry+mj=-\iu r(j+\iu y)+(m+\iu r)j=O(r).
  \]
\item Every pole of $f$ is a stationary pole at which $m\to m_*$ with
  $m_*^2=ac$, $j\to0$ and $y$ is bounded. Indeed, at a moving pole
  $j\sim-1/s$ by~\textup{(\ref{rem:E6-moving})}, so $S$ would have a
  pole; the rest is Lemma~\ref{lem:E6-vzero} and
  Proposition~\ref{prop:E10-bounded}.
\end{enumerate}

\emph{Step 1: a first function without poles.} Put
\[
  \varpi=\frac{j\,ey-y\,ej}S,\qquad
  \mathcal T=\varpi+2y+q-2r ,
\]
and recall $\Delta_*=S-\frac14q^2$, which is constant on $\gamma$. Since
$S$ is constant, $j\,ej+y\,ey=0$, so $ej=-y\varpi$ and $ey=j\varpi$. The
identities~\eqref{eq:D1-on-axis} then give, on $\gamma$,
\begin{equation}\label{eq:E12-frame}
\begin{aligned}
  L&=\Delta_*-y\mathcal T,\qquad t=-j\mathcal T,\qquad
  p_*=f+\Delta_*+y\mathcal T,\\
  X&=y\varpi\mathcal T-j\,e\mathcal T-ah+mI-r(2p_*-L)-mj\mathcal T,\\
  Y&=-j\varpi\mathcal T-y\,e\mathcal T+rI+3rj\mathcal T+mL+fj .
\end{aligned}
\end{equation}
Substituting into $\mathcal P=0$ gives
\begin{equation}\label{eq:E12-P}
\begin{split}
  0=8r\mathcal P={}&(4Sr^2+2ay)\mathcal T
    +4r\bigl\{I(rj-my)+\Delta_*(ry+mj)\bigr\}\\
  &-a(h+2)(r^2+m^2)+4ary(h+4)+r(2ac\Delta_*-2aq+aKq)\\
  &+6amj+2acIm-4ay^2-2ayq+a^2\{Kc-c(h+3)\}.
\end{split}
\end{equation}
At points where $f\to0$, by (ii) all terms except the first are
$O(r^2)$, while the coefficient of $\mathcal T$ is asymptotic to
$4Sr^2$; hence $\mathcal T$ is bounded there.

At points where $f$ is finite and nonzero, $\mathcal T$ is bounded if
$e$ does not increase pole orders. Otherwise the point is a finite-time
point; choose a local time $s$ with $e=\dd/\dd s$, and suppose
$\mathcal T\sim\lambda s^{-\nu}$ with $\lambda\neq0$, $\nu>0$. Then
$\varpi\sim\mathcal T$, and at least one of $ej,ey$ has a pole of the
same order, because $S\neq0$. Since $j,y$ are bounded Puiseux series,
their derivatives have pole order less than one, so $0<\nu<1$.
By~\eqref{eq:E12-frame},
\[
  L,t=O(s^{-\nu}),\qquad X=-j\,e\mathcal T+O(s^{-2\nu}),\qquad
  Y=-y\,e\mathcal T+O(s^{-2\nu}).
\]
Write $\mathcal H=-j\,eX-y\,eY+\mathcal H^\circ$ as
in~\eqref{eq:D1-axis-linear}: $\mathcal H^\circ$ is at most affine in
$X,Y$, with coefficients at most linear in $L,t$, and its part free of
$X,Y$ is at most quadratic in $L,t$. Using $j\,ej+y\,ey=0$ we obtain
\[
  0=\mathcal H=S\,e^2\mathcal T+O(s^{-2\nu-1}),
\]
which contradicts $e^2\mathcal T\sim\lambda\nu(\nu+1)s^{-\nu-2}$, since
$\nu<1$. The identity~\eqref{eq:E12-P} modulo $j^2+y^2-S$ and the degree
bounds for $\mathcal H^\circ$ are verified by
certificate~\cert{sec08_stationary/sec08_12_constant_curvature}.

At poles of $f$, $\mathcal T$ is bounded, because $e$ does not increase
pole orders and $j,y,r$ are bounded. Hence $\mathcal T$ has no poles and
is constant by Lemma~\ref{lem:A2-constancy}.

\emph{Step 2: a second function without poles.} Put
$\delta_0=\frac12(q-\mathcal T)$, a constant. At every pole of $f$,
$\varpi\to0$, $r\to0$ and $j\to0$, so $y\to-\delta_0$ and
$\delta_0^2=S>0$. From
\[
  ej=-y\varpi=2y(y+\delta_0-r),\qquad (y+\delta_0)(y-\delta_0)=-j^2
\]
and $y-\delta_0\to-2\delta_0\neq0$ we get $y+\delta_0=O(j^2)$. If
$j\not\equiv0$, then at the pole $e\log r\to2m_*\neq0$; since $j$ and $r$
both vanish there, $e\log j$ tends to $2m_*$ times the ratio of their
orders, a nonzero constant. Therefore $ej=O(j^2)+O(r)$ gives $j=O(r)$.
If $j\equiv0$, this bound holds trivially.

Hence $f(y+\delta_0)=O(fr^2)=O(r)$ tends to zero at every pole of $f$,
and $f(y+\delta_0)$ is bounded at all other points, including those where
$f\to0$, by (i) and (ii). It is therefore a constant. A nonconstant $f$
has a pole, so the constant is zero. This forces $y=-\delta_0$ and $j=0$
identically; but then $ej=2\delta_0r\neq0$, a contradiction.
\end{proof}

\begin{lemma}\label{lem:E12-torsion}
Let $a_0\neq0$ and let $S$ be a positive constant and $f$ a constant on
$\gamma$. Then the curvature and the torsion of $\gamma$ are constant,
and $\gamma$ is a round circle.
\end{lemma}

\begin{proof}
Since $f$ is constant, $r=a/f$ is a nonzero real constant and $m=j$ (as
$ef=2(j-m)f$). Then
\begin{equation}\label{eq:E12-fconst}
  m^2+y^2=S,\qquad em=S-ac-(y-r)^2 .
\end{equation}
Suppose $m$ is not constant, and consider a point of $\gamma$ at which
$m$ attains its maximum. If $y\neq0$ there, then near this point $y$ is
a smooth function of $m$, and~\eqref{eq:E12-fconst} is an autonomous
equation for $m$ whose right side vanishes at the maximum; by
uniqueness, $m$ is constant near the point, and by analyticity of the
axis data on $\gamma$ it is constant on $\gamma$, contrary to our
assumption. Hence $y=0$ at the maximum point, and $S=ac+r^2$.
Therefore
\begin{equation}\label{eq:E12-max}
  em=-y(y-2r),\qquad ey=m(y-2r).
\end{equation}
The second relation follows from the first by differentiating
$m^2+y^2=S$ where $y\neq0$; $y$ cannot vanish on an open arc (then $m$
would be constant), so it holds everywhere by continuity.

Evaluate $\mathcal P$ and $\mathcal H$ on $\gamma$, computing the
$e$-derivatives of $j=m$ and $y$ that occur in them by~\eqref{eq:E12-max},
and reduce by $m^2=S-y^2$. The result has the form
$\Pi_0(y)+m\,\Pi_1(y)$ with polynomials $\Pi_0,\Pi_1$. Since $y$ is not
constant, if this vanishes identically then $\Pi_0=\Pi_1=0$; otherwise
$S-y^2$ would be the square of a rational function of $y$, which is
impossible because it has two simple roots. Three coefficients suffice:
\begin{center}
\begin{tabular}{@{}ll@{}}
\toprule
term & coefficient\\
\midrule
$m^0y^2$ in $\mathcal P$ & $\tfrac18(-4S+fh-2f+q^2)$\\
$m^0y$ in $\mathcal P$ & $\tfrac18r(16S+4fh+8f-q^2)$\\
$m^0y^3$ in $\mathcal H$ & $-\tfrac14(64S-5f+5q^2)$\\
\bottomrule
\end{tabular}
\end{center}
The value of $Kq$ does not enter. These three coefficients are verified
by certificate~\cert{sec08_stationary/sec08_12_torsion_coefficients}.
The first two give $fh=4S+2f-q^2$ and $32S+16f-5q^2=0$; the third gives
$64S-5f+5q^2=0$. Adding, $96S+11f=0$, which contradicts $S,f>0$.

Hence $m$ is constant, and~\eqref{eq:E12-fconst} shows that $y$ is
constant. So the curvature $\kappa=\sqrt f>0$ and the torsion
$\tau=z-r=y+q/2-r$ of $\gamma$ (see~\eqref{eq:D1-connection}) are
constant, and $\gamma$ is a round circle by
Lemma~\ref{lem:setting-circle}.
\end{proof}

\begin{proof}[Proof of Theorem~\ref{thm:E12-circle}]
Combine Lemmas~\ref{lem:E12-f-constant} and~\ref{lem:E12-torsion}.
\end{proof}

\subsection{Vanishing strain modulus}\label{sec:E13}

We treat here the second case of Lemma~\ref{lem:E11-gluing}, in which
$S\equiv0$ on $\gamma$, and prove that $\gamma$ is again a round circle
(Theorem~\ref{thm:E13-circle};
node~I.2.3 of Table~\ref{tab:roadmap2}). Here the system of
Proposition~\ref{prop:D1-axis-equations} cannot be solved for the highest
derivatives, and no analyticity is available. The argument uses only
the frame equations of Section~\ref{sec:D1} on the tube and finitely
many transverse Taylor coefficients, and it assumes no convergence of
transverse series; the final elimination uses
Lemmas~\ref{lem:A2-resultant} and~\ref{lem:A2-gcd}. At the end of the
subsection we combine Sections~\ref{sec:E11}--\ref{sec:E13} into
Theorem~\ref{thm:nondeg-circle}.

\begin{theorem}\label{thm:E13-circle}
Let $a_0\neq0$ and suppose $S\equiv0$ on $\gamma$. Then the curvature of
$\gamma$ is constant, and $\gamma$ is a round circle.
\end{theorem}

\parhead{Normalisation and local notation}
By Remarks~\ref{rem:setting-scaling} and~\ref{rem:D1-scaling} we assume
$a=-1$ on $\gamma$. We put $Q=1/f$ and denote values on $\gamma$ of
basic functions by a subscript $0$ ($h_0$, $q_0$); for the structure
function $c$ we write $\hat c=c|_\gamma=-c_0$, where $c_0=\psi_{xx}(0,0)$
as in Proposition~\ref{prop:coordinates}. The letters $x$, $w$, $\Phi$,
$\mathcal B$, $\varrho_b$, $\hat s$, $\vartheta$, $\eta_e$, the Taylor
coefficients of~\eqref{eq:E13-taylor} and the residuals
$\mathfrak r_F,\mathfrak r_U$ introduced in the proof are local to this
subsection. Since $j,y$ are real, $S\equiv0$ means $j=y=0$ on $\gamma$.

\begin{proof}
\emph{Step 1: a quadratic relation along the axis.} From $j=y=0$
and~\eqref{eq:E6-axis},
\begin{equation}\label{eq:E13-axis}
  eQ=2mQ,\qquad em=m^2-Q^2+\hat c,\qquad
  \mathcal E:=\frac{m^2+Q^2+\hat c}Q\ \text{ is constant on }\gamma ;
\end{equation}
indeed $e(m^2+Q^2+\hat c)=2m(m^2+Q^2+\hat c)$, so $e\mathcal E=0$.
Suppose, for contradiction, that $Q$ is not constant. Since $Q>0$, $m=0$
at the two distinct extreme values of $Q$ on the closed curve $\gamma$;
by~\eqref{eq:E13-axis} both extreme values are roots of
$T^2-\mathcal ET+\hat c$, which therefore has two distinct positive
roots. Hence $\hat c>0$, $\mathcal E>0$ and $\mathcal E^2>4\hat c$.

By~\eqref{eq:E13-axis}, every intermediate value of $Q$ satisfies
$m^2=\mathcal EQ-Q^2-\hat c>0$, and both signs of $m$ occur over it (on
an increasing and on a decreasing stretch of $Q$). Consequently, if a
Laurent polynomial in $Q,m$ (with negative powers of $Q$ only) vanishes
identically on $\gamma$, then after eliminating $m^2$ by the quadratic
relation it takes the form $\Psi_0(Q)+m\,\Psi_1(Q)$, and the two
signs of $m$ over each intermediate value give $\Psi_0=\Psi_1=0$
on an interval; so every coefficient of $m^kQ^\nu$, $k\in\{0,1\}$,
$\nu\in\Z$, vanishes. We call this step the \emph{axial reduction}.
Derivatives along the axis are computed by
\[
  D_0Q=2mQ,\qquad D_0m=\mathcal EQ-2Q^2,\qquad D_0(Q^{-1})=-2mQ^{-1};
\]
below, $D_0$ acts only on the coefficients of transverse series, which
are functions on $\gamma$, and not on basic constants.

\emph{Step 2: three vector fields on the basic disc.} Basic functions
are constant along the orbits of $u$ (Lemma~\ref{lem:setting-basic}). By
Proposition~\ref{prop:axis}(d) we regard them as functions on the
transverse disc $\Sigma_0$, the \emph{basic disc}, as in Step~2 of the
proof of Lemma~\ref{lem:E5-stationary}. Recall
$\ell=|B|$ and $C=B\cdot u$, both equal to $1$ on $\gamma$, and take
\[
  x=p+\tfrac12\ell^2-\bigl(p+\tfrac12\ell^2\bigr)\big|_\gamma=H-H|_\gamma,
  \qquad w=\ell^2G,\qquad \Phi=\int_{\psi|_\gamma}^\psi\frac{\dd\psi}C .
\]
Then $\ell^2=1+2x-2(p(\Phi)-p(0))$ and, by
Lemma~\ref{lem:D1-axis-values}(c), $q=-(\log C)_\Phi-p_\Phi/\ell^2$. By
$B\times u=\nabla\psi$ and the formula~\eqref{eq:D1-u} for $u$ in the
frame, $F\Phi=G$, $K\Phi=eG/a$ and $e\Phi=0$; by the formulas for $FG$,
$KG$ and $Ka$ in~\eqref{eq:D1-jacobi} and~\eqref{eq:D1-u},
\[
  Fx=0,\qquad Kx=\ell^2,\qquad ex=-w,\qquad Fw=a\ell^2,\qquad Kw=2w .
\]
On $\gamma$ the matrix $\bigl(\begin{smallmatrix}Fx&Fw\\ Kx&Kw\end{smallmatrix}\bigr)$
equals $\bigl(\begin{smallmatrix}0&a\\ 1&0\end{smallmatrix}\bigr)$, so
$(x,w)$ are coordinates on the basic disc, and
\[
  \mathcal B:=\frac{\Phi_w}w=\frac1{a\ell^4},\qquad
  \varrho_b:=\frac{\Phi_x}{\mathcal B}=ew,\qquad G=\frac w{\ell^2};
\]
these identities are first obtained where $w\neq0$ and then extended by
smoothness.

Let $\hat s$ be a time function of $u$ ($u=\partial_{\hat s}$) with
$F\hat s=0$: choose it on $\{w=0\}$ and extend it along $F$, which is
possible because $[u,F]=0$; replacing $\hat s$ by $\hat s+g(x)$ we may
also assume $K\hat s=0$ on $\{w=0\}$. The coefficients of the three
basic vector fields do not depend on $\hat s$, and on transverse Taylor
series they act as
\begin{equation}\label{eq:E13-fields}
\begin{aligned}
  F&=a\ell^2\partial_w,\qquad
  K=\ell^2\partial_x+2w\partial_w+\ell^2\vartheta D_0,\\
  e&=-w\partial_x+\varrho_b\partial_w+\eta_e D_0,\qquad
  \eta_e=\frac\ell C-w\vartheta,\qquad
  \vartheta_w=\frac\ell Cq\mathcal B,\quad \vartheta(x,0)=0 .
\end{aligned}
\end{equation}
Indeed, the coefficients of $D_0$ in \eqref{eq:E13-fields} are
$F\hat s=0$, $K\hat s=\ell^2\vartheta$ and $e\hat s=\eta_e$; this defines
$\vartheta$ and $\eta_e$, and $\vartheta(x,0)=0$ because $K\hat s=0$ on
$\{w=0\}$. The $1$-form $\theta=B^\flat/C=(\ell/C)e^\flat$ of
Proposition~\ref{prop:coordinates} satisfies $\theta(u)=1$ and
$\Lie_u\theta=0$, so $\theta=\dd\hat s+\alpha_x\,\dd x+\alpha_w\,\dd w$
with $\alpha_x,\alpha_w$ independent of $\hat s$. Since
$e^\flat(F)=e^\flat(K)=0$, we have $\theta(F)=\theta(K)=0$. The first
relation gives $a\ell^2\alpha_w=0$, hence $\alpha_w=0$; the second gives
$\ell^2\vartheta+\ell^2\alpha_x=0$, hence $\alpha_x=-\vartheta$.
Therefore $e^\flat=(C/\ell)(\dd\hat s-\vartheta\,\dd x)$, and
$e^\flat(e)=1$ reads $(C/\ell)(\eta_e+w\vartheta)=1$, which is the
formula for $\eta_e$. Next,
$[e,F]\hat s=e(F\hat s)-F(e\hat s)=-a\ell^2(\eta_e)_w$ and
$aK\hat s=a\ell^2\vartheta$, so $(\eta_e)_w=-\vartheta$; by the formula
for $\eta_e$ this is equivalent to $(\ell/C)_w=w\vartheta_w$. Finally,
$\ell^2=1+2x-2(p(\Phi)-p(0))$ and $q=-(\log C)_\Phi-p_\Phi/\ell^2$ give
\[
  \partial_w\log\frac\ell C
  =-\Bigl(\frac{p_\Phi}{\ell^2}+(\log C)_\Phi\Bigr)\Phi_w
  =q\,\Phi_w=q\,w\mathcal B ,
\]
so $w\vartheta_w=(\ell/C)_w=(\ell/C)\,qw\mathcal B$, and division by
$w$ gives the formula for $\vartheta_w$. On $\gamma$, $\partial_{\hat s}=e$,
so $D_0$ here is the axial derivation of Step~1. From $[e,K]w$ and the
formulas~\eqref{eq:D1-brackets} and~\eqref{eq:D1-jacobi} the remaining
basic functions are
\begin{equation}\label{eq:E13-basic}
\begin{gathered}
  a=\frac1{\ell^4\mathcal B},\qquad
  ac=\frac{3\varrho_b}{\ell^2}-(\varrho_b)_x-2G(\varrho_b)_w+2G^2,\\
  h=-\frac{Ka+e^2q+q\,eG}a,\qquad A=\frac{ea}a,\qquad
  I=\frac{Fa}a,\qquad i=eq+Gq .
\end{gathered}
\end{equation}
In particular $\Phi_{xx}(0)=-\hat c$, $\Phi_{xw}(0)=0$,
$\Phi_{ww}(0)=-1$, and $Ka/a=-h_0$ on $\gamma$ gives
$[xw^2]\Phi=\frac12(4-h_0)$. It therefore suffices to introduce the
following real unknowns, all coefficients of ordinary power series:
\begin{equation}\label{eq:E13-taylor}
\begin{split}
  \Phi&=-\tfrac12(\hat cx^2+w^2)+\tfrac12(4-h_0)xw^2
  +\sum_{\substack{k+l\ge3,\ l\neq1\\ (k,l)\neq(1,2)}}\phi_{kl}x^kw^l,\\
  p(\Phi)-p(0)&=\sum_{i\ge1}p_i\Phi^i,\qquad
  \log C=(-q_0-p_1)\Phi+\sum_{i\ge2}l_i\Phi^i .
\end{split}
\end{equation}
There is no term linear in $w$, because $\Phi_w=w\mathcal B$. These
coefficients are constant along $\gamma$, since the functions involved
are basic. The construction of~\eqref{eq:E13-fields} only needs a local
choice of time, and the same expansion on the basic disc applies along
the whole axis.

\emph{Step 3: a recursion for two unknown series.} In the coordinates
of~\eqref{eq:E13-fields} we take the transverse Taylor series of $Q$ and
$m$; their values on $\gamma$ are the functions $Q,m$ of Step~1. Suppose
they are known up to transverse degree $k-1$. Since the component
$-w\partial_x+\varrho_b\partial_w$ of $e$ in~\eqref{eq:E13-fields}
vanishes at the origin, $e$ does not lower the transverse degree. The
formulas~\eqref{eq:D1-derivatives}, \eqref{eq:D1-flatness}
and~\eqref{eq:D1-eLt} give, in the same degree,
\[
\begin{aligned}
  f&=1/Q,\qquad r=aQ,\qquad j=m-\frac{eQ}{2Q},\qquad z=y+\tfrac12q,\\
  y&=\frac{em-(A-G)m-m^2+r^2+ac}{2r},\\
  L&=ej+j^2-z^2+2ry,\qquad t=-ey-2(z-r)j-rG-\tfrac12eq,\\
  p_*&=eG+G^2-2Gj+f+2(j^2+y^2-\tfrac14q^2)-L,\\
  X&=et-ah+m(I+i)-r(2p_*-L)+mt,\\
  Y&=eL-\tfrac12Fq+rI-3rt-ri+mL+fj ;
\end{aligned}
\]
the right sides of the formulas for $X=Fj$ and $Y=Fy$ contain no
undetermined transverse derivatives. Then, by~\eqref{eq:D1-scalars},
\eqref{eq:D1-derivatives}, \eqref{eq:D1-flatness} and~\eqref{eq:D1-Um},
\[
\begin{aligned}
  U&=f\bigl(K+(m/a)F\bigr),\qquad Fm=m(I+i)+r(L-p_*)-ah,\\
  Uj&=\tfrac12Fq-Y+(G-2j)L+2y(t+i),\\
  Uy&=X+fq-FG-2yL+(G-2j)(t+i)-\tfrac12Uq,\\
  Um&=-f(j-m)+(2j-m-G)p_*+(2y-r)t-ep_*+Uj .
\end{aligned}
\]
These values are inserted into
\begin{equation}\label{eq:E13-recursion}
\begin{aligned}
  Q_w&=-\frac{2Qt}{a\ell^2},\qquad m_w=\frac{Fm}{a\ell^2},\\
  Q_x&=\frac{-2Q^2p_*+2mQt/a-2wQ_w}{\ell^2}-\vartheta D_0Q,\\
  m_x&=\frac{Q\,Um-(m/a)Fm-2wm_w}{\ell^2}-\vartheta D_0m ,
\end{aligned}
\end{equation}
which express $F\log\sqrt f=t$, $U\log\sqrt f=p_*$, $Fm$ and $Um$ in the
coordinates. Integrating the homogeneous part of degree $k-1$ of the
$w$-derivatives gives all coefficients of degree $k$ that contain $w$;
the coefficient of $x^{k-1}$ in the $x$-derivatives, divided by $k$,
gives the coefficient of $x^k$. This determines both series uniquely up
to degree $k$.

With the data of degree $k$ we recompute $y$ and check, in degree $k-1$,
the two necessary identities
\begin{equation}\label{eq:E13-residuals}
  \mathfrak r_F:=F(y)-Y=0,\qquad
  \mathfrak r_U:=\bigl(K+(m/a)F\bigr)(y)-Q\,Uy=0 ,
\end{equation}
where on the left the derivative is applied to the recomputed $y$ and on
the right $Y$ and $Uy$ are given by the formulas above. To reach degree
$k$ it suffices to keep $\Phi$ up to degree $k+3$, since $\mathcal B$
loses two orders and $Ka$, $Fa$ need one more transverse derivative. All
divisions are by series with nonzero constant term.

\emph{Step 4: elimination.} For a residual $\mathfrak r\in\{\mathfrak r_F,
\mathfrak r_U\}$ let $[\mathfrak r]_{\alpha\beta;k\nu}$ denote the
coefficient of $m^kQ^\nu$ obtained by applying the axial reduction to
the coefficient of $x^\alpha w^\beta$ of $\mathfrak r$. By Step~1 all these
numbers vanish. Table~\ref{tab:E13-elimination} lists $19$ of these
equations; each is linear, with the indicated coefficient (nonzero
since $\hat c\neq0$ and $\mathcal E\neq0$), in the unknown of the second
column, which is solved for and substituted. Across degrees, the series
of the next degree are recomputed with the data already solved for. For
instance, the first four rows give
\[
  \phi_{03}=0,\quad \phi_{30}=-\tfrac12\hat ch_0,\quad
  p_1=q_0-\tfrac12\mathcal E(h_0+2)+\tfrac14\hat cq_0^2,\quad
  h_0=\tfrac18\mathcal Eq_0^2-\tfrac52 .
\]

\begin{table}[ht]
\centering
\small
\begin{tabular}{@{}rlll@{\qquad}rlll@{}}
\toprule
$k$ & unknown & equation & coefficient &
$k$ & unknown & equation & coefficient\\
\midrule
1 & $\phi_{03}$ & $[\mathfrak r_U]_{00;1,-1}$ & $3\hat c$ &
3 & $\phi_{05}$ & $[\mathfrak r_F]_{02;0,0}$ & $-\frac{15}2\mathcal E$\\
1 & $\phi_{30}$ & $[\mathfrak r_U]_{00;0,-1}$ & $-3$ &
3 & $\phi_{23}$ & $[\mathfrak r_F]_{11;1,-1}$ & $-6$\\
1 & $p_1$ & $[\mathfrak r_U]_{00;0,0}$ & $1$ &
3 & $\phi_{14}$ & $[\mathfrak r_F]_{02;1,-1}$ & $-4$\\
2 & $h_0$ & $[\mathfrak r_U]_{10;0,1}$ & $4$ &
3 & $\phi_{32}$ & $[\mathfrak r_F]_{11;0,-1}$ & $-6$\\
2 & $\phi_{13}$ & $[\mathfrak r_F]_{01;1,-1}$ & $-3$ &
3 & $p_2$ & $[\mathfrak r_F]_{11;0,0}$ & $2$\\
2 & $\phi_{22}$ & $[\mathfrak r_F]_{01;0,-1}$ & $-2$ &
3 & $\phi_{50}$ & $[\mathfrak r_U]_{20;0,-1}$ & $-30$\\
2 & $\phi_{40}$ & $[\mathfrak r_U]_{10;0,-1}$ & $-12$ &
4 & $\phi_{24}$ & $[\mathfrak r_F]_{12;1,-1}$ & $-8$\\
2 & $l_2$ & $[\mathfrak r_F]_{01;0,0}$ & $-1$ &
4 & $\phi_{06}$ & $[\mathfrak r_F]_{03;0,-1}$ & $12\hat c$\\
2 & $\phi_{04}$ & $[\mathfrak r_U]_{10;0,0}$ & $-8\hat c\mathcal E$ &
4 & $\phi_{42}$ & $[\mathfrak r_F]_{21;0,-1}$ & $-12$\\
 & & & & 4 & $l_3$ & $[\mathfrak r_F]_{03;0,0}$ & $\frac32$\\
\bottomrule
\end{tabular}
\caption{The $19$ linear eliminations of Step~4 in the proof of
Theorem~\ref{thm:E13-circle}, in the order in which they are performed
(first the left column, then the right). Here $k$ is the transverse
degree of the recursion.}
\label{tab:E13-elimination}
\end{table}

After these substitutions consider the five remainders
\[
  (\Pi_0,\Pi_1,\Pi_2,\Pi_3,\Pi_4)
  =\mathcal E\bigl(\mathcal E[\mathfrak r_U]_{20;0,2}-4[\mathfrak r_U]_{20;0,1},\
  [\mathfrak r_U]_{20;0,0},\ [\mathfrak r_U]_{30;0,0},\ [\mathfrak r_U]_{30;0,1},\
  [\mathfrak r_U]_{30;0,2}\bigr).
\]
They are polynomials with rational coefficients in
$(\hat c,\mathcal E,q_0)$ only, of degrees $(2,3,4)$, $(3,5,6)$,
$(4,6,8)$, $(4,5,8)$, $(3,6,8)$ in the three variables. Put
\[
  \Xi_i=\Res_{\hat c}(\Pi_0,\Pi_i)/\mathcal E^2\quad(1\le i\le4),\qquad
  \Upsilon_i=\Res_{\mathcal E}(\Xi_1,\Xi_i)\quad(2\le i\le4).
\]
The divisions are exact; the degrees of $\Xi_1,\dots,\Xi_4$ in
$(\mathcal E,q_0)$ are $(12,21)$, $(17,28)$, $(15,27)$, $(9,22)$; the
polynomials $\Upsilon_2,\Upsilon_3,\Upsilon_4$ in $q_0$ have degrees
$583$, $531$, $393$, and their monic greatest common divisor is
$q_0^{162}$. If basic data as above existed, then
$\Pi_0=\dots=\Pi_4=0$ at the real point $(\hat c,\mathcal E,q_0)$; by
Lemma~\ref{lem:A2-resultant} each $\Xi_i$ and then each $\Upsilon_i$
would vanish there ($\mathcal E\neq0$), and by Lemma~\ref{lem:A2-gcd}
$q_0^{162}=0$, so $q_0=0$. But
\[
  \Pi_0(\hat c,\mathcal E,0)=20\hat c^2-5\hat c\mathcal E^2-15\mathcal E
  =5\hat c(4\hat c-\mathcal E^2)-15\mathcal E<0
\]
by Step~1. This contradiction shows that $Q$ is constant.

Steps~3 and~4 are verified by
certificate~\cert{sec08_stationary/sec08_13_vanishing_strain}. With the
Taylor coefficients $\phi_{kl},p_i,l_i,h_0,q_0,\hat c$
of~\eqref{eq:E13-taylor} as indeterminates, it computes the series of
$Q$ and $m$ by~\eqref{eq:E13-recursion} up to transverse degree $4$,
forms the residuals~\eqref{eq:E13-residuals} and applies the axial
reduction to their coefficients. It verifies that each equation of
Table~\ref{tab:E13-elimination} is linear in its unknown with the stated
coefficient, that after the $19$ substitutions all other unknowns have
disappeared from $\Pi_0,\dots,\Pi_4$, and it verifies the degrees stated
above, the greatest common divisor $q_0^{162}$ and the formula for
$\Pi_0(\hat c,\mathcal E,0)$; it also verifies the commutation relations
of the fields~\eqref{eq:E13-fields} to the order needed. The remaining
pivots of Table~\ref{tab:E13-elimination} and the remainders
$\Pi_0,\dots,\Pi_4$ are computed in this certificate; the text displays
the first four eliminations.

\emph{Step 5: the circle.} Since $Q$ is constant, $m=0$
by~\eqref{eq:E13-axis}, and the curvature $\kappa=Q^{-1/2}$ and the
torsion $\tau=y+q/2-r=\frac12q_0+Q$ are constant. By
Lemma~\ref{lem:setting-circle}, $\gamma$ is a round circle.
\end{proof}

\parhead{Conclusion for nondegenerate axes}

\begin{theorem}\label{thm:nondeg-circle}
Let $(\Omega,B,p,u,\psi,\gamma)$ be a quasisymmetric equilibrium whose
magnetic axis is nondegenerate, $a_0\neq0$
(Definition~\ref{def:setting-cases}). Then $\gamma$ is a round circle.
\end{theorem}

\begin{proof}
By Lemma~\ref{lem:E11-gluing}, either $S$ is a positive constant on
$\gamma$ or $S\equiv0$ on $\gamma$. In the first case $\gamma$ is a round
circle by Theorem~\ref{thm:E12-circle}, in the second case by
Theorem~\ref{thm:E13-circle}. Lemma~\ref{lem:E11-gluing} rests on
Proposition~\ref{prop:E11-constant}, which uses
Proposition~\ref{prop:E5-constant} in the rank-one case $c=0$ and
Sections~\ref{sec:E6}--\ref{sec:E11} in the full-rank case $ac<0$; the
rank-one case enters the proof of Lemma~\ref{lem:E12-f-constant} through
Proposition~\ref{prop:E5-constant} as well.
\end{proof}

Together with Theorems~\ref{thm:degenerate} and~\ref{thm:mixed-circle}
for degenerate axes, Theorem~\ref{thm:nondeg-circle} gives
Theorem~\ref{thm:A} (Section~\ref{sec:proof}).
\section{Local rigidity near a circular axis}\label{sec:local}

In this section we prove Theorem~\ref{thm:B}: if the magnetic axis is a
round circle, then $u$ coincides with a rotation field on a full
neighbourhood of $\gamma$. We use Lemma~\ref{lem:setting-identities},
Proposition~\ref{prop:axis}(c),(d), by which the flow of $u$ is periodic
with a common minimal period on a tube around $\gamma$, the adapted
coordinates of Proposition~\ref{prop:coordinates}, and the hypothesis
that $\gamma$ is a circle. Nothing is assumed about the transverse
Hessian of $\psi$ on $\gamma$ or about the profiles $p(\psi)$ and
$C(\psi)$. The result, Theorem~\ref{thm:F1-local}, is used in
Section~\ref{sec:proof}.

\begin{theorem}[Local rigidity]\label{thm:F1-local}
Let $(\Omega,B,p,u,\psi,\gamma)$ be a quasisymmetric equilibrium whose
magnetic axis $\gamma$ is a round circle with centre $c$. Then there are
a nonzero antisymmetric matrix $K$, whose kernel is orthogonal to the
plane of $\gamma$, and an open neighbourhood $\mathcal U$ of $\gamma$
such that $u(x)=K(x-c)=\xi_K(x)$ for $x\in\mathcal U$. This is
Theorem~\ref{thm:B}.
\end{theorem}

After a normalisation, $\gamma$ is the unit circle and $u$ agrees on
$\gamma$ with the rotation field $\xi_0$ about its symmetry axis, the
line through the centre of $\gamma$ orthogonal to its plane; we write
$W=u-\xi_0$. The proof has two parts. In
Section~\ref{sec:F1-flat} we show that $W$ vanishes to infinite order on
$\gamma$, that is, all derivatives of all orders of $W$ vanish on
$\gamma$; we then say that $W$ is \emph{flat} on $\gamma$. The mechanism
is a drift along the symmetry axis. If $W$ were not flat, the equations
for $W$ would force its nonzero Taylor terms of lowest order in the
directions transverse to $\gamma$ to be a component along the symmetry
axis whose coefficient has a fixed sign along $\gamma$; the orbits of $u$
starting near $\gamma$ would then move along the symmetry axis by a
nonzero amount in one period, whereas all of them are closed with a
common period. A flat $W$ is invisible to every expansion along
$\gamma$, and it is excluded by an argument of unique continuation type.
In Sections~\ref{sec:F1-variables}--\ref{sec:F1-closing} the equations
for $W$ are rewritten as an elliptic div--curl system coupled to two
transport equations for a scalar unknown $T$. The transport equations
are controlled by averaging over the closed orbits of $u$, and the
coupled system by weighted $L^2$ estimates whose weights grow like a
large negative power of the distance to $\gamma$; letting the power
tend to infinity shows that a flat solution vanishes near $\gamma$. The
two weighted inequalities that this requires are stated in
Proposition~\ref{prop:F2-weighted} and proved in Section~\ref{sec:F2}.
The proof of Theorem~\ref{thm:F1-local} is given at the end of
Section~\ref{sec:F1-closing}.

\subsection{Vanishing to infinite order along the axis}\label{sec:F1-flat}

\parhead{Normalisation} Let $r_\gamma$ be the radius of $\gamma$, and let
$\ell_0>0$ and $C_0\neq0$ be the constant values of $\ell$ and $C$ on
$\gamma$ (Proposition~\ref{prop:axis}(c)). Choose $Q\in SO(3)$ mapping
the plane of $\gamma$ to the plane $\{X_3=0\}$, put $X=Q(x-c)/r_\gamma$,
and define
\[
  \tilde B(X)=\frac{QB(x)}{\ell_0},\quad
  \tilde p(X)=\frac{p(x)}{\ell_0^2},\quad
  \tilde u(X)=\frac{\ell_0}{C_0}\,Qu(x),\quad
  \tilde\psi(X)=\frac{\psi(x)}{C_0r_\gamma},
\]
with the corresponding images $\tilde\Omega$ and $\tilde\gamma$. A
direct substitution shows that the new tuple is again a quasisymmetric
equilibrium: \hyp{Q1}, \hyp{Q3}, \hyp{N1}, \hyp{N2} and \hyp{E2},
\hyp{E3} are invariant under constant rescalings and rigid motions;
since $\nabla_X=r_\gamma Q\nabla_x$ and $Q$ preserves cross products,
$\divg_X\tilde B=r_\gamma\divg B/\ell_0=0$,
$\nabla_X\tilde\psi=Q\nabla\psi/C_0=\tilde B\times\tilde u$, and
$\curl_X\tilde B\times\tilde B=r_\gamma Q(J\times B)/\ell_0^2
=\nabla_X\tilde p$.
The axis $\tilde\gamma$ is the unit circle in $\{X_3=0\}$ centred at the
origin, and $|\tilde B|=1$, $\tilde u=\tilde B$ on $\tilde\gamma$ because
$u=(C_0/\ell_0^2)B$ on $\gamma$. Composing $Q$ with the rotation by $\pi$
about the $X_1$-axis if necessary, we may assume that
$\tilde B=\xi_0$ on $\tilde\gamma$, where
\[
  \xi_0(X)=(-X_2,X_1,0)=K_0X,\qquad
  K_0=\begin{pmatrix}0&-1&0\\1&0&0\\0&0&0\end{pmatrix}.
\]
If $\tilde u=\xi_0$ on a neighbourhood of $\tilde\gamma$, then
$u(x)=K(x-c)$ there with $K=C_0(\ell_0r_\gamma)^{-1}Q^{\T}K_0Q$, which is
antisymmetric, nonzero, and has kernel $Q^{\T}\R\mathbf e_3$, where
$\mathbf e_3=(0,0,1)$; this line is orthogonal to the plane of $\gamma$. Hence it suffices to prove
Theorem~\ref{thm:F1-local} for the new tuple. \emph{From now on we drop
the tildes}: $\gamma$ is the unit circle in $\{X_3=0\}$, and
\begin{equation}\label{eq:F1-axis-values}
  \ell=1,\qquad C=1,\qquad u=B=b=\xi_0\qquad\text{on }\gamma .
\end{equation}
In particular the normalisation~\eqref{eq:setting-normalisation} holds.
The orbit $\gamma$ of $u$ has minimal period $2\pi$, so by
Proposition~\ref{prop:axis}(d) there is an open tube around $\gamma$ on
which every orbit of $u$ is periodic with minimal period $2\pi$. All
statements below concern such a tube, which we shrink finitely many
times.

\parhead{Local notation for Sections~\ref{sec:F1-flat}--\ref{sec:F1-closing}}
We write
\[
  W=u-\xi_0 .
\]
The letters $A$, $P$, $G$, $E$, $h$, $T$, $g$, $w$, $\varpi$, $j$, $\tau$,
$d_1$, $d_2$, $v_0$, $w_0$, $v$, $c_1$, $n_3$, $\mathfrak J$, $\Pi$,
$\mathcal I$, $\mathcal X$ and $\mathcal D$, and the weights and
constants of Section~\ref{sec:F1-closing}, are introduced below and have
local meanings in Sections~\ref{sec:F1-flat}--\ref{sec:F1-closing} only;
the scalar $P$ of Section~\ref{sec:F1-variables} is unrelated to the
vector fields $P_x,P_y$ of Proposition~\ref{prop:coordinates}. As in
Proposition~\ref{prop:coordinates}, $\kappa$, $N$ and $Z$ denote the
curvature, principal normal and binormal of the field lines, that is,
of the unit field $b$.

\begin{lemma}\label{lem:F1-equations}
On the tube,
\begin{equation}\label{eq:F1-W}
  \divg W=0,\qquad (DW+DW^{\T})\,b=0 .
\end{equation}
\end{lemma}

\begin{proof}
By Lemma~\ref{lem:setting-identities}(iii), $\divg u=0$, and $\divg
\xi_0=\operatorname{tr}K_0=0$. Let $g_{\mathrm E}$ be the Euclidean
metric; then $(\Lie_ug_{\mathrm E})_{ij}=\partial_iu_j+\partial_ju_i$,
and by Lemma~\ref{lem:setting-identities}(ii),(iii)
\[
  0=\Lie_uB^\flat=(\Lie_u g_{\mathrm{E}})(B,\cdot)+([u,B])^\flat
  =(\Lie_ug_{\mathrm E})(B,\cdot).
\]
Hence $(Du+Du^{\T})B=0$. Since $\xi_0$ is a Killing field,
$D\xi_0+D\xi_0^{\T}=0$, and~\eqref{eq:F1-W} follows after division by
$\ell$.
\end{proof}

We use cylindrical coordinates $(\varrho,\varphi,z)$ about the
$X_3$-axis, so that $\gamma=\{\varrho=1,\ z=0\}$ and
$\xi_0=\varrho\,e_\varphi$. Put $\rho=\varrho-1$; then $(\rho,z)$ are
transverse coordinates near $\gamma$. We expand in the unit frame
$(e_\varrho,e_\varphi,e_z)$,
\[
  W=W^\varrho e_\varrho+W^\varphi e_\varphi+W^ze_z,\qquad
  \frac{B}{B\cdot e_\varphi}=a_\varrho\, e_\varrho+e_\varphi+a_z\,e_z ;
\]
here $B\cdot e_\varphi>0$ near $\gamma$, and $W^\varrho,W^\varphi,W^z$,
$a_\varrho,a_z$ vanish on $\gamma$ by~\eqref{eq:F1-axis-values}.

\begin{lemma}\label{lem:F1-cylindrical}
The system~\eqref{eq:F1-W} is equivalent to
\begin{equation}\label{eq:F1-cyl}
\begin{aligned}
  \partial_\rho W^\varphi&=\frac{W^\varphi-\partial_\varphi W^\varrho}{\varrho}
    -2a_\varrho\,\partial_\rho W^\varrho
    -a_z\bigl(\partial_zW^\varrho+\partial_\rho W^z\bigr),\\
  \partial_zW^\varphi&=-\frac{\partial_\varphi W^z}{\varrho}
    -a_\varrho\bigl(\partial_zW^\varrho+\partial_\rho W^z\bigr)
    -2a_z\,\partial_zW^z,\\
  \frac{W^\varrho+\partial_\varphi W^\varphi}{\varrho}
    &=a_\varrho^2\,\partial_\rho W^\varrho
    +a_\varrho a_z\bigl(\partial_zW^\varrho+\partial_\rho W^z\bigr)
    +a_z^2\,\partial_zW^z,\\
  \partial_\rho W^\varrho+\partial_zW^z
    &=-\frac{W^\varrho+\partial_\varphi W^\varphi}{\varrho} .
\end{aligned}
\end{equation}
\end{lemma}

\begin{proof}
In the unit cylindrical frame the covariant derivative of $W$ has the
matrix (rows: components; columns: directions
$e_\varrho,e_\varphi,e_z$)
\[
  \begin{pmatrix}
  \partial_\rho W^\varrho&(\partial_\varphi W^\varrho-W^\varphi)/\varrho&\partial_zW^\varrho\\
  \partial_\rho W^\varphi&(\partial_\varphi W^\varphi+W^\varrho)/\varrho&\partial_zW^\varphi\\
  \partial_\rho W^z&\partial_\varphi W^z/\varrho&\partial_zW^z
  \end{pmatrix}.
\]
Its trace is $\divg W$, which gives the last equation. The first and
third components of $(DW+DW^{\T})(a_\varrho,1,a_z)^{\T}=0$ are the first
two equations, and its second component minus $a_\varrho$ times the
first and $a_z$ times the third is twice the third equation.
Certificate~\cert{sec09_10_circular/sec09_local_rigidity} verifies that,
for the matrix above, the first and third components of
$(DW+DW^{\T})(a_\varrho,1,a_z)^{\T}$ and the trace are the differences of
the two sides of the first, second and fourth equations
of~\eqref{eq:F1-cyl}, and that the combination of components just
described is twice the difference of the two sides of the third
equation.
\end{proof}

Every smooth function $f$ near $\gamma$ has, for each $m\ge0$, a
transverse Taylor expansion $f=\sum_{q\le m}f_{[q]}+O(|(\rho,z)|^{m+1})$,
where $f_{[q]}$ is a homogeneous polynomial of degree $q$ in $(\rho,z)$
whose coefficients are smooth $2\pi$-periodic functions of $\varphi$.

\begin{lemma}\label{lem:F1-flat}
The field $W$ vanishes to infinite order on $\gamma$: all derivatives of
$W$ of all orders vanish on $\gamma$. That is, $W$ is flat on $\gamma$.
\end{lemma}

\begin{proof}
Suppose not, and let $n$ be the smallest degree such that one of
$W^\varrho_{[n]},W^\varphi_{[n]},W^z_{[n]}$ is not identically zero.
Then $n\ge1$, since $W=0$ on $\gamma$.

\emph{Step 1: the leading terms.} In the first two equations
of~\eqref{eq:F1-cyl}, the right-hand sides have no terms of degree
$n-1$, because $a_\varrho$ and $a_z$ vanish on $\gamma$. Hence
$\partial_\rho W^\varphi_{[n]}=\partial_zW^\varphi_{[n]}=0$, and
$W^\varphi_{[n]}=0$ by Euler's relation. The degree-$n$ part of the third
equation gives $W^\varrho_{[n]}+\partial_\varphi W^\varphi_{[n]}=0$,
because its right-hand side starts in degree $n+1$; so
$W^\varrho_{[n]}=0$. The degree-$(n-1)$ part of the last equation then
gives $\partial_zW^z_{[n]}=0$, that is,
\[
  W^z_{[n]}=f(\varphi)\,\rho^n
\]
for a smooth $2\pi$-periodic function $f\not\equiv0$.

\emph{Step 2: a compatibility condition.} Write
$a_{\varrho,[1]}=a_{\varrho1}\rho+a_{\varrho2}z$ and
$a_{z,[1]}=a_{z1}\rho+a_{z2}z$, with coefficients depending on
$\varphi$. The degree-$n$ parts of the first two equations
of~\eqref{eq:F1-cyl} are
\[
  \partial_\rho W^\varphi_{[n+1]}=-n\,a_{z,[1]}\,f\rho^{n-1},\qquad
  \partial_zW^\varphi_{[n+1]}=-f'\rho^n-n\,a_{\varrho,[1]}\,f\rho^{n-1}:
\]
in the first equation the only term of degree $n$ on the right is the
one coming from $-a_z\,\partial_\rho W^z$, in the second the only such
terms come from $-\partial_\varphi W^z/\varrho$ and
$-a_\varrho\,\partial_\rho W^z$, and all other terms start in degree
$n+1$ because $W^\varrho$, $W^\varphi$, $\partial_zW^z$, $a_\varrho$ and
$a_z$ have no terms of degree $\le n$, $\le n$, $\le n-1$, $0$ and $0$,
respectively. Differentiating,
\[
  \partial_z\partial_\rho W^\varphi_{[n+1]}=-n\,a_{z2}\,f\rho^{n-1},\qquad
  \partial_\rho\partial_zW^\varphi_{[n+1]}=-nf'\rho^{n-1}
  -n^2a_{\varrho1}\,f\rho^{n-1}-n(n-1)\,a_{\varrho2}\,fz\rho^{n-2}.
\]
Equating the mixed derivatives and comparing the coefficients of
$\rho^{n-1}$ gives, after division by $n$,
\[
  f'=(a_{z2}-n\,a_{\varrho1})\,f
     =\bigl(\partial_za_z-n\,\partial_\rho a_\varrho\bigr)\big|_\gamma\, f .
\]
Since $f\not\equiv0$ and $f$ solves this linear ordinary differential
equation, $f$ vanishes nowhere and has a strict sign; in particular
$\int_0^{2\pi}f(\varphi)\,\dd\varphi\neq0$.

\emph{Step 3: drift along the symmetry axis.} Let $\varepsilon>0$ be
small and follow the orbit of $u$ starting at
$(\rho,\varphi,z)=(\varepsilon,0,0)$ for the time $2\pi$. Since
$u=\xi_0+W$ and $\xi_0=\varrho e_\varphi$, along the orbit
\[
  \dot\rho=W^\varrho,\qquad \dot z=W^z,\qquad
  \dot\varphi=1+W^\varphi/\varrho .
\]
The transverse components of $u$ vanish on the invariant curve $\gamma$,
so $|(\dot\rho,\dot z)|\le M|(\rho,z)|$ for a constant $M$, and
Gronwall's inequality gives $|(\rho,z)|\le\varepsilon e^{2\pi M}$ for
$t\in[0,2\pi]$. As $W^\varrho$ and $W^\varphi$ have no terms of degree
$\le n$, we get $\rho(t)=\varepsilon+O(\varepsilon^{n+1})$ and
$\varphi(t)=t+O(\varepsilon^{n+1})$, hence
$\dot z=\varepsilon^nf(t)+O(\varepsilon^{n+1})$ and
\[
  z(2\pi)=\varepsilon^n\int_0^{2\pi}f(t)\,\dd t+O(\varepsilon^{n+1})\neq0
\]
for $\varepsilon$ small. But every orbit near $\gamma$ is periodic with
period $2\pi$, so $z(2\pi)=z(0)=0$. This contradiction shows that no
such $n$ exists.
\end{proof}

The argument uses only finite Taylor expansions; neither analyticity nor
any information on the second derivatives of $\psi$ enters.

\subsection{A change of variables for the first-order system}\label{sec:F1-variables}

In this subsection $b$ is an arbitrary smooth unit vector field on an
open set where $\nabla_bb\neq0$, and $W$ is any smooth solution
of~\eqref{eq:F1-W}. Write $\kappa=|\nabla_bb|$, $N=\nabla_bb/\kappa$
and $Z=b\times N$, so that $(b,N,Z)$ is a positive orthonormal frame,
and put
\begin{gather*}
  g=\divg b,\qquad w=b\cdot\curl b,\qquad \varpi=bw+gw,\\
  j=\ang{\nabla_Zb,Z},\qquad \tau=\ang{\nabla_bN,Z},\qquad
  d_1=\ang{\nabla_Zb,N},\qquad d_2=\ang{\nabla_Nb,Z}.
\end{gather*}
Then $\ang{\nabla_Nb,N}=g-j$ and $d_2-d_1=w$. We introduce the new
unknowns
\begin{gather*}
  A=b\cdot W,\qquad P=bA,\qquad h=Z\cdot W,\qquad T=h/\kappa,\\
  G=\nabla A-wh\,N,\qquad E=\nabla P-\varpi h\,N,\qquad
  \mathcal X=(A,G,E).
\end{gather*}
Here and below $\mathcal O(q_1,\dots,q_k)$ denotes a linear combination
of the scalar quantities $q_i$, or of the Euclidean components of the
vector quantities among them, with coefficients that are fixed smooth
functions (built from $b$ and its derivatives). In the application
$b=B/|B|$ and $\kappa=1$ on $\gamma$, so after shrinking the tube all
coefficients that occur, together with their derivatives up to any
fixed order, are bounded.

\begin{lemma}\label{lem:F1-frame}
The following identities hold:
\begin{gather}
  \nabla_bW=-\nabla A+(Db)^{\T}W,\qquad P=\kappa\,N\cdot W=b\cdot G,\qquad
  W=Ab+\frac P\kappa N+hZ,\label{eq:F1-frame-W}\\[2pt]
\begin{aligned}
  bh&=-ZA+jh+(d_1-\tau)\frac P\kappa,\\
  b\Bigl(\frac P\kappa\Bigr)&=-NA+(g-j)\frac P\kappa+(d_2+\tau)h-\kappa A,\\
  Zh&=-P-gA-N\Bigl(\frac P\kappa\Bigr)-\frac P\kappa\divg N-h\divg Z,
\end{aligned}\label{eq:F1-frame-derivs}\\[2pt]
  ZT=\mathcal O(\mathcal X),\qquad
  bT=(j-b\log\kappa)\,T+\mathcal O(\mathcal X).\label{eq:F1-T}
\end{gather}
\end{lemma}

\begin{proof}
The second equation of~\eqref{eq:F1-W} says $\nabla_bW=-(DW)^{\T}b$,
and $(DW)^{\T}b=\nabla(b\cdot W)-(Db)^{\T}W$; this is the first identity
in~\eqref{eq:F1-frame-W}. Taking its inner product with $b$ and using
$b\cdot\nabla_bW=b(b\cdot W)-\kappa N\cdot W$ and $b\cdot(Db)^{\T}W=
\kappa N\cdot W$ gives $P=\kappa N\cdot W$; also $b\cdot G=bA=P$. The
expansion of $W$ in the frame follows. Since $(b,N,Z)$ is orthonormal
and $\nabla_bb=\kappa N$, the definitions of $\tau$, $j$, $d_1$, $d_2$
and $g$ give
\[
  \nabla_bN=-\kappa b+\tau Z,\qquad \nabla_bZ=-\tau N,\qquad
  \nabla_Zb=d_1N+jZ,\qquad \nabla_Nb=(g-j)N+d_2Z .
\]
Differentiating $W=Ab+(P/\kappa)N+hZ$ along $b$ with the first two of
these formulas, and using $Z\cdot(Db)^{\T}W=W\cdot\nabla_Zb$ and
$N\cdot(Db)^{\T}W=W\cdot\nabla_Nb$ with the last two, we find that the
$Z$-components of the two sides of the first identity
of~\eqref{eq:F1-frame-W} are
\[
  bh+\tau\frac P\kappa\qquad\text{and}\qquad
  -ZA+d_1\frac P\kappa+jh,
\]
and that the $N$-components are
\[
  \kappa A+b\Bigl(\frac P\kappa\Bigr)-\tau h\qquad\text{and}\qquad
  -NA+(g-j)\frac P\kappa+d_2h .
\]
Equating them gives the first two identities
of~\eqref{eq:F1-frame-derivs}. The third is $\divg W=0$ written in the
frame: $\divg W=bA+gA+N(P/\kappa)+(P/\kappa)\divg N+Zh+h\divg Z$, and
$bA=P$. Both~\eqref{eq:F1-W} and the system formed by $bA=\kappa N\cdot
W$ and~\eqref{eq:F1-frame-derivs}, in which $P/\kappa$ stands for $N\cdot
W$, are four independent affine conditions on the nine first derivatives
of $W$. Certificate~\cert{sec09_10_circular/sec09_local_rigidity}
verifies, in an orthonormal frame at a point, that the general solution
of the latter system satisfies~\eqref{eq:F1-W} and the first identity
of~\eqref{eq:F1-frame-W}; hence the two systems are equivalent.

For~\eqref{eq:F1-T}: since $\curl b=wb+\kappa Z$ (the component of
$\curl b$ orthogonal to $b$ is determined by $b\times\curl b=
-\nabla_bb$), taking the divergence gives
\begin{equation}\label{eq:F1-divcurl-b}
  \varpi+Z\kappa+\kappa\divg Z=0 .
\end{equation}
In the third identity of~\eqref{eq:F1-frame-derivs} we write
$N(P/\kappa)=(NP)/\kappa-P\,(N\kappa)/\kappa^2$ and $NP=E\cdot N+\varpi
h$. Hence $Zh=-(\varpi/\kappa+\divg Z)h+\mathcal O(\mathcal X)$, and
by~\eqref{eq:F1-divcurl-b},
$Z(h/\kappa)=-(h/\kappa^2)(\varpi+\kappa\divg Z+Z\kappa)+\mathcal O(\mathcal X)
=\mathcal O(\mathcal X)$. Since $ZA=Z\cdot G$, the first identity
of~\eqref{eq:F1-frame-derivs} gives $bh=jh+\mathcal O(\mathcal X)$, and
hence $b(h/\kappa)=bh/\kappa-h\,(b\kappa)/\kappa^2=(j-b\log\kappa)\,h/\kappa
+\mathcal O(\mathcal X)$, which is the second identity of~\eqref{eq:F1-T}.
The two coefficient computations of this paragraph, namely that the
coefficient of $h$ in $Z(h/\kappa)$ is $0$ and that the coefficient of
$h$ in $b(h/\kappa)$ is $(j-b\log\kappa)/\kappa$, are verified by
certificate~\cert{sec09_10_circular/sec09_local_rigidity}.
\end{proof}

\begin{lemma}\label{lem:F1-system}
The unknowns satisfy the triangular first-order system
\begin{equation}\label{eq:F1-system}
\begin{aligned}
  \nabla A,\ \ \divg G,\ \ \curl G,\ \ \curl E&=\mathcal O(\mathcal X,T),\\
  \divg E&=\mathcal O(\nabla G,\mathcal X,T).
\end{aligned}
\end{equation}
\end{lemma}

The point is that the normal derivative $Nh$, which is not controlled
by~\eqref{eq:F1-T}, does not occur on the right-hand sides.

\begin{proof}
First, $\nabla A=G+w\kappa T N$. Next, $\curl G=-\curl(whN)=
-h\nabla w\times N-w\,\nabla h\times N-wh\curl N$, and
$\nabla h\times N=(bh)Z-(Zh)b$ involves only $bh$ and $Zh$, which are
$\mathcal O(\mathcal X,h)$ by~\eqref{eq:F1-frame-derivs} and the proof
of~\eqref{eq:F1-T}. The same argument applies to $\curl E=
-\curl(\varpi hN)$.

For $\divg G$ we take the divergence of the first identity
of~\eqref{eq:F1-frame-W}. Since $\divg W=0$,
\begin{gather*}
  \divg(\nabla_bW)=(\partial_ib_j)(\partial_jW_i)+b(\divg W)
  =(\partial_ib_j)(\partial_jW_i),\\
  \divg\bigl((Db)^{\T}W\bigr)=(\Delta b)\cdot W+(\partial_ib_j)(\partial_iW_j),
\end{gather*}
and we find
\begin{equation}\label{eq:F1-DeltaA}
  \Delta A=(\Delta b)\cdot W+(\partial_ib_j)(\partial_iW_j-\partial_jW_i)
  =(\Delta b)\cdot W+(\curl b)\cdot(\curl W).
\end{equation}
From $W=Ab+(P/\kappa)N+hZ$ and $\curl(fV)=\nabla f\times V+f\curl V$,
the $b$- and $Z$-components of $\curl W$ are $Nh-Z(P/\kappa)$ and
$b(P/\kappa)-NA$, up to $\mathcal O(W)=\mathcal O(A,P,h)$. Since $\curl
b=wb+\kappa Z$, it follows that
\[
  (\curl b)\cdot(\curl W)=w\,Nh-w\,Z\Bigl(\frac P\kappa\Bigr)
  +\kappa\Bigl(b\Bigl(\frac P\kappa\Bigr)-NA\Bigr)+\mathcal O(A,P,h).
\]
Here $Z(P/\kappa)=ZP/\kappa+\mathcal O(P)$; by the second identity
of~\eqref{eq:F1-frame-derivs}, $b(P/\kappa)=-NA+\mathcal O(A,P,h)$; and
$NA=N\cdot G+wh$. As $P=b\cdot G$ and $(\Delta b)\cdot W=\mathcal
O(A,P,h)$, we obtain
\begin{equation}\label{eq:F1-DeltaA-coeff}
  \Delta A=w\,Nh-\frac w\kappa\,ZP+\mathcal O(A,G,h).
\end{equation}
Since $\divg(whN)=w\,Nh+\mathcal O(h)$ and $ZP=Z\cdot E$, the terms
$w\,Nh$ cancel in $\divg G=\Delta A-\divg(whN)$, and $\divg G=
\mathcal O(\mathcal X,T)$.

For $\divg E=\Delta P-\varpi\,Nh+\mathcal O(h)$ we compute the
coefficient of $Nh$ in
\[
  \Delta P=b(\Delta A)+(\Delta b)\cdot\nabla A
  +2\sum_{m,n}(\partial_mb_n)\,\partial_m\partial_nA .
\]
We use three facts. (a) $\nabla_bG=\mathcal O(\mathcal X,h)$, because
$\nabla_b\nabla A=\nabla P-(Db)^{\T}\nabla A$ and $b(wh)=\mathcal
O(\mathcal X,h)$. (b) $bP=\kappa\,b(P/\kappa)+(b\kappa)P/\kappa=
\mathcal O(A,G,h)$, so $b(ZP)=Z(bP)+[b,Z]P=\mathcal O(\nabla G,\mathcal
X,h)$. (c) $b(Nh)=N(bh)+[b,N]h$; here $N(bh)=j\,Nh+\mathcal O(\nabla
G,\mathcal X,h)$ by the first identity of~\eqref{eq:F1-frame-derivs}
(as $ZA=Z\cdot G$), and $[b,N]\cdot N=j-g$ contributes $(j-g)Nh$; so
$b(Nh)=(2j-g)\,Nh+\mathcal O(\nabla G,\mathcal X,h)$. Finally
$\nabla^2A=\nabla(G+whN)=w\,(Nh)\,N\otimes N+\mathcal O(\nabla G,\mathcal
X,h)$. Collecting terms, the coefficient of $Nh$ in $\Delta P$ is
\[
  bw+(2j-g)\,w+2\ang{\nabla_Nb,N}\,w=bw+(2j-g)w+2(g-j)w=\varpi ,
\]
so the terms $\varpi\,Nh$ cancel and $\divg E=\mathcal O(\nabla
G,\mathcal X,T)$. The second equality in~\eqref{eq:F1-DeltaA}, the
coefficients $w$ and $-w/\kappa$ of $Nh$ and $ZP$
in~\eqref{eq:F1-DeltaA-coeff}, the absence of $NP$ there, the
coefficient $2j-g$ in $b(Nh)$ and the identity
$bw+(2j-g)w+2(g-j)w=\varpi$ are verified by
certificate~\cert{sec09_10_circular/sec09_local_rigidity}.
\end{proof}

\subsection{Periodic angle and transverse coordinates}\label{sec:F1-coordinates}

We return to $b=B/\ell$ and use the coordinates $(s,x,y)$ of
Proposition~\ref{prop:coordinates} on a tube around $\gamma$, with
$u=\partial_s$, $s\in\R/2\pi\Z$, $x=H-H|_\gamma$, $\dd x\wedge\dd y=
(\ell^2/C)\ip_u\vol$, and the normalisation $\alpha_y\equiv0$,
$\alpha_x(0,0)=0$ of Proposition~\ref{prop:coordinates}(ii). Thus
\[
  \theta=\frac{B^\flat}{C}=\dd s+\alpha_x\,\dd x,\qquad
  P_x=\partial_x-\alpha_x\partial_s,\qquad P_y=\partial_y,\qquad
  \Theta=-\partial_y\alpha_x ,
\]
and, writing $v_0=-\psi_y$ and $w_0=\psi_x$,
Proposition~\ref{prop:coordinates} gives
\begin{equation}\label{eq:F1-coords}
  \mu b=\partial_s+v_0P_x+w_0P_y,\qquad P_y=\ell\kappa Z,\qquad
  P_x=\frac{N}{\ell^2\kappa}+\sigma P_y ,
\end{equation}
where $\mu=C/\ell$ and $\sigma$ is smooth and $2\pi$-periodic in $s$.
The functions $\ell,C,\mu,\psi,v_0,w_0,\alpha_x,\Theta$ are basic, hence
independent of $s$. By~\eqref{eq:setting-xy} and $u=\partial_s$, the
Euclidean volume is $\mathfrak J\,\dd x\,\dd y\,\dd s$ with
$\mathfrak J=C/\ell^2$, which is also independent of $s$, and
$\mathfrak J=1$ on $\gamma$.

\parhead{An additional normalisation} By Lemma~\ref{lem:F1-flat},
$\Lie_ug_{\mathrm E}=\Lie_Wg_{\mathrm E}$ vanishes on $\gamma$. For
$u$-invariant vector fields $X,Y$ (such as $\partial_s,P_x,P_y$) we have
$\partial_s\,g_{\mathrm E}(X,Y)=(\Lie_ug_{\mathrm E})(X,Y)$, so the Gram
matrix of $(\partial_s,P_x,P_y)$ is constant along $\gamma$. In
particular $\sigma=g_{\mathrm E}(P_x,P_y)/|P_y|^2$ is constant on
$\gamma$. The linear change $y\mapsto y+\sigma|_\gamma\,x$ preserves
$x$, $\dd x\wedge\dd y$, $\alpha_x$, $\alpha_y\equiv0$ and $v_0$, and
replaces $P_x$ by $P_x-\sigma|_\gamma P_y$; after it, $\sigma=0$ on
$\gamma$. The normalisation $\psi_{xy}(0,0)=0$ of
Proposition~\ref{prop:coordinates}(i) may be lost, but it is not used in
this section. Since $\gamma$ is the unit circle and a field line,
$\kappa=1$ on $\gamma$; together with~\eqref{eq:F1-axis-values} and
$\alpha_x(0,0)=0$ this gives
\[
  (\partial_x,\partial_y,\partial_s)=(N,Z,b)\qquad\text{on }\gamma .
\]
Thus $(x,y,s)$ are smooth periodic tube coordinates around the unit
circle whose coordinate vectors are orthonormal on $\gamma$; this is all
that Section~\ref{sec:F2} uses about them.

\begin{lemma}\label{lem:F1-transport}
Let $v=v_0/(1-v_0\alpha_x)$, which is defined on a thin tube, smooth
and independent of $s$, and vanishes on $\gamma$. There is a smooth
function $c_1$ on the tube such that
\begin{equation}\label{eq:F1-transport}
  \partial_yT=\mathcal O(\mathcal X),\qquad
  \partial_sT+\partial_x(vT)=(c_1v+\sigma\,\partial_yv)\,T+\mathcal O(\mathcal X).
\end{equation}
\end{lemma}

No division by $v$ or by its derivatives occurs; the zero set of $v$
may be arbitrary.

\begin{proof}
Since $Bp=0$ and $Bx=BH$, the first identity of~\eqref{eq:F1-coords}
gives $\mu\ell\,b\ell=(\mu b)x=v_0$, that is, $(\mu b)\log\ell=v_0/\ell^2$.
Using $[P_x,P_y]=-\Theta\,\partial_s$ and $\partial_yw_0=-\partial_xv_0$,
\[
  [\mu b,P_y]=(-\partial_yv_0+v_0^2\Theta)P_x
  +(\partial_xv_0+v_0w_0\Theta)P_y-v_0\Theta\,\mu b .
\]
We pair this with $Z$ and divide by $\ell\kappa$. On the left, since
$P_y=\ell\kappa Z$ and $\ang{[b,Z],Z}=-j$, we obtain
$\mu\bigl(b\log(\ell\kappa)-j\bigr)$; on the right the $Z$-components of
$P_x,P_y,\mu b$ divided by $\ell\kappa$ are $\sigma,1,0$. Hence
\[
  \mu\,(j-b\log\kappa)=\frac{v_0}{\ell^2}-\partial_xv_0-v_0w_0\Theta
  +\sigma\bigl(\partial_yv_0-v_0^2\Theta\bigr).
\]
By~\eqref{eq:F1-T}, $P_yT=\ell\kappa\,ZT=\mathcal O(\mathcal X)$, which is
the first equation of~\eqref{eq:F1-transport}, and
$(\mu b)T=\mu(j-b\log\kappa)T+\mathcal O(\mathcal X)$. Since
$(\mu b)T=(1-v_0\alpha_x)\partial_sT+v_0\partial_xT+w_0\partial_yT$,
dividing by $1-v_0\alpha_x$ gives
\[
  \partial_sT+\partial_x(vT)
  =\Bigl(\frac{\mu(j-b\log\kappa)}{1-v_0\alpha_x}+\partial_xv\Bigr)T
   +\mathcal O(\mathcal X).
\]
The coefficient of $T$ equals $c_1v+\sigma\partial_yv$ with
\[
  c_1=\frac1{\ell^2}-w_0\Theta-\sigma v_0\Theta
  +\frac{\alpha_x\partial_xv_0+v_0\partial_x\alpha_x
  -\sigma(\alpha_x\partial_yv_0-v_0\Theta)}{1-v_0\alpha_x},
\]
because $\partial_i v-\partial_iv_0/(1-v_0\alpha_x)$ is a smooth multiple
of $v$ for $i=x,y$. The formula for $[\mu b,P_y]$, the values
$\sigma,1,0$ of the pairings, and the identity expressing the
coefficient of $T$ as $c_1v+\sigma\partial_yv$ are verified by
certificate~\cert{sec09_10_circular/sec09_local_rigidity}.
\end{proof}

Let $\Pi$ denote the average over $s\in\R/2\pi\Z$ at fixed $(x,y)$; as
in Section~\ref{sec:F1-flat}, $\mathbf e_3=(0,0,1)$ is the unit vector
along the $X_3$-axis. Put $n_3=\kappa\,Z\cdot\mathbf e_3$. On $\gamma$ we have $N=-e_\varrho$,
$Z=b\times N=\mathbf e_3$ and $\kappa=1$, so $n_3=1$ there and, after
shrinking the tube, $\Pi n_3\neq0$ everywhere.

\begin{lemma}\label{lem:F1-average}
On the tube,
\begin{equation}\label{eq:F1-average}
  0=\Pi(W\cdot\mathbf e_3)=\Pi\bigl(n_3T+\mathcal O(\mathcal X)\bigr).
\end{equation}
\end{lemma}

\begin{proof}
Along each orbit of $u$, $u\cdot\mathbf e_3=\partial_sX_3$, and the
orbit is closed with period $2\pi$; hence $\Pi(u\cdot\mathbf e_3)=0$.
Since $\xi_0\cdot\mathbf e_3=0$, we get $\Pi(W\cdot\mathbf e_3)=0$. By
the expansion of $W$ in~\eqref{eq:F1-frame-W}, $W\cdot\mathbf
e_3=n_3T+\mathcal O(A,P)$, and $P=b\cdot G$.
\end{proof}

\subsection{Closing the weighted estimates}\label{sec:F1-closing}

\parhead{Weights and norms} On the tube we use
\[
  r=\sqrt{x^2+y^2},\qquad t=-\log r,\qquad \vartheta=\arg(x+\iu y),
\]
so that $(t,\vartheta,s)$ are coordinates on the punctured tube and
$\dd x\,\dd y=r^2\,\dd t\,\dd\vartheta$. Fix an exponent
$\alpha\in(0,1)$, not to be confused with the coefficient $\alpha_x$ of
$\theta$, and put $\epsilon=\alpha/2$. For $\lambda\ge1$ and $\beta\in[0,1]$ let
\[
  \Phi(t)=\lambda\,(t+r^\alpha)-\beta t,\qquad
  \|q\|_\beta=\bigl\|e^{\Phi}q\bigr\|_{L^2(\mathfrak J\,\dd t\,\dd\vartheta\,\dd s)} ,
\]
for scalar or vector-valued $q$; thus $\|q\|_\beta=\|r^\beta q\|_0$.
Since $e^\Phi=r^{\beta-\lambda}e^{\lambda r^\alpha}$ and $1\le
e^{\lambda r^\alpha}\le e^\lambda$ for $r\le1$, the weight is comparable
to $r^{\beta-\lambda}$, a large negative power of the distance to
$\gamma$; the term $r^\alpha$ makes $\Phi$ strictly convex in $t$. For a
scalar function $q$ let $\mathcal Dq=\nabla q$, and for a vector field
$q$ let $\mathcal Dq=(\divg q,\curl q)$; derivatives are Euclidean, and
$\partial_{X_m}$ ($m=1,2,3$) are the Euclidean coordinate derivatives.

\begin{proposition}[Two weighted inequalities]\label{prop:F2-weighted}
There are $T_*\ge1$, $\lambda_0\ge1$ and $M_*$, depending only on the
tube coordinates and on $\alpha$, with the following property. Let
$\lambda\ge\lambda_0$ and $\beta\in[0,1]$, and let $q$ and $F_0,\dots,F_3$
be smooth on the tube, supported in $\{r<e^{-T_*-4}\}$ and vanishing to
infinite order on $\gamma$, with
\[
  \mathcal Dq=F_0+\sum_{m=1}^3\partial_{X_m}F_m .
\]
Then
\begin{equation}\label{eq:F2-loss}
  \lambda^{-1/2}\,\|r^\epsilon q\|_\beta\le M_*\Bigl(\lambda^{-1}\|rF_0\|_\beta
  +\sum_{m=1}^3\|F_m\|_\beta\Bigr).
\end{equation}
If $q$ is scalar, then moreover
\begin{equation}\label{eq:F2-noloss}
  \|q\|_\beta\le M_*\Bigl(\lambda^{-1}\|rF_0\|_\beta+\sum_{m=1}^3\|F_m\|_\beta\Bigr).
\end{equation}
\end{proposition}

The proof is given in Section~\ref{sec:F2}.

\parhead{Order of the constants} The constants are fixed in the
following order. (1) The tube is fixed so that the coordinates of
Section~\ref{sec:F1-coordinates} exist, $\kappa>0$, $1-v_0\alpha_x\neq0$,
$\Pi n_3$ is bounded away from $0$, and all coefficients in
\eqref{eq:F1-T}, \eqref{eq:F1-system}, \eqref{eq:F1-transport},
\eqref{eq:F1-average} are bounded with their derivatives. (2) $T_*$,
$\lambda_0$ and $M_*$ are taken from Proposition~\ref{prop:F2-weighted}.
(3) A radius $r_1$ with $2r_1<e^{-T_*-4}$ is chosen; it is made smaller
once, in~\eqref{eq:F1-absorb}. (4) Finally $\lambda\to\infty$ with $r_1$
fixed. In this subsection $a\lesssim b$ means $a\le Mb$ with a constant
$M$ that depends only on the data fixed in (1) and (2) and on $\alpha$;
it does not depend on $\lambda\ge\lambda_0$, on $\beta\in[0,1]$, or on
$r_1$. Every quantity that depends on $r_1$ is collected in the single
term $D_\lambda$ below.

\parhead{Cut-off} Let $\chi(r)$ be smooth, $\chi=1$ for $r\le r_1$ and
$\chi=0$ for $r\ge2r_1$. We multiply $A,G,E,T$ by $\chi$ and keep the
same letters. All unknowns are flat on $\gamma$ by
Lemma~\ref{lem:F1-flat}, since they are built from $W$ and its
derivatives of order at most two with smooth coefficients. The cut-off
unknowns
satisfy~\eqref{eq:F1-T}, \eqref{eq:F1-system} and~\eqref{eq:F1-transport}
up to error terms that are supported in $\{r_1\le r\le2r_1\}$ and are
fixed smooth functions there; \eqref{eq:F1-average} holds exactly,
because $\chi$ does not depend on $s$. Since $t+r^\alpha$ is decreasing
in $r$ for $r<1$ and $e^{-\beta t}=r^\beta\le1$, the norm
$\|\cdot\|_\beta$ of each such error term, and of each fixed
finite-order derivative of it, is at most
\[
  D_\lambda:=M_\chi\exp\bigl\{\lambda\,(-\log r_1+r_1^\alpha)\bigr\}
  \qquad(\beta\in[0,1]),
\]
where $M_\chi$ depends on $r_1$, $\chi$ and the unknowns but not on
$\lambda$. In the estimates below these error terms are always bounded
by $D_\lambda$ and not written in the equations.

\parhead{Step 1: $T$ as a zero-order term plus a divergence} Let
$\mathcal I$ be the zero-mean primitive in $s$: $\partial_s\mathcal
If=f-\Pi f$ and $\Pi\mathcal If=0$. Both $\Pi$ and $\mathcal I$ act only
in $s$, commute with $\partial_x,\partial_y$ and with multiplication by
functions of $(x,y)$, and are bounded on $L^2(\dd s)$; since $\mathfrak
J$ and the weight do not depend on $s$, they are bounded in every norm
$\|\cdot\|_\beta$. Write $\sigma\,\partial_yv\,T=\partial_y(\sigma vT)
-(\partial_y\sigma)vT-\sigma v\,\partial_yT$ and use the first equation
of~\eqref{eq:F1-transport}; applying $\mathcal I$ to the second equation
gives
\[
  T-\Pi T=\mathcal I\bigl\{\mathcal O(\mathcal X,vT)\bigr\}
  -\partial_x\mathcal I(vT)+\partial_y\mathcal I(\sigma vT).
\]
By~\eqref{eq:F1-average}, $(\Pi n_3)\,\Pi T=-\Pi\bigl(\mathcal O(\mathcal X)
+n_3(T-\Pi T)\bigr)$. We insert the previous identity, divide by $\Pi
n_3$, and move the smooth coefficients inside the derivatives
$\partial_x,\partial_y$; this gives a decomposition of $\Pi T$ of the
same form. Writing $\partial_x,\partial_y$ as smooth combinations of the
$\partial_{X_m}$ and moving the coefficients inside once more, we obtain
\begin{equation}\label{eq:F1-T-decomp}
  T=F_0^T+\sum_{m=1}^3\partial_{X_m}F_m^T,\qquad
  \|F_0^T\|_\beta\lesssim\|\mathcal X\|_\beta+\|vT\|_\beta+D_\lambda,\qquad
  \sum_m\|F_m^T\|_\beta\lesssim\|vT\|_\beta ,
\end{equation}
for every $\beta\in[0,1]$, with $F_m^T$ smooth, supported in
$\{r\le2r_1\}$ and flat on $\gamma$. The same holds for $aT$ for any
fixed smooth function $a$, since $a\,\partial_{X_m}F=\partial_{X_m}(aF)
-(\partial_{X_m}a)F$.

\parhead{Step 2: the term $\partial_yv\,T$}
Differentiate the second equation of~\eqref{eq:F1-transport} in $y$ and
replace every $\partial_yT$ by the first equation (also inside
$\partial_s\partial_yT$ and $\partial_x\partial_yT$). This gives
\[
  \partial_yv\;\partial_xT=\mathcal O(\nabla\mathcal X,\mathcal X,T).
\]
Hence all three partial derivatives of $\partial_yv\,T$ are
$\mathcal O(\nabla\mathcal X,\mathcal X,T)$: in $x$ this is the identity
just obtained; in $y$ it follows from the first equation
of~\eqref{eq:F1-transport}; in $s$ we have $\partial_s(\partial_yv\,T)=
\partial_yv\,\partial_sT$, and by~\eqref{eq:F1-transport} the only term
of $\partial_yv\,\partial_sT$ containing a derivative of $T$ is
$-v\,(\partial_yv\,\partial_xT)$. Moving the coefficients of
$\nabla\mathcal X$ inside the derivatives and
using~\eqref{eq:F1-T-decomp} for the terms in $T$, we write
$\nabla(\partial_yv\,T)$ in the form required by
Proposition~\ref{prop:F2-weighted}, and~\eqref{eq:F2-noloss} gives
\begin{equation}\label{eq:F1-vyT}
  \|\partial_yv\,T\|_\beta\lesssim\|\mathcal X\|_\beta+\|vT\|_\beta+D_\lambda .
\end{equation}

\parhead{Step 3: control of $vT$} We multiply the second equation
of~\eqref{eq:F1-transport} by $(x/r^2)\,vT$ and the identity
$\partial_y(vT)=\partial_yv\,T+v\,\partial_yT$ by $(y/r^2)\,vT$, add, and
integrate against $e^{2\Phi}\,\dd t\,\dd\vartheta\,\dd s=
e^{2(\Phi+t)}\,\dd x\,\dd y\,\dd s$. Since $v$, $x/r^2$ and the weight do
not depend on $s$, the term containing $\partial_sT$ integrates to zero
over the closed orbits. Since $\partial_x(x/r^2)+\partial_y(y/r^2)=0$
and $(x\partial_x+y\partial_y)t=-1$, integration by parts turns the two
remaining derivative terms into
\[
  \int\frac{\Phi'(t)+1}{r^2}\,|vT|^2\,e^{2\Phi}\,\dd t\,\dd\vartheta\,\dd s ;
\]
there is no boundary term at $r=0$ because $vT$ vanishes to infinite
order there. The other terms are bounded by
$\lesssim\|vT/r\|_\beta\bigl(\|vT\|_\beta+\|\partial_yv\,T\|_\beta+
\|\mathcal X\|_\beta+D_\lambda\bigr)$, since $|x|,|y|\le r$ and
$\mathfrak J$ is bounded above and below. As $\Phi'+1=\lambda(1-\alpha
r^\alpha)-\beta+1\ge\lambda/2$ on the tube, \eqref{eq:F1-vyT} gives
$\lambda\|vT/r\|_\beta\lesssim\|\mathcal X\|_\beta+\|vT\|_\beta+D_\lambda$.
Since $\|vT\|_\beta\le\|vT/r\|_\beta$, the term $\|vT\|_\beta$ is
absorbed for large $\lambda$. Taking $\beta=1$ we obtain
\begin{equation}\label{eq:F1-vT}
  \lambda\,\|vT\|_0\lesssim\|r\mathcal X\|_0+D_\lambda .
\end{equation}
This step uses no regularity of the set where $v$ or $\partial_yv$
vanishes.

\parhead{Step 4: the elliptic estimates} By~\eqref{eq:F1-system} and
\eqref{eq:F1-T-decomp}, $\mathcal D(A,G)=F_0+\sum_m\partial_{X_m}F_m$ with
$\|rF_0\|_0\lesssim\|r\mathcal X\|_0+\|vT\|_0+D_\lambda$ and
$\sum_m\|F_m\|_0\lesssim\|vT\|_0$; here we use~\eqref{eq:F1-T-decomp}
with $\beta=1$ for $F_0^T$, since $\|rF_0^T\|_0=\|F_0^T\|_1$ and
$\|vT\|_1\le\|vT\|_0$, and with $\beta=0$ for the $F_m^T$.
Applying~\eqref{eq:F2-loss} with $\beta=0$ and using~\eqref{eq:F1-vT},
\[
  \lambda^{-1/2}\|r^\epsilon(A,G)\|_0\lesssim\lambda^{-1}\bigl(\|r\mathcal X\|_0+D_\lambda\bigr).
\]
For $E$ the right-hand side of~\eqref{eq:F1-system} also contains
$\nabla G$; we write $a\,\partial_{X_m}G=\partial_{X_m}(aG)-(\partial_{X_m}a)G$
and apply~\eqref{eq:F2-loss} with $\beta=\epsilon$,
using~\eqref{eq:F1-T-decomp} with $\beta=1$ for $F_0^T$ (and
$r^{1+\epsilon}\le r$) and with $\beta=\epsilon$ for the $F_m^T$ (and
$\|vT\|_\epsilon\le\|vT\|_0$ together with~\eqref{eq:F1-vT}). This gives
\[
  \lambda^{-1/2}\|r^{2\epsilon}E\|_0\lesssim\lambda^{-1}\bigl(\|r\mathcal X\|_0
  +D_\lambda\bigr)+\|r^\epsilon G\|_0 .
\]
The first estimate bounds $\|r^\epsilon G\|_0$ by
$\lambda^{-1/2}(\|r\mathcal X\|_0+D_\lambda)$. Since $2\epsilon=\alpha$ and
$r^\alpha\le r^\epsilon$, the two estimates together give
$\|r^\alpha\mathcal X\|_0\lesssim\|r\mathcal X\|_0+D_\lambda$, that is,
$\|r^\alpha\mathcal X\|_0\le M_1(\|r\mathcal X\|_0+D_\lambda)$ with $M_1$
independent of $\lambda$ and $r_1$. As $\mathcal X$ is supported in
$\{r\le2r_1\}$, $\|r\mathcal X\|_0\le(2r_1)^{1-\alpha}\|r^\alpha\mathcal X\|_0$.
We now fix $r_1$ so small that $M_1(2r_1)^{1-\alpha}\le\frac12$; since
$\|r^\alpha\mathcal X\|_0$ is finite ($\mathcal X$ is flat on $\gamma$),
we obtain
\begin{equation}\label{eq:F1-absorb}
  \|r^\alpha\mathcal X\|_0\le2M_1D_\lambda .
\end{equation}

\begin{proof}[Proof of Theorem~\ref{thm:F1-local}]
Let $0<r_0<r_2<r_1$. On the annulus $\{r_0\le r\le r_2\}$ the weight
with $\beta=0$ satisfies $e^{\Phi}\ge\exp\{\lambda(-\log
r_2+r_2^\alpha)\}$, and $-\log r_2+r_2^\alpha>-\log r_1+r_1^\alpha$.
Hence by~\eqref{eq:F1-absorb}
\[
  \|\mathcal X\|_{L^2(\{r_0\le r\le r_2\})}\lesssim r_0^{-\alpha}M_\chi
  \exp\bigl\{\lambda\bigl[(-\log r_1+r_1^\alpha)-(-\log r_2+r_2^\alpha)\bigr]\bigr\}
  \longrightarrow0\qquad(\lambda\to\infty).
\]
Thus $\mathcal X=0$ on $\{0<r<r_1\}$, and in the same way
\eqref{eq:F1-vT} gives $vT=0$ there. In $\{r<r_1\}$ the cut-off equals
$1$, and the representation of $T-\Pi T$ and of $\Pi T$ in Step~1 holds
for the original unknowns; it is local in $(x,y)$ and involves only the
values on the same closed orbit. With $\mathcal X=0$ and $vT=0$ it gives
$T-\Pi T=0$ and then $\Pi T=0$, so $T=0$. By~\eqref{eq:F1-frame-W},
$W=Ab+(P/\kappa)N+\kappa TZ=0$ on $\{0<r<r_1\}$, since $P=b\cdot G$;
by continuity $W=0$ on $\{r<r_1\}$. Hence $u=\xi_0$ on a neighbourhood
of $\gamma$, and Theorem~\ref{thm:F1-local} follows from the
normalisation in Section~\ref{sec:F1-flat}.
\end{proof}

\begin{remark}\label{rem:F1-local-symmetry}
Let $\mathcal U'$ be the set of points whose distance from $\gamma$ is
less than a constant chosen so small that $\mathcal U'$ is contained in
the neighbourhood $\mathcal U$ of Theorem~\ref{thm:F1-local}. The
rotations $R_t(x)=c+e^{tK}(x-c)$ are isometries mapping $\gamma$ onto
itself, hence they map $\mathcal U'$ onto itself; moreover
$[\xi_K,B]=[u,B]=0$ and $\xi_Kp=up=0$ on $\mathcal U'$
(Lemma~\ref{lem:setting-identities}). Since $[\xi_K,B]=(DB)\xi_K-KB$ and
$\frac{\dd}{\dd t}R_tx=\xi_K(R_tx)$, we have
$\frac{\dd}{\dd t}\bigl(e^{-tK}B(R_tx)\bigr)=e^{-tK}[\xi_K,B](R_tx)=0$
and $\frac{\dd}{\dd t}p(R_tx)=(\xi_Kp)(R_tx)=0$, so $B(R_tx)=e^{tK}B(x)$
and $p(R_tx)=p(x)$ for $x\in\mathcal U'$ and $t\in\R$. The invariance of
$B$ and $p$ on all of $\Omegab$ is proved in Section~\ref{sec:proof},
see~\eqref{eq:proof-axisymmetry}.
\end{remark}

\subsection{Two weighted inequalities in a tube}\label{sec:F2}

In this subsection we prove Proposition~\ref{prop:F2-weighted}. We use
only that $(x,y,s)$ are smooth periodic tube coordinates around the unit
circle whose coordinate vectors are orthonormal on $\gamma$, together
with $r,t,\vartheta,\alpha,\epsilon,\beta,\lambda,\Phi,\mathfrak J$ as in
Section~\ref{sec:F1-closing}. We first prove the inequalities for
$q,F_m$ supported away from $\gamma$ and pass to flat data at the end.
All functions are real; complex-valued or vector-valued functions are
treated componentwise.

\parhead{Local notation for this subsection} We index the coordinates
$(t,\vartheta,s)$ by $i=1,2,3$, write $\partial_i$ for the coordinate
derivatives, $\mathsf m=(\mathsf m_1,\mathsf m_2,\mathsf m_3)=(1,1,r)$
and $D_i=\mathsf m_i\partial_i$ (no summation),
$D\zeta=(D_1\zeta,D_2\zeta,D_3\zeta)$. Repeated indices are
summed. On the half-cylinder $\{t>T_*\}$ we use the measure
$\dd\mathfrak m=\mathfrak J\,\dd t\,\dd\vartheta\,\dd s$;
$\ang{\cdot,\cdot}$ and $\|\cdot\|$ without subscript are the inner
product and norm of $L^2(\dd\mathfrak m)$, and $\|\cdot\|_{t>a}$ is the
norm over $\{t>a\}$. The letters $\mathcal P,\mathcal P_\Phi,\mathcal
S,\mathcal A,V,Y,\mathcal R,\mathcal V,\zeta,\omega,v_1,q_0$ have local
meanings; further local letters are introduced in the proofs in which
they occur. The integer $T_*$ is fixed first and large, and $\lambda_0$
is chosen after it. Constants implicit in $\lesssim$ are independent of
$\lambda\ge\lambda_0$ and of $\beta\in[0,1]$; they may depend on $T_*$,
except in the absorption arguments that fix $T_*$, where the relevant
constants are independent of $T_*$, as stated there.

\parhead{Geometry} The Euclidean volume is $r^2\,\dd\mathfrak m$, and
\begin{equation}\label{eq:F2-P}
  \mathcal P:=-r^2\Delta=-\mathfrak J^{-1}\partial_i\bigl(\mathfrak
  Ja^{ij}\partial_j\bigr),\qquad
  a^{ij}=\mathsf m_i\mathsf m_j\bigl(\delta_{ij}+O(r)\bigr),\qquad \mathfrak J=1+O(r),
\end{equation}
where $a^{ij}$ is $r^2$ times the inverse Euclidean metric in the
coordinates $(t,\vartheta,s)$. Indeed, in $(x,y,s)$ the metric is the
identity plus $O(r)$; passing to polar coordinates multiplies the $t$-
and $\vartheta$-directions by $r$. The terms $O(r)$ are smooth functions
of $(r\cos\vartheta,r\sin\vartheta,s)$ vanishing at $r=0$, so any fixed
number of $(t,\vartheta,s)$-derivatives keeps them $O(r)$. In particular
$\mathcal P\zeta=-\mathfrak J^{-1}D_i(\mathfrak Jb^{ij}D_j\zeta)$ with
$b^{ij}=\delta_{ij}+O(r)$, and there is a constant $M_0\ge1$ such that
\[
  M_0^{-1}\operatorname{diag}(\mathsf m_1^2,\mathsf m_2^2,\mathsf m_3^2)\le(a^{ij})\le
  M_0\operatorname{diag}(\mathsf m_1^2,\mathsf m_2^2,\mathsf m_3^2)
\]
in the sense of quadratic forms. The Euclidean derivatives
$\partial_{X_m}$ are $r^{-1}$ times linear combinations of the $D_j$
whose coefficients are bounded together with their $(t,\vartheta,s)$-
derivatives. Finally $\Phi'=\lambda(1-\alpha r^\alpha)-\beta$ and
$\Phi''=\lambda\alpha^2r^\alpha$, where primes denote $\dd/\dd t$.

\parhead{The conjugated operator} Put $\mathcal P_\Phi=e^\Phi\mathcal
Pe^{-\Phi}=\mathcal S+\mathcal A$ with
\[
  \mathcal S=\mathcal P-V,\quad V=a^{tt}(\Phi')^2,\qquad
  \mathcal A=Y^i\partial_i+\tfrac12\divg_{\mathfrak m}Y,\quad Y^i=2a^{it}\Phi',
\]
where $\divg_{\mathfrak m}Y=\mathfrak J^{-1}\partial_i(\mathfrak JY^i)$
and $a^{it}$ is the entry with $j=1$. The operator $\mathcal S$ is
symmetric and $\mathcal A$ is antisymmetric on compactly supported
functions. For fixed $\lambda$ the coefficients of $\mathcal P_\Phi$,
written with the $D_i$, are bounded; note $[D_1,D_3]=-D_3$ and the other
$[D_i,D_j]$ vanish.

\begin{lemma}[Strong estimate]\label{lem:F2-strong}
If $T_*$ and then $\lambda_0$ are large enough, then for $\lambda\ge
\lambda_0$, $\beta\in[0,1]$ and $\zeta\in C^\infty_c(\{t>T_*\})$,
\begin{equation}\label{eq:F2-strong}
  \mathcal E(\zeta):=\|\mathcal S\zeta\|+\lambda^{3/2}\|r^\epsilon\zeta\|
  +\lambda^{1/2}\|r^\epsilon D\zeta\|+\lambda^{1/2}\|D_3\zeta\|
  \lesssim\|\mathcal P_\Phi\zeta\| .
\end{equation}
\end{lemma}

\begin{proof}
Since $\mathcal S$ is symmetric and $\mathcal A$ antisymmetric,
$\|\mathcal P_\Phi\zeta\|^2=\|\mathcal S\zeta\|^2+\|\mathcal A\zeta\|^2
+\ang{[\mathcal S,\mathcal A]\zeta,\zeta}$, and $[\mathcal S,\mathcal
A]=[\mathcal P,\mathcal A]+Y(V)$; hence
\[
  \|\mathcal P_\Phi\zeta\|^2=\|\mathcal S\zeta\|^2+\|\mathcal A\zeta\|^2
  +\ang{[\mathcal P,\mathcal A]\zeta,\zeta}+\int Y(V)\,\zeta^2\,\dd\mathfrak m .
\]
As $\mathcal P$ is symmetric and $\mathcal A$ antisymmetric,
$\ang{[\mathcal P,\mathcal A]\zeta,\zeta}=2\ang{\mathcal
P\zeta,\mathcal A\zeta}=2\int a^{ij}\partial_i\zeta\,\partial_j(\mathcal
A\zeta)\,\dd\mathfrak m$. For every symmetric matrix function $(a^{ij})$
and every vector field $Y$ we have the pointwise identity
\[
  2a^{ij}\partial_i\zeta\,\partial_j(\mathcal A\zeta)
  =\divg_{\mathfrak m}\bigl((a^{kl}\partial_k\zeta\,\partial_l\zeta)\,Y\bigr)
  +\bigl(2a^{ki}\partial_kY^j-Y^k\partial_ka^{ij}\bigr)\partial_i\zeta\,
  \partial_j\zeta+\zeta\,a^{ij}\partial_i\zeta\,\partial_j(\divg_{\mathfrak m}Y),
\]
which is verified by
certificate~\cert{sec09_10_circular/sec09_local_rigidity}. We integrate
it; the divergence term integrates to zero, and in the last term we
write $\zeta\,\partial_i\zeta=\frac12\partial_i(\zeta^2)$ and integrate
by parts once more. This gives
\begin{equation}\label{eq:F2-commutator}
  \ang{[\mathcal P,\mathcal A]\zeta,\zeta}=\int\bigl(2a^{ki}\partial_kY^j
  -Y^k\partial_ka^{ij}\bigr)\partial_i\zeta\,\partial_j\zeta\,\dd\mathfrak m
  +\frac12\int\mathcal P(\divg_{\mathfrak m}Y)\,\zeta^2\,\dd\mathfrak m .
\end{equation}
For the principal parts $a^{ij}=\mathsf m_i^2\delta_{ij}$ and $Y=(2\Phi',0,0)$
the only nonzero derivative of $Y$ is $\partial_1Y^1=2\Phi''$, and the
only entry of $(\mathsf m_i^2\delta_{ij})$ that depends on $t$ is
$\mathsf m_3^2=r^2=e^{-2t}$, with $\partial_t(r^2)=-2r^2$; hence the matrix
in~\eqref{eq:F2-commutator} becomes
$4\Phi''\delta_{i1}\delta_{j1}+4\Phi'r^2\delta_{i3}\delta_{j3}$;
certificate~\cert{sec09_10_circular/sec09_local_rigidity} verifies this
value. The $O(r)$
terms of~\eqref{eq:F2-P} and their derivatives add $O(\lambda r\,\mathsf m_i\mathsf m_j)$,
so the symmetric part of the matrix in~\eqref{eq:F2-commutator} is
\[
  4\Phi''\delta_{i1}\delta_{j1}+4\Phi'r^2\delta_{i3}\delta_{j3}
  +O(\lambda r\,\mathsf m_i\mathsf m_j).
\]
Moreover $\mathcal P(\divg_{\mathfrak m}Y)=O(\lambda r^\alpha)$ and
$Y(V)=4(\Phi')^2\Phi''+O(\lambda^3r)$. Since
$\Phi''=\lambda\alpha^2r^\alpha$, $\Phi'\ge\lambda/2$, and $r\le
e^{-(1-\alpha)T_*}r^\alpha$ on $\{t>T_*\}$, we obtain, after dropping
$\|\mathcal A\zeta\|^2$ and $4\Phi''|D_1\zeta|^2\ge0$, and for $T_*$ and
then $\lambda$ large,
\begin{equation}\label{eq:F2-strong-a}
  \|\mathcal P_\Phi\zeta\|^2\ge\|\mathcal S\zeta\|^2
  +M_2^{-1}\lambda^3\|r^\epsilon\zeta\|^2+M_2^{-1}\lambda\|D_3\zeta\|^2
  -M_2\lambda\|r^{1/2}D\zeta\|^2
\end{equation}
with a constant $M_2\ge1$ independent of $T_*$ and $\lambda$. To absorb
the last term, we test $\mathcal P\zeta=\mathcal S\zeta+V\zeta$ with
$r^\alpha\zeta$: since $(a^{ij})$ is uniformly positive definite in the
sense above and $|\partial_tr^\alpha|=\alpha r^\alpha$,
\[
  \|r^\epsilon D\zeta\|^2\lesssim\|\mathcal S\zeta\|\,\|r^\alpha\zeta\|
  +\lambda^2\|r^\epsilon\zeta\|^2+\|r^\epsilon\zeta\|\,\|r^\epsilon D\zeta\| ,
\]
and the last term is absorbed by Young's inequality. Multiplying by
$\lambda$ and using Young's inequality once more, we get
\[
  \lambda\|r^\epsilon D\zeta\|^2\le M_3\bigl(\|\mathcal S\zeta\|^2
  +\lambda^3\|r^\epsilon\zeta\|^2\bigr)
\]
with $M_3$ independent of $T_*$ and $\lambda$. Since
$\lambda\|r^{1/2}D\zeta\|^2\le e^{-(1-\alpha)T_*}\lambda\|r^\epsilon
D\zeta\|^2$, the negative term in~\eqref{eq:F2-strong-a} is absorbed for
$T_*$ large, and the last estimate also gives the term
$\lambda^{1/2}\|r^\epsilon D\zeta\|$ in~\eqref{eq:F2-strong}.
\end{proof}

\parhead{The auxiliary inverse} Let $\mathcal V$ be the completion of
$C^\infty_c(\{t>T_*\})$ in the norm
$\bigl(\lambda^2\|\zeta\|^2+\int a^{ij}\partial_i\zeta\,\partial_j\zeta\,
\dd\mathfrak m\bigr)^{1/2}$, which is uniformly equivalent to
$(\lambda^2\|\zeta\|^2+\|D\zeta\|^2)^{1/2}$. The natural map
$\mathcal V\to L^2(\dd\mathfrak m)$ is injective: if a Cauchy sequence for this
norm tends to $0$ in $L^2$, the $L^2$-limits of its $D_i$-derivatives
vanish as distributions. Thus elements of $\mathcal V$ are functions
with $D\zeta\in L^2$ and zero boundary values at $t=T_*$. For $f\in
L^2(\dd\mathfrak m)$ the Riesz representation theorem gives a unique
$\omega=\mathcal R^{-1}f\in\mathcal V$ with
\begin{equation}\label{eq:F2-weak}
  \int\bigl(\lambda^2\omega\eta+a^{ij}\partial_i\omega\,\partial_j\eta\bigr)
  \,\dd\mathfrak m=\ang{f,\eta}\qquad\text{for all }\eta\in\mathcal V ,
\end{equation}
that is, $\mathcal R\omega=f$ weakly, where $\mathcal R=\lambda^2+\mathcal
P$ with Dirichlet condition at $t=T_*$. The form is symmetric, so
$\mathcal R^{-1}$ is self-adjoint on $L^2(\dd\mathfrak m)$. In the sense of
distributions $\mathcal P\omega=f-\lambda^2\omega\in L^2$.

\begin{lemma}\label{lem:F2-energy}
For $\lambda\ge\lambda_0$ and $f\in L^2(\dd\mathfrak m)$, $\omega=\mathcal
R^{-1}f$ satisfies
\begin{gather}
  \lambda^2\|\omega\|+\lambda\|D\omega\|\lesssim\|f\|,\qquad
  \lambda^2\|r^\epsilon\omega\|+\lambda\|r^\epsilon D\omega\|\lesssim\|r^\epsilon f\|,
  \label{eq:F2-energy}\\
  \sum_{i,j}\|D_iD_j\omega\|_{t>T_*+1}\lesssim\|f\| .\label{eq:F2-interior}
\end{gather}
\end{lemma}

\begin{proof}
Testing~\eqref{eq:F2-weak} with $\eta=\omega$ gives
$\lambda^2\|\omega\|^2+M_0^{-1}\|D\omega\|^2\le\|f\|\,\|\omega\|$, hence
the first estimate. Testing with $\eta=r^{2\epsilon}\omega\in\mathcal V$
produces the additional term $\int\omega\,a^{ij}\partial_i\omega\,
\partial_jr^{2\epsilon}\,\dd\mathfrak m$, which is at most
$M\|r^\epsilon\omega\|\,\|r^\epsilon D\omega\|$ with a constant $M$ and
is absorbed for $\lambda$ large; this gives the weighted estimate.

For~\eqref{eq:F2-interior} we avoid assuming uniform ellipticity in the
degenerating direction $s$ by rescaling. For an integer $n\ge T_*+1$,
cover the circle in $s$ by $L_n=\lceil2\pi e^n\rceil$ consecutive
intervals $I_{n,k}$ of length $2\pi/L_n\in(\frac12e^{-n},e^{-n}]$, and let
$\hat I_{n,k}$ be the interval of three times the length with the same
centre. Put
\[
  Q_{n,k}=[n,n+1]\times\R/2\pi\Z\times I_{n,k},\qquad
  \hat Q_{n,k}=[n-\tfrac12,n+\tfrac32]\times\R/2\pi\Z\times\hat I_{n,k},
\]
and use on $\hat Q_{n,k}$ the variable $\hat s=e^n(s-s_{n,k})$, $s_{n,k}$
the centre of $I_{n,k}$. In the coordinates $(t,\vartheta,\hat s)$,
which range over a fixed bounded set, $D_1=\partial_t$,
$D_2=\partial_\vartheta$ and $D_3=(re^n)\partial_{\hat s}$ with
$re^n\in[e^{-3/2},e^{1/2}]$; so the $D_i$ and the $D_iD_j$ are bounded
combinations of first, respectively first and second, ordinary
derivatives, and conversely. Multiplying~\eqref{eq:F2-weak} by $e^n$ shows
that $\omega$ is a weak solution on $\hat Q_{n,k}$ of
\[
  -\partial_i\bigl(\hat A^{ij}\partial_j\omega\bigr)=\tilde f
  :=\mathfrak J(f-\lambda^2\omega)
  \qquad(\partial_i\text{ in }t,\vartheta,\hat s),
\]
where $\hat A^{ij}=\mathfrak Ja^{ij}\hat{\mathsf m}_i\hat{\mathsf m}_j$,
$\hat{\mathsf m}=(1,1,e^n)$.
The matrices $\hat A^{ij}$ are uniformly positive definite and bounded,
with uniformly bounded first derivatives, uniformly in $n$ and $k$, and
$\hat Q_{n,k}\subset\{t>T_*+\frac12\}$. Lemma~\ref{lem:F2-H2} below gives
\[
  \|\partial^2\omega\|_{L^2(Q_{n,k})}\le M\bigl(\|\tilde f\|_{L^2(\hat Q_{n,k})}
  +\|\partial\omega\|_{L^2(\hat Q_{n,k})}\bigr)
\]
in the coordinates $(t,\vartheta,\hat s)$ and Lebesgue measure, with $M$
independent of $n,k$. Changing back to $s$ multiplies all squared norms
by the same factor $e^{-n}$, up to the bounded factor $\mathfrak J$.
Squaring,
summing over $(n,k)$, and using that the $\hat Q_{n,k}$ have bounded
overlap, we get $\sum_{i,j}\|D_iD_j\omega\|^2_{t>T_*+1}\lesssim
\|f\|^2+\lambda^4\|\omega\|^2+\|D\omega\|^2+\|\omega\|^2\lesssim\|f\|^2$
by the first estimate.
\end{proof}

\begin{lemma}[Interior $W^{2,2}$ estimate]\label{lem:F2-H2}
Let $Q\subset\hat Q$ be the unit block and its enlargement as above (with
periodic $\vartheta$), let $(\hat A^{ij})$ be symmetric with
$\Lambda^{-1}\le(\hat A^{ij})\le\Lambda$ in the sense of quadratic forms
and $|\partial\hat A^{ij}|\le\Lambda$, and let $\omega\in W^{1,2}(\hat Q)$
satisfy $\int\hat A^{ij}\partial_j\omega\,\partial_i\zeta=\int\tilde
f\zeta$ for all $\zeta\in W^{1,2}_0(\hat Q)$, with $\tilde f\in L^2(\hat
Q)$. Then $\omega\in W^{2,2}(Q)$ and
\[
  \|\partial^2\omega\|_{L^2(Q)}\le M_\Lambda\bigl(\|\tilde f\|_{L^2(\hat
  Q)}+\|\partial\omega\|_{L^2(\hat Q)}\bigr),
\]
where $M_\Lambda$ depends only on $\Lambda$.
\end{lemma}

\begin{proof}
This is the standard difference-quotient argument; we give it for
completeness. Fix a cut-off $\eta\in C^\infty_c(\hat Q)$ with $\eta=1$
on $Q$, and for a coordinate direction $e_k$ and small $h\neq0$ let
$\delta_hg(z)=(g(z+he_k)-g(z))/h$. Test with
$\zeta=-\delta_{-h}(\eta^2\delta_h\omega)$ and use the discrete
integration by parts $\int g\,\delta_{-h}\zeta=-\int(\delta_hg)\zeta$ and
$\delta_h(\hat A^{ij}\partial_j\omega)=\hat A^{ij}(\cdot+he_k)\,
\partial_j\delta_h\omega+(\delta_h\hat A^{ij})\partial_j\omega$. The
left-hand side becomes
\[
  \int\eta^2\hat A^{ij}(\cdot+he_k)\,\partial_i\delta_h\omega\,
  \partial_j\delta_h\omega
  +O\Bigl(\|\partial\omega\|\bigl(\|\eta\,\partial\delta_h\omega\|
  +\|\partial\omega\|\bigr)\Bigr),
\]
and the right-hand side is at most $\|\tilde f\|\,\|\partial_k(\eta^2
\delta_h\omega)\|\le M_\Lambda\|\tilde f\|(\|\eta\,\partial\delta_h
\omega\|+\|\partial\omega\|)$. Here we used
$\|\delta_hg\|_{L^2(\operatorname{supp}\eta)}\le\|\partial_kg\|_{L^2(\hat
Q)}$ for $|h|$ small, which follows from
$\delta_hg(z)=\int_0^1\partial_kg(z+\tau he_k)\,\dd\tau$. By ellipticity,
$\|\eta\,\partial\delta_h\omega\|\le M_\Lambda(\|\tilde f\|+\|\partial
\omega\|)$ uniformly in $h$. For $\zeta\in C^\infty_c(Q)$ we then have
$|\int\partial_j\omega\,\partial_k\zeta|=\lim_{h\to0}|\int(\delta_h
\partial_j\omega)\zeta|\le M_\Lambda(\|\tilde f\|+\|\partial\omega\|)
\|\zeta\|$, so $\partial_k\partial_j\omega\in L^2(Q)$ with the stated
bound.
\end{proof}

\begin{lemma}[Approximation]\label{lem:F2-approx}
Let $\zeta$ be supported in $\{t\ge T_*+1\}$ with $\zeta$, $D\zeta$ and
all $D_iD_j\zeta$ in $L^2(\dd\mathfrak m)$. Then there are $\zeta_k\in
C^\infty_c(\{t>T_*\})$ with $\zeta_k\to\zeta$, $D\zeta_k\to D\zeta$ and
$D_iD_j\zeta_k\to D_iD_j\zeta$ in $L^2(\dd\mathfrak m)$. Consequently
\eqref{eq:F2-strong} holds for $\zeta$, and for every differential
operator $\mathcal Q_2$ of order at most two whose coefficients, written
with the $D_i$, are bounded, $\mathcal Q_2\zeta_k\to\mathcal Q_2\zeta$ in
$L^2(\dd\mathfrak m)$.
\end{lemma}

\begin{proof}
Let $\chi_n(t)$ equal $1$ for $t\le n$ and $0$ for $t\ge n+1$, with
derivatives bounded independently of $n$. The $D$-derivatives of
$(1-\chi_n)\zeta$ up to order two are bounded by $\zeta,D\zeta,D^2\zeta$
on $\{t\ge n\}$, whose $L^2$-norms tend to $0$. The function
$\chi_n\zeta$ has compact support in $\{T_*+1\le t\le n+1\}$, where the
$D_i$ are ordinary derivatives with smooth coefficients ($r$ is bounded
below there); mollifying in $(t,\vartheta,s)$ with periodic $\vartheta,s$
gives smooth functions supported in $\{t>T_*\}$ that converge in
$W^{2,2}$. The last two statements follow because each term
of~\eqref{eq:F2-strong} and $\mathcal Q_2$ are continuous for the norm
$\|\zeta\|+\|D\zeta\|+\sum\|D_iD_j\zeta\|$.
\end{proof}

Lemma~\ref{lem:F2-approx} applies, in particular, to $\mathcal
P_\Phi$, to $\mathcal R$ and to $[\mathcal R,\mathcal P_\Phi]$, which has
order two because $\mathcal P_\Phi-\mathcal P$ has order one; all
operator identities below are used in this sense.

\begin{lemma}[Reduction by two orders]\label{lem:F2-reduction}
Let $v_1\in C^\infty_c(\{t>T_*+4\})$. Then, for $\lambda\ge\lambda_0$,
\begin{equation}\label{eq:F2-reduction}
  \lambda^{-1/2}\|r^\epsilon v_1\|\lesssim\|\mathcal R^{-1}\mathcal P_\Phi v_1\| .
\end{equation}
\end{lemma}

\begin{proof}
\emph{Step 1: $\mathcal R^{-1}\mathcal P_\Phi$ is bounded.} The formal
adjoint of $\mathcal P_\Phi$ is $\mathcal P_\Phi^*=\mathcal P-V-\mathcal
A$. The operator $\mathcal P_\Phi^*\mathcal R^{-1}$ is bounded on
$L^2(\dd\mathfrak m)$ uniformly in $\lambda$: $\mathcal P\mathcal R^{-1}=1-
\lambda^2\mathcal R^{-1}$, $|V|\lesssim\lambda^2$, and
$|\mathcal Ag|\lesssim\lambda(|Dg|+|g|)$, so~\eqref{eq:F2-energy} applies.
For $g\in C^\infty_c$ we have $\ang{\mathcal R^{-1}\mathcal P_\Phi
g,f}=\ang{g,\mathcal P_\Phi^*\mathcal R^{-1}f}$, by self-adjointness of
$\mathcal R^{-1}$ and an integration by parts that is justified because
$\mathcal P\mathcal R^{-1}f\in L^2$. Hence $\mathcal R^{-1}\mathcal
P_\Phi$ extends to a bounded operator on $L^2(\dd\mathfrak m)$, namely
$(\mathcal P_\Phi^*\mathcal R^{-1})^*$, with norm $\lesssim1$.

\emph{Step 2: localisation.} Let $\eta(t)$ be smooth, $\eta=0$ for
$t<T_*+2$ and $\eta=1$ for $t>T_*+3$, and put $\zeta=\eta\,\mathcal
R^{-1}v_1$. Since $\eta v_1=v_1$,
\[
  \mathcal R\zeta=v_1+q_0,\qquad q_0=[\mathcal P,\eta]\,\mathcal R^{-1}v_1 .
\]
The commutator is a first-order operator with coefficients supported in
the layer $T_*+2\le t\le T_*+3$, where $r^\epsilon$ is bounded below by
a constant depending on $T_*$ only. By~\eqref{eq:F2-energy},
\[
  \|q_0\|\lesssim\lambda^{-1}\|r^\epsilon v_1\| .
\]
By~\eqref{eq:F2-interior}, $\zeta$ satisfies the hypotheses of
Lemma~\ref{lem:F2-approx}, so~\eqref{eq:F2-strong} applies to $\zeta$.
Since $v_1=\mathcal S\zeta+(\lambda^2+V)\zeta-q_0$ and
$|\lambda^2+V|\lesssim\lambda^2$,
\begin{equation}\label{eq:F2-red1}
  \mathcal Z:=\lambda^{-1/2}\|r^\epsilon v_1\|\lesssim\mathcal E(\zeta)
  +\lambda^{-1/2}\|q_0\|\lesssim\mathcal E(\zeta)+\lambda^{-1}\mathcal Z .
\end{equation}

\emph{Step 3: the commutator identity.} We claim
\begin{equation}\label{eq:F2-red-identity}
  \mathcal P_\Phi\zeta=\mathcal R^{-1}\mathcal P_\Phi v_1
  +\mathcal R^{-1}\mathcal P_\Phi q_0+\mathcal R^{-1}[\mathcal R,\mathcal
  P_\Phi]\zeta ,
\end{equation}
where $\mathcal R^{-1}\mathcal P_\Phi$ is the bounded operator of
Step~1; no additional regularity of $q_0$ is needed. For
$\zeta_k\in C^\infty_c$ as in Lemma~\ref{lem:F2-approx}, the function
$\mathcal R\mathcal P_\Phi\zeta_k$ is smooth with compact support, and
$\mathcal R^{-1}\mathcal Rg=g$ for such $g$; hence
$\mathcal P_\Phi\zeta_k=\mathcal R^{-1}\mathcal P_\Phi(\mathcal R\zeta_k)
+\mathcal R^{-1}[\mathcal R,\mathcal P_\Phi]\zeta_k$. As $k\to\infty$,
$\mathcal P_\Phi\zeta_k\to\mathcal P_\Phi\zeta$,
$\mathcal R\zeta_k\to\mathcal R\zeta=v_1+q_0$ and
$[\mathcal R,\mathcal P_\Phi]\zeta_k\to[\mathcal R,\mathcal P_\Phi]\zeta$
in $L^2$, and~\eqref{eq:F2-red-identity} follows from the boundedness of
$\mathcal R^{-1}\mathcal P_\Phi$ and $\mathcal R^{-1}$.

\emph{Step 4: the commutator term.} Since $\mathcal R^{-1}$ is
self-adjoint,
\[
  \bigl\|\mathcal R^{-1}[\mathcal R,\mathcal P_\Phi]\zeta\bigr\|=
  \sup\bigl\{\ang{[\mathcal R,\mathcal P_\Phi]\zeta,\omega}:
  \omega=\mathcal R^{-1}f,\ \|f\|=1\bigr\},
\]
and for such $\omega$ we have $\|D\omega\|\lesssim\lambda^{-1}$ and
$\|\omega\|\lesssim\lambda^{-2}$ by~\eqref{eq:F2-energy}. Write
$[\mathcal R,\mathcal P_\Phi]=[\mathcal P,\mathcal A]-[\mathcal P,V]$.
The operator $[\mathcal P,\mathcal A]$ is symmetric, so $\ang{[\mathcal
P,\mathcal A]\zeta,\omega}$ is the polarisation
of~\eqref{eq:F2-commutator}; using the structure of its matrix and
$|\mathcal P(\divg_{\mathfrak m}Y)|\lesssim\lambda r^\alpha$,
\[
  |\ang{[\mathcal P,\mathcal A]\zeta,\omega}|\lesssim
  \lambda\bigl(\|r^\epsilon D\zeta\|+\|D_3\zeta\|\bigr)\|D\omega\|
  +\lambda\|r^\epsilon\zeta\|\,\|\omega\|
  \lesssim\|r^\epsilon D\zeta\|+\|D_3\zeta\|+\lambda^{-1}\|r^\epsilon\zeta\| .
\]
Next,
\[
  \ang{[\mathcal P,V]\zeta,\omega}=\int a^{ij}(\partial_iV)
  \bigl(\zeta\,\partial_j\omega-\omega\,\partial_j\zeta\bigr)\,\dd\mathfrak m ,
\]
and $|a^{ij}\partial_iV\,\partial_jg|\lesssim\lambda^2r^\alpha|Dg|$; hence
\[
  |\ang{[\mathcal P,V]\zeta,\omega}|\lesssim\lambda\|r^\epsilon\zeta\|
  +\|r^\epsilon D\zeta\| .
\]
Altogether
$\|\mathcal R^{-1}[\mathcal R,\mathcal P_\Phi]\zeta\|\lesssim
\lambda^{-1/2}\mathcal E(\zeta)$. (Both pairings extend from
$C^\infty_c$ to $\omega\in\mathcal V$ by continuity.)

\emph{Step 5: conclusion.} By~\eqref{eq:F2-strong},
\eqref{eq:F2-red-identity}, Step~1 and Step~4,
\[
  \mathcal E(\zeta)\lesssim\|\mathcal P_\Phi\zeta\|\lesssim
  \|\mathcal R^{-1}\mathcal P_\Phi v_1\|+\|q_0\|+\lambda^{-1/2}\mathcal E(\zeta)
  \lesssim\|\mathcal R^{-1}\mathcal P_\Phi v_1\|+\lambda^{-1/2}\mathcal Z
  +\lambda^{-1/2}\mathcal E(\zeta).
\]
All quantities are finite. For $\lambda$ large we first absorb the last
term of~\eqref{eq:F2-red1}, which gives $\mathcal Z\lesssim\mathcal E(\zeta)$,
and then the last two terms above, which gives $\mathcal E(\zeta)
\lesssim\|\mathcal R^{-1}\mathcal P_\Phi v_1\|$. Hence $\mathcal Z\lesssim
\|\mathcal R^{-1}\mathcal P_\Phi v_1\|$.
\end{proof}

\begin{proof}[Proof of Proposition~\ref{prop:F2-weighted}]
\emph{Step 1: data supported away from $\gamma$.} Assume first that $q$
and the $F_m$ have compact support in $\{T_*+4<t<\infty\}$, and put
$v_1=e^\Phi q$. Taking the divergence of $\nabla q$, or using
$\Delta q=\nabla\divg q-\curl\curl q$, we see that $\Delta q$ is a
constant-coefficient linear combination of first Euclidean derivatives
of $F_0$ and second Euclidean derivatives of $F_1,F_2,F_3$. By
self-adjointness of $\mathcal R^{-1}$,
\[
  \|\mathcal R^{-1}\mathcal P_\Phi v_1\|=\sup_{\|f\|=1}\ang{\mathcal P_\Phi
  v_1,\omega},\qquad \omega=\mathcal R^{-1}f ,
\]
and $\ang{\mathcal P_\Phi v_1,\omega}=-\int e^{\Phi}\omega\,\Delta q\,\dd X$,
where $\dd X=r^2\dd\mathfrak m$ is the Euclidean volume. Moving all derivatives
onto $e^\Phi\omega$ and using Cauchy--Schwarz,
\[
  |\ang{\mathcal P_\Phi v_1,\omega}|\lesssim\|e^\Phi rF_0\|\,
  \bigl\|re^{-\Phi}\nabla(e^\Phi\omega)\bigr\|_{t>T_*+1}
  +\sum_m\|e^\Phi F_m\|\,\bigl\|r^2e^{-\Phi}\nabla^2(e^\Phi\omega)\bigr\|_{t>T_*+1}.
\]
Since $r\partial_{X_m}$ is a bounded combination of the $D_j$,
$r|\nabla\Phi|+r^2|\nabla^2\Phi|\lesssim\lambda$, and by~\eqref{eq:F2-energy}
and~\eqref{eq:F2-interior},
\begin{gather*}
  \bigl\|re^{-\Phi}\nabla(e^\Phi\omega)\bigr\|\lesssim\|D\omega\|+\lambda\|\omega\|
  \lesssim\lambda^{-1},\\
  \bigl\|r^2e^{-\Phi}\nabla^2(e^\Phi\omega)\bigr\|_{t>T_*+1}\lesssim
  \sum_{i,j}\|D_iD_j\omega\|_{t>T_*+1}+\lambda\|D\omega\|+\lambda^2\|\omega\|\lesssim1 .
\end{gather*}
With~\eqref{eq:F2-reduction} and $\|e^\Phi g\|=\|g\|_\beta$, this
gives~\eqref{eq:F2-loss}.

\emph{Step 2: the scalar gradient.} Let $q$ be scalar and
$\omega=\mathcal R^{-1}v_1$. Write
$\dd_\Phi g=e^\Phi\dd(e^{-\Phi}g)=\dd g-g\,\dd\Phi$ and pair
covectors with $a^{ij}$. Testing~\eqref{eq:F2-weak} with $\eta=v_1$ and
integrating by parts the terms containing $\dd\Phi$,
\[
  \int a^{ij}(\dd_\Phi v_1)_i(\dd_\Phi\omega)_j\,\dd\mathfrak m
  =\|v_1\|^2+\int\bigl(V-\lambda^2+\divg_{\mathfrak m}(a\,\dd\Phi)\bigr)\,v_1\omega\,\dd\mathfrak m .
\]
The coefficient in the last integral is $O(\lambda^2r^\alpha+\lambda)$,
because $\Phi'^2-\lambda^2=O(\lambda^2r^\alpha+\lambda)$, $a^{tt}=1+O(r)$ and
$\divg_{\mathfrak m}(a\,\dd\Phi)=O(\lambda r^\alpha+\lambda r)$. Since $\|\omega\|\le
\lambda^{-2}\|v_1\|$ and $r^\alpha\le e^{-\alpha T_*}$, the last integral
is at most $M(e^{-\alpha T_*}+\lambda^{-1})\|v_1\|^2\le\frac12\|v_1\|^2$
once $T_*$ and then $\lambda$ are large. On the other hand, since
$a^{ij}=r^2g^{ij}$ and $\dd_\Phi v_1=e^\Phi\dd q$, the left-hand
side equals
\[
  \int e^\Phi\Bigl(F_0+\sum_m\partial_{X_m}F_m\Bigr)\cdot Q_1\,\dd X,
  \qquad Q_1=e^\Phi\nabla(e^{-\Phi}\omega)=\nabla\omega-\omega\nabla\Phi .
\]
One integration by parts in $X$ turns the $F_m$-terms into
$-\int F_m\cdot e^\Phi(\partial_{X_m}Q_1+(\partial_{X_m}\Phi)Q_1)\,\dd X$.
By~\eqref{eq:F2-energy} and~\eqref{eq:F2-interior},
$\|rQ_1\|\lesssim\lambda^{-1}\|v_1\|$ and
$\|r^2\nabla Q_1\|_{t>T_*+1}+\|r^2|\nabla\Phi|\,Q_1\|\lesssim\|v_1\|$.
Hence the left-hand side is at most
$M(\lambda^{-1}\|rF_0\|_\beta+\sum_m\|F_m\|_\beta)\|v_1\|$, and
$\frac12\|v_1\|^2\le M(\lambda^{-1}\|rF_0\|_\beta+\sum_m\|F_m\|_\beta)
\|v_1\|$ gives~\eqref{eq:F2-noloss}, since $\|v_1\|=\|q\|_\beta$.

\emph{Step 3: flat data.} Let $q,F_m$ be as in the proposition, and let
$\chi_n(t)$ be the cut-off of Lemma~\ref{lem:F2-approx}. Then
$\chi_nq$ and $\chi_nF_m$ have compact support in $\{T_*+4<t<\infty\}$,
and $\mathcal D(\chi_nq)=F_0^{(n)}+\sum_m\partial_{X_m}(\chi_nF_m)$,
where $F_0^{(n)}-\chi_nF_0$ is a sum of products of first derivatives of
$\chi_n$ with $q$ or $F_m$. These derivatives are $O(1/r)$ and supported
in $\{n\le t\le n+1\}$, so $\lambda^{-1}\|r(F_0^{(n)}-\chi_nF_0)\|_\beta$
is bounded by the weighted norms of $q$ and $F_m$ over $\{n\le t\le
n+1\}$. For fixed $\lambda$ these tend to $0$ as $n\to\infty$, because
$q$ and $F_m$ are flat on $\gamma$ while $e^\Phi\le r^{-\lambda}e^\lambda$.
Applying Steps~1 and~2 to $\chi_nq$, with $F_0^{(n)}$ in place of $F_0$,
and letting $n\to\infty$ by monotone convergence
proves~\eqref{eq:F2-loss} and~\eqref{eq:F2-noloss} in general.
\end{proof}

\section{Continuation across regular flux surfaces}\label{sec:continuation}

In this section we prove Theorem~\ref{thm:C}: for a Euclidean Killing
field $\xi$, the identities $[\xi,B]=0$ and $\xi\psi=0$ propagate from a
neighbourhood of one regular flux surface to all of $\Omegab$. We use
only Section~\ref{sec:setting}, namely
Lemmas~\ref{lem:setting-killing-affine}, \ref{lem:setting-identities},
\ref{lem:setting-current} and~\ref{lem:setting-basic} and
Proposition~\ref{prop:axis}(a) and~(e); neither Part~I nor
Section~\ref{sec:local} is used. The result,
Theorem~\ref{thm:F4-continuation}, is used in Section~\ref{sec:proof}.

Throughout this section $(\Omega,B,p,u,\psi,\gamma)$ is a quasisymmetric
equilibrium and $\xi$ is a nonzero Euclidean Killing field. By
Lemma~\ref{lem:setting-killing-affine}, $\xi$ is affine and defined on
all of $\R^3$. The identities to be propagated are
\begin{equation}\label{eq:F4-target}
  [\xi,B]=0,\qquad \xi\psi=0 .
\end{equation}

\begin{theorem}[Continuation]\label{thm:F4-continuation}
Let $\xi$ be a nonzero Euclidean Killing field such
that~\eqref{eq:F4-target} holds on a neighbourhood of one regular level
set of $\psi$. Then~\eqref{eq:F4-target} holds on $\Omegab$. Moreover
there are a nonzero antisymmetric matrix $K$ and a point $c$ with
$\xi=\xi_K$, $\xi_K(x)=K(x-c)$, and $(\Omega,B,p)$ is axisymmetric with
respect to the rotations $R_t(x)=c+e^{tK}(x-c)$; in addition
$\psi\circ R_t=\psi$ on $\Omegab$. This is Theorem~\ref{thm:C}.
\end{theorem}

The proof uses only the smoothness of the data. No assumption is made
on analyticity, on the sign of $p'$ (no division by $p'$ or $C'$
occurs), on the rotational transform (no irrationality or other
arithmetic condition is used), on the zero set of $C=B\cdot u$, or on
the number of flux surfaces on which $|B|$ is constant.

If $u$ is a Killing field on a connected neighbourhood $\mathcal U$ of
$\gamma$, Theorem~\ref{thm:F4-continuation} applies to the Killing field
on $\R^3$ that extends $u|_{\mathcal U}$
(Lemma~\ref{lem:setting-killing-affine}): this field is nonzero, it
satisfies~\eqref{eq:F4-target} on $\mathcal U$ because $[u,B]=0$ and
$u\psi=0$ (Lemma~\ref{lem:setting-identities}), and, by
Proposition~\ref{prop:axis}(e), $\mathcal U$ contains
$\{|\psi-\psi_0|<\delta\}$ for some $\delta>0$, where $\psi_0$
is the value of $\psi$ on $\gamma$, hence a neighbourhood of a regular
level set.

We call a set $\psi^{-1}(I_0)$, where $I_0$ is an open interval contained
in the open interval between $\psi_0$ and $\psi_\partial$, a
\emph{shell}; by Proposition~\ref{prop:axis}(a) every value in $I_0$ is
a regular value of $\psi$, and the shell is a union of regular flux
surfaces. If $\bar I_0$ is a compact interval contained in the open
interval between $\psi_0$ and $\psi_\partial$, we call
$\psi^{-1}(\bar I_0)$ a \emph{closed shell}. The \emph{boundary surfaces}
of a shell $\psi^{-1}(I_0)$ are the level sets $\{\psi=r\}$ with $r$ an
endpoint of $I_0$ that lies strictly between $\psi_0$ and $\psi_\partial$.

The mechanism of the proof is as follows. Section~\ref{sec:F3} proves
unique continuation for the system satisfied by $W=\xi-u$ across
surfaces transverse to $B$ or to $B\times\nabla H$; it shows that $u=\xi$
propagates across every flux surface on which $C\neq0$ and $|B|$ is not
constant. On the remaining surfaces we work instead with the defects of
the identities~\eqref{eq:F4-target}. In Sections~\ref{sec:F4-coordinates}--\ref{sec:F4-estimate} we
write each regular flux surface as a torus with angle coordinates in
which $B$ and $u$ have constant coefficients. The defect $[\xi,B]$ of
the first identity, corrected by a multiple of $B$, is a vector field
$z$ that satisfies a div--curl system whose right-hand side contains $z$
and the defect $f=\xi\psi$ of the second identity but no derivative of
$f$; Fourier analysis on each torus then bounds $f$ by $z$, up to a
factor $1/d(r)$, where $d(r)\ge0$ is a quantity defined on each torus
from the total pressure $H$. Sections~\ref{sec:F4-isodynamic}--\ref{sec:F4-Czero}
treat the three possible types of a boundary surface of a shell on which
\eqref{eq:F4-target} is known: flux surfaces on which $|B|$ is constant
(isodynamic surfaces), flux surfaces on which $|B|$ is not constant and
$C\neq0$, and flux surfaces on which $|B|$ is not constant and $C=0$. On
surfaces of the second type Corollary~\ref{cor:F3-crossing}(b) applies
(Lemma~\ref{lem:F4-direction}(c)).
On surfaces of the first and the third type we show that $d(r)$ vanishes
at most to first order, and Section~\ref{sec:F4-carleman} proves, by a
Carleman estimate for the div--curl operator, that this suffices for
unique continuation. The conclusion is drawn in
Section~\ref{sec:F4-global}.

\subsection{The Killing equation constrained by the field: transversal continuation}\label{sec:F3}

\parhead{Local notation for this subsection} In
Lemmas~\ref{lem:F3-transversal}--\ref{lem:F3-flow}, $B$ is any smooth
nowhere-vanishing vector field on an open set of $\R^3$, and
\[
  a=\nabla_BB,\qquad E=B\times a .
\]
We consider vector fields $W$ satisfying
\begin{equation}\label{eq:F3-system}
  \divg W=0,\qquad (DW+DW^{\T})B=0 .
\end{equation}
Constants denoted by $\Lambda$ depend on $B$ and its derivatives on a
fixed ball, on a positive lower bound for $|E|$ there (in
Lemma~\ref{lem:F3-transversal}), and on the surface $\Sigma$ and the
transverse field $X$ of Lemmas~\ref{lem:F3-transversal}
and~\ref{lem:F3-field}; they do not depend on the parameters $M$,
$\tau$ and $\delta$ introduced in the proof of
Lemma~\ref{lem:F3-transversal}. We write
$\|g\|_\tau=\|e^{\tau\Phi}g\|_{L^2}$ for a weight $\Phi$ fixed there.

\begin{lemma}\label{lem:F3-transversal}
Let $P$ be a point with $E(P)\neq0$, and let $\Sigma$ be a smooth
surface through $P$ such that $E(P)$ or $B(P)$ is transverse to $\Sigma$.
If a solution $W$ of~\eqref{eq:F3-system} vanishes on the part of a
neighbourhood of $P$ lying on one side of $\Sigma$, then $W$ vanishes on
a neighbourhood of $P$.
\end{lemma}

\begin{proof}
\emph{Step 1: the system.} Put $q_1=B\cdot W$, $q_2=a\cdot W$,
$q_3=E\cdot W$. Near $P$ the vectors $B,a,E$ form a basis, so
$W=Y_1q_1+Y_2q_2+|E|^{-2}E\,q_3$ with smooth vector fields $Y_1,Y_2$, and
$(q_1,q_2,q_3)$ and $W$ determine each other by smooth invertible
matrices. The second equation of~\eqref{eq:F3-system} says
$\nabla_BW=-(DW)^{\T}B=-\nabla q_1+(DB)^{\T}W$; its inner product with
$B$ gives $Bq_1=q_2$. Taking the divergence of the first identity and
using $\divg W=0$,
\begin{equation}\label{eq:F3-Laplace}
  \Delta q_1=(\Delta B)\cdot W+(\partial_iB_j)(\partial_iW_j-\partial_jW_i)
  =(\Delta B)\cdot W+(\curl B)\cdot(\curl W).
\end{equation}
Moreover $\Delta q_2=\Delta(Bq_1)=B(\Delta q_1)+(\Delta
B)\cdot\nabla q_1+2(\partial_iB_j)\partial_i\partial_jq_1$, and when the
right-hand side of~\eqref{eq:F3-Laplace} is differentiated along $B$
we may use $\nabla_B\partial_iW=\partial_i\nabla_BW-(\partial_iB_j)
\partial_jW$ and the formula for $\nabla_BW$; so no second derivatives
of $W$ other than those of $q_1$ appear. Finally, for $X=E$ the
equation $\divg W=0$, and for $X=B$ the formula for $\nabla_BW$, give
an equation for $Xq_3$ without first derivatives of $q_3$. In total,
with bounded smooth coefficients on a fixed small ball,
\begin{equation}\label{eq:F3-triangular}
\begin{aligned}
  \Delta q_1&=O(\nabla q_1,\nabla q_2,\nabla q_3,q_1,q_2,q_3),\\
  \Delta q_2&=O(\nabla^2q_1,\nabla q_1,\nabla q_2,\nabla q_3,q_1,q_2,q_3),\\
  Xq_3&=O(\nabla q_1,\nabla q_2,q_1,q_2,q_3),
\end{aligned}
\end{equation}
where $O(\cdots)$ is a linear combination of the listed components and
$X\in\{E,B\}$ is the vector transverse to $\Sigma$.

\emph{Step 2: the weight.} Choose Euclidean coordinates
$x=(x',t)\in\R^2\times\R$, obtained from the standard ones by a rigid
motion, with $P=0$, $\partial_t$ normal to $\Sigma$ at $0$, and
$X^t(0)\neq0$.
By Taylor's formula there is $b_0>0$ such that, near $0$, the side of
$\Sigma$ on which $W=0$ contains $\{t<-b_0|x'|^2\}$. Fix $A_0>b_0+1$ and
let
\[
  \Phi(x)=-t-A_0|x'|^2+Mt^2 ,
\]
with a parameter $M\ge1$. On a ball $\mathfrak B_\delta$ of radius
$\delta\ll1/M$ we have $|\nabla\Phi|\le2$, $|\partial_t\Phi|\ge\frac12$
and $|X\Phi|\ge c_X:=\frac12|X^t(0)|$, where $c_X$ does not depend on
$M$. Bounds for the coefficients may be taken on the initial ball;
shrinking the ball does not increase them.

\emph{Step 3: Carleman estimates.} For a function $g$ supported in
$\mathfrak B_\delta$ let
$\mathcal E(g)=\tau^{3/2}\|g\|_\tau+\tau^{1/2}\|\nabla g\|_\tau
+\tau^{-1/2}\|\nabla^2g\|_\tau$. We claim that, with $\Lambda$
independent of $M$ and for $\tau\ge\tau_0(M)$,
\begin{equation}\label{eq:F3-Carleman}
  \sqrt M\,\mathcal E(g)\le\Lambda\|\Delta g\|_\tau,\qquad
  \tau\|g\|_\tau\le\Lambda\|Xg\|_\tau .
\end{equation}
Let $\tilde g=e^{\tau\Phi}g$. Then $e^{\tau\Phi}\Delta g=(\mathcal
S+\mathcal A)\tilde g$ with the symmetric and antisymmetric parts
\[
  \mathcal S=\Delta+\tau^2|\nabla\Phi|^2,\qquad
  \mathcal A=-2\tau\nabla\Phi\cdot\nabla-\tau\Delta\Phi .
\]
Two integrations by parts give, since $\Phi$ is quadratic,
\[
  \|(\mathcal S+\mathcal A)\tilde g\|^2=\|\mathcal S\tilde g\|^2
  +\|\mathcal A\tilde g\|^2+4\tau\int\Phi_{ij}\,\partial_i\tilde g\,\partial_j\tilde g
  +4\tau^3\int\Phi_{ij}\Phi_i\Phi_j\,\tilde g^2 .
\]
As $\nabla^2\Phi=\operatorname{diag}(-2A_0,-2A_0,2M)$, the third term is
at least $-8A_0\tau\|\nabla\tilde g\|^2$, and the fourth is at least
$(2M-32A_0)\tau^3\|\tilde g\|^2$. Using $\|\nabla\tilde g\|^2\le
4\tau^2\|\tilde g\|^2+\|\mathcal S\tilde g\|\,\|\tilde g\|$ and
$8A_0\tau\|\nabla\tilde g\|^2\le32A_0\tau^3\|\tilde
g\|^2+\frac12\|\mathcal S\tilde g\|^2+32A_0^2\tau^2\|\tilde g\|^2$, we get
\[
  \|(\mathcal S+\mathcal A)\tilde g\|^2\ge\tfrac12\|\mathcal S\tilde g\|^2
  +\Lambda_0^{-1}M\tau^3\|\tilde g\|^2
\]
for $M$ large and $\tau\ge\tau_0(M)$, with an absolute constant
$\Lambda_0\ge1$. From
$\|\nabla\tilde g\|^2\le4\tau^2\|\tilde g\|^2+\|\mathcal S\tilde
g\|\,\|\tilde g\|$ and $\|\nabla^2\tilde g\|=\|\Delta\tilde g\|\le
\|\mathcal S\tilde g\|+4\tau^2\|\tilde g\|$ we then obtain, for $\tau\ge
M$, the bound $\sqrt M(\tau^{3/2}\|\tilde g\|+\tau^{1/2}\|\nabla\tilde
g\|+\tau^{-1/2}\|\nabla^2\tilde g\|)\le\Lambda\|(\mathcal S+\mathcal
A)\tilde g\|$. Returning to $g=e^{-\tau\Phi}\tilde g$ produces lower-order
terms; the largest new one comes from the Hessian of the weight and is
at most $\Lambda\sqrt M\tau^{-1/2}\tau M\|\tilde g\|=\Lambda(M/\tau)\sqrt
M\tau^{3/2}\|\tilde g\|$, which is admissible for $\tau\ge M$. This
proves the first inequality. For the second, take the inner product of
$e^{\tau\Phi}Xg=X\tilde g-\tau(X\Phi)\tilde g$ with $\tilde g$: since
$X\Phi$ has a fixed sign with $|X\Phi|\ge c_X$ and
$\int(X\tilde g)\tilde g=-\frac12\int(\divg X)\tilde g^2$, we get
$\tau c_X\|\tilde g\|^2\le\|e^{\tau\Phi}Xg\|\,\|\tilde g\|+\Lambda\|\tilde
g\|^2$.

\emph{Step 4: absorption.} Let $\chi$ be a cut-off equal to $1$ on
$\mathfrak B_{\delta/2}$ and $0$ outside $\mathfrak B_\delta$, multiply $q_1,q_2,q_3$ by
$\chi$ and keep the same letters. Let $\varepsilon_\chi$ be the sum of
the weighted norms of the resulting error terms in~\eqref{eq:F3-triangular},
including the first derivatives of the error in the transport equation.
Put $\mathcal N(q_3)=\|\nabla q_3\|_\tau+\tau\|q_3\|_\tau$. Applying the
second inequality of~\eqref{eq:F3-Carleman} to $q_3$ and to $\partial_i
q_3$, and using that $[\partial_i,X]$ is of first order,
\[
  \tau\|\nabla q_3\|_\tau\le\Lambda\bigl(\tau^{1/2}(\mathcal E(q_1)+\mathcal E(q_2))
  +\|\nabla q_3\|_\tau+\|q_3\|_\tau+\varepsilon_\chi\bigr),
\]
and similarly for $\tau\|q_3\|_\tau$ with $\tau^{-1/2}$ in place of
$\tau^{1/2}$. Hence $\mathcal N(q_3)\le\Lambda\tau^{-1/2}(\mathcal
E(q_1)+\mathcal E(q_2))+\Lambda\varepsilon_\chi$. The first inequality
of~\eqref{eq:F3-Carleman} and~\eqref{eq:F3-triangular} then give
\[
  \sqrt M\,\mathcal E(q_1)\le\Lambda\tau^{-1/2}\bigl(\mathcal E(q_1)
  +\mathcal E(q_2)\bigr)+\Lambda\varepsilon_\chi,\qquad
  \sqrt M\,\mathcal E(q_2)\le\Lambda\tau^{1/2}\mathcal E(q_1)
  +\Lambda\tau^{-1/2}\mathcal E(q_2)+\Lambda\varepsilon_\chi .
\]
Multiply the first inequality by $\tau^{1/2}$ and add the second. Since
$\Lambda$ does not depend on $M$, we may first choose $M$ with
$\sqrt M\ge4\Lambda$ and then $\tau$ large, and absorb:
$\sqrt\tau\,\mathcal E(q_1)+\mathcal E(q_2)\le\Lambda\sqrt\tau\,
\varepsilon_\chi$, and $\mathcal N(q_3)\le\Lambda\varepsilon_\chi$.

\emph{Step 5: conclusion.} If $\delta$ is small, then $\Phi<0$ on
$(\{t\ge-b_0|x'|^2\}\cap\overline{\mathfrak B_\delta})\setminus\{0\}$: for $t\ge0$
this follows from $Mt<1$, and for $-b_0|x'|^2\le t<0$ from
$\Phi\le-|x'|^2(A_0-b_0-Mb_0^2|x'|^2)$. The error terms vanish on the
side where $W=0$, so they are supported in the compact set
$\{t\ge-b_0|x'|^2\}\cap(\overline{\mathfrak B_\delta}\setminus \mathfrak B_{\delta/2})$, on
which $\Phi\le-2\epsilon_0$ for some $\epsilon_0>0$. Thus
$\varepsilon_\chi\le\Lambda_\chi e^{-2\tau\epsilon_0}$, and the previous
step gives $\|q_i\|_{L^2(\{\Phi>-\epsilon_0\}\cap \mathfrak B_{\delta/2})}\le
\Lambda_\chi\tau^{1/2}e^{-\tau\epsilon_0}\to0$ as $\tau\to\infty$. Hence
$W=0$ on the neighbourhood $\{\Phi>-\epsilon_0\}\cap \mathfrak B_{\delta/2}$ of
$P$.
\end{proof}

\begin{lemma}\label{lem:F3-field}
Lemma~\ref{lem:F3-transversal} remains true without the assumption
$E(P)\neq0$, provided $B(P)$ is transverse to $\Sigma$.
\end{lemma}

\begin{proof}
Keep $q_1=B\cdot W$ and take all three components of $W$ as transported
unknowns: $\nabla_BW=-\nabla q_1+(DB)^{\T}W$ together
with~\eqref{eq:F3-Laplace} is a system of the same triangular type. The
argument of Steps~2--5 with $X=B$ gives
$\mathcal N(W)\le\Lambda\tau^{-1/2}\mathcal E(q_1)+\Lambda\varepsilon_\chi$
and $\sqrt M\,\mathcal E(q_1)\le\Lambda\mathcal N(W)+\Lambda\varepsilon_\chi$,
and the unknown terms are absorbed directly.
\end{proof}

\begin{lemma}\label{lem:F3-flow}
Let $W$ solve~\eqref{eq:F3-system} on an open set $\mathcal O$, and let
$\mathcal Z\subset\mathcal O$ be the interior of the zero set of $W$.
Then $\mathcal Z$ is invariant under the local flow of $B$.
\end{lemma}

\begin{proof}
Take a flow box with coordinates $(s,y)\in(-s_2,s_2)\times\{|y|<d_0\}$
in which $B=\partial_s$, and suppose that $\{s=0,\ |y|\le d\}\subset
\mathcal Z$ for some $d<d_0$. We show that $(s_0,0)\notin\operatorname{supp}W$
for $0<s_0<s_2$. Suppose the contrary, pick $s_1\in(s_0,s_2)$ and
$L>0$ with $Ld^2>s_1$, and minimise $s+L|y|^2$ over the compact set
$\operatorname{supp}W\cap\{0\le s\le s_1,\ |y|\le d\}$, which contains
$(s_0,0)$. The minimum $m_0\le s_0$ is attained at a point $x_1$. By
compactness a neighbourhood of $\{s=0,|y|\le d\}$ lies in $\mathcal Z$,
and $s+L|y|^2>s_0$ on $\{|y|=d\}\cup\{s=s_1\}$; so $x_1$ is an interior
point with $s>0$. Near $x_1$, $W=0$ on $\{s+L|y|^2<m_0\}$, and the
surface $\{s+L|y|^2=m_0\}$ is transverse to $B$ because
$B(s+L|y|^2)=1$. Lemma~\ref{lem:F3-field} gives $W=0$ near $x_1$, a
contradiction. The case $s_0<0$ is the same, and covering an orbit
segment by flow boxes proves the claim.
\end{proof}

We now return to the quasisymmetric equilibrium. By
Lemma~\ref{lem:setting-identities}(i), $a=\nabla_BB=\nabla H$, so
$E=B\times\nabla H$.

\begin{corollary}\label{cor:F3-crossing}
Let $\xi$ be a Euclidean Killing field and $W=\xi-u$.
\begin{enumerate}[label=\textup{(\alph*)}]
\item $W$ satisfies~\eqref{eq:F3-system} on $\Omegab$, and
  $E\psi=-C\,BH$.
\item Let $\Sigma$ be a regular flux surface on which $C\neq0$ and $|B|$
  is not constant. If $W=0$ on $\{x:\psi_\Sigma-\delta<\psi(x)<\psi_\Sigma\}$
  or on $\{x:\psi_\Sigma<\psi(x)<\psi_\Sigma+\delta\}$ for some
  $\delta>0$, where $\psi_\Sigma$ is the value of $\psi$ on $\Sigma$,
  then $W=0$ on a neighbourhood of $\Sigma$.
\item Consequently, if on every flux surface of a shell
  $\psi^{-1}(I_0)$ we have $C\neq0$ and $|B|$ is not constant, and
  $u=\xi$ on a neighbourhood of one flux surface of the shell, then
  $u=\xi$ on the whole shell.
\end{enumerate}
\end{corollary}

\begin{proof}
(a) Killing fields are divergence free, so $\divg W=-\divg u=0$ by
Lemma~\ref{lem:setting-identities}(iii). Since $(\Lie_ug_{\mathrm
E})_{ij}=\partial_iu_j+\partial_ju_i$, where $g_{\mathrm E}$ is the
Euclidean metric, the vector $(Du+Du^{\T})B$ is the dual of the
$1$-form $(\Lie_ug_{\mathrm E})(B,\cdot)=\Lie_uB^\flat-([u,B])^\flat$,
which vanishes by Lemma~\ref{lem:setting-identities}(ii),(iii); so
$(Du+Du^{\T})B=0$, while $D\xi+D\xi^{\T}=0$. Next, using
$(X\times Y)\cdot(X\times Y')=|X|^2\,Y\cdot Y'-(X\cdot Y)(X\cdot Y')$,
\[
  E\psi=(B\times\nabla H)\cdot(B\times u)=\ell^2\,uH-C\,BH=-C\,BH,
\]
because $H$ is basic (Lemma~\ref{lem:setting-basic}). This identity is
verified by certificate~\cert{sec09_10_circular/sec10_continuation}.

(b) Since $u\ell=0$ and $B,u$ span the tangent planes of $\Sigma$, $|B|$
is not constant on $\Sigma$ if and only if $BH=\ell\,B\ell$ does not
vanish identically on $\Sigma$. At a point $P\in\Sigma$ with
$BH(P)\neq0$ we have $E\psi(P)=-C\,BH(P)\neq0$, so $E(P)\neq0$ and $E(P)$
is transverse to $\Sigma$; Lemma~\ref{lem:F3-transversal} shows that
$P\in\mathcal Z$, the interior of the zero set of $W$. The vector
fields $B$ and $u$ are tangent to the compact surface $\Sigma$, complete,
commuting and linearly independent there, so the orbits of the
$\R^2$-action they generate are open; as $\Sigma$ is connected
(Proposition~\ref{prop:axis}(a)), the action is transitive. Since
$u(BH)=0$, the function $BH$ is invariant under the flow of $u$. Given
$x\in\Sigma$, choose $x_0\in\Sigma$ with $BH(x_0)\neq0$ and write
$x_0=\phi^B_{t_1}\phi^u_{t_2}(x)$; then $BH(\phi^B_{t_1}(x))=
BH(\phi^u_{-t_2}(x_0))\neq0$, so $\phi^B_{t_1}(x)\in\mathcal Z$, and
$x\in\mathcal Z$ by Lemma~\ref{lem:F3-flow}. Thus $\Sigma\subset\mathcal
Z$, and by compactness $\mathcal Z$ contains a neighbourhood of $\Sigma$.

(c) If $W=0$ on a neighbourhood of a flux surface $\{\psi=r\}$, then
this neighbourhood contains $\{|\psi-r|<\delta\}$ for some $\delta>0$,
by Proposition~\ref{prop:axis}(e). Hence the set $I'$ of $r\in I_0$ such that $W=0$ on a
neighbourhood of $\{\psi=r\}$ is open, and it is nonempty by hypothesis.
Let $I''$ be a connected component of $I'$, and suppose that $I''$ has
an endpoint $r_1\in I_0$. Then $W=0$ on $\psi^{-1}(I'')$, which contains
$\{r_1-\delta<\psi<r_1\}$ or $\{r_1<\psi<r_1+\delta\}$ for some
$\delta>0$, and (b) shows that $W=0$ on a neighbourhood of
$\{\psi=r_1\}$. By the first remark, $I'$ then contains an interval
$(r_1-\delta',r_1+\delta')$, and $I''\cup(r_1-\delta',r_1+\delta')$ is a
connected subset of $I'$ strictly larger than $I''$, a contradiction.
Hence $I''=I_0$, and $W=0$ on the shell.
\end{proof}

Transversality fails exactly on flux surfaces on which $C=0$ or $|B|$ is
constant, because there $E\psi=-C\,BH$ vanishes identically; these
surfaces are treated in Lemmas~\ref{lem:F4-isodynamic}
and~\ref{lem:F4-Czero}, together with Lemma~\ref{lem:F4-carleman}.

\subsection{Flux-surface coordinates}\label{sec:F4-coordinates}

\parhead{Local notation for Sections~\ref{sec:F4-coordinates}--\ref{sec:F4-global}}
On $\Omegab\setminus\gamma$, the union of the regular flux surfaces, we
write $r=\psi$. By Lemma~\ref{lem:setting-identities}(iv),(vi) and
Proposition~\ref{prop:axis}(a) (see the paragraph following
Lemma~\ref{lem:setting-identities}), $p=p(r)$ and $C=C(r)$ are smooth
functions there; primes denote $\dd/\dd r$, and $J=\curl B=-C'B-p'u$
(Lemma~\ref{lem:setting-current}). For a regular value $r_0$ of $\psi$
we write $\Sigma_{r_0}=\{\psi=r_0\}$. The letter $M$ denotes constants
that depend only on a fixed closed shell; it may increase from line to
line.

\begin{lemma}\label{lem:F4-coordinates}
Every regular flux surface $\Sigma_{r_0}$ has a
neighbourhood with coordinates $(r,y^1,y^2)$, $y\in(\R/2\pi\Z)^2$, in
which
\[
  B=\omega_B^i(r)\,\partial_{y^i},\qquad u=\omega_u^i(r)\,\partial_{y^i},
  \qquad \vol=V(r)\,\dd r\wedge\dd y^1\wedge\dd y^2 ,
\]
with smooth frequency vectors $\omega_B(r),\omega_u(r)\in\R^2$ that are
linearly independent and a smooth function $V(r)>0$.
\end{lemma}

\begin{proof}
On a regular flux surface $\Sigma$ the fields $B$ and $u$ are tangent,
complete, commuting and linearly independent, so they generate an action
$(t^1,t^2)\mapsto\phi^B_{t^1}\phi^u_{t^2}$ of $\R^2$ on $\Sigma$, which
is transitive (proof of Corollary~\ref{cor:F3-crossing}(b)). By the
inverse function theorem the orbit map $\R^2\to\Sigma$ of a point is a
local diffeomorphism, so the stabiliser $\Gamma$ of the point is a
discrete subgroup, and $\R^2/\Gamma\cong\Sigma$ is compact. We show
that $\Gamma$ is a lattice. Since $\Gamma$ is discrete, every bounded
set contains only finitely many elements of $\Gamma$ (otherwise
differences of distinct elements would accumulate at $0$). The real span
of $\Gamma$ is $\R^2$: otherwise it is contained in a line $L$, and the
projection $\R^2\to\R^2/L\cong\R$ would induce a continuous map of the
compact space $\R^2/\Gamma$ onto $\R$. Let $\lambda_1$ be a shortest
nonzero element of $\Gamma$; then $\Gamma\cap\R\lambda_1=\Z\lambda_1$,
since an element $a\lambda_1$ with $a\notin\Z$ would give the shorter
nonzero element $(a-\lfloor a\rfloor)\lambda_1$ of $\Gamma$. Translation
by $\lambda_1$ does not change the distance to $\R\lambda_1$, so among
the elements of $\Gamma\setminus\R\lambda_1$ it suffices to consider
those whose orthogonal projection to $\R\lambda_1$ has length at most
$|\lambda_1|/2$ and whose distance to $\R\lambda_1$ is at most that of a
fixed element of $\Gamma\setminus\R\lambda_1$. These form a nonempty
bounded, hence finite, set, so there is $\lambda_2\in\Gamma\setminus
\R\lambda_1$ at minimal distance $d>0$ from $\R\lambda_1$. For
$g\in\Gamma$ the component of $g$ orthogonal to $\lambda_1$ is $a$ times
that of $\lambda_2$ for some $a\in\R$, and $a\in\Z$, since otherwise
$g-\lfloor a\rfloor\lambda_2\in\Gamma\setminus\R\lambda_1$ would have
distance $(a-\lfloor a\rfloor)d<d$ from $\R\lambda_1$. Hence
$g-a\lambda_2\in\Gamma\cap\R\lambda_1=\Z\lambda_1$, and
$\Gamma=\Z\lambda_1\oplus\Z\lambda_2$. Replacing $\lambda_2$ by
$-\lambda_2$ if necessary, we assume $\det(\lambda_1,\lambda_2)>0$.

Choose a smooth curve $x(r)$ crossing the surfaces near $\Sigma_{r_0}$,
with $\psi(x(r))=r$. The equations
$\phi^B_{\lambda^1}\phi^u_{\lambda^2}(x(r))=x(r)$, written in a chart
around $x(r_0)$ adapted to $\psi$, are two equations for
$\lambda=(\lambda^1,\lambda^2)$ whose derivative in $\lambda$ is
invertible; by the implicit function theorem the basis
$\lambda_1,\lambda_2$ of $\Gamma$ at $r_0$ extends to smooth periods
$\lambda_1(r),\lambda_2(r)$. The map
\[
  (r,y)\longmapsto\phi^B_{t^1}\phi^u_{t^2}\bigl(x(r)\bigr),\qquad
  t=(t^1,t^2)=\frac{y^1\lambda_1(r)+y^2\lambda_2(r)}{2\pi},
\]
is $2\pi$-periodic in $y^1,y^2$ and a local diffeomorphism. It is
injective on a thin shell: otherwise there are pairs
$(r_k,y_k)\neq(r_k,y'_k)$ with the same image and $r_k\to r_0$; passing
to limits, injectivity on $\Sigma_{r_0}$ forces $\lim y_k=\lim y'_k$,
contradicting local injectivity. For each $r$ the image of
$\{r\}\times(\R/2\pi\Z)^2$ is open and compact in the connected surface
$\Sigma_r$, hence equal to it. In these coordinates
$\partial_{y^i}=(2\pi)^{-1}(\lambda_i^1B+\lambda_i^2u)$, which gives the
form of $B$ and $u$; more precisely, the matrix with rows
$\omega_B(r),\omega_u(r)$ is $2\pi$ times the inverse of the matrix with
rows $\lambda_1(r),\lambda_2(r)$, so that
$\det(\omega_B,\omega_u)=4\pi^2/\det(\lambda_1(r),\lambda_2(r))$.
Finally, with $T=\partial_r$, we have
$\vol(T,B,u)=T\cdot(B\times u)=T\psi=1$, so $V\det(\omega_B,\omega_u)=1$.
Hence $V=\det(\lambda_1(r),\lambda_2(r))/(4\pi^2)$. This function
depends only on $r$ and does not vanish; it is positive at $r_0$, and $r$
ranges over an interval, so $V>0$.
\end{proof}

We call a closed shell \emph{narrow} if it is contained in a
neighbourhood of a regular flux surface on which coordinates as in
Lemma~\ref{lem:F4-coordinates} exist; every closed shell is a finite
union of narrow closed shells. The coordinates are used only on narrow
closed shells, and the identities to be propagated do not depend on the
choice of the lattice basis. We put
\[
  T=\partial_r,\qquad R_T=B\cdot T,\qquad k=\frac{BH}{\ell^2},\qquad
  m=TH-R_Tk,\qquad h=\frac{p'}{\ell^2},
\]
and write $[T,B]=\eta(r)B+\vartheta(r)u$; the coefficients depend only
on $r$ because $[T,B]=\omega_B'(r)\cdot\partial_y$.

\begin{lemma}\label{lem:F4-first-integrals}
The functions $k$, $m$ and $h$ are first integrals of $u$, that is,
$uk=um=uh=0$.
\end{lemma}

\begin{proof}
For $h$ and $k$ this follows from $u\psi=u\ell=0$ and $u(BH)=B(uH)=0$
(Lemma~\ref{lem:setting-basic}). For $m$, expand $H$ on each surface in
Fourier series, $H=\sum_n\hat H_n(r)e^{\iu n\cdot y}$. Since $uH=0$,
$(\omega_u(r)\cdot n)\hat H_n(r)=0$ for all $r$ and $n$; on the open set
where $\hat H_n\neq0$ this forces $\omega_u\cdot n\equiv0$ and hence
$\omega_u'\cdot n=0$. Therefore $[T,u]H=\omega_u'\cdot\partial_yH=0$ and
$u(TH)=T(uH)-[T,u]H=0$. It remains to show $k\,uR_T=0$. If $k\equiv0$
on the surface there is nothing to prove. Otherwise $H$ is not constant
on the surface, so $\hat H_n\neq0$ for some $n\neq0$ and $r$ near the
given value; then $\omega_u\cdot n=\omega_u'\cdot n=0$, so $\omega_u'$ is
parallel to $\omega_u$ and $[T,u]=\varsigma\,u$ with a constant
$\varsigma$ on the surface. Since $\Lie_uB^\flat=0$,
$uR_T=B^\flat([u,T])=-\varsigma\,C$ is constant on the surface; as a
$u$-derivative of a function on the torus it has mean zero, so $uR_T=0$.
\end{proof}

\subsection{A div--curl system without first-order source}\label{sec:F4-divcurl}

Let $\xi$ be a Euclidean Killing field. We introduce
\[
  f=\xi r,\qquad v=[\xi,B],\qquad w=[\xi,u],\qquad z=v+hf\,B,\qquad
  G=z\cdot B ,
\]
and decompose $z=z^TT+z^BB+z^uu$; thus $z^T=z\cdot\nabla r$. The
identities~\eqref{eq:F4-target} hold on an open set if and only if $z=0$
and $f=0$ there.

\begin{lemma}\label{lem:F4-divcurl}
On $\Omegab\setminus\gamma$,
\begin{gather}
  G=\xi H,\qquad Bf=-z^T,\label{eq:F4-G}\\
  \ell^2w=(C'f-u\cdot z)B-B\times\nabla f+Cz+(p'f-G)u,\label{eq:F4-w}\\
  \divg z=-2khf-hz^T,\qquad
  |\curl z|+|\divg z|\le M\bigl(|z|+|f|\bigr),\label{eq:F4-divcurl}
\end{gather}
where in the last inequality $M$ depends on the closed shell on which it
is used.
\end{lemma}

\begin{proof}
Since $\xi$ is a Killing field, $B\cdot(D\xi)B=0$, so $v\cdot B=
\tfrac12\xi(\ell^2)$; with $hf\ell^2=p'\xi\psi=\xi p$ this gives $G=\xi H$.
The flow of $\xi$ consists of orientation-preserving isometries, so
$\Lie_\xi$ commutes with $\nabla$, $\times$, $\cdot$, $\divg$ and
$\curl$, and acts on vector fields as $[\xi,\cdot]$. Applying $\Lie_\xi$
to $B\times u=\nabla r$ and to $B\cdot u=C(r)$ gives
\[
  \nabla f=v\times u+B\times w,\qquad B\cdot w=C'f-u\cdot v .
\]
Taking $B\times$ of the first identity gives
\[
  B\times\nabla f=Cv-(B\cdot v)\,u+(C'f-u\cdot v)\,B-\ell^2w ,
\]
and substituting $v=z-hfB$, for which $B\cdot v=G-p'f$ and $u\cdot
v=u\cdot z-Chf$, gives~\eqref{eq:F4-w}. Moreover
$Bf=\xi(B\psi)-v\psi=-z\cdot\nabla r=-z^T$, because $B\psi=0$ and
$B\cdot\nabla r=0$. Next,
$\divg v=\xi(\divg B)-B(\divg\xi)=0$ and $Bh=-2kh$ (because
$B(\ell^2)=2BH$), so $\divg z=B(hf)=-2khf-hz^T$. Applying $\Lie_\xi$ to
$J=-C'B-p'u$ gives
\[
  \curl z=-C'v-p'w-C''f\,B-p''f\,u+h\,\nabla f\times B+f\,\nabla h\times B
  +hf\,J .
\]
By~\eqref{eq:F4-w}, the term $-p'w$ contains $(p'/\ell^2)B\times\nabla
f=h\,B\times\nabla f$, which cancels $h\,\nabla f\times B$; no other term
contains $\nabla f$. The remaining terms are linear combinations of $z$
and $f$ with coefficients that are bounded on every closed shell, since
$v=z-hfB$ and $G=z\cdot B$; this gives~\eqref{eq:F4-divcurl}.
Certificate~\cert{sec09_10_circular/sec10_continuation} verifies
that~\eqref{eq:F4-w}, with $G=z\cdot B$ and $Bf=-z^T$, satisfies both
identities obtained above by applying $\Lie_\xi$ to $B\times u=\nabla r$
and $B\cdot u=C(r)$, and that the coefficient of every first derivative
of $f$ in the expression for $\curl z$ vanishes identically.
\end{proof}

We also need the equation obtained from $uH=0$. Since $\vol(T,B,u)=1$,
the dual basis of $(T,B,u)$ is $(B\times u,u\times T,T\times B)$, so
$\nabla H=(TH)\,B\times u+(BH)\,u\times T$ and
\[
  \frac{E}{\ell^2}=\frac{C}{\ell^2}(TH)\,B-m\,u-Ck\,T,\qquad
  E=B\times\nabla H .
\]
Applying $\Lie_\xi$ to $uH=0$ gives $wH+uG=0$, since $\Lie_\xi H=\xi
H=G$ by~\eqref{eq:F4-G}. By~\eqref{eq:F4-w},
\[
  \ell^2wH=(C'f-u\cdot z)\,BH-(B\times\nabla f)\cdot\nabla H
  +C\,z\cdot\nabla H+(p'f-G)\,uH ,
\]
and we evaluate the four terms. First, $(C'f-u\cdot z)\,BH=\ell^2k\,
(C'f-u\cdot z)$, since $BH=\ell^2k$. Second, $-(B\times\nabla
f)\cdot\nabla H=\nabla f\cdot E=Ef$, and by the expression for $E$
and~\eqref{eq:F4-G},
\[
  Ef=C(TH)\,Bf-\ell^2m\,uf-\ell^2Ck\,Tf=-C(TH)\,z^T-\ell^2m\,uf
  -\ell^2Ck\,Tf .
\]
Third, $C\,z\cdot\nabla H=C(TH)\,z^T+C\ell^2k\,z^B$, since
$z=z^TT+z^BB+z^uu$ and $uH=0$. Fourth, $(p'f-G)\,uH=0$. The terms
$C(TH)z^T$ cancel, and
\[
  wH=k\,(C'f-u\cdot z)-m\,uf-Ck\,Tf+Ck\,z^B .
\]
Hence $wH+uG=0$ becomes
$m\,uf+k\,(C\,Tf-C'f)=uG+k\,(Cz^B-u\cdot z)$. We put
\[
  q=C\,(Tf+hf)-C'f ;
\]
since $Ck\,Tf-kC'f=kq-Ckh\,f$, we obtain
\begin{equation}\label{eq:F4-key}
  m\,uf+kq-Ckh\,f=uG+k\,(Cz^B-u\cdot z).
\end{equation}
The key property of $q$ is that its $B$-derivative contains no normal
derivative of $f$. Since $C$ and $C'$ depend only on $r$,
$Bq=C\,B(Tf)+C\,B(hf)-C'\,Bf$. Here $B(Tf)=T(Bf)-[T,B]f=-Tz^T+\eta
z^T-\vartheta\,uf$ by~\eqref{eq:F4-G}, $B(hf)=\divg z=-2khf-hz^T$
by~\eqref{eq:F4-divcurl}, and $-C'Bf=C'z^T$; this gives the first line
of~\eqref{eq:F4-Bq} below. In the coordinates of
Lemma~\ref{lem:F4-coordinates},
$\divg z=Tz^T+(V'/V)z^T+Bz^B+uz^u$, because $\divg T=V'/V$ and
$\divg B=\divg u=0$; substituting the resulting expression for $Tz^T$
gives the second line:
\begin{equation}\label{eq:F4-Bq}
\begin{aligned}
  Bq&=-C\,Tz^T+C\eta\,z^T-C\vartheta\,uf-2Ckh\,f-Ch\,z^T+C'z^T\\
    &=-C\vartheta\,uf+C\,Bz^B+C\,uz^u+\bigl(CV'/V+C\eta+C'\bigr)z^T .
\end{aligned}
\end{equation}
The coefficient $-C\vartheta$ of $uf$ depends only on $r$.
Certificate~\cert{sec09_10_circular/sec10_continuation} verifies the
expression for $E/\ell^2$, the formula for $wH$ obtained above, and the
passage from the first to the second line of~\eqref{eq:F4-Bq}.

\subsection{A quantitative estimate on flux surfaces}\label{sec:F4-estimate}

On each surface $\Sigma_r$ we use the probability measure
$\dd y/(2\pi)^2$; $\|\cdot\|$ and $\ang{\cdot,\cdot}$ denote the
corresponding norm and (complex) inner product on $\Sigma_r$, and
$\hat g(n)$ the Fourier coefficients. We put
\[
  d(r)=\inf_{a\in\R}\|m-a\,k\| .
\]
We use the standard facts that the Fourier series of a smooth function
on $(\R/2\pi\Z)^2$ converges absolutely together with all derivatives,
that a function with vanishing Fourier coefficients is zero, and
Parseval's identity.

\begin{lemma}\label{lem:F4-mean}
For every regular value $r$, $f=\xi r$ has mean zero on $\Sigma_r$.
\end{lemma}

\begin{proof}
Write $\xi=\xi_{(0)}+\xi_{(1)}$, where $\xi_{(0)}$ is constant and
$\xi_{(1)}(x)=K_1x$ is linear with $K_1$ antisymmetric. The field
$\Xi=\frac12\,\xi_{(0)}\times x+\frac13\,\xi_{(1)}(x)\times x$ satisfies
$\curl\Xi=\xi$, since $\curl(a\times x)=2a$ for constant $a$ and
$\curl(K_1x\times x)=3K_1x$. Let $X(y)$ parametrise $\Sigma_r$ and
$X_i=\partial_{y^i}X$. Then $X_1\times X_2=V\nabla r$, so
\[
  V(r)\,f=\xi\cdot(X_1\times X_2)=\partial_1(\Xi\cdot X_2)-\partial_2(\Xi\cdot X_1),
\]
which has integral zero over the torus. Since $V(r)$ is constant on
$\Sigma_r$, $f$ has mean zero.
\end{proof}

\begin{lemma}\label{lem:F4-estimate}
On every narrow closed shell of regular flux surfaces,
\begin{equation}\label{eq:F4-estimate}
  d(r)\,\|f\|\le M\,\|z\|\qquad\text{on each }\Sigma_r .
\end{equation}
\end{lemma}

\begin{proof}
Fix $\epsilon>0$ so small that $\max(|\omega_B\cdot n|,|\omega_u\cdot
n|)\ge4\epsilon$ for all $n\in\Z^2\setminus\{0\}$ and all $r$ in the
shell; this is possible because the matrix with rows $\omega_B,\omega_u$
is uniformly invertible. Let $\Pi_0$ be the projection onto the
frequencies $n$ with $|\omega_B\cdot n|\le\epsilon$ (the \emph{low
frequencies}), $\Pi_1=1-\Pi_0$ the projection onto the remaining
frequencies (the \emph{high $B$-frequencies}), and write
$g^{(0)}=\Pi_0g$, $g^{(1)}=\Pi_1g$. Let $\Lambda_u$ be the Fourier
multiplier $(1+(\omega_u\cdot n)^2)^{1/2}$, that is,
$\Lambda_u=(1-u^2)^{1/2}$. These operators act on each fixed surface;
they are never differentiated in $r$.

\emph{Step 1: high $B$-frequencies.} Since $B$ acts as the multiplier
$\iu\,\omega_B\cdot n$, the inverse $B^{-1}$ on the range of $\Pi_1$ has
norm at most $\epsilon^{-1}$. By~\eqref{eq:F4-G} and~\eqref{eq:F4-Bq},
\begin{equation}\label{eq:F4-high}
  \|f^{(1)}\|\le\epsilon^{-1}\|z^T\|\le M\|z\|,\qquad
  \|\Lambda_u^{-1}q^{(1)}\|\le M\bigl(\|f^{(1)}\|+\|z\|\bigr)\le M\|z\| ;
\end{equation}
for the first estimate we apply $B^{-1}\Pi_1$ to $Bf=-z^T$, and for the
second we apply $\Lambda_u^{-1}B^{-1}\Pi_1$ to~\eqref{eq:F4-Bq}, using
that $\Lambda_u^{-1}u$ and $B^{-1}B$ are bounded, that $C$ and the
coefficient of $z^T$ are constant on the surface, that the components
$z^T,z^B,z^u$ are bounded by $M|z|$, and that $-C\vartheta$ is constant
on the surface, so that the term $uf$ contributes only $uf^{(1)}$.

\emph{Step 2: first integrals.} A first integral $g$ of $u$ has Fourier
support in $\{\omega_u\cdot n=0\}$, so multiplication by $g$ commutes
with $\Lambda_u$. Applying $\Lambda_u^{-1}$ to~\eqref{eq:F4-key}, using
Lemma~\ref{lem:F4-first-integrals} and~\eqref{eq:F4-high}, we get
\[
  \bigl\|\Lambda_u^{-1}\bigl(m\,uf^{(0)}+kq^{(0)}-Ckh\,f^{(0)}\bigr)\bigr\|
  \le M\|z\| .
\]
For distinct low frequencies $n\neq n'$ and first integrals $g,g'$, the
functions $e^{\iu n\cdot y}g$ and $e^{\iu n'\cdot y}g'$ are orthogonal:
otherwise $\omega_u\cdot(n-n')=0$ while $|\omega_B\cdot(n-n')|\le2\epsilon$,
contradicting the choice of $\epsilon$. Hence the square of the
left-hand side equals
\[
  \sum_{|\omega_B\cdot n|\le\epsilon}\frac{\bigl\|\bigl(\iu(\omega_u\cdot n)\,m
  -Ckh\bigr)\hat f(n)+k\,\hat q(n)\bigr\|^2}{1+(\omega_u\cdot n)^2},
\]
where $\hat f(n),\hat q(n)$ are numbers and the norm is that of a
function on $\Sigma_r$.

\emph{Step 3: lower bound.} In each term project orthogonally onto the
orthogonal complement of the complex line spanned by the real function
$k$ (the identity if $k\equiv0$). This removes $k\hat q(n)$. Since $m$,
$k$, $h$ are real, the projections of $m$ and $kh$ are real, so the
cross term between $\iu(\omega_u\cdot n)m$ and $-Ckh$ has zero real part.
The distance from $m$ to $\C k$ equals $d(r)$. Hence each term is at
least $(\omega_u\cdot n)^2(1+(\omega_u\cdot n)^2)^{-1}d(r)^2|\hat f(n)|^2$.
For $n\neq0$ with $|\omega_B\cdot n|\le\epsilon$ we have
$|\omega_u\cdot n|\ge4\epsilon$, and $\hat f(0)=0$ by
Lemma~\ref{lem:F4-mean}. Therefore $d(r)\|f^{(0)}\|\le M\|z\|$ by
Parseval's identity, and with~\eqref{eq:F4-high} and $d(r)\le\|m\|\le M$
we obtain~\eqref{eq:F4-estimate}; no arithmetic condition on
$\omega_B$ and $\omega_u$ has been used.
\end{proof}

\parhead{Boundary surfaces} In
Sections~\ref{sec:F4-isodynamic}--\ref{sec:F4-carleman}, $r_0$ is a value
strictly between $\psi_0$ and $\psi_\partial$, and we say
that~\eqref{eq:F4-target}
\emph{holds on one side of $\Sigma_{r_0}$} if it holds on
$\{r_0-\delta<\psi<r_0\}$ or on $\{r_0<\psi<r_0+\delta\}$ for some
$\delta>0$; this set is called the \emph{known side}. Then $z$ and $f$
vanish on the known side, hence to infinite order on $\Sigma_{r_0}$. The
hypothesis of the unique continuation result,
Lemma~\ref{lem:F4-carleman}, is the lower bound
\begin{equation}\label{eq:F4-lower}
  d(r)\ge\frac{|r-r_0|}{M}\qquad\text{for }|r-r_0|<\delta'
\end{equation}
for some constants $M$ and $\delta'>0$.

\subsection{Isodynamic surfaces}\label{sec:F4-isodynamic}

\begin{lemma}\label{lem:F4-isodynamic}
Let $\Sigma_{r_0}$ be a regular flux surface on which $|B|$ is constant,
that is, $k\equiv0$ on $\Sigma_{r_0}$. Then $d(r)$ is bounded below by a
positive constant for $r$ near $r_0$; in particular~\eqref{eq:F4-lower}
holds.
\end{lemma}

\begin{proof}
Since $uH=0$ and $BH=\ell^2k=0$ on $\Sigma_{r_0}$, $H$ is constant on
$\Sigma_{r_0}$, and $m=TH$ there. The function $m$ does not vanish
identically on $\Sigma_{r_0}$: otherwise $\nabla H=(TH)B\times u+(BH)u
\times T=0$ there, so $\nabla_BB=0$ on $\Sigma_{r_0}$ and every orbit of
$B$ on $\Sigma_{r_0}$ would be a straight line traversed with constant
nonzero speed, which is impossible on a compact surface.

\emph{Case 1: $m$ is a nonzero constant on $\Sigma_{r_0}$.} On every
surface, $k=\frac12B\log\ell^2$ has mean zero, because $B$ has constant
coefficients in $y$. Hence $d(r)\ge|\ang{m-ak,1}|=\bigl|\int
m\,\dd y/(2\pi)^2\bigr|$ for every $a\in\R$, and the right-hand side
tends to $|m(r_0)|>0$ as $r\to r_0$.

\emph{Case 2: $m$ is not constant on $\Sigma_{r_0}$.} By
Lemma~\ref{lem:F4-first-integrals}, $um=0$; since $m$ is not constant on
$\Sigma_{r_0}$, $Bm\not\equiv0$ there. On $\Sigma_{r_0}$ the functions
$k=BH/\ell^2$ and $Bk$ vanish and $\ell^2$ is constant; moreover
$B(TH)=B(m+R_Tk)=Bm$ and $[T,B]H=\eta BH+\vartheta uH=0$ there. Hence
\[
  Tk=\frac{T(BH)}{\ell^2}=\frac{B(TH)+[T,B]H}{\ell^2}=\frac{Bm}{\ell^2}
  \qquad\text{on }\Sigma_{r_0}.
\]
Thus $k=(r-r_0)\tilde k$ with $\tilde k\to\tilde k_0=Bm/\ell^2\not\equiv0$
uniformly as $r\to r_0$, and $\ang{m,\tilde k_0}=\frac1{2\ell^2}\int
B(m^2)\,\dd y/(2\pi)^2=0$ on $\Sigma_{r_0}$. For $r\neq r_0$,
$d(r)^2=\|m\|^2-\ang{m,\tilde k}^2/\|\tilde k\|^2\to\|m(r_0)\|^2>0$, and
$d(r_0)=\|m(r_0)\|$.
\end{proof}

\subsection{Non-isodynamic surfaces on which \texorpdfstring{$C\neq0$}{C is nonzero}}\label{sec:F4-direction}

\begin{lemma}\label{lem:F4-direction}
Suppose that~\eqref{eq:F4-target} holds on one side of $\Sigma_{r_0}$
and that $|B|$ is not constant on $\Sigma_{r_0}$.
\begin{enumerate}[label=\textup{(\alph*)}]
\item There are a nonzero antisymmetric matrix $K$ and a point $c$ with
  $\xi=\xi_K$.
\item There is a smooth nowhere-vanishing function $\alpha(r)$, defined
  for $r$ near $r_0$, such that $u=\alpha(r)\,\xi$ on the known side and
  on $\Sigma_{r_0}$, and $(B\cdot\xi)\,\dd\alpha=0$ there; in particular
  $\xi\neq0$ there.
\item If moreover $C(r_0)\neq0$, then~\eqref{eq:F4-target} holds on a
  neighbourhood of $\Sigma_{r_0}$.
\end{enumerate}
\end{lemma}

\begin{proof}
(a) On the known side $\xi$ is tangent to the compact surfaces
$\Sigma_r$, so all its orbits starting there are bounded, and
Lemma~\ref{lem:setting-killing-affine} gives $\xi=\xi_K$ with $K\neq0$.

(b) Since $k$ depends continuously on $r$, $k\not\equiv0$ on every
surface of the known side close to $\Sigma_{r_0}$; we shrink the known
side accordingly. There $z=0$, so $\xi H=G=0$. At a point where $BH\neq0$,
write $\xi=a_1B+a_2u$ with numbers $a_1,a_2$ (as $\xi\psi=0$); then
$0=\xi H=a_1BH$, so $\xi=a_2u$ is parallel to $u$. Because
$[B,\xi]=[B,u]=0$, the flow of $B$ maps $\xi$ and $u$ to themselves, so
a relation $\xi=\beta u$ with a fixed number $\beta$ that holds at one
point holds along the whole orbit of $B$ through it. As in the proof
of Corollary~\ref{cor:F3-crossing}(b), every point of a surface of the
known side is reached by the flow of $B$ from a point where $BH\neq0$.
Hence $\xi=\beta u$ on these surfaces, with a function $\beta$
satisfying $B\beta=0$ (from $[B,\beta u]=0$) and $u\beta=\divg(\beta u)=
\divg\xi=0$. Thus $\beta=\beta(r)$, smooth, and $\beta\neq0$ on each
surface, since a nonzero rotation field vanishes only on a line and the
surfaces are tori. By continuity $\xi=\beta(r_0)u$ on $\Sigma_{r_0}$, and
$\beta(r_0)\neq0$ for the same reason: otherwise $\xi_K$ would vanish on
the torus $\Sigma_{r_0}$, whereas it vanishes only on the line $c+\ker
K$. As $u\neq0$ off $\gamma$, $\xi\neq0$ on the known side and on
$\Sigma_{r_0}$.
Put $\alpha=1/\beta$. To extend $\alpha$ smoothly to both sides, choose
a smooth curve $x(r)$ crossing the surfaces with $\xi(x(r))\neq0$ and set
$\alpha(r)=u(x(r))\cdot\xi(x(r))/|\xi(x(r))|^2$; this agrees with $1/\beta$
on the known side; the identity $u=\alpha\xi$ is not used on the other
side.
Finally, on the known side $\Lie_\xi B^\flat=([\xi,B])^\flat=0$ because
$\xi$ is a Killing field, so
\[
  0=\Lie_uB^\flat=\Lie_{\alpha\xi}B^\flat=(B\cdot\xi)\,\dd\alpha .
\]

(c) Since $B\cdot\xi=C/\alpha$ and $C(r_0)\neq0$, (b) shows that
$\dd\alpha=0$ on the known side near $\Sigma_{r_0}$, so
$\alpha\equiv\alpha(r_0)$ there. The field $W=\alpha(r_0)\xi-u$ is the
difference of the Killing field $\alpha(r_0)\xi$ and $u$; by
Corollary~\ref{cor:F3-crossing}(a) it satisfies~\eqref{eq:F3-system} on
both sides of $\Sigma_{r_0}$, and it vanishes on the known side. Since
$C(r_0)\neq0$ and $|B|$ is not constant on $\Sigma_{r_0}$,
Corollary~\ref{cor:F3-crossing}(b) gives $W=0$ on a neighbourhood of
$\Sigma_{r_0}$. There $\xi=u/\alpha(r_0)$, so $[\xi,B]=0$ and $\xi\psi=0$.
\end{proof}

Only the constant $\alpha(r_0)$ of the boundary surface enters the proof
of~(c), so it is irrelevant whether the proportionality factors on two
separated intervals of non-isodynamic surfaces agree. The constant is
needed because the field $\alpha(r)\xi$ with non-constant $\alpha$ does
not satisfy~\eqref{eq:F3-system} in general.

\subsection{Surfaces on which \texorpdfstring{$C=0$}{C=0}}\label{sec:F4-Czero}

\begin{lemma}\label{lem:F4-Czero}
Suppose that~\eqref{eq:F4-target} holds on one side of $\Sigma_{r_0}$,
that $|B|$ is not constant on $\Sigma_{r_0}$, and that $C(r_0)=0$. Then
\eqref{eq:F4-lower} holds on both sides of $r_0$.
\end{lemma}

\begin{proof}
\emph{Step 1: reduction to first-order information.} Since $k\not\equiv0$
near $r_0$, the function $c_1(r)=\ang{m,k}/\|k\|^2$ is smooth and
$d(r)=\|m-c_1k\|$. Write $m-c_1k=g_0(y)+(r-r_0)g_1(y)+O((r-r_0)^2)$
uniformly. If $g_0\not\equiv0$, then $d$ is bounded below near $r_0$; if
$g_0\equiv0$ and $g_1\not\equiv0$, then $d(r)\ge\frac12\|g_1\||r-r_0|$.
So, assuming that~\eqref{eq:F4-lower} fails, $m-c_1k$ vanishes on
$\Sigma_{r_0}$ together with all its first derivatives (the tangential
ones because $g_0\equiv0$). We derive a contradiction using only the
known side and $\Sigma_{r_0}$.

\emph{Step 2: meridional geometry.} By Lemma~\ref{lem:F4-direction}(a),(b),
$\xi$ is a rotation field and $u=\alpha(r)\xi$ on the known side and on
$\Sigma_{r_0}$. Choose cylindrical coordinates $(\varrho,\varphi)$ (and
a height) about the axis $c+\ker K$ of $\xi$ and normalise
$\xi=\varrho\,e_\varphi$; this changes~\eqref{eq:F4-target} and $\alpha$
only by constant factors. By Lemma~\ref{lem:F4-direction}(b),
$\varrho>0$ on the known side and on $\Sigma_{r_0}$. Each surface
$\Sigma_r$ there is invariant under the rotations generated by $\xi$,
since $\xi$ is tangent to it, and the rotations act freely on it. Since
$e_\varphi$ is tangent to $\Sigma_r$ and transverse to the half-plane
$\{\varphi=\varphi_0\}$, the intersection of $\Sigma_r$ with this
half-plane is transverse; each orbit of the rotations meets the
half-plane exactly once, and $\Sigma_r$ is connected
(Proposition~\ref{prop:axis}(a)), so the intersection is a single smooth
closed curve, diffeomorphic to the orbit space $\Sigma_r/S^1$. We call
it the \emph{meridional curve} of $\Sigma_r$. Let $\mathbf t$ be its unit tangent in the direction of the
meridional projection of $B$, $\mathbf n=\mathbf t\times e_\varphi$,
$\lambda$ the arclength along $\mathbf t$, and $\varkappa$ the curvature
of the meridional curve: $\partial_\lambda\mathbf t=\varkappa\mathbf n$,
$\partial_\lambda\mathbf n=-\varkappa\mathbf t$. Since $u=\alpha\varrho\,
e_\varphi$ and $B\times u=\nabla r\neq0$,
\[
  B=\zeta\,\mathbf t+\frac{I_\varphi(r)}{\varrho}\,e_\varphi,\qquad
  \zeta>0,\qquad I_\varphi=\frac C\alpha,\qquad
  \nabla r=\alpha\varrho\zeta\,\mathbf n .
\]
Put $\varpi=1/(\varrho\zeta)$, $Y=\varpi\,\mathbf n$ and $T_\perp=Y/\alpha$.
Then $T_\perp r=1$ and $B\cdot T_\perp=0$, so $T=T_\perp+s_BB+s_uu$
with smooth $s_B,s_u$, and
\[
  m=TH-R_Tk=T_\perp H-Cs_u\,k,\qquad
  YH-\alpha(c_1+Cs_u)\,k=\alpha\,(m-c_1k).
\]
All geometric quantities are computed on the known side and extended to
$\Sigma_{r_0}$ by continuity; $\zeta$ is the length of the meridional
projection of $B$, which also determines $\mathbf t$ and $\mathbf n$
smoothly. By Step~1 the right-hand side of the last identity vanishes on
$\Sigma_{r_0}$ with its first derivatives. Since $C(r_0)=0$, the number
$L_0=\alpha(r_0)c_1(r_0)$ satisfies $\alpha(c_1+Cs_u)=L_0$ on
$\Sigma_{r_0}$. Let $D_0=Y\bigl(\alpha(c_1+Cs_u)\bigr)|_{\Sigma_{r_0}}$;
this is a smooth function on $\Sigma_{r_0}$ which in general depends on
the azimuth $\varphi$, while $L_0$ is a constant. On $\Sigma_{r_0}$ we
obtain
\begin{equation}\label{eq:F4-meridian}
  YH=L_0\,k,\qquad Y(YH)-L_0\,Yk=D_0\,k .
\end{equation}

\emph{Step 3: the equations on the meridional curve of $\Sigma_{r_0}$.}
In a meridional half-plane, $[Y,\mathbf t]$ is tangent to the meridional
curves, because $Yr=\alpha(r)$ and $\mathbf tr=0$. With
$\nabla_{\mathbf t}Y=\varpi_\lambda\mathbf n-\varpi\varkappa\mathbf t$
this gives $\nabla_Y\mathbf t=\varpi_\lambda\mathbf n$ and
\[
  [Y,\partial_\lambda]=\varpi\varkappa\,\partial_\lambda,\qquad
  Y\varkappa=\varpi_{\lambda\lambda}+\varpi\varkappa^2 ,
\]
the second by differentiating $\nabla_{\mathbf t}\mathbf t=\varkappa
\mathbf n$ along $Y$.

Next we compute $YH$ and $k$. Since $[\xi,B]=0$ on the known side, $B$
is invariant under the rotations generated by $\xi$; hence so are
$\mathbf t$ and $\mathbf n$, and $\zeta$, $\ell$, $\varrho$ and
$I_\varphi$ do not depend on $\varphi$. The half-plane
$\{\varphi=\varphi_0\}$ contains
$\mathbf t$ and $\mathbf n$, and $e_\varphi$ is constant on it; hence
$\nabla_{\mathbf t}\mathbf t=\partial_\lambda\mathbf t=\varkappa\mathbf n$
and $\nabla_{\mathbf t}e_\varphi=0$. Since $\mathbf t$ has no
$e_\varphi$-component and its components along $e_\varrho$ and along the
axis do not depend on $\varphi$, and since $\partial_\varphi
e_\varrho=e_\varphi$ and $\partial_\varphi e_\varphi=-e_\varrho$, we
have $\nabla_{e_\varphi}\mathbf t=\varrho^{-1}\partial_\varphi\mathbf
t=\varrho^{-1}(\mathbf t\cdot e_\varrho)\,e_\varphi$ and
$\nabla_{e_\varphi}e_\varphi=-\varrho^{-1}e_\varrho$. Expanding
$\nabla_BB$ for $B=\zeta\,\mathbf t+(I_\varphi/\varrho)\,e_\varphi$ with
these formulas gives
\[
  \nabla_BB=\zeta\,(\mathbf t\zeta)\,\mathbf t+\zeta^2\varkappa\,\mathbf n
  +\Bigl(\zeta\,\mathbf t\Bigl(\frac{I_\varphi}{\varrho}\Bigr)
  +\frac{I_\varphi\zeta}{\varrho^2}\,\mathbf t\cdot e_\varrho\Bigr)e_\varphi
  -\frac{I_\varphi^2}{\varrho^3}\,e_\varrho ,
\]
so $\mathbf n\cdot\nabla_BB=\zeta^2\varkappa-\varrho^{-3}I_\varphi^2\,
\mathbf n\cdot e_\varrho$. As $\nabla H=\nabla_BB$ and $Y=\varpi\,\mathbf
n$, we have $YH=\varpi\,\mathbf n\cdot\nabla_BB$. Since $Bp=0$ and $\ell$
does not depend on $\varphi$, $k=BH/\ell^2=B(\ell^2)/(2\ell^2)=\zeta\,
\partial_\lambda(\ell^2)/(2\ell^2)$. Thus
\[
  YH=\frac{\zeta\varkappa}{\varrho}-\frac{I_\varphi^2\,(\mathbf n\cdot e_\varrho)}{\varrho^4\zeta},
  \qquad k=\frac{\zeta\,\partial_\lambda(\ell^2)}{2\ell^2}.
\]
As $I_\varphi$ is constant on the meridional curve and
$\ell^2=\zeta^2+I_\varphi^2/\varrho^2$, we have
\[
  k-\zeta_\lambda=\frac{I_\varphi^2}{2\ell^2}\Bigl(\zeta\,
  \partial_\lambda\bigl(\varrho^{-2}\bigr)-2\varrho^{-2}\zeta_\lambda\Bigr).
\]
Hence $YH$ and $k$ differ from $\zeta\varkappa/\varrho$ and $\zeta_\lambda$, respectively,
by $I_\varphi^2$ times smooth functions. Since $I_\varphi=C/\alpha$
vanishes on $\Sigma_{r_0}$, so do $I_\varphi^2$ and $Y(I_\varphi^2)$;
hence in~\eqref{eq:F4-meridian} we may replace $YH$ by
$\zeta\varkappa/\varrho$ and $k$ by $\zeta_\lambda$, also
under one application of $Y$. From $H=p+\ell^2/2$ and $Yr=\alpha$ we
get, on $\Sigma_{r_0}$,
\[
  Y\zeta=\frac\varkappa\varrho-\frac{P_0}{\zeta},\qquad P_0=\alpha(r_0)\,p'(r_0)
  \quad(\text{a constant}).
\]
Using $Y\varrho=\varpi\,\mathbf n\cdot e_\varrho$ and $Y\zeta_\lambda=
\partial_\lambda(Y\zeta)+\varpi\varkappa\zeta_\lambda$, the two
equations~\eqref{eq:F4-meridian} become, along the meridional curve of
$\Sigma_{r_0}$ in a fixed half-plane,
\begin{gather}
  \varkappa=L_0\,\varrho\,\zeta_\lambda/\zeta,\label{eq:F4-meridian-a}\\
  \frac{(\varkappa/\varrho-P_0/\zeta)\varkappa+\zeta(\varpi_{\lambda\lambda}
  +\varpi\varkappa^2)}{\varrho}-\frac{\zeta\varkappa\varpi\,(\mathbf n\cdot
  e_\varrho)}{\varrho^2}-L_0\Bigl(\partial_\lambda\Bigl(\frac\varkappa\varrho
  -\frac{P_0}{\zeta}\Bigr)+\varpi\varkappa\zeta_\lambda\Bigr)
  =D_0\,\zeta_\lambda .\label{eq:F4-meridian-b}
\end{gather}

\emph{Step 4: an ordinary differential equation.} By
\eqref{eq:F4-meridian-a} and $\varpi=1/(\varrho\zeta)$, the coefficient
of $\zeta_{\lambda\lambda}$ in~\eqref{eq:F4-meridian-b} is
$-(\varrho^{-2}+L_0^2)/\zeta\neq0$, and all other terms depend smoothly
on $\varrho,\mathbf t,\mathbf n,\zeta,\zeta_\lambda$ and on the given
function $D_0(\lambda)$; here $\varrho_{\lambda\lambda}=\varkappa\,(\mathbf
n\cdot e_\varrho)$ was used. Together with
\[
  \varrho_\lambda=\mathbf t\cdot e_\varrho,\qquad \partial_\lambda\mathbf t
  =\varkappa\mathbf n,\qquad \partial_\lambda\mathbf n=-\varkappa\mathbf t,
\]
where $e_\varrho$ is a fixed vector in the half-plane,
\eqref{eq:F4-meridian-a}--\eqref{eq:F4-meridian-b} form a first-order
system for $(\varrho,\mathbf t,\mathbf n,\zeta,\zeta_\lambda)$ whose
right-hand side is locally Lipschitz for $\varrho,\zeta>0$. At a point
where $\zeta$ attains its maximum on the closed curve,
$\zeta_\lambda=0$, hence $\varkappa=0$, and~\eqref{eq:F4-meridian-b}
reduces to
\[
  -\bigl(\varrho^{-2}+L_0^2\bigr)\frac{\zeta_{\lambda\lambda}}{\zeta}
  +\frac{2\varrho_\lambda^2}{\varrho^4}=0 .
\]
As $\zeta_{\lambda\lambda}\le0$ there, both terms vanish:
$\varrho_\lambda=0$ and $\zeta_{\lambda\lambda}=0$. With these initial
values, the functions $\varrho,\mathbf t,\mathbf n,\zeta$ constant and
$\zeta_\lambda=0$ solve the system, whatever $D_0(\lambda)$ is. By
uniqueness, $\mathbf t$ is constant along the whole meridional curve,
which is impossible for a closed curve. Hence~\eqref{eq:F4-lower} holds.
Certificate~\cert{sec09_10_circular/sec10_continuation} verifies that,
after the substitution of~\eqref{eq:F4-meridian-a}, the coefficient of
$\zeta_{\lambda\lambda}$ in~\eqref{eq:F4-meridian-b} is
$-(\varrho^{-2}+L_0^2)/\zeta$, that~\eqref{eq:F4-meridian-b} reduces
to the displayed equation where $\zeta_\lambda=0$, and that the
constant functions with $\zeta_\lambda=0$ solve it.
\end{proof}

\subsection{Unique continuation for the div--curl system}\label{sec:F4-carleman}

\begin{lemma}\label{lem:F4-carleman}
Suppose that the identities~\eqref{eq:F4-target} hold on one side of
$\Sigma_{r_0}$ and that $d$ satisfies the lower
bound~\eqref{eq:F4-lower}. Then~\eqref{eq:F4-target} holds on a
neighbourhood of $\Sigma_{r_0}$.
\end{lemma}

\begin{proof}
\emph{Step 1: a differential inequality.} Let $s=\pm(r-r_0)$, with the
sign chosen so that $s>0$ on the side to be reached. By
\eqref{eq:F4-divcurl}, \eqref{eq:F4-estimate} and~\eqref{eq:F4-lower},
on each surface with $0<s<\delta$,
\begin{equation}\label{eq:F4-percurl}
  \|\curl z\|+\|\divg z\|\le M\bigl(\|z\|+\|f\|\bigr)\le M s^{-1}\|z\| ,
\end{equation}
and $z$ vanishes to infinite order at $s=0$.

\emph{Step 2: a Carleman estimate.} For a scalar function $g$ and a
vector field $X$ let
\[
  \mathcal D(g,X)=\bigl(-\divg X,\ \nabla g+\curl X\bigr).
\]
Then
$\mathcal D=\sum_jc_j\partial_{x_j}$ with constant antisymmetric
$4\times4$ matrices satisfying $c_jc_i+c_ic_j=-2\delta_{ij}\mathbf 1$,
where $\mathbf 1$ is the $4\times4$ identity matrix; hence
$\|\mathcal D\mathcal V\|_2=\|\nabla\mathcal V\|_2$ for compactly
supported four-component functions $\mathcal V$, where $\|\cdot\|_2$ is
the Euclidean $L^2$-norm. Let $n_s=\nabla s$, $c(n_s)=n_s^jc_j$, and
\[
  Q=-|n_s|^{-2}c(n_s)\,\mathcal D=\partial_n+\mathcal T,\qquad
  \partial_n=|n_s|^{-2}\,n_s\cdot\nabla .
\]
Then $\partial_ns=1$, the first-order coefficients of $\mathcal T$ are
antisymmetric matrices, and $[\mathcal T,s]=0$. Hence the formal
adjoints are $\partial_n^*=-\partial_n+b_1$ and $\mathcal T^*=\mathcal
T+b_2$ with smooth zero-order coefficients $b_1,b_2$; moreover
$|\mathcal D\mathcal V|\le M|Q\mathcal V|$, because
$c(n_s)^2=-|n_s|^2\mathbf 1$ gives $\mathcal D\mathcal V=c(n_s)\,Q\mathcal
V$. Certificate~\cert{sec09_10_circular/sec10_continuation} verifies the
relations $c_jc_i+c_ic_j=-2\delta_{ij}\mathbf 1$, the antisymmetry of
the $c_j$ and of the first-order coefficients of $\mathcal T$, and the
identity $[\mathcal T,s]=0$. All coefficients and their first
derivatives are bounded on the shell $\{0<s<\delta\}$, uniformly when
$\delta$ decreases.

We claim: if $\delta$ is small, then for $\tau\ge1$ and every smooth
$\mathcal V$ with compact support in $\{0<s<\delta\}$,
\begin{equation}\label{eq:F4-carleman}
  \sqrt\tau\,\|s^{-\tau-1}\mathcal V\|_2\le M\|s^{-\tau}\mathcal D\mathcal V\|_2 .
\end{equation}
Let $\mathcal W=s^{-\tau}\mathcal V$, so that $s^{-\tau}Q\mathcal
V=(\partial_n+\mathcal M)\mathcal W$ with $\mathcal M=\mathcal T+\tau/s$.
Integration by parts gives
\[
  \|s^{-\tau}Q\mathcal V\|_2^2=\|\partial_n\mathcal W\|_2^2
  +\|\mathcal M\mathcal W\|_2^2+\tau\|\mathcal W/s\|_2^2
  +\bigl\langle\mathcal W,\bigl([\mathcal T,\partial_n]+b_1\mathcal M
  +b_2\partial_n\bigr)\mathcal W\bigr\rangle,
\]
since $[\tau/s,\partial_n]=\tau/s^2$. The operator $[\mathcal
T,\partial_n]$ has order at most one, because $\partial_n$ has scalar
coefficients. We use
\[
  \|\nabla\mathcal W\|_2\le M\|Q\mathcal W\|_2\le M\bigl(\|\partial_n
  \mathcal W\|_2+\|\mathcal M\mathcal W\|_2+\tau\|\mathcal W/s\|_2\bigr)
\]
and $\|\mathcal W\|_2\le\delta\|\mathcal W/s\|_2$; then the last term is
at most
\[
  M\delta\,\|\mathcal W/s\|_2\bigl(\|\partial_n\mathcal W\|_2
  +\|\mathcal M\mathcal W\|_2+\tau\|\mathcal W/s\|_2\bigr)
  \le\tfrac12\bigl(\|\partial_n\mathcal W\|_2^2+\|\mathcal M\mathcal W\|_2^2\bigr)
  +M'(\delta^2+\delta\tau)\|\mathcal W/s\|_2^2 .
\]
For $\delta$ small and $\tau\ge1$ this is absorbed, and
$\|s^{-\tau}Q\mathcal V\|_2^2\ge\frac12\tau\|\mathcal W/s\|_2^2$. Since
$\|\mathcal W/s\|_2=\|s^{-\tau-1}\mathcal V\|_2$ and $|Q\mathcal V|\le
M|\mathcal D\mathcal V|$, this gives~\eqref{eq:F4-carleman}.

\emph{Step 3: conclusion.} Let $\chi(s)$ equal $1$ for $s<\delta/2$ and
$0$ for $s>3\delta/4$, and let $\mathcal V=(0,\chi z)$. To
apply~\eqref{eq:F4-carleman} we also cut off at $s<\varepsilon$ and let
$\varepsilon\downarrow0$: since $z=O(s^n)$ uniformly for every $n$, the
error from the inner cut-off is $O(\varepsilon^{n-\tau-1/2})$, which tends
to $0$ for $n>\tau+\frac12$. In flux coordinates the Euclidean volume
is $V(r)\,\dd r\,\dd y$; squaring~\eqref{eq:F4-percurl}, multiplying by
$s^{-2\tau}\chi^2$ and integrating, we get from~\eqref{eq:F4-carleman}
\[
  \sqrt\tau\,\|s^{-\tau-1}\chi z\|_2\le M\|s^{-\tau-1}\chi z\|_2
  +M_\chi(\delta/2)^{-\tau},
\]
where the last term comes from $\chi'$. For $\sqrt\tau\ge2M$ the first
term on the right is absorbed, and on $\{s<\delta/4\}$ we obtain
$\|z\|_{L^2(\{s<\delta/4\})}\le2M_\chi\tau^{-1/2}(\delta/4)^{\tau+1}
(\delta/2)^{-\tau}\to0$ as $\tau\to\infty$. Hence $z=0$ on
$\{0<s<\delta/4\}$. By~\eqref{eq:F4-estimate} and~\eqref{eq:F4-lower},
$f=0$ there, and then $v=z-hfB=0$. Thus~\eqref{eq:F4-target} holds on a
neighbourhood of $\Sigma_{r_0}$.
\end{proof}

\subsection{Conclusion}\label{sec:F4-global}

\begin{lemma}\label{lem:F4-axisymmetry}
Let $\xi$ be a nonzero Euclidean Killing field such
that~\eqref{eq:F4-target} holds on $\Omegab$. Then $\xi=\xi_K$ with a
nonzero antisymmetric matrix $K$ and a point $c$, and the rotations
$R_t(x)=c+e^{tK}(x-c)$ satisfy, for all $t\in\R$,
\[
  R_t(\Omega)=\Omega,\qquad \psi\circ R_t=\psi,\qquad p\circ R_t=p,\qquad
  B(R_t(x))=e^{tK}B(x)\quad(x\in\Omegab).
\]
\end{lemma}

\begin{proof}
Since $\xi\psi=0$, $\xi$ is tangent to every regular level set of $\psi$
and to $\partial\Omega=\{\psi=\psi_\partial\}$, on which $\dd\psi\neq0$
(Proposition~\ref{prop:axis}(a)). These are compact surfaces, so the flow
of $\xi$, which is defined for all times because $\xi$ is affine, maps
each of them onto itself; in particular the orbits of $\xi$ starting in
the open set $\Omega\setminus\gamma$ are bounded, and
Lemma~\ref{lem:setting-killing-affine} gives $\xi=\xi_K$ with $K\neq0$;
hence the flow of $\xi$ is $R_t$. Thus $R_t$ maps $\Omegab\setminus\gamma$ onto itself; since $\gamma$ has
empty interior and $R_t$ is a homeomorphism of $\R^3$, it maps $\Omegab$
onto itself and hence also $\gamma=\Omegab\setminus(\Omegab\setminus
\gamma)$. So every level set of $\psi$ in $\Omegab$ is invariant, which
gives $\psi\circ R_t=\psi$, $R_t(\partial\Omega)=\partial\Omega$ and
$R_t(\Omega)=\Omega$. By \hyp{N2}, $p\circ R_t=p$. Finally, since
$[\xi,B]=(DB)\xi-KB$,
\[
  \frac{\dd}{\dd t}\Bigl(e^{-tK}B(R_t(x))\Bigr)=e^{-tK}[\xi,B](R_t(x))=0 ,
\]
so $B(R_t(x))=e^{tK}B(x)$.
\end{proof}

\begin{proof}[Proof of Theorem~\ref{thm:F4-continuation}]
Let $\psi_0$ be the value of $\psi$ on $\gamma$ and $I$ the open interval
between $\psi_0$ and $\psi_\partial$. By Proposition~\ref{prop:axis}(a),
$\psi^{-1}(I)=\Omegab\setminus(\gamma\cup\partial\Omega)$ consists of the
regular flux surfaces $\Sigma_r$, $r\in I$. If an identity holds on an
open set $\mathcal O\supset\Sigma_r$ with $r\in I\cup\{\psi_\partial\}$,
then it holds on $\{|\psi-r|<\delta\}$ for some $\delta>0$, by
Proposition~\ref{prop:axis}(e) applied to $\mathcal O\cap\Omegab$.

Let $\mathcal J$ be the set of $r\in I$ such that~\eqref{eq:F4-target}
holds on a neighbourhood of $\Sigma_r$. It is open, because the set
$\{|\psi-r|<\delta\}$ is a neighbourhood of $\Sigma_{r'}$ for
$|r'-r|<\delta/2$. It is nonempty: if the level set in the hypothesis is
$\Sigma_{r_*}$ with $r_*\in I$, then $r_*\in\mathcal J$; if it is
$\partial\Omega=\{\psi=\psi_\partial\}$, then by the preceding remark
its neighbourhood contains $\{|\psi-\psi_\partial|<\delta\}$ for some
$\delta>0$, hence a neighbourhood of $\Sigma_{r_*}$ for every $r_*\in I$
with $|r_*-\psi_\partial|<\delta/2$. Let $I'$ be the connected component
of $\mathcal J$ containing such an $r_*$, and suppose that $I'\neq I$. Then $I'$ has an endpoint $r_0\in I$,
and~\eqref{eq:F4-target} holds on one side of $\Sigma_{r_0}$. Exactly one
of the following cases occurs.
\begin{enumerate}[label=\textup{(\roman*)}]
\item $|B|$ is constant on $\Sigma_{r_0}$: Lemma~\ref{lem:F4-isodynamic}
  gives~\eqref{eq:F4-lower}, and Lemma~\ref{lem:F4-carleman} applies.
\item $|B|$ is not constant on $\Sigma_{r_0}$ and $C(r_0)\neq0$:
  Lemma~\ref{lem:F4-direction}(c) applies.
\item $|B|$ is not constant on $\Sigma_{r_0}$ and $C(r_0)=0$:
  Lemma~\ref{lem:F4-Czero} gives~\eqref{eq:F4-lower}, and
  Lemma~\ref{lem:F4-carleman} applies.
\end{enumerate}
In each case~\eqref{eq:F4-target} holds on a neighbourhood of
$\Sigma_{r_0}$, hence on $\{|\psi-r_0|<\delta\}$ for some $\delta>0$. Then
$I'\cup(r_0-\delta,r_0+\delta)$ is a connected subset of $\mathcal J$
strictly larger than $I'$, a contradiction. Hence $I'=I$,
\eqref{eq:F4-target} holds on $\psi^{-1}(I)$, and by continuity on
$\Omegab$. Lemma~\ref{lem:F4-axisymmetry} completes the proof.
\end{proof}

Theorem~\ref{thm:F4-continuation} needs~\eqref{eq:F4-target} only on a
neighbourhood of one entire regular flux surface; in
Section~\ref{sec:proof} this neighbourhood is provided by
Theorem~\ref{thm:F1-local}.

\section{Proof of the main theorem}\label{sec:proof}

In this section we prove Theorems~\ref{thm:A}, \ref{thm:B}
and~\ref{thm:C} by collecting the results of Parts~I and~II, deduce
Theorem~\ref{thm:main} and Corollaries~\ref{cor:nonexistence}
and~\ref{cor:killing}, and prove Corollary~\ref{cor:vacuum}
(Section~\ref{sec:proof-vacuum}). We use Proposition~\ref{prop:axis};
Definition~\ref{def:setting-cases} and Theorems~\ref{thm:degenerate},
\ref{thm:mixed-circle} and~\ref{thm:nondeg-circle};
Theorem~\ref{thm:F1-local}; and Theorem~\ref{thm:F4-continuation}
together with Lemma~\ref{lem:F4-axisymmetry}.

\begin{proof}[Proof of Theorem~\ref{thm:A}]
Let $(\Omega,B,p,u,\psi,\gamma)$ be a quasisymmetric equilibrium. The
normalisation~\eqref{eq:setting-normalisation} multiplies $B,p,u,\psi$
by nonzero constants and does not change $\gamma$, so we may assume it,
and we choose the adapted coordinates of
Proposition~\ref{prop:coordinates} with the choices~(i) and~(ii) made
there. By Definition~\ref{def:setting-cases}, the axis is either
degenerate, $a_0=0$, or nondegenerate, $a_0\neq0$; in the first case
either $\psi_{xyy}(0,0)=0$ or $\psi_{xyy}(0,0)\neq0$. These three cases
are exhaustive. If $a_0=0$ and $\psi_{xyy}(0,0)=0$, then $\gamma$ is a
round circle by Theorem~\ref{thm:degenerate}; if $a_0=0$ and
$\psi_{xyy}(0,0)\neq0$, by Theorem~\ref{thm:mixed-circle}; and if
$a_0\neq0$, by Theorem~\ref{thm:nondeg-circle}. The complete case
distinction behind these three theorems is listed in
Tables~\ref{tab:roadmap} and~\ref{tab:roadmap2}.
\end{proof}

Theorem~\ref{thm:B} is Theorem~\ref{thm:F1-local}, and
Theorem~\ref{thm:C} is Theorem~\ref{thm:F4-continuation}.

\begin{proof}[Proof of Theorem~\ref{thm:main}]
Let $(\Omega,B,p,u,\psi,\gamma)$ be a quasisymmetric equilibrium. By
Proposition~\ref{prop:axis}(a), $\gamma$ is a smooth closed field line,
it is the level set $\{\psi=\psi_0\}$ of a global extremum $\psi_0$ of
$\psi$, $\Crit\psi=\gamma$, and every level set with value strictly
between $\psi_0$ and the boundary value $\psi_\partial$ is a regular
flux surface.

By Theorem~\ref{thm:A}, $\gamma$ is a round circle; let $c$ be its
centre. By Theorem~\ref{thm:F1-local} there are a nonzero antisymmetric
matrix $K$, whose kernel is orthogonal to the plane of $\gamma$, and an
open neighbourhood $\mathcal U$ of $\gamma$ such that $u=\xi_K$ on
$\mathcal U$, where $\xi_K(x)=K(x-c)$ is defined on all of $\R^3$. Since
$u$ and $\xi_K$ agree on the open set $\mathcal U$, so do their
brackets with $B$ and their derivatives of $\psi$; as $[u,B]=0$ and
$u\psi=0$ (Lemma~\ref{lem:setting-identities}(iii),(iv)), we have
\begin{equation}\label{eq:proof-symmetry}
  [\xi_K,B]=0,\qquad \xi_K\psi=0\qquad\text{on }\mathcal U .
\end{equation}

By Proposition~\ref{prop:axis}(e), every level set of $\psi$ with value
close enough to $\psi_0$ lies in $\mathcal U$. Such a level set with
value strictly between $\psi_0$ and $\psi_\partial$ is a regular flux
surface (Proposition~\ref{prop:axis}(a)), and $\mathcal U$ is a
neighbourhood of it. Hence~\eqref{eq:proof-symmetry}
holds on a neighbourhood of a regular level set of $\psi$, and
Theorem~\ref{thm:F4-continuation}, applied with $\xi=\xi_K$, shows
that~\eqref{eq:proof-symmetry} holds on $\Omegab$. The flow of $\xi_K$
is the group of rotations $R_t(x)=c+e^{tK}(x-c)$, and
Lemma~\ref{lem:F4-axisymmetry}, applied to $\xi=\xi_K$, gives
\begin{equation}\label{eq:proof-axisymmetry}
  R_t(\Omega)=\Omega,\qquad \psi\circ R_t=\psi,\qquad p\circ R_t=p,\qquad
  B(R_t(x))=e^{tK}B(x)\quad(x\in\Omegab)
\end{equation}
for all $t\in\R$. In particular $(\Omega,B,p)$ is axisymmetric in the
sense of Definition~\ref{def:axisymmetry}.
\end{proof}

The identities propagated by Theorem~\ref{thm:F4-continuation} involve
only $\xi_K$, $B$ and $\psi$. No restriction is placed on the number of
isodynamic surfaces, on the zero set of $C=B\cdot u$ or on the intervals
on which $p$ is constant; these enter only through the proof of
Theorem~\ref{thm:F4-continuation} (see the introduction of
Section~\ref{sec:continuation}).

\begin{proof}[Proof of Corollary~\ref{cor:nonexistence}]
This is a restatement of Theorem~\ref{thm:main}.
\end{proof}

\begin{proof}[Proof of Corollary~\ref{cor:killing}]
By Theorem~\ref{thm:A}, $\gamma$ is a round circle. In the proof of
Theorem~\ref{thm:main}, the point $c$ is the centre of $\gamma$ and,
by Theorem~\ref{thm:F1-local}, the kernel of $K$ is orthogonal to the
plane of $\gamma$; so $\gamma$ lies in a plane orthogonal to $\ker K$.
The identities $[\xi_K,B]=0$ and $\xi_K\psi=0$ on $\Omegab$ were shown
there, and $u=\xi_K$ on the open neighbourhood $\mathcal U$ of
$\gamma$. By Proposition~\ref{prop:axis}(a), every point of
$\Omegab\setminus\gamma$ lies on a regular level set of $\psi$. The
function $p$ is constant on this level set by \hyp{N2}, and $\xi_K$ is
tangent to it because $\xi_K\psi=0$; hence $\xi_Kp=0$ on
$\Omegab\setminus\gamma$, and on $\Omegab$ by continuity, since $\gamma$
has empty interior. Finally, $u=\xi_K$ is a Euclidean Killing field
on $\mathcal U$, because $K$ is antisymmetric.
\end{proof}

\subsection{Vacuum fields}\label{sec:proof-vacuum}

In this subsection we prove Corollary~\ref{cor:vacuum}, which asserts
that there is no quasisymmetric equilibrium with $\curl B=0$, or
equivalently that no vacuum field satisfying \hyp{E2} and \hyp{E3}
admits $(u,\psi,\gamma)$ satisfying \hyp{Q1}--\hyp{Q3} and \hyp{N1}.
The two formulations are equivalent. Indeed, if $\curl B=0$, then \hyp{E1}
gives $\nabla p=0$, so $p$ is constant on the connected set $\Omegab$
and \hyp{N2} holds trivially; conversely, a vacuum field satisfying
\hyp{E2} and \hyp{E3}, together with $(u,\psi,\gamma)$ as in the
second formulation and any constant pressure $p$, is a quasisymmetric
equilibrium.

\begin{proof}[Proof of Corollary~\ref{cor:vacuum}]
Suppose that there is a quasisymmetric equilibrium with $\curl B=0$.
By the proof of Theorem~\ref{thm:main} and by
Corollary~\ref{cor:killing}, there are a nonzero antisymmetric matrix
$K$ and the centre $c$ of the round circle $\gamma$ such that
\eqref{eq:proof-axisymmetry} holds, and $\gamma$ lies in a plane
orthogonal to $\ker K$. Choose Cartesian coordinates with $c=0$ whose
third axis, which we call the $z$-axis, is $\ker K$, and let
$(\varrho,\varphi,z)$ be the corresponding cylindrical coordinates, with
unit vectors $e_\varrho,e_\varphi,e_z$; then
$\xi_K=\omega_0\,\partial_\varphi$ for some $\omega_0\neq0$.

\emph{Step 1: the symmetry axis does not meet $\Omegab$.} The circle
$\gamma$ has positive radius, is centred on the $z$-axis and lies in a
plane orthogonal to it, so $\varrho>0$ on $\gamma$. Let
$x_0\in\Omegab\setminus\gamma$ with $\varrho(x_0)=0$. Then $R_tx_0=x_0$,
so by \eqref{eq:proof-axisymmetry} $B(x_0)=e^{tK}B(x_0)$ for all $t$,
that is, $KB(x_0)=0$. Differentiating $\psi\circ R_t=\psi$ at $x_0$ gives
$e^{-tK}\nabla\psi(x_0)=\nabla\psi(x_0)$, since $(e^{tK})^{\T}=e^{-tK}$;
so $K\nabla\psi(x_0)=0$. Thus $B(x_0)$ and $\nabla\psi(x_0)$ both lie in
the line $\ker K$. They are nonzero by \hyp{E3} and \hyp{N1}, and
orthogonal because $B\cdot\nabla\psi=B\cdot(B\times u)=0$ by \hyp{Q2}.
This is impossible. Hence $\varrho>0$ on $\Omegab$.

\emph{Step 2: harmonic fields tangent to the boundary.} By Step~1, the
$1$-form $\dd\varphi$ is smooth and closed on $\Omegab$; its metric dual
$\nabla\varphi=e_\varphi/\varrho$ is divergence free, and it is tangent
to $\partial\Omega$ because $\partial_\varphi=\omega_0^{-1}\xi_K$ is
tangent to $\partial\Omega=\{\psi=\psi_\partial\}$. We claim that every
smooth closed $1$-form $\omega$ on $\Omegab$ is of the form
$a\,\dd\varphi+\dd V$ with $a\in\R$ and $V\in C^\infty(\Omegab)$. Since
$\Omegab$ is a smoothly embedded solid torus, there is a smooth map
$\chi\colon D^2\times\R\to\Omegab$ with $\chi(\zeta,\vartheta+2\pi)=
\chi(\zeta,\vartheta)$ that induces a diffeomorphism
$D^2\times(\R/2\pi\Z)\to\Omegab$. The set $D^2\times\R\subset\R^3$ is
convex and contains the origin, and $\chi^*\omega$ is closed. By the
Poincar\'e lemma, the function
$P_\omega(v)=\int_0^1(\chi^*\omega)_{\tau v}(v)\,\dd\tau$ satisfies
$\dd P_\omega=\chi^*\omega$. Since $\chi^*\omega$ is $2\pi$-periodic in
$\vartheta$, the function
$P_\omega(\zeta,\vartheta+2\pi)-P_\omega(\zeta,\vartheta)$
has zero differential on the connected set $D^2\times\R$, hence is a
constant $\lambda_\omega$, which depends linearly on $\omega$. If
$\lambda_\omega=0$, then $P_\omega$ is $2\pi$-periodic in $\vartheta$ and
descends to a smooth function $V$ on $\Omegab$ with $\dd V=\omega$.
Moreover $\lambda_{\dd\varphi}\neq0$: otherwise $\dd\varphi$ would be
exact on $\Omegab$, but its integral over an orbit of $R_t$ in
$\Omegab$, which is a circle about the $z$-axis, is $\pm2\pi$. The
form $\omega-(\lambda_\omega/\lambda_{\dd\varphi})\,\dd\varphi$ is
closed, and its constant is
$\lambda_\omega-(\lambda_\omega/\lambda_{\dd\varphi})\lambda_{\dd\varphi}=0$
by linearity; so it equals $\dd V$ for a smooth function $V$ on
$\Omegab$. This proves the claim with
$a=\lambda_\omega/\lambda_{\dd\varphi}$.

Since $\curl B=0$, the form $B^\flat$ is closed, so
$B=a\,e_\varphi/\varrho+\nabla V$. As $B$ and $e_\varphi/\varrho$ are
divergence free and tangent to $\partial\Omega$, by \hyp{E1}, \hyp{E2}
and the previous paragraph, we have $\Delta V=0$ in $\Omega$ and
$\partial_\nu V=0$ on $\partial\Omega$. The divergence theorem on the
smooth bounded domain $\Omega$ gives $\int_\Omega|\nabla V|^2
=\int_{\partial\Omega}V\,\partial_\nu V-\int_\Omega V\Delta V=0$. Hence
$\nabla V=0$ and
\[
  B=\frac a\varrho\,e_\varphi\qquad\text{on }\Omegab .
\]

\emph{Step 3: the flux function does not depend on $z$.} By \hyp{E3},
$a\neq0$, and $|B|=|a|/\varrho$. Write $u=u_\varrho e_\varrho+u_\varphi
e_\varphi+u_ze_z$. Condition \hyp{Q1} gives $0=u\cdot\nabla|B|=
-|a|\,u_\varrho/\varrho^2$, so $u_\varrho=0$. Condition \hyp{Q2} gives,
since $e_\varphi\times e_\varrho=-e_z$ and $e_\varphi\times e_z=e_\varrho$,
\[
  \nabla\psi=B\times u=\frac a\varrho\,\bigl(u_z\,e_\varrho-u_\varrho\,e_z\bigr),
\]
so $\partial_z\psi=-a\,u_\varrho/\varrho=0$ on $\Omegab$.

\emph{Step 4: contradiction with \hyp{N1}.} By Step~3 the constant
vector field $e_z$ is tangent to every level set of $\psi$, in
particular to the compact surface $\partial\Omega$, on which
$\dd\psi\neq0$. Hence the integral curves of $e_z$ starting on
$\partial\Omega$ remain in $\partial\Omega$ for all times. But these
integral curves are the straight lines $x+te_z$, which are unbounded.
This contradiction proves the corollary.
\end{proof}

Besides Theorem~\ref{thm:main}, in the form~\eqref{eq:proof-axisymmetry},
and the position of the circular axis given by
Corollary~\ref{cor:killing}, the proof uses only the conditions
$\curl B=0$ and $\divg B=0$, \hyp{E2}, \hyp{E3}, \hyp{Q1}, \hyp{Q2},
\hyp{N1} and elementary facts. Corollary~\ref{cor:vacuum} is deduced
from Theorem~\ref{thm:main}, whose proof does not use it. Force-free
fields with $\curl B\neq0$, that is, fields with $(\curl B)\times B=0$
and constant $p$, and equilibria of non-constant pressure are covered
by Theorem~\ref{thm:main}.

\appendix
\section{General magnetic axes}\label{app:traces}

In this appendix we relax the assumption that the magnetic
axis is a closed curve, that is, a subset of $\R^3$ homeomorphic to a
circle. We allow $\gamma$ to be any continuous image of
a circle, which we call a \emph{closed trace}, and replace the last
requirement of \hyp{N1}, that the regular level sets of $\psi$ be tori
nested around $\gamma$, by the requirement that the regular level sets
of $\psi$ do not meet $\gamma$ (Definition~\ref{def:G1-generalised}).
If $\gamma$ contains no subset homeomorphic to a closed disc (for
instance, if $\gamma$ is the image of a rectifiable map), then $\gamma$ is
a smooth embedded closed field line, and Theorem~\ref{thm:main} applies
(Theorem~\ref{thm:A1-traces}). For
arbitrary continuous images we prove structural statements:
$\gamma$ is the critical set of $\psi$ and the level set of an extremum
(Proposition~\ref{prop:G1-structure}); if $B\cdot u$ vanishes on
$\gamma$, then $u=0$ on $\gamma$ and $\gamma$ has interior points
(Proposition~\ref{prop:G1-vanishing}); otherwise the orbits of $u$ near
$\gamma$ are closed with a common period, and every orbit of $u$ in
$\gamma$ is a closed field line along which the conclusions of
Proposition~\ref{prop:coordinates} hold
(Proposition~\ref{prop:G1-period}). The proofs use only
Lemma~\ref{lem:setting-identities} and the arguments of the proofs of
Propositions~\ref{prop:axis} and~\ref{prop:coordinates}, except that
Theorem~\ref{thm:A1-traces} concludes by applying Theorem~\ref{thm:main}.
The main text does not depend on this appendix.

Besides the notation of Section~\ref{sec:setting}, this appendix uses
letters such as $U$, $Z$, $K$, $D$, $Q$, $S$, $N$, $c$, $e$ and $F$ for
sets, numbers, curves, edges and maps that are introduced where they
occur; they are unrelated to the objects denoted by the same letters in
the main text.

\begin{definition}[Generalised axes]\label{def:G1-generalised}
A \emph{quasisymmetric equilibrium with generalised axis} is a tuple
$(\Omega,B,p,u,\psi,\gamma)$ that satisfies all conditions of
Definition~\ref{def:qs-equilibrium}, except that
\begin{enumerate}[label=\textup{(\roman*)}]
\item $\gamma\subset\Omega$ is only assumed to be the image
  $\eta(S^1)$ of a continuous map $\eta\colon S^1\to\Omega$, and
\item condition \hyp{N1} is replaced by the following condition
  \hyp{N1$'$}: $\psi$ is constant on $\partial\Omega$, $\dd\psi\neq0$ at
  every point of $\Omegab\setminus\gamma$, and every level set of $\psi$
  that contains no critical point of $\psi$ is disjoint from $\gamma$.
\end{enumerate}
\end{definition}

Every quasisymmetric equilibrium is one with generalised axis: a closed
curve is the image of an injective continuous map $S^1\to\Omega$, and
$\gamma=\Crit\psi$ by Proposition~\ref{prop:axis}(a), so a level set of
$\psi$ without critical points does not meet $\gamma$.
We keep the notation~\eqref{eq:setting-notation}, write $\psi_\partial$
for the value of $\psi$ on $\partial\Omega$, and fix a parametrisation
$\eta\colon S^1\to\gamma$.

\subsection{The extremal level set}\label{sec:G1-extremal}

The following lemma is a special case of Sard's theorem. Only functions
of two variables occur, and we include the elementary proof.

\begin{lemma}[Critical values]\label{lem:A1-critical-values}
Let $U\subset\R^3$ be open, let $X$ be a smooth vector field on $U$
without zeros, and let $f\in C^\infty(U)$ satisfy $Xf=0$. If
$Z\subset U$ is compact and $\dd f=0$ on $Z$, then $f(Z)$ has Lebesgue
measure zero. In particular $f(Z)$ contains no open interval, and $f$
is constant on $Z$ if $Z$ is connected.
\end{lemma}

\begin{proof}
\emph{Step 1: reduction to two variables.} Every $q\in Z$ has a flow box
for $X$: a diffeomorphism $\Phi$ from $(-\delta,\delta)\times D$, with
$D\subset\R^2$ an open disc, onto an open neighbourhood of $q$ in $U$,
such that $\Phi_*\partial_t=X$. Since $Xf=0$, we have
$f\circ\Phi(t,\zeta)=g(\zeta)$ for a smooth function $g$ on $D$, and
$\dd f=0$ at $\Phi(t,\zeta)$ if and only if $\dd g(\zeta)=0$. Choose a
closed square $Q\subset D$ with
$q\in\Phi\bigl((-\delta,\delta)\times\interior Q\bigr)$. Finitely many
of these open sets cover $Z$, and $f(Z)$ is contained in the union of
the corresponding sets $g(\Crit g\cap Q)$. It therefore suffices to show
that $g(\Crit g\cap Q)$ has measure zero whenever $g$ is smooth on an
open set $D\subset\R^2$ and $Q\subset D$ is a closed square.

\emph{Step 2: points where the Hessian vanishes.} Let
$Z_2=\{\zeta\in Q:\dd g(\zeta)=0,\ D^2g(\zeta)=0\}$. Divide $Q$ into
$n^2$ closed squares of side $\delta_n=\delta_1/n$, where $\delta_1$ is
the side of $Q$. If one of them, $Q'$, contains a point $\zeta_0\in Z_2$,
then Taylor's formula with third-order remainder gives
$|g(\zeta)-g(\zeta_0)|\le M\delta_n^3$ for $\zeta\in Q'$, where $M$
depends only on $g$ and $Q$. Hence $g(Z_2)$ is covered by at most $n^2$
intervals of length $2M\delta_n^3$, whose total length is $O(1/n)$. So
$g(Z_2)$ has measure zero.

\emph{Step 3: the remaining critical points.} Let $\zeta_0\in Q$ with
$\dd g(\zeta_0)=0$ and $\partial_j\partial_ig(\zeta_0)\neq0$ for some
$i,j$. By the implicit function theorem there is a compact
neighbourhood $V$ of $\zeta_0$ such that $\{\partial_ig=0\}\cap V$ is
the image of a smooth embedded curve $c\colon[0,1]\to D$. Every critical point of
$g$ in $V$ is a point $c(\tau)$ with $(g\circ c)'(\tau)=0$. Divide
$[0,1]$ into $n$ intervals of length $1/n$. On each of them that
contains a zero of $(g\circ c)'$, the second-order remainder shows that
$g\circ c$ varies by $O(n^{-2})$. Hence $g(\Crit g\cap V)$ is covered by
intervals of total length $O(1/n)$, and has measure zero. For each
integer $k\ge1$, the set of critical points in $Q$ at which some second
derivative of $g$ has modulus at least $1/k$ is compact, so it is
covered by finitely many such sets $V$. Thus the critical points in
$Q\setminus Z_2$ are covered by countably many sets $V$, and their
image has measure zero.
\end{proof}

\begin{proposition}[The extremal level set]\label{prop:G1-structure}
Let $(\Omega,B,p,u,\psi,\gamma)$ be a quasisymmetric equilibrium with
generalised axis.
\begin{enumerate}[label=\textup{(\alph*)}]
\item The function $\psi$ is constant on $\gamma$. Its value $\psi_0$
  there is a global extremum of $\psi$ on $\Omegab$, $\psi_0\neq
  \psi_\partial$, and $\gamma=\{\psi=\psi_0\}=\Crit\psi$.
\item $\{\psi=\psi_\partial\}=\partial\Omega$ and $\Omega=\interior
  \Omegab$. Let $r=|\psi-\psi_0|$ and $r_\partial=|\psi_\partial-
  \psi_0|$. For $0<\rho<r_\partial$ the level set $\{r=\rho\}$ is a
  regular level set of $\psi$ diffeomorphic to $\partial\Omega$; in
  particular it is connected. The set $\R^3\setminus\gamma$ is
  path-connected.
\item The identities of Lemma~\ref{lem:setting-identities} hold on
  $\Omegab$. Moreover $\dd p=0$ on $\gamma$, and $C$ is constant on
  $\gamma$. We write $C_0$ for the value of $C$ on $\gamma$.
\end{enumerate}
\end{proposition}

Since $\psi_0$ is a global extremum, $\psi-\psi_0$ does not change sign,
so $r=\pm(\psi-\psi_0)$ is smooth; by (a) and (b), $r^{-1}(0)=\gamma$,
$0\le r\le r_\partial$, and $r^{-1}(r_\partial)=\partial\Omega$.

\begin{proof}
(a) Since $\partial\Omega\neq\emptyset$ and $\dd\psi\neq0$ there, $\psi$
is not constant on $\Omegab$. Hence $\max\psi>\min\psi$, and one of
these two values, $\psi_0$, differs from $\psi_\partial$. The set
$E=\{\psi=\psi_0\}$ is nonempty and disjoint from $\partial\Omega$. It
consists of interior extremum points, so $E\subset\Crit\psi\subset
\gamma$ by \hyp{N1$'$}. The set $\Crit\psi$ is closed in $\Omegab$ and
contained in $\gamma\subset\Omega$, hence a compact subset of $\Omega$.
Since $B\psi=0$ by \hyp{Q2}, Lemma~\ref{lem:A1-critical-values} shows
that $\psi(\Crit\psi)$ has measure zero. If $\psi$ were not constant on
the connected set $\gamma$, then $\psi(\gamma)$ would contain an open
interval avoiding $\psi_\partial$, hence a value
$c\notin\psi(\Crit\psi)$. The level set $\{\psi=c\}$ would contain no
critical point and would meet $\gamma$, contrary to \hyp{N1$'$}. So
$\psi$ is constant on $\gamma$; since $\emptyset\neq E\subset\gamma$,
the constant is $\psi_0$, so $\gamma\subset E$. Hence
$\gamma=E=\Crit\psi$.

(b) Let $\psi_1\neq\psi_0$ be the other global extremum value. A point
of $\interior\Omegab$ at which $\psi=\psi_1$ would be a critical point,
hence would lie in $\gamma$, where $\psi=\psi_0$. So $\psi_1$ is attained
only on $\partial\Omegab\subset\partial\Omega$; thus $\psi_1=\psi_\partial$
and $\{\psi=\psi_\partial\}\cap\interior\Omegab=\emptyset$. Hence
$\partial\Omega\subset\{\psi=\psi_\partial\}\subset\partial\Omegab
\subset\partial\Omega$, all these sets are equal, and
$\Omega=\Omegab\setminus\partial\Omega=\Omegab\setminus\partial\Omegab
=\interior\Omegab$.

The vector field $V=\nabla r/|\nabla r|^2$ is smooth on
$\Omegab\setminus\gamma$, and $Vr=1$; we extend it smoothly across
$\partial\Omega$. Let $0<\rho<r_\partial$. An integral curve of $V$
starting on $\{r=\rho\}$ stays in the compact set
$\{\rho\le r\le r_\partial\}$, on which $V$ is bounded, until it reaches
$\partial\Omega$; since $r$ increases with unit speed, this happens
exactly at time $r_\partial-\rho$. Likewise the integral curves of $-V$
starting on $\partial\Omega$ enter $\Omega$ and reach $\{r=\rho\}$ at
time $r_\partial-\rho$. The two time-$(r_\partial-\rho)$ maps are
mutually inverse diffeomorphisms between $\{r=\rho\}$ and
$\partial\Omega$. The level set $\{r=\rho\}$ is regular because
$\Crit\psi=\gamma$.

The same argument joins every point of $\Omega\setminus\gamma$ to
$\partial\Omega$ by a path in $\Omegab\setminus\gamma$. A point outside
$\Omegab$ is joined to $\partial\Omega$ by a segment towards a point of
$\Omega$, stopped at its first point in $\Omegab$, which lies in
$\partial\Omegab=\partial\Omega$. Since $\partial\Omega$ is a torus, it
is path-connected, and so is $\R^3\setminus\gamma$.

(c) The proof of Lemma~\ref{lem:setting-identities} applies with one
change. In (iv), the identities $up=Bp=0$ and $J\psi=0$ were obtained
on $\Omegab\setminus\gamma$ and extended using that $\gamma$ has empty
interior. Here $\gamma=\{\psi=\psi_0\}$ by (a), and $p$ is constant on
$\gamma$ by \hyp{N2}, so $\dd\psi=\dd p=0$ on $\interior\gamma$ and the
identities hold there as well. They extend to $\partial\gamma$ by
continuity, since the closed set $\partial\gamma=\gamma\setminus
\interior\gamma$ has empty interior.

Suppose that $\dd p(P)\neq0$ at some $P\in\gamma$, and choose $v$ with
$\dd p(P)v>0$. For small $\varepsilon>0$, $p-p(P)$ is positive on the
segment $\{P+tv:0<t<\varepsilon\}$ and negative on
$\{P+tv:-\varepsilon<t<0\}$. Neither segment meets $\gamma$, on which
$p=p(P)$. Hence $\psi-\psi_0$ is nonzero on both segments, has the same
sign on both, and tends to $0$ at $P$. So both segments meet one level
set $\{\psi=c\}$ with $c\neq\psi_0$, and $p$ is not constant on it,
contrary to \hyp{N2}. This is the argument in the proof of
Proposition~\ref{prop:axis}(b); it does not use the structure of
$\gamma$.

Finally, by Lemma~\ref{lem:setting-identities}(v),
$\nabla C=-\ell^{-2}(B\cdot J)\nabla\psi-\ell^{-2}C\nabla p$, which
vanishes on $\gamma$ by (a) and the previous paragraph, and $BC=0$ by
Lemma~\ref{lem:setting-identities}(vi). Lemma~\ref{lem:A1-critical-values},
applied to $f=C$ and the connected compact set $Z=\gamma$, shows that $C$
is constant on $\gamma$. (The vanishing of $\dd C$ on $\gamma$ alone
would not suffice, since $\gamma$ need not be a manifold.)
\end{proof}

\subsection{Closed traces without discs}\label{sec:A1-nodisc}

The general case of the next theorem uses the following classical
fact: a path-connected Hausdorff space is arcwise connected. We include
a proof in the form needed.

\begin{lemma}[Arcs in paths]\label{lem:A1-arc}
Let $X$ be a Hausdorff space and $c\colon[0,1]\to X$ a continuous map
with $c(0)\neq c(1)$. Then there is a continuous injective map
$\alpha\colon[0,1]\to X$ with $\alpha(0)=c(0)$, $\alpha(1)=c(1)$ and
$\alpha([0,1])\subset c([0,1])$.
\end{lemma}

\begin{proof}
\emph{Step 1: removing loops.} We choose closed intervals
$I_k=[a_k,b_k]\subset[0,1]$, $k=1,2,\dots$, inductively. Suppose that
$I_1,\dots,I_{k-1}$ have been chosen, and call an interval $[a,b]$
\emph{admissible} if $a<b$, $c(a)=c(b)$, and $(a,b)$ is disjoint from
$(a_j,b_j)$ for all $j<k$. The set of pairs $(a,b)$ with $a\le b$,
$c(a)=c(b)$, and $b\le a_j$ or $a\ge b_j$ for every $j<k$, is compact,
because $X$ is Hausdorff. If $b-a$ is positive somewhere on this set,
we let $I_k$ be an admissible interval of maximal length; otherwise the
construction stops. The open intervals $(a_k,b_k)$ are pairwise
disjoint. Their lengths do not increase, since an interval admissible
at stage $k$ is admissible at every earlier stage. If infinitely many
intervals are chosen, their lengths therefore tend to zero.

\emph{Step 2: coincidences outside the chosen intervals.} Let
$G=\bigcup_k(a_k,b_k)$. We claim: if $s<t$, $s,t\notin G$ and
$c(s)=c(t)$, then $(s,t)=(a_k,b_k)$ for some $k$. Suppose first that
some $(a_k,b_k)$ meets $(s,t)$, and let $k$ be the least such index.
Then $[s,t]$ was admissible at stage $k$, so $b_k-a_k\ge t-s$. On the
other hand $(a_k,b_k)$ meets $(s,t)$ and contains neither $s$ nor $t$,
so $(a_k,b_k)\subset(s,t)$. Hence $(a_k,b_k)=(s,t)$. If no $(a_k,b_k)$
meets $(s,t)$, then $[s,t]$ is admissible at every stage. This
contradicts the termination of the construction if it stops, and the
convergence of the lengths to zero otherwise.

\emph{Step 3: collapsing the loops.} Define $\tilde c\colon[0,1]\to X$
by $\tilde c=c(a_k)=c(b_k)$ on $I_k$, and $\tilde c=c$ outside
$\bigcup_kI_k$. This is well defined, since distinct intervals $I_k$
meet at most in a common endpoint. Moreover $\tilde c(\tau)=c(\tau)$
for every $\tau\notin G$; in particular $\tilde c(0)=c(0)$ and
$\tilde c(1)=c(1)$. The map $\tilde c$ is continuous. This is clear on
$G$. Let $\tau\notin G$. If $\tau'\in(a_k,b_k)$, one endpoint $\tau''$
of $I_k$ lies between $\tau$ and $\tau'$, and $\tilde c(\tau')=
c(\tau'')$; if $\tau'\notin G$, put $\tau''=\tau'$. Since
$|\tau''-\tau|\le|\tau'-\tau|$, continuity of $c$ at $\tau$ gives
continuity of $\tilde c$ at $\tau$.

Every fibre of $\tilde c$ is a closed interval or a point. Indeed, let
$s<t$ with $\tilde c(s)=\tilde c(t)$; we show that $\tilde c$ is
constant on $[s,t]$. If $s$ and $t$ lie in the same interval
$(a_k,b_k)$, this is clear. Otherwise let $s^*=b_k$ if
$s\in(a_k,b_k)$ and $s^*=s$ if $s\notin G$, and let $t^*=a_j$ if
$t\in(a_j,b_j)$ and $t^*=t$ if $t\notin G$. Then
$s\le s^*\le t^*\le t$, $s^*,t^*\notin G$, $\tilde c$ is constant on
$[s,s^*]$ and on $[t^*,t]$, and $c(s^*)=\tilde c(s)=\tilde c(t)=c(t^*)$.
If $s^*<t^*$, Step~2 gives $(s^*,t^*)=(a_m,b_m)$ for some $m$, so
$\tilde c$ is constant on $[s^*,t^*]$ as well. The fibres are closed
because points of $X$ are closed.

\emph{Step 4: the quotient is an arc.} The fibres of $\tilde c$ are
linearly ordered by position. Let $F_0\ni0$ and $F_1\ni1$ be the first
and the last fibre; they are distinct because $\tilde c(0)\neq\tilde
c(1)$. Let $\mathcal D$ be the set of fibres other than $F_0,F_1$ that
contain a rational number. If $F<F'$ are fibres, every rational number
between $\max F$ and $\min F'$ lies in a fibre of $\mathcal D$ strictly
between $F$ and $F'$. Hence $\mathcal D$ is a countable dense linear
order without first or last element. By Cantor's back-and-forth
argument (enumerate $\mathcal D$ and $\Q\cap(0,1)$, and match
alternately the first unmatched element of either set with an element
of the other set lying in the corresponding gap) there is an order
isomorphism $\beta\colon\mathcal D\to\Q\cap(0,1)$. Put $\beta(F_0)=0$,
let
\[
  \hat\varphi(F)=\sup\{\beta(D):D\in\mathcal D\cup\{F_0\},\ D\le F\}
\]
for every fibre $F$, and let $\varphi(\tau)=\hat\varphi(F)$ for
$\tau\in F$. Then $\varphi\colon[0,1]\to[0,1]$ is non-decreasing,
$\varphi(0)=0$, $\varphi(1)=1$, and the image of $\varphi$ contains
$\Q\cap(0,1)$. A non-decreasing function with dense image has no
jumps, so $\varphi$ is continuous and onto. If $F<F'$, choose
$D,D'\in\mathcal D$ with $F<D<D'<F'$; then
$\hat\varphi(F)\le\beta(D)<\beta(D')\le\hat\varphi(F')$. Thus the
fibres of $\varphi$ are exactly those of $\tilde c$, and
$\tilde c=\alpha\circ\varphi$ for an injective map
$\alpha\colon[0,1]\to X$ with $\alpha(0)=c(0)$, $\alpha(1)=c(1)$ and
$\alpha([0,1])=\tilde c([0,1])\subset c([0,1])$. Finally, $\alpha$ is
continuous: for a closed set $A\subset X$, the set
$\alpha^{-1}(A)=\varphi(\tilde c^{-1}(A))$ is the continuous image of a
compact set, hence closed.
\end{proof}

\begin{theorem}[Closed traces]\label{thm:A1-traces}
Let $(\Omega,B,p,u,\psi,\gamma)$ be a quasisymmetric equilibrium with
generalised axis $\gamma=\eta(S^1)$. Suppose that $\eta$ is rectifiable,
or that $\gamma$ contains no subset homeomorphic to a closed disc. Then
$\gamma$ is a smooth embedded closed orbit of $B$; in particular
$\gamma$ is homeomorphic to a circle. Moreover
$(\Omega,B,p,u,\psi,\gamma)$ is a quasisymmetric equilibrium in the
sense of Definition~\ref{def:qs-equilibrium}, and hence $(\Omega,B,p)$
is axisymmetric by Theorem~\ref{thm:main}.
\end{theorem}

The hypothesis covers, for instance, piecewise smooth closed curves
with self-intersections. If $\eta$ is rectifiable, then $\gamma$
contains no subset homeomorphic to a closed disc, so the first
alternative of the hypothesis is a special case of the second. Indeed,
suppose that $h\colon[0,1]^2\to\gamma$ is continuous and injective. The
arcs $h(\{t\}\times[0,1])$, $t\in[0,1]$, are pairwise disjoint and
connected, and their diameters are bounded below by the positive number
$\min_t|h(t,0)-h(t,1)|$. A connected set has one-dimensional
Hausdorff measure at least its diameter, and $\gamma$ contains
infinitely many of these disjoint arcs, so the one-dimensional Hausdorff
measure of $\gamma$ is infinite. This is impossible, because the
one-dimensional Hausdorff measure of $\gamma=\eta(S^1)$ is at most the
length of $\eta$, which is finite. Step~2 of the proof below gives a
direct argument in the rectifiable case.

\begin{proof}
\emph{Step 1: local form.} Fix $P\in\gamma$ and a flow box
$\Phi\colon(-\delta,\delta)\times D\to V$ for $B$ with
$\Phi(0,\zeta_P)=P$, as in the proof of
Lemma~\ref{lem:A1-critical-values}; thus $\psi\circ\Phi(t,\zeta)=
g(\zeta)$. Since $\gamma=\{\psi=\psi_0\}$ by
Proposition~\ref{prop:G1-structure}(a),
\begin{equation*}
  \gamma\cap V=\Phi\bigl((-\delta,\delta)\times K\bigr),\qquad
  K=\{\zeta\in D:g(\zeta)=\psi_0\}.
\end{equation*}
We show that $P$ has a neighbourhood $V'\subset V$ with
\begin{equation*}
  \gamma\cap V'=\Phi\bigl((-\delta,\delta)\times\{\zeta_P\}\bigr)\cap V' .
  \tag{$*$}
\end{equation*}

\emph{Step 2: rectifiable traces.} Let $\eta$ have finite length $L$.
Put $m=\min_{\Omegab}|B|>0$ and $v=B(P)/|B(P)|$; shrinking the flow box
we may assume $B\cdot v\ge m/2$ on $V$. Let $Q\subset D$ be a compact
neighbourhood of $\zeta_P$, and suppose that $K\cap Q$ contains $N$
distinct points $\zeta_1,\dots,\zeta_N$. The arcs
$\alpha_i=\Phi([-\delta/2,\delta/2]\times\{\zeta_i\})$ are pairwise
disjoint compact subsets of $\gamma$. Along $\alpha_i$ the function
$x\mapsto v\cdot x$ increases at rate $v\cdot B\ge m/2$ with respect to
the flow time, so the projection $v\cdot\alpha_i$ is an interval of
length at least $c_1=m\delta/2$. Let $d>0$ be the least distance
between two of the arcs, and divide $S^1$ into finitely many arcs
$J_1,\dots,J_M$ such that each $\eta(J_k)$ has diameter less than $d$.
Then each $\eta(J_k)$ meets at most one $\alpha_i$. For fixed $i$, the
sets $\eta(J_k)$ that meet $\alpha_i$ cover $\alpha_i$, so their
projections cover $v\cdot\alpha_i$. Since the length of $\eta|_{J_k}$
is at least the length of the interval $v\cdot\eta(J_k)$, the lengths
of the corresponding pieces of $\eta$ add up to at least $c_1$. Summing over
$i$ gives $L\ge Nc_1$. Hence $K\cap Q$ is finite, so $\zeta_P$ has a
neighbourhood $D'$ with $K\cap D'=\{\zeta_P\}$, and $(*)$ holds with
$V'=\Phi((-\delta,\delta)\times D')$.

\emph{Step 3: traces without discs.} Suppose that $\gamma$ contains no
closed disc. Then every path in $K$ is constant. Indeed, if a path in
$K$ took two distinct values, Lemma~\ref{lem:A1-arc} would give an
injective path $\alpha\colon[0,1]\to K$. The map
$(t,\tau)\mapsto\Phi(t,\alpha(\tau))$ on
$[-\delta/2,\delta/2]\times[0,1]$ is continuous and injective, hence a
homeomorphism onto its image, which would be a closed disc in $\gamma$.

Now let $\pi\colon V\to D$ denote the second component of
$\Phi^{-1}$. For every $\theta\in\eta^{-1}(P)$ choose an open arc
$I_\theta\ni\theta$ of $S^1$ with $\eta(I_\theta)\subset V$. Then
$\pi\circ\eta$ is a path in $K$ on $I_\theta$, hence constant, equal
to its value $\zeta_P$ at $\theta$; so $\eta(I_\theta)\subset
\Phi((-\delta,\delta)\times\{\zeta_P\})$. The union $I$ of the arcs
$I_\theta$ is an open set containing $\eta^{-1}(P)$. Hence
$\eta(S^1\setminus I)$ is a compact set not containing $P$, and $P$
has a neighbourhood $V'\subset V$ disjoint from it. Then
$\gamma\cap V'\subset\eta(I)\subset\Phi((-\delta,\delta)\times
\{\zeta_P\})$. The reverse inclusion in $(*)$ holds because
$\zeta_P\in K$.

\emph{Step 4: $\gamma$ is a closed orbit.} By $(*)$, every point of
$\gamma$ has a neighbourhood in which $\gamma$ is a single open segment
of a field line. Every orbit of $B$ that meets $\gamma$ stays in
$\gamma=\{\psi=\psi_0\}$ and is therefore open in $\gamma$; since
$\gamma$ is connected, $\gamma$ is a single orbit
$\{\phi^B_t(P):t\in\R\}$ of the flow $\phi^B_t$ of $B$, defined for all
$t$ by compactness. By $(*)$
the orbit map $t\mapsto\phi^B_t(P)$ is a local homeomorphism onto
$\gamma$. If it were injective, it would be a homeomorphism from $\R$
onto the compact set $\gamma$, which is impossible. Its set of periods
is a closed subgroup of $\R$ in which $0$ is isolated, hence equal to
$T_B\Z$ for some $T_B>0$. The induced map $\R/T_B\Z\to\gamma$ is an
injective immersion of a compact manifold, hence a smooth embedding
onto $\gamma$.

\emph{Step 5: Definition~\ref{def:qs-equilibrium}.} By Step~4, $\gamma$
is a closed curve in the sense of Section~\ref{sec:setting-notation}.
By Proposition~\ref{prop:G1-structure}(a),(b), the regular level sets of
$\psi$ are $\partial\Omega$ and the sets $\{r=\rho\}$,
$0<\rho<r_\partial$. They are tori diffeomorphic to $\partial\Omega$,
and they bound the nested compact sets $\{r\le\rho\}$, whose
intersection is $\gamma$. Thus \hyp{N1} holds. The remaining conditions
of Definition~\ref{def:qs-equilibrium} are among those of
Definition~\ref{def:G1-generalised}.
\end{proof}

\subsection{Arbitrary continuous images}\label{sec:G1-general}

\emph{Local notation.} In this subsection $(\Omega,B,p,u,\psi,\gamma)$
is a quasisymmetric equilibrium with generalised axis, $\psi_0$, $r$,
$r_\partial$ and $C_0$ are as in Proposition~\ref{prop:G1-structure},
$\phi_t$ is the flow of $u$ and $\phi^X_t$ the flow of a vector field
$X$, and
\[
  W=\nabla(\ell^2)\times B,\qquad
  \mathcal U_{r_1}=\{P\in\Omegab:r(P)<r_1\}\quad(0<r_1<r_\partial).
\]
The set $\mathcal U_{r_1}$ is an open neighbourhood of $\gamma$
contained in $\Omega$. For $P\in\Omegab$ we write $\Gamma_P$ for the
orbit of $u$ through $P$.

By Proposition~\ref{prop:G1-structure}(c), the identities of
Lemma~\ref{lem:setting-identities} hold. As
in~\eqref{eq:setting-W}, they give
\[
  W\psi=C\,B(\ell^2),\qquad
  WC=-\frac{(B\cdot J)\,B(\ell^2)+Wp}{\ell^2}\,C ;
\]
for instance $W\psi=\nabla(\ell^2)\cdot(B\times\nabla\psi)=
\nabla(\ell^2)\cdot(CB-\ell^2u)=C\,B(\ell^2)$ by
Lemma~\ref{lem:setting-identities}(ii),(v). For the cross product $W$
we also have $\ip_W\vol=\dd(\ell^2)\wedge B^\flat$. Moreover, since
$\nabla_BB=\nabla H$ and $\dd p=0$ on $\gamma$, the component of
$\nabla_BB$ orthogonal to $b$ gives
\[
  \ell^2\,\nabla_bb=\tfrac12\bigl(\nabla\ell^2\bigr)_\perp
  \qquad\text{on }\gamma,
\]
where $(\cdot)_\perp$ is the component orthogonal to $b$, as
in~\eqref{eq:setting-projection}. Writing
$\nabla\ell^2=(\nabla\ell^2)_\perp+(b\cdot\nabla\ell^2)\,b$ and using
$b\times b=0$, we get $W=\ell\,(\nabla\ell^2)_\perp\times b$. Since
$(\nabla\ell^2)_\perp$ is orthogonal to $b$, the cross product vanishes
exactly where $(\nabla\ell^2)_\perp=0$; hence a field line in $\gamma$
has zero curvature exactly where $W=0$.

The following lemma is a special case of the Jordan--Brouwer separation
theorem; we give an elementary proof.

\begin{lemma}[Separation]\label{lem:G1-separation}
Let $S\subset\R^3$ be a nonempty compact smooth embedded surface without
boundary. Then $\R^3\setminus S$ is not connected. If moreover
$S\subset\gamma$, then there is a nonempty bounded open set
$O\subset\gamma$ with $\partial O\subset S$.
\end{lemma}

\begin{proof}
Every $x\in\R^3$ has an open neighbourhood $U_x$ with a smooth function
$g_x\colon U_x\to\R$ such that either $x\in S$, $S\cap U_x=
g_x^{-1}(0)$ and $\dd g_x\neq0$ on $U_x$, or $x\notin S$,
$U_x\cap S=\emptyset$ and $g_x\equiv1$. If $U_x\cap U_{x'}\neq
\emptyset$, the quotient $g_x/g_{x'}$ extends from
$(U_x\cap U_{x'})\setminus S$ to a continuous nowhere-vanishing function
on $U_x\cap U_{x'}$. This is clear away from $S$. Near a point of $S$,
use $g_{x'}$ as the first coordinate $y_1$ of a local coordinate system;
since $g_x$ vanishes on $\{y_1=0\}$, we have $g_x=y_1h$ with
$h=\int_0^1\partial_{y_1}g_x(\tau y_1,y_2,y_3)\,\dd\tau$, and $h\neq0$
on $\{y_1=0\}$ because $\dd g_x$ is nonzero and vanishes on
$TS=\ker\dd y_1$ there.

\emph{Step 1: parity.} Let $c$ be a closed path that meets $S$ at
finitely many parameters $t_1,\dots,t_n$, is smooth near each of them,
and is transverse to $S$ there. We show that $n$ is even. Let $D$ be a
closed square, identify $\partial D$ with the parameter circle of $c$,
and extend $c$ to a continuous map $F\colon D\to\R^3$ that sends the
centre of $D$ to $c(0)$ and each segment from the centre to a boundary
point $x$ affinely onto the segment from $c(0)$ to $c(x)$. Choose a
triangulation of $D$ so fine that every closed triangle $\Delta$
satisfies $F(\Delta)\subset U_\Delta$ for some $U_\Delta=U_x$, and such
that no boundary vertex is one of the parameters $t_i$. Since $S$ has empty interior, we
may add to $F$ small multiples of the piecewise linear hat functions of
the interior vertices so that no vertex is mapped into $S$; this
changes neither $F|_{\partial D}$ nor, the sets $F(\Delta)$ being
compact, the inclusions $F(\Delta)\subset U_\Delta$. Write $g_\Delta$ for the function attached
to $U_\Delta$.

For an edge $e=[v,v']$ and a triangle $\Delta\supset e$, let
$n(e)=1$ if $g_\Delta(F(v))\,g_\Delta(F(v'))<0$ and $n(e)=0$ otherwise.
This does not depend on $\Delta$: if $e\subset\Delta\cap\Delta'$, the
quotient $g_\Delta/g_{\Delta'}$ is continuous and nowhere zero on the
connected set $F(e)$, so it has the same sign at $F(v)$ and $F(v')$.
For each triangle the three numbers $n(e)$ of its edges have even sum,
since they count the sign changes of $g_\Delta$ around a cycle of three
nonzero numbers. Summing over all triangles, interior edges occur
twice, so the sum of $n(e)$ over the boundary edges is even. On a
boundary edge, $g_\Delta\circ c$ vanishes exactly at the parameters
$t_i$ in it, and changes sign at each of them, because
$(g_\Delta\circ c)'(t_i)=\dd g_\Delta(c'(t_i))\neq0$ by transversality.
Hence $n(e)$ is congruent modulo $2$ to the number of $t_i$ in $e$, and
$n$ is even.

\emph{Step 2: disconnection.} Suppose that $\R^3\setminus S$ is
connected. Take $q\in S$ and a function $g=g_q$ as above. For small
$\varepsilon>0$ the segment $\sigma(t)=q+t\nabla g(q)$,
$|t|\le\varepsilon$, meets $S$ only at $t=0$, since $g\circ\sigma$ is
strictly increasing, and it crosses $S$ transversally there. Its
endpoints lie in the connected open set $\R^3\setminus S$, so they can
be joined by a polygonal path in $\R^3\setminus S$. Together with
$\sigma$ this gives a closed path meeting $S$ exactly once, transversally,
and smooth near the intersection, which contradicts Step~1.

\emph{Step 3.} Let $S\subset\gamma$. By
Proposition~\ref{prop:G1-structure}(b), $\R^3\setminus\gamma$ is
path-connected, so it lies in one component of $\R^3\setminus S$. By
Step~2 there is another component $O$. It is open, disjoint from
$\R^3\setminus\gamma$, hence contained in $\gamma$ and bounded. If
$x\in\partial O$ were not in $S$, the component of $\R^3\setminus S$
containing $x$ would be an open set meeting $O$, hence equal to $O$,
which is impossible since $x\notin O$. So $\partial O\subset S$.
\end{proof}

\begin{proposition}[Vanishing quasisymmetry on the axis]\label{prop:G1-vanishing}
If $C_0=0$, then $u=0$ on $\gamma$, the set $\gamma$ has nonempty
interior, and $\gamma$ is a compact connected three-dimensional
submanifold of $\Omega$ with smooth boundary. In particular, if
$\gamma$ has empty interior, then $C_0\neq0$.
\end{proposition}

\begin{proof}
By Lemma~\ref{lem:setting-identities}(v), $\ell^2u=CB-B\times\nabla\psi$,
which vanishes on $\gamma$ since $C=C_0=0$ and $\nabla\psi=0$ there.

\emph{Step 1: invariance.} The set $\gamma=\{\psi=\psi_0\}$ is
invariant under the flow of $B$, since $B\psi=0$. It is also invariant
under the flow of $W$, for positive and negative times. Indeed, along
an integral curve of $W$ starting in $\gamma$, the function $C$
satisfies the linear homogeneous equation $\frac{\dd}{\dd\sigma}C=
-\ell^{-2}\bigl((B\cdot J)B(\ell^2)+Wp\bigr)C$ with initial value $0$,
so $C\equiv0$; then $\frac{\dd}{\dd\sigma}\psi=W\psi=C\,B(\ell^2)=0$,
and the curve stays in $\{\psi=\psi_0\}$.

\emph{Step 2.} Every orbit of $B$ in $\gamma$ is defined for all times,
since $\gamma$ is compact, and contains a point where $W\neq0$.
Otherwise the orbit would have zero curvature everywhere, hence be a
straight line, traversed with speed at least $\min|B|>0$; it would be
unbounded.

\emph{Step 3: local product structure.} Let $P'\in\gamma$ with
$W(P')\neq0$. Since $W\perp B$, the vectors $B(P')$ and $W(P')$ are
linearly independent. Let $z\mapsto c(z)$ be a short curve through $P'$
transverse to the plane they span. The map
$(t,\sigma,z)\mapsto\phi^B_t\phi^W_\sigma c(z)$ is a diffeomorphism
from $(-\varepsilon,\varepsilon)^2\times J$, for an open interval $J$
and small $\varepsilon$, onto a neighbourhood of $P'$. By Step~1 a point
$\phi^B_t\phi^W_\sigma c(z)$ lies in $\gamma$ if and only if $c(z)$
does. So in these coordinates $\gamma$ is
$(-\varepsilon,\varepsilon)^2\times K$, where $K\subset J$ is relatively
closed. Transporting this chart by the flow of $B$, which preserves
$\gamma$, and using Step~2, we obtain such a chart around every point
of $\gamma$.

\emph{Step 4: one component of $K$.} Let $P\in\gamma$, take a chart as
in Step~3 around $P$, and let $K_P$ be the connected component of $K$
containing the coordinate $z(P)$; it is a relatively closed interval,
possibly a point. As in Step~3 of the proof of
Theorem~\ref{thm:A1-traces}, cover $\eta^{-1}(P)$ by open arcs
$I_\theta\ni\theta$ with $\eta(I_\theta)$ in the chart. On each of them
$z\circ\eta$ is continuous with values in $K$ and takes the value
$z(P)$, so its image lies in $K_P$. The compactness argument used there
shows that, near $P$, $\gamma$ coincides with
$(-\varepsilon,\varepsilon)^2\times K_P$.

\emph{Step 5: empty interior is impossible.} If $\gamma$ has empty
interior, then $K$ contains no nondegenerate interval, so $K_P=\{z(P)\}$
for every $P$. By Step~4, $\gamma$ is then near each of its points a
single smooth two-dimensional sheet, so $\gamma$ is a compact smooth
embedded surface without boundary. Lemma~\ref{lem:G1-separation} with
$S=\gamma$ yields a nonempty open set $O\subset\gamma$, a contradiction.

\emph{Step 6.} Hence $\gamma$ has interior points. By Step~4 each
$P\in\gamma$ is of one of three types: near $P$, $\gamma$ is a smooth
sheet ($K_P$ is a point), or a closed half-space ($z(P)$ is an endpoint
of the nondegenerate interval $K_P$), or an open set. Points of the
first type form an open subset of $\gamma$, and so do the points of the
other two types. Since $\gamma$ is connected and has interior points,
there are no points of the first type. Thus $\gamma$ is, near each of
its points, an open set or a closed half-space in smooth coordinates.
\end{proof}

\begin{proposition}[Common period]\label{prop:G1-period}
Suppose that $C_0\neq0$.
\begin{enumerate}[label=\textup{(\alph*)}]
\item On $\gamma$ we have $u=(C_0/\ell^2)B$, $B\ell=0$ and $\dd\ell\neq0$.
\item There is $r_1\in(0,r_\partial)$ such that $C\neq0$, $\dd\ell\neq0$,
  and $u,W$ are linearly independent at every point of $\mathcal U_{r_1}$.
  Moreover $[u,W]=0$ on $\Omegab$.
\item There is $T_0>0$ such that every point of $\mathcal U_{r_1}$ is
  periodic for $u$ with minimal period $T_0$. For every
  $P\in\mathcal U_{r_1}$ and every sufficiently small disc $\Sigma\ni P$
  transverse to $u$, the first-return map of $\Sigma$ is the identity
  and the first-return time is $T_0$.
\item For $P\in\gamma$, the orbit $\Gamma_P$ is a closed field line
  contained in $\gamma$. Along $\Gamma_P$ the function $\ell$ is
  constant, $\dd\ell\neq0$, and the curvature vanishes nowhere. For
  every sufficiently small disc $\Sigma$ through $P$ transverse to $u$,
  the map $(\R/T_0\Z)\times\Sigma\to\Omega$, $(s,z)\mapsto\phi_s(z)$, is
  a diffeomorphism onto an open tube around $\Gamma_P$.
\item For $P\in\gamma$, after the normalisation
  \eqref{eq:setting-normalisation} with the constants $\ell|_{\Gamma_P}$
  and $C_0$, the conclusions of Proposition~\ref{prop:coordinates} hold
  on a tube around $\Gamma_P$, with $\gamma$ replaced by $\Gamma_P$.
\end{enumerate}
\end{proposition}

\begin{proof}
(a) Since $\nabla\psi=0$ on $\gamma$, Lemma~\ref{lem:setting-identities}(v)
gives $u=(C_0/\ell^2)B$ there, and then $u\ell=0$ gives $B\ell=0$.
Suppose that $\dd\ell(P)=0$ for some $P\in\gamma$. The flow of $u$
preserves $\ell$, hence $\dd\ell$, so $\dd\ell=0$ along $\Gamma_P$. This
orbit lies in $\gamma$, is defined for all times, and is a field line,
because $u$ is a nonzero multiple of $B$ on $\gamma$. Along it
$\dd p=0$ and $\dd\ell=0$, so $\nabla_BB=\nabla H=0$: the field line is
a straight line traversed with constant speed $\ell(P)>0$, and it is
unbounded, a contradiction.

(b) By (a), $\nabla(\ell^2)$ is nonzero and orthogonal to $B$ on
$\gamma$, so $W\neq0$ and $W\perp u$ there; thus $u$ and $W$ are
independent on $\gamma$, and $C=C_0\neq0$, $\dd\ell\neq0$ on $\gamma$.
The set of points of $\Omegab$ where one of these properties fails is
compact and disjoint from $\gamma$, so $r$ has a positive lower bound
on it; choose $r_1$ below this bound. The flow of $u$ preserves
$\vol$, $\ell^2$ and $B^\flat$ (Lemma~\ref{lem:setting-identities}(ii),
(iii)). Hence it preserves $\ip_W\vol=\dd(\ell^2)\wedge B^\flat$ and,
since it preserves $\vol$, also $W$. So $[u,W]=0$.

(c) For $0<\rho<r_1$ let $\Sigma_\rho=\{r=\rho\}$, a connected regular
level set by Proposition~\ref{prop:G1-structure}(b). Each orbit of $u$
stays in a compact level set of $r$, so $\phi_t$ is defined on
$\mathcal U_{r_1}$ for all $t$.

\emph{Step 1: $\ell$ is not constant on $\Sigma_\rho$.} The set
$\{r<\rho\}$ is open and contains $\gamma$, the set $\{r\le\rho\}$ is
compact and contained in $\mathcal U_{r_1}$, and its boundary lies in
$\Sigma_\rho$. If $\ell$ were constant on $\Sigma_\rho$, then $\ell$
would be constant on $\{r\le\rho\}$ or would attain an extremum in
$\{r<\rho\}$; in both cases $\dd\ell=0$ somewhere in $\mathcal U_{r_1}$,
contrary to (b). Since $B$ and $u$ span the tangent planes of
$\Sigma_\rho$ and $u\ell=0$, there is $P\in\Sigma_\rho$ with
$B\ell(P)\neq0$.

\emph{Step 2: a periodic orbit.} The functions $r$, $\ell$ and $B\ell$
are invariant under $\phi_t$, since $ur=u\ell=0$ and
$u(B\ell)=B(u\ell)+[u,B]\ell=0$. Let $Q\in\Sigma_\rho$ be an
accumulation point of $\phi_t(P)$ as $t\to\infty$. Then
$B\ell(Q)=B\ell(P)\neq0$, and since $Br=0$ and $\dd r\neq0$, the
differentials $\dd r$ and $\dd\ell$ are independent at $Q$; both
vanish on $u$. Hence there is a flow box of $u$ around $Q$, of time
length $2\varepsilon$, whose transverse coordinates are $(r,\ell)$.
Choose times $t_k\to\infty$ with $t_{k+1}-t_k>2\varepsilon$ and
$\phi_{t_k}(P)\to Q$. For large $k$, the point $\phi_{t_k}(P)$ lies in
the flow box and has the coordinates $(r(Q),\ell(Q))$, so
$\phi_{t_k}(P)=\phi_{s_k}(Q)$ with $|s_k|<\varepsilon$. For two such
indices $k<k'$, the number $t_{k'}-t_k-(s_{k'}-s_k)$ is positive and is
a period of $\phi_{t_k}(P)$. So $\Gamma_P$ is periodic. It has a minimal
period because $u\neq0$ on $\Sigma_\rho$.

\emph{Step 3: one period on each level set.} On $\Sigma_\rho$ the fields
$B$ and $u$ are tangent, independent and commuting, so
$(\sigma,t)\mapsto\phi^B_\sigma\circ\phi_t$ is an action of $\R^2$ on
$\Sigma_\rho$ with open orbits. As $\Sigma_\rho$ is connected, it is
transitive. Since $\phi^B_\sigma$ commutes with $\phi_t$, it maps
periodic orbits of $u$ to periodic orbits with the same minimal period.
By Step~2, all orbits of $u$ on $\Sigma_\rho$ are periodic with one
minimal period $T(\rho)$.

\emph{Step 4: $T(\rho)$ is constant.} Let $P\in\Sigma_\rho$ be as in
Step~1, and let $\Sigma$ be a small disc through $P$, transverse to $u$,
on which $(r,\ell)$ are coordinates. As in Step~7 of the proof of
Proposition~\ref{prop:axis}, the first-return map $P_1$ and the
return time $T$ are defined and smooth near $P$ on $\Sigma$, with
$T(P)=T(\rho)$. Since $r$ and $\ell$ are invariant under $\phi_t$,
$P_1$ preserves the coordinates $(r,\ell)$, so $P_1=\id$. By the
identity $P_1^*(B^\flat|_\Sigma)=B^\flat|_\Sigma+C\,\dd T$
of~\eqref{eq:setting-return} and $C\neq0$, we get $\dd T=0$; so
$T=T(\rho)$ near $P$. A point $z$ of $\Sigma$ near $P$ is periodic with
period $T(z)$, and has no smaller period, which would be an earlier
return to $\Sigma$. As $r(z)$ ranges over a neighbourhood of $\rho$, the
function $T$ is locally constant on the interval $(0,r_1)$, hence equal
to a constant $T_0$.

\emph{Step 5: $\phi_{T_0}=\id$ on $\mathcal U_{r_1}$.} Let
$Z=\{P\in\mathcal U_{r_1}:\phi_{T_0}(P)=P\}$. It is relatively closed and
contains $\mathcal U_{r_1}\setminus\gamma$. For a value $\alpha$, the set
$L_\alpha=\{P\in\mathcal U_{r_1}:\ell(P)=\alpha\}$ is a smooth surface,
closed in $\mathcal U_{r_1}$, to which $u$ and $W$ are tangent
($u\ell=W\ell=0$). We claim that $Z\cap L_\alpha$ is open in
$L_\alpha$. Let $x\in Z\cap L_\alpha$. Since $[u,W]=0$, there is
$\varepsilon>0$ such that $\phi_t\circ\phi^W_\sigma=\phi^W_\sigma\circ
\phi_t$ near the compact orbit segment $\{\phi_t(x):0\le t\le T_0\}$
for $|\sigma|<\varepsilon$ and $0\le t\le T_0$. Hence every point
$\phi^W_\sigma\phi_t(x)$ with $|\sigma|<\varepsilon$ and $t\in\R$ lies
in $Z$, and these points cover a neighbourhood of $x$ in $L_\alpha$,
because $u$ and $W$ are independent. Consequently $Z$ contains every
connected component of $L_\alpha$ that it meets.

Suppose that $x\in\mathcal U_{r_1}\setminus Z$; then $x\in\gamma$. Let $S$ be
the component of $L_{\ell(x)}$ containing $x$. Then $S\cap Z=\emptyset$,
so $S\subset\gamma$. Being closed in $\mathcal U_{r_1}$ and contained in
the compact set $\gamma$, $S$ is a compact smooth embedded surface
without boundary. Lemma~\ref{lem:G1-separation} gives a nonempty
bounded open set $O\subset\gamma$ with $\partial O\subset S$, so
$\ell=\ell(x)$ on $\partial O$ and $\overline O\subset\gamma\subset
\mathcal U_{r_1}$. Then $\ell$ is constant on $\overline O$ or attains an
extremum in $O$, and in both cases $\dd\ell=0$ somewhere in $O$,
contrary to (b). Hence $Z=\mathcal U_{r_1}$.

\emph{Step 6: minimal periods on $\gamma$.} Let $P\in\mathcal U_{r_1}$ and
let $T_P$ be its minimal period; by Step~5, $T_0=NT_P$ for an integer
$N\ge1$. Take a small transverse disc $\Sigma$ through $P$ with
coordinates $X=\ell^2-\ell^2(P)$ and $Y$ such that
$(\ip_u\vol)|_\Sigma=\dd X\wedge\dd Y$. As in Step~7 of the proof of
Proposition~\ref{prop:axis}, the first-return map preserves $\ell$
and this area form, so it has the form $P_1(X,Y)=(X,Y+\vartheta(X))$
near $P$; shrinking $\Sigma$, the iterates $P_1,\dots,P_1^N$ are
defined near $P$. The $N$-th return time of a point $z$ near $P$ is
close to $NT_P=T_0$, and $\phi_{T_0}(z)=z\in\Sigma$. By local inversion
in a flow box at $P$, the orbit of $z$ crosses $\Sigma$ only once at
times near $T_0$, so the $N$-th return time equals $T_0$ and
$P_1^N(z)=z$. Hence $N\vartheta=0$ and $P_1=\id$. As in Step~4, $C\,\dd
T=0$ then shows that the minimal period equals $T_P$ at all points near
$P$. Thus $P\mapsto T_P$ is locally constant on $\mathcal U_{r_1}$, and it
equals $T_0$ on $\mathcal U_{r_1}\setminus\gamma$. The compact set $\gamma$
has a boundary point in $\R^3$, which is a limit of points of
$\mathcal U_{r_1}\setminus\gamma$; there $T_P=T_0$. Since $\gamma$ is
connected, $T_P=T_0$ on all of $\gamma$. The first-return maps are the
identity with return time $T_0$, as shown.

(d) The orbit $\Gamma_P$ lies in $\gamma$ because $u\psi=0$, and by (a)
it is a field line, along which $\ell$ is constant and $\dd\ell\neq0$.
By (a), $\nabla\ell^2$ is nonzero and orthogonal to $b$ on $\gamma$, so
$(\nabla\ell^2)_\perp=\nabla\ell^2$ there, and the identity
$\ell^2\nabla_bb=\frac12(\nabla\ell^2)_\perp$ shows that the curvature
vector $\nabla_bb$ of $\Gamma_P$ vanishes nowhere. The statement about
the tube follows from (c) as in the proof of
Proposition~\ref{prop:axis}(d).

(e) The normalisation \eqref{eq:setting-normalisation} preserves the
conditions of Definition~\ref{def:G1-generalised}. The proof of
Proposition~\ref{prop:coordinates} uses, besides
Lemma~\ref{lem:setting-identities}, only the tube of (d), the facts
that along the orbit $\ell$ is constant, $\dd\ell\neq0$, $\dd p=0$ and
$C=C_0\neq0$, that its curvature vanishes nowhere, and that $\psi$
attains a global extremum along it. All of these hold for $\Gamma_P$.
\end{proof}

\begin{remark}[Relation to the definitions of~\cite{BKM20}]\label{rem:G1-bkm}
By Proposition~\ref{prop:G1-structure}(a), $\gamma=\Crit\psi$. The
definitions of a flux function and of a quasisymmetric field
in~\cite[Definitions~V.1 and~VI.1]{BKM20} require $\dd\psi\neq0$ almost
everywhere. Under this requirement $\gamma$ has measure zero, hence
empty interior, so $C_0\neq0$ by Proposition~\ref{prop:G1-vanishing},
and Proposition~\ref{prop:G1-period} applies. For closed curves in the sense of
Section~\ref{sec:setting-notation}, and for the closed traces of
Theorem~\ref{thm:A1-traces}, no measure condition is used.
\end{remark}

\section{Rearrangement of double series}\label{app:series}

This appendix justifies the operations on iterated Puiseux series that
Section~\ref{sec:D4} uses to exclude complex cancelling poles.
Section~\ref{sec:A3-coefficients} shows that the coefficients of an
algebraic series lie in a finite extension of the base field
(Lemma~\ref{lem:A3-coefficients}); hence second expansions of these
coefficients have exponents with a common denominator
(Corollary~\ref{cor:A3-denominators}).
Section~\ref{sec:A3-rearrangement} shows that a double series whose
support has weight bounded below may be rearranged according to the
weight (Lemma~\ref{lem:A3-rearrangement}), computes the effect on
derivations (Corollary~\ref{cor:A3-residue}), and lists in
Table~\ref{tab:A3-rearrangements} the three rearrangements used in
Section~\ref{sec:D4}. Section~\ref{sec:A3-parameter} justifies a change
of independent variables made in the proof of
Lemma~\ref{lem:D4-two-valuations}, and Section~\ref{sec:A3-lifting} the
extraction of square roots and the two elimination steps in the proofs
of Lemmas~\ref{lem:D4-first-valuation} and~\ref{lem:D4-endpoint}. We use
Section~\ref{sec:algebra}, in particular
Lemmas~\ref{lem:A2-puiseux}, \ref{lem:A2-reparam}
and~\ref{lem:A2-derivation}. The appendix is used only in
Section~\ref{sec:D4}. Section~\ref{sec:A3-coefficients} and
Section~\ref{sec:A3-rearrangement} up to Remark~\ref{rem:A3-support} are
general; the rest refers to specific steps of Section~\ref{sec:D4} and
is best read together with it.

\parhead{Conventions}
All fields have characteristic zero. For a field $L$ we write
\[
  \PuiseuxField{L}{X}=\bigcup_{n\ge1}L((X^{1/n}))
\]
for the field of Puiseux series in $X$ with coefficients in $L$, as in
Section~\ref{sec:A2-puiseux}. The exponents of a single element have a
common denominator and are bounded below, and $\PuiseuxField{L}{X}$ is
algebraically closed if $L$ is (Lemma~\ref{lem:A2-puiseux}(a)). For a
series $g$ we write $[X^\mu]g$ for the coefficient of $X^\mu$ and
$\ord_Xg$ for the least exponent that occurs, with $\ord_X0=+\infty$.
When a valuation $\ord$ is fixed, the \emph{residue} of an element $g$
with $\ord g\ge0$ is its coefficient of degree zero, and
$O(g_1,\dots,g_l)$ denotes an element of the form $\sum_ig_ih_i$ with
$\ord h_i\ge0$.

\subsection{Coefficient fields of algebraic series}\label{sec:A3-coefficients}

\begin{lemma}\label{lem:A3-coefficients}
Let $L_0\subset L$ be fields, let $n\ge1$, and let $g\in L((X^{1/n}))$ be
algebraic over $L_0(X)$. Then all coefficients of $g$ lie in one finite
extension of $L_0$ contained in $L$. The same holds for finitely many
such series simultaneously.
\end{lemma}

\begin{proof}
Put $x=X^{1/n}$. Replacing $g$ by $x^{n_0}g$ for a suitable integer
$n_0$, we may assume $g\in L[[x]]$; then $g$ is algebraic over
$L_0(x)$, which contains $L_0(X)$. Write $g=\sum_{i\ge0}g_ix^i$ and
$g_{<l}=\sum_{i<l}g_ix^i$. Multiplying the minimal polynomial of $g$
over $L_0(x)$ by a common denominator of its coefficients, we obtain
$P\in L_0[x][Z]$ with $P(x,g)=0$. The minimal polynomial is separable,
so $P_Z(x,g)\neq0$; let $d=\ord_xP_Z(x,g)<\infty$.

\emph{Step 1: each coefficient is algebraic over the field generated by
the preceding ones.} Fix $l\ge0$ and expand
$P(x,g_{<l}+x^lZ)=\sum_{j\ge0}q_j(Z)\,x^j$ with
$q_j\in L_0(g_0,\dots,g_{l-1})[Z]$. Not all $q_j$ vanish, because
$Z\mapsto g_{<l}+x^lZ$ is an invertible affine substitution and $P$ has
positive degree in $Z$. Let $j_0$ be the least index with
$q_{j_0}\neq0$. Writing $g=g_{<l}+x^l(g_l+x\tilde g)$ with
$\tilde g\in L[[x]]$, we get
\[
  0=P(x,g)=\sum_{j\ge j_0}q_j(g_l+x\tilde g)\,x^j ,
\]
whose coefficient of $x^{j_0}$ is $q_{j_0}(g_l)$. Hence
$q_{j_0}(g_l)=0$, and $g_l$ is algebraic over $L_0(g_0,\dots,g_{l-1})$.

\emph{Step 2: for $l>d$ the coefficient $g_l$ lies in
$L_0(g_0,\dots,g_{l-1})$.} By Taylor's formula in $Z$,
\[
  P(x,g_{<l}+x^lZ)=P(x,g_{<l})+P_Z(x,g_{<l})\,x^lZ+x^{2l}Z^2\,(\cdots),
\]
where $(\cdots)$ is a polynomial in $x$ and $Z$. Since
$g-g_{<l}=O(x^l)$ and $l>d$, the series
$P_Z(x,g_{<l})=P_Z(x,g)+O(x^l)$ has order exactly $d$; so the term
linear in $Z$ begins with $x^{l+d}$, with nonzero coefficient
$[x^d]P_Z(x,g)$. The terms of degree at least two in $Z$ begin with
$x^{2l}$, and $2l>l+d$. Finally, the display above with
$Z=x^{-l}(g-g_{<l})$ gives
$0=P(x,g)=P(x,g_{<l})+P_Z(x,g_{<l})(g-g_{<l})+O(x^{2l})$, so
$P(x,g_{<l})=-P_Z(x,g_{<l})(g-g_{<l})+O(x^{2l})=O(x^{l+d})$. Hence
$q_j=0$ for $j<l+d$, and $q_{l+d}$ has degree one in $Z$. Thus
$j_0=l+d$, and $q_{j_0}(g_l)=0$ expresses $g_l$ rationally in
$g_0,\dots,g_{l-1}$ over $L_0$.

Consequently all coefficients lie in $L_0(g_0,\dots,g_d)$, which is a
finite extension of $L_0$ by Step~1. For finitely many series we take the
compositum of the corresponding finite extensions.
\end{proof}

\begin{corollary}\label{cor:A3-denominators}
Let $z$ and $Y$ be algebraically independent over $\C$, let
$k=\overline{\C(z)}$, let $L$ be a field containing $\C(z,Y)$, and let
$g_1,\dots,g_q\in L((X^{1/n}))$ be algebraic over $\C(z,Y)(X)$. Let
$L'\subset L$ be the finite extension of $\C(z,Y)$ generated by all
their coefficients (Lemma~\ref{lem:A3-coefficients}). Then $L'$ admits
an embedding over $\C(z,Y)$ into $\PuiseuxField{k}{Y}$, and there is an
integer $M\ge1$ such that the image of every element of $L'$ lies in
$k((Y^{1/M}))$. In particular, when the coefficients of
$g_1,\dots,g_q$ are expanded in $Y$ by means of such an embedding, all
exponents of $Y$ that occur have the common denominator $M$.
\end{corollary}

\begin{proof}
By Lemma~\ref{lem:A2-puiseux}(b), applied with $Y$ as expansion variable
and $z$ as the remaining variable, the finite extension $L'$ of
$\C(Y,z)$ embeds into $\PuiseuxField{k}{Y}$ over $\C(z,Y)$. Let
$c_1,\dots,c_p$ generate $L'$ over $\C(z,Y)$, and let $M$ be a common
denominator of the exponents of their images. The field $k((Y^{1/M}))$
contains $\C(z,Y)$ and the images of $c_1,\dots,c_p$, hence the image
of $L'$.
\end{proof}

In Section~\ref{sec:D4}, just before \eqref{eq:D4-weight}, the
corollary is applied with $(X,Y)=(w,r)$, in the notation introduced
before Table~\ref{tab:A3-rearrangements}: the coefficients of the
expansions in $w$ lie in a finite extension of $\C(r,z)$, and their
second expansions at $r=0$ have exponents with a common denominator.

\subsection{Double series with a support bound}\label{sec:A3-rearrangement}

\emph{Local notation.} In this subsection $k$ is a field with a
derivation $\partial_z$; in the applications $k=\overline{\C(z)}$, with
$\partial_z$ extended from $\C(z)$ by Lemma~\ref{lem:A2-derivation}. We
fix positive integers $n_1,n_2$ and consider the field
$\mathcal S=k((Y^{1/n_2}))((X^{1/n_1}))$ of iterated series
\begin{equation}\label{eq:A3-double}
  g=\sum_{i\ge i_0}\ \sum_{\mu\ge\mu_0(i)}c_{i,\mu}X^iY^\mu ,
  \qquad c_{i,\mu}\in k,
\end{equation}
where $i$ runs over $n_1^{-1}\Z$ and, for each $i$, $\mu$ runs over
$n_2^{-1}\Z$; the lower bound $\mu_0(i)$ may depend on $i$. The
\emph{support} of $g$ is the set of pairs $(i,\mu)$ with
$c_{i,\mu}\neq0$. We also fix positive rational numbers
$\omega_1,\omega_2,\omega_3$ and call $\omega_1i+\omega_2\mu$ the
\emph{weight} of $X^iY^\mu$. For indeterminates $T$ and $\varrho$ we
write $\widetilde{\mathcal S}=\PuiseuxField{\PuiseuxField{k}{T}}{\varrho}$.

\begin{lemma}[Rearrangement]\label{lem:A3-rearrangement}
Let $\mathcal S_\omega\subset\mathcal S$ be the set of series
\eqref{eq:A3-double} whose weight is bounded below on the support.
\begin{enumerate}[label=\textup{(\alph*)}]
\item $\mathcal S_\omega$ is a subring of $\mathcal S$ containing
  $k((Y^{1/n_2}))[X^{1/n_1},X^{-1/n_1}]$. It is preserved by
  $X\partial_X$, by $Y\partial_Y$ and by $\partial_z$ acting on the
  coefficients.
\item The substitution $X=T^{\omega_3}\varrho^{\omega_1}$,
  $Y=\varrho^{\omega_2}$, that is,
  \begin{equation}\label{eq:A3-rearrangement}
    \Phi(g)=\sum_{\chi}\varrho^{\chi}
      \Bigl(\sum_{\omega_1i+\omega_2\mu=\chi}c_{i,\mu}T^{\omega_3i}\Bigr),
  \end{equation}
  is a well-defined injective ring homomorphism from $\mathcal S_\omega$
  into the field $\widetilde{\mathcal S}$; the exponents $\chi$ that
  occur in $\Phi(\mathcal S_\omega)$ have a common denominator. It
  extends uniquely to an embedding of the fraction field of
  $\mathcal S_\omega$.
\item For $g\in\mathcal S_\omega$,
  \[
    \Phi(X\partial_Xg)=\frac{1}{\omega_3}\,T\partial_T\Phi(g),\qquad
    \Phi(Y\partial_Yg)=\frac{1}{\omega_2}
      \Bigl(\varrho\partial_\varrho-\frac{\omega_1}{\omega_3}\,T\partial_T\Bigr)\Phi(g),
    \qquad
    \Phi(\partial_zg)=\partial_z\Phi(g),
  \]
  where on the right $\partial_z$ acts on the coefficients in $k$ with
  $T$ and $\varrho$ fixed. The same identities hold on the fraction
  field of $\mathcal S_\omega$.
\end{enumerate}
\end{lemma}

\begin{proof}
(a) Weights are additive under multiplication of monomials, so the
support of a product lies in the sum of the supports, on which the
weight is bounded below by the sum of the two bounds; the coefficients
of the product are finite sums, as shown in~(b). A sum has its support
in the union of the supports. An element of
$k((Y^{1/n_2}))[X^{\pm1/n_1}]$ has finitely many exponents $i$, and for
each of them the exponents $\mu$ are bounded below; so its weight is
bounded below. The operators $X\partial_X$, $Y\partial_Y$ and
$\partial_z$ replace $c_{i,\mu}$ by $ic_{i,\mu}$, $\mu c_{i,\mu}$ and
$\partial_zc_{i,\mu}$, and therefore do not enlarge the support.

(b) Let $g\in\mathcal S_\omega$ have weights bounded below by $\chi_0$
on its support. These weights lie in $M^{-1}\Z$, where $M$ is a common
denominator of $\omega_1/n_1$ and $\omega_2/n_2$, and they are at least
$\chi_0$. For fixed $\chi$ and $i$ there is at most one $\mu$ with
$\omega_1i+\omega_2\mu=\chi$, and the exponents $\omega_3i$ of $T$ are
bounded below by $\omega_3i_0$ and lie in $(\omega_3/n_1)\Z$. Hence each
inner sum in \eqref{eq:A3-rearrangement} belongs to $k((T^{1/M'}))$,
where $M'$ is the denominator of $\omega_3/n_1$, and
$\Phi(g)\in\PuiseuxField{k}{T}((\varrho^{1/M}))$. The linear map
$(i,\mu)\mapsto(\omega_3i,\ \omega_1i+\omega_2\mu)$ is injective, so
$\Phi$ maps distinct monomials to distinct monomials and preserves the
coefficients; thus $\Phi$ is additive and injective.

For multiplicativity let $g,g'\in\mathcal S_\omega$ and fix $(i,\mu)$.
In $\mathcal S$ the coefficient of $X^iY^\mu$ in $gg'$ is the sum of
$c_{i',\mu'}c'_{i'',\mu''}$ over $i'+i''=i$ and $\mu'+\mu''=\mu$. The
lower bounds for $i'$ and $i''$ leave finitely many pairs $(i',i'')$,
and for each of them the lower bounds $\mu_0(i')$ and $\mu_0'(i'')$
leave finitely many pairs $(\mu',\mu'')$. In
$\widetilde{\mathcal S}$ the coefficient of
$T^{\omega_3i}\varrho^{\chi}$, with $\chi=\omega_1i+\omega_2\mu$, in
$\Phi(g)\Phi(g')$ is the sum of the same products over $\chi'+\chi''=\chi$
and $\omega_3i'+\omega_3i''=\omega_3i$; it is finite because of the
lower bounds for $\chi$ and for $\omega_3i$. The bijection of exponent
pairs identifies the two finite index sets, so the two coefficients
coincide.

Finally, $\mathcal S_\omega$ is a domain, being a subring of the field
$\mathcal S$, and an injective homomorphism from a domain into a field
extends uniquely to its fraction field.

(c) The monomial $X^iY^\mu$ is mapped to
$T^{\omega_3i}\varrho^{\omega_1i+\omega_2\mu}$. On this image
$\omega_3^{-1}T\partial_T$ acts as multiplication by $i$, and
$\omega_2^{-1}(\varrho\partial_\varrho-(\omega_1/\omega_3)T\partial_T)$
acts as multiplication by
$\omega_2^{-1}(\omega_1i+\omega_2\mu-\omega_1i)=\mu$. All operators
involved act termwise, and $\partial_z$ commutes with $\Phi$ because
$\Phi$ does not change the coefficients. Both sides of each identity are
derivations, so the identities extend to the fraction field.
\end{proof}

\begin{corollary}\label{cor:A3-residue}
Let $\mathcal F$ be a subfield of the fraction field of
$\mathcal S_\omega$ containing $X$, $Y$ and $z$, and let $D$ be a
derivation of $\mathcal F$ given by the termwise formula
\eqref{eq:A2-termwise},
\[
  Dg=\frac{DX}{X}\,X\partial_Xg
   +\frac{DY}{Y}\,Y\partial_Yg+(Dz)\,\partial_zg .
\]
Suppose that $\Phi(DX/X)$, $\Phi(DY/Y)$ and $\Phi(Dz)$ have nonnegative
$\varrho$-order. Then $\ord_\varrho\Phi(Dg)\ge\ord_\varrho\Phi(g)$ for
every $g\in\mathcal F$. If moreover $\ord_\varrho\Phi(g)\ge0$, the residue
of $\Phi(Dg)$ is obtained from the residue of $\Phi(g)$ by applying the
derivation
\[
  \Bigl(\frac{\overline{DX/X}}{\omega_3}
   -\frac{\omega_1}{\omega_2\omega_3}\,\overline{DY/Y}\Bigr)
   T\partial_T+\overline{Dz}\,\partial_z
\]
of $\PuiseuxField{k}{T}$, where a bar denotes the residue of the image
under $\Phi$.
\end{corollary}

\begin{proof}
By Lemma~\ref{lem:A3-rearrangement}(c),
\[
  \Phi(Dg)=\Phi\Bigl(\frac{DX}{X}\Bigr)
     \frac{T\partial_T\Phi(g)}{\omega_3}
   +\Phi\Bigl(\frac{DY}{Y}\Bigr)\frac1{\omega_2}
     \Bigl(\varrho\partial_\varrho-\frac{\omega_1}{\omega_3}T\partial_T\Bigr)\Phi(g)
   +\Phi(Dz)\,\partial_z\Phi(g).
\]
The operators $T\partial_T$ and $\partial_z$ act on each
$\varrho$-coefficient, and $\varrho\partial_\varrho$ multiplies
$\varrho^\chi$ by $\chi$; none of them lowers the $\varrho$-order, and
neither does multiplication by an element of nonnegative order. If
$\ord_\varrho\Phi(g)\ge0$, the residue of each product is the product of
the residues, and $\varrho\partial_\varrho$ annihilates the coefficient
of $\varrho^0$; this gives the formula for the residue.
\end{proof}

The termwise formula is compatible with algebraic extensions. Let $g$ in
the fraction field of $\mathcal S_\omega$ be algebraic over
$\mathcal F$, for instance an element defined by the choice of a branch
of an algebraic relation, and extend $D$ to $\mathcal F(g)$ by
Lemma~\ref{lem:A2-derivation}. By Lemma~\ref{lem:A3-rearrangement}(a),(c)
the termwise formula defines a derivation of the fraction field of
$\mathcal S_\omega$ that agrees with $D$ on $\mathcal F$; since the
extension of a derivation to an algebraic extension is unique, it also
gives $Dg$.

\begin{remark}[How the support bound is obtained]\label{rem:A3-support}
Formula~\eqref{eq:A3-rearrangement} is applied only to series whose
weight is already known to be bounded below on the support; it does not
define a series for an arbitrary iterated Laurent series. In each
application in Section~\ref{sec:D4} the bound is proved first, in the
original arrangement, by induction on the outer exponent $i$. One
considers the least $i$ for which a term of weight below the asserted
bound occurs, and in this single layer the least inner exponent $\mu$ of
such a term; it exists because each layer is a Laurent series in
$Y^{1/n_2}$. Products and Euler derivatives $X\partial_X$, $Y\partial_Y$
of the layers already treated only add, respectively preserve, weights.
Hence the bound is proved entirely in the original arrangement.
\end{remark}

\parhead{The rearrangements used in Section~\ref{sec:D4}}
\emph{Local notation.} From here to the end of this appendix we use the
notation of Section~\ref{sec:D4}. Thus $a=a_0\neq0$; $r$ and $m$ are
axis states, $z=m-\iu r$, and $k=\overline{\C(z)}$; $w=1/(j+\iu y)$ is
the Puiseux parameter of an expansion with a complex cancelling pole;
$E=(j-\iu y)/(j+\iu y)$ and $A=f/(8S)$, where $f=\kappa^2$; and $D=we$ is
the derivation used there. We write $\mathbb L$ for the state field
(Definition~\ref{def:D1-state-field}) and call its elements states. The
exponent $\lambda=1+\pi_-$, the weight parameter $\alpha$ and the
branch index $N\in\{0,1,2\}$ are as in Section~\ref{sec:D4}; the case
$\pi_-=-1$ is written $\lambda=0$. For $0<\lambda<2/3$ we put, as in the
proof of Lemma~\ref{lem:D4-two-valuations}, $\delta=2/\lambda-3$,
$\sigma_N=\delta+3-N$ and $\vartheta=\delta/\sigma_N$. The letters $N$,
$\sigma_N$ and $\vartheta$ are local to Section~\ref{sec:D4} and this
appendix; the normal field $N$ of Proposition~\ref{prop:coordinates}
does not occur here. Likewise the angular variable $k$ of
Section~\ref{sec:D4} does not occur here, the letter $k$ denoting the
field $\overline{\C(z)}$, and the weights $\omega_1,\omega_2,\omega_3$ of
Lemma~\ref{lem:A3-rearrangement} are unrelated to the coefficient
$\omega_1$ in Section~\ref{sec:D4}.

\begin{table}[ht]
\centering
\small
\renewcommand{\arraystretch}{1.3}
\begin{tabular}{@{}>{\raggedright\arraybackslash}p{0.36\textwidth}ccc@{}}
\toprule
Application in Section~\ref{sec:D4} & $(X,Y)$ & $(\omega_1,\omega_2,\omega_3)$
  & $\varrho$ and $T$\\
\midrule
first combined valuation (Lemma~\ref{lem:D4-first-valuation}), weight
parameter $\alpha$
  & $(w,r)$ & $\bigl(\frac{1-\alpha}{\alpha},\,1,\,\frac1\alpha\bigr)$
  & $\varrho=r$, $T=w^\alpha r^{\alpha-1}$\\
case $\pi_-=-1$ ($\lambda=0$) of Lemma~\ref{lem:D4-two-valuations}
  & $(w,r)$ & $(1,\,2,\,1)$
  & $\varrho=r^{1/2}$, $T=w\,r^{-1/2}$\\
case $0<\lambda<2/3$ of Lemma~\ref{lem:D4-two-valuations}, final weight
  & $(r,t)$ & $(1,\,\vartheta,\,1)$
  & $\varrho=t^{1/\vartheta}$, $T=r\,t^{-1/\vartheta}$\\
\bottomrule
\end{tabular}
\caption{The three rearrangements \eqref{eq:A3-rearrangement} used in
Section~\ref{sec:D4}. In each case $X$ is the outer and $Y$ the inner
variable of the original arrangement; $t$ is the variable introduced in
Lemma~\ref{lem:A3-parameter}.}
\label{tab:A3-rearrangements}
\end{table}

Table~\ref{tab:A3-rearrangements} lists the three applications of
Lemma~\ref{lem:A3-rearrangement} in Section~\ref{sec:D4}.
\begin{enumerate}[label=\textup{(\roman*)}]
\item In the first row $0<\alpha<1$, and the $\varrho$-order of
  $w^ir^\mu$ is $(1-\alpha)i/\alpha+\mu$, that is, the weight
  \eqref{eq:D4-weight} divided by $\alpha$.
\item In the second row the $\varrho$-order of $w^ir^\mu$ is $i+2\mu$,
  and $E_*=-aw^2/(4r)$ becomes $-aT^2/4$.
\item In the third row $0<\vartheta<1$, the $\varrho$-order of
  $r^\nu t^\mu$ is $\nu+\vartheta\mu$, and $E=r^\delta t^{-\sigma_N}$
  becomes $T^\delta$, because $\vartheta\sigma_N=\delta$.
\end{enumerate}
In each case the support bound is proved in Section~\ref{sec:D4}, in the
proofs of Lemmas~\ref{lem:D4-first-valuation}
and~\ref{lem:D4-two-valuations}, before the rearrangement is applied, as
described in Remark~\ref{rem:A3-support}. In the second and third rows
the residue of $E$ is the nonconstant monomial $-aT^2/4$, respectively
$T^\delta$, in the independent variable $T$. It is therefore
transcendental over $k$, and algebraically independent of the residue
$z$ of $m$.

\subsection{A change of parameter}\label{sec:A3-parameter}

This subsection justifies the change of independent variables made in
the case $0<\lambda<2/3$ of the proof of
Lemma~\ref{lem:D4-two-valuations}. There $N\in\{0,2\}$, so that
$\sigma_N=2/\lambda-N>1$, and the first rearrangement of
Table~\ref{tab:A3-rearrangements} is applied with $\alpha=\lambda$. The
states thereby become Puiseux series in $r$ whose coefficients are
Puiseux series in $T=w^\lambda r^{\lambda-1}$; for finitely many states
the exponents of $r$, respectively of $T$, have a common denominator.
Let $A_0=[r^0]A$. By the case $0<\lambda<2/3$ in the proof of
Lemma~\ref{lem:D4-two-valuations}, $A_0=A^\circ(z)T+\cdots$ with
$A^\circ\neq0$ by \eqref{eq:D4-leading}, and \eqref{eq:D4-orders} holds;
in particular
\begin{equation}\label{eq:A3-orders}
  \ord_rE=\delta,\qquad [r^\delta]E=\frac{a\,T^{2/\lambda}}{8A_0}.
\end{equation}

\begin{lemma}\label{lem:A3-parameter}
In this situation put
\[
  t=(r^\delta/E)^{1/\sigma_N},\qquad h=t^{-1};
\]
in this subsection $h$ has no other meaning.
\begin{enumerate}[label=\textup{(\alph*)}]
\item After the choice of a root of the leading coefficient, $t$ and
  $h$ are Puiseux series in $r$ with coefficients in
  $\PuiseuxField{k}{T}$, and $h_0=[r^0]h$ has $T$-order
  $(2/\lambda-1)/\sigma_N>0$. Consequently $T=\widehat T(h)$ for a
  Puiseux series $\widehat T$ in $h$ of positive order.
\item The relation $h=h_0(T)+\sum_{\nu>0}r^\nu h_\nu(T)$ can be solved
  for $T$ as a Puiseux series in $r$ whose coefficients are Puiseux
  series in $h$, with $r^0$-coefficient $\widehat T(h)$. Substituting
  this solution into the states preserves $r$-orders: a state whose
  lowest nonzero $r$-coefficient is $g_{\nu_0}(T)$ becomes a series whose
  lowest nonzero $r$-coefficient is $g_{\nu_0}(\widehat T(h))\neq0$, in
  the same degree $\nu_0$. For finitely many states, the exponents of
  $r$, respectively of $h$, again have a common denominator.
\item In this representation $r$, $z$ and $t$ are algebraically
  independent over $\C$. The field $\mathbb L(t)$ is a finite extension
  of $\C(r,z,t)$, and the $r$-coefficients of finitely many states lie
  in one finite extension $L_1$ of $\C(z,t)$.
\item The coefficient $A_0$ is transcendental over $k$, and $t$ is
  algebraic over $k(A_0)$ by \eqref{eq:D4-t}; hence the compositum
  $kL_1$ is a finite extension of $k(A_0)$. It admits an embedding over
  $k(A_0)$ into $\PuiseuxField{k}{A_0+\frac12}$, and in this embedding
  $t$ is the product of $A_0+\frac12$ and a unit, that is, a power
  series in $A_0+\frac12$ with nonzero constant term. Hence $t$ may be
  used as the expansion variable in place of $A_0+\frac12$.
\item In every embedding as in \textup{(d)}, the derivation $D$ is given
  by the termwise formula of Lemma~\ref{lem:A2-derivation} in terms of
  $Dr$, $Dz$ and $Dt$. In particular all differential identities among
  the states are preserved.
\end{enumerate}
\end{lemma}

\begin{proof}
(a) Write $E=r^\delta\epsilon_0(1+\epsilon)$ with
$\epsilon_0=[r^\delta]E$ and $\ord_r\epsilon>0$. Since $A_0=c_1T(1+o(1))$
with $c_1=A^\circ(z)\in k\setminus\{0\}$, where $o(1)$ denotes a Puiseux
series in $T$ of positive order, \eqref{eq:A3-orders} gives
$\epsilon_0=c_2T^{2/\lambda-1}(1+o(1))$ with $c_2=a/(8c_1)\neq0$. Choose
$c_2^{1/\sigma_N}\in k$, which is possible because $k$ is algebraically
closed. Then
\[
  h=(E/r^\delta)^{1/\sigma_N}
   =c_2^{1/\sigma_N}\,T^{(2/\lambda-1)/\sigma_N}\,(1+o(1))^{1/\sigma_N}\,
    (1+\epsilon)^{1/\sigma_N},
\]
where the two binomial series are expanded termwise, the first in $T$
and the second in $r$; in each case only finitely many terms contribute
to a given order. Thus $h$ and $t=h^{-1}$ are Puiseux series in $r$ with
coefficients in $\PuiseuxField{k}{T}$, and
$h_0=c_2^{1/\sigma_N}T^{(2/\lambda-1)/\sigma_N}(1+o(1))^{1/\sigma_N}$. Since
$\lambda<2$ and $\sigma_N>0$, the exponent
$\beta=(2/\lambda-1)/\sigma_N$ is positive. By
Lemma~\ref{lem:A2-reparam}(a), $T=\widehat T(h)$ for a Puiseux series
$\widehat T$ in $h$ of order $1/\beta>0$.

(b) We look for $T=\widehat T(h)+\Delta$ with
$\Delta=\sum_{\nu>0}r^\nu\Delta_\nu(h)$, the exponents $\nu$ running over
the positive elements of the group generated by the $r$-exponents of
$h$. For a Puiseux series $g(T)$, Taylor's formula
\[
  g(\widehat T+\Delta)=\sum_{j\ge0}\frac{g^{(j)}(\widehat T)}{j!}\,\Delta^j
\]
is meaningful. Indeed, $\Delta^j$ has $r$-order at least $j$ times the
least exponent of $\Delta$, so only finitely many $j$ contribute to each
$r$-order; and each $g^{(j)}(\widehat T(h))$ is a Puiseux series in $h$,
because $\widehat T$ has positive order and a nonzero leading
coefficient. After a common root of $\widehat T$ has been fixed, all
these operations take place in $k((h^{1/M}))$ for a fixed $M$.
Substitute $T=\widehat T+\Delta$ into
$h=h_0(T)+\sum_{\nu>0}r^\nu h_\nu(T)$ and use $h_0(\widehat T(h))=h$. The
coefficient of $r^\nu$ yields an equation
$h_0'(\widehat T(h))\,\Delta_\nu=G_\nu$, where $G_\nu$ involves only
$\Delta_{\nu'}$ with $\nu'<\nu$ and the $h_{\nu''}$ with
$0<\nu''\le\nu$. Since $h_0$ has positive order and a nonzero leading
coefficient, $h_0'(\widehat T(h))\neq0$, and the $\Delta_\nu$ are
determined recursively. Under the substitution the coefficient
$g_\nu(T)$ of $r^\nu$ in a state contributes $g_\nu(\widehat T(h))$ to
the coefficient of $r^\nu$ and otherwise only to higher $r$-orders.
Hence $r$-orders are preserved, and the lowest nonzero coefficient
$g_{\nu_0}(T)$ becomes $g_{\nu_0}(\widehat T(h))$, which is nonzero
because substitution of the nonconstant series $\widehat T$ is injective
on $\PuiseuxField{k}{T}$.

(c) After (b) the states are Puiseux series in $r$ with coefficients in
$\PuiseuxField{k}{h}$, and $t=h^{-1}$. The element $z$ is transcendental
over $\C$, $h$ is transcendental over $k\supset\C(z)$, and $r$ is
transcendental over $\PuiseuxField{k}{h}$; hence $r$, $z$ and $t$ are
algebraically independent over $\C$. As shown in
Section~\ref{sec:D4} just before Lemma~\ref{lem:D4-coordinates}, every
state is algebraic over the field generated by $w$ over an algebraic
closure of $\C(r,m)$, hence algebraic over
$\C(r,m,w)=\C(r,z,w)$. Since $\mathbb L$ is finitely generated over $\C$
and contains $r$, $z$ and $w$, it is a finite extension of $\C(r,z,w)$.
Since $t^{\sigma_N}=r^\delta/E$ with rational $\sigma_N$ and $\delta$,
the element $t$ is algebraic over $\mathbb L$. So $\mathbb L(t)$ is a
finitely generated algebraic extension of $\C(r,z,w)$, of transcendence
degree three over $\C$; as $r,z,t$ are algebraically independent, it is
a finite extension of $\C(r,z,t)$. Lemma~\ref{lem:A3-coefficients},
applied with $L_0=\C(z,t)$, $L=\PuiseuxField{k}{h}$ and $X=r$, shows that
the $r$-coefficients of finitely many states lie in one finite extension
$L_1$ of $\C(z,t)$.

(d) After (b), $A_0$ becomes $A_0(\widehat T(h))$, a nonconstant Puiseux
series in $h$, because $A_0(T)$ has a nonzero term of degree one and
$\widehat T$ is nonconstant. A nonconstant element of
$\PuiseuxField{k}{h}$ is transcendental over the algebraically closed
field $k$. By \eqref{eq:D4-t}, $t=c_\sharp(z)(1+2A_0)A_0^{-(\delta+2)/\sigma_N}$
with $c_\sharp(z)\in k\setminus\{0\}$. Raising this to a power $M'\ge1$ with
$M'(\delta+2)/\sigma_N\in\Z$ gives
$t^{M'}=c_\sharp^{M'}(1+2A_0)^{M'}A_0^{-M'(\delta+2)/\sigma_N}$; hence
$t^{M'}\in k(A_0)$, and $t$ is algebraic over $k(A_0)$. Since $L_1$ is
finite over $\C(z,t)$, the compositum $kL_1$ is finite over $k(t)$; it
contains $A_0$, so it is finite over $k(A_0,t)$ and therefore over
$k(A_0)$. The field $\PuiseuxField{k}{A_0+\frac12}$ is algebraically
closed (Lemma~\ref{lem:A2-puiseux}(a)), so the finite extension $kL_1$
of $k(A_0)$ embeds into it over $k(A_0)$; the images of finitely many
generators have a common denominator, so this is one common embedding
for all coefficients. In it, $1+2A_0=2(A_0+\frac12)$, and $A_0$ is a
unit with residue $-\frac12$. Hence $t^{M'}=(A_0+\frac12)^{M'}v$ with
the unit $v=(2c_\sharp)^{M'}A_0^{-M'(\delta+2)/\sigma_N}$, so
$t=(A_0+\frac12)v'$ with $v'^{M'}=v$, and $v'$ is again a unit. By
Lemma~\ref{lem:A2-reparam}(a) the variable $t$ may therefore replace
$A_0+\frac12$ as the expansion variable.

(e) The elements $r$, $z$ and $t$ are algebraically independent, and
$\mathbb L(t)$ is algebraic over $\C(r,z,t)$ by (c). By
Lemma~\ref{lem:A2-derivation}, the derivation $D$ has a unique
extension to this algebraic extension, and in every embedding it is
given by the termwise formula $D=(Dr)\partial_r
+(Dz)\partial_z+(Dt)\partial_t$. Hence the images of the states satisfy
all differential identities satisfied by the states.
\end{proof}

\begin{remark}\label{rem:A3-reembedding}
The passage in Lemma~\ref{lem:A3-parameter}(d) from expansions at
$h=0$ to expansions at $t=0$ is a new choice of a field embedding of
$kL_1$, the field containing all $r$-coefficients under consideration,
into $\PuiseuxField{k}{A_0+\frac12}$. By
Lemma~\ref{lem:A3-parameter}(e), the new embedding is compatible with
all differential identities among the states, because $r$, $z$ and $t$
remain algebraically independent.
\end{remark}

\subsection{Square roots and elimination in a rearranged valuation}\label{sec:A3-lifting}

This subsection supplies the algebra behind two elimination steps of
Section~\ref{sec:D4}: the exclusion of $2/3\le\lambda<2$ at the end of
the proof of Lemma~\ref{lem:D4-first-valuation}, and the common
contradiction at the two endpoints $N=0,2$ in the proof of
Lemma~\ref{lem:D4-endpoint}. Throughout we work in the field
$\widetilde{\mathcal S}=\PuiseuxField{\PuiseuxField{k}{T}}{\varrho}$
produced by one of the rearrangements of
Table~\ref{tab:A3-rearrangements}, with the valuation
$\ord=\ord_\varrho$, its valuation ring
$\mathcal V=\{g\in\widetilde{\mathcal S}:\ord g\ge0\}$, and the residue
map $\mathcal V\to\PuiseuxField{k}{T}$, $g\mapsto[\varrho^0]g$. All
orders are $\varrho$-orders, as in the corresponding steps of
Section~\ref{sec:D4}. An element of $\mathcal V$ is a unit of
$\mathcal V$ if and only if its residue is nonzero; the $T$-order of
the residue plays no role.

\begin{lemma}\label{lem:A3-sqrt}
Let $Q\in\mathcal V$, and suppose that the residue of $Q$ equals
$\zeta^2$ for some nonzero $\zeta\in\PuiseuxField{k}{T}$. Then
\[
  Q^{1/2}=\zeta\sum_{j\ge0}\binom{1/2}{j}
     \Bigl(\frac{Q-\zeta^2}{\zeta^2}\Bigr)^j
\]
is a well-defined element of $\mathcal V$ with $(Q^{1/2})^2=Q$ and
residue $\zeta$; the other square root of $Q$ is $-Q^{1/2}$. This holds
even if $\zeta$, as a series in $T$, has positive order.
\end{lemma}

\begin{proof}
Since $\zeta^2$ is a unit of $\mathcal V$ and $Q-\zeta^2$ has residue
zero, $\epsilon=(Q-\zeta^2)/\zeta^2$ has positive order. Hence
$\epsilon^j$ has order at least $j\ord\epsilon$, only finitely many $j$
contribute to each $\varrho$-order, and the exponents that occur have a
common denominator. The identity
$\bigl(\sum_j\binom{1/2}{j}\epsilon^j\bigr)^2=1+\epsilon$ holds
coefficientwise, as for formal power series in one variable. Therefore
$(Q^{1/2})^2=\zeta^2(1+\epsilon)=Q$, and the residue of $Q^{1/2}$ is
$\zeta$.
\end{proof}

\begin{lemma}\label{lem:A3-difference}
Let $\Psi=(\Psi_1,\dots,\Psi_n)$ be polynomials in $n$ variables
$Y_1,\dots,Y_n$ with coefficients in $\mathcal V$, and let
$v,v'\in\mathcal V^n$ satisfy $\Psi(v)=\Psi(v')=0$ and have the same
residue $\bar v$. If the residue of the Jacobian determinant
$\det(\partial\Psi_i/\partial Y_j)$ at $\bar v$ is a nonzero element of
$\PuiseuxField{k}{T}$, then $v=v'$.
\end{lemma}

\begin{proof}
There are polynomials $\Delta_{ij}(v,v')$ with coefficients in
$\mathcal V$, the difference quotients, such that
$\Psi_i(v)-\Psi_i(v')=\sum_j\Delta_{ij}(v,v')(v_j-v'_j)$ and
$\Delta_{ij}(v,v)=(\partial\Psi_i/\partial Y_j)(v)$. Since $v$ and $v'$
have the same residue $\bar v$, the residue of the matrix
$(\Delta_{ij}(v,v'))$ is the residue of $(\partial\Psi_i/\partial Y_j)$
at $\bar v$. Its determinant is therefore a unit of $\mathcal V$, the
matrix is invertible over $\mathcal V$, and $0=\Psi(v)-\Psi(v')$ gives
$v=v'$.
\end{proof}

\begin{remark}[The end of the first combined valuation]\label{rem:A3-first}
In the proof of Lemma~\ref{lem:D4-first-valuation}, in the case
$2/3\le\lambda<2$ (first row of Table~\ref{tab:A3-rearrangements}),
Lemma~\ref{lem:A3-sqrt} provides the root $\omega$ of
$\omega^2=Q(A,E)$ in \eqref{eq:D4-surface} whose residue is its value on
the formal orbit found there; that value is nonzero, possibly of
positive order in $T$. Lemma~\ref{lem:A3-difference} is then applied to
the four polynomials
$\widetilde P,D\widetilde P,D^2\widetilde P,D^3\widetilde P$, regarded as
polynomials in $(\phi_+,\phi_-,\chi,w)$ with $A$, $E$, $r$, $m$ fixed,
and to two of their zeros with the same residue: the actual values and
$(\phi_+^f,\phi_-^f,\chi^f,0)$. The residue of the matrix of difference
quotients is the Jacobian matrix whose determinant is the determinant
$\mathcal J$ of Section~\ref{sec:D4}, and it suffices that $\mathcal J$
is a nonzero element of the coefficient field $\PuiseuxField{k}{T}$;
this is Lemma~\ref{lem:D4-jacobian}.
\end{remark}

In the proof of Lemma~\ref{lem:D4-endpoint} one compares the orders of
two elements of positive order, $\eta=A+\frac12$ and $w$, whose relative
size is not known in advance. The following lemma contains the algebra
of this comparison.

\begin{lemma}\label{lem:A3-truncation}
Let $\Psi=(\Psi_1,\dots,\Psi_4)$ be polynomials in
$\mathbf c=(c_1,c_2,c_3)$, $w$ and $r$ whose coefficients are formal
power series in $\eta$ with coefficients in $\mathcal V$. Assume:
\begin{enumerate}[label=\textup{(\roman*)}]
\item $\Psi(\mathbf 0,0,r;\eta)=0$ identically;
\item the part of $\Psi$ of degree zero in $w$ does not depend on $r$;
\item the $3\times3$ matrix $M=(\partial\Psi_i/\partial c_j)_{i,j\le3}$
  at $\mathbf c=\mathbf 0$, $w=\eta=0$ has a determinant that is a unit
  of $\mathcal V$.
\end{enumerate}
Let $w\neq0$ and $\eta$ be elements of positive order, let
$\mathbf c\in\mathcal V^3$ have positive order, let $r\in w^2\mathcal V$,
and suppose that $\Psi(\mathbf c,w,r;\eta)=0$. Write
$\boldsymbol\Psi_j=\partial\Psi/\partial c_j$ and
$\boldsymbol\pi=-M^{-1}(\partial\Psi_i/\partial w)_{i\le3}$, both
evaluated at $\mathbf c=\mathbf 0$, $w=r=\eta=0$, and write
$(w,\eta)^2=w^2\mathcal V+w\eta\mathcal V+\eta^2\mathcal V$. Then:
\begin{enumerate}[label=\textup{(\alph*)}]
\item $\Psi(\mathbf c,w,r;\eta)-\Psi(\mathbf c,w,0;\eta)\in w^3\mathcal V^4$;
\item $\mathbf c\in w\mathcal V^3$; more precisely
  $\mathbf c=w(\boldsymbol\pi+\mathbf d)$ with
  $\mathbf d\in w\mathcal V^3+\eta\mathcal V^3$;
\item $\Psi(w\boldsymbol\pi,w,0;\eta)=w\,G(w,\eta)$, where $G$ is a
  polynomial in $w$ whose coefficients are power series in $\eta$ with
  coefficients in $\mathcal V^4$. For the given $w$ and $\eta$,
  \[
    \det\bigl(\boldsymbol\Psi_1,\boldsymbol\Psi_2,\boldsymbol\Psi_3,G(w,\eta)\bigr)
    \in(w,\eta)^2 .
  \]
  The part of this determinant of degree at most one in $(w,\eta)$
  depends only on $\boldsymbol\pi$ and on the coefficients of $\Psi$ of
  degree at most two in $(\mathbf c,w)$ and at most one in $\eta$;
\item if this part of degree at most one equals $R_\eta\eta+R_ww$ with
  $R_\eta,R_w\in\mathcal V$ and $R_\eta$ a unit of $\mathcal V$, then
  $\ord\eta\ge\ord w$, and the residue of $\eta/w$ equals the residue of
  $-R_w/R_\eta$.
\end{enumerate}
No relation between the orders of $w$ and $\eta$ is assumed.
\end{lemma}

\begin{proof}
Evaluating the power series in $\eta$ is legitimate because $\eta$ has
positive order: only finitely many terms contribute to each
$\varrho$-order.

(a) Write $\Psi=\Psi^{(0)}(\mathbf c,r;\eta)+w\,\Psi^{(1)}(\mathbf c,w,r;\eta)$
with $\Psi^{(0)}=\Psi|_{w=0}$. By (ii), $\Psi^{(0)}$ does not depend on
$r$, so
$\Psi(\mathbf c,w,r;\eta)-\Psi(\mathbf c,w,0;\eta)
=w\bigl(\Psi^{(1)}(\mathbf c,w,r;\eta)-\Psi^{(1)}(\mathbf c,w,0;\eta)\bigr)$.
The bracket is divisible by $r$, and $wr\in w^3\mathcal V$.

(b) By (i) there are polynomial difference quotients
$\mathbf Q_1,\mathbf Q_2,\mathbf Q_3,\mathbf Q_w$ with
$\Psi(\mathbf c,w,r;\eta)=\sum_jc_j\mathbf Q_j(\mathbf c,w,r;\eta)
+w\,\mathbf Q_w(\mathbf c,w,r;\eta)$, $\mathbf Q_j(\mathbf 0,0,r;\eta)
=\partial\Psi/\partial c_j(\mathbf 0,0,r;\eta)$ and
$\mathbf Q_w(\mathbf 0,0,r;\eta)=\partial\Psi/\partial w(\mathbf 0,0,r;\eta)$;
by (ii) the former do not depend on $r$. Let $\widetilde M$ be the
$3\times3$ matrix whose $(i,j)$ entry is the $i$-th component of
$\mathbf Q_j$, and $\widetilde{\mathbf q}$ the vector of the first three
components of $\mathbf Q_w$, all evaluated at the solution. Since
$\mathbf c$, $w$, $r$ and $\eta$ have positive order, the residue of
$\widetilde M$ is the residue of $M$, whose determinant is a unit by
(iii). Hence $\widetilde M$ is invertible over $\mathcal V$, and the
first three components of $\Psi=0$, namely
$\widetilde M\mathbf c+w\widetilde{\mathbf q}=0$, give
$\mathbf c=-w\,\widetilde M^{-1}\widetilde{\mathbf q}\in w\mathcal V^3$.
Every entry of $\widetilde M$ and of $\widetilde{\mathbf q}$ is congruent
to its value at $\mathbf c=\mathbf 0$, $w=r=\eta=0$ modulo
$w\mathcal V+\eta\mathcal V$, because $\mathbf c\in w\mathcal V^3$ and
$r\in w^2\mathcal V$. Therefore $\mathbf c/w\equiv\boldsymbol\pi$ modulo
$w\mathcal V^3+\eta\mathcal V^3$.

(c) By (i), every monomial of $\Psi$ contains $w$ or a component of
$\mathbf c$; hence $\Psi(w\boldsymbol\pi,w,0;\eta)$ is divisible by $w$,
which defines $G$. Expanding the polynomial $\Psi$ in $\mathbf c$ about
$w\boldsymbol\pi$ and using $\mathbf c=w\boldsymbol\pi+w\mathbf d$,
\[
  \Psi(\mathbf c,w,0;\eta)=wG(w,\eta)
   +w\sum_jd_j\,\frac{\partial\Psi}{\partial c_j}(w\boldsymbol\pi,w,0;\eta)
   +w^2\,\boldsymbol\Xi(\mathbf d),
\]
where every term of $\boldsymbol\Xi(\mathbf d)\in\mathcal V^4$ is at
least quadratic in $\mathbf d$. Moreover
$\partial\Psi/\partial c_j(w\boldsymbol\pi,w,0;\eta)
\equiv\boldsymbol\Psi_j$ modulo $w\mathcal V^4+\eta\mathcal V^4$. Since
$\mathbf d\in w\mathcal V^3+\eta\mathcal V^3$, we obtain
\[
  \Psi(\mathbf c,w,0;\eta)\equiv wG(w,\eta)+w\sum_jd_j\boldsymbol\Psi_j
  \pmod{w\,(w,\eta)^2\mathcal V^4}.
\]
By (a) and $\Psi(\mathbf c,w,r;\eta)=0$, the left-hand side lies in
$w^3\mathcal V^4\subset w\,(w,\eta)^2\mathcal V^4$. Since
$w\sum_jd_j\boldsymbol\Psi_j$ is a combination of the first three
columns, we get
\[
  0=\det\bigl(\boldsymbol\Psi_1,\boldsymbol\Psi_2,\boldsymbol\Psi_3,
    \Psi(\mathbf c,w,r;\eta)\bigr)
  \equiv w\det\bigl(\boldsymbol\Psi_1,\boldsymbol\Psi_2,\boldsymbol\Psi_3,
    G(w,\eta)\bigr)
  \pmod{w\,(w,\eta)^2}.
\]
Dividing by $w\neq0$ gives the membership in $(w,\eta)^2$. Modulo
$(w,\eta)^2$ only the part of $G$ of degree at most one in $(w,\eta)$
matters. It is determined by $\boldsymbol\pi$ and by the coefficients of
$\Psi$ of degree at most two in $(\mathbf c,w)$, those of degree at most
one in $(\mathbf c,w)$ being needed up to first order in $\eta$.

(d) The determinant lies in $(w,\eta)^2$ by (c), and so does its
difference from $R_\eta\eta+R_ww$, which consists of terms of degree at
least two in $(w,\eta)$. Hence
$R_\eta\eta+R_ww=\eta^2v_1+\eta wv_2+w^2v_3$ with $v_i\in\mathcal V$. If
$\ord\eta<\ord w$, the left-hand side has order $\ord\eta$, since $R_\eta$
is a unit and $\ord(R_ww)\ge\ord w>\ord\eta$, whereas the right-hand
side has order greater than $\ord\eta$; this is impossible. Hence
$\ord\eta\ge\ord w$, and $\eta/w\in\mathcal V$. Dividing by $w$,
$R_\eta(\eta/w)+R_w=\eta(\eta/w)v_1+\eta v_2+wv_3$ has positive order,
which gives the residue of $\eta/w$.
\end{proof}

\begin{remark}[The endpoints]\label{rem:A3-endpoints}
In the proof of Lemma~\ref{lem:D4-endpoint}, Lemma~\ref{lem:A3-truncation}
is applied as follows. The four polynomials are
$\Psi=(\widetilde P,D\widetilde P,D^2\widetilde P,D^3\widetilde P)$, and
$\mathbf c$ is defined by
$(\phi_+,\phi_-,\chi)=(\phi_+^f,\phi_-^f,\chi^f)+\mathbf c$, where the
root $\omega$ in \eqref{eq:D4-surface} is the branch that agrees with
\eqref{eq:D4-endpoints}. This branch is a power series in
$\eta=A+\frac12$, because its radicand $Q(-\frac12,E)=(1-E)^2/4$ is a
unit; and $r=aw^2/(8AE)\in w^2\mathcal V$, since $A$ and $E$ are units.
Hypothesis~(i) holds because $w=0$ is invariant and the exact surface
\eqref{eq:D4-surface} solves the system at $w=0$ for all $A$ and $E$ near
the endpoint; (ii) holds because the system obtained at $w=0$ involves
neither $r$ nor $m$; and (iii) is the nonvanishing of the $3\times3$
determinants $\Delta_N$ in Step~1 of that proof. By (a), $r$ may be set
to zero in the quadratic truncation. By (c), the linear truncation in
\eqref{eq:D4-truncation} can be computed from $\boldsymbol\pi_N$ and the
expansion of the exact surface to first order in $\eta$. The same
computation may be carried out with polynomials that agree with the
exact surface modulo $\eta^2$, as in Step~2 of that proof, provided one
first keeps only the terms that contain $w$: the terms without $w$
introduced by such an approximation are functions of $\eta$ and $E$
alone, and they vanish identically when the exact surface is used.
Finally (d), applied to \eqref{eq:D4-truncation} with the units $R_\eta$ of
Step~2 of that proof, gives $\ord\eta\ge\ord w$ first, and only then the
residue of $\eta/w$; the initial orders of $\eta$ and $w$ may be
arbitrary positive rational numbers.
\end{remark}

\section{Computer-assisted verification and code availability}\label{app:verification}

\parhead{Role of the certificates}
Several steps of Part~I and of Sections~\ref{sec:local}
and~\ref{sec:continuation} use explicit algebraic facts about explicit
polynomials, rational functions or truncated power series with rational
coefficients: polynomial identities, leading coefficients and weight or
degree bounds, resultants, greatest common divisors, determinants and
ranks. Finitely many of these facts are verified by computer. Each of
them is stated in the text at the place where it is used, and the text
cites a \emph{certificate}, a program of the verification package
described below that checks it; the certificates are identified as
C1--C38 and listed in
Tables~\ref{tab:certificates}--\ref{tab:certificates4}. All other
computations are carried out in the text. A certificate consists of
assertions about the stated facts and stops with an error if one of
them fails. The existence of the formal series and branches
used, the analytic estimates, the limit arguments, the case distinctions
and the global arguments are proved in the text, and the inference
drawn from each verified fact is written out where the fact is used.
How resultants, greatest common divisors and ranks enter the proofs is
explained in Lemmas~\ref{lem:A2-resultant}, \ref{lem:A2-gcd}
and~\ref{lem:A2-rank}.

\parhead{Exact arithmetic}
All computations use integers, rational numbers, and polynomials,
rational functions and truncated power series with rational
coefficients. Algebraic numbers such as $\iu$ or $\sqrt2$ enter either
as exact symbolic constants or through an explicit relation by which
polynomials are reduced; examples of such relations are $\iu^2=-1$ and,
in Section~\ref{sec:D3}, $\varpi^2=2$ for a square root $\varpi$ of $2$ adjoined
to $\Q$. No floating-point arithmetic is used. Arithmetic modulo a
prime occurs only in two certificates. In
certificate~\cert{sec07_nondegenerate/sec07_03_charts_at_infinity}
(Section~\ref{sec:D3}) and
certificate~\cert{sec08_stationary/sec08_02_curvature_zeros}
(Section~\ref{sec:E2}) the rank of a matrix with rational entries is
computed over a finite field $\mathbb F_p$; since the denominators of
the entries are prime to $p$, this rank is a lower bound for the rank
over $\Q$ (Lemma~\ref{lem:A2-rank}), and it is used only in this way.
In addition, certificate~\cert{sec08_stationary/sec08_02_curvature_zeros}
evaluates the cubic polynomial $D_3$ of the proof of
Proposition~\ref{prop:E2-zero} at the seven residues modulo $7$; as
explained there, the absence of a root modulo $7$ shows that $D_3$ has
no rational root.

\parhead{Inputs of the certificates}
The certificates that concern the axis equations of
Section~\ref{sec:nondeg-reduction} take as input the axis polynomials
$\mathcal P$, $\mathcal H$, $e\mathcal P$, $N_X$, $N_Y$, $\mathcal C_F$,
$\mathcal C_U$ and $\mathcal C_2$ of
Proposition~\ref{prop:D1-axis-equations}. These are generated by
auxiliary modules of the package from the frame equations of
Section~\ref{sec:D1}, using only ring operations, differentiation along
the frame, the relation $rn=1$ and, for $\mathcal C_2$, the substitution
described in Proposition~\ref{prop:D1-axis-equations}(c).
Certificate~\cert{sec07_nondegenerate/sec07_01_axis_equations_rederived}
computes the same polynomials from the frame equations by a separate
procedure and verifies that both computations agree term by term. The
polynomials in the angular variables of Section~\ref{sec:D2}, used in
Sections~\ref{sec:D2} and~\ref{sec:D4}, are obtained from the axis
polynomials by the substitution \eqref{eq:D2-states}--\eqref{eq:D2-derivatives},
which an auxiliary module carries out; the certificates cited in
Sections~\ref{sec:D2} and~\ref{sec:D4} verify the properties of the
resulting polynomials that are stated there. The polynomial $\Phi$ of
Section~\ref{sec:C2} is generated by
certificate~\cert{sec06_mixed/sec06_02_axis_equations} and used as input
by certificates~\cert{sec06_mixed/sec06_02_transcendence_bound},
\cert{sec06_mixed/sec06_04_growth_restrictions},
\cert{sec06_mixed/sec06_08_intermediate_initial_value}
and~\cert{sec06_mixed/sec06_09_initial_value_minus_two}. Several
certificates start from expressions that are derived in the text, for
instance the weighted system~\eqref{eq:C2-weighted-system} in
Sections~\ref{sec:C2} and~\ref{sec:C4}, or the values of transverse
variations in Sections~\ref{sec:E7}--\ref{sec:E10}; they verify the
consequences of these expressions stated in the text, and the
expressions themselves are derived in the text.

\parhead{Reproduction}
The package contains the $38$ certificates, a driver \texttt{run\_all.py} and the auxiliary modules in the directory \texttt{lib}.
It also contains a file \texttt{requirements.txt} of pinned requirements, a file \texttt{README.md},
the log \texttt{RUNLOG.txt} of a complete run, and a file \texttt{SHA256SUMS.txt} with the SHA-256
checksums of all other files. It requires Python~3.12 with the libraries
\texttt{sympy}~1.12, \texttt{mpmath}~1.3.0 (a dependency of
\texttt{sympy}) and \texttt{python-flint}~0.9.0; no other software,
network access or external data is needed. In the directory of the
package, the command
\begin{center}
  \texttt{python -B run\_all.py}
\end{center}
runs all certificates in the order C1--C38, each in a separate Python
process with assertions enabled, and reports for each of them its
output, its running time and whether it passed. The driver refuses to
run if assertions are disabled (option \texttt{-O} or variable
\texttt{PYTHONOPTIMIZE}); assertions must also be enabled when a single
certificate is run directly. The command
\texttt{python -B run\_all.py -{}-list} lists the certificates with the
sections in which the facts they verify are used, as in the column
``Sect.'' of Tables~\ref{tab:certificates}--\ref{tab:certificates4}; a
command such as \texttt{python -B run\_all.py 7.3 8} runs the
certificates listed for Section~7.3 or for a subsection of Section~8. A
complete run takes about four minutes on a current laptop.

\parhead{Code availability}
The verification package is distributed with this paper as ancillary
files. In
Tables~\ref{tab:certificates}--\ref{tab:certificates4}, the files are
given relative to the directory of the package.

\begin{table}[!tbp]
\centering
\footnotesize
\renewcommand{\arraystretch}{1.1}
\begin{tabular}{@{}l>{\raggedright}p{1.45cm}>{\raggedright\arraybackslash}p{11.6cm}@{}}
\toprule
& Sect. & File; facts verified\\
\midrule
\multicolumn{3}{@{}l}{Directory \texttt{sec05\_degenerate}}\\
\certtarget{sec05_degenerate/sec05_01_compatibility}C\certno{sec05_degenerate/sec05_01_compatibility}
 & \ref{sec:B1}
 & \texttt{sec05\_01\_compatibility.py}: curvature identities and brackets
   of the frame of the field lines, the contracted identity and its
   first-order expansion, transverse jets, the formula for $E_y$ and the
   two fourth-order equations (Remark~\ref{rem:B1-certificate}).\\
\certtarget{sec05_degenerate/sec05_02_axis_identities}C\certno{sec05_degenerate/sec05_02_axis_identities}
 & \ref{sec:B2}, \ref{sec:B3}, \ref{sec:B6}, \ref{sec:B7}
 & \texttt{sec05\_02\_axis\_identities.py}: identities of the reduced axis
   system for $\psi_{xyy}(0,0)=0$, the coefficient identities of
   Lemmas~\ref{lem:B3-caseI}--\ref{lem:B3-caseIII}, the identities of
   Step~2(d) of the proof of Proposition~\ref{prop:B6-mixed} and those of
   Section~\ref{sec:B7}.\\
\multicolumn{3}{@{}l}{Directory \texttt{sec06\_mixed}}\\
\certtarget{sec06_mixed/sec06_02_axis_equations}C\certno{sec06_mixed/sec06_02_axis_equations}
 & \ref{sec:C2}
 & \texttt{sec06\_02\_axis\_equations.py}: compatibility of the axis
   equations~\eqref{eq:C2-axis} with the relation $v^2+Y^2=r^2P$, the two
   expressions for $M$ and the relation $\Pi=3fr\,\sigma_x$
   (Lemma~\ref{lem:C2-axis-equations}); computes the polynomial $\Phi$.\\
\certtarget{sec06_mixed/sec06_02_transcendence_bound}C\certno{sec06_mixed/sec06_02_transcendence_bound}
 & \ref{sec:C2}
 & \texttt{sec06\_02\_transcendence\_bound.py}: resultants and greatest
   common divisors of Lemmas~\ref{lem:C2-initial}
   and~\ref{lem:C2-weighted}; supports, top-degree parts, Jacobian
   determinants and coefficient tables at the two points at infinity; the
   value $72P^3/V_1$, the polynomial $\Psi$ and its resultant
   (Lemma~\ref{lem:C2-second}); weights and weight-zero parts; the
   coefficients~\eqref{eq:C2-S} used in Lemma~\ref{lem:C2-final}.\\
\certtarget{sec06_mixed/sec06_03_transcendence_degree_one}C\certno{sec06_mixed/sec06_03_transcendence_degree_one}
 & \ref{sec:C3}
 & \texttt{sec06\_03\_transcendence\_degree\_one.py}: the identities used in
   Steps~3 and~4 of the proof of Proposition~\ref{prop:C3-curve} after the
   passage to the leading terms, and the identities of Steps~5 and~6.\\
\certtarget{sec06_mixed/sec06_04_growth_restrictions}C\certno{sec06_mixed/sec06_04_growth_restrictions}
 & \ref{sec:C4}, \ref{sec:C9}
 & \texttt{sec06\_04\_growth\_restrictions.py}: homogeneity of $\Phi$ and
   nonnegativity of the homogeneity degrees of its constant factors; weights and
   weight-zero parts; recursion, resultants, greatest common divisors
   and Jacobian matrix in the proof of Lemma~\ref{lem:C4-dominant}.\\
\certtarget{sec06_mixed/sec06_05_low_growth}C\certno{sec06_mixed/sec06_05_low_growth}
 & \ref{sec:C5}
 & \texttt{sec06\_05\_low\_growth.py}: leading terms of $k$, of the
   right-hand side of~\eqref{eq:C1-kprime}, of $\sigma_x'$ and of
   $(\Pi+R_0)/r$ for $\max(\beta,\lambda)=0$ and for
   $0<\max(\beta,\lambda)<1$, the coefficient of $D_sk$ used in the case
   $\lambda>\beta$, and the
   identities~\eqref{eq:C5-first}--\eqref{eq:C5-elim}
   and~\eqref{eq:C5-extra} in the proof of
   Proposition~\ref{prop:C5-low}.\\
\certtarget{sec06_mixed/sec06_08_intermediate_initial_value}C\certno{sec06_mixed/sec06_08_intermediate_initial_value}
 & \ref{sec:C8}
 & \texttt{sec06\_08\_intermediate\_initial\_value.py}: monomial bounds,
   the vanishing of three rows, a minor and two determinants in the proof
   of Proposition~\ref{prop:C8-intermediate}.\\
\certtarget{sec06_mixed/sec06_09_initial_value_minus_two}C\certno{sec06_mixed/sec06_09_initial_value_minus_two}
 & \ref{sec:C9}
 & \texttt{sec06\_09\_initial\_value\_minus\_two.py}: regularity of $Q$,
   the value of $\Delta_0$, the finite parts of~\eqref{eq:C9-R0}
   and~\eqref{eq:C9-three}, degree bounds and coefficient identities in
   the proof of Proposition~\ref{prop:C9-minus-two}.\\
\bottomrule
\end{tabular}
\caption{Certificates C1--C9 (Sections~\ref{sec:degenerate} and~\ref{sec:mixed}). ``Sect.'' lists the sections in which
facts verified by the certificate are used; each fact is stated there
in full.}
\label{tab:certificates}
\end{table}

\begin{table}[!tbp]
\centering
\footnotesize
\renewcommand{\arraystretch}{1.1}
\begin{tabular}{@{}l>{\raggedright}p{1.45cm}>{\raggedright\arraybackslash}p{11.6cm}@{}}
\toprule
& Sect. & File; facts verified\\
\midrule
\multicolumn{3}{@{}l}{Directory \texttt{sec07\_nondegenerate}}\\
\certtarget{sec07_nondegenerate/sec07_01_frame_equations}C\certno{sec07_nondegenerate/sec07_01_frame_equations}
 & \ref{sec:D1}
 & \texttt{sec07\_01\_frame\_equations.py}: the identities of
   Lemmas~\ref{lem:D1-structure}, \ref{lem:D1-connection}
   and~\ref{lem:D1-flatness} on the tube, including the linear system
   for the flatness identities and its solution.\\
\certtarget{sec07_nondegenerate/sec07_01_axis_equations_rederived}C\certno{sec07_nondegenerate/sec07_01_axis_equations_rederived}
 & \ref{sec:D1}
 & \texttt{sec07\_01\_axis\_equations\_rederived.py}: computation of the
   axis polynomials, the coefficients in~\eqref{eq:D1-axis-linear}, the
   formulas~\eqref{eq:D1-solve} and the statements of
   Proposition~\ref{prop:D1-axis-equations}(c).\\
\certtarget{sec07_nondegenerate/sec07_02_leading_terms_at_infinity}C\certno{sec07_nondegenerate/sec07_02_leading_terms_at_infinity}
 & \ref{sec:D1}, \ref{sec:D2}
 & \texttt{sec07\_02\_leading\_terms\_at\_infinity.py}: the structure
   \eqref{eq:D1-axis-linear} of the axis polynomials; weight bounds,
   top-weight parts, determinants and minors in the angular variables;
   the vanishing on the circle $S=\tfrac12$ of the parts of order zero
   of $P_*/(\omega^8S_{\mathrm{norm}}^2)$ and of the equations for
   $\hat\rho,\hat d,\hat k$ (Lemma~\ref{lem:D2-branches-impossible}).\\
\certtarget{sec07_nondegenerate/sec07_03_charts_at_infinity}C\certno{sec07_nondegenerate/sec07_03_charts_at_infinity}
 & \ref{sec:D3}
 & \texttt{sec07\_03\_charts\_at\_infinity.py}: top-weight parts in the
   two charts at infinity; ranks of two matrices over
   $\mathbb F_{32003}$; the table of Lemma~\ref{lem:D3-affine}; the
   elimination of Lemma~\ref{lem:D3-root-v0}.\\
\certtarget{sec07_nondegenerate/sec07_04_cancelling_poles}C\certno{sec07_nondegenerate/sec07_04_cancelling_poles}
 & \ref{sec:D4}
 & \texttt{sec07\_04\_cancelling\_poles.py}: the polynomial identities,
   resultants, greatest common divisors and determinants used to exclude
   complex cancelling poles.\\
\certtarget{sec07_nondegenerate/sec07_05_high_pole_order}C\certno{sec07_nondegenerate/sec07_05_high_pole_order}
 & \ref{sec:D5}, \ref{sec:E6}
 & \texttt{sec07\_05\_high\_pole\_order.py}: exponent ranges and parts of
   $\mathcal P,\mathcal H,\mathcal C_U$, the identity~\eqref{eq:D5-P},
   monomial bounds, resultants and greatest common divisors.\\
\certtarget{sec07_nondegenerate/sec07_06_half_order_resonance}C\certno{sec07_nondegenerate/sec07_06_half_order_resonance}
 & \ref{sec:D6}
 & \texttt{sec07\_06\_half\_order\_resonance.py}: the indicial
   table~\eqref{eq:D6-indicial}, low-order coefficients, resultants, and
   the polynomial $T(\alpha)$ with its discriminant.\\
\certtarget{sec07_nondegenerate/sec07_07_low_pole_order}C\certno{sec07_nondegenerate/sec07_07_low_pole_order}
 & \ref{sec:D7}
 & \texttt{sec07\_07\_low\_pole\_order.py}: degree bounds, coefficients at
   constant order, resultants, greatest common divisors and top-degree
   parts.\\
\certtarget{sec07_nondegenerate/sec07_08_transverse_quotient}C\certno{sec07_nondegenerate/sec07_08_transverse_quotient}
 & \ref{sec:D8}
 & \texttt{sec07\_08\_transverse\_quotient.py}: membership in the algebra
   and the three commutators of Lemma~\ref{lem:D8-algebra}; the
   congruences of Lemma~\ref{lem:D8-quotient}.\\
\certtarget{sec07_nondegenerate/sec07_08_half_order_transverse_pole}C\certno{sec07_nondegenerate/sec07_08_half_order_transverse_pole}
 & \ref{sec:D8}
 & \texttt{sec07\_08\_half\_order\_transverse\_pole.py}: the leading
   equations~\eqref{eq:D8-leading}, the transverse recursion, the minors
   of Lemma~\ref{lem:D8-degree} and the table in the proof of
   Proposition~\ref{prop:D8-half}.\\
\bottomrule
\end{tabular}
\caption{Certificates C10--C19 (Section~\ref{sec:nondeg-reduction}). ``Sect.'' lists the sections in which
facts verified by the certificate are used; each fact is stated there
in full.}
\label{tab:certificates2}
\end{table}

\begin{table}[!tbp]
\centering
\footnotesize
\renewcommand{\arraystretch}{1.1}
\begin{tabular}{@{}l>{\raggedright}p{1.45cm}>{\raggedright\arraybackslash}p{11.6cm}@{}}
\toprule
& Sect. & File; facts verified\\
\midrule
\multicolumn{3}{@{}l}{Directory \texttt{sec08\_stationary}}\\
\certtarget{sec08_stationary/sec08_01_regular_metric_points}C\certno{sec08_stationary/sec08_01_regular_metric_points}
 & \ref{sec:E1}
 & \texttt{sec08\_01\_regular\_metric\_points.py}: expressions of
   $\mathcal P,\mathcal H$ in the regular coordinates, order bounds on the
   parameter regions and leading coefficients in
   Lemmas~\ref{lem:E1-regular} and~\ref{lem:E1-zero}.\\
\certtarget{sec08_stationary/sec08_01_gram_derivatives}C\certno{sec08_stationary/sec08_01_gram_derivatives}
 & \ref{sec:E1}
 & \texttt{sec08\_01\_gram\_derivatives.py}: order bounds and leading
   coefficients of $\mathcal P$, $\mathcal H$, $e\mathcal P$ and $\mathcal C_U$
   in the remaining case $\alpha=\rho_0=1$, $-1<k<0$, $l>0$ of the proof of
   Lemma~\ref{lem:E1-regular}, including a $3\times3$ determinant.\\
\certtarget{sec08_stationary/sec08_02_curvature_zeros}C\certno{sec08_stationary/sec08_02_curvature_zeros}
 & \ref{sec:E2}
 & \texttt{sec08\_02\_curvature\_zeros.py}: leading coefficients,
   resultants, greatest common divisors and minors at zeros of the
   curvature; the order-by-order elimination; a rank over
   $\mathbb F_p$, $p=10^9+7$, and an exact rank over $\Q$; the reduction
   of a cubic polynomial modulo $7$.\\
\certtarget{sec08_stationary/sec08_03_nonzero_curvature}C\certno{sec08_stationary/sec08_03_nonzero_curvature}
 & \ref{sec:E3}
 & \texttt{sec08\_03\_nonzero\_curvature.py}: leading coefficients,
   top-weight parts and linearisations, and the values $240$ and
   $6930/19$ in the proof of Proposition~\ref{prop:E3-nonzero}.\\
\certtarget{sec08_stationary/sec08_04_curvature_poles}C\certno{sec08_stationary/sec08_04_curvature_poles}
 & \ref{sec:E4}
 & \texttt{sec08\_04\_curvature\_poles.py}: order bounds on the parameter
   regions, variations along $K$, the recursion~\eqref{eq:E4-generating},
   the coefficients~\eqref{eq:E4-indicial} and truncated Laurent
   expansions in the proof of Proposition~\ref{prop:E4-moving-pole}.\\
\certtarget{sec08_stationary/sec08_05_open_tube_expansions}C\certno{sec08_stationary/sec08_05_open_tube_expansions}
 & \ref{sec:E5}, \ref{sec:E6}, \ref{sec:E8}
 & \texttt{sec08\_05\_open\_tube\_expansions.py}: the leading
   parts~\eqref{eq:E5-leading}, the quotient
   rules~\eqref{eq:E5-quotient-rules}, commutators and expansions on the
   open tube.\\
\certtarget{sec08_stationary/sec08_05_rank_one_stationary_poles}C\certno{sec08_stationary/sec08_05_rank_one_stationary_poles}
 & \ref{sec:E5}
 & \texttt{sec08\_05\_rank\_one\_stationary\_poles.py}: leading terms,
   resultants, transverse differentiations and the final comparison in
   Lemma~\ref{lem:E5-stationary} and Proposition~\ref{prop:E5-constant}.\\
\certtarget{sec08_stationary/sec08_06_stationary_moving_coefficients}C\certno{sec08_stationary/sec08_06_stationary_moving_coefficients}
 & \ref{sec:E6}
 & \texttt{sec08\_06\_stationary\_moving\_coefficients.py}: the
   coefficients at stationary and at moving poles in
   Proposition~\ref{prop:E6-coexist}.\\
\certtarget{sec08_stationary/sec08_06_stationary_pole_orders}C\certno{sec08_stationary/sec08_06_stationary_pole_orders}
 & \ref{sec:E6}
 & \texttt{sec08\_06\_stationary\_pole\_orders.py}: leading monomials,
   order bounds and limits at stationary poles
   (Lemmas~\ref{lem:E6-bounded} and~\ref{lem:E6-unbounded}).\\
\bottomrule
\end{tabular}
\caption{Certificates C20--C28 (Sections~\ref{sec:E1}--\ref{sec:E6}). ``Sect.'' lists the sections in which
facts verified by the certificate are used; each fact is stated there
in full.}
\label{tab:certificates3}
\end{table}

\begin{table}[!tbp]
\centering
\footnotesize
\renewcommand{\arraystretch}{1.1}
\begin{tabular}{@{}l>{\raggedright}p{1.45cm}>{\raggedright\arraybackslash}p{11.6cm}@{}}
\toprule
& Sect. & File; facts verified\\
\midrule
\multicolumn{3}{@{}l}{Directory \texttt{sec08\_stationary}}\\
\certtarget{sec08_stationary/sec08_07_candidate_leading_terms}C\certno{sec08_stationary/sec08_07_candidate_leading_terms}
 & \ref{sec:E7}
 & \texttt{sec08\_07\_candidate\_leading\_terms.py}: determinants,
   eliminations and coefficients obtained from the first transverse
   derivatives of $m$ (Lemmas~\ref{lem:E7-two-cases}
   and~\ref{lem:E7-integer}).\\
\certtarget{sec08_stationary/sec08_08_second_transverse_variation}C\certno{sec08_stationary/sec08_08_second_transverse_variation}
 & \ref{sec:E8}
 & \texttt{sec08\_08\_second\_transverse\_variation.py}: the values of the
   second transverse variation, the expansions and the relations in the
   proof of Proposition~\ref{prop:E8-constants}.\\
\certtarget{sec08_stationary/sec08_09_one_third_pole}C\certno{sec08_stationary/sec08_09_one_third_pole}
 & \ref{sec:E9}
 & \texttt{sec08\_09\_one\_third\_pole.py}: a determinant, coefficients
   and constants, and two resultants with their greatest common divisor
   in the proof of Proposition~\ref{prop:E9-third}.\\
\certtarget{sec08_stationary/sec08_10_bounded_transverse_component}C\certno{sec08_stationary/sec08_10_bounded_transverse_component}
 & \ref{sec:E10}
 & \texttt{sec08\_10\_bounded\_transverse\_component.py}: coefficients at
   the poles, coprimality of quadratic polynomials, a parity, and the
   quadratic form with its leading minors in the proof of
   Proposition~\ref{prop:E10-bounded}.\\
\certtarget{sec08_stationary/sec08_11_no_moving_poles}C\certno{sec08_stationary/sec08_11_no_moving_poles}
 & \ref{sec:E11}
 & \texttt{sec08\_11\_no\_moving\_poles.py}: coefficients, expansions at
   infinity and the conditions at a multiple root in the proof of
   Proposition~\ref{prop:E11-no-moving}.\\
\certtarget{sec08_stationary/sec08_12_constant_curvature}C\certno{sec08_stationary/sec08_12_constant_curvature}
 & \ref{sec:E12}
 & \texttt{sec08\_12\_constant\_curvature.py}: the
   identity~\eqref{eq:E12-P} and degree bounds
   (Lemma~\ref{lem:E12-f-constant}).\\
\certtarget{sec08_stationary/sec08_12_torsion_coefficients}C\certno{sec08_stationary/sec08_12_torsion_coefficients}
 & \ref{sec:E12}
 & \texttt{sec08\_12\_torsion\_coefficients.py}: three coefficients of
   $\mathcal P$ and $\mathcal H$ (Lemma~\ref{lem:E12-torsion}).\\
\certtarget{sec08_stationary/sec08_13_vanishing_strain}C\certno{sec08_stationary/sec08_13_vanishing_strain}
 & \ref{sec:E13}
 & \texttt{sec08\_13\_vanishing\_strain.py}: the recursion on transverse
   discs, the eliminations, degrees and greatest common divisors in the
   proof of Theorem~\ref{thm:E13-circle}.\\
\multicolumn{3}{@{}l}{Directory \texttt{sec09\_10\_circular}}\\
\certtarget{sec09_10_circular/sec09_local_rigidity}C\certno{sec09_10_circular/sec09_local_rigidity}
 & \ref{sec:F1-flat}--\ref{sec:F1-coordinates}, \ref{sec:F2}
 & \texttt{sec09\_local\_rigidity.py}: the cylindrical
   form~\eqref{eq:F1-cyl}, the frame identities behind~\eqref{eq:F1-T}
   and~\eqref{eq:F1-DeltaA}, the transport coefficient
   (Lemma~\ref{lem:F1-transport}) and the pointwise identity
   behind~\eqref{eq:F2-commutator}.\\
\certtarget{sec09_10_circular/sec10_continuation}C\certno{sec09_10_circular/sec10_continuation}
 & \ref{sec:F3}, \ref{sec:F4-divcurl}, \ref{sec:F4-Czero}, \ref{sec:F4-carleman}
 & \texttt{sec10\_continuation.py}: the identity $E\psi=-C\,BH$
   (Corollary~\ref{cor:F3-crossing}), the cancellations in
   Lemma~\ref{lem:F4-divcurl}, the identities behind~\eqref{eq:F4-key}
   and~\eqref{eq:F4-Bq}, the coefficient of $\zeta_{\lambda\lambda}$
   in~\eqref{eq:F4-meridian-b} after substitution
   of~\eqref{eq:F4-meridian-a}, the reduced form
   of~\eqref{eq:F4-meridian-b} where $\zeta_\lambda=0$, and the constant
   solutions (Lemma~\ref{lem:F4-Czero}); the relations
   $c_jc_i+c_ic_j=-2\delta_{ij}\mathbf 1$, the antisymmetry of the $c_j$
   and of the first-order coefficients of $\mathcal T$, and
   $[\mathcal T,s]=0$ (Lemma~\ref{lem:F4-carleman}).\\
\bottomrule
\end{tabular}
\caption{Certificates C29--C38 (Sections~\ref{sec:E7}--\ref{sec:E13}, \ref{sec:local} and~\ref{sec:continuation}). ``Sect.'' lists the sections in which
facts verified by the certificate are used; each fact is stated there
in full.}
\label{tab:certificates4}
\end{table}

\clearpage

\section*{Acknowledgements}

This work is the result of a collaboration between the author and the
AI systems Astra (OpenAI) and Claude Opus (Anthropic).

\bibliographystyle{amsplain}
\bibliography{references}

\end{document}